\documentclass[11pt]{amsart}
\usepackage[margin=1in]{geometry}
\usepackage{amsmath,amssymb,amsthm,mathtools,mathrsfs}
\usepackage[colorlinks=true,linkcolor=blue,citecolor=blue,urlcolor=blue]{hyperref}
\usepackage{booktabs,array,graphicx}
\usepackage[capitalise,noabbrev]{cleveref}
\newtheorem{theorem}{Theorem}[section]
\newtheorem{proposition}[theorem]{Proposition}
\newtheorem{lemma}[theorem]{Lemma}
\newtheorem{corollary}[theorem]{Corollary}
\newtheorem{mainresult}{Theorem}

\theoremstyle{definition}
\newtheorem{assumption}[theorem]{Assumption}
\newtheorem{definition}[theorem]{Definition}
\theoremstyle{remark}
\newtheorem{remark}[theorem]{Remark}
\numberwithin{equation}{section}
\crefname{mainresult}{Theorem}{Theorems}
\crefname{assumption}{Assumption}{Assumptions}
\crefformat{equation}{(#2#1#3)}
\crefrangeformat{equation}{(#3#1#4)--(#5#2#6)}
\crefmultiformat{equation}{(#2#1#3)}{ and~(#2#1#3)}{, (#2#1#3)}{ and~(#2#1#3)}
\newcommand{\sref}[1]{\cref{#1}}

\newcommand{\proofdivision}[1]{\clearpage\part{#1}}
\newcommand{\evolutiongroup}[1]{\proofdivision{#1}}
\newcommand{\doi}[1]{\mbox{\href{https://doi.org/#1}{doi:#1}}}
\makeatletter
\@ifundefined{deferred@thm@head}{}{%
  \let\savedtheoremhead\deferred@thm@head
  \renewcommand{\deferred@thm@head}[1]{%
    \edef\@currentHref{statement.\@currentHref}%
    \savedtheoremhead{\Hy@raisedlink{\hyper@anchorstart{\@currentHref}\hyper@anchorend}#1}}}
\makeatother
\allowdisplaybreaks[2]
\title[Blowup profiles for a thermo-diffusive system]%
{Blowup profiles for a thermo-diffusive system}
\author{Weinan Wang}
\address{Department of Mathematics, University of Oklahoma, Norman, OK 73019, USA}
\email{ww@ou.edu}
\date{}

\begin{document}
\begin{abstract}
We construct single-point blowup profiles for a thermo-diffusive system
on the line. The reaction is linear in the fuel concentration and
exponential in a power of the temperature. When heat diffuses slightly
faster than fuel, the construction applies to all real powers above
an explicit lower bound depending on the diffusivity ratio. The initial data
are smooth, nonnegative and compactly supported. We determine the
temperature at the origin up to an additive error tending to zero and
derive the logarithmic corrections to the terminal profile.
\end{abstract}

\maketitle

\tableofcontents

\section*{Introduction}
\label{ct17:intro}
Let $F$ denote the fuel concentration and $T$ the temperature. We study
\begin{equation}\tag{1}\label{ct17:system}
 \partial_\tau F=\nu\partial_{XX}F-Fe^{T^\rho},\qquad
 \partial_\tau T=\partial_{XX}T+Fe^{T^\rho},\qquad X\in\mathbb R .
\end{equation}
We normalize the thermal diffusivity to one and assume that the fuel
diffusivity satisfies $0<\nu<1$. We write
\[
 \rho_*(\nu)=\frac{1}{1-\nu}.
\]
For the derivation of the system under the constant density approximation, see \cite{MatkowskySivashinsky}.

\begin{mainresult}[Temperature at the origin and terminal profile]\label{ct17:main}
There exists $\varepsilon_*>0$ with the following property. Suppose
\[
  1<L=\nu^{-1}<\min\{3/2,1+\varepsilon_*\},\qquad
  \rho\in\mathbb R,\qquad \rho>\rho_*(\nu).
\]
There are even nonnegative initial data $F_0,T_0\in C_c^\infty(\mathbb R)$
and constants $0<\tau_*<\infty$ and $K_\infty>0$ such that the classical
solution of \eqref{ct17:system} on $[0,\tau_*)$ satisfies
\[
 T(\tau,0)=\left(\log\frac{1}{\tau_*-\tau}\right)^{1/\rho}-K_\infty+o(1)
       \qquad (\tau\uparrow\tau_*).
\]
The fuel satisfies $0\le F\le\|F_0\|_\infty$. For each $r>0$, the
temperature remains bounded on $[0,\tau_*)\times\{|X|\ge r\}$.
In particular, $\tau_*$ is the maximal existence time, and the
temperature blows up precisely at $X=0$.
The limit $T_*(X)=\lim_{\tau\uparrow\tau_*}T(\tau,X)$ exists for $X\ne0$. With
$U=\log(1/|X|^2)$ and $p=\rho/(\rho-1)$, it satisfies
\[
 T_*(X)^\rho=U+\frac{2}{p}\log U+2\log\log U
       +\log\!\left[2\nu\left(\frac{\rho K_\infty}{p}\right)^2\right]+o(1)
       \qquad(X\to0).
\]
\end{mainresult}

\subsection*{Highlights}
For $1\le\rho<\rho_*(\nu)$, solutions of \eqref{ct17:system} with bounded
nonnegative initial data are uniformly bounded in time \cite[Thm.~1.1]{Wang}.
When $\nu$ is sufficiently close to one, Theorem~\ref{ct17:main} gives
single-point blowup for the same prescribed reaction for every
$\rho>\rho_*(\nu)$.

The same constant $K_\infty$ determines the
additive correction to $T(\tau,0)$ and the constant term in the
expansion of $T_*(X)^\rho$. The coefficient of $\log U$ is
$2(\rho-1)/\rho$, whereas that of $\log\log U$ is always two.

\subsection*{An overview of global existence and blowup}
For comparison, consider the system with reaction $Fg(T)$, where
$g\ge0$. For $\nu\ge1$ the heat kernel comparison of
\cite{MartinPierre,Wang} gives a uniform temperature bound.
For $0<\nu<1$ the maximum principle still bounds $F$, and the sum satisfies
\[
 (F+T)_\tau=(\nu F+T)_{XX}.
\]
The estimates for the temperature then depend on the distribution of the heat released by the fuel.

For power-law kinetics, Collet and Xin \cite{ColletXin} proved global existence and obtained a bound on the temperature that grows doubly logarithmically in time.
Herrero, Lacey and Vel\'azquez \cite[Theorem, p.~220]{HLV} proved global
existence up to exponential growth. For a blowup example in which the
reaction $R(F,T)$ is chosen subject to a growth bound, see the preprint
\cite[Thm.~1.1]{Gerstner}.

For the quadratic reaction $FT$ on the line, Chen and Qi \cite[Thm.~1.1]{ChenQi}
obtained a uniform bound on the temperature for $0<\nu\le1$, $F_0\equiv1$
and continuous, compactly supported $T_0$. Hamel and Ryzhik \cite{HamelRyzhik}
observed that for general initial data the question of uniform boundedness
in time was then open even for KPP-type reactions.
La, Roquejoffre and Ryzhik \cite{LRR} obtained a uniform bound for $g(0)=0$ and
$cv\le g(v)\le C\exp(Zv^\gamma)$, $0<\gamma<1$, assuming a positive lower bound on the initial sum. Leontev and Ryzhik \cite{LeontevRyzhik} removed the latter hypothesis and replaced the lower growth bound by $\liminf_{v\to\infty}g(v)>0$. For $0<\nu<1$, the estimate in \cite[Thm.~1.1]{Wang} holds for nonnegative $C^1$ rates satisfying this lower limit and $g(v)\le C\exp(Zv^\gamma)$ with $0<\gamma<\rho_*(\nu)$.
On smooth bounded convex domains with homogeneous Neumann boundary
conditions, Douaifia and Abdelmalek \cite[Thm.~2.1(ii)]{DouaifiaAbdelmalek}
obtained uniform bounds in the same range of exponents for reactions
that need not be of product form.

To see how a concentrated source can lead to blowup, Herrero, Lacey and Vel\'azquez \cite[Props.~4.1 and 4.2]{HLV} studied two heat potentials with different diffusivities. Their formal analysis of a source on a shrinking sphere predicts blowup at the center for the faster component while the slower component stays bounded. They proposed an ignition law $\phi(F)\exp(\exp(\mu T))$ with $\phi$ concentrated near a positive fuel level \cite[(4.50)--(4.51)]{HLV}. On the line a shrinking sphere consists of two points. For the reaction in Theorem~\ref{ct17:main} the solution develops two thin reaction layers that approach the origin.

Earlier work on one-step combustion includes Avrin's study of the Cauchy problem with Arrhenius kinetics \cite{AvrinFlames}. Temperature bounds in special cases were obtained in \cite{AvrinKirane,AvrinRothe} and interior estimates for polynomially bounded reactions on the line in \cite{HollisMorgan1992}.
For the bilinear reaction $FT$, Berestycki, Hamel, Kiselev and Ryzhik
\cite{BHKR} studied quenching and propagation in a cylinder with shear
flow and heat loss through the walls.
For decaying data and the critical cubic reaction $FT^2$, Berlyand and Xin studied the large-time asymptotics for small data, and Bricmont, Kupiainen and Xin obtained self-similar asymptotics for data of arbitrary size \cite{BerlyandXin,BricmontKupiainenXin}.

For general mass-dissipative systems, Pierre and Schmitt constructed finite-time blowup examples \cite{PierreSchmitt}. Their later examples include a one-dimensional system with sixth-order growth in which both components blow up \cite[Sec.~8.3]{PierreSchmitt2023}. Diffusion can also induce blowup in systems whose spatially homogeneous solutions remain bounded, both for unequal diffusivities \cite{MizoguchiNinomiyaYanagida} and, for other reaction laws, for equal diffusivities \cite{Weinberger,QuittnerSouplet}. In \eqref{ct17:system} the term $Fe^{T^\rho}$ consumes fuel and produces heat at the same rate. For a related system with equal diffusivities on a bounded domain, Bebernes and Lacey obtained blowup with a positive fuel concentration prescribed at the boundary \cite{BebernesLacey,BebernesLacey92}.

On bounded domains, estimates for two-component systems depend both on the growth of the reaction \cite{Masuda,HarauxYoukana,Barabanova} and on the boundary conditions \cite{AvrinBounded,MartinPierreMixed}. Exponential reactions with triangular diffusion matrices are treated in \cite{KanelKirane,AbdelmalekKiraneYoukana}. Component estimates and bounds on triangular combinations of the reactions enter the global existence criteria of \cite{HollisMartinPierre1987,Morgan1989,MorganTang2020}. For a survey of mass control see \cite{Pierre}. Results for close diffusivities include the duality estimates of \cite{CanizoDesvillettesFellner2014} and the uniform bounds of \cite{CuppsMorganTang2021}. For quadratic growth see \cite{Souplet2018,FellnerMorganTang2020,FellnerMorganTang2021}. For growth near the cubic exponent in one dimension and more general intermediate sum conditions see \cite{SunTangYang2023,YangKostiankoSunTangZelik2024}.

\subsection*{Construction of the solution}
We select the four parameters of the initial data in \cref{rc9:main} and derive both expansions in the proof of Theorem~\ref{ct17:main}. The constant $\varepsilon_*$ comes from the perturbation of an eigenvalue at equal diffusivities in \cref{innercountv4:theorem}.

To describe the two reaction layers, we use evenness and work on the half-line $X\ge0$. We write $X=\lambda(s)x$, where $d\tau/ds=\lambda^2$. The reference fuel $f$ and temperature variable $w$ solve
\[
 \nu f''-axf'+(\mu-e^w)f=0,\qquad
 w''-axw'+Le^wf-2a=0,\qquad f(0)=\nu\beta,\quad f'(0)=w'(0)=0 .
\]
For each sufficiently large $\beta$ the matching conditions determine $a$, $\mu$ and the profile. The region $0\le x<1$ forms the cold fuel pocket. The fuel concentration drops rapidly across its edge. The transition has width of order $P^{-1}$, with $a\sim2\log\beta$ and $P\sim\beta a$. On the physical line it gives a pair of reaction layers at $X=\pm\lambda(s)$, and the separation of these layers tends to zero. The parameter derivative estimates needed to move between profiles are part of \cref{assemblev3:theorem}.

The linearization about a fixed profile determines which four parameters we vary in the initial data. It has five simple eigenvalues in $\operatorname{Re}z\ge-a/32$ (\cref{frozenallv4:five}). One is negative. The other four correspond to two changes of frame, a fast change of the reaction layer and a change of amplitude. The kernel estimates of \cref{filteredkernelv4:theorem,artificialv4:fullkernel} and the regional comparisons in \cref{rc9:closure} control the effect of the reaction and of the changing coordinates. On any interval where the solution obeys the prescribed bounds, \cref{uc8:ambient,uc8:weak} improve them for the remaining components.

When any one of these four coordinates reaches the boundary of its allowed interval, its derivative points strictly outward. For the amplitude coordinate the outward margin after normalization is proportional to $(p-1)e$, where $p=\rho/(\rho-1)$ and $e=d\log\beta/ds$ (\cref{uc8:amp}). Finite-dimensional selection of blowup data was developed for the scalar heat equation in \cite{BricmontKupiainen,MerleZaag}, and extended to a non-scale-invariant scalar reaction in \cite{DuongNguyenZaag}. Ghoul, Nguyen and Zaag constructed blowup profiles for systems with two positive cross-reactions of power or exponential type \cite{GhoulNguyenZaagPower,GhoulNguyenZaagExp}. Here the four parameters in the initial datum range over a cube. If every solution exited, its point of first exit would give a continuous retraction of that cube onto its boundary. Hence some physical initial datum generates a solution satisfying the bounds for every chart time $s$ (\cref{rc9:main}). The relative fuel estimate of \cref{rc9:rel} is needed here to preserve nonnegativity where the reference fuel is small.

The condition $\rho>1/(1-\nu)$ is equivalent to $p<L$. By
\cref{fimiv7:chart}, the loss in $\log K$ is then integrable with
respect to $\log\beta$, and $K$ tends to a positive limit $K_\infty$.
At the origin the temperature differs from the scale
$\Theta=(\beta/(\rho K))^{1/(\rho-1)}$ by $-K_\infty+o(1)$.
To determine the terminal temperature at $X\ne0$ near the origin,
we compare $|X|$ with the layer position $\lambda(s)$ and estimate
the heat released after the layers have passed $X$.

\part{Reference profiles}\label{div:profiles}
\section{The scalar inner profile}
\label{foundationv3:inner}
Let $F(v)=1-(1+v)e^{-v}$ for $v>0$. Since
$F'(v)=ve^{-v}>0$, $F(v)=v^2/2+O(v^3)$ at zero, and $F(v)\to1$
at infinity, the inverse relation
\[
 \eta=-\int_1^{\vartheta(\eta)}F(v)^{-1/2}\,dv
\]
defines a smooth decreasing function from $\mathbb R$ onto
$(0,\infty)$. It satisfies
\[
 \vartheta(0)=1,\quad \vartheta'=-\sqrt{F(\vartheta)},\quad
 \vartheta''=\tfrac12\vartheta e^{-\vartheta}.
\]
Expansion of the integral at its two ends gives finite constants
$c_0\in\mathbb R$ and $C_+>0$ such that
\[
 \vartheta(\eta)=c_0-\eta+O((1+|\eta|)e^\eta)
   \quad(\eta\to-\infty),\qquad
 \vartheta(\eta)=C_+e^{-\eta/\sqrt2}(1+o(1))
   \quad(\eta\to+\infty).
\]
The inequality
$0<\vartheta''\le |\vartheta'|/\sqrt2$ follows from
$e^{2v}-(1+v)e^v-v^2/2\ge0$: its value and first two derivatives
vanish at zero, and its third derivative is
$e^v(8e^v-4-v)>0$ for $v\ge0$.

Writing $q=e^{-\vartheta}/2$, integration of
$q\vartheta=\vartheta''$ gives
\[
 \int_{\mathbb R}q\vartheta\,d\eta=1,\qquad
 \int_{\mathbb R}\eta q\vartheta\,d\eta=c_0.
\]
For the second identity, integrate by parts on $[-R,R]$ and use
the two tails. Both integrals converge absolutely.

\section{The cold scalar problem and its differentiable matching scale}
\label{coldv3:section}

The estimates below concern the reaction-free scalar fuel equation.

\begin{lemma}[First zero and its derivative]\label{coldv3:firstzero}
Let $K_\sigma$ solve
\[
 K_\sigma''-xK_\sigma'+\sigma K_\sigma=0,
 \qquad K_\sigma(0)=1,\quad K_\sigma'(0)=0.
\]
For $0<\sigma\le2$ its first positive zero $b(\sigma)$ exists.
The map $b:(0,2]\to[1,\infty)$ is a smooth decreasing bijection.
Write $\sigma=\sigma(b)$ for its inverse and set
\[
 \begin{gathered}
 m(x)=e^{-x^2/2},\quad K=K_{\sigma(b)},\quad k(b)=-K'(b),\\
 J_b(t)=\int_0^t m(x)K(x)\,dx,\quad
 I_2(b)=\int_0^b m(x)K(x)^2\,dx.
 \end{gathered}
\]
Then $0<K<1$, $K'<0$, and $K''<0$ on $(0,b)$, and
\begin{align}
 \sigma(b)^{-1}&=\int_0^b e^{t^2/2}J_b(t)\,dt,
 &k(b)&=\sigma(b)e^{b^2/2}J_b(b),\label{coldv3:integrals}\\
 \sigma'(b)&=-\frac{m(b)k(b)^2}{I_2(b)},
 &\frac{\sigma'(b)}{\sigma(b)}
       &=-\frac{k(b)J_b(b)}{I_2(b)}.\label{coldv3:shape}
\end{align}
\end{lemma}

\begin{proof}
While $K_\sigma$ is positive, integration of
$(mK_\sigma')'=-\sigma mK_\sigma$ gives
$K_\sigma'(t)=-\sigma e^{t^2/2}J(t)<0$.
If positivity persisted on the whole half-line, then $J(t)\ge J(1)>0$
for $t\ge1$ and integration of this derivative would force a zero.
The first zero is simple, and the differential equation gives strict
concavity before it. Integrating once more gives
\eqref{coldv3:integrals}.

Smooth dependence of the linear initial-value problem on $\sigma$
and the nonzero slope at the zero give local smoothness of $b$.
Let $Z=\partial_\sigma K_\sigma$ and $y=-Z$ at a fixed $\sigma$.
Their initial data are zero, and
\[
 y''-xy'+\sigma y=K,\qquad
 \bigl[m(Ky'-K'y)\bigr]'=mK^2.
\]
Consequently $(y/K)'>0$ on $(0,b)$, so $y>0$ there.
At the zero, the integrated identity gives
$y(b)=I_2(b)/(m(b)k(b))>0$.
Differentiating $K_{\sigma(b)}(b)=0$ proves
\eqref{coldv3:shape}, including strict monotonicity.
Finally $K_2(x)=1-x^2$, while $K_\sigma\to1$ on every bounded
interval as $\sigma\downarrow0$. Thus $b(2)=1$ and
$b(\sigma)\to\infty$, which proves the claimed bijection.
\end{proof}

\begin{lemma}[Differentiable large-zero estimates]\label{coldv3:asymptotics}
As $b\to\infty$,
\begin{align}
 \sigma(b)&=\sqrt{2/\pi}\,b e^{-b^2/2}
                  \bigl(1-b^{-2}+O(b^{-4})\bigr),\label{coldv3:sigma}\\
 k(b)&=b-b^{-1}+O(b^{-3}),\label{coldv3:k}\\
 \frac{\sigma'(b)}{\sigma(b)}&=-b+b^{-1}+O(b^{-3}),
 &\frac{d}{db}\log\frac{k(b)}b&=O(b^{-3}).\label{coldv3:derivative}
\end{align}
The derivative estimates follow directly from the equations and do
not result from differentiating an unspecified asymptotic remainder.
\end{lemma}

\begin{proof}
Put $D(t)=\int_0^t e^{s^2/2}\,ds$ and $J_\infty=\sqrt{\pi/2}$.
For large $b$, convergence $K_{\sigma(b)}\to1$ on $[0,1]$ gives
$J_b(1)\ge c>0$. Equation~\eqref{coldv3:integrals} implies
$\sigma(b)\le C/D(b)\le Cb e^{-b^2/2}$.
The same equation, used before the first zero, gives
\[
 0\le1-K(t)\le J_\infty\sigma(b)D(t),\qquad 0\le t\le b.
\]
Since $m(t)D(t)\le C/(1+t)$, it follows that
\begin{equation}\label{coldv3:masserrors}
 |J_b(b)-J_\infty|+|I_2(b)-J_\infty|
 \le C\sigma(b)\log(2+b)+C b^{-1}e^{-b^2/2}.
\end{equation}
Here $0\le1-K^2\le2(1-K)$ was used for the second integral.
In particular both masses are bounded below by a positive constant.

The error from replacing $J_b(t)$ by $J_b(b)$ in the first
integral in \eqref{coldv3:integrals} has the bound
\[
 0\le H_b:=\int_0^b e^{t^2/2}[J_b(b)-J_b(t)]\,dt
 \le\int_0^b e^{t^2/2}\int_t^\infty e^{-s^2/2}\,ds\,dt
 \le C\log(2+b).
\]
Thus
\begin{equation}\label{coldv3:kexact}
 k(b)=\frac{e^{b^2/2}}{D(b)}
       \left(1-\frac{H_b}{J_b(b)D(b)}\right)^{-1}.
\end{equation}
Integration by parts on $[1,b]$, with its bounded lower-end terms
absorbed in the remainder, gives
\[
 D(b)=e^{b^2/2}
       \bigl(b^{-1}+b^{-3}+3b^{-5}+O(b^{-7})\bigr).
\]
For example, subtract the first three displayed terms from $D$,
differentiate, and bound the remaining integral by
$C e^{b^2/2}b^{-7}$; this proves the remainder without any
differentiation of asymptotic notation.
Equations~\eqref{coldv3:masserrors}--\eqref{coldv3:kexact} now give
\eqref{coldv3:sigma}--\eqref{coldv3:k}.

For derivatives use the function $y=-\partial_\sigma K_\sigma$
from the preceding proof. It is nonnegative on $[0,b]$, and
\[
 (my')'=m(K-\sigma y)\le m.
\]
Its zero initial data imply $y(t)\le J_\infty D(t)$ and hence
\begin{equation}\label{coldv3:parameter-mass}
 0\le\int_0^b m(t)y(t)\,dt\le C\log(2+b).
\end{equation}
The endpoint term in differentiating $J_b(b)$ vanishes since
$K(b)=0$. Therefore
\[
 \frac{d}{db}J_b(b)
    =-\sigma'(b)\int_0^b m(t)y(t)\,dt.
\]
The exact shape formula, \eqref{coldv3:masserrors}, and
\eqref{coldv3:k} yield
\[
 \frac{\sigma'}\sigma=-b+b^{-1}+O(b^{-3}),\qquad
 \left|\frac{(J_b(b))'}{J_b(b)}\right|
       \le C\sigma(b)b\log(2+b).
\]
Finally differentiate the exact identity
$k=\sigma e^{b^2/2}J_b(b)$, rather than its asymptotic expansion.
It gives $k'/k=b+\sigma'/\sigma+(J_b(b))'/J_b(b)
=b^{-1}+O(b^{-3})$. This proves \eqref{coldv3:derivative}.
\end{proof}

\begin{corollary}[The leading matching equation near equal diffusivities]
\label{coldv3:matching}
Fix a bounded constant $c_0$ and let $\nu\in[1/2,1]$.
For $a$ large and $|z-c_0|\le1$ define
\[
 P_*(a)=2a e^{a/2}\int_0^1 e^{-at^2/2}\,dt,
 \quad \xi_z=1+\frac{z-c_0}{P_*(a)},\quad
 b=\xi_z\sqrt{a/\nu},\quad \mu_K=a\sigma(b),
\]
and
\[
 g(b)=k(b)/b,\qquad
 \Lambda(a,z)=\log\beta+\log a-\log P_*(a)
                         +\log\xi_z+\log g(b).
\]
All following constants can be chosen uniformly for $\nu\in[1/2,1]$:
\begin{align}
 \partial_a\Lambda&=-\tfrac12+\tfrac1{2a}
                         +O(a^{-2}+P_*^{-1}),\label{coldv3:Lambda-a}\\
 |\partial_z\Lambda|&\le C/P_*,\label{coldv3:Lambda-z}\\
 \frac{\partial_a\mu_K}{\mu_K}
     &=-\frac1{2\nu}+\frac3{2a}
                         +O(a^{-2}+a/P_*),
 &\frac{|\partial_z\mu_K|}{\mu_K}&\le Ca/P_*.
 \label{coldv3:mu-derivatives}
\end{align}
For all sufficiently large $\beta$, the scalar equation
$\Lambda(a,c_0)=0$ has exactly one sufficiently large solution
$a_c(\beta)$, with
\[
 a_c=2\log\beta+O(\log\log\beta),\qquad
 \beta a_c'=2+O(a_c^{-1}),\qquad
 P_*(a_c)=\beta a_c(1+O(a_c^{-1})).
\]
On $|a-a_c|\le1$, $|z-c_0|\le1$, one has
\[
 \mu_K\le Ca/\beta,\qquad
 \frac{\mu_K}{\nu P_*^2}\le\frac{C}{\beta^3a}.
\]
\end{corollary}

\begin{proof}
Gaussian tail integration gives
$P_*=(2\pi a)^{1/2}e^{a/2}(1+O(e^{-a/2}/\sqrt a))$.
Differentiating its integral definition gives the exact identity
\[
 \frac{P_*'}{P_*}
 =\frac1a+\frac12-
 \frac{\int_0^1 t^2 e^{-at^2/2}\,dt}
      {2\int_0^1 e^{-at^2/2}\,dt}
 =\frac12+\frac1{2a}+P_*^{-1}.
\]
Here integration by parts makes the last error equal to
$e^{-a/2}/(2a\int_0^1e^{-at^2/2}\,dt)$.
Consequently
$\partial_a\xi_z=O(P_*^{-1})$,
$\partial_z\xi_z=P_*^{-1}$,
$\partial_ab=b/(2a)+O(\sqrt a/P_*)$, and
$\partial_zb=\sqrt{a/\nu}/P_*$.
Substitution in Lemma~\ref{coldv3:asymptotics} proves
\eqref{coldv3:Lambda-a}--\eqref{coldv3:mu-derivatives}.

At $z=c_0$, the scalar equation has
$\Lambda=\log\beta-a/2+(\log a)/2+O(1)$.
It changes sign between $a=\log\beta$ and $a=3\log\beta$;
\eqref{coldv3:Lambda-a} proves uniqueness in the large-$a$ range.
The implicit-function theorem and
$\partial_\beta\Lambda=1/\beta$ give
$\beta a_c'=-1/\partial_a\Lambda=2+O(a_c^{-1})$.
The scale identity is the defining equation with $g=1+O(a^{-1})$.
Finally $b^2=a/\nu+O(a/P_*)$ and
\eqref{coldv3:sigma} give
$\mu_K\le C a^{3/2}e^{-a/(2\nu)}
\le C a^{3/2}e^{-a/2}\le Ca/\beta$ on the stated box.
Using $P_*\asymp\beta a$ proves the final estimate.
\end{proof}

\subsection{Polynomial fuel branches at infinity}

\begin{lemma}[A comparison for the polynomial fuel branch]
\label{htail:comparison}
Fix $a,\nu>0$ and $0<\mu<a$, and put $p=\mu/a\in(0,1)$.
Let $R>0$, let $E\ge0$ be continuous on $[R,\infty)$ and of at
most polynomial growth, and let $f>0$ be a $C^2$ solution of
\[
 \nu f''-axf'+(\mu-E)f=0
\]
which is of at most polynomial growth. Then
\begin{equation}\label{htail:monotonicity}
 \left(\frac{f(x)}{x^p}\right)'<0,
 \qquad
 0<f(x)\le f(R)\left(\frac{x}{R}\right)^p
 \quad(x\ge R).
\end{equation}

\end{lemma}

\begin{proof}
Set $z=x^{-p}f$, $b=a/\nu$, and
\[
 K(x)=x^{2p}e^{-bx^2/2},\qquad
 Q(x)=\frac{E(x)}\nu+\frac{p(1-p)}{x^2}>0.
\]
Direct substitution gives
\begin{equation}\label{htail:flux}
 (Kz')'=KQz.
\end{equation}
The right side is integrable at infinity, since $Q$ and $z$ have
polynomial growth. Thus $Kz'$ has a finite limit $\ell$.
If $\ell\ne0$, then for all sufficiently large $x$, $z'$ has fixed
sign and $|z'(x)|\ge |\ell|/(2K(x))$. Integration over $[x-1/x,x]$
then gives
\[
 |z(x)-z(x-1/x)|\ge c e^{bx^2/2}x^{-2p-1}
\]
with a fixed $c>0$, contradicting polynomial growth of $z$.
Consequently $\ell=0$, and integration of \eqref{htail:flux} yields
\[
 z'(x)=-K(x)^{-1}\int_x^\infty K(t)Q(t)z(t)\,dt<0.
\]
This proves \eqref{htail:monotonicity}.
\end{proof}

\begin{lemma}[Asymptotics of a polynomial hot branch]
\label{htail:asymptotics}
Fix $a,\nu>0$, $0<p=\mu/a<1$, and $L>0$. Suppose that
$f>0,w\in C^2([R,\infty))$ solve
\[
 \nu f''-axf'+(\mu-e^w)f=0,
 \qquad w''-axw'+Le^wf-2a=0.
\]
Assume that $f$ and $w$ have at most polynomial growth in absolute
value and that $e^w=O(x^{-2})$. Then there are constants $A,B>0$
such that, as $x\to\infty$,
\begin{align}
 f(x)&=Ax^p\left(1+
       \frac{B-\nu p(p-1)}{2a}\,x^{-2}+o(x^{-2})\right),
       \label{htail:f-asymptotics}\\
 w(x)&=\log B-2\log x
       -\frac{LAB}{a(2-p)}x^{p-2}+o(x^{p-2}),
       \label{htail:w-asymptotics}\\
 e^{w(x)}f(x)&=ABx^{p-2}(1+o(1)).
       \label{htail:burning-asymptotics}
\end{align}
In particular, the polynomial fuel branch is eventually increasing
and unbounded; its quotient by $x^p$ is decreasing.
\end{lemma}

\begin{proof}
We first record the elementary Gaussian-tail estimate: for fixed
$b>0$ and real $q$,
\begin{equation}\label{htail:Gaussian-tail}
 \int_x^\infty t^q e^{-bt^2/2}\,dt
 =b^{-1}x^{q-1}e^{-bx^2/2}(1+O(x^{-2})).
\end{equation}
Integration by parts proves this statement, with the remainder
bounded by one further Gaussian tail. It also follows that replacing
$t^q$ by $t^q(1+o(1))$ replaces $O(x^{-2})$ by $o(1)$.

With $E=e^w$, let $z=x^{-p}f$ and take $K,Q$ as in
Lemma~\ref{htail:comparison}. Since $z$ decreases and $Q=O(x^{-2})$,
the flux formula and \eqref{htail:Gaussian-tail} give
\[
 0<-\frac{z'(x)}{z(x)}
 \le K(x)^{-1}\int_x^\infty K(t)Q(t)\,dt\le Cx^{-3}.
\]
Thus $\log z$ has a finite limit and $z=A(1+O(x^{-2}))$ for some $A>0$.

Let $m=e^{-ax^2/2}$ and $r=LEf=O(x^{p-2})$.
The temperature equation is $(mw')'=m(2a-r)$.
The right side is integrable, so $mw'$ has a limit. As in the first
lemma, a nonzero limit contradicts polynomial growth of $w$.
Therefore
\[
 w'(x)=-e^{ax^2/2}\int_x^\infty e^{-at^2/2}(2a-r(t))\,dt
       =-\frac2x+O(x^{-3})+O(x^{p-3}).
\]
It follows that $w+2\log x$ has a finite real limit $\log B$,
$B>0$, and $E=Bx^{-2}(1+O(x^{p-2}))$.
Consequently $r=LABx^{p-2}(1+o(1))$, and
\eqref{htail:Gaussian-tail} gives
\[
 w'(x)+\frac2x=\frac{LAB}{a}x^{p-3}(1+o(1))+O(x^{-3}).
\]
Integration from infinity proves \eqref{htail:w-asymptotics}.

Now $Qz=A(B/\nu-p(p-1))x^{-2}+o(x^{-2})$. Applying
\eqref{htail:Gaussian-tail} once more in the flux formula yields
\[
 z'(x)=-\frac{A[B-\nu p(p-1)]}{a}x^{-3}+o(x^{-3}).
\]
Integration gives \eqref{htail:f-asymptotics}.
It also gives $f'=Ap x^{p-1}(1+o(1))>0$ for large $x$.
\end{proof}

\section{The cold-region boundary problem}
\label{coldregv3:section}

We normalize the temperature diffusivity to one. In this section a
prime denotes differentiation in the physical coordinate \(\xi\);
inner derivatives are always written explicitly with a factor \(P^{-1}\).
The fuel normalization is \(f=\beta\nu U\).
All constants below are uniform for \(\nu\in[1/2,1]\).

Fix a bounded constant \(c_0\), take \(\beta\) sufficiently large, and
put \(Z=6\log\beta\). When taking parameter derivatives we hold this
cut \(Z\) fixed locally. Define
\[
 P=P_*(a)=2ae^{a/2}\int_0^1e^{-at^2/2}\,dt,\qquad
 \ell=1-\frac{Z+c_0}{P},\qquad
 \zeta=1+\frac{z-c_0}{P},\qquad h=z+Z .
\]
Thus \(\zeta-\ell=h/P\).
Assume \(|a-a_c(\beta)|\leq1\), \(|z-c_0|\leq1\), where \(a_c\)
is the scalar matching parameter of Corollary~\ref{coldv3:matching}.
Let
\[
 b=\zeta\sqrt{a/\nu},\quad
 \mu=a\sigma(b),\quad
 U_K(\xi)=K_{\sigma(b)}(\xi\sqrt{a/\nu}),\quad
 k_\xi=-U_K'(\zeta),\quad
 \lambda_K=\frac{\beta\nu k_\xi}{P}.
\]
The scalar results imply
\begin{equation}\label{coldregv3:inputs}
 P\asymp\beta a,\qquad a\asymp\log\beta,\qquad
 \mu\leq Ca/\beta,\qquad
 \delta_\mu:=\frac{\mu}{\nu P^2}\leq\frac{C}{\beta^3a},
 \qquad |\partial_a\mu|+|\partial_z\mu|\leq C\mu .
\end{equation}

For an edge temperature \(\theta\), set
\[
 q=\frac{e^\theta}{\nu P^2},\qquad 0<q\leq C_0\beta^{-6},
 \qquad
 W'(\xi;a)=2ae^{a\xi^2/2}\int_0^\xi e^{-at^2/2}\,dt ,
\]
and choose any primitive \(W\). Define
\[
 w_\theta(\xi)=\theta-W(\ell;a)+W(\xi;a),\qquad
 d(\xi)=\theta-w_\theta(\xi)\geq0.
\]
The additive normalization of \(W\) cancels in these formulas.

\begin{theorem}[Cold-region construction with first derivatives]
\label{coldregv3:theorem}
For every sufficiently large \(\beta\), the boundary problem
\begin{equation}\label{coldregv3:bvp}
 \begin{gathered}
 \nu U''-a\xi U'+(\mu-e^w)U=0,\qquad
 w''-a\xi w'+\beta e^wU-2a=0,\qquad 0\leq\xi\leq\ell,\\
 U(0)=1,\qquad U'(0)=w'(0)=0,\qquad w(\ell)=\theta
 \end{gathered}
\end{equation}
has exactly one solution in the class
\(w=w_\theta+\varphi\), \(0\leq\varphi\leq1\).
It is smooth in \(\xi\), \(U>0\), and, with
\[
 \rho_K=-U_K'/U_K,\qquad \rho=-U'/U,\qquad
 \psi=\rho_K-\rho,\qquad \chi=\log(U/U_K),
\]
one has
\begin{align}
 0\leq\chi\leq Cq,\qquad
 0\leq\psi(\xi)&\leq CP^2q
    \left[P^{-1}e^{-P(\ell-\xi)/8}+P^{-2}\right],
       \label{coldregv3:fuel}\\
 0\leq\varphi\leq C\beta q,\qquad
 w'&=W'-I,\qquad
 I(\xi):=e^{a\xi^2/2}\int_0^\xi e^{-at^2/2}\beta e^{w(t)}U(t)\,dt,
       \label{coldregv3:temperature}\\
 0\leq I(\xi)&\leq C\beta P^2q
    \left[P^{-1}e^{-P(\ell-\xi)/8}+P^{-2}\right].
       \label{coldregv3:I}
\end{align}

Pull functions back by \(\xi=\ell x\), \(0\leq x\leq1\).
They depend continuously differentiably on \(a,z,\theta,\beta\),
with \(Z\) held fixed for these derivatives. Write
\(D_\beta=\beta\partial_\beta\) at fixed \(a,z,\theta,Z\).
For \(p=a,z,\theta,D_\beta\), put
\[
 H_a=H_z=aZ,\qquad H_\theta=H_{D_\beta}=1 .
\]
Then the pulled-back corrections satisfy
\begin{equation}\label{coldregv3:correction-derivatives}
 \|\partial_p\chi\|_\infty\leq C H_pq,\qquad
 \|\partial_p\varphi\|_\infty\leq C H_p\beta q,\qquad
 |\partial_p\psi(\ell)|\leq C H_p Pq,\qquad
 \left|\partial_p\frac{I(\ell)}P\right|\leq C H_p\beta q .
\end{equation}
Here and below \(\partial_{D_\beta}\) means \(D_\beta\).

Define the exact edge errors by
\begin{equation}\label{coldregv3:edge-errors}
 f(\ell)=\lambda_Kh e^{e_1},\qquad
 -\frac{f'(\ell)}{Pf(\ell)}=\frac{1+e_2}{h},\qquad
 \frac{w'(\ell)}P=1+e_3 .
\end{equation}
They obey
\begin{align}
 |e_i|+|\partial_ae_i|+|\partial_ze_i|
    &\leq C\frac{aZ}{P},\label{coldregv3:edge-az}\\
 |\partial_\theta e_i|+|D_\beta e_i|
    &\leq C\beta q .\label{coldregv3:edge-other}
\end{align}
Finally, for the cold contribution to the localized reaction centroid,
\[
 G_{\rm cold}=\beta\int_0^\ell(\xi-1)e^{w(\xi)}U(\xi)\,d\xi ,
\]
one has
\begin{equation}\label{coldregv3:centroid}
 |G_{\rm cold}|\leq C\beta Pq,\qquad
 |\partial_pG_{\rm cold}|\leq C H_p\beta Pq
     \leq C\beta^{-3}.
\end{equation}
\end{theorem}

\begin{proof}
We supply the scalar estimates, the contraction, and its differentiated
bounds separately.

\emph{1. Kummer bounds, including parameter cancellation.}
By Lemmas~\ref{coldv3:firstzero}--\ref{coldv3:asymptotics},
\(U_K\) is positive, decreasing, and concave on \([0,\zeta)\), and
\(k_\xi\asymp a\). Integrating its equation over the short interval
\([\ell,\zeta]\), or using the scaled equation in Step~5 below, gives
\begin{equation}\label{coldregv3:Kedge}
 U_K(\ell)=\frac{k_\xi h}{P}
                 \left(1+O(aZ/P)\right),\qquad
 \rho_K(\ell)=\frac P h\left(1+O(aZ/P)\right).
\end{equation}
In particular \(U_K(\ell)\geq c/P\) and
\(\rho_K(\xi)\leq CP/Z\) for \(0\leq\xi\leq\ell\).
The last assertion follows also directly from
\(\rho_K'=\rho_K^2+(a\xi/\nu)\rho_K+\mu/\nu>0\).

We will need the following bounds at a fixed physical \(\xi\):
\begin{equation}\label{coldregv3:Kparameter}
 |\partial_a\log U_K(\xi)|+|\partial_z\log U_K(\xi)|
       \leq Ca,\qquad 0\leq\xi\leq\ell .
\end{equation}
Here is a proof which keeps the cancellation at the zero.
Write \(K=K_{\sigma(b)}\), \(k=-K'(b)\), and
\(y=-\partial_\sigma K_\sigma|_{\sigma=\sigma(b)}\).
The scalar Wronskian identity gives
\[
 y(b)=\frac{I_2(b)}{e^{-b^2/2}k},\qquad
 \partial_bK(x)=k\,\frac{y(x)}{y(b)} .
\]
Moreover \(0\leq y(x)\leq C D(x)\), where
\(D(x)=\int_0^x e^{t^2/2}\,dt\), and
\((e^{-x^2/2}y')'=e^{-x^2/2}(K-\sigma y)\).
For large \(b\), this implies
\[
 0\leq y'(x)\leq C e^{x^2/2}\quad(0\leq x\leq b).
\]
Indeed for \(x\leq1\), local convergence to the \(\sigma=0\)
equation makes the integrand \(K-\sigma y\) positive. For
\(x\geq1\), its integrated negative contribution is at most
\(C\sigma\log(2+b)\), whereas
\(\int_0^1e^{-t^2/2}K(t)\,dt\geq c\).
Thus \(y(x)\leq y(b)\), and
\(y'(x)/y(b)\leq Cb e^{-(b^2-x^2)/2}\).

Let \(x=\xi\sqrt{a/\nu}\) and
\[
 N(x)=xK'(x)+bk\,\frac{y(x)}{y(b)} .
\]
One has \(N(b)=0\), \(|K'|\leq Cb\),
\(|K''|\leq Cb^2\), and \(|N'|\leq Cb^3\).
Concavity gives \(K(x)\geq(b-x)/b\), hence
\[
 |N(x)|/K(x)\leq Cb^4 .
\]
At fixed \(\xi\),
\[
 \partial_a\log U_K
   =\frac{N(x)}{2aK(x)}
     +\sqrt{a/\nu}\,\partial_a\zeta\,
                    \frac{k\,y(x)}{y(b)K(x)} .
\]
Since \(|\partial_a\zeta|\leq C/P\) and
\(\zeta-\xi\geq h/P\), the second term is at most \(Ca/h\);
the first is at most \(Cb^4/a\leq Ca\).
Likewise
\[
 |\partial_z\log U_K|
 \leq \frac{\sqrt{a/\nu}}P\,\frac{k}{K(x)}
 \leq Ca/h .
\]
This proves \eqref{coldregv3:Kparameter}. After the pullback
\(\xi=\ell x\), the additional derivative is
\(-\rho_K(\ell x)\ell' x\); it is bounded because
\(|\ell'|\leq CZ/P\). Thus \eqref{coldregv3:Kparameter}
also holds for the pulled-back function.

\emph{2. Localization of every kernel used below.}
Put \(L_0=128\log P\) and \(\ell_m=\ell-L_0/P\).
For large \(\beta\), uniformly on \([\ell_m,\ell]\),
\[
 W'(\xi)/P=
 e^{-a(1-\xi^2)/2}
 \frac{\int_0^\xi e^{-at^2/2}\,dt}
      {\int_0^1e^{-at^2/2}\,dt}\geq\tfrac14 .
\]
This follows from \(a(Z+L_0)/P=o(1)\), and the ratio of integrals
tending uniformly to one. Consequently
\begin{equation}\label{coldregv3:depth-localization}
 d(t)\geq P(\ell-t)/4\quad(\ell_m\leq t\leq\ell),\qquad
 d(t)\geq L_0/4\quad(0\leq t\leq\ell_m).
\end{equation}
Concavity of \(U_K\) gives, for \(t\leq\xi\leq\ell\),
\[
 \frac{U_K(t)}{U_K(\xi)}
 \leq1+\rho_K(\xi)(\xi-t)
 \leq e^{CP(\xi-t)/Z}.
\]
Also \(U_K(t)/U_K(\xi)\leq CP\), and
\(e^{a(\xi^2-t^2)/(2\nu)}\leq CP^2\), uniformly in \(\nu\).

These facts imply the following explicit estimate, for \(j=0,2\)
and \(d_*\in[\nu,1]\):
\begin{equation}\label{coldregv3:local-kernel}
 \int_0^\xi
 \left(\frac{U_K(t)}{U_K(\xi)}\right)^j
 e^{a(\xi^2-t^2)/(2d_*)}e^{-d(t)/2}\,dt
 \leq C\left[P^{-1}e^{-P(\ell-\xi)/8}+P^{-2}\right]
 =:C B(\xi).
\end{equation}
To verify it, split at \(\ell_m\). On the near interval the
growth from the two kernel factors is at most
\(e^{P(\xi-t)/16}\), since \(CP/Z+2a\leq P/16\) eventually.
The integrand there is therefore at most
\[
 e^{-P(\ell-\xi)/8}e^{-P(\xi-t)/16},
\]
whose integral is at most \(16P^{-1}e^{-P(\ell-\xi)/8}\).
On the far interval its kernel prefactor is at most \(CP^4\),
whereas \(e^{-d(t)/2}\leq e^{-L_0/8}=P^{-16}\).
That contribution is at most \(CP^{-12}\), which is smaller than
the displayed \(P^{-2}\). The same proof includes \(\xi<\ell_m\).
We shall use
\begin{equation}\label{coldregv3:kernel-integrals}
 \int_0^\ell B(\xi)\,d\xi\leq C/P^2,\qquad
 \int_0^\ell e^{-d(t)/2}\,dt\leq C/P .
\end{equation}
The generous far cutoff permits the factor \(d(t)\) generated by
parameter differentiation: \((1+d)e^{-d}\leq C e^{-d/2}\).

\emph{3. The fuel IVP and the temperature contraction.}
For a continuous trial function \(\varphi\) with
\(\|\varphi\|_\infty<2\), set \(w=w_\theta+\varphi\) and solve
the linear fuel initial-value problem in \eqref{coldregv3:bvp}.
While \(U>0\), subtraction of its logarithmic derivative equation
from that of \(U_K\) gives
\[
 \psi'=(\rho_K+\rho+a\xi/\nu)\psi+e^w/\nu,\qquad \psi(0)=0.
\]
Thus \(\psi\geq0\), \(U=U_K e^\chi\), and \(\chi'=\psi\geq0\).
A first zero of \(U\) is impossible, since \(U\geq U_K>0\).
The exact integral identity is
\begin{equation}\label{coldregv3:psi-exact}
 \psi(\xi)=\frac1\nu\int_0^\xi
 \left(\frac{U_K(t)}{U_K(\xi)}\right)^2
 e^{a(\xi^2-t^2)/(2\nu)}
 e^{-\chi(\xi)+\chi(t)} e^{w(t)}\,dt .
\end{equation}
Since \(\chi\) is nondecreasing, the extra exponential is at most
one. Equations~\eqref{coldregv3:local-kernel}--\eqref{coldregv3:kernel-integrals}
give
\[
 0\leq\psi(\xi)\leq C e^\theta B(\xi),\qquad
 0\leq\chi(\xi)\leq C e^\theta/P^2\leq Cq,\qquad U\leq2 .
\]

Define
\[
 (T\varphi)(\xi)=
 \beta\int_\xi^\ell e^{as^2/2}
        \int_0^s e^{-at^2/2}e^{w_\theta(t)+\varphi(t)}U(t)\,dt\,ds .
\]
The \(j=0\) kernel estimate proves
\(0\leq T\varphi\leq C\beta q\).
For two trials, the difference of their logarithmic derivatives
satisfies a scalar linear equation with coefficient
\(\rho_1+\rho_2+a\xi/\nu\). Each \(\rho_i\leq\rho_K\);
the same kernel estimate and
\[
 |e^{w_1}-e^{w_2}|
       \leq C e^\theta e^{-d}\|\varphi_1-\varphi_2\|_\infty
\]
therefore yield
\[
 \|\chi_1-\chi_2\|_\infty
       \leq Cq\|\varphi_1-\varphi_2\|_\infty,\qquad
 \|T\varphi_1-T\varphi_2\|_\infty
       \leq C\beta q\|\varphi_1-\varphi_2\|_\infty .
\]
Pull back to \(C([0,1])\) by \(\xi=\ell x\).
For large \(\beta\), \(T\) maps the closed set \(0\leq\varphi\leq1\)
into itself and has contraction constant at most \(1/2\).
Its unique fixed point gives \eqref{coldregv3:bvp}, because
\((T\varphi)'=-I\), \((T\varphi)(\ell)=0\), and \(I(0)=0\).
Conversely every solution in the stated class is this fixed point.
The integral equations first give \(C^2\) regularity and then smoothness
by repeated differentiation of the equations.
This also proves \eqref{coldregv3:fuel}--\eqref{coldregv3:I}.

\emph{4. Differentiability and uniform differentiated estimates.}
The integral definition gives
\(P'/P=O(1)\) and \(|\ell'|\leq CZ/P\).
At a fixed physical point,
\[
 |\partial_a w_\theta(\xi)|\leq C(Z+d(\xi)).
\]
Indeed
\(0\leq\partial_aW'(\xi)\leq C W'(\xi)\) on this interval,
and the moving endpoint contributes at most
\(W'(\ell)|\ell'|\leq CZ\). The pullback adds
\(W'(\ell x)|\ell'|x\), with the same bound.
The other explicit derivatives are
\(\partial_\theta w_\theta=1\),
\(\partial_z w_\theta=D_\beta w_\theta=0\).

For each fixed parameter, positivity of the fuel solution and smooth
dependence of a linear IVP on its coefficients show that
\(\varphi\mapsto U\), \(\varphi\mapsto\chi\), and \(T\) are
continuously Fr\'echet differentiable on the open ball
\(\|\varphi\|_\infty<2\). The same holds for the finite-dimensional
parameters after pullback. This assertion can also be obtained by
differentiating \eqref{coldregv3:psi-exact}; all integrals are over a
fixed compact interval, and \(U,U_K\) have positive minima for each
fixed parameter. The preceding Lipschitz estimate gives
\(\|D_\varphi T\|\leq C\beta q<1/2\).
The implicit function theorem applied to
\(\varphi-T(\varphi)=0\) therefore proves \(C^1\) dependence of the
fixed point. We now bound those derivatives uniformly.

Differentiate \eqref{coldregv3:psi-exact} after pullback.
The logarithmic derivative of the Kummer ratio is bounded by \(Ca\)
by \eqref{coldregv3:Kparameter}. The logarithmic derivatives of
the Gaussian factor, the Jacobian \(\ell\) and \(P\) are bounded by
\(CH_p\). The remaining factors have logarithmic derivatives bounded by
\[
 C(H_p+d(t))+
 \|\partial_p\varphi\|_\infty+2\|\partial_p\chi\|_\infty .
\]
For \(p=\theta,D_\beta\), the Kummer and geometric factors are
independent of \(p\); thus the same assertion holds with \(H_p=1\).
The term \(d(t)\) is absorbed by replacing \(e^{-d(t)}\) by
\(Ce^{-d(t)/2}\). Formula~\eqref{coldregv3:local-kernel} now proves,
including the pullback Jacobian and endpoint terms,
\[
 |\partial_p\psi(\ell x)|
 \leq C e^\theta B(\ell x)
       (H_p+\|\partial_p\varphi\|_\infty+\|\partial_p\chi\|_\infty).
\]
Differentiating
\(\chi(\ell x)=\ell\int_0^x\psi(\ell t)\,dt\), and using
\eqref{coldregv3:kernel-integrals}, gives
\[
 \|\partial_p\chi\|_\infty
 \leq Cq(H_p+\|\partial_p\varphi\|_\infty+\|\partial_p\chi\|_\infty).
\]
Similarly, differentiate the pulled-back double-integral formula for
\(T\varphi\). The derivative of \(U=U_K e^\chi\) is controlled by
\eqref{coldregv3:Kparameter}; the explicit derivative of its prefactor
\(\beta\) is included when \(p=D_\beta\). The \(j=0\) version of
\eqref{coldregv3:local-kernel} gives
\[
 \|\partial_p\varphi\|_\infty
 \leq C\beta q(H_p+\|\partial_p\varphi\|_\infty
                         +\|\partial_p\chi\|_\infty).
\]
Because \(\beta q=o(1)\), these two inequalities imply
\(\|\partial_p\varphi\|_\infty\leq CH_p\beta q\) and then
\(\|\partial_p\chi\|_\infty\leq CH_pq\).
At \(x=1\), \(B(\ell)\leq C/P\), proving the bound for
\(\partial_p\psi(\ell)\).
Differentiating the single integral for \(I(\ell)/P\) in exactly
the same fixed coordinates proves its bound in
\eqref{coldregv3:correction-derivatives}.

\emph{5. The edge expansion, without differentiating remainders.}
Define
\[
 y(t)=\frac P{k_\xi}U_K(\zeta-t/P),\qquad
 \kappa_1=\frac{a\zeta}{\nu P},\qquad
 \kappa_2=\frac a{\nu P^2}.
\]
Then, exactly,
\[
 y''=-(\kappa_1-\kappa_2t)y'-\delta_\mu y,\qquad
 y(0)=0,\quad y'(0)=1 .
\]
On \(0\leq t\leq h\asymp Z\), the coefficient integral is
\(O(aZ/P)\). The integral equation for \((y,y')\), or Gronwall's
inequality applied to \(y(t)=\int_0^t y'\), gives
\[
 |y'(t)-1|+|y(t)/t-1|
       \leq C(\kappa_1t+\kappa_2t^2+\delta_\mu t^2).
\]
The quotient at zero is interpreted by continuity.
Differentiating this exact linear IVP in its three coefficients gives
zero initial data with respective forcings \(-y'\), \(ty'\), and
\(-y\). Applying the same integral estimate gives
\[
 |\partial_{\kappa_1}y|\leq Ct^2,\quad
 |\partial_{\kappa_1}y'|\leq Ct,\qquad
 |\partial_{\kappa_2}y|+|\partial_{\delta_\mu}y|\leq Ct^3,\quad
 |\partial_{\kappa_2}y'|+|\partial_{\delta_\mu}y'|\leq Ct^2 .
\]
Moreover \(|ty'-y|\leq C(\kappa_1t^2+\kappa_2t^3+\delta_\mu t^3)\).
The inputs \eqref{coldregv3:inputs} give
\[
 |\partial_a\kappa_1|\leq Ca/P,\quad
 |\partial_z\kappa_1|+|\nabla_{a,z}\kappa_2|\leq Ca/P^2,\quad
 |\nabla_{a,z}\delta_\mu|\leq C\delta_\mu .
\]
Since \(h_z=1\), \(h_a=0\), the preceding estimates prove that
\[
 e_1^0=\log[y(h)/h],\qquad e_2^0=hy'(h)/y(h)-1
\]
and their \(a,z\) derivatives have size at most \(CaZ/P\).
They are independent of \(\theta,\beta\) when \(a,z,Z\) are fixed.

For \(e_3^0=W'(\ell)/P-1\), use the exact formula
\(W'(\xi)=2a\xi J(a\xi^2)\), where
\[
 J(c)=\int_0^1e^{c(1-t^2)/2}\,dt .
\]
The logarithmic derivative \(J'/J\) is a mean of a number in
\([0,1/2]\), and its derivative is the corresponding variance,
bounded by \(1/4\). Hence
\[
 |e_3^0|+|\partial_ae_3^0|\leq CaZ/P,\qquad
 \partial_ze_3^0=\partial_\theta e_3^0=D_\beta e_3^0=0 .
\]

The actual edge errors are exactly
\[
 e_1=e_1^0+\chi(\ell),\qquad
 e_2=e_2^0-\frac{h\psi(\ell)}P,\qquad
 e_3=e_3^0-\frac{I(\ell)}P .
\]
The reaction corrections and their \(a,z\) derivatives are bounded by
\(C aZ^2q+C aZ\beta q\); their \(\theta,D_\beta\) derivatives
are bounded by \(CZq+C\beta q\).
Since \(q\leq C_0\beta^{-6}\), \(P\asymp\beta a\), and
\(Z\asymp a\), these bounds imply
\eqref{coldregv3:edge-az}--\eqref{coldregv3:edge-other}.

\emph{6. The localized centroid.}
Since \(|\xi-1|\leq2\), \(U\leq2\), and
\(\int_0^\ell e^{-d}\leq C/P\), one has
\(|G_{\rm cold}|\leq C\beta e^\theta/P\leq C\beta Pq\).
After pullback the integral has a fixed domain. Differentiation of
its prefactor, its factor \(\ell x-1\), and \(e^wU\) is controlled by
the bounds in Step~4. Absorbing \(d e^{-d}\) by \(Ce^{-d/2}\)
again proves
\(|\partial_pG_{\rm cold}|\leq CH_p\beta Pq\).
Its maximum is \(CaZ\beta Pq=O(\beta^{-4}a^2Z)\), hence is at most
\(C\beta^{-3}\) for large \(\beta\). This finishes the proof.
\end{proof}

\begin{remark}[Differentiation at a fixed cut]
\label{coldregv3:scope}
The parameter derivatives in the cold edge estimates hold with \(Z\) fixed. Lemma~\ref{cutv3:overlap} identifies the solutions for overlapping choices of the cut after the matching equations have been solved.
\end{remark}

\section{Construction and differentiable edge data on the hot half-line}
\label{hotv3:section}

Throughout this section $\nu\in[1/2,1]$, $L=\nu^{-1}$, and all
constants are uniform in $\nu$. Fix a large $\beta$ and put
$Z=6\log\beta$. Let $a\asymp\log\beta$, let
\[
 P=P_*(a)=2ae^{a/2}\int_0^1e^{-at^2/2}\,dt\asymp\beta a,
 \qquad R=1+\frac{Z-c_0}{P},
\]
where $c_0$ is fixed. The parameter $a$ ranges over a fixed bounded
interval on which these comparisons hold. Let
\[
 0<\mu\le C_0a/\beta,\qquad
 |\lambda-1|\le1/10,\qquad |s|\le1,
\]
and define
\[
 A=\vartheta(\lambda(Z-s)),\quad
 q_+=\tfrac12\lambda^2e^{-A},\quad
 w_+=\log(\nu P^2q_+),\quad b_*:=\frac{P^2A}{a}.
\]
Here $\vartheta$ is the decreasing inner profile, with
$\vartheta(t)\le C e^{-t/\sqrt2}$ and
$|\vartheta'(t)|\le C\vartheta(t)$ for $t\ge0$.
In particular
\begin{equation}\label{hotv3:smallness}
 A\le C\beta^{-3.8},\qquad
 b_*\le Ca\beta^{-1.8}=o(\beta^{-1.7}),\qquad Zb_*=o(1).
\end{equation}
Parameter derivatives below keep $\beta,Z,\nu$ fixed.

Put $m=e^{-ax^2/2}$ and introduce the reaction-free temperature
derivative and its boundary-normalized primitive:
\[
 v_a(x)=-2a\,m(x)^{-1}\int_x^\infty m(t)\,dt,
 \qquad W(x)=w_++\int_R^xv_a(t)\,dt.
\]

\begin{lemma}[The hot half-line and its first parameter derivatives]
\label{hotv3:construction}
For sufficiently large $\beta$, uniformly in the parameters above,
there is a solution on $[R,\infty)$ of
\begin{equation}\label{hotv3:equations}
 \nu f''-axf'+(\mu-e^w)f=0,
 \qquad w''-axw'+Le^wf-2a=0,
 \qquad f(R)=A,\quad w(R)=w_+.
\end{equation}
It is unique in the following class. Write $w=W+\omega$, set
\[
 V=(e^w-\mu)/\nu,\quad
 Q=\frac{a^2x^2}{4\nu^2}+V,\quad
 k_r=2\sqrt Q,\quad
 \rho_r=-\frac{ax}{2\nu}+\sqrt Q,
\]
and require
\[
 \omega(R)=0,\quad \sup_{x\ge R}x^2|\omega'(x)|\le\beta^{-1.7},
 \qquad -f'/f=\rho_r+\sigma,\quad
 \sup_{x\ge R}x|\sigma(x)|\le M,
\]
where $M$ is a sufficiently large fixed constant chosen in the proof.
The solution has the following properties, for fixed $c,C>0$:
\begin{align}
 &0\le\omega'(x)\le Cb_*x^{-3+\mu/a},
 \qquad cP^2x^{-2}\le e^{w(x)}\le CP^2x^{-2},
 \label{hotv3:temperature}\\
 &0<f(x)\le A e^{-cP(x-R)}\quad(R\le x\le2),
 \qquad f(x)\le A e^{-cP}(x/2)^{\mu/a}\quad(x\ge2).
 \label{hotv3:fuel}
\end{align}
Both functions have at most polynomial growth in absolute value;
in particular, they satisfy the no-Gaussian-growth conditions.

Use the fixed coordinate $y=x-R\in[0,\infty)$ for parameter
differentiation, and let $\partial_j$ denote any of
$\partial_a,\partial_\mu,\partial_\lambda,\partial_s$ in this
coordinate. The solution is $C^1$ in these parameters and
\begin{equation}\label{hotv3:derivativebounds}
 \|\partial_j\omega\|_*\le CZb_*,\qquad
 |\partial_j\sigma(x)|\le C/x,
 \qquad \|\omega\|_*:=\sup_{x\ge R}x^2|\omega'(x)|.
\end{equation}
The norm is understood on the fixed $y$ interval; replacing $x^2$
by $(1+y)^2$ gives a parameter-independent, uniformly equivalent norm.

Define the edge quantities
\[
 u_+=-\frac{f'(R)}{P f(R)},\qquad p_+=\frac{w'(R)}P,
 \qquad \varepsilon_+=\frac{aR}{2\nu P},\qquad
 \delta_\mu=\frac{\mu}{\nu P^2}.
\]
Then
\begin{equation}\label{hotv3:edgeexact}
 u_+=\sqrt{\varepsilon_+^2+q_+-\delta_\mu}
           -\varepsilon_++\frac{\sigma(R)}P,
\end{equation}
and
\begin{align}
 &|u_+-\sqrt{q_+}+\varepsilon_+|
   +|\partial_j(u_+-\sqrt{q_+}+\varepsilon_+)|\le C/P,
 \label{hotv3:edgefuel}\\
 &-C/P\le p_+<0,
 \qquad |\partial_jp_+|\le C/P.
 \label{hotv3:edgetemperature}
\end{align}
Finally, for the hot contribution to the centroid,
\begin{equation}\label{hotv3:centroid}
 H_+=L\int_R^2(x-1)e^wf\,dx,
 \qquad |\partial_jH_+|\le CZPA.
\end{equation}
\end{lemma}

\begin{proof}
All estimates below hold on slightly larger open parameter sets
and on a slightly larger open ball for $\omega$; thus boundary
points of the displayed parameter box cause no differentiability
issue.

\emph{1. Temperature inputs and Gaussian kernels.}
For $x\ge R$, with $R\in[1,11/10]$, integration by parts gives
\begin{equation}\label{hotv3:Mills}
 -\frac2x\le v_a(x)\le-\frac2x+\frac{2}{ax^3}.
\end{equation}
Take $\omega(R)=0$ with
$\|\omega\|_*<2\beta^{-1.7}$. Integration shows
$|\omega|\le C\beta^{-1.7}$ and therefore, for $E=e^{W+\omega}$,
\begin{equation}\label{hotv3:Einput}
 cP^2x^{-2}\le E(x)\le CP^2x^{-2},
 \qquad |w'(x)|\le C/x.
\end{equation}
The free part is decreasing, and the allowed correction is small
enough that $w'<0$. We repeatedly use
\begin{equation}\label{hotv3:kernelinequality}
 \int_x^\infty e^{-\int_x^t k}\,g(t)\,dt
 \le\sup_{t\ge x}\frac{g(t)}{k(t)}
 \quad(g\ge0),
\end{equation}
when $k>0$ and $\int_x^\infty k=\infty$.
For the temperature kernel and any $q\ge0$,
\begin{equation}\label{hotv3:Gaussianbound}
 m(x)^{-1}\int_x^\infty m(t)t^{-q}\,dt
 \le a^{-1}x^{-q-1}.
\end{equation}
These follow respectively from integrating
$k(t)e^{-\int_x^t k}$ and from
$m(x+u)/m(x)\le e^{-axu}$.

\emph{2. The fuel equation for a prescribed temperature.}
The bound on $\mu$ implies
\[
 Q\ge E/\nu,
 \qquad Q\ge c(a^2x^2+P^2x^{-2}),
 \qquad k_r\ge c(ax+P/x).
\]
The first inequality uses
$a^2x^2/(4\nu^2)-\mu/\nu>0$ and remains valid throughout the
present enlarged parameter range. Direct differentiation gives
\[
 \rho_r'=-\frac{a\rho_r}{2\nu\sqrt Q}
                  +\frac{Ew'}{2\nu\sqrt Q},
 \qquad
 \frac{|\rho_r'|}{k_r}\le C/x.
\]
On the Banach space with norm $\sup x|\sigma(x)|$, set
\begin{equation}\label{hotv3:Smap}
 (\mathcal S\sigma)(x)=
   \int_x^\infty e^{-\int_x^t k_r}
                      (\rho_r'-\sigma^2)(t)\,dt.
\end{equation}
Equation~\eqref{hotv3:kernelinequality} gives, on the ball of
radius $M$,
\[
 \|\mathcal S\sigma\|\le C+CM^2/a,
 \qquad
 \|\mathcal S\sigma_1-\mathcal S\sigma_2\|
     \le CM/a\,\|\sigma_1-\sigma_2\|.
\]
Choose $M>2C$ first and then $a$ large. The map is a strict
contraction into the interior of this ball. Its fixed point solves
$\sigma'=k_r\sigma+\sigma^2-\rho_r'$. Thus
$\rho=\rho_r+\sigma$ solves
\begin{equation}\label{hotv3:Riccati}
 \rho'=\rho^2+(ax/\nu)\rho-V,
 \qquad f(x)=A\exp\left(-\int_R^x\rho(t)\,dt\right)>0
\end{equation}
and gives the required fuel equation.

Rationalizing $\rho_r$ gives $\rho_r\ge-C\mu/(ax)$.
Since $|\sigma(x)|\le M/x$, \eqref{hotv3:Riccati} gives at most
polynomial growth of $f$.
Lemma~\ref{htail:comparison} applies and gives the stronger bound
\begin{equation}\label{hotv3:powercomparison}
 f(x)\le f(t)(x/t)^{\mu/a}\quad(x\ge t\ge R).
\end{equation}
On $[R,2]$, $\rho_r\ge cP-Ca$, so $\rho\ge cP$ after
decreasing $c$. Integration proves the first estimate in
\eqref{hotv3:fuel}; its value at $2$ and
\eqref{hotv3:powercomparison} prove the second.

\emph{3. The temperature fixed point and its contraction.}
Write $r=LEf$ and define
\begin{equation}\label{hotv3:Tmap}
 (\mathcal T\omega)(x)=\int_R^x m(s)^{-1}
                              \int_s^\infty m(t)r(t)\,dt\,ds.
\end{equation}
By \eqref{hotv3:Einput} and \eqref{hotv3:powercomparison},
$r(t)\le CP^2At^{-2+\mu/a}$. Thus
\[
 0\le(\mathcal T\omega)'(x)
      \le Cb_*x^{-3+\mu/a},\qquad
 \|\mathcal T\omega\|_*\le Cb_*.
\]
This is inside the chosen $\omega$ ball by
\eqref{hotv3:smallness}.

For two temperature inputs let $d=\|\omega_1-\omega_2\|_*$.
Their logarithmic fuel slopes satisfy
\[
 (\rho_1-\rho_2)'=k_{12}(\rho_1-\rho_2)-(V_1-V_2),
 \qquad k_{12}=\rho_1+\rho_2+ax/\nu\ge c(ax+P/x).
\]
The difference is bounded, so its Gaussian-growing homogeneous
solution has zero coefficient. Since
$|V_1-V_2|\le CP^2x^{-2}d$, the backward integral and
\eqref{hotv3:kernelinequality} yield
\[
 |\rho_1-\rho_2|\le CPx^{-1}d,
 \qquad |\log(f_1/f_2)(t)|\le CP\log(t/R)d.
\]
For positive numbers $u,v$, the elementary inequality
$|u-v|\le\max(u,v)|\log u-\log v|$ avoids any exponential loss.
Consequently
\[
 |r_1-r_2|(t)\le CP^2t^{-2}\max(f_1,f_2)(t)
                       [1+P\log(t/R)]d.
\]
On $[R,2]$ the factor $1+P(t-R)$ is absorbed by half of the
exponential fuel decay. On $[2,\infty)$ use
$\mu/a\le1/4$, the second estimate in \eqref{hotv3:fuel}, and
$\log t\le Ct^{1/4}$ to obtain
\begin{equation}\label{hotv3:reactiondifference}
 |r_1-r_2|(t)\le CP^2A t^{-3/2}d.
\end{equation}
It follows from \eqref{hotv3:Gaussianbound} that
$\|\mathcal T\omega_1-\mathcal T\omega_2\|_*\le Cb_*d$.
This is less than $d/2$ for large $\beta$.
The two contractions establish existence and uniqueness in the
stated class. Differentiating \eqref{hotv3:Tmap} verifies the
temperature equation and its vanishing Gaussian flux. The
representation of $w$ gives logarithmic growth, while the fuel
growth was proved in Step 2.

\emph{4. Parameter regularity on a fixed interval.}
Work with $y=x-R\ge0$, and use the norm
$\sup(1+y)^2|\omega_y|$. The domains and open balls are now
independent of the parameters. One has
\[
 |R_a|\le CZ/P,\quad R_\mu=R_\lambda=R_s=0,
 \quad |\partial_jw_+|\le C,
 \quad |\partial_j\log A|\le CZ.
\]
For the free temperature derivative use the exact formula
\[
 v_a(x)=-\frac2x\Phi\left(\frac1{ax^2}\right),\quad
 \Phi(\epsilon)=\int_0^\infty e^{-v-\epsilon v^2/2}\,dv.
\]
Since $|\Phi'|\le1$, it gives
$|\partial_av_a|\le2a^{-2}x^{-3}$ and
$|v_a'|\le Cx^{-2}$. Thus at fixed $\omega$ and fixed $y$,
\begin{equation}\label{hotv3:freeparameter}
 |\partial_jw|+x|\partial_jw'|\le C.
\end{equation}

Lemma~\ref{hotregv4:Frechet} below gives the norm differentiability of
both fixed-point maps using the contraction estimates in Steps 2 and 3.
We may therefore differentiate their fixed points in the stated norms.

\emph{5. Quantitative derivatives of the temperature correction.}
Initially hold $\omega$ fixed. Put $h=ax/\nu$,
$g_j=h_j\rho-V_j$ and $k=2\rho+h$. Differentiation at fixed $y$
gives
\[
 (\rho_j)'=k\rho_j+g_j,\qquad
 \rho_j(x)=-\int_x^\infty e^{-\int_x^t k}g_j(t)\,dt,
 \qquad k\ge c(ax+P/x).
\]
The second formula follows because the differentiated fixed point
is bounded. Since $|h_j|\le Cx$,
$|V_j|\le C(1+E)$, and $|\rho|\le CP/x+C/x$,
\eqref{hotv3:kernelinequality} gives
\begin{equation}\label{hotv3:rhoparameter}
 |\rho_j(x)|\le CP/x,\qquad
 |\partial_j\log r(x)|\le C[Z+P\log(x/R)].
\end{equation}
Here the integral of $\rho_j$ starts at $y=0$; there is no
spurious $P$-sized constant at the left endpoint.
The absorption argument of Step 3 now gives
\begin{equation}\label{hotv3:reactionparameter}
 |\partial_j r(x)|\le CZP^2A x^{-3/2}.
\end{equation}

To include the derivative of the temperature kernel, write
\[
 (\mathcal T\omega)'(x)=\int_0^\infty
       e^{-a(xu+u^2/2)}r(x+u)\,du.
\]
At fixed $y$ the differentiated exponent is
$-\delta_{ja}(xu+u^2/2)-aR_j u$.
Using $r(x+u)\le CP^2A x^{-3/2}$ and
\[
 \int_0^\infty u^n e^{-axu}\,du=n!(ax)^{-n-1},
 \qquad n=0,1,2,
\]
shows that its contribution to the weighted norm is at most
$Cb_*$. The contribution of \eqref{hotv3:reactionparameter} is
at most $CZb_*$. Thus
\[
 \|\partial_j\mathcal T\|_*\le CZb_*.
\]
Differentiating the temperature fixed-point equation and using
$\|D_\omega\mathcal T\|\le1/2$ gives
$\|\omega_j\|_*\le CZb_*=o(1)$. In particular,
\eqref{hotv3:freeparameter} holds with a uniform constant for the
full parameter derivative of the solution. The argument for
\eqref{hotv3:rhoparameter} and
\eqref{hotv3:reactionparameter} therefore also applies to the full
derivative.

\emph{6. The bounded derivative of the Riccati correction.}
This step keeps the large root derivative separate from the
correction. Put $g_j^r=h_j\rho_r-V_j$. Implicit differentiation
of $\rho_r^2+h\rho_r-V=0$ gives
$(\rho_r)_j=-g_j^r/k_r$. Integration by parts in the preceding
backward formula for $\rho_j$ then gives the exact identity
\begin{equation}\label{hotv3:sigmaparameteridentity}
 \sigma_j(x)=\frac{2\sigma g_j^r}{k k_r}(x)
 -\int_x^\infty e^{-\int_x^t k}
       \left[\left(\frac{g_j^r}{k}\right)'
                         +h_j\sigma\right](t)\,dt.
\end{equation}
There is no boundary term at infinity because the integrands have
polynomial bounds and the exponential kernel decays there.
The previous estimates give
\[
 |g_j^r|\le Ck_r^2,\quad
 |(g_j^r)'|\le C(k_r+k_r^2/x),\quad
 |k'|\le Ck_r/x,\quad |h_j\sigma|\le C.
\]
Indeed the exact identity
$k'=2k_r\sigma+2\sigma^2+a/\nu$ gives the bound for $k'$.
Also $|V_j'|\le CE/x$, $|\rho_r'|\le Ck_r/x$,
$|h_j'|\le C$, and
$\sigma'=k_r\sigma+\sigma^2-\rho_r'$ imply these four bounds
directly. Consequently
$|(g_j^r/k)'|\le C(1+k_r/x)$.
Inserting this in \eqref{hotv3:sigmaparameteridentity}, using
$k\asymp k_r$ and \eqref{hotv3:kernelinequality}, proves
$|\sigma_j(x)|\le C/x$. This proves
\eqref{hotv3:derivativebounds} without differentiating an
unspecified asymptotic remainder.

\emph{7. Edge outputs.}
At $R$, $E/\nu=P^2q_+$, so \eqref{hotv3:edgeexact} is exact.
The quantities $q_+$ and their first parameter derivatives are
bounded, and $q_+$ is bounded below. Moreover
\[
 |\varepsilon_+|+|\partial_j\varepsilon_+|\le Ca/P,
 \qquad |\delta_\mu|+|\partial_j\delta_\mu|
                    \le C(1+\mu)/P^2.
\]
Together with $|\sigma(R)|+|\partial_j\sigma(R)|\le C$ and
$|P_j|\le CP$, these imply \eqref{hotv3:edgefuel} because
$a^2/P=o(1)$. The identity
$Pp_+=v_a(R)+\omega'(R)$, Step 5, and
\eqref{hotv3:Mills} give \eqref{hotv3:edgetemperature}.

Finally write the integral in \eqref{hotv3:centroid} in $y$
coordinates, with upper limit $2-R$. The integral of $|r_j|$ on
$[R,2]$ is at most $CZPA$ by the unweakened local version of
\eqref{hotv3:reactionparameter}. The derivative of the factor
$x-1$ contributes at most $C|R_j|PA$, and the upper-limit term
is at most $C|R_j|P^2Ae^{-cP}$. Since $|R_j|\le CZ/P$,
these estimates prove \eqref{hotv3:centroid}.
\end{proof}

\section{Differentiability of the hot fixed-point maps}
\label{hotregv4:section}

We prove the differentiability used in the preceding section.
Here the constants may depend on a fixed parameter neighborhood.

Use $y=x-R\ge0$ and the fixed Banach spaces
\[
 \begin{aligned}
 \mathcal W&=\{\omega\in C^1([0,\infty)):\omega(0)=0,
                   \ \|\omega\|_{\mathcal W}<\infty\},\\
 \mathcal S&=\{\sigma\in C([0,\infty)):
                   \ \|\sigma\|_{\mathcal S}<\infty\},
 \end{aligned}
\]
where
\[
 \|\omega\|_{\mathcal W}=\sup_{y\ge0}(1+y)^2|\omega_y(y)|,
 \qquad
 \|\sigma\|_{\mathcal S}=\sup_{y\ge0}(1+y)|\sigma(y)|.
\]
The finite parameters are $q=(a,\mu,\lambda,s)$, and $R=R(a)$,
$A=A(\lambda,s)$, and $w_+=w_+(q)$ are the explicit hot-edge data.
Fix a sufficiently small open neighborhood of an admissible parameter
and an open $\mathcal W$ ball where the hot construction gives
\[
 \begin{gathered}
 x=R+y\asymp1+y,\quad a\ge a_*>0,\quad
 E\asymp P^2x^{-2},\\
 |w'|\le C/x,\quad
 Q\ge c(a^2x^2+P^2x^{-2}),\quad \mu/a\le p_*<1/4.
 \end{gathered}
\]
Here and below the constants are uniform on this local neighborhood,
with $P$ finite and bounded above and below there.

\begin{lemma}[Local Fr\'echet regularity of the two hot maps]
\label{hotregv4:Frechet}
The Riccati map $\mathcal S_q(\omega,\sigma)$ defined by
\eqref{hotv3:Smap} is continuously Fr\'echet differentiable into
$\mathcal S$ on this open neighborhood. Its first derivative is locally
Lipschitz in the indicated norms. The Riccati fixed point $\sigma$
and the logarithmic slope $\rho=\rho_r+\sigma$ consequently depend
$C^1$ on $(q,\omega)$ with locally Lipschitz first derivatives in $\mathcal S$.

The temperature map $\mathcal T_q(\omega)$ defined by
\eqref{hotv3:Tmap}, using this fuel, is continuously Fr\'echet
differentiable into $\mathcal W$, again with a locally Lipschitz first
derivative. In particular its Taylor remainder satisfies
\[
 \|\mathcal T_{q+h_q}(\omega+h_\omega)
       -\mathcal T_q(\omega)-D\mathcal T_q(\omega)[h]\|_{\mathcal W}
       \le C_*\|h\|^2
\]
for sufficiently small $h$, where
$\|h\|=|h_q|+\|h_\omega\|_{\mathcal W}$.
The contraction theorem gives $C^1$ parameter
dependence of the hot temperature fixed point.
\end{lemma}

\begin{proof}
\emph{1. Uniform coefficient variations in fixed coordinates.}
Since $\omega(0)=0$, its norm controls both
$\|\omega\|_\infty$ and $\sup(1+y)^2|\omega_y|$.
For the free profile,
\[
 w(y)=w_+(q)+\int_0^y v_a(R+t)\,dt+\omega(y),\qquad
 v_a(x)=-\frac2x\Phi((ax^2)^{-1}),
 \quad \Phi(\epsilon)=\int_0^\infty e^{-u-\epsilon u^2/2}\,du.
\]
The first three derivatives of $\Phi$ are bounded for $\epsilon\ge0$
by the corresponding moments of $e^{-u}$. The explicit data $R,w_+,A$
are smooth finite-dimensional functions. Differentiating this exact
formula therefore shows, for variation orders $j=1,2,3$,
\[
 |D^jw[h_1,\ldots,h_j]|
       +x|D^jw'[h_1,\ldots,h_j]|
            \le C_*\prod_i\|h_i\|.
\]
Only $\omega$ and its first spatial derivative occur, even for these
second variations in the Banach-space inputs.

The algebraic formulas
\[
 k_r=2\sqrt Q,\quad
 \rho_r=-ax/(2\nu)+\sqrt Q
        =\frac{(E-\mu)/\nu}{\sqrt Q+ax/(2\nu)},\qquad
 \rho_r'=-\frac{a\rho_r}{2\nu\sqrt Q}
                                  +\frac{Ew'}{2\nu\sqrt Q}
\]
and the positive lower bound on $Q$ imply
\begin{align*}
 |D^j k_r[h_1,\ldots,h_j]|&\le C_* k_r\prod_i\|h_i\|,\\
 |D^j\rho_r'[h_1,\ldots,h_j]|&\le C_* k_r x^{-1}\prod_i\|h_i\|,\\
 |D^j\rho_r[h_1,\ldots,h_j]|&\le C_* x^{-1}\prod_i\|h_i\|,
 \qquad j=1,2,3.
\end{align*}
The last bound uses the rationalized expression for $\rho_r$, not a
separate bound for its two linearly growing terms. The zeroth-order
versions of these inequalities also hold with adjusted constants.
These are uniform estimates for explicit smooth functions on the
chosen local neighborhood. The third variation is used only to justify
continuity of the second norm derivative; it differentiates explicit
coefficients, not an unknown parameterized reference solution.

\emph{2. Remainders for the Riccati map.}
Let $K(y,t)=\int_y^t k_r(R+v)\,dv$. The preceding bounds give
$|D^jK|\le C_*K\prod_i\|h_i\|$, for $j=1,2$.
First and second variations of $e^{-K}$ are therefore bounded by
$C_*e^{-K}(1+K)^2$ times the product of the direction norms.
The source $\rho_r'-\sigma^2$ and its first two variations have
bounds $C_*k_r/x$ in the same sense: a $\mathcal S$ direction is
$O(x^{-1})$, and $k_r\ge cax$ absorbs the factors $x^{-2}$
coming from $\sigma^2$.

Consequently each first or second variation of the Riccati integral
is bounded at $y$ by
\[
 C_*\prod_i\|h_i\|
 \int_y^\infty e^{-K(y,t)}(1+K(y,t))^2
                              \frac{k_r(R+t)}{R+t}\,dt
 \le\frac{C_*}{1+y}\prod_i\|h_i\|.
\]
For the last inequality, use $(R+t)^{-1}\le C(1+y)^{-1}$ and
substitute $u=K(y,t)$ in the remaining integral. This estimate also
dominates pointwise differentiation under the integral. Taylor's
formula for the explicit integrand, followed by the same integral
bound, gives an $O(\|h\|^2)$ remainder in the $\mathcal S$ norm.
It also bounds differences of the first derivative by $C_*\|h\|$.
The same calculation at order three replaces $(1+K)^2$ by
$(1+K)^3$ and gives a bounded third variation. Thus the first two
norm derivatives exist and are continuous.

The Riccati contraction has derivative in $\sigma$ of norm less
than one. Applying the implicit function theorem to its fixed-point
equation proves the stated regularity of $\sigma(q,\omega)$.
The preceding second-variation bounds, or differentiation of the
first implicit-derivative formula, give local Lipschitz continuity
of its derivative. The rationalized formula for $\rho_r$ then gives
this property for $\rho$ as well. In particular, uniformly on the
local neighborhood,
\[
 |D\rho[h](y)|\le C_*\|h\|/(1+y),\qquad
 |\rho(q+h_q,\omega+h_\omega)-\rho-D\rho[h]|(y)
                    \le C_*\|h\|^2/(1+y).
\]

\emph{3. The fuel exponential and the reaction tail.}
The explicit formula
\[
 f(y)=A\exp\left(-\int_0^y\rho(t)\,dt\right)
\]
gives
\[
 |D\log f[h](y)|\le C_*[1+\log(1+y)]\|h\|,
\]
and a second-variation bound of the same form. For each trial temperature
the Riccati bounds give polynomial growth of the fuel, so
Lemma~\ref{htail:comparison} gives the uniform bound
$f(y)\le C_*(1+y)^{p_*}$. Along with $E\le C_*(1+y)^{-2}$,
it follows, for $r=LEf$, that
\begin{equation}\label{hotregv4:reaction-variations}
 |D^jr[h_1,\ldots,h_j](y)|
 \le C_*(1+y)^{-2+p_*}[1+\log(1+y)]^2
                                      \prod_i\|h_i\|,
 \qquad j=1,2.
\end{equation}
The power envelope is uniform along each local parameter segment.

\emph{4. Remainders for the temperature map.}
Its derivative in $y$ is
\[
 (\mathcal T_q\omega)_y(y)=
 \int_0^\infty e^{-a(xu+u^2/2)}r(y+u)\,du,
 \qquad x=R+y.
\]
Only the explicit exponent and the reaction depend on the Banach-space
inputs. First and second variations of the exponent are finite sums
of $xu$, $u^2$, and $u$ times locally bounded coefficients.
The moment identities
\[
 \int_0^\infty u^j e^{-axu}\,du=\frac{j!}{(ax)^{j+1}}
\]
control each such factor and its products. Applying them together
with \eqref{hotregv4:reaction-variations}, and using
$\log(1+y+u)\le\log(1+y)+u$, gives
\[
 |D^j(\mathcal T_q\omega)_y[h_1,\ldots,h_j](y)|
 \le C_*(1+y)^{-3+p_*}[1+\log(1+y)]^2
                                      \prod_i\|h_i\|,
 \quad j=1,2.
\]
The bound after multiplication by $(1+y)^2$ is finite and tends
to zero as $y\to\infty$, since $p_*<1$. Taylor's formula under this
uniform bound gives the stated remainder in $\mathcal W$ and local
Lipschitz continuity of the derivative. All output corrections vanish
at $y=0$, so control of their weighted first derivative is precisely
control of the chosen Banach norm. The final fixed-point assertion
now follows from the temperature contraction and its strict open-ball
margin.
\end{proof}

\section{Transfer across the reaction interval}
\label{zonev3:section}

This section proves the finite-interval step from explicit hot-edge
data. The construction of those data is a separate half-line problem.
All parameter derivatives below are taken with the cut $Z$ fixed.

Let $\vartheta'=-\sqrt{F(\vartheta)}$, $\vartheta(0)=1$, where
$F(v)=1-(1+v)e^{-v}$. Thus
$\vartheta''=\tfrac12\vartheta e^{-\vartheta}$ and
$\vartheta(\eta)=c_0-\eta+O((1+|\eta|)e^\eta)$ at the cold end.
Fix $\nu\in[1/2,1]$, $a\ge1$, $Z\ge Z_*(C_0)$, $|s|\le1$, and
$9/10\le\lambda\le11/10$. Let $P=P(a)>0$ be $C^1$ with
$|P'/P|\le C_0$, and put
\[
 \begin{gathered}
 \xi(\eta)=1+(\eta-c_0)/P,\quad
 A=\vartheta(\lambda(Z-s)),\quad \epsilon=aZ^2/P,\\
 F_0(\eta)=\vartheta(\lambda(\eta-s)),\quad
 W(\eta)=|\vartheta'(\lambda(\eta-s))|.
 \end{gathered}
\]
We require $0\le\mu\le1$, $Z/P\le1/10$, $AZ\le P^{-1}$,
and $\epsilon Z^5$ sufficiently small. Constants may depend on
$C_0$ but are uniform in $\nu\in[1/2,1]$.

Define
\[
 \varepsilon_\nu=\frac{a\xi}{\nu P},\quad
 \varepsilon_1=\frac{a\xi}{P},\quad
 \delta_\mu=\frac{\mu}{\nu P^2},\quad
 \gamma=\frac{2a}{P^2},\quad q=\tfrac12e^{d-f}.
\]
Suppose the hot-edge data $u_+,p_+$ satisfy
\begin{equation}\label{zonev3:edge0}
 u_+=\lambda\frac{\sqrt{F(A)}}A+\kappa,
 \qquad |\kappa|\le C_0(A+a/P),\qquad |p_+|\le C_0/P.
\end{equation}
Consider the exact initial-value problem, integrated toward smaller
$\eta$,
\begin{align}
 f''&=qf+\varepsilon_\nu f'-\delta_\mu f,
 & f(Z)&=A,& f'(Z)&=-u_+A,\label{zonev3:f}\\
 d''&=\varepsilon_1d'+(\varepsilon_\nu-\varepsilon_1)f'
                      -\delta_\mu f+\gamma,
 &d(Z)&=2\log\lambda,&d'(Z)&=p_+-u_+A.
 \label{zonev3:d}
\end{align}

\begin{lemma}[Nonlinear interval transfer]\label{zonev3:nonlinear}
The solution exists on $[-Z,Z]$, with $f>0$, $f'<0$, and
\begin{align}
 |d-2\log\lambda|&\le C\epsilon,
 &|d'|&\le C\epsilon/Z,\label{zonev3:d-est}\\
 |f'^2-e^dF(f)|&\le C\epsilon e^dF(f),\label{zonev3:energy-est}\\
 f(\eta)&=F_0(\eta+\Delta(\eta)),
 &|\Delta|&\le C\epsilon Z.\label{zonev3:phase-est}
\end{align}
Consequently, at the cold edge,
\[
 f(-Z)=c_0+\lambda(Z+s)+O(\epsilon Z+Ze^{-4Z/5}),\quad
 -f'(-Z)=\lambda+O(\epsilon+Ze^{-4Z/5}).
\]
\end{lemma}

\begin{proof}
Set $\mathcal E=f'^2-e^dF(f)$. Exact differentiation gives
\[
 \mathcal E'=2\varepsilon_\nu f'^2
                 -2\delta_\mu ff'-d'e^dF(f).
\]
The edge data imply
$|\mathcal E(Z)|\le C(A+a/P)e^{d(Z)}F(A)$ and
$|d'(Z)|\le C/P$.
Bootstrap on the maximal backward interval with
$f>0$, $|d-2\log\lambda|,|d'|\le\delta_0$, and
$|\mathcal E|\le\delta_0e^dF(f)$, where $\delta_0>0$ is a
fixed small constant. The energy inequality keeps $f'$ negative,
gives $|f'|\le C$, and hence $A\le f\le CZ$.
Equation~\eqref{zonev3:d} and its integrating factor give
$|d'|\le C/P+CaZ/P\le C\epsilon/Z$ and
$|d-2\log\lambda|\le C\epsilon$.

On this interval $f|f'|\le CZ e^dF(f)$: for $f\le1$ use
$F(f)\ge cf^2$, and for $f\ge1$ use $F(f)\ge F(1)>0$.
It follows that
$|\mathcal E'|\le C(\epsilon/Z)e^dF(f)$.
As $\eta$ decreases, $f$ increases. Thus for $\eta\le t\le Z$,
$F(f(t))\le F(f(\eta))$, and the already proved $d$ bound gives
$e^{d(t)}\le C e^{d(\eta)}$. Integrating the energy identity
proves \eqref{zonev3:energy-est}. These estimates improve all the
bootstrap inequalities when $\epsilon$ is small; boundedness of
$f,f',d,d'$ gives continuation to $-Z$.

For the phase estimate compare inverse functions. If $v=f(\eta)$,
write $\eta_0(v)=s+\lambda^{-1}\vartheta^{-1}(v)$.
Both inverse functions equal $Z$ at $v=A$, and
\[
 f'^2=\lambda^2F(f)(1+O(\epsilon)).
\]
Therefore
\[
 |\eta(v)-\eta_0(v)|
 \le C\epsilon\int_A^v F(u)^{-1/2}\,du
 \le C\epsilon[\log(1/A)+v]\le C\epsilon Z.
\]
The last bound uses the exponential hot tail of $\vartheta$ and
$v\le CZ$. This proves \eqref{zonev3:phase-est}.
Applying the cold asymptotic of $\vartheta$ at
$\lambda(-Z+\Delta(-Z)-s)$ gives the edge value. The energy
identity then gives the edge slope.
\end{proof}

\begin{lemma}[First derivatives without an exponential transfer loss]
\label{zonev3:C1}
In addition, assume the edge data are $C^1$ in $(a,\mu,\lambda,s)$.
For $r\in\{a,\lambda,s\}$ suppose
\[
 |\partial_r\kappa|\le C_0(ZA+a/P),\qquad
 |\partial_rp_+|\le C_0/P,
\]
and suppose
$|\partial_\mu\kappa|+|\partial_\mu p_+|\le C_0/P$.
Then, uniformly on $[-Z,Z]$,
\begin{align}
 |\partial_rf-\partial_rF_0|
 +|\partial_rf'-\partial_rF_0'|&\le C\epsilon Z^4W,
       \label{zonev3:f-C1}\\
 |\partial_rd-2\partial_r\log\lambda|&\le C\epsilon Z,
 &|\partial_rd'|&\le C\epsilon.\label{zonev3:d-C1}
\end{align}
For $r=\mu$ the corresponding three left sides, with
$\partial_\mu F_0=\partial_\mu\log\lambda=0$, are at most
$CZ^4/P$, with an additional factor $W$ for the first left side.
\end{lemma}

\begin{proof}
Finite-interval smooth dependence follows from the ordinary
differential equation; the issue is the size of its derivative.
Write $\Phi_0=\partial_rF_0$, $\zeta_0=2\partial_r\log\lambda$,
$\Psi=\partial_rf-\Phi_0$, $\Upsilon=\partial_rd-\zeta_0$,
and $q_0=\lambda^2e^{-F_0}/2$. Differentiation gives
\begin{align*}
 \Psi''-q_0(1-F_0)\Psi={}&[q(1-f)-q_0(1-F_0)](\Phi_0+\Psi)
 +(qf-q_0F_0)\zeta_0+qf\Upsilon\\
 &+\varepsilon_\nu(\Phi_0'+\Psi')
       -\delta_\mu(\Phi_0+\Psi)+h_1,\\
 \Upsilon''={}&\varepsilon_1\Upsilon'
       +(\varepsilon_\nu-\varepsilon_1)(\Phi_0'+\Psi')
       -\delta_\mu(\Phi_0+\Psi)+h_2,
\end{align*}
where
\[
 h_1=(\partial_r\varepsilon_\nu)f'-(\partial_r\delta_\mu)f,
 \quad h_2=(\partial_r\varepsilon_1)d'
 +\partial_r(\varepsilon_\nu-\varepsilon_1)f'
 -(\partial_r\delta_\mu)f+\partial_r\gamma.
\]
The two $h$ terms vanish for $r=\lambda,s$.
The exact boundary values are
\[
 \Psi(Z)=\Upsilon(Z)=0,
 \quad\Psi'(Z)=-\partial_r(A\kappa),
 \quad\Upsilon'(Z)=\partial_r(p_+-u_+A).
\]

The profile identities imply $W$ is decreasing,
$|W'|\le CW$, and $W\asymp\min(F_0,1)$.
The nonlinear estimates therefore give
\[
 |f-F_0|\le C\epsilon ZW,\quad |f'|+qf\le CW,
 \quad f\le C(1+|\eta|)W,
 \quad |\Phi_0|+|\Phi_0'|\le C(1+|\eta|)W.
\]
In particular
$|q(1-f)-q_0(1-F_0)|\le C\epsilon Z$ and
$|qf-q_0F_0|\le C\epsilon ZW$.
For $r=a$, direct differentiation and $|P'/P|\le C_0$ give
$|\partial_a\varepsilon_d|\le Ca/P$ for $d=\nu,1$,
$|\partial_a\delta_\mu|\le C/P^2$, and
$|\partial_a\gamma|\le Ca/P^2$.
Writing $M=\sup_{[-Z,Z]}(|\Psi|+|\Psi'|)/W$, the right side $H$
of the scalar $\Psi$ equation consequently satisfies
\[
 |H|/W\le C\epsilon Z(1+|\eta|)+C|\Upsilon|
                       +C\epsilon ZM.
\]

The homogeneous scalar equation has the positive solution $W$.
For $\eta\le t$ its backward Green kernel is
\[
 G(\eta,t)=W(\eta)W(t)\int_\eta^t W(v)^{-2}\,dv.
\]
Monotonicity of $W$ gives
$0\le G(\eta,t)\le(t-\eta)W(\eta)/W(t)$ and
$|\partial_\eta G(\eta,t)|\le C(1+t-\eta)W(\eta)/W(t)$.
The exact variation-of-constants formula therefore yields
\[
 M\le CZ\frac{|\Psi'(Z)|}{W(Z)}
       +C\epsilon Z^4+CZ^2\|\Upsilon\|_\infty
       +C\epsilon Z^3M.
\]
The last term can be absorbed. Integrating the $\Upsilon$ equation
with its scalar integrating factor gives
\[
 \|\Upsilon'\|_\infty
    \le C|\Upsilon'(Z)|+C(a/P)(Z^2+ZM),\qquad
 \|\Upsilon\|_\infty
    \le CZ|\Upsilon'(Z)|+C\epsilon Z+C\epsilon M.
\]
By the edge hypotheses and $AZ\le P^{-1}$,
$|\Psi'(Z)|/W(Z)\le CaZ/P$ and
$|\Upsilon'(Z)|\le C/P$. Substitution yields
$M\le C\epsilon Z^4+C\epsilon Z^2M$.
After absorption, $M\le C\epsilon Z^4$.
The last two estimates then prove \eqref{zonev3:d-C1}, because
$\epsilon Z^3$ is small. This proves the assertions for $r=a,\lambda,s$.

For $r=\mu$, one has $\Phi_0=\zeta_0=0$,
$h_1=h_2=-f/(\nu P^2)$,
$|\Psi'(Z)|/W(Z)\le C/P$, and
$|\Upsilon'(Z)|\le C/P$.
The forcing in the scalar Green estimate contributes $CZ^3/P^2$,
which is at most $CZ/P$ since the assumed smallness gives $Z^2\le P$.
The same inequalities consequently give
$M\le CZ/P+CZ^2\|\Upsilon\|_\infty+C\epsilon Z^3M$ and
$\|\Upsilon\|_\infty\le CZ/P+CZ^3/P^2+C\epsilon M$.
Hence $M\le CZ^3/P$, and the stated weaker $CZ^4/P$ bounds
hold for all three outputs.
\end{proof}

When $\mu$ is composed with the Kummer matching parameters,
its contribution to the Jacobian is bounded by $CZ^4|\partial_r\mu|/P$.

\section{Closure of the five matching equations}
\label{matchv3:section}

Fix a large $\beta$ and a cut $Z\asymp\log\beta$. Let
$a_c\asymp\log\beta$, $P_c\asymp\beta a_c$, and
$\epsilon=a_cZ^2/P_c$. On $|a-a_c|\le1$, suppose $P_b(a)\asymp P_c$
is $C^1$ and $|P_b'/P_b|\le C$. Set
\[
 w_*(a)=\log(\nu P_b(a)^2/2),\qquad
 \theta_c=w_*(a_c)-c_0-Z.
\]
Suppose the cold fuel flux function $\Lambda(a,\eta_z)$ is $C^1$ on
$|a-a_c|\le1$, $|\eta_z-c_0|\le1$, and satisfies, uniformly there,
\begin{equation}\label{matchv3:scalar-inputs}
 \Lambda(a_c,c_0)=0,\qquad
 \partial_a\Lambda=-\tfrac12+o(1),\qquad
 |\partial_{\eta_z}\Lambda|\le C/P_c.
\end{equation}
Write $p=(\lambda,s,\eta_z,a,\theta)$ and consider the box
\[
 \mathcal B=\{|\lambda-1|\le1/10,\ |s|\le1,
 |\eta_z-c_0|\le1,\ |a-a_c|\le1,\ |\theta-\theta_c|\le1\}.
\]
The scaled variables are $y=(\lambda,s,\eta_z,a,\theta/Z)$, and
$D_y$ below always denotes differentiation in these variables.

For each $p\in\mathcal B$, assume positive regional fuel solutions
supply cold-edge data
\[
 f^{\rm po}=e^{\Lambda}h e^{\ell_1},\qquad
 u^{\rm po}=(1+\ell_2)/h,\qquad p^{\rm po}=1+\ell_3,
 \qquad h=\eta_z+Z,
\]
and middle-region data
\[
 f^{\rm zo}=f_0+e_1,\qquad
 -f_\eta^{\rm zo}=\lambda(1+e_2),\qquad
 d(-Z)=2\log\lambda+d_e,
 \qquad f_0=c_0+\lambda(Z+s).
\]
Here $u=-f_\eta/f$, $d=f+w-w_*$, and
$p^{\rm zo}=-f_\eta^{\rm zo}+d_\eta(-Z)$.
The localized centroid contribution of the three pieces is denoted
$G_5$, and set $R_5=G_5-\lambda(s-c_0)-c_0$.
Assume all these data extend to $C^1$ maps on an open neighborhood of
$\mathcal B$, and that
\begin{align}
 |\ell_1|+|\ell_2|+|\ell_3|+|e_2|+|d_\eta(-Z)|
       &\le C\epsilon,\label{matchv3:regional-C0a}\\
 |e_1|+|d_e|+|R_5|&\le C\epsilon Z,\label{matchv3:regional-C0b}\\
 \sum_{h_0\in\{\ell_1,\ell_2,\ell_3,e_1,e_2,d_e,d_\eta(-Z),R_5\}}
                  |D_yh_0|&\le C\epsilon Z^4.
                  \label{matchv3:regional-C1}
\end{align}
The last estimate includes the chain rule if $\mu$ has already been
composed with the cold matching parameters. No derivative in
\eqref{matchv3:regional-C1} is inferred by differentiating a size estimate.

Define the exact matching functions
\begin{align*}
 G_1&=\log\frac{f^{\rm zo}u^{\rm zo}}{f^{\rm po}u^{\rm po}},&
 G_2&=\log\frac{u^{\rm zo}}{u^{\rm po}},&
 G_3&=\theta-w^{\rm zo},&G_4&=p^{\rm zo}-p^{\rm po},
\end{align*}
where $w^{\rm zo}=w_*-f^{\rm zo}+d(-Z)$.
The fifth equation is $G_5=0$, and the scaled output is
$\widetilde G=(G_4,G_5,ZG_2,G_1,G_3/Z)$.

\begin{lemma}[Existence and uniqueness of the matching parameters]
\label{matchv3:closure}
Under the preceding hypotheses, for sufficiently large $\beta$ the
five matching equations have exactly one zero in $\mathcal B$. At this
zero,
\begin{equation}\label{matchv3:parameters}
 |\lambda-1|+|a-a_c|\le C\epsilon,\qquad
 |s|+|\eta_z-c_0|+|\theta-\theta_c|\le C\epsilon Z.
\end{equation}
The Jacobian $D_y\widetilde G$ has a uniformly bounded inverse on
$\mathcal B$. Moreover, for any two points of the box,
\begin{equation}\label{matchv3:global-injective}
 |\widetilde G(y)-\widetilde G(\widehat y)|
                     \ge c|y-\widehat y|.
\end{equation}
\end{lemma}

\begin{proof}
The leading map is
\[
 \widetilde G_0=
 \left(\lambda-1,\ \lambda(s-c_0)+c_0,
 Z\log\frac{\lambda h}{f_0},\quad
 \log\lambda-\Lambda,\ \frac{\Xi}{Z}\right),
\]
where
\[
 \Xi=\theta-\theta_c-[w_*(a)-w_*(a_c)]
                   +(\lambda-1)Z+\lambda s-2\log\lambda.
\]
It vanishes at $y_c=(1,0,c_0,a_c,\theta_c/Z)$.
The exact differences between the matching functions and their leading
parts are
\begin{align*}
 G_4-G_{4,0}&=\lambda e_2+d_\eta(-Z)-\ell_3,\\
 G_5-G_{5,0}&=R_5,\\
 Z(G_2-G_{2,0})&=-Z\log(1+e_1/f_0)
                    +Z\log(1+e_2)-Z\log(1+\ell_2),\\
 G_1-G_{1,0}&=\log(1+e_2)-\log(1+\ell_2)-\ell_1,\\
 (G_3-G_{3,0})/Z&=(e_1-d_e)/Z.
\end{align*}
Since $f_0\asymp Z$, the regional hypotheses imply
\begin{equation}\label{matchv3:map-error}
 |\widetilde G-\widetilde G_0|\le C\epsilon Z,
 \qquad
 |D_y\widetilde G-D_y\widetilde G_0|\le C\epsilon Z^5.
\end{equation}
In particular the logarithms above are defined for large $\beta$.
Direct differentiation gives
\[
 D_y\widetilde G_0=
 \begin{pmatrix}
 1&0&0&0&0\\
 s-c_0&\lambda&0&0&0\\
 \dfrac{Zc_0}{\lambda f_0}&-\dfrac{\lambda Z}{f_0}
            &\dfrac Z h&0&0\\
 \dfrac1\lambda&0&-\Lambda_{\eta_z}&-\Lambda_a&0\\
 \dfrac{Z+s-2/\lambda}{Z}&\dfrac\lambda Z&0&-\dfrac{w_*'(a)}Z&1
 \end{pmatrix}.
\]
It is lower triangular, all its entries are uniformly bounded, and
its diagonal entries have a fixed positive lower bound. Hence its
inverse is uniformly bounded by forward substitution.

For existence it is useful to use a fixed matrix. Uniformly on any
ball $|y-y_c|\le r_\beta$ with $r_\beta\to0$,
$D_y\widetilde G_0$ tends to
\[
 B=\begin{pmatrix}
 1&0&0&0&0\\
 -c_0&1&0&0&0\\
 c_0&-1&1&0&0\\
 1&0&0&1/2&0\\
 1&0&0&0&1
 \end{pmatrix}.
\]
By \eqref{matchv3:map-error}, the same is true of
$D_y\widetilde G$. Choose $C_1$ such that
$|B^{-1}\widetilde G(y_c)|\le C_1\epsilon Z$, and put
$r_\beta=2(C_1+1)\epsilon Z$.
The ball of this radius is contained in $\mathcal B$: its unscaled
$\theta$ radius is $Zr_\beta=O(\epsilon Z^2)=o(1)$.
For sufficiently large $\beta$, the map
\[
 T(z)=z-B^{-1}\widetilde G(y_c+z)
\]
has Lipschitz constant at most $1/2$ on the closed ball
$|z|\le r_\beta$, and
$|T(z)|\le C_1\epsilon Z+r_\beta/2<r_\beta$.
The contraction theorem gives a zero in that ball.

To prove uniqueness on the full box, average the leading Jacobians
along the line segment from $y$ to $\widehat y$. Their average is
again lower triangular, with the same positive diagonal lower bound
and bounded entries. Its inverse therefore has a uniform bound.
The average of the Jacobian errors in \eqref{matchv3:map-error} has
norm $o(1)$. Thus the averaged exact Jacobian is invertible with a
uniform inverse bound. Applying the fundamental theorem of calculus
to $\widetilde G$ along the segment proves
\eqref{matchv3:global-injective}, and hence uniqueness. Applying the
same perturbation argument at a single point gives the asserted
Jacobian inverse bound.

Finally the unscaled equations improve the initial bound on the
zero in triangular order. The fourth matching equation gives
$\lambda-1=O(\epsilon)$; the centroid equation then gives
$s=O(\epsilon Z)$. The second equation gives
$\log(\lambda h/f_0)=O(\epsilon)$, hence
$\eta_z-c_0=O(\epsilon Z)$. The first equation and
\eqref{matchv3:scalar-inputs} give
\[
 |a-a_c|\le C\left(\epsilon+
                    |\eta_z-c_0|/P_c\right)=O(\epsilon).
\]
The temperature equation then gives
$\theta-\theta_c=O(\epsilon Z)$.
\end{proof}

\begin{lemma}[Parameter differentiation at a fixed cut]
\label{matchv3:parameter-C1}
In a neighborhood of any fixed $\beta$, hold $Z$ fixed. Suppose the
regional matching map is jointly $C^1$ in $(y,\beta)$ there and that,
at fixed $y$,
\begin{equation}\label{matchv3:explicit-beta}
 \beta\partial_\beta\widetilde G=-e_4+\mathcal R_\beta,
 \qquad |\mathcal R_\beta|\le C\epsilon Z^5.
\end{equation}
Here $e_4$ is the fourth unit coordinate in the scaled output order.
The zero from Lemma~\ref{matchv3:closure} lies on a local $C^1$ branch.
Writing a dot for $\beta\,d/d\beta$ along that branch,
\begin{align}
 |\dot\lambda|+|\dot s|+|\dot\eta_z|&\le C\epsilon Z^5,\\
 \dot a&=-\frac1{\Lambda_a}+O(\epsilon Z^5),\\
 \dot\theta&=w_*'(a)\dot a+O(\epsilon Z^6).
\end{align}
In particular $0<c\le\dot a\le C$ and $|\dot\theta|\le C$.
If also $\mu=\mu(a,\eta_z)>0$ satisfies
$|\mu_a|+|\mu_{\eta_z}|\le C\mu$, then
$|\dot\mu|\le C\mu$ and $|\dot P_b|\le CP_b$.
\end{lemma}

\begin{proof}
The inverse-function theorem applies by Lemma~\ref{matchv3:closure}.
Differentiating the exact matching equation gives
\[
 \dot y=(D_y\widetilde G)^{-1}e_4
                 -(D_y\widetilde G)^{-1}\mathcal R_\beta.
\]
The resolvent identity for the two finite matrices and
\eqref{matchv3:map-error} show that replacing
$(D_y\widetilde G)^{-1}$ by $(D_y\widetilde G_0)^{-1}$ costs
$O(\epsilon Z^5)$. Forward substitution in
$D_y\widetilde G_0v=e_4$ gives
\[
 v_1=v_2=v_3=0,\qquad
 v_4=-1/\Lambda_a,\qquad v_5=w_*'(a)v_4/Z.
\]
This proves the three displayed derivative estimates. The specified
profile scales imply $\epsilon Z^6\to0$, so the last estimate also
gives $\dot\theta=O(1)$. The conclusions for $\mu$ and $P_b$ are the
ordinary chain rule and the assumed coefficient derivative bounds.
\end{proof}

\section{Verification of the regional matching inputs}
\label{inputv3:section}

We verify the hypotheses of Lemma~\ref{matchv3:closure} using
Theorem~\ref{coldregv3:theorem} and Lemmas~\ref{hotv3:construction},
\ref{zonev3:nonlinear} and~\ref{zonev3:C1}.

Fix the physical parameter \(\beta\) and put \(Z=6\log\beta\).
For parameter differentiation keep this cut fixed. Write
\[
 \begin{gathered}
 P=P_*(a),\quad
 \xi_- =1-\frac{Z+c_0}{P},\quad
 \xi_+ =1+\frac{Z-c_0}{P},\\
 \xi_z=1+\frac{z-c_0}{P},\quad
 \eta=c_0+P(\xi-1),\quad w_*=\log(\nu P^2/2).
 \end{gathered}
\]
Here \(z\) is the matching coordinate denoted \(\eta_z\) in
Section~\ref{matchv3:section}; it is not a spectral parameter.
Let \(a_c\) be the scalar zero of
Corollary~\ref{coldv3:matching}, \(P_c=P_*(a_c)\), and
\[
 \epsilon_c=a_cZ^2/P_c,\qquad
 \theta_c=w_*(a_c)-c_0-Z,\qquad
 \mu=\mu_K(a,z).
\]
We work on the matching box
\[
 |\lambda-1|\leq1/10,\quad |s|\leq1,\quad |z-c_0|\leq1,\quad
 |a-a_c|\leq1,\quad |\theta-\theta_c|\leq1,
\]
with scaled variables \(y=(\lambda,s,z,a,\theta/Z)\).

\begin{proposition}[All regional premises for the matching lemma]
\label{inputv3:all-premises}
For sufficiently large \(\beta\), uniformly for \(\nu\in[1/2,1]\),
the three regional constructions give \(C^1\) maps with positive fuel
and satisfy \eqref{matchv3:scalar-inputs} and
\eqref{matchv3:regional-C0a}--\eqref{matchv3:regional-C1}, with
\(\epsilon=\epsilon_c\). Their localized centroid is exactly
\begin{equation}\label{inputv3:centroid-split}
 G_5=G_{\rm cold}
       +\int_{-Z}^{Z}(\eta-c_0)q(\eta)f(\eta)\,d\eta
       +H_+,\qquad q=\tfrac12e^{d-f},
\end{equation}
where \(G_{\rm cold}\) and \(H_+\) are the cold and hot centroid
integrals in the respective regional lemmas. In particular, with
\[
 R_5=G_5-\lambda(s-c_0)-c_0,
\]
one has
\begin{equation}\label{inputv3:centroid-final}
 |R_5|\leq C\epsilon_c Z,\qquad
 |D_yR_5|\leq C\epsilon_c Z^4.
\end{equation}
Consequently Lemma~\ref{matchv3:closure} applies to these actual
regional solution maps, and its matching-map error is
\(O(\epsilon_c Z^5)\) in the scaled Jacobian.

\end{proposition}

\begin{proof}
\emph{1. Exact normalizations and compatible boundary data.}
The cold fuel is \(f=\beta\nu U\). Thus its temperature equation is
exactly
\[
 w''-a\xi w'+Le^wf-2a=0,\qquad L=\nu^{-1},
\]
because \(Le^wf=\beta e^wU\). With
\(b=\xi_z\sqrt{a/\nu}\), \(k(b)=-K_{\sigma(b)}'(b)\), and
\(g(b)=k(b)/b\), its physical zero slope satisfies
\[
 k_\xi=\sqrt{a/\nu}\,k(b),\qquad
 \nu k_\xi=a\xi_zg(b).
\]
Hence the leading cold flux is exactly
\begin{equation}\label{inputv3:flux-normalization}
 \lambda_K=\frac{\beta\nu k_\xi}{P}
 =\exp\{\log\beta+\log a-\log P+\log\xi_z+\log g(b)\}
 =e^{\Lambda(a,z)} .
\end{equation}

The hot boundary fuel is \(A=\vartheta(\lambda(Z-s))\).
Its boundary temperature satisfies
\[
 w_+=\log(\nu P^2q_+)
       =w_*-A+2\log\lambda,\qquad
 q_+=\tfrac12\lambda^2e^{-A}.
\]
Therefore \(d=f+w-w_*\) has \(d(Z)=2\log\lambda\).
The physical-to-inner derivative rule is
\(\partial_\eta=P^{-1}\partial_\xi\). Accordingly,
\[
 f_\eta(Z)=-u_+A,\qquad
 d_\eta(Z)=p_+-u_+A ,
\]
which are exactly the two initial slopes in the reaction-interval
problem. On that interval \(e^w=\nu P^2q\), so
\begin{equation}\label{inputv3:reaction-normalization}
 Le^wf=P^2qf .
\end{equation}
Substituting \(\xi-1=(\eta-c_0)/P\) and \(d\xi=d\eta/P\)
in the physical centroid proves
\eqref{inputv3:centroid-split}. The cancellation of both powers of
\(P\) is exact, including before the three pieces are matched.
Each regional integral is differentiated on its own moving physical
interval, or after the displayed exact change of variables.

\emph{2. The parameter ranges and the hot-edge hypotheses.}
The scalar Kummer result gives
\[
 a\asymp a_c\asymp Z,\quad P\asymp P_c\asymp\beta a_c,\quad
 \mu\leq Ca/\beta<1,\quad
 |\mu_a|+|\mu_z|\leq C\mu,\quad
 \frac{\mu}{\nu P^2}\leq\frac{C}{\beta^3a}.
\]
Moreover \(\Lambda(a_c,c_0)=0\),
\(\Lambda_a=-1/2+o(1)\), and \(|\Lambda_z|\leq C/P_c\).
This verifies \eqref{matchv3:scalar-inputs}.
For the cold edge temperature,
\[
 \frac{e^\theta}{\nu P(a)^2}
 =\frac12\left(\frac{P_c}{P(a)}\right)^2
          e^{-c_0-Z+\theta-\theta_c}\leq C\beta^{-6}.
\]
Thus the cold construction applies throughout the box. The hot
construction gives \(A\leq C\beta^{-3.8}\); hence
\(AZP=o(1)\), while
\(\epsilon_c Z^5\asymp Z^7/\beta\to0\).
All smallness assumptions of the reaction-interval lemmas hold.

To check their boundary hypotheses without differentiating an
asymptotic error, put
\[
 F(v)=1-(1+v)e^{-v},\qquad
 h(v)=e^{-v/2}/\sqrt2-\sqrt{F(v)}/v .
\]
The quotient extends smoothly to \(v=0\), since
\(F(v)/v^2=1/2-v/3+O(v^2)\) by its Taylor series.
Thus \(h(0)=0\), \(|h(v)|\leq Cv\), and \(|h'(v)|\leq C\)
for small positive \(v\).
By the exact hot edge formula and its derivative estimates,
\[
 \kappa:=u_+-\lambda\sqrt{F(A)}/A
 =\bigl(u_+-\sqrt{q_+}+\varepsilon_+\bigr)
           -\varepsilon_++\lambda h(A).
\]
Here \(|A_\lambda|\leq CZA\), \(|A_s|\leq CA\), and
\(A_a=A_\mu=0\) at fixed cut. It follows directly that
\[
 |\kappa|\leq C(A+a/P),\quad
 |\partial_r\kappa|\leq C(ZA+a/P)\ (r=a,\lambda,s),\quad
 |\partial_\mu\kappa|\leq C/P .
\]
The hot estimates also give
\(|p_+|+|\partial_jp_+|\leq C/P\).
These are precisely the independent-parameter hypotheses of
Lemma~\ref{zonev3:C1}. Only afterward do we compose
\(\mu=\mu_K(a,z)\).

\emph{3. Cold-edge data and the scaled derivative convention.}
The cold construction and \eqref{inputv3:flux-normalization} give
\[
 f^{\rm po}=e^\Lambda(z+Z)e^{\ell_1},\quad
 u^{\rm po}=\frac{1+\ell_2}{z+Z},\quad
 p^{\rm po}=1+\ell_3.
\]
It proves
\[
 |\ell_i|+|(\ell_i)_a|+|(\ell_i)_z|
        \leq CaZ/P,\qquad |(\ell_i)_\theta|\leq C\beta q_c,
 \qquad q_c=e^\theta/(\nu P^2)\leq C\beta^{-6}.
\]
These maps are independent of \(\lambda,s\).
Because \(y_5=\theta/Z\), its derivative is
\begin{equation}\label{inputv3:theta-scaling}
 \partial_{y_5}=Z\partial_\theta .
\end{equation}
Consequently \(|D_y\ell_i|\leq C(aZ/P+Z\beta q_c)\),
which is smaller than \(C\epsilon_c Z^4\).
Their zeroth-order bound is smaller than \(C\epsilon_c\).

For the middle region define the errors exactly by
\[
 f_0=c_0+\lambda(Z+s),\quad
 e_1=f(-Z)-f_0,\quad
 e_2=-f_\eta(-Z)/\lambda-1,\quad
 d_e=d(-Z)-2\log\lambda .
\]
The nonlinear reaction-interval lemma gives
\[
 |e_1|\leq C\epsilon_c Z,\quad
 |e_2|+|d_e|+|d_\eta(-Z)|\leq C\epsilon_c .
\]
The exponentially small cold profile errors have been absorbed.
For clarity, their first derivatives can also be bounded directly.
At \(t=\lambda(-Z-s)\), the energy identity gives
\[
 |\vartheta'(t)+1|\leq C(1+Z)e^{-4Z/5},\qquad
 |\vartheta''(t)|\leq C(1+Z)e^{-4Z/5}.
\]
Thus differentiating the exact expressions
\(\vartheta(\lambda(-Z-s))\) and
\(\lambda\vartheta'(\lambda(-Z-s))\) gives cold ideal-profile
error derivatives bounded by \(CZ^2e^{-4Z/5}\).

Lemma~\ref{zonev3:C1} now yields, for \(r=a,\lambda,s\),
\[
 |\partial_re_1|+|\partial_re_2|+|\partial_rd_e|
       +|\partial_rd_\eta(-Z)|\leq C\epsilon_c Z^4 .
\]
For an independent \(\mu\) derivative the bound is \(CZ^4/P\).
Composition with \(\mu(a,z)\) adds at most
\begin{equation}\label{inputv3:mu-chain}
 \frac{CZ^4}{P}(|\mu_a|+|\mu_z|)
       \leq\frac{C\mu Z^4}{P}
       \leq C\epsilon_c Z^4 .
\end{equation}
The middle data have no \(\theta\) dependence. These statements
verify all non-centroid estimates in
\eqref{matchv3:regional-C0a}--\eqref{matchv3:regional-C1}.

\emph{4. An integrable reaction majorant for the centroid.}
Set
\[
 F_0(\eta)=\vartheta(\lambda(\eta-s)),\quad
 W(\eta)=|\vartheta'(\lambda(\eta-s))|,\quad
 q_0=\tfrac12\lambda^2e^{-F_0},\quad
 J(\eta)=(1+F_0)e^{-F_0}W .
\]
The profile energy identity gives
\(W\asymp\min(F_0,1)\).
The two ends of \(\vartheta\) therefore imply, for every fixed
integer \(m\geq0\),
\begin{equation}\label{inputv3:majorant-moments}
 \int_{\mathbb R}(1+|\eta|)^mJ(\eta)\,d\eta\leq C_m,
 \qquad q_0F_0\asymp J .
\end{equation}
All constants are uniform for \(\lambda,s\) in the matching box.

On \([-Z,Z]\), the nonlinear and variational estimates imply
\[
 |f-F_0|\leq C\epsilon_c ZW,\qquad
 |d-2\log\lambda|\leq C\epsilon_c .
\]
Since \(\epsilon_c Z=o(1)\), one has \(f\asymp F_0\),
\(e^{-f}\asymp e^{-F_0}\), and
\begin{align}
 |qf-q_0F_0|&\leq C\epsilon_c ZJ,\label{inputv3:reaction-error}\\
 |q(1-f)-q_0(1-F_0)|
    &\leq C\epsilon_c Z(1+F_0)e^{-F_0}.
       \label{inputv3:reaction-coefficient-error}
\end{align}
For example, these follow from
\(q=q_0e^{d-2\log\lambda-(f-F_0)}\), the mean-value theorem,
and \(W\asymp\min(F_0,1)\).

For \(r=a,\lambda,s\), write
\[
 \Phi_0=\partial_rF_0,\quad
 \zeta_0=2\partial_r\log\lambda,\quad
 \Psi=\partial_rf-\Phi_0,\quad
 \Upsilon=\partial_rd-\zeta_0 .
\]
An exact differentiation gives
\[
 \partial_r(qf-q_0F_0)
  =(qf-q_0F_0)\zeta_0+qf\Upsilon
   +[q(1-f)-q_0(1-F_0)]\Phi_0+q(1-f)\Psi .
\]
Here \(|\Phi_0|\leq C(1+|\eta|)W\),
\(|\Psi|\leq C\epsilon_c Z^4W\), and
\(|\Upsilon|\leq C\epsilon_c Z\). Hence
\begin{equation}\label{inputv3:reaction-derivative}
 |\partial_r(qf-q_0F_0)|
   \leq C\epsilon_c Z^4(1+|\eta|)J .
\end{equation}
For the independent \(\mu\) derivative the same calculation gives
\begin{equation}\label{inputv3:reaction-mu}
 |\partial_\mu(qf)|\leq CZ^4P^{-1}J .
\end{equation}
Equations~\eqref{inputv3:majorant-moments}--\eqref{inputv3:reaction-mu}
can be integrated against \(|\eta-c_0|\) without a further factor
of \(Z\). This localization is essential for the stated Jacobian rate.

\emph{5. The exact leading centroid and the truncated tails.}
Since \(q_0F_0=F_0''\), the two moment identities in
Section~\ref{foundationv3:inner} and the substitution \(t=\lambda(\eta-s)\)
give
\begin{equation}\label{inputv3:ideal-centroid}
 \int_{\mathbb R}(\eta-c_0)q_0F_0\,d\eta
       =\lambda(s-c_0)+c_0 .
\end{equation}
The parts outside \([-Z,Z]\), and their \(\lambda,s\) derivatives,
are bounded by \(CZ^3e^{-3Z/5}\); this follows directly from
the two profile tails and from
\(|\partial_{\lambda,s}F_0|\leq C(1+|\eta|)W\).
They have no \(a,z,\mu,\theta\) derivatives.
Since \(Z=6\log\beta\), these tails are smaller than both
\(\epsilon_c Z\) and \(\epsilon_c Z^4\).

Integrating the bounds in Step~4 and using
\eqref{inputv3:ideal-centroid} proves
\[
 \left|\int_{-Z}^{Z}(\eta-c_0)qf\,d\eta
                   -\lambda(s-c_0)-c_0\right|
       \leq C\epsilon_c Z .
\]
The independent \(a,\lambda,s\) derivatives of the signed error inside
the absolute value are bounded by \(C\epsilon_c Z^4\), and its
\(\mu\) derivative is bounded by
\(CZ^4/P\). After the chain rule, \eqref{inputv3:mu-chain}
gives the same \(D_y\) bound; the \(\theta/Z\) derivative is zero.

\emph{6. The cold and hot centroid pieces.}
The cold theorem gives
\[
 |G_{\rm cold}|\leq C\beta Pq_c,\qquad
 |(G_{\rm cold})_a|+|(G_{\rm cold})_z|
       \leq CaZ\beta Pq_c,\qquad
 |(G_{\rm cold})_\theta|\leq C\beta Pq_c .
\]
By \eqref{inputv3:theta-scaling},
\[
 |D_yG_{\rm cold}|\leq CaZ\beta Pq_c .
\]
The hot fuel decay gives the elementary zeroth-order bound
\(|H_+|\leq CPA\). The hot derivative lemma gives
\[
 |\partial_aH_+|+|\partial_\lambda H_+|
       +|\partial_sH_+|+|\partial_\mu H_+|\leq CZPA
\]
before composing \(\mu(a,z)\). Since \(\mu=o(1)\), that
composition preserves a \(CZPA\) bound. There is no \(\theta\)
dependence.

Finally, the actual sizes
\[
 q_c\leq C\beta^{-6},\qquad A\leq C\beta^{-3.8},\qquad
 P\asymp\beta a,\qquad a\asymp Z
\]
show that
\[
 \beta Pq_c+PA=o(\epsilon_c Z),\qquad
 aZ\beta Pq_c+ZPA=o(\epsilon_c Z^4).
\]
Together with Step~5 and the exact splitting
\eqref{inputv3:centroid-split}, these prove
\eqref{inputv3:centroid-final}.

All regional maps extend \(C^1\) to a slightly larger open box:
the contraction estimates have strict slack, and the finite-interval
ODE estimates persist there. Their fuel values remain positive.
At the cold matching edge \(u^{\rm po},u^{\rm zo}>0\), by their
proved small errors, so the matching logarithms are well defined.
Thus every hypothesis used by Lemma~\ref{matchv3:closure} has been
verified. Its algebra gives the final Jacobian error
\(C\epsilon_c Z^5=o(1)\).
\end{proof}

\section{Independence of the cut and differentiation of the reference family}
\label{cutv3:section}

Write $P=P_*(a)$ in this section; it is the explicit matching scale.
An admissible cut is a number $Z$ with $|Z-6\log\beta|<1$.
The regional construction lemmas remain valid for these cuts, with
uniform constants and with $Z$ held fixed when differentiating parameters.
Indeed, their proofs use $Z\asymp\log\beta$, the cold bound
$q_-=e^\theta/(\nu P^2)=O(e^{-Z})=O(\beta^{-6})$, and
\[
 A=\vartheta(\lambda(Z-s))
 \le C e^{-0.9(Z-1)/\sqrt2}\le C\beta^{-3.8},
\]
together with fixed polynomial powers of $Z$. Changing $Z$ by a bounded
amount changes only the constants in these estimates. The smallness
conditions in the reaction-interval lemma also follow uniformly. All
parameter boxes and open neighborhoods can be enlarged by a fixed factor
before increasing the lower threshold for $\beta$.
Choose the enlargement small enough that the lower endpoint
$\lambda_{\min}$ still satisfies $6\lambda_{\min}/\sqrt 2>3.8$.

\begin{lemma}[Identification of neighboring cuts]
\label{cutv3:overlap}
Suppose the cold, hot, and middle regional construction lemmas and
Lemma~\ref{matchv3:closure} apply for every admissible cut at a fixed
sufficiently large $\beta$. For each cut, let $(f_Z,w_Z;a_Z,\mu_Z)$
be the assembled matching solution, with $f_Z=\beta\nu U_Z$.
Then this solution is independent of $Z$.

More precisely, only the following strict bounds in the regional
uniqueness classes are needed for the identification. The matched
parameters lie in the interior of their fixed matching box; the cold
correction satisfies $0\le\varphi\le1/2$; and, on the hot region,
\begin{equation}\label{cutv3:strict-hot}
 \sup_{x\ge R}x^2|w'(x)-v_a(x)|<\beta^{-1.7},\qquad
 \sup_{x\ge R}x\left|-\frac{f'(x)}{f(x)}-\rho_r(x)\right|<M,
\end{equation}
where
\[
 R=1+(Z-c_0)/P,\quad
 v_a(x)=-2a e^{ax^2/2}\int_x^\infty e^{-at^2/2}\,dt,
 \quad
 \rho_r(x)=-\frac{ax}{2\nu}
       +\sqrt{\frac{a^2x^2}{4\nu^2}+\frac{e^{w(x)}-\mu}{\nu}}.
\]
These strict bounds follow from the contractions in the regional
lemmas: the cold correction is $O(\beta q_-)=o(1)$, the hot
temperature norm is $O(P^2A/a)=o(\beta^{-1.7})$, and the hot
Riccati fixed point lies strictly inside its radius-$M$ ball.
\end{lemma}

\begin{proof}
Fix one cut $Z$ and its assembled profile, omitting the subscript $Z$.
The functions are positive in fuel, satisfy the exact steady equations
on the whole half-line, and are $C^2$ across both joins because their
values and first derivatives match. Let $\widehat Z$ be close to $Z$.
Keep $a,\mu,P$, and the Kummer-zero parameter $\eta_z$ unchanged, and set
\[
 \widehat\ell=1-(\widehat Z+c_0)/P,\qquad
 \widehat R=1+(\widehat Z-c_0)/P,\qquad
 w_* =\log(\nu P^2/2).
\]
Define the new matching parameters directly from the same functions:
\begin{equation}\label{cutv3:recut-parameters}
 \widehat\theta=w(\widehat\ell),\qquad
 \widehat\lambda=
     \exp\!\left(\frac{f(\widehat R)+w(\widehat R)-w_*}{2}\right),
 \qquad
 \widehat s=\widehat Z-
     \widehat\lambda^{-1}\vartheta^{-1}(f(\widehat R)).
\end{equation}
The inverse $\vartheta^{-1}$ is defined on $(0,\infty)$. These parameters
are continuous in $\widehat Z$ and equal the old parameters when
$\widehat Z=Z$. They therefore stay in the new matching box for all
sufficiently close cuts; its temperature center
$w_*(a_c)-c_0-\widehat Z$ also varies continuously. The new cold edge
coefficient remains $O(\beta^{-6})$ by the preceding admissible-cut
bounds. No lower bound on the size of this cut neighborhood, uniform
in $\beta$, is required.

We verify the two regional uniqueness classes, including their
infinite endpoints. Let $W'$ be the reaction-free cold derivative,
$W'(x)=2ae^{ax^2/2}\int_0^xe^{-at^2/2}\,dt$. The temperature equation
and the condition $w'(0)=0$ give, on the whole half-line,
\[
 W'(x)-w'(x)=I(x),\qquad
 I(x)=e^{ax^2/2}\int_0^xe^{-at^2/2}Le^{w(t)}f(t)\,dt\ge0.
\]
Thus the cold correction for the new edge is exactly
\[
 \widehat\varphi(x)
 =w(x)-[w(\widehat\ell)-W(\widehat\ell)+W(x)]
 =\int_x^{\widehat\ell}I(t)\,dt,
 \qquad 0\le x\le\widehat\ell.
\]
It is nonnegative. Its supremum is
$\int_0^{\widehat\ell}I$, which is continuous in $\widehat\ell$
and is at most $1/2$ at the old edge. Hence
$0\le\widehat\varphi<1$ for nearby cuts. The existing restriction
$U=f/(\beta\nu)$ satisfies the exact cold initial conditions and its
new edge temperature. Cold uniqueness identifies it with the newly
constructed cold solution.

For the hot problem, the derivative of the temperature correction is
always $w'-v_a$, independently of the chosen edge. The new correction
is its primitive vanishing at $\widehat R$. Likewise
$\sigma=-f'/f-\rho_r$ is independent of the edge. If
$\widehat R\ge R$, the two strict norms in
\eqref{cutv3:strict-hot} can only decrease by restriction. If
$\widehat R<R$, only the compact interval $[\widehat R,R]$ is added.
The radicand defining $\rho_r$ is strictly positive at $R$ and hence
on a neighborhood of $R$. The functions $x^2(w'-v_a)$ and $x\sigma$
are continuous there. Their strict bounds at $R$, together with the
unchanged bounds on $[R,\infty)$, therefore give the hot uniqueness
bounds on $[\widehat R,\infty)$ for sufficiently close cuts.

By \eqref{cutv3:recut-parameters},
\[
 \vartheta(\widehat\lambda(\widehat Z-\widehat s))
       =f(\widehat R),\qquad
 w_*-f(\widehat R)+2\log\widehat\lambda=w(\widehat R).
\]
Thus the hot boundary values are exactly those prescribed by the new
parameters. Hot uniqueness identifies the restriction of the existing
profile with the new hot solution. Their values and first derivatives
at $\widehat R$ agree, so uniqueness for the middle initial-value
problem identifies the middle pieces too. The cold identification
then shows that all four matching conditions hold at
$\widehat\ell$. The localized centroid is unchanged because it is an
integral of the same full profile over $[0,2]$. Consequently the
recut parameters solve the new five matching equations.
Lemma~\ref{matchv3:closure} identifies them with the new matching zero.

We have proved that the assembled profile is locally constant as a
function of the cut. Since the admissible-cut interval is connected,
it is constant on that interval. This proves the assertion.
\end{proof}

\begin{lemma}[The explicit parameter derivative of the matching map]
\label{cutv3:explicit-beta}
Hold $Z$ and the five matching parameters
$(\lambda,s,\eta_z,a,\theta)$ fixed, and write
$D_\beta=\beta\partial_\beta$ for this partial derivative.
The exact regional matching map satisfies
\begin{equation}\label{cutv3:beta-map}
 D_\beta\widetilde G=-e_4+\mathcal R_\beta,
 \qquad |\mathcal R_\beta|
       \le C\beta Pq_-\le Ca\beta^{-4}
       =o(\epsilon Z^5).
\end{equation}
Here $\widetilde G=(G_4,G_5,ZG_2,G_1,G_3/Z)$,
$q_-=e^\theta/(\nu P^2)=O(\beta^{-6})$, and
$\epsilon=aZ^2/P$. In particular the assumption
\eqref{matchv3:explicit-beta} follows from the regional constructions.
\end{lemma}

\begin{proof}
At fixed matching parameters, $P$ and the Kummer rate $\mu$ do not
depend on $\beta$. The equations for scaled fuel $f$ in the hot and
middle regions, their boundary data $A,w_+$, and their initial-value
data do not contain $\beta$. The hot contraction operator is itself
independent of $\beta$; the appearance of $\beta$ in its allowed ball
only supplies a smallness threshold. In a neighborhood of the fixed
parameter one can use a common ball, since the fixed point is strictly
inside its uniqueness class. Uniqueness consequently makes the hot
solution independent of $\beta$ there. Middle initial-value uniqueness
gives the same conclusion for that solution. Thus all explicit
$\beta$ dependence comes from the cold problem.

In the notation of Section~\ref{matchv3:section}, the cold data are
\[
 f^{\rm po}=\lambda_K h e^{\ell_1},\qquad
 u^{\rm po}=(1+\ell_2)/h,\qquad
 p^{\rm po}=1+\ell_3,
 \qquad \lambda_K=\beta\nu |U_K'(\xi_z)|/P.
\]
Therefore $D_\beta\log\lambda_K=1$. Since the hot and middle data
are independent of $\beta$, direct differentiation of the exact
matching definitions gives
\begin{equation}\label{cutv3:exact-beta-rows}
 \begin{aligned}
 D_\beta G_1&=-1-D_\beta\ell_1
                  -\frac{D_\beta\ell_2}{1+\ell_2},&
 D_\beta G_2&=-\frac{D_\beta\ell_2}{1+\ell_2},\\
 D_\beta G_3&=0,&
 D_\beta G_4&=-D_\beta\ell_3,\\
 D_\beta G_5&=D_\beta G_{\rm cold}.&&
 \end{aligned}
\end{equation}
For the last identity, the scaled coordinates and the physical
endpoints $0,2$ are fixed when $a,Z$ are fixed; all middle and hot
centroid terms are independent of $\beta$.
The cold construction gives
\[
 |D_\beta\ell_i|\le C\beta q_-,\qquad
 |D_\beta G_{\rm cold}|\le C\beta Pq_-.
\]
Since $P\gg Z$, insertion in \eqref{cutv3:exact-beta-rows} proves
\eqref{cutv3:beta-map}. No derivative of an asymptotic error has been
used. The estimate uses only the stated cold derivative bounds; no sharper
cancellation in the cold fuel equation is needed.
\end{proof}

\begin{corollary}[A single continuously differentiable reference family]
\label{cutv3:global-C1}
Under the regional construction and matching hypotheses above, the
assembled profile is independent of the admissible cut and has a
$C^1$ parameter branch in $\beta$. The functions $a,\mu$ are $C^1$,
and $f,w$ depend $C^1$ on $\beta$ locally uniformly in the spatial
coordinate. Put $P_b=P_*(a(\beta))$. Along this branch,
\[
 0<c\le\beta a'(\beta)\le C,\qquad
 |\beta\mu'(\beta)|\le C\mu,\qquad
 |\beta P_b'(\beta)|\le CP_b.
\]
At a locally fixed cut, the remaining matching parameters obey the
more precise derivative estimates of
Lemma~\ref{matchv3:parameter-C1}.
\end{corollary}

\begin{proof}
Fix $\beta_1$ and set $Z_1=6\log\beta_1$. For $\beta$ close to
$\beta_1$, this fixed number remains admissible. In those fixed-cut
coordinates the regional maps are jointly $C^1$, and the matching
Jacobian has a bounded inverse. Lemma~\ref{cutv3:explicit-beta} and
Lemma~\ref{matchv3:parameter-C1} therefore give a local $C^1$ branch
and the displayed parameter estimates. For each such $\beta$,
Lemma~\ref{cutv3:overlap} identifies this branch with the profile
constructed using the cut $6\log\beta$. Hence the locally fixed-cut
branches agree wherever they overlap and form one $C^1$ family.

Away from a join, parameter differentiability of $f,w$ follows from
the corresponding regional theorem after its stated coordinate
pullback. At a spatial point on a join, select another nearby
admissible cut so that the point lies strictly inside one region.
The same remains true in a neighborhood of that point and of
$\beta_1$. Cut independence identifies the functions, so regional
regularity gives the same $C^1$ dependence there. This proves local
uniform spatial dependence everywhere, including the joins.
\end{proof}

\section{Bounds and parameter regularity of the assembled profile}
\label{assemblev3:section}

We distinguish the explicit differentiable scale $P_b=P_*(a)$ from
the scale defined by the temperature maximum. All parameter derivatives
in the proof use $P_b$. No derivative of a maximum is taken.

\begin{theorem}[Estimates for an assembled regional family]
\label{assemblev3:theorem}
Let $\nu\in[1/2,1]$ and $L=\nu^{-1}$. Use the cold, middle, and hot
solutions of Theorem~\ref{coldregv3:theorem},
Lemmas~\ref{zonev3:nonlinear}--\ref{zonev3:C1}, and
Lemma~\ref{hotv3:construction}, with $Z=6\log\beta$ at each base
parameter. Proposition~\ref{inputv3:all-premises} verifies their
matching hypotheses, and Lemma~\ref{matchv3:closure} supplies the
matching zero. Identify its locally fixed-cut branches by
Lemma~\ref{cutv3:overlap}. The resulting profile solves
\[
 \nu f''-a\xi f'+(\mu-e^w)f=0,\qquad
 w''-a\xi w'+Le^wf-2a=0,
 \qquad f(0)=\beta\nu,\quad f'(0)=w'(0)=0,
\]
and its prescribed localized centroid vanishes. The fuel is positive
and has a polynomial branch at infinity; the temperature tends to
$-\infty$ logarithmically. The functions are smooth in $\xi$ and
locally $C^1$ in $\beta$ at every fixed $\xi$.

Let $P=(2e^{\max w}/\nu)^{1/2}$ and
$\eta=c_0+P(\xi-1)$. There is a fixed polynomial $N(a)$ such that
\begin{align}
 &a=2\log\beta+O(\log\log\beta),\qquad
 P=\beta a(1+O(a^{-1})),\qquad
 |P/P_b-1|\le N(a)/P_b,\label{assemblev3:scales}\\
 &\mu=a\sqrt{\frac{2a}{\pi\nu}}e^{-a/(2\nu)}
                        (1+O(a^{-1})).\label{assemblev3:mu}
\end{align}
A dot denotes $\beta\,d/d\beta$ at fixed physical $\xi$. One has
\begin{equation}\label{assemblev3:parameter-scalars}
 0<c\le\dot a\le C,
 \qquad |\dot\mu|\le C\mu,
 \qquad |\dot P_b|\le CP_b,
\end{equation}
and, writing $r=Le^wf$,
\begin{equation}\label{assemblev3:parameter-functions}
 |\dot w(\xi)|\le C(1+|\eta|_-),\qquad
 |\dot r(\xi)|\le C(1+|\eta|)r(\xi).
\end{equation}
The maps $\beta\mapsto E=e^w$ and $\beta\mapsto r$ are $C^1$
into $L^\infty([0,\infty))$.

There are fixed $\eta_h,c_h,c_f,C_f>0$ such that, for large $\beta$,
with $q_\beta=E/(\nu P^2)$,
\begin{align}
 &q_\beta(1-f)\ge c_h
       &&(\eta_h\le\eta\le\eta(2)),\label{assemblev3:H3a}\\
 &c_hP^2(1+\xi)^{-2}\le E(\xi)
                     \le C_fP^2(1+\xi)^{-2}
       &&(\xi\ge2),\label{assemblev3:H3b}\\
 &f(\xi)\le C_f e^{-c_f(\eta-\eta_h)}
       &&(\eta_h\le\eta\le\eta(2)),\label{assemblev3:H3c}\\
 &E(\xi)f(\xi)\le e^{-c_fP}(1+\xi)^{-1}
       &&(\xi\ge2).\label{assemblev3:H3d}
\end{align}

\end{theorem}

\begin{proof}
Put
\[
 \zeta=c_0+P_b(\xi-1),\qquad
 \xi_-=1+(-Z-c_0)/P_b,\qquad
 \xi_+=1+(Z-c_0)/P_b,\qquad
 \epsilon=aZ^2/P_b.
\]
At a fixed base point the cut $Z$ remains fixed while differentiating.
Constants are uniform for $\nu\in[1/2,1]$.

\emph{1. Matching, positivity, and the infinity branch.}
The first four matching equations make both functions and their
first physical derivatives agree at the two interfaces. The same
differential equations on both sides then make their second
derivatives agree. Repeated differentiation proves smoothness in
$\xi$. The fuel is positive in all three regions.
The fifth equation is exactly the chosen localized centroid, so it
gives its vanishing without a moment assumption beyond the cutoff.
The hot lemma gives $E\asymp P_b^2\xi^{-2}$, a polynomial fuel
branch, and logarithmic temperature growth. In fact
Lemma~\ref{htail:asymptotics} gives
$f\sim A_\infty\xi^{\mu/a}$ and
$E\sim B_\infty\xi^{-2}$ for positive constants
$A_\infty,B_\infty$ depending on the frozen profile.

Local parameter regularity holds for each regional solution. At a
moving interface $\xi_*(\beta)$, differentiation of the equality of
the two traces gives
\[
 (\partial_\beta f)_-+f'_-(\xi_*)\xi_*'
   =(\partial_\beta f)_++f'_+(\xi_*)\xi_*'.
\]
The spatial derivatives already agree, so the parameter derivatives
agree as well. The same argument applies to $w$. Thus the pieces
give joint local $C^1$ regularity, including at the interfaces.
Lemma~\ref{cutv3:overlap} makes these local branches a single family.

\emph{2. The scales and the maximum.}
The matching estimates give
\[
 |a-a_c|+|\lambda-1|\le C\epsilon,
 \qquad |s|+|\eta_z-c_0|+|\theta-\theta_c|
                              \le C\epsilon Z.
\]
The scalar matching lemma therefore gives
$a=2\log\beta+O(\log\log\beta)$ and
$P_b=\beta a(1+O(a^{-1}))$.
Since $\xi_z=1+(\eta_z-c_0)/P_b$, the scalar first-zero estimate
with $b=\xi_z\sqrt{a/\nu}$ yields
\[
 \mu=a\sigma(b)=a\sqrt{\frac{2a}{\pi\nu}}
       e^{-a/(2\nu)}(1+O(a^{-1})),
\]
because $a|\xi_z-1|=O(a\epsilon Z/P_b)=o(a^{-1})$.

Let $w_*=\log(\nu P_b^2/2)$. On the reaction interval,
$w=w_*-f+d$, $f>0$, and
$|d-2\log\lambda|\le C\epsilon$, so $w\le w_*+C\epsilon$.
At its hot endpoint,
$w(\xi_+)=w_*-A+2\log\lambda\ge w_*-C\epsilon$, since
$A=o(\epsilon)$. The hot temperature is decreasing, and therefore
never exceeds this endpoint value. On the cold region,
$w\le\theta+C\beta q$ with
$\theta=w_*(a_c)-c_0-Z+O(\epsilon Z)$, so that region also
satisfies $w\le w_*+C\epsilon$. The maximum exists because
$w\to-\infty$. Consequently
\[
 |\max w-w_*|\le C\epsilon,
 \qquad P/P_b=1+O(\epsilon).
\]
Since $Z=O(a)$, the error is a fixed polynomial in $a$ divided
by $P_b$. This proves \eqref{assemblev3:scales}--\eqref{assemblev3:mu}.

\emph{3. Matching velocities.}
At fixed $Z$, Lemma~\ref{cutv3:explicit-beta} verifies
\eqref{matchv3:explicit-beta} for the constructed regional maps.
Lemma~\ref{matchv3:parameter-C1} and Corollary~\ref{cutv3:global-C1}
therefore give
\begin{equation}\label{assemblev3:velocities}
 |\dot\lambda|+|\dot s|+|\dot\eta_z|\le C\epsilon Z^5,
 \quad 0<c\le\dot a\le C,
 \quad |\dot\theta|\le C,
 \quad |\dot\mu|\le C\mu.
\end{equation}
Also $|\dot P_b/P_b|\le C$ because $P_b'/P_b=O(1)$.
All products $\epsilon Z^k$ appearing below tend to zero for
each fixed $k$, by $P_b\asymp\beta a$ and $Z\asymp a$.

\emph{4. The cold parameter bounds at fixed physical position.}
In the cold representation write
\[
 w=w_\theta+\varphi,
 \qquad f=\beta\nu U_K e^\chi,
 \qquad d_c(\xi)=W(\xi_-)-W(\xi)\ge0.
\]
The cold construction proved, at fixed physical $\xi$,
\[
 |\partial_aw_\theta|\le C(Z+d_c),\qquad
 |\partial_a\log U_K|+|\partial_{\eta_z}\log U_K|\le Ca.
\]
Its correction derivatives are initially in the coordinate
$x=\xi/\xi_-$. Passing to fixed $\xi$ adds
$-(\dot\xi_-/\xi_-)\xi\partial_\xi$.
Here $|\dot\xi_-|\le CZ/P_b$,
$\varphi'=-I$ with $|I|\le C\beta P_bq$, and
$\chi'=\psi$ with $|\psi|\le CP_bq$.
These transport contributions are bounded respectively by
$C\beta Zq$ and $CZq$. Together with the cold derivative bounds
and \eqref{assemblev3:velocities}, they give
\[
 |\dot\varphi|\le CaZ\beta q=o(1),\qquad
 |\dot\chi|\le CaZq=o(1).
\]
Thus
$|\dot w|\le C(Z+d_c)$ and
$|\dot f/f|\le Ca$ on the cold region.
Since $W'\le P_b$ for $0\le\xi\le\xi_-<1$,
\[
 d_c\le P_b(\xi_--\xi),\qquad
 Z+d_c\le C(1+|\zeta|),\qquad \zeta\le-Z,
\]
and $a\asymp Z$. This proves the desired cold bounds for
$\dot w$ and $\dot r/r=\dot w+\dot f/f$.

\emph{5. Parameter bounds on the reaction interval.}
At fixed $\xi$, the explicit inner coordinate has velocity
\begin{equation}\label{assemblev3:coordinate-transport}
 \dot\zeta=(\dot P_b/P_b)(\zeta-c_0),
 \qquad |\dot\zeta|\le C(1+|\zeta|).
\end{equation}
Let $F_0=\vartheta(\lambda(\zeta-s))$ and
$W_0=|\vartheta'(\lambda(\zeta-s))|$.
The nonlinear phase estimate and boundedness of
$\vartheta'/\vartheta$ imply $f\asymp F_0$, hence
$W_0\le Cf$. The differentiated interval estimates and
\eqref{assemblev3:velocities} give, before adding coordinate
transport,
\[
 |\dot f|_{\zeta\ \mathrm{fixed}}
 \le C\left[\epsilon Z^4+\mu Z^4/P_b
                   +\epsilon Z^5(1+|\zeta|)\right]W_0=o(1)W_0,
 \qquad |\dot d|_{\zeta\ \mathrm{fixed}}=o(1).
\]
The spatial estimates $|f_\zeta|\le CW_0$ and
$|d_\zeta|\le C\epsilon/Z$ then yield
\[
 |\dot f|\le C(1+|\zeta|)W_0,
 \quad |\dot f/f|\le C(1+|\zeta|),
 \quad |\dot w|\le C[1+(1+|\zeta|)W_0].
\]
For $\zeta\ge0$, $W_0\le Ce^{-c\zeta}$, uniformly in the
matching parameters; for $\zeta\le0$, $W_0\le C$.
It follows that $|\dot w|\le C(1+|\zeta|_-)$, and then
$|\dot r/r|\le C(1+|\zeta|)$ throughout the middle region.

\emph{6. Parameter bounds on the hot half-line.}
The hot proof supplies the following bounds in $y=\xi-\xi_+$,
for each regional parameter $j=a,\mu,\lambda,s$:
\[
 |w_j|+\xi|w_j'|\le C,
 \qquad |r_j|/r\le C[Z+P_b\log(\xi/\xi_+)].
\]
These are the bounds preceding and following
\eqref{hotv3:rhoparameter}; they hold for the full derivative of
the hot fixed point, since $\|\omega_j\|_*=o(1)$.
Passing to a fixed physical point adds
$-\dot\xi_+\partial_\xi$. Here
$|\dot\xi_+|\le CZ/P_b$, $|w'|\le C/\xi$, and
$|r'/r|=|w'-\rho|\le CP_b/\xi$.
Consequently
\[
 |\dot w|\le C,
 \qquad |\dot r|/r\le C[Z+P_b\log(\xi/\xi_+)].
\]
Since $\xi_+\ge1$ and
$\zeta=Z+P_b(\xi-\xi_+)$, the last bracket is at most
$C(1+\zeta)$. Finally $P/P_b\to1$ implies
\[
 1+|\zeta|\asymp1+|\eta|,
 \qquad 1+|\zeta|_-\asymp1+|\eta|_-.
\]
This proves \eqref{assemblev3:parameter-functions} globally.

\emph{7. The hot assumptions for the adjoint argument.}
Choose a fixed $\eta_h$ sufficiently large that
$\vartheta(\eta_h/3)<1/8$. Since
$\lambda\to1$, $s\to0$, the phase error tends to zero, and
$P/P_b\to1$, one has $f\le1/4$ on the reaction portion with
$\eta\ge\eta_h$. There
\[
 q_\beta=(P_b/P)^2\tfrac12e^{d-f}\ge c>0.
\]
On $[\xi_+,2]$, the hot estimates give
$E\ge cP_b^2$ and $f\le A<1/4$. These prove
\eqref{assemblev3:H3a}. Equation~\eqref{assemblev3:H3b} is the
hot temperature estimate and the equivalence of $P$ and $P_b$.

On the reaction portion, the exponential tail of $\vartheta$ and
the phase estimate give $f\le Ce^{-c\eta}$ for $\eta\ge\eta_h$.
On the hot portion, use
$f\le A e^{-cP_b(\xi-\xi_+)}$ and
$A\le Ce^{-cZ}$. Since $\eta(\xi_+)\asymp Z$ and
$\eta-\eta(\xi_+)=P(\xi-\xi_+)$, decreasing the positive
constant $c_f$ if necessary proves \eqref{assemblev3:H3c}.
In particular $f(2)\le Ce^{-cP}$. For $\xi\ge2$,
Lemma~\ref{htail:comparison} and \eqref{assemblev3:H3b} give
$Ef\le CP^2e^{-cP}(\xi/2)^{\mu/a}(1+\xi)^{-2}$.
Since $\mu/a<1$, decreasing $c_f$ gives \eqref{assemblev3:H3d}.

\emph{8. Uniform parameter tails and $L^\infty$ regularity.}
Fix a compact parameter interval $J$ in the large-$\beta$ range.
The hot bounds and $\mu/a\le1/4$ give
\[
 E(\xi;\beta)\le C_J\xi^{-2},\qquad
 r(\xi;\beta)\le C_J\xi^{-2+1/4},
 \qquad \xi\ge2,\quad\beta\in J.
\]
The global derivative bounds therefore imply
\[
 |\dot E(\xi;\beta)|\le C_J\xi^{-2},\qquad
 |\dot r(\xi;\beta)|\le C_J\xi^{-1+1/4}.
\]
Both derivatives tend to zero at infinity uniformly on $J$.
On compact spatial intervals their continuity follows from the
regional $C^1$ maps and the interface argument in Step 1.
Splitting the spatial domain into a compact interval and its tail
proves continuity of the derivatives in $L^\infty$. Applying the
pointwise fundamental theorem of calculus in $\beta$ and this
$L^\infty$ continuity proves differentiability into $L^\infty$.
\end{proof}

\section{Reaction moments and tails on logarithmic strips}
\label{extcutv4:section}

Use the family constructed in Theorem~\ref{assemblev3:theorem}, with
$\nu\in[1/2,1]$. Its construction cut remains
$Z_0=6\log\beta$ throughout this section. Define
\[
 \begin{gathered}
 P=(2e^{\max w}/\nu)^{1/2},\quad
 \eta=c_0+P(x-1),\quad x(\eta)=1+(\eta-c_0)/P,\\
 q_\beta(\eta)=\frac{e^{w(x(\eta))}}{\nu P^2},\quad
 f_\beta(\eta)=f(x(\eta)).
 \end{gathered}
\]
Set $q=\tfrac12e^{-\vartheta}$ and $V=q\vartheta$.
The actual reaction potential is $V_\beta=q_\beta f_\beta$,
extended by zero for $\eta<c_0-P$. All primes in this section,
when applied to functions of $\eta$, mean differentiation with
respect to $\eta$, not to the physical variable $x$.

\begin{lemma}[Relative comparison on every fixed logarithmic strip]
\label{extcutv4:relative}
For each fixed $K>0$ there is a polynomial $N_K(a)$ such that,
for all sufficiently large $\beta$,
\begin{align}
 \sup_{|\eta|\le K\log P}
 \left(\left|\frac{q_\beta}{q}-1\right|
       +\left|\frac{f_\beta}{\vartheta}-1\right|
       +\left|\frac{f_\beta'}{\vartheta'}-1\right|\right)
       &\le\frac{N_K(a)}P,\label{extcutv4:ratios}\\
 \sup_{|\eta|\le K\log P}
 \left(\left|\partial_\eta\log\frac{q_\beta}{q}\right|
       +\left|\partial_\eta\log\frac{f_\beta}{\vartheta}\right|\right)
       &\le\frac{N_K(a)}P.\label{extcutv4:logderivatives}
\end{align}
In particular,
\begin{equation}\label{extcutv4:sqrt}
 \sup_{|\eta|\le K\log P}
 \left|\frac{\sqrt{V_\beta}}{\sqrt V}-1\right|
       \le\frac{N_K(a)}P,
 \qquad
 |q_\beta'-q'|\le\frac{N_K(a)}Pq
       \quad(|\eta|\le K\log P).
\end{equation}

\end{lemma}

\begin{proof}
First work with the explicit scale $P_b=P_*(a)$ and coordinate
$\zeta=c_0+P_b(x-1)$. Write
$\bar q=e^w/(\nu P_b^2)$ and $w_*=\log(\nu P_b^2/2)$.
All occurrences of $\delta$ below denote quantities bounded by
some fixed polynomial in $a$ divided by $P_b$. Increasing that
polynomial a finite number of times is harmless. The comparisons
$a\asymp\log\beta\asymp\log P_b$ and $P_b\asymp\beta a$
are uniform in $\nu$. In particular a fixed power of $\log P_b$
can be absorbed in the polynomial. Fix a number $B>K+2$.

The ideal profile identity
$\vartheta'=-\sqrt{1-(1+\vartheta)e^{-\vartheta}}$ gives
\begin{equation}\label{extcutv4:idealbounds}
 |\vartheta'|\le1,\quad
 |(\log\vartheta)'|+|(\log|\vartheta'|)'|\le C,
 \quad |\vartheta''|\le C.
\end{equation}
Its cold and hot expansions give
\[
 \vartheta(t)=c_0-t+O((1+|t|)e^t),\quad
 \vartheta'(t)=-1+O((1+|t|)e^t)\quad(t\to-\infty),
\]
and
\begin{equation}\label{extcutv4:idealhot}
 \vartheta(t)\asymp e^{-t/\sqrt2},\qquad
 -\frac{\vartheta'(t)}{\vartheta(t)}
       =\frac1{\sqrt2}+O(\vartheta(t))\quad(t\to\infty).
\end{equation}
The last relation follows directly by expanding the square root
in the profile identity at $\vartheta=0$.

\emph{The original middle interval.}
Matching gives
$|\lambda-1|\le C\epsilon$ and $|s|\le C\epsilon Z_0$, where
$\epsilon=aZ_0^2/P_b$. The reaction-interval estimates give
\[
 f=\vartheta(t),\quad
 t=\lambda(\zeta+\Delta(\zeta)-s),\quad
 |\Delta|\le C\epsilon Z_0,\quad
 w=w_*-f+d,
\]
\[
 |d-2\log\lambda|\le C\epsilon,\quad
 |d_\zeta|\le C\epsilon/Z_0,\quad
 f_\zeta=-e^{d/2}\sqrt{1-(1+f)e^{-f}}(1+O(\epsilon)).
\]
Thus $|t-\zeta|\le C\epsilon Z_0=\delta$ on
$|\zeta|\le Z_0$. Equations~\eqref{extcutv4:idealbounds} show
\[
 f/\vartheta(\zeta)=1+O(\delta),\qquad
 f_\zeta/\vartheta'(\zeta)=1+O(\delta),\qquad
 |f-\vartheta(\zeta)|\le C\delta.
\]
Since
$\log(\bar q/q(\zeta))=d-f+\vartheta(\zeta)$, its absolute
value is $O(\delta)$, and its derivative is
$d_\zeta-f_\zeta+\vartheta'(\zeta)=O(\delta)$.
The logarithmic fuel derivative difference is also $O(\delta)$,
by the two fuel ratios and the boundedness of
$\vartheta'/\vartheta$. This proves all assertions on the middle.

\emph{The extended cold interval.}
For $-B\log P_b\le\zeta\le-Z_0$, the cold construction gives
\[
 f=\lambda_K y(t)e^\chi,\qquad t=z-\zeta,
 \quad |\lambda_K-1|+|z-c_0|\le\delta,
 \quad 0\le\chi\le Cq_c,
 \quad |\chi_\zeta|\le Cq_c,
\]
where $q_c\le C\beta^{-6}$ and
\[
 y''=-\left(\frac{ax_z}{\nu P_b}
               -\frac{at}{\nu P_b^2}\right)y'
            -\frac{\mu}{\nu P_b^2}y,
 \qquad y(0)=0,\quad y'(0)=1.
\]
Here $0\le t\le C_Ba$. Integrating this equation and using a
continuity bootstrap gives
\[
 y'(t)=1+O_B(at/P_b),\qquad
 y(t)=t\bigl(1+O_B(at/P_b)\bigr).
\]
Indeed an initial bound $|y'|\le2$, $|y|\le2t$ gives a
strictly improved derivative bound on this interval; the terms
containing $P_b^{-2}$ are smaller since $\mu\le Ca$.
Comparison with the cold expansions in
\eqref{extcutv4:idealbounds} proves both fuel ratios with error
$\delta$. The term $y\chi_\zeta$ in $f_\zeta$ is bounded by
$C_Ba\beta^{-6}$ and is harmless.

For the temperature, the exact cold representation is
$w'=W'-I$, with the primes here denoting physical derivatives,
and
\[
 \frac{W'(x)}{P_b}
 =e^{a(x^2-1)/2}
   \frac{\int_0^x e^{-at^2/2}\,dt}{\int_0^1e^{-at^2/2}\,dt}
 =1+O_B\left(\frac{a(1+|\zeta|)}{P_b}\right),
 \qquad |I|/P_b\le C\beta q_c.
\]
These estimates hold throughout the extended logarithmic cold
interval. Hence $w_\zeta=1+O(\delta)$ there. As
$\vartheta'(\zeta)=-1+O_B(a\beta^{-6})$,
\[
 \partial_\zeta\log(\bar q/q(\zeta))
       =w_\zeta+\vartheta'(\zeta)=O(\delta).
\]
The value of this logarithm is $O(\delta)$ at $\zeta=-Z_0$,
as already proved. Integrating over an interval of length
$O_B(a)$ keeps it polynomial-over-$P_b$. This proves the cold
relative value and derivative assertions. The fuel logarithmic
derivative follows from its two ratios as in the middle case.

\emph{The extended hot interval.}
For $Z_0\le\zeta\le B\log P_b$, let
$R=1+(Z_0-c_0)/P_b$ and $A=f(R)$.
The matched edge data give
\[
 A=\vartheta(\lambda(Z_0-s)),\quad
 w(R)=w_*+2\log\lambda-A,\quad A\le C\beta^{-3.8}.
\]
The hot construction gives $|w'(x)|\le C/x$, in the physical
coordinate, and the exact Riccati representation
\begin{equation}\label{extcutv4:hotriccati}
 -\frac{f_\zeta}{f}
 =\sqrt{\left(\frac{ax}{2\nu P_b}\right)^2
                   +\bar q-\frac{\mu}{\nu P_b^2}}
       -\frac{ax}{2\nu P_b}+\frac{\sigma(x)}{P_b},
 \qquad |\sigma(x)|\le C/x.
\end{equation}
On this logarithmic interval, $x=1+O_B(a/P_b)$.
Integration of the temperature derivative therefore gives
$w-w_*=O(\delta)$, so $\bar q=1/2+O(\delta)$.
Equation~\eqref{extcutv4:hotriccati} now gives
\[
 -f_\zeta/f=1/\sqrt2+O(\delta).
\]
The ideal logarithmic slope in \eqref{extcutv4:idealhot} has the
same estimate, because
$\vartheta(\zeta)\le C\beta^{-3\sqrt2}$ for $\zeta\ge Z_0$.
At $Z_0$, the ratio $f/\vartheta$ is $1+O(\delta)$ by the exact
edge value and the matching bounds. Integrating the logarithmic
slope difference over length $O_B(a)$ proves
$f/\vartheta=1+O(\delta)$ on the entire extended hot interval.
Both negative logarithmic slopes are bounded away from zero,
so also $f_\zeta/\vartheta'=1+O(\delta)$.
Finally $\bar q/q=1+O(\delta)$ and
\[
 \partial_\zeta\log(\bar q/q)
       =w_\zeta+\vartheta'=O(P_b^{-1})+O(A)=O(\delta).
\]
This completes all explicit-scale estimates.

\emph{The maximum-defined scale and the matched translation.}
By the assembly estimate $\rho=P/P_b=1+O(N(a)/P_b)$, and
\[
 \zeta=c_0+\rho^{-1}(\eta-c_0),\quad
 |\zeta-\eta|\le\frac{N(a)}{P_b}(1+|\eta|),\quad
 q_\beta=\rho^{-2}\bar q,\quad
 \partial_\eta=\rho^{-1}\partial_\zeta.
\]
The fixed strip $|\eta|\le K\log P$ lies in
$|\zeta|\le B\log P_b$ for large $\beta$.
The logarithms of $q$, $\vartheta$, and $|\vartheta'|$ have
bounded first derivatives; the derivative of $\log q=-\vartheta-
\log2$ is Lipschitz by \eqref{extcutv4:idealbounds}.
The derivative of $\log\vartheta$ is also globally Lipschitz:
its derivative is $q-F(\vartheta)/\vartheta^2$, which is bounded,
where $F(s)=1-(1+s)e^{-s}$.
The coordinate displacement and the constant scaling factors
therefore add only a polynomial-over-$P$ error to every proved
ratio and derivative estimate. The shift $s$ and the cold first
zero $z$ have already been included through the matching bounds;
there is no unaccounted translation. This proves
\eqref{extcutv4:ratios}--\eqref{extcutv4:logderivatives}.
The square-root estimate follows by multiplication of the two
positive ratios. For the remaining derivative estimate use
$q_\beta'=q_\beta[-\vartheta'+O(N_K/P)]$ and
$q'=-q\vartheta'$, with $|\vartheta'|\le1$.
\end{proof}

For the constructed family, \eqref{extcutv4:ratios} also gives the absolute
estimate on the same strip. Indeed, $q\le1/2$ and
$\vartheta(\eta)\le1+|\eta|$ by $|\vartheta'|\le1$, so
\begin{equation}\label{profile:bridge-result}
 |q_\beta(\eta)-q(\eta)|+|f_\beta(\eta)-\vartheta(\eta)|
 \le \frac{C N_K(a)}P(1+|\eta|),\qquad |\eta|\le K\log P .
\end{equation}

\begin{lemma}[Arbitrarily small reaction tails at extended cuts]
\label{extcutv4:tails}
For every prescribed $N>0$ one can choose a fixed $K=K_N$ such
that, with $J_K=[-K\log P,K\log P]$, for all sufficiently large
$\beta$,
\begin{align}
 \int_{\mathbb R\setminus J_K}V_\beta(\eta)\,d\eta
     &\le P^{-N},\qquad
 \int_{\mathbb R}V_\beta(\eta)\,d\eta\le C,
       \label{extcutv4:mass-tail}\\
 \sup_{0\le x\le x(-K\log P)}e^{w(x)}
     &\le P^{-N}.\label{extcutv4:cold-suppression}
\end{align}
More explicitly, for every fixed sufficiently large $K$,
\begin{equation}\label{extcutv4:explicit-tails}
 \int_{\eta<-K\log P}V_\beta\,d\eta\le CP^{2-K},\qquad
 \int_{\eta>K\log P}V_\beta\,d\eta\le CP^{-K/\sqrt2},\qquad
 \sup_{x\le x(-K\log P)}e^w\le CP^{2-K}.
\end{equation}
One may take any fixed
$K>\max\{10,N+3,\sqrt2(N+1)\}$ and then increase the lower
threshold on $\beta$.
The family also has the global coefficient bounds
\begin{equation}\label{extcutv4:global-coefficients}
 0\le E(x)\le\frac{CP^2}{(1+x)^2},\qquad
 q_\beta(\eta)\ge c_h>0
       \quad(\eta_h\le\eta\le\eta(2)),\qquad \mu\le1,
\end{equation}
for fixed $\eta_h,c_h$, with $a\asymp\log P$.
\end{lemma}

\begin{proof}
Take $K>10$. For large $\beta$ the cold and hot endpoints of
$J_K$ lie strictly outside the construction interval
$[-Z_0,Z_0]$ in the explicit coordinate.
At the cold endpoint $x_c=x(-K\log P)$,
Lemma~\ref{extcutv4:relative} and the ideal cold tail give
$q_\beta(-K\log P)\le CP^{-K}$.
On the cold region the representation is
$w=w_\theta+\varphi$, with $w_\theta'=W'\ge0$ and
$0\le\varphi\le C\beta q_c=o(1)$. Thus for $0\le x\le x_c$,
\[
 w(x)\le w(x_c)+C\beta q_c,
 \qquad q_\beta(\eta(x))\le CP^{-K}.
\]
Here and only here $q_c$ denotes the construction edge parameter,
which is bounded by $C\beta^{-6}$.
The cold fuel obeys $f\le C\beta\le CP$, and the whole physical
cold interval has inner-coordinate length at most $CP$.
This proves the first and third bounds of
\eqref{extcutv4:explicit-tails}.

At the hot endpoint $x_h=x(K\log P)$,
Lemma~\ref{extcutv4:relative} gives
$f(x_h)\le CP^{-K/\sqrt2}$. On $[x_h,2]$ the hot Riccati
bound has $-f'/f\ge cP$ in physical coordinates, and
$q_\beta\le C$. Therefore
\[
 f(x)\le f(x_h)e^{-cP(x-x_h)},\qquad
 \int_{K\log P}^{\eta(2)}V_\beta\,d\eta\le Cf(x_h).
\]
For $x\ge2$ the hot power comparison gives
$f(x)\le f(2)(x/2)^p$, where $p=\mu/a\le1/4$, and
$q_\beta(\eta(x))\le Cx^{-2}$. Consequently
\[
 \int_{\eta(2)}^\infty V_\beta\,d\eta
 \le CPf(2)\int_2^\infty x^{-2+p}\,dx
 \le CPf(x_h)e^{-cP(2-x_h)}\le Cf(x_h).
\]
This proves the hot bound. The stated choice of $K$ absorbs the
fixed constants and proves arbitrary inverse powers in
\eqref{extcutv4:mass-tail}--\eqref{extcutv4:cold-suppression}.
On $J_K$ the relative estimate bounds $V_\beta$ by $2V$ for
large $\beta$, and $\int_{\mathbb R}V=1$. Together with the
proved tails this gives the global mass bound.
Finally \eqref{extcutv4:global-coefficients} follows from the
regional coefficient bounds and the assembled hot lower bound
$q_\beta(1-f_\beta)\ge c_h$; the scalar matching estimates give
$\mu\to0$ and $a\asymp\log P$.
\end{proof}

\subsection{Reaction moments}\label{momv4:section}
Write $q_0=q$, $\rho=P/P_b$ and $\xi=x(\eta)$.
\begin{proposition}[The spectral moment inputs]
\label{momv4:theorem}
For the family of Theorem~\ref{assemblev3:theorem},
\begin{align}
 &\int_{c_0-P}^{\infty}q_\beta f_\beta\,d\eta\longrightarrow1,
 \label{momv4:mass}\\
 &\int_{c_0-P}^{P/2}\eta^4q_\beta f_\beta\,d\eta
       \longrightarrow\int_{\mathbb R}\eta^4q_0\vartheta\,d\eta,
 \label{momv4:fourth}\\
 &\int_{c_0-P}^{0}(1+|\eta|)^2
                    |q_\beta(\eta)-q_0(\eta)|\,d\eta
          +\int_{-\infty}^{c_0-P}(1+|\eta|)^2q_0(\eta)\,d\eta
       \longrightarrow0.\label{momv4:cold}
\end{align}
In addition, for large $\beta$,
\begin{equation}\label{momv4:hot}
 q_\beta\ge\frac19\quad(0\le\eta\le P),\qquad
 \int_0^\infty q_\beta\,d\eta\le CP,\qquad
 P^2\int_{P/2}^\infty q_\beta f_\beta\,d\eta=o(1).
\end{equation}
For each prescribed $B>0$ there is a fixed $K_B$ such that
\begin{equation}\label{momv4:cold-tail}
 \sqrt{e^w}+\sqrt{Le^wf}\le P^{-B}
 \quad\text{if }0\le\xi\le1-\frac{K_B\log P}{P}.
\end{equation}
\end{proposition}

\begin{proof}
Take $N>2B+6$ and $K$ as in Lemma~\ref{extcutv4:tails}.
On $J_K$, \eqref{extcutv4:ratios} gives relative errors
$O(N_K(a)/P)$ for $q_\beta$ and $V_\beta$ compared to $q$ and $V$.
The latter functions have exponential decay at the cold end, and
$V$ decays exponentially at the hot end. Thus on $J_K$ the errors
in the three integrals tend to zero. By \eqref{extcutv4:mass-tail}
the complementary mass is at most $P^{-N}$, and the complementary
contribution to the truncated fourth moment is at most $CP^{4-N}$.
This also gives the last assertion of \eqref{momv4:hot}.
On $[c_0-P,-K\log P]$, \eqref{extcutv4:cold-suppression} gives
$q_\beta\le CP^{-2-N}$, so the weighted integral there is $O(P^{1-N})$.
Together with the limiting cold tail this proves \eqref{momv4:cold}.
Since $f\le CP$ on this cold interval, the same suppression proves
\eqref{momv4:cold-tail} with $K_B=K+1$.

For $\eta\ge0$ in the matching interval,
\eqref{extcutv4:ratios} gives $q_\beta\ge(2e)^{-1}-o(1)$, increasing
$K$ if needed. At the hot edge let $R=\xi_+$.
On $[R,\infty)$, the exact representation $w=W+\omega$
and the inequalities $v_a\ge-2/\xi$, $\omega\ge0$ imply
\[
 q_\beta(\eta(\xi))
 \ge \rho^{-2}\frac{\lambda^2e^{-A}}2\left(\frac R\xi\right)^2.
\]
For $0\le\eta\le P$ one has $\xi\le2+|c_0|/P$;
the right side is at least $1/8-o(1)$ on its hot portion.
Consequently $q_\beta\ge1/9$ throughout this interval for
large $\beta$. The bound $q_\beta\le C(1+\xi)^{-2}$ in
\eqref{extcutv4:global-coefficients} and $d\eta=P\,d\xi$
give the integral estimate in \eqref{momv4:hot}.
\end{proof}

\proofdivision{The spectrum at a fixed profile}\label{div:spectrum}
\section{The exact scalar fuel pole in both Gaussian spaces}
\label{fuelv4:section}

We take complex Hilbert space inner products to be linear in the second argument.
Fix $\nu\in[1/2,1]$, $a>0$, and $0<\mu<a/2$. Let $E$ be a
bounded nonnegative continuous function with $E(x)=O(x^{-2})$ as
$x\to\infty$. Suppose $f>0$ is a classical solution of
\[
 \nu f''-axf'+(\mu-E)f=0,\qquad f'(0)=0,
\]
with $f,f'$ of at most polynomial growth. These hypotheses hold for
the constructed reference profile. Write
\[
 \begin{gathered}
 m_\nu=e^{-ax^2/(2\nu)},\quad m=e^{-ax^2/2},\quad
 X_\nu=L^2(m_\nu\,dx),\quad X=L^2(m\,dx),\\
 T=\nu\partial_x^2-ax\partial_x+\mu-E.
 \end{gathered}
\]
For either weight, take the maximal differential domain with the
Neumann condition at zero. Equivalently this is the closed
Ornstein--Uhlenbeck domain with the bounded multiplier $\mu-E$ added.
The domain assertion is justified below rather than presumed in the
transfer between weights.

\begin{theorem}[Scalar pole, gap, and common-weight residue]
\label{fuelv4:theorem}
The realizations $T_\nu$ on $X_\nu$ and $T_m$ on $X$ are closed and
have compact resolvent. They have the same spectrum, with the same
algebraic multiplicities. Every eigenvalue is real and simple, the
largest is zero, and, with the eigenvalues numbered from zero,
\[
 0=\lambda_0>\lambda_1>\lambda_2>\cdots,\qquad
 \lambda_n\le-2an+\mu\quad(n\ge1).
\]
In particular there is no scalar fuel pole other than zero in
$|z|<2a-\mu$.

The residue of $(z-T_m)^{-1}$ at zero is exactly
\begin{equation}\label{fuelv4:residue}
 (\mathsf P_f g)(x)
   =f(x)\frac{\int_0^\infty g(t)f(t)m_\nu(t)\,dt}
                  {\int_0^\infty f(t)^2m_\nu(t)\,dt}.
\end{equation}
As an operator on the common space, its norm is
\begin{equation}\label{fuelv4:residue-norm}
 \|\mathsf P_f\|_{X\to X}
 =\frac{\|f\|_X\,
       \|f m_\nu/m\|_X}{\|f\|_{X_\nu}^2}.
\end{equation}
If the constructed profile bounds
\begin{equation}\label{fuelv4:core-input}
 c\beta\le f(x)\quad(0\le x\le a^{-1/2}),\qquad
 f(x)\le C\beta(1+x)^{1/4}\quad(x\ge0)
\end{equation}
hold, with $a\ge1$, then
$\|\mathsf P_f\|_{X\to X}\le C_1$, uniformly in large $\beta$ and
$\nu\in[1/2,1]$.

In the natural fuel space,
\begin{equation}\label{fuelv4:natural-resolvent}
 (z-T_\nu)^{-1}=z^{-1}\mathsf P_f+\mathsf R_\nu(z),
 \qquad \|\mathsf R_\nu(z)\|_{X_\nu\to X_\nu}\le a^{-1}
 \quad(0<|z|\le a/2).
\end{equation}
The same pole decomposition holds on $X$, with a holomorphic regular
part on $|z|<2a-\mu$.
\end{theorem}

\begin{proof}
\emph{1. The natural realization and its gap.}
Multiplication by $\sqrt{m_\nu}$ is unitary from $X_\nu$ to
$L^2(0,\infty)$ and transforms $-T_\nu$ into
\[
 H_\nu=-\nu\partial_x^2+\frac{a^2x^2}{4\nu}-\frac a2+E-\mu,
 \qquad v'(0)=0.
\]
This is the Neumann harmonic oscillator plus a bounded real
multiplier. It is self-adjoint with compact resolvent on
\[
 \{v\in H^2(0,\infty):x^2v\in L^2, v'(0)=0\}.
\]
The exact profile equation and polynomial growth show that $f$ lies
in its physical differential domain and $T_\nu f=0$.

For a smooth compactly supported $u$ on the half-line, the
Neumann condition $f'(0)=0$ and one integration by parts give the
exact ground-state identity
\begin{equation}\label{fuelv4:ground-form}
 \nu\int m_\nu|u'|^2+\int(E-\mu)m_\nu|u|^2
   =\nu\int m_\nu f^2\left|(u/f)'\right|^2\ge0.
\end{equation}
No boundary condition on $u(0)$ is needed for this form identity.
Approximation in the oscillator form norm extends nonnegativity to
the full form domain. The eigenfunction $f$ has eigenvalue zero,
so zero is the lowest eigenvalue of $H_\nu$. Its eigenspace is
one-dimensional: alternatively use the equality case in
\eqref{fuelv4:ground-form}, or uniqueness of the scalar initial-value
problem with $u'(0)=0$. The same initial-value argument makes every
Neumann eigenvalue geometrically simple; self-adjointness makes it
algebraically simple as well.

The reaction-free Neumann oscillator
$-\nu\partial_x^2+a^2x^2/(4\nu)-a/2$ has eigenvalues $2an$,
$n=0,1,\ldots$, given by the even Hermite functions. Since $E\ge0$,
its forms satisfy $H_\nu\ge H_{\nu,0}-\mu$. The min--max principle
therefore gives $\lambda_n(H_\nu)\ge2an-\mu$. This proves the stated
gap for $T_\nu=-H_\nu$ and, by the spectral theorem,
\eqref{fuelv4:natural-resolvent}.

\emph{2. The common-weight domain and compact resolvent.}
Multiplication by $\sqrt m$ transforms $-T$ into the differential
expression
\begin{equation}\label{fuelv4:common-conjugate}
 H_m=-\nu\partial_x^2+b x\partial_x+c x^2-\nu a/2+E-\mu,
 \qquad b=a(1-\nu),\quad c=a^2(2-\nu)/4.
\end{equation}
Let $H_0=-\nu\partial_x^2+cx^2$ with its Neumann oscillator domain
$D_0$. For $v\in D_0$, integration by parts gives
\[
 \|H_0v\|^2=\nu^2\|v''\|^2+c^2\|x^2v\|^2
                 +2\nu c\|xv'\|^2-2\nu c\|v\|^2.
\]
Cauchy's inequality applied to
$\langle-v'',x^2v\rangle$ gives
\[
 \nu^2\|v''\|^2+c^2\|x^2v\|^2
       \ge2\nu c(\|xv'\|^2-\|v\|^2),
\]
and hence
\begin{equation}\label{fuelv4:drift-relative}
 \|xv'\|\le\frac{\|H_0v\|}{2\sqrt{\nu c}}+\|v\|.
\end{equation}
The drift has relative $H_0$ bound
\[
 \frac{b}{2\sqrt{\nu c}}
       =\frac{1-\nu}{\sqrt{\nu(2-\nu)}}\le\frac1{\sqrt3}<1.
\]
The remaining multiplier is bounded for each fixed profile.
A Neumann series for $(H_m+s)^{-1}$, for sufficiently large positive
$s$, therefore gives a closed operator on $D_0$ with compact
resolvent: the graph norms of $H_m$ and $H_0$ are equivalent, and
the embedding of $D_0$ into $L^2$ is compact. These equivalence
constants need not be uniform in $\beta$.

For completeness this domain is also the maximal differential
Neumann domain, rather than an artificial restriction. Its closed
sectorial form has domain
$V=\{v\in H^1:xv\in L^2\}$, and real part
\[
 \operatorname{Re}\langle H_mv,v\rangle
 =\nu\|v'\|^2+c\|xv\|^2-(a/2+\mu)\|v\|^2
                                      +\int E|v|^2.
\]
The imaginary part of the drift is controlled by
$b\|xv\|\|v'\|$, so this form is closed and sectorial after a
constant shift. Its operator agrees with the just constructed
operator on $D_0$: for large $s$, the latter's inverse solves the
form equation, whose solution is unique by coercivity.

Conversely, let $v\in L^2$ satisfy $H_mv=h\in L^2$ in distributions
and $v'(0)=0$. Local one-dimensional regularity gives $v\in H^2$
on compact intervals. Test the equation against $\chi_R^2\bar v$,
where $\chi_R$ is one on $[0,R]$, zero on $[2R,\infty)$, and
$|\chi_R'|\le C/R$. After taking real parts and absorbing the
cross derivative, one obtains
\[
 \frac\nu2\int\chi_R^2|v'|^2
       +c\int\chi_R^2x^2|v|^2
 \le C\bigl(\|h\|\|v\|+(1+a+\mu)\|v\|^2\bigr).
\]
The bound is independent of $R$: the drift cutoff term contains
$x\chi_R\chi_R'$, which is bounded, and $E\ge0$ can be discarded.
Letting $R\to\infty$ gives $v\in V$. The distributional equation
is then the form equation, so $v$ belongs to its operator domain
$D_0$. This proves the maximal-domain assertion. The same argument,
with no drift after the natural conjugation, identifies the natural
maximal domain used in Step 1.

\emph{3. Equality of spectra and algebraic multiplicities.}
Since $m_\nu\le m$, the inclusion $X\subset X_\nu$ is bounded.
If $u\in D(T_m)$, then $u,T_mu\in X_\nu$ and the differential
Neumann conditions are unchanged. The natural maximal-domain
characterization gives $u\in D(T_\nu)$ and $T_\nu u=T_mu$.
Every common eigenvalue is therefore a natural eigenvalue.
Conversely, let $T_\nu v=\lambda v$, $v\ne0$.
Since $X$ is dense in $X_\nu$, the functional
$g\mapsto\langle v,g\rangle_{X_\nu}$ is continuous and nonzero on $X$.
It annihilates $(T_m-\lambda)D(T_m)$ by self-adjointness of $T_\nu$.
Hence $\lambda$ belongs to the spectrum of $T_m$.
Both operators have compact resolvent, which proves equality of their spectra.

A nontrivial common Jordan chain would have
$(T_m-\lambda)u_1=u_0$ with $u_0\ne0$ a common eigenfunction.
The inclusion of domains makes this a natural-space equation;
self-adjointness there gives
\[
 \|u_0\|_{X_\nu}^2
 =\langle(T_\nu-\lambda)u_1,u_0\rangle_{X_\nu}
 =\langle u_1,(T_\nu-\lambda)u_0\rangle_{X_\nu}=0,
\]
a contradiction. Thus algebraic multiplicities agree and are one.

\emph{4. The exact common-weight residue and its size.}
The functional
$g\mapsto\int gf m_\nu$ is bounded on $X$, represented there by
$f m_\nu/m$, because $f$ has at most polynomial growth and $m_\nu^2/m$ decays
Gaussianly. Domain inclusion and natural self-adjointness give
$\int (T_mg)f m_\nu=0$. It is therefore a left zero eigenvector,
and its pairing with $f$ is the positive number
$I_f=\int f^2m_\nu$. Simplicity proves
\eqref{fuelv4:residue}; the norm formula for a rank-one operator
gives \eqref{fuelv4:residue-norm}.

Under \eqref{fuelv4:core-input}, Gaussian scaling yields
\[
 I_f\ge c\beta^2a^{-1/2},\qquad
 \|f\|_X^2\le C\beta^2a^{-1/2}.
\]
Also $m_\nu^2/m\le m_\nu$, so
$\|f m_\nu/m\|_X^2\le I_f$. Combining these estimates proves the
uniform residue bound. For the constructed family, the first bound
in \eqref{fuelv4:core-input} follows from $U\ge U_K$ and local
convergence of $K_{\mu/a}$ to one on the scaled core; the upper bound
follows from $U\le2$ on the cold interval and $f=O(Z)$ on the matching interval.
On the hot interval $x\ge\xi_+$, \eqref{hotv3:powercomparison} gives
$f(x)\le f(\xi_+)(x/\xi_+)^{\mu/a}$, where $f(\xi_+)=A$ is bounded and $\mu/a<1/4$.
Together these estimates give $f(x)\le C\beta(1+x)^{1/4}$ on the entire half-line.
Finally, the holomorphic pole decompositions follow from the
spectral gap and simplicity.
\end{proof}

\section{A quantitative scalar complement estimate in the common weight}
\label{fuelcommonv4:section}

Use the scalar fuel operator, its maximal Neumann realization, and
its rank-one projection from Theorem~\ref{fuelv4:theorem}:
\[
 T=\nu\partial_x^2-ax\partial_x+\mu-E,\qquad
 X=L^2(m\,dx),\quad m=e^{-ax^2/2},\quad
 m_\nu=e^{-ax^2/(2\nu)},\quad \nu\in[1/2,1].
\]
The following estimate uses the constructed profile near the cold
Gaussian core. Equality of the spectra in two different weights is
not used as a norm comparison.

\begin{lemma}[Constrained Gaussian Poincare inequality]
\label{fuelcommonv4:poincare}
Let $h\in X$ with $\int hm\ne0$, and put
\[
 M_a=\int_0^\infty m(x)\,dx,\qquad
 C_h=\frac{M_a\int_0^\infty |h|^2m\,dx}
                 {|\int_0^\infty hm\,dx|^2}.
\]
If $u,u'\in X$ and $\langle u,h\rangle_X=0$, then
\begin{equation}\label{fuelcommonv4:constrained}
 \|u\|_X^2\le\frac{C_h}{2a}\|u'\|_X^2.
\end{equation}
\end{lemma}

\begin{proof}
Write $u=c+v$, where $\int vm=0$, and write
$h=\bar h_m+h_0$, where $\bar h_m=M_a^{-1}\int hm$ and
$\int h_0m=0$. Orthogonality gives
$c\,\overline{\int hm}=-\langle h_0,v\rangle_X$. Consequently
\[
 M_a|c|^2\le
 \frac{M_a\|h_0\|_X^2}{|\int hm|^2}\|v\|_X^2
 =(C_h-1)\|v\|_X^2,
 \qquad \|u\|_X^2\le C_h\|v\|_X^2.
\]
The half-line Gaussian Poincare inequality is
$\|v\|_X^2\le(2a)^{-1}\|v'\|_X^2$ for mean-zero $v$.
For completeness, even extension to the full line has no constant
Hermite component and no odd Hermite components; the first remaining
Ornstein--Uhlenbeck eigenvalue is $2a$. The Hermite expansion proves
the inequality for smooth functions and form approximation proves it
for $v,v'\in X$. Since $v'=u'$, this gives
\eqref{fuelcommonv4:constrained}.
\end{proof}

\begin{lemma}[The cold core fixes the constraint constant]
\label{fuelcommonv4:core}
For the constructed profiles, set
\[
 h=fm_\nu/m,\qquad Y_f=\ker\mathsf P_f
       =\{u\in X:\langle u,h\rangle_X=0\}.
\]
Uniformly for $\nu\in[1/2,1]$, as $\beta\to\infty$,
\begin{equation}\label{fuelcommonv4:Chlimit}
 C_h=\frac1{\sqrt{\nu(2-\nu)}}+o(1)\le\frac2{\sqrt3}+o(1).
\end{equation}
In particular $C_h\le2$ for all sufficiently large $\beta$.
\end{lemma}

\begin{proof}
Here are the precise profile inputs and why they suffice. The cold
construction gives
\[
 F_\beta(x):=\frac{f(x)}{\beta\nu}
 =K_{\mu/a}(x\sqrt{a/\nu})e^{\chi(x)}\quad(0\le x\le\ell),
 \quad 0\le\chi\le C\beta^{-6},\quad
 \ell\longrightarrow1,\quad \mu/a\longrightarrow0.
\]
It follows by continuous dependence of the Kummer initial-value
problem on its coefficient that, for every fixed $R<\infty$,
\begin{equation}\label{fuelcommonv4:coreconv}
 \sup_{0\le y\le R}\left|F_\beta(y/\sqrt a)-1\right|
       \longrightarrow0
\end{equation}
uniformly in $\nu\in[1/2,1]$. Indeed $y/\sqrt\nu$ ranges over a
fixed compact interval, and $R/\sqrt a<\ell$ for large $\beta$.
The envelope \eqref{fuelv4:core-input} gives
\begin{equation}\label{fuelcommonv4:globalenvelope}
 0<F_\beta(x)\le C(1+x)^{1/4},\qquad x\ge0.
\end{equation}

Set $y=\sqrt a\,x$ and $M_0=\int_0^\infty e^{-y^2/2}\,dy$.
The envelope and \eqref{fuelcommonv4:coreconv} give, uniformly in
$\nu$, by splitting at a fixed large $R$ and then using Gaussian
integrable domination,
\begin{align*}
 \frac{\sqrt a}{\beta\nu}\int hm\,dx
  &=\int_0^\infty F_\beta(y/\sqrt a)e^{-y^2/(2\nu)}\,dy
     =M_0\sqrt\nu+o(1),\\
 \frac{\sqrt a}{(\beta\nu)^2}\int |h|^2m\,dx
  &=\int_0^\infty F_\beta(y/\sqrt a)^2
               e^{-(2/\nu-1)y^2/2}\,dy
     =\frac{M_0}{\sqrt{2/\nu-1}}+o(1).
\end{align*}
The domination is uniform because $a\ge1$, $2/\nu-1\ge1$, and
$F_\beta(y/\sqrt a)^2\le C(1+y)^{1/2}$. Since
$M_a=M_0/\sqrt a$, substitution in the definition of $C_h$ proves
\eqref{fuelcommonv4:Chlimit}.
\end{proof}

\begin{theorem}[Uniform regular scalar resolvent]
\label{fuelcommonv4:resolvent}
For the constructed profiles, take $\beta$ sufficiently large that
$C_h\le2$ and $\mu\le a/20$. Let
$T_Y$ be the part of $T_m$ in the invariant closed subspace $Y_f$.
Then
\begin{equation}\label{fuelcommonv4:coercive}
 \operatorname{Re}\langle-T_Yu,u\rangle_X
       \ge\frac a5\|u\|_X^2\qquad(u\in D(T_Y)).
\end{equation}
For every $\operatorname{Re}z\ge-a/16$,
\begin{equation}\label{fuelcommonv4:Yresolvent}
 \|(z-T_Y)^{-1}\|_{Y_f\to Y_f}
                 \le\frac{12}{a+|z|}.
\end{equation}
Consequently the common-weight pole decomposition is
\begin{equation}\label{fuelcommonv4:decomp}
 (z-T_m)^{-1}=\frac{\mathsf P_f}{z}+\mathsf R_m(z),\qquad
 \mathsf R_m(z)=(z-T_Y)^{-1}(I-\mathsf P_f),
\end{equation}
with
\begin{equation}\label{fuelcommonv4:derivatives}
 \|\partial_z^j\mathsf R_m(z)\|_{X\to X}
       \le\frac{j!\,12^{j+1}\|I-\mathsf P_f\|}{(a+|z|)^{j+1}}
       \quad(j=0,1,2,\ldots).
\end{equation}
The regular part is holomorphic through zero. Its norm is $O(a^{-1})$
on the circle $|z|=a/16$, uniformly in the constructed family. Away
from zero in the same half-plane,
$\|(z-T_m)^{-1}\|_{X\to X}\le C/|z|$.
\end{theorem}

\begin{proof}
Integration by parts in the common weight gives the exact identity
\begin{align}
 s:=\operatorname{Re}\langle-T_mu,u\rangle_X
 &=\nu\|u'\|_X^2
   +\frac{(1-\nu)a^2}{2}\|xu\|_X^2
   +\|\sqrt E\,u\|_X^2
   -\left(\frac{(1-\nu)a}{2}+\mu\right)\|u\|_X^2.
       \label{fuelcommonv4:realform}
\end{align}
The common oscillator domain from Theorem~\ref{fuelv4:theorem}
justifies this identity by compactly supported form approximation;
no pointwise boundary term at infinity is presumed. In particular
$u',xu\in X$ for $u\in D(T_m)$.
For $u\in Y_f$, Lemmas~\ref{fuelcommonv4:poincare}
and~\ref{fuelcommonv4:core} give
$\nu\|u'\|_X^2\ge\nu a\|u\|_X^2$. Discarding the other two
nonnegative terms in \eqref{fuelcommonv4:realform} yields
\[
 s\ge\left(\nu a-\frac{(1-\nu)a}{2}-\mu\right)\|u\|_X^2
   \ge(a/4-\mu)\|u\|_X^2\ge(a/5)\|u\|_X^2.
\]
This proves \eqref{fuelcommonv4:coercive}.

The imaginary part is also controlled without a loss in $P$.
For $\nu<1$, put
\[
 Q=\nu\|u'\|_X^2+\frac{(1-\nu)a^2}{2}\|xu\|_X^2,
 \qquad \omega=\frac{(1-\nu)a}{2}+\mu\le\frac{3a}{10}.
\]
The only imaginary contribution is the unmatched drift, so
\[
 |\operatorname{Im}\langle-T_mu,u\rangle_X|
 \le(1-\nu)a\|xu\|_X\|u'\|_X
 \le\sqrt{\frac{1-\nu}{2\nu}}\,Q
 \le\frac1{\sqrt2}\left(s+\omega\|u\|_X^2\right)
 \le\frac{5}{2\sqrt2}s\le2s.
\]
For $\nu=1$ the imaginary part is zero and the same conclusion
holds. Thus the numerical range of $-T_Y$ is contained in
\[
 \mathcal S_a=\{\alpha+i\gamma:\alpha\ge a/5,
                                      \ |\gamma|\le2\alpha\}.
\]

For clarity, a geometric estimate on this set gives the full
frequency decay. Let $\operatorname{Re}z\ge-a/16$,
$w=\alpha+i\gamma\in\mathcal S_a$, and $d=|z+w|$. Then
\[
 d\ge\operatorname{Re}(z+w)\ge11a/80,
 \qquad \alpha\le d+a/16,
 \qquad |z|\le d+|w|\le(1+\sqrt5)d+\sqrt5a/16.
\]
It follows that
\[
 a+|z|\le\left(\frac{80}{11}+1+\frac{16\sqrt5}{11}\right)d
       <12d.
\]
Apply this to
$w=\langle u,-T_Yu\rangle_X/\|u\|_X^2$ and use Cauchy's
inequality. One obtains
\[
 \|(z-T_Y)u\|_X\ge\frac{a+|z|}{12}\|u\|_X.
\]
The restriction $T_Y$ is closed, has compact resolvent, and has
spectrum $\{\lambda_n:n\ge1\}$, because $\mathsf P_f$ is the
bounded spectral projection of a simple isolated eigenvalue.
Its spectral gap $\lambda_n\le-2a+\mu$ from
Theorem~\ref{fuelv4:theorem} puts the entire stated half-plane in
its resolvent set. This gives existence, while the last inequality
gives \eqref{fuelcommonv4:Yresolvent}.

The direct sum $X=\operatorname{ran}\mathsf P_f\oplus Y_f$ gives
\eqref{fuelcommonv4:decomp}. Differentiating the resolvent on $Y_f$
yields
\[
 \partial_z^j\mathsf R_m(z)=(-1)^j j!
                (z-T_Y)^{-j-1}(I-\mathsf P_f),
\]
which proves \eqref{fuelcommonv4:derivatives}. The common projection
norm is uniformly bounded by Theorem~\ref{fuelv4:theorem}; this
establishes all remaining claims.
\end{proof}

\section{The free frame multiplier in the common Gaussian space}
\label{framev4:section}

Let $\mathcal H=L^2((0,\infty),e^{-ax^2/2}\,dx)$ and
$\mathcal A_d=d\partial_x^2-ax\partial_x$, with Neumann
condition at zero.

\begin{lemma}[A bounded frame multiplier]
\label{framev4:lemma}
Fix $0<\delta\le1/8$, $\nu\in[1/2,1]$, and $0\le\mu\le a$.
On the region
\[
 \operatorname{Re}z\ge-a/8,\qquad |z|\ge\delta a,
\]
the free thermal resolvent $\Gamma_z=(z-\mathcal A_1)^{-1}$
exists, and
\begin{equation}\label{framev4:bounds}
 |z|\|\Gamma_z\|+a\|\Gamma_z x\partial_x\|\le C_\delta.
\end{equation}
The derivative composition initially acts on the common oscillator
domain; it has the bounded extension displayed here. In particular
\[
 B_z:=\Gamma_z(z-\mathcal A_\nu-\mu)
   =\nu I+((1-\nu)z-\mu)\Gamma_z
           +(1-\nu)a\Gamma_z x\partial_x
\]
extends to a bounded operator on $\mathcal H$, with
$\|B_z\|\le C_\delta$ throughout the same region. On the Gaussian
form domain it also satisfies $\|(B_z u)'\|\le C_\delta\|u'\|$.
\end{lemma}

\begin{proof}
Let $h_n$ be the normalized even Hermite basis of degree $2n$ in the
variable $t=\sqrt a\,x$, pulled back to $\mathcal H$.
Then $\mathcal A_1h_n=-2an h_n$ and
\[
 x\partial_x h_n=2n h_n+\sqrt{2n(2n-1)}\,h_{n-1},
 \qquad \partial_x^2 h_n=a\sqrt{2n(2n-1)}\,h_{n-1},
\]
where the shifted term is omitted at $n=0$. With $\zeta=z/a$,
$|\zeta+2n|\ge c(|\zeta|+2n)$ for $n\ge1$, and $|\zeta|\ge\delta$.
These denominators give $|z|\|\Gamma_z\|\le C_\delta$.
The diagonal and shift coefficients of $a\Gamma_z x\partial_x$
are $2n/(\zeta+2n)$ and $\sqrt{2n(2n-1)}/(\zeta+2n-2)$.
Both are bounded by $C_\delta$, including the shift at $n=1$.
This proves \eqref{framev4:bounds} on finite Hermite sums and hence
on the common oscillator domain by graph-norm density.

The identity $\mathcal A_\nu=\nu\mathcal A_1-(1-\nu)ax\partial_x$
gives the displayed formula for $B_z$. Equivalently
$B_z=I+(1-\nu)\Gamma_z\partial_x^2-\mu\Gamma_z$, so on finite sums
\begin{equation}\label{framev4:Hermite-action}
 B_zh_n=\left(1-\frac{\mu}{z+2an}\right)h_n
  +(1-\nu)\frac{\sqrt{2n(2n-1)}}{\zeta+2n-2}\,h_{n-1}.
\end{equation}
The same bounds and $\mu\le a$ control these coefficients.
Since $\|u'\|^2=\sum_n2an|\langle h_n,u\rangle|^2$, the squared
shift coefficient in the derivative seminorm acquires the factor
$(n-1)/n\le1$. Density of finite Hermite sums in the form domain
gives the derivative bound.
\end{proof}

\section{The high-frequency source rows in the common Gaussian space}
\label{highv4:section}

Fix $\nu\in[1/2,1]$, $L=\nu^{-1}$, and an assembled reference
profile from Theorem~\ref{assemblev3:theorem}. In this section
$P=P_b=P_*(a)$; replacing it by the maximum-defined scale changes
only fixed constants. Put $m=e^{-ax^2/2}$,
$\mathcal H=L^2((0,\infty),m\,dx)$, $X=\mathcal H^2$, and
\[
 \mathcal L=\begin{pmatrix}\mathcal A_\nu&0\\0&\mathcal A_1\end{pmatrix}
 +B(x),\quad
 \mathcal A_d=d\partial_x^2-ax\partial_x,
 \quad B=\begin{pmatrix}\mu-E&-Ef\\LE&LEf\end{pmatrix}.
\]
Use the maximal Gaussian Ornstein--Uhlenbeck realization with
Neumann conditions at zero. The source is
$C_rh=(-1,L)\sqrt E\,h$.
For a fixed $M>0$ define
\[
 I_M=\{|c_0+P(x-1)|\le M\log P\},\qquad
 \|U\|_Y=\sup_{I_M}|U|+a^{-1/4}\|\sqrt E\,U_u\|_{\mathcal H}.
\]
Precisely, this is the norm of the observation
$U\mapsto(U|_{I_M},a^{-1/4}\sqrt E\,U_u)$ in the Banach space
$Y=C(I_M;\mathbb C^2)\times\mathcal H$ with its sum norm.
We use the displayed notation for this observation throughout;
no norm on the unobserved temperature tail is implicit.

\begin{lemma}[Profile coefficients and the geometric pin]
\label{highv4:coefficients}
The constructed profiles satisfy
\[
 \|E\|_\infty+\|Ef\|_\infty+\mu\le CP^2,
 \qquad \|C_r\|_{\mathcal H\to X}\le CP.
\]
Let $F_a=(-xf',-xw'-2)$ and choose a fixed smooth real test
function $\omega$, supported in $(-1,1)$, with
$d_0=\int\omega\vartheta'\ne0$. Define
\[
 \ell_{\rm raw}U=d_0^{-1}\int_0^\infty
           \omega(c_0+P(x-1))U_v(x)\,dx,
 \qquad \ell=\ell_{\rm raw}/\ell_{\rm raw}F_a.
\]
For large $\beta$ this is well defined and
\begin{equation}\label{highv4:pinbounds}
 \ell F_a=1,\qquad
 |\ell U|\le CP^{-1}\sup_{I_M}|U|,
 \qquad \|F_a\|_Y\le CP.
\end{equation}
Here $M$ may first be enlarged so that the fixed pin lies in $I_M$.
\end{lemma}

\begin{proof}
The bound for $E$ follows from the maximum estimate. On the cold
region, $f\le C\beta$ and $E\le CP^2\beta^{-6}$; on the middle
region $Ef=\nu P^2qf\le CP^2$ by the inner comparison; on the hot
region $Ef\le CP^2A x^{-2+\mu/a}$. These prove the coefficient
bounds and then the bound for $C_r$.

On the fixed pin interval, the regional derivative estimates give
$f_\eta\to\vartheta'$ and $w_\eta\to-\vartheta'$ uniformly.
Consequently $(F_a)_v/P\to\vartheta'$ and
$\ell_{\rm raw}F_a\to1$. The first two assertions in
\eqref{highv4:pinbounds} follow, including the factor $P^{-1}$
from the physical length of the pin.

Here are details for the weighted component of $F_a$. On the cold
region, concavity of the scalar Kummer profile gives
$|U_K'|\le k_x\le Ca$; its correction satisfies
$f'=\beta\nu e^\chi(U_K'+U_K\psi)$ with
$|\psi|\le CPq_c$. Thus $|f'|\le CP$. Together with
$E\le CP^2\beta^{-6}$, this cold contribution is smaller than
a fixed polynomial in $a$ and in particular is $o(P)$ in $Y$.
On the middle interval, $m\asymp m(1)$,
$|f'|\le CPW_0$, and $E\le CP^2e^{-F_0}$, where
$W_0=|\vartheta'(\lambda(\eta-s))|$.
The ideal profile tails give
$\int e^{-F_0}W_0^2\,d\eta\le C$. Hence
\[
 \int_{\rm middle}m E x^2|f'|^2\,dx\le Cm(1)P^3.
\]
The exact explicit scale gives $Pm(1)\asymp\sqrt a$, so this
contribution to $a^{-1/4}\|\sqrt E\,xf'\|$ is at most $CP$.
On the hot interval, $x|f'|\le CPf$,
$f\le A(x/\xi_+)^{\mu/a}$, and $E\le CP^2x^{-2}$.
The Gaussian tail bound gives a squared norm at most
$CP^4A^2m(\xi_+)/a\le CP^3A^2/\sqrt a$, also smaller than
the required bound. Finally $|f'|+|w'|\le CP$ on every fixed
logarithmic strip: this follows directly from the cold slope
bound, the middle equations, and the hot Riccati estimate.
It proves the supremum part of \eqref{highv4:pinbounds}.
\end{proof}

\begin{lemma}[A common-weight high-frequency inverse]
\label{highv4:inverse}
There are constants $C_*,C>0$, uniform in $\nu\in[1/2,1]$,
such that whenever
\begin{equation}\label{highv4:sector}
 z=\sigma+i\tau,\qquad R=|\tau|\ge C_*P^2,
 \qquad |\sigma|\le R/4,
\end{equation}
$z-\mathcal L$ is invertible on $X$. Its resolvent satisfies
\begin{align}
 \|\mathcal R(z)g\|_X&\le CR^{-1}\|g\|_X,
 &\|\partial_x\mathcal R(z)g\|_X&\le CR^{-1/2}\|g\|_X,
       \label{highv4:energy}\\
 \|\mathcal R(z)g\|_Y&\le CP^{1/2}R^{-3/4}\|g\|_X.
       \label{highv4:mixed}
\end{align}

\end{lemma}

\begin{proof}
Conjugate by the unitary multiplication $Tg=\sqrt m\,g$.
For $d\in[1/2,1]$, the conjugate of $-\mathcal A_d$ is
\[
 H_d=-d\partial_x^2+a(1-d)x\partial_x
             +\frac{a^2(2-d)}4x^2-\frac{da}2.
\]
On the form domain $V=\{u\in H^1(0,\infty):xu\in L^2\}$,
with the natural Neumann boundary condition in the associated
operator, set
\[
 Q_d[u]=d\|u'\|_2^2+\frac{a^2(2-d)}4\|xu\|_2^2.
\]
Integration by parts gives exactly
\begin{equation}\label{highv4:formidentities}
 \operatorname{Re}\langle H_du,u\rangle
       =Q_d[u]-\tfrac a2\|u\|_2^2,
 \qquad
 |\operatorname{Im}\langle H_du,u\rangle|
       \le\frac{1-d}{\sqrt{d(2-d)}}Q_d[u]
       \le\frac1{\sqrt3}Q_d[u].
\end{equation}
The imaginary estimate follows from
$a(1-d)|\operatorname{Im}\int xu'\bar u|
 \le a(1-d)\|xu\|_2\|u'\|_2$ and the arithmetic-geometric
mean inequality.

Put $\vartheta=\operatorname{sgn}(\tau)\pi/4$ and rotate the
form of $z+\operatorname{diag}(H_\nu,H_1)-B$ by
$e^{-i\vartheta}$. Equations~\eqref{highv4:formidentities} and
Lemma~\ref{highv4:coefficients} give
\[
 \operatorname{Re}\left[e^{-i\vartheta}
       \langle U,(z+H-B)U\rangle\right]
 \ge c\bigl(Q_\nu[U_u]+Q_1[U_v]\bigr)
          +(cR-Ca-CP^2)\|U\|_2^2.
\]
Increase $C_*$ so the last coefficient is at least $cR/2$.
The complex Lax--Milgram theorem gives an inverse, and testing
its solution against itself yields
\[
 R\|U\|_2^2+Q_\nu[U_u]+Q_1[U_v]
                 \le C\|Tg\|_2\|U\|_2.
\]
Thus $\|U\|_2\le C R^{-1}\|g\|_X$ and the form energy is
at most $CR^{-1}\|g\|_X^2$.

The domain identification in the proof of Theorem~\ref{fuelv4:theorem}
applies to each diffusion component. The matrix of reaction terms
is a bounded multiplier for each profile, so the form realization
again agrees with the maximal Gaussian realization.

Undoing the conjugation,
$T(\partial_xT^{-1}U)=U'+axU/2$, which is controlled by the
form energy. This proves \eqref{highv4:energy}.
For each component, the half-line Sobolev inequality
$\|U\|_\infty^2\le2\|U\|_2\|U'\|_2$ gives
\[
 \sup_{I_M}|\mathcal R(z)g|
 \le C\sup_{I_M}m^{-1/2}R^{-3/4}\|g\|_X
 \le Ca^{-1/4}P^{1/2}R^{-3/4}\|g\|_X.
\]
The last inequality uses
$m(x)\asymp m(1)$ on $I_M$ and $Pm(1)\asymp\sqrt a$.
The weighted fuel part has bound
$Ca^{-1/4}P R^{-1}\|g\|_X$. Since $R\ge P^2$, it is no
larger than the trace bound. Dropping the harmless factor
$a^{-1/4}\le1$ proves \eqref{highv4:mixed}.
\end{proof}

\begin{proposition}[Summable high bands for the full filtered rows]
\label{highv4:filtered}
Let $Q$ be any bounded operator on $X$, fixed independently of $z$, with
$\|Q\|\le N_Q(a)$ for a fixed polynomial $N_Q$. It may be
$I$. If it is chosen to remove the small spectral cluster,
existence and the stated norm bound for that projection remain
separate inputs. Let $G$ be a source Banach space with
\begin{equation}\label{highv4:prepared-embedding}
 \|g\|_X\le N_0(a)P^{-1/2}\|g\|_G.
\end{equation}
The prepared source space has this embedding.
Define, for an input $g$,
\[
 R_g=\mathcal R(z)Qg,\quad
 k_g=\frac P{z+P}\ell R_g,\quad
 W_g=R_g-k_gF_a,\quad v_g=zk_g.
\]
Write $\mathcal M(z)g=(W_g,k_g,v_g)$, with output norm
$Y\times\mathbb C\times\mathbb C$ given by the sum norm.
On the high-frequency sector \eqref{highv4:sector},
\begin{align}
 \|\mathcal M(z)\|_{G\to Y\times\mathbb C^2}
       &\le N(a)P^{-3/2}(P^2/R)^{3/4},
       \label{highv4:prepared-filter}\\
 \|\mathcal M(z)C_r\|_{\mathcal H\to Y\times\mathbb C^2}
       &\le N(a)(P^2/R)^{3/4},
       \label{highv4:burning-filter}\\
 \|\ell\mathcal R(z)QC_r\|_{\mathcal H\to\mathbb C}
       &\le N(a)P^{-1}(P^2/R)^{3/4}.
       \label{highv4:burning-pin}
\end{align}
In particular the first bound is stronger than the
$N(a)P^{-1}$ high-band gain required by the dyadic
lemma.

For fixed $b>0$, these bounds hold on the axes
$\operatorname{Re}z=\pm ba$ for $R\ge C_{**}P^2$, where
$C_{**}\ge2C_*$ is fixed sufficiently large, with two spectral derivatives:
for $0\le j\le2$, each right side can be multiplied by
$C_jR^{-j}$ to bound $\partial_\omega^j$ on those axes.
Thus these rows provide the summable high-frequency part of
the band hypotheses in Lemma~\ref{v3:dyadic-lemma}, with
decay exponent $3/4$.
\end{proposition}

\begin{proof}
By \eqref{highv4:pinbounds},
$|\ell R_g|\le CP^{-1}\|R_g\|_Y$ and
$\|F_a\|_Y\le CP$. In the high sector,
$|P/(z+P)|\le CP/R$ and $|zP/(z+P)|\le CP$.
Consequently
\[
 \|W_g\|_Y+|k_g|+|v_g|\le C\|R_g\|_Y.
\]
Apply \eqref{highv4:mixed}. For prepared input, its right side
is at most $N(a)R^{-3/4}\|g\|_G$, which equals the right side
of \eqref{highv4:prepared-filter}. For burning input use
$\|C_r\|\le CP$, giving
$N(a)P^{3/2}R^{-3/4}=N(a)(P^2/R)^{3/4}$.
An additional application of the pin bound gives
\eqref{highv4:burning-pin}.

For $z_0=\pm ba+i\omega$, $R=|\omega|\ge C_{**}P^2$, the
disk $|z-z_0|<R/32$ lies in a sector of the form
\eqref{highv4:sector}: its imaginary part has modulus at least
$31R/32\ge C_*P^2$, and
$|\operatorname{Re}z|\le ba+R/32\le
|\operatorname{Im}z|/4$ after increasing $C_{**}$ once. Also
$|\operatorname{Im}z|\asymp R$ there. The resolvent and the
filter are holomorphic on this disk, and the proved estimates
hold throughout it. More precisely, the resolvent is holomorphic
from $X$ into its common differential domain equipped with the
graph norm. The observation into $Y$ is bounded on that domain,
by local one-dimensional Sobolev embedding and the boundedness
of $E$. Thus the observed resolvent is holomorphic as a
$\mathcal B(X,Y)$-valued map. Cauchy's integral formula therefore gives
the two derivative bounds with radius factor $R^{-j}$.
\end{proof}

The intermediate frequencies require the coupled inverse estimated below.

\section{Global common-weight scalar kernels and reaction tails}
\label{greenV4:section}

Let $a\ge1$, $\nu\in[1/2,1]$, $m(x)=e^{-ax^2/2}$, and
$\mathcal H=L^2((0,\infty),m\,dx)$. Multiplication by
$T_a=\sqrt m$ is unitary from $\mathcal H$ to $L^2(0,\infty)$.
All scalar differential operators below have the maximal
Gaussian domain with a Neumann condition at zero. The established
maximal-domain identification is equivalent to the form
realization used in this proof.

For any bounded nonnegative continuous $E$ and $0\le\mu\le a$, put
\[
 \Phi_z=(z-\mathcal A_\nu-\mu+E)^{-1},\qquad
 \Gamma_z=(z-\mathcal A_1)^{-1},\qquad
 \mathcal A_d=d\partial_x^2-ax\partial_x.
\]
Hats will always denote conjugation by $T_a$, with kernels taken
against Lebesgue measure. In particular
$\widehat\Phi_z=T_a\Phi_zT_a^{-1}$ and
$\widehat\Gamma_z=T_a\Gamma_zT_a^{-1}$.

\begin{lemma}[Uniform scalar kernel rows, columns, and point values]
\label{greenV4:scalar}
Fix $c_{\rm strip}>0$. There are $M,C>0$, independent of $a,\nu,E,\mu$,
such that whenever
\begin{equation}\label{greenV4:region}
 \operatorname{Re}z\ge-c_{\rm strip}a,\qquad R=|z|\ge Ma,
\end{equation}
both scalar inverses exist. Their conjugated kernels $F_z(x,y)$
and $G_z(x,y)$ are jointly continuous on $[0,\infty)^2$ and satisfy
\begin{align}
 |F_z(x,y)|+|G_z(x,y)|&\le CR^{-1/2},
       \label{greenV4:point}\\
 \|F_z(x,\cdot)\|_2+\|F_z(\cdot,y)\|_2
 +\|G_z(x,\cdot)\|_2+\|G_z(\cdot,y)\|_2
       &\le CR^{-3/4}.
       \label{greenV4:rows}
\end{align}
The constants are uniform even when $\|E\|_\infty$ is large.

\end{lemma}

\begin{proof}
Let $H_d=-T_a\mathcal A_d T_a^{-1}$ and use the form $Q_d$ of
\eqref{highv4:formidentities} on $V=\{u\in H^1(0,\infty):xu\in L^2\}$.

Write $z=\sigma+i\tau$ and take $\theta=\pi/4$ if $\tau\ge0$,
and $\theta=-\pi/4$ otherwise. The elementary inequality
\[
 \sigma+|\tau|\ge |z|-2c_{\rm strip}a
\]
holds in \eqref{greenV4:region}. Rotate the form of
$z+H_d+E-\mu$ by $e^{-i\theta}$. By
\eqref{highv4:formidentities},
\[
 \operatorname{Re}\!\left[
    e^{-i\theta}\langle u,(z+H_d+E-\mu)u\rangle\right]
 \ge c Q_d[u]+\frac1{\sqrt2}\int E|u|^2
       +\left(\frac{R}{\sqrt2}-C_{c_{\rm strip}}a\right)\|u\|_2^2.
\]
For $M$ sufficiently large this is at least $c\|u\|_{V_R}^2$,
where
\begin{equation}\label{greenV4:energy-norm}
 \|u\|_{V_R}^2=Q_d[u]+\int E|u|^2+R\|u\|_2^2.
\end{equation}
The case $(d,E,\mu)=(1,0,0)$ gives the thermal inverse.
The same coercivity holds for the adjoint form with the
opposite rotation.

For each fixed bounded $E$ the form is bounded on $V$; the
complex Lax--Milgram theorem gives the inverse from the
antidual $V_R^*$ into $V_R$, with norm at most $C$. On
$L^2$ sources it agrees with the stated maximal differential
inverse. In particular,
\begin{equation}\label{greenV4:L2-to-energy}
 \|u\|_{V_R}\le CR^{-1/2}\|h\|_2
 \quad\text{if }(z+H_d+E-\mu)u=h.
\end{equation}
Indeed $|\langle h,u\rangle|\le
R^{-1/2}\|h\|_2\|u\|_{V_R}$ in the coercive inequality.

Point evaluation is bounded on this energy space. The half-line
Sobolev inequality gives, uniformly for $x\ge0$,
\begin{equation}\label{greenV4:evaluation}
 |u(x)|^2\le2\|u\|_2\|u'\|_2
       \le CR^{-1/2}\|u\|_{V_R}^2.
\end{equation}
Thus the antidual point source $\delta_y$ has norm at most
$CR^{-1/4}$. Solve the form equation with this source, and
denote its solution by $K_z(\cdot,y)$. It obeys
\[
 \|K_z(\cdot,y)\|_{V_R}\le CR^{-1/4},
 \qquad
 \|K_z(\cdot,y)\|_2\le CR^{-3/4},
 \qquad
 |K_z(x,y)|\le CR^{-1/2}.
\]
This proves the column and point bounds. The $L^2$-to-energy
bound \eqref{greenV4:L2-to-energy}, followed by
\eqref{greenV4:evaluation}, gives norm $CR^{-3/4}$ for the
row functional $h\mapsto u(x)$.

Here is a direct justification that these are actual kernel
rows, rather than unrelated point-source solutions. The bound
\[
 \|\delta_y-\delta_{y'}\|_{V_R^*}
       \le C|y-y'|^{1/2}
\]
follows from the fundamental theorem of calculus and the
$L^2$ derivative estimate. Hence the point-source solution
depends continuously on $y$ in $V_R$. For a compactly supported
$L^2$ source, its Bochner integral against $h(y)$ is in $V_R$
and solves the same form equation as the $L^2$ inverse.
Uniqueness proves the kernel formula. The Riesz representation
of the bounded row functional then yields the asserted row
$L^2$ bound. Density extends the formula to all $L^2$ sources,
with the integral interpreted by the row pairing.
Continuity in $x$ follows from $H^1$ regularity; together with
the just proved $V_R$ continuity in $y$ and
\eqref{greenV4:evaluation}, it gives joint continuity.
Applying this argument to the fuel and thermal forms proves
\eqref{greenV4:point}--\eqref{greenV4:rows}.
\end{proof}

\begin{corollary}[The scalar bracket kernel]
\label{greenV4:bracket}
Suppose additionally $\|E\|_\infty\le C_E P^2$, with $P\ge1$.
Define the bounded operator
\[
 \mathcal K_z=\Gamma_z(I-E\Phi_z).
\]
Its conjugated kernel is exactly
\begin{equation}\label{greenV4:bracket-kernel}
 \widehat K_z(x,y)=G_z(x,y)
       -\int_0^\infty G_z(x,t)E(t)F_z(t,y)\,dt ,
\end{equation}
and satisfies globally
\begin{equation}\label{greenV4:bracket-bound}
 |\widehat K_z(x,y)|
       \le C\bigl(R^{-1/2}+P^2R^{-3/2}\bigr).
\end{equation}
The integral in \eqref{greenV4:bracket-kernel} is absolutely
convergent. The physical kernel against $dy$ is
\[
 K_z^{\rm phys}(x,y)
   =\sqrt{\frac{m(y)}{m(x)}}\,\widehat K_z(x,y).
\]

\end{corollary}

\begin{proof}
Conjugation commutes with the multiplication operator $E$.
By the row and column estimates,
\[
 \int_0^\infty|G_z(x,t)E(t)F_z(t,y)|\,dt
 \le\|E\|_\infty\|G_z(x,\cdot)\|_2
                       \|F_z(\cdot,y)\|_2
 \le CP^2R^{-3/2}.
\]
The point estimate for $G_z$ proves
\eqref{greenV4:bracket-bound}. For compactly supported inputs,
the same inequality justifies Fubini and identifies the
kernel of the composition. Density gives the bounded
operator identity on $L^2$. Undoing $T_a$ gives the last
display exactly.
\end{proof}

\begin{corollary}[Tails of the rescaled Birman--Schwinger operator]
\label{greenV4:tails}
For an assembled reference profile let
\[
 \eta=c_0+P(x-1),\quad D_P=[c_0-P,\infty),\quad
 r=LEf=P^2q_\beta f_\beta,\quad
 w_\beta(\eta)=\sqrt{q_\beta(\eta)f_\beta(\eta)}.
\]
Let $\mathcal U:\mathcal H\to L^2(D_P)$ be the exact unitary
map
\[
 (\mathcal Uh)(\eta)=P^{-1/2}\sqrt{m(x)}h(x).
\]
Then for
$S_\beta(z)=\sqrt r\,\mathcal K_z\sqrt r$, its conjugate
$\check S_\beta=\mathcal U S_\beta\mathcal U^{-1}$ has kernel
\begin{equation}\label{greenV4:inner-kernel}
 \check S_\beta(z;\eta,\eta')
 =P\,w_\beta(\eta)\widehat K_z(x,y)w_\beta(\eta').
\end{equation}
For any measurable $J\subset D_P$, write
$M_{\rm all}=\int_{D_P}q_\beta f_\beta\,d\eta$ and
$M_{\rm tail}=\int_{D_P\setminus J}q_\beta f_\beta\,d\eta$.
Then
\begin{equation}\label{greenV4:tail-HS}
 \|\check S_\beta-1_J\check S_\beta1_J\|_{\rm HS}
 \le CP\bigl(R^{-1/2}+P^2R^{-3/2}\bigr)
                         \sqrt{M_{\rm all}M_{\rm tail}}.
\end{equation}
For each $N>0$ take $J=D_P\cap[-K\log P,K\log P]$ with $K$ sufficiently large. Then
\[
 \|\check S_\beta-1_J\check S_\beta1_J\|_{\rm HS}
        \le C_N P^{-N}
\]
uniformly on \eqref{greenV4:region}, for all sufficiently large
profile parameters. Constants may depend on $N$ and the chosen
cut.
\end{corollary}

\begin{proof}
The coordinate Jacobian $dx=d\eta/P$ and the two source
multipliers $\sqrt r=P w_\beta$ give
\eqref{greenV4:inner-kernel} with exactly one factor $P$.
The squared Hilbert--Schmidt integral of the omitted kernel
is over the union where $\eta\notin J$ or $\eta'\notin J$.
By \eqref{greenV4:bracket-bound}, it is at most
\[
 2C P^2\bigl(R^{-1/2}+P^2R^{-3/2}\bigr)^2
                              M_{\rm all}M_{\rm tail},
\]
which proves \eqref{greenV4:tail-HS}.

Lemma~\ref{extcutv4:tails} gives $M_{\rm all}\le C$ and
$M_{\rm tail}\le P^{-N_1}$ for any prescribed $N_1$ and sufficiently large $K$.
Finally $R\ge Ma$ and $a\ge1$ imply
\[
 P(R^{-1/2}+P^2R^{-3/2})\le CP^3.
\]
Choose $N_1\ge2N+6$ in \eqref{greenV4:tail-HS}.
\end{proof}

\section{The scalar threshold operator in the reaction zone}
\label{thresholdv4:section}

Put $q=e^{-\vartheta}/2$, $V=q\vartheta$, and
\[
 u_-(x)=\vartheta(x)\int_{-\infty}^x\vartheta(t)^{-2}\,dt,
 \qquad
 R_0(x,y)=u_-(\min(x,y))\vartheta(\max(x,y)).
\]
Both $u_-$ and $\vartheta$ solve $-u''+qu=0$, and
$u_-'\vartheta-u_-\vartheta'=1$. The profile tails give
$u_-(x)\to1$ at $-\infty$ and $u_-(x)=O(e^{x/\sqrt2})$
at $+\infty$. The kernel $R_0$ is the zero-energy Green
function with a bounded left branch and a decaying right branch.
It need not define a bounded operator on unweighted $L^2$ by itself.

\begin{lemma}[A compact operator with a simple threshold eigenvalue]
\label{thresholdv4:lemma}
On $L^2(\mathbb R)$ define $S_0$ by the kernel
\[
 S_0(x,y)=\sqrt{V(x)}R_0(x,y)\sqrt{V(y)}.
\]
It is compact and self-adjoint, its norm is one, and one is a
simple eigenvalue with normalized eigenvector
\[
 e=\sqrt3\sqrt V\,|\vartheta'|.
\]
There is no other eigenvalue of modulus one. In particular
$I-S_0$ has a bounded inverse on $e^\perp$.
For $u=\sqrt V$ and $v=\vartheta\sqrt V$, one has
\[
 \langle e,u\rangle=\frac{\sqrt3}{2},\qquad
 \langle v,e\rangle=\sqrt3.
\]
\end{lemma}

\begin{proof}
On the negative half-line $u_-$ is bounded and
$\vartheta(x)\le C(1+|x|)$; on the positive half-line the
two fundamental solutions have opposite exponential rates.
Splitting according to the signs and order of $x,y$ gives
\[
 0<R_0(x,y)\le C(1+|x|)(1+|y|).
\]
The function $V$ has exponential decay with polynomial
prefactors at both ends. Thus the displayed kernel of $S_0$
is square-integrable on $\mathbb R^2$. It defines a compact
self-adjoint operator and is strictly positive everywhere.

Differentiating the profile equation gives
\[
 (-\partial_x^2+q)|\vartheta'|=V|\vartheta'|.
\]
The bounded left and decaying right conditions determine the
solution uniquely: no nonzero linear combination of $u_-$
and $\vartheta$ satisfies both. The Green formula therefore
gives $R_0(V|\vartheta'|)=|\vartheta'|$, and hence
$S_0e=e$. All integrals here converge absolutely by the
profile tails.

For any complex $g\in L^2$, the elementary inequality
\[
 2|g(x)g(y)|\le
 |g(x)|^2\frac{e(y)}{e(x)}
       +|g(y)|^2\frac{e(x)}{e(y)}
\]
and $S_0e=e$ imply
$|\langle g,S_0g\rangle|\le\|g\|_2^2$.
Self-adjointness gives $\|S_0\|\le1$, and the eigenvector
gives equality. The operator is also positive semidefinite.
Indeed, for smooth compactly supported $h$, put
$u=R_0(\sqrt Vh)$. Its bounded left and decaying right branches
make the boundary terms vanish in the identity
\[
 \langle h,S_0h\rangle=\int_{\mathbb R}(|u'|^2+q|u|^2)\,dx\ge0.
\]
The integral is finite even though $u$ need not be in $L^2$
at the left end, and density extends this inequality to every
$h\in L^2$. Thus $-1$ cannot be an eigenvalue. Equality for
an eigenfunction of eigenvalue one forces $|g|/e$ to be constant
almost everywhere; strict positivity of the kernel also forces
constant complex phase. Such a vector is therefore a multiple
of $e$. Compactness supplies a positive spectral separation
from one on $e^\perp$.

Finally use $\vartheta'=-\sqrt{F(\vartheta)}$,
$F(s)=1-(1+s)e^{-s}$, and $F'(s)=se^{-s}$. Changing
variables from $x$ to $s=\vartheta(x)$ gives exactly
\[
 \int V|\vartheta'|\,dx=\frac12\int_0^\infty se^{-s}\,ds
       =\frac12,
 \qquad
 \int V\vartheta|\vartheta'|\,dx
       =\frac12\int_0^\infty s^2e^{-s}\,ds=1,
\]
and
\[
 \int V(\vartheta')^2\,dx
       =\frac12\int_0^\infty F'(s)\sqrt{F(s)}\,ds
       =\frac13.
\]
These identities prove the normalization and the two pairings.
\end{proof}

\section{The analytic inner count near equal diffusivities}
\label{innercountv4:section}

Retain $q=e^{-\vartheta}/2$, $V=q\vartheta$, $w=\sqrt V$,
and the threshold operator of Lemma~\ref{thresholdv4:lemma}.
For a fixed Lewis number $L\ge1$, define on $L^2(\mathbb R)^2$
\[
 \mathscr L_L\binom\phi\psi=
 \binom{L^{-1}(\phi''-q\phi-V\psi)}
       {\psi''+q\phi+V\psi},\qquad
 D(\mathscr L_L)=H^2(\mathbb R)^2.
\]
In rank-one operator formulas we write
$u\langle v,\cdot\rangle$ for the map
$h\mapsto u\int\overline v\,h$, with the measure of the
underlying Hilbert space. Thus the pairing in these formulas
is linear in its second argument.

\begin{lemma}[A holomorphic threshold family]
\label{innercountv4:analytic}
For $\Omega\notin(-\infty,0]$ put
\[
 \begin{gathered}
 G_\Omega=(\Omega-\partial^2)^{-1},\qquad
 R_\Omega=(L\Omega-\partial^2+q)^{-1},\\
 S(k,L)=w[I+(L-1)k^2G_{k^2}]R_{k^2}w,
 \quad \Omega=k^2,\quad \operatorname{Re}k>0.
 \end{gathered}
\]
There is a fixed complex neighborhood of $(k,\sqrt L)=(0,1)$
on which $S$ extends as a holomorphic Hilbert--Schmidt family.
At its center and along $k=0$ it satisfies
\[
 S(0,L)=S_0+\frac{\sqrt L-1}{2}
                    w\langle\vartheta w,\cdot\rangle,
 \qquad
 \partial_k S(0,1)=-(\vartheta w)
                              \langle\vartheta w,\cdot\rangle.
\]
For $\operatorname{Re}k>0$ sufficiently small, $k^2$ is an
eigenvalue of $\mathscr L_L$ if and only if $I-S(k,L)$ is
not invertible.
\end{lemma}

\begin{proof}
Set $\ell=\sqrt L\,k$. The scalar equation
$-u''+(q+\ell^2)u=0$ has a left solution
$u_-^\ell(x)=e^{\ell x}h_\ell(x)$ with $h_\ell\to1$
as $x\to-\infty$. On each left half-line its Volterra equation is
\[
 h_\ell(x)=1+\int_{-\infty}^x
       \frac{1-e^{-2\ell(x-t)}}{2\ell}
                           q(t)h_\ell(t)\,dt.
\]
The quotient at $\ell=0$ is $x-t$. Since $q(t)=O(e^t)$
at the left end, iteration is locally uniform and holomorphic
for $|\ell|<\delta$, with
$h_\ell(x)=1+O(e^x)$ uniformly for $x\le0$ after fixing a
sufficiently small $\delta>0$.
At the right end $q-1/2=O(e^{-x/\sqrt2})$.
The right Volterra equation gives a solution $u_+^\ell$
decaying at rate $\gamma(\ell)=\sqrt{1/2+\ell^2}$;
it is holomorphic in $\ell^2$ and may be normalized so that
$u_+^0=\vartheta$.
The Wronskian
\[
 W_\ell=(u_-^\ell)'u_+^\ell-u_-^\ell(u_+^\ell)'
\]
has $W_0=1$ and is nonzero on a smaller neighborhood.
Thus the continued scalar kernel is
\[
 R_{k^2}(x,y)=
 \frac{u_-^\ell(\min(x,y))u_+^\ell(\max(x,y))}{W_\ell}.
\]
The Volterra bounds, propagated over the finite interval between
the two ends, give on a sufficiently small parameter polydisc
\[
 |R_{k^2}(x,y)|\le C(1+|x|)(1+|y|)
                     e^{C\delta(|x|+|y|)}.
\]
On a right half-line the sharper bound keeps the factor
$e^{-\operatorname{Re}\gamma(\ell)|x-y|}$, apart from a
decaying product. These estimates also follow by writing the
right fundamental solutions as $e^{\pm\gamma x}$ times
uniformly bounded Volterra factors. They imply Hilbert--Schmidt
holomorphy of $wR_{k^2}w$, since $w$ decays exponentially at
both ends.

For the apparently singular convolution put
$b=\min(x,y,0)$. On $t<b$ its principal part is integrated
exactly:
\[
 \frac{k}{2}\int_{-\infty}^{b}
 e^{-k(x-t)}\frac{e^{\ell t}u_+^\ell(y)}{W_\ell}\,dt
 =\frac{e^{-kx+(k+\ell)b}}{2(1+\sqrt L)}
                          \frac{u_+^\ell(y)}{W_\ell}.
\]
The remainder on this interval contains the additional factor
$h_\ell(t)-1=O(e^t)$, so its integral is holomorphic on
the same small polydisc, including $k=0$.
On $t>\max(x,y,0)$ the right decay rate
$\operatorname{Re}\gamma(\ell)$ is bounded below by a positive
constant, and $\gamma(\ell)+k$ remains away from zero.
This integral is holomorphic too. The intervening interval is
finite. The preceding fundamental-solution estimates bound all
three pieces by
\[
 C(1+|x|+|y|)^m e^{C\delta(|x|+|y|)}
\]
for a fixed integer $m$. For the infinite intervals this follows
by integration of their retained exponential factors; for the
finite interval it follows by its length and the scalar-kernel
bound. Choosing $\delta$ smaller makes the square of this
majorant integrable after multiplication by $w(x)w(y)$.
Dominated differentiation, or Morera's theorem followed by local
boundedness in the Hilbert--Schmidt norm, proves the asserted
operator-valued holomorphy.
Only the displayed principal part survives at $k=0$; multiplying
it by $L-1$ gives $(\sqrt L-1)\vartheta(y)/2$.
This proves the formula for $S(0,L)$.

At $L=1$ the convolution term vanishes. The derivative
$v=\partial_k u_-^k|_0$ solves the zero-energy scalar equation
and has $v(x)=x+o(1)$ at the left end. Therefore
$v=c_0u_-^0-\vartheta$ and $\partial_kW_k|_0=c_0$.
The right solution has zero $k$ derivative. Differentiating the
Green formula gives
$\partial_kR_{k^2}(x,y)|_{0,L=1}=-\vartheta(x)\vartheta(y)$,
which proves the second formula.

Finally elimination in the differential system gives, for
$s=V\psi$,
\[
 \phi=-R_\Omega s,\qquad
 \psi=[I+(L-1)\Omega G_\Omega]R_\Omega s.
\]
Equivalently $h=w\psi$ satisfies $h=S(k,L)h$.
Conversely such an $h$ reconstructs a nonzero $H^2$ pair by
these formulas with $s=wh$. All multipliers are bounded,
and scalar resolvents are bounded at the indicated nonzero
parameters. The compactness already proved makes failure of
invertibility equivalent to a nonzero kernel.
\end{proof}

\begin{theorem}[One positive simple inner eigenvalue]
\label{innercountv4:theorem}
There exists $\varepsilon_*>0$ such that, for each fixed
$1<L<1+\varepsilon_*$, the only eigenvalue of $\mathscr L_L$
in $\{\operatorname{Re}\Omega\ge0\}$ is a positive
algebraically simple eigenvalue $\Omega_1(L)$. It satisfies
\[
 \sqrt{\Omega_1(L)}=\frac{\sqrt L-1}{4}+O((L-1)^2).
\]
No numerical enclosure or explicit value of $\varepsilon_*$
is required for this existential statement.
\end{theorem}

\begin{proof}
Lemma~\ref{thresholdv4:lemma} gives a simple isolated eigenvalue
one of $S(0,1)$ with normalized vector
$e=\sqrt3w|\vartheta'|$. Its other eigenvalues are separated
from one. The Riesz projection and the one-dimensional
restriction of the holomorphic family therefore give a unique
holomorphic eigenvalue $\gamma(k,L)$ near one \cite[Ch.~VII, \S1]{Kato}.
The exact overlaps of that lemma imply
\[
 \partial_k\gamma(0,1)=-|\langle\vartheta w,e\rangle|^2=-3,
 \qquad
 \partial_{\sqrt L}\gamma(0,1)
 =\tfrac12\langle e,w\rangle\langle\vartheta w,e\rangle
 =\tfrac34.
\]
The implicit function theorem gives a unique nearby solution
of $\gamma(k,L)=1$, with
$k(L)=(\sqrt L-1)/4+O((L-1)^2)$.
To exclude additional zeros in a fixed small disk, first choose
the disk so that $\gamma(k,1)-1$ has only its simple zero at
zero; Rouch\'e's theorem then preserves that count for $L$
near one. The complementary operator block stays invertible.
Reality and uniqueness imply that $k(L)$ is real, and its
expansion makes it positive for $L>1$.

At this root $\partial_k\gamma\ne0$ and $k(L)>0$.
Thus $\partial_\Omega\gamma\ne0$. The inverse of $I-S$
has a simple pole of rank one. Eliminating the inhomogeneous
differential equations uses only scalar resolvents holomorphic
at $\Omega_1$, so the differential resolvent has at most a
simple pole of rank one. The eigenfunction correspondence
makes it nonremovable. Its Riesz projection has rank one,
proving algebraic simplicity.

At $L=1$ the sum $h=\phi+\psi$ of an
eigenfunction satisfies $h''=\Omega h$. If
$\Omega\notin(-\infty,0]$, membership in $L^2$ forces $h=0$.
The other equation is
$\Omega\psi=\psi''-q(1-\vartheta)\psi$.
The positive function $v=|\vartheta'|$ obeys
$v''=q(1-\vartheta)v$. The ground-state identity on smooth
compactly supported test functions is
\[
 \int\bigl(|\psi'|^2+q(1-\vartheta)|\psi|^2\bigr)
       =\int v^2|\partial_x(\psi/v)|^2\ge0.
\]
Closure of this form makes the scalar operator nonnegative
self-adjoint and excludes such $\Omega$.
For $\Omega\notin(-\infty,0]$ the map $R_\Omega:L^2\to H^2$ is bounded.
Since $w$ vanishes at infinity, truncation and the Rellich theorem give
compactness of $wR_\Omega$ and, by adjunction at $\bar\Omega$, of $R_\Omega w$.
Thus $S(k,L)$ is compact for every $L\ge 1$. At $L=1$, scalar elimination applies at each
such $\Omega$, so $I-S(k,1)$ is injective and hence invertible.

The reaction matrix is bounded in operator norm by
\[
 C_R=\sqrt{(1+L^{-2})(1/4+1/(4e^2))}<1,
 \qquad L\ge1.
\]
The diagonal diffusion contributes a real nonpositive quadratic
form. Pairing an eigenfunction with itself consequently gives
$\operatorname{Re}\Omega\le C_R$ and
$|\operatorname{Im}\Omega|\le C_R$; in the right half-plane
this implies $|\Omega|<2$.
On a compact annulus
$\operatorname{Re}\Omega\ge0$, $\delta^2\le|\Omega|\le4$,
the sandwiched scalar resolvents and $S$ are norm-continuous
in $(\Omega,L)$. This follows either from their resolvent
identities or from the exponentially decaying scalar kernels,
uniformly away from the negative real axis and zero.
The bounded inverse at $L=1$ and a finite compact cover give
invertibility there for $L$ sufficiently close to one.
Together with the local count this excludes all other nonzero
eigenvalues in the closed right half-plane.

At $\Omega=0$, the two equations imply
$(\phi+\psi)''=0$ for every $L$. An $L^2$ solution has
$\phi+\psi=0$ and hence solves the preceding scalar equation
at zero. An exact fundamental pair is
$v=|\vartheta'|$ and $v(x)\int_0^xv(t)^{-2}\,dt$;
these have respective left asymptotics $1$ and $x+O(1)$.
No nonzero linear combination belongs to $L^2$ there.
Thus zero is not an eigenvalue, completing the count.
\end{proof}

\section{The scalar outer transition, including its variable-drift amplitude}
\label{outv4:section}

Throughout this section the thermal diffusivity is one.  Fix
$\nu\in[1/2,1)$ and $c_{\rm strip}\in(0,1/4]$. Constants may depend on
$\nu,c_{\rm strip}$, and in particular are not uniform as $\nu\uparrow1$.
We denote the outer transition coefficient by $c_{\rm out}$.

\begin{theorem}[Quantitative scalar transition exclusion]
\label{outv4:theorem}
There are $M>1$, $a_0>1$ and $C\ge1$ with the following property.
Let $a\ge a_0$, $0\le\mu\le1$, and
\[
 \operatorname{Re}z\ge-c_{\rm strip}a,\qquad |\lambda|\ge Ma,
 \qquad \lambda=z-a.
\]
For $d\in\{1,\nu\}$ set $\lambda_1=\lambda$,
$\lambda_\nu=\lambda-\mu$, and let $g_d$ be the solution of
\[
 dg_d''+axg_d'=\lambda_dg_d,\qquad g_d(0)=1,\quad g_d'(0)=0.
\]
Let $Y$ be a nonzero solution of
$Y''-axY'=zY$ with the polynomial, rather than Gaussian,
branch at infinity, and put $g_-=e^{-ax^2/2}Y$.  Then
$g_d$ has no zero on $[0,1]$, and $g_-$ has no zero on
$[1,\infty)$. Thus
\[
 V_d=\frac{g_d'}{g_d},\qquad U=\frac{g_-'}{g_-},\qquad
 c_{\rm out}(z)=\frac{V_\nu(1)-V_1(1)}{V_1(1)-U(1)}
\]
are defined.  They obey
\begin{equation}\label{outv4:bound}
 C^{-1}\frac{|\lambda|^2}{(a^2+|\lambda|)^2}
 \le |c_{\rm out}(z)|
 \le C\frac{|\lambda|^2}{(a^2+|\lambda|)^2}.
\end{equation}
In particular, $c_{\rm out}$ has no zero in this region, and
$|c_{\rm out}|^{-1}\le Ca^2$.

For a common argument $\lambda$, write
\[
 Q_d=(a^2+4d\lambda)^{1/2},\qquad
 v_{+,d}=\frac{Q_d-a}{2d},\qquad
 \Delta=v_{+,\nu}-v_{+,1},
\]
with principal square roots. The estimate is obtained from the
more precise identities
\begin{align}
 \Delta&=\frac{8(1-\nu)\lambda^2}
 {(Q_1+Q_\nu)(a+Q_\nu)(a+Q_1)},\label{outv4:Delta}\\
 V_\nu(1)-V_1(1)&=\Delta+\mathcal E_N,
 \qquad |\mathcal E_N|\le\tfrac12|\Delta|,\label{outv4:num}\\
 V_1(1)-U(1)&=Q_1+\mathcal E_D,
 \qquad |\mathcal E_D|\le C.\label{outv4:den}
\end{align}
The constants in \eqref{outv4:num} are achieved by increasing
$M$ and then $a_0$.  There is no upper restriction on $|z|$.
\end{theorem}

\begin{proof}
All constants in estimates before the final comparison can be
chosen uniformly for $d\in[1/2,1]$.  Put $\rho_d=|\lambda_d|$.
Increasing $M$ ensures $\rho_d\asymp|\lambda|$ and
\[
 |\arg\lambda_d|\le\pi/2+\delta,\qquad
 \sin\delta\le C/M.
\]
In particular $\lambda_d$ is not a nonpositive real number.
For $x\ge0$ define
\[
 Q_d(x)=(a^2x^2+4d\lambda_d)^{1/2},\qquad
 v_{\pm,d}(x)=\frac{-ax\pm Q_d(x)}{2d}.
\]
Elementary plane geometry, with $M$ large, gives
\begin{equation}\label{outv4:sector}
 \operatorname{Re}Q_d(x)\ge c|Q_d(x)|,\quad
 |Q_d(x)|\asymp(a^2x^2+\rho_d)^{1/2},\quad
 |v_{\pm,d}(x)|\le C|Q_d(x)|/d.
\end{equation}
It also gives
$|v_{+,d}(x)|\le C\rho_d/(ax+|Q_d(x)|)$ and
$v_{\pm,d}'=\mp av_{\pm,d}/Q_d$.

\emph{The even solution.}
Multiplication of
$(de^{ax^2/(2d)}g_d')'=\lambda_de^{ax^2/(2d)}g_d$
by $\overline{g_d}$ and integration from zero give
\begin{equation}\label{outv4:energy}
 de^{ax^2/(2d)}g_d'(x)\overline{g_d(x)}
 =\int_0^x e^{at^2/(2d)}
       \left(d|g_d'(t)|^2+\lambda_d|g_d(t)|^2\right)dt.
\end{equation}
A zero at a positive $x$ would force $\lambda_d$ to be negative
real.  Moreover $V_d(x)$ belongs to the cone generated by
$1$ and $\lambda_d$, and hence
$\operatorname{Re}V_d\ge-\sin\delta\,|V_d|$.
Set $e_d=V_d-v_{+,d}$. Its exact equation is
\[
 e_d'=-\omega_de_d+\frac{av_{+,d}}{Q_d},\qquad
 \omega_d=V_d+\frac{Q_d+ax}{2d},\qquad
 e_d(0)=-\frac{Q_d(0)}{2d}.
\]
Bootstrap $|e_d|\le B|Q_d|/d$ on $[0,x]$, with fixed $B$.
The cone bound and \eqref{outv4:sector} imply
$\operatorname{Re}\omega_d\ge c|Q_d|/d$ if $M$ is large
relative to $B$. Variation of constants then gives
\[
 |e_d(x)|\le C\frac{|Q_d(x)|}{d}
       +C\frac a{\sqrt{\rho_d}}.
\]
Here $|Q_d(0)|\le C|Q_d(x)|$, and the second term follows
from $|av_{+,d}/Q_d|\le Ca/d$ and the uniform lower bound
$|Q_d|\ge c\sqrt{\rho_d}$. Since
$a/\rho_d\le C/M$, one first chooses $B$ larger than the
first fixed constant and then $M$ large. The resulting strict
bootstrap inequality proves $|e_d|\le C|Q_d|/d$ on $[0,1]$.

Restart variation of constants at $x=1/2$. On $[1/2,1]$
the decay rate is at least $c(a+\sqrt{\rho_d})$ and
\[
 \left|\frac{av_{+,d}}{Q_d}\right|
 \le Ca\min(1,\rho_d/a^2).
\]
Consequently
\begin{equation}\label{outv4:even-error}
 |e_d(1)|\le
 C\frac{a}{a+\sqrt{\rho_d}}\min(1,\rho_d/a^2)
 +C(a+\sqrt{\rho_d})e^{-c(a+\sqrt{\rho_d})}.
\end{equation}
The exponentially small term is bounded by $Ce^{-c'a}$
after reducing $c'$. This estimate works also when
$|z|/a^2$ is unbounded.

\emph{The recessive solution and its amplitude.}
For completeness the polynomial solution can be constructed
without a large-parameter special-function expansion. Put
$b=z/(2a)$ and $s=ax^2/2$. For $\operatorname{Re}b>-1$
use the analytic continuation of the Laplace integral
\begin{equation}\label{outv4:recessive-integral}
 Y(x)=\frac1{\Gamma(b+1)}\int_0^\infty e^{-st}
 t^b(1+t)^{-b-1/2}
 \left(s+\frac{b+1/2}{1+t}\right)dt .
\end{equation}
For $\operatorname{Re}b>0$, integration by parts identifies
this with
$\Gamma(b)^{-1}\int_0^\infty e^{-st}t^{b-1}
(1+t)^{-b-1/2}dt$. Differentiation and integration by parts
show $sY_{ss}+(1/2-s)Y_s-bY=0$ there and then throughout
$\operatorname{Re}b>-1$ by analyticity.  The latter region
contains our strip. Scaling $t=u/s$ in
\eqref{outv4:recessive-integral} gives, for each fixed $a,z$,
\[
 Y(x)=s^{-b}(1+O(s^{-1})),\qquad
 Y'(x)/Y(x)=-z/(ax)+O(x^{-3})
 \quad(x\longrightarrow\infty).
\]
The differentiated expansion follows by differentiating the
integral; its constants need not be uniform in $z$, since it
only starts the backward bootstrap below.

The transformed function $g_-=e^{-ax^2/2}Y$ solves
$g_-''+axg_-'=\lambda g_-$. If it vanished at some $x_0\ge1$,
integrating the counterpart of \eqref{outv4:energy} from
$x_0$ to infinity would force $\lambda$ negative real. All
boundary terms at infinity vanish because of the Gaussian
factor. Thus $U=g_-'/g_-$ is defined. Put
$e_-=U-v_{-,1}$. Then
\[
 e_-'=(Q_1-e_-)e_- -\frac{av_{-,1}}{Q_1},\qquad
 e_-(x)=-x^{-1}+O(x^{-3})\quad(x\longrightarrow\infty),
\]
where here $Q_1(x)$ is computed with $\lambda$.
While $|e_-|\le\varepsilon|Q_1|$ on $[x,\infty)$ for a
fixed sufficiently small $\varepsilon>0$, backward variation
of constants gives
\[
 e_-(x)=\int_x^\infty
 \exp\left(-\int_x^t(Q_1-e_-)(u)du\right)
 \frac{av_{-,1}(t)}{Q_1(t)}dt,\qquad
 |e_-(x)|\le C/x.
\]
Indeed the forcing is at most $Ca$, the real decay rate is
at least $c|Q_1(t)|\ge cat$, and integration of the resulting
Gaussian bound gives $C/x$. Since $C/x<\varepsilon|Q_1(x)|$
for all $x\ge1$ once $a$ is large, continuation backward from
infinity closes the bootstrap. In particular $|e_-(1)|\le C$.
This proves \eqref{outv4:den}, including the change in the
temperature Green-function amplitude caused by the variable drift.

\emph{The numerator and its relative error.}
Rationalizing the two roots gives \eqref{outv4:Delta}, and
\eqref{outv4:sector} at $x=1$ implies
\[
 |\Delta|\asymp
 (1-\nu)\frac{|\lambda|^2}{(a^2+|\lambda|)^{3/2}}.
\]
The change from $\lambda$ to $\lambda-\mu$ in the fuel root
has modulus at most $C\mu/(a+\sqrt{|\lambda|})$, since
$\partial_\lambda v_{+,\nu}=1/Q_\nu$ and the same sector
bounds hold on that connecting segment. Combining this with
\eqref{outv4:even-error} gives, for $\rho=|\lambda|$,
\[
 |\mathcal E_N|\le
 C\frac a{a+\sqrt\rho}\min(1,\rho/a^2)
 +Ce^{-c'a}+\frac{C\mu}{a+\sqrt\rho}.
\]
If $Ma\le\rho\le a^2$, its ratio to $|\Delta|$ is at most
\[
 \frac{C}{1-\nu}
   \left(\frac a\rho+\frac{\mu a^2}{\rho^2}
                       +\frac{a^3e^{-c'a}}{\rho^2}\right).
\]
If $\rho\ge a^2$, that ratio is at most
$C(a+\mu)/((1-\nu)\rho)+Ce^{-c'a}/((1-\nu)\sqrt\rho)$.
First enlarge $M$ and then $a_0$ to make both at most $1/2$.
Finally \eqref{outv4:den} gives
$|V_1(1)-U(1)|\asymp(a^2+\rho)^{1/2}$. Division proves
\eqref{outv4:bound}.
\end{proof}

\begin{lemma}[A quantitative rank-one inversion formula]
\label{outv4:rankone}
Let $S_0$ be a compact self-adjoint operator on a Hilbert space,
with a simple eigenvalue one and normalized eigenvector $e$.
Assume $I-S_0$ is invertible on $e^\perp$, with inverse $T$.
Let $u,v$ satisfy $u_e=\langle e,u\rangle\ne0$ and
$v_e=\langle v,e\rangle\ne0$, using the inner product linear
in its second argument. For $c\ne0$ define
$A_c=I-S_0-c\,u\langle v,\cdot\rangle$. Then
\[
 \|A_c^{-1}\|\le C(1+|c|^{-1}),
\]
where $C$ depends only on $T,u,v,u_e,v_e$. In particular, if
$S=S_0+c_{\rm out}u\langle v,\cdot\rangle+E$ and
$\|E\|=o(a^{-2})$ uniformly on the part of the region of
Theorem~\ref{outv4:theorem} where $|z-a|\le C_0a^2$, for a
fixed $C_0>0$, then $I-S$ is invertible there
for large $a$, with inverse norm at most $Ca^2$.
\end{lemma}

\begin{proof}
Write $Q=I-e\langle e,\cdot\rangle$, $x=\alpha e+y$,
$y\perp e$, and $t=\langle v,x\rangle$. The equation
$A_cx=b$ gives the exact formulas
\[
 t=-\frac{\langle e,b\rangle}{cu_e},\qquad
 y=T\left(Qb-Qu\frac{\langle e,b\rangle}{u_e}\right),
 \qquad \alpha=\frac{t-\langle v,y\rangle}{v_e}.
\]
They prove existence, uniqueness and the stated bound.
The last assertion is the Neumann series applied to
$A_{c_{\rm out}}-E$.
\end{proof}

\section{A coupled reduction on the drift transition strip}
\label{transv4:section}

Fix $\nu\in[1/2,1)$ and a strip width $c_{\rm strip}\in(0,1/4]$.
All constants may depend on these two numbers. Let
\[
 A_d=d\partial_x^2-ax\partial_x,\qquad m(x)=e^{-ax^2/2},
 \qquad X=L^2((0,\infty),m(x)\,dx),
\]
with the Neumann condition at zero. All resolvent kernels below
are kernels with respect to Lebesgue measure $dx$, unless a
conjugation is explicitly indicated. Put
\[
 \Gamma_z=(z-A_1)^{-1},\qquad
 \Phi_z=(z-A_\nu+E-\mu)^{-1},\qquad
 K_z=\Gamma_z(I-E\Phi_z).
\]
For $r=\nu^{-1}Ef$, the Birman--Schwinger reduction (see \cite{BehrndtElstGesztesy}) uses the operator
$S_z=r^{1/2}K_zr^{1/2}$ on $X$.

\begin{theorem}[Uniform coupled transition reduction]
\label{transv4:theorem}
Let $a\to\infty$, $0\le\mu\le1$, and
$e^{c a}\le P\le e^{C a}$ for fixed positive $c,C$.
Let $E,f$ be positive real smooth functions with bounded $Ef$, and define
\[
 \eta=c_0+P(x-1),\quad \eta_0=c_0-P,\quad
 q_\beta=\frac{E}{\nu P^2},\quad V_\beta=q_\beta f,\quad
 w_\beta=\sqrt{V_\beta}.
\]
Here $c_0$ is the fixed centering constant of the limiting profile.
Extend $V_\beta$ and $w_\beta$ by zero on $(-\infty,\eta_0)$.
Assume the following quantitative profile properties.
\begin{enumerate}
\item $E(x)\le CP^2(1+x)^{-2}$,
$\int_{\eta_0}^\infty V_\beta\,d\eta\le C$, and there are
fixed $h,c_h>0$ such that
$q_\beta\ge c_h$ on $[h,\eta(2)]$.
\item Write $q=\tfrac12e^{-\vartheta}$,
$V=q\vartheta$, $w=\sqrt V$, where
$\vartheta''=q\vartheta$ and
$\vartheta'=-\sqrt{1-(1+\vartheta)e^{-\vartheta}}$ with the
fixed centering. For every fixed sufficiently large $K$, with
$Z=K\log P$ and $J=(-Z,Z)$, there is a fixed polynomial $N_K$
such that on $J$
\[
 |q_\beta/q-1|+|w_\beta/w-1|\le N_K(a)/P.
\]
\item For every fixed $N>0$, $K$ may be chosen large enough that,
for $x_c=1+(-Z-c_0)/P$,
\[
 \int_{\mathbb R\setminus J}V_\beta\,d\eta\le P^{-N},\qquad
 \sup_{0\le x\le x_c}E(x)\le P^{-N}.
\]
\end{enumerate}
The assembled family satisfies these hypotheses by
Lemmas~\ref{extcutv4:relative} and \ref{extcutv4:tails}.

Fix $C_0>0$. There are $M,a_0,C$ and a fixed polynomial $N_*$
such that, uniformly for $a\ge a_0$ and
\begin{equation}\label{transv4:region}
 \operatorname{Re}z\ge-c_{\rm strip}a,\qquad
 Ma\le|z-a|\le C_0a^2,
\end{equation}
one has
\begin{equation}\label{transv4:reduction}
 \left\|\check S_z-S_0-c_{\rm out}(z)\,
              w\langle\vartheta w,\cdot\rangle\right\|
       \le\frac{N_*(a)}P=o(a^{-2}).
\end{equation}
Here $\check S_z$ is $S_z$ under the unitary map
$u\mapsto P^{-1/2}m(x(\eta))^{1/2}u(x(\eta))$, followed by
extension by zero; $S_0=wR_0w$, where $R_0$ is the zero-energy
Green function of $-\partial_\eta^2+q$ with bounded left
branch and decaying right branch; and $c_{\rm out}$ is the
exact variable-drift coefficient of
Theorem~\ref{outv4:theorem}.
Consequently $I-\check S_z$ is invertible throughout
\eqref{transv4:region}, with
\begin{equation}\label{transv4:inverse}
 \|(I-\check S_z)^{-1}\|\le
 C\frac{(a^2+|z-a|)^2}{|z-a|^2}\le Ca^2.
\end{equation}

\end{theorem}

\begin{proof}
Choose $M$ sufficiently large for the scalar outer theorem and
the common-weight scalar Green estimate
(Lemma~\ref{greenV4:scalar} and Corollary~\ref{greenV4:bracket}). Then
$|z|\asymp|z-a|\ge ca$ and $|z|\le Ca^2$ on
\eqref{transv4:region}. The global estimate just mentioned is
\begin{equation}\label{transv4:global}
 |\widehat\Gamma_z(x,y)|+|\widehat\Phi_z(x,y)|
       \le C|z|^{-1/2},\qquad
 |\widehat K_z(x,y)|
       \le C(|z|^{-1/2}+P^2|z|^{-3/2}),
\end{equation}
where hats denote conjugation by $m^{1/2}$.

\emph{1. The even fuel solution at the cold cut.}
Let $H_1$ be the even solution of $A_1H_1=zH_1$, and let
$Y$ be its polynomial branch at infinity. Set
\[
 g_1=e^{-ax^2/2}H_1,\quad g_-=e^{-ax^2/2}Y,\quad
 V_1=g_1'/g_1,\quad U=g_-'/g_-.
\]
Let $H_\nu$ be the free even fuel solution
$A_\nu H_\nu=(z-\mu)H_\nu$ and
$V_\nu=(e^{-ax^2/(2\nu)}H_\nu)'/
(e^{-ax^2/(2\nu)}H_\nu)$.
Finally let $H_E(0)=1$, $H_E'(0)=0$ solve
\[
 \nu H_E''-axH_E'=(z-\mu+E)H_E,\qquad
 V_E=H_E'/H_E-ax/\nu.
\]
The transformed energy identity has the form
\[
 \nu e^{ax^2/(2\nu)}g_E'\overline{g_E}
 =\int_0^x e^{at^2/(2\nu)}
       (\nu|g_E'|^2+(z-a-\mu+E)|g_E|^2)dt.
\]
Since $E$ is real nonnegative and $z-a-\mu$ lies in the
sector used in the scalar theorem, this excludes zeros and
puts $V_E$ in the same cone generated by $1$ and $z-a-\mu$.
The even Riccati bootstrap in that theorem therefore applies
on $[0,x_c]$ with one extra forcing term $E/\nu$.
By the third profile hypothesis this term is arbitrarily small;
in particular
\[
 |V_E|+|V_\nu|+|V_1|\le Ca
       \quad(0\le x\le x_c).
\]
Subtracting the Riccati equations gives the exact equation
\[
 \nu(V_E-V_\nu)'=E-
       [ax+\nu(V_E+V_\nu)](V_E-V_\nu),\qquad
 (V_E-V_\nu)(0)=0.
\]
Hence $|V_E-V_\nu|(x_c)\le Ce^{Ca}\sup_{[0,x_c]}E$.
Since $\log P\asymp a$, the third hypothesis, with its
exponent increased first, makes this at most $P^{-10}$.
The same reasoning gives
\begin{equation}\label{transv4:iota}
 |\iota|\le P^{-10},\qquad
 \iota=\int_0^{x_c}
 \frac{g_1(t)H_E(t)}{g_1(x_c)H_E(x_c)}E(t)\,dt.
\end{equation}
Indeed the two logarithmic derivatives in this ratio have
modulus at most $Ca$.

The scalar theorem, followed over a distance $O(Z/P)$ with
the Riccati equations, gives on $[x_c,x(Z)]$
\begin{equation}\label{transv4:outerlocal}
 |V_1|+|V_\nu|+|U|\le Ca,\quad
 |V_1-U|\ge ca,\quad
 \operatorname{Re}(V_\nu+ax/(2\nu))\ge ca.
\end{equation}
For the last inequality use
$V_\nu+ax/(2\nu)=Q_\nu(x)/(2\nu)+O(1)$
near $x=1$. Its real part is at least $ca$.
Thus the symmetric fuel logarithmic derivative at the cut,
\[
 \theta_c=\frac{V_E(x_c)+ax_c/(2\nu)}P,
\]
satisfies $\operatorname{Re}\theta_c\ge ca/P$ and
$|\theta_c|\le Ca/P$.

\emph{2. A local fuel Green estimate valid in the negative strip.}
Conjugate the fuel equation now by its native weight
$e^{-ax^2/(4\nu)}$, solely to obtain a scalar Green function
on the cut half-line. In the $\eta$ variable its potential is
\[
 Q_\beta(\eta)=q_\beta(\eta)+
   \frac{z-\mu-a/2}{\nu P^2}
       +\frac{a^2x(\eta)^2}{4\nu^2P^2}.
\]
For $\eta\ge-Z$, one has
$\operatorname{Re}Q_\beta-q_\beta\ge ca^2/P^2$
for all large $a$, since $x_c\to1$. Let $G_\beta$ be the
Green function of $-\partial_\eta^2+Q_\beta$ with
$u'(-Z)=\theta_cu(-Z)$ and the square-integrable branch
at infinity. The strictly positive real form on this half-line
makes it well defined. For compactly supported sources the
common-space fuel resolvent also lies in the native Gaussian
space, because $m_\nu\le m$. Uniqueness therefore identifies
its restricted kernel with this native half-line Green function.
The kernel is symmetric in the sense $G_\beta(x,y)=G_\beta(y,x)$.

Put $H=\eta(2)$ and $k=\sqrt{c_h}$. Let $G_B$ be the
positive Green function for
$-\partial_\eta^2+c_h\mathbf1_{[h,H]}$, with Neumann
condition at $-Z$ and bounded branch at infinity.
The one-dimensional Kato inequality \cite{KatoInequality} and the maximum principle
give
\begin{equation}\label{transv4:domination}
 |G_\beta(x,y)|\le G_B(x,y)
 \le C(1+y_-)
 e^{-k\,|[\min(x,y),\max(x,y)]\cap[h,H]|},
 \qquad y\in J, x\ge-Z.
\end{equation}
To see the first inequality directly, apply
$-\partial^2|u|+\operatorname{Re}Q_\beta|u|\le|F|$
to a smooth compactly supported right side. At the left
endpoint $|u|'=\operatorname{Re}\theta_c|u|\ge0$,
and at infinity $|u|\to0$. Compare with $G_B|F|$, which
is positive and bounded at infinity, and approximate a delta
source. For the second inequality the left homogeneous solution
is $1$ up to $h$ and $\cosh(k(x-h))$ on $[h,H]$;
the right solution is $1$ beyond $H$ and
$\cosh(k(H-x))$ on $[h,H]$. Their Wronskian has modulus
$k\sinh(k(H-h))$. Their linear continuations outside the
barrier give the displayed bound, uniformly since $H-h\to\infty$.

The thermal-weight fuel kernel used in the decomposition is
\[
 \mathfrak R_\beta(\eta,\eta'):=
       \nu P\widehat\Phi_z(x(\eta),x(\eta'))
 =e^{b_0(x(\eta)^2-x(\eta')^2)}G_\beta(\eta,\eta'),
 \qquad b_0=\frac{a(1-\nu)}{4\nu}.
\]
On $J^2$ this exponential is $1+O(aZ/P)$.
On $[-Z,H]$, its logarithmic derivative is $O(a/P)$;
it can be absorbed into half the exponential rate in
\eqref{transv4:domination}, with a bounded factor for the
part of the interval below $h$.

The far part also has an explicit integrable bound. For
$x\ge2$ set
$F(x)=\exp[-\gamma a(x^2-4)]$, with
$\gamma=(2-\nu)/(8\nu)$. Substitution shows
\[
 (-\partial_\eta^2+\operatorname{Re}Q_\beta)F\ge0
 \quad(x\ge2)
\]
for large $a$, because
$1/(4\nu^2)-4\gamma^2>0$.
At $x=2$, \eqref{transv4:domination} is at most
$C(1+|\eta'|)e^{-cP}$ for $\eta'\in J$.
The maximum principle on the half-line gives the same
bound times $F$ beyond $2$. In returning to
$\mathfrak R_\beta$ use
$b_0-\gamma a=-a/8$; the remaining factor $e^{Ca}$ is
absorbed into $e^{-cP}$. Therefore
\begin{equation}\label{transv4:fuelintegral}
 \int_{-Z}^\infty(1+x(\zeta)^2)
       |\mathfrak R_\beta(\zeta,\eta')|\,d\zeta
       \le CZ^2,\qquad \eta'\in J.
\end{equation}
For the bounded part use \eqref{transv4:domination}; its
nondecaying segment has length $O(Z)$. For the far part
use $d\zeta=P\,dx$ and the Gaussian bound just proved.
No global polynomial moment of $V_\beta$ is involved.

\emph{3. Comparison with the limiting fuel Green function.}
Let $u_-$ be the bounded left solution for $-\partial^2+q$,
normalized by $u_-(-\infty)=1$. Then
$R_0(x,y)=u_-(\min(x,y))\vartheta(\max(x,y))$,
with the chosen Wronskian normalization, and
\[
 \theta_0=u_-'(-Z)/u_-(-Z)=O(e^{-Z}),\qquad
 u_-(-Z)=1+O(Ze^{-Z}).
\]
The explicit limiting tails imply
\[
 \|R_0(t,\cdot)w\|_{L^2(J)}
       \le C(1+|t|)e^{-ct_+}.
\]
The finite-barrier formula and transpose symmetry give
\[
 \|wG_\beta(\cdot,t)\|_{L^2(J)}\le C(1+|t|),\qquad
 \|wG_\beta(\cdot,-Z)\|_{L^2(J)}\le C.
\]
At $x=-Z$ the corresponding pointwise bound is
$|G_\beta(-Z,t)|\le C(1+t_-)$ for $t\ge-Z$.

Green's identity on $(-Z,\infty)$ gives
\begin{align*}
 G_\beta(x,y)-R_0(x,y)
 ={}&(\theta_0-\theta_c)G_\beta(x,-Z)R_0(-Z,y)\\
 &-\int_{-Z}^\infty G_\beta(x,t)
                 (Q_\beta(t)-q(t))R_0(t,y)\,dt.
\end{align*}
This identity follows directly from the two weak forms: the
limiting exponential right column belongs to the actual
confining form domain on this cut half-line. Equivalently one
may insert compact cutoffs and pass to the limit in the energy
pairing; no pointwise derivative boundary condition at infinity
is being inferred from a value bound alone.
Let $\delta=N_K(a)/P$. Minkowski's inequality and the
preceding column estimates show
\begin{equation}\label{transv4:fuelcompare}
 \|w(G_\beta-R_0)w\|_{J\to J}
 \le C\left(\delta+\frac aP+
                      \frac{a^2Z^3}{P^2}+P^{-10}\right).
\end{equation}
Indeed the profile difference on $J$ is at most $\delta q$;
the remaining frame potential is bounded by
$Ca^2P^{-2}(1+|t|/P)^2$; and the integral on $t>Z$
has an exponentially decaying limiting column. Taking $K$
large makes this latter term at most $P^{-10}$.
The same identity evaluated at $x=-Z$ gives
\begin{equation}\label{transv4:boundarycompare}
 \|(G_\beta(-Z,\cdot)-R_0(-Z,\cdot))w\|_{L^2(J)}
 \le C\left(\delta+\frac{aZ}P+
                      \frac{a^2Z^3}{P^2}+P^{-10}\right).
\end{equation}
Here the extra $Z$ allows $G_\beta(-Z,-Z)=O(Z)$ in
the Robin term. Multiplication by the thermal-weight factor
$1+O(aZ/P)$ and replacement of $w$ by $w_\beta$ preserve
a fixed-polynomial-over-$P$ bound in both estimates.

\emph{4. The exact outer coefficient, with the cold convolution retained.}
Put $\mu_L=\mu/(1-\nu)$ and, away from $t=x$, define
$k_z(x,t)=(\partial_t^2-\mu_L)\Gamma_z(x,t)$.
Two integrations by parts, including the derivative jump
$-1$ of $\Gamma_z$, give the exact identity
\[
 K_z=\nu\Phi_z+(1-\nu)k_z\Phi_z.
\]
The boundary terms vanish at zero by evenness and at infinity
by the weighted resolvent branches. For $t<x$ and $t>x$,
respectively,
\[
 k_z(x,t)=\Gamma_z(x,t)
 \begin{cases}
 z-a-\mu_L-atV_1(t),&t<x,\\
 z-a-\mu_L-atU(t),&t>x.
 \end{cases}
\]
For a source supported in $(x_c,\infty)$, its fuel resolvent
is proportional to $H_E$ on $(0,x_c)$. For $x\ge x_c$ the branch
$t<x$ applies throughout this cold interval. Integration gives
\[
 (K_zg)(x)=\nu(\Phi_zg)(x)
 +\nu\widehat c\,\frac{Y(x)}{Y(x_c)}(\Phi_zg)(x_c)
 +(1-\nu)\int_{x_c}^\infty k_z(x,t)(\Phi_zg)(t)dt,
\]
where
\begin{equation}\label{transv4:chat}
 \widehat c=
 \frac{V_E(x_c)-V_1(x_c)-\nu^{-1}\iota}
                  {V_1(x_c)-U(x_c)}.
\end{equation}
Indeed, for $t<x_c\le x$, the thermal Green function is
\[
 \Gamma_z(x,t)=\frac{Y(x)}{Y(x_c)}
   \frac{g_1(t)}{g_1(x_c)[V_1(x_c)-U(x_c)]}.
\]
The equations for $g_1$ and $H_E$ give
\[
 \frac{d}{dt}\bigl[\nu(g_1H_E'-g_1'H_E)-atg_1H_E\bigr]
 =(1-\nu)(g_1''-\mu_Lg_1)H_E+Eg_1H_E.
\]
The bracket vanishes at zero. Integrating to $x_c$ and dividing
by $g_1(x_c)H_E(x_c)$ gives
\[
 \frac{(1-\nu)\int_0^{x_c}(g_1''-\mu_Lg_1)H_E\,dt}
      {g_1(x_c)H_E(x_c)}
 =\nu(V_E(x_c)-V_1(x_c))-\iota.
\]
This proves \eqref{transv4:chat}.

By \eqref{transv4:iota}, \eqref{transv4:outerlocal} and
the Riccati equations,
\begin{equation}\label{transv4:chatcompare}
 |\widehat c-c_{\rm out}(z)|\le CaZ/P+P^{-9}.
\end{equation}
For example the derivative of
$(V_\nu-V_1)/(V_1-U)$ is $O(a)$ near $1$, and
$1-x_c=O(Z/P)$.

Under the unitary inner rescaling, on $J\times J$ the exact
identity reads
\[
 \check S_z=\mathsf Z_\beta+
        \widehat c\,\phi_\beta\langle\overline{\psi_\beta},\cdot\rangle
                      +\mathcal R_\beta,
\]
where, with the inner product linear in its second argument,
\[
 \mathsf Z_\beta=w_\beta\mathfrak R_\beta w_\beta,\quad
 \phi_\beta(\eta)=w_\beta(\eta)
   \frac{(Ym^{1/2})(x(\eta))}{(Ym^{1/2})(x_c)},\quad
 \psi_\beta(\eta')=\mathfrak R_\beta(-Z,\eta')w_\beta(\eta').
\]
Here $\phi_\beta\langle\overline{\psi_\beta},\cdot\rangle$ has kernel
$\phi_\beta(\eta)\psi_\beta(\eta')$.
The remainder has kernel
\[
 \mathcal R_\beta(\eta,\eta')=
 \frac{1-\nu}{\nu P}w_\beta(\eta)
  \int_{-Z}^\infty\widehat k_z(x(\eta),x(\zeta))
                  \mathfrak R_\beta(\zeta,\eta')\,d\zeta
                  w_\beta(\eta').
\]

\emph{5. Bounds for all terms of the exact decomposition.}
Equations \eqref{transv4:fuelcompare} and
\eqref{transv4:boundarycompare} imply, for a fixed polynomial
$N_1$,
\[
 \|\mathsf Z_\beta-S_0\|_{J\to J}\le N_1(a)/P,\qquad
 \|\psi_\beta-\vartheta w\|_{L^2(J)}\le N_1(a)/P.
\]
Also $|\partial_x\log(Ym^{1/2})|=|U+ax/2|\le Ca$
on the reaction cut, so
$\|\phi_\beta-w\|_{L^2(J)}\le N_1(a)/P$.
All these factors have bounded $L^2(J)$ norms.
Since $|c_{\rm out}|\le C$, \eqref{transv4:chatcompare}
controls the rank-one difference by another polynomial over $P$.

For the temperature remainder,
\eqref{transv4:global} gives
$|\widehat\Gamma_z|\le Ca^{-1/2}$.
The scalar outer proof gives $|U(t)|\le Ca(1+t)$
for $t\ge x_c$, and $|V_1(t)|\le Ca$ on the short
interval where $t<x(\eta)$ with $\eta\in J$.
Thus
\[
 |\widehat k_z(x(\eta),t)|\le Ca^{3/2}(1+t^2)
       \quad(\eta\in J, t\ge x_c).
\]
Equation \eqref{transv4:fuelintegral} now yields
\[
 |\mathcal R_\beta(\eta,\eta')|
 \le \frac{Ca^{3/2}Z^2}P
                w_\beta(\eta)w_\beta(\eta'),\qquad
 \|\mathcal R_\beta\|_{J\to J}\le Ca^{3/2}Z^2/P.
\]

\emph{6. The operator tails and inversion.}
By \eqref{greenV4:tail-HS} and the third profile hypothesis,
the Hilbert--Schmidt norm of the kernel of $\check S_z$ outside $J^2$
is at most $CP^3P^{-N/2}\le P^{-2}$ for $N>10$.
The exponential tails give the same bound for $S_0$ and
$w\langle\vartheta w,\cdot\rangle$ after increasing $K$.
Together with Step 5 this proves \eqref{transv4:reduction}.

By Lemma~\ref{thresholdv4:lemma}, one is a simple eigenvalue of
$S_0$ with normalized eigenvector $e=\sqrt3\,w|\vartheta'|$, and
$\langle e,w\rangle=\sqrt3/2$, $\langle\vartheta w,e\rangle=\sqrt3$.
The scalar outer bound and
Lemma~\ref{outv4:rankone} give inverse norm at most $Ca^2$
for the model operator, and in fact the sharper bound
$C(a^2+|z-a|)^2/|z-a|^2$. Since $a^2N_*(a)/P\to0$, its
Neumann perturbation by \eqref{transv4:reduction} proves
\eqref{transv4:inverse}.
\end{proof}

\section{The low annulus and its two frame roots}
\label{lowv4:section}

Use the actual constructed profile and the notation of
Theorem~\ref{transv4:theorem}. Fix
$0<c_{\rm strip}\le1/32$, $0<\rho<1/2$, and $B>4$.
The profile satisfies $\mu\to0$, and its common-weight scalar
fuel resolvent has the decomposition and bounds of
Theorem~\ref{fuelcommonv4:resolvent}.

\begin{lemma}[Global scalar kernels on a fixed low annulus]
\label{lowv4:kernels}
On
\[
 \operatorname{Re}z\ge-c_{\rm strip}a,\qquad
 \rho a\le|z|\le Ba,
\]
the scalar thermal and fuel kernels, conjugated by $m^{1/2}$,
have point bounds $Ca^{-1/2}$ and row and column $L^2$ bounds
$Ca^{-3/4}$. The scalar bracket therefore satisfies
\[
 |\widehat K_z(x,y)|\le C(a^{-1/2}+P^2a^{-3/2}).
\]
Constants depend on $\rho,B$ but not on the profile parameter.
\end{lemma}

\begin{proof}
The thermal operator on the Neumann half-line has spectrum
$\{0,-2a,-4a,\ldots\}$, so its inverse has $X$ norm at most
$C_\rho/a$ on this annulus. For the fuel inverse the same norm
bound follows from Theorem~\ref{fuelcommonv4:resolvent}, including
the uniformly bounded rank-one residue at zero. Thus, after
unitary thermal-weight conjugation, both resolvents $R_z$ obey
$\|R_z\|_{2\to2}\le C/a$.

Use $H_d$ and $Q_d$ from Lemma~\ref{greenV4:scalar}. For
$u=R_zh$, the real part of the form equation gives
\[
 Q_d[u]+\int E|u|^2
 \le |\langle h,u\rangle|
           +(a/2+\mu-\operatorname{Re}z)\|u\|_2^2
 \le Ca^{-1}\|h\|_2^2.
\]
The thermal case has $d=1$, $E=\mu=0$.
Consequently $\|u'\|_2\le Ca^{-1/2}\|h\|_2$ and
$\|u\|_2\le Ca^{-1}\|h\|_2$. Point evaluation yields
$|u(x)|\le Ca^{-3/4}\|h\|_2$, hence the row $L^2$ bound.
The adjoint has the same real numerical form and its resolvent
has the same $L^2$ norm, giving the column bound.

To obtain point values without a coercive estimate at the small
spectral parameter, choose a fixed large $D$ and put $\tau=Da$.
The global scalar lemma applies at $\tau$. The resolvent identity
has the kernel form
\[
 R_z(x,y)=R_\tau(x,y)
       +(\tau-z)\int_0^\infty R_\tau(x,t)R_z(t,y)dt.
\]
Its first term is $O(a^{-1/2})$; its second is at most
$Ca\,a^{-3/4}a^{-3/4}=Ca^{-1/2}$.
The row and column functionals, together with this identity,
construct a jointly continuous representative of the kernel;
alternatively one uses the point-source construction of
Lemma~\ref{greenV4:scalar} at $\tau$ and the resolvent identity.
Finally apply Cauchy--Schwarz to the bracket convolution, using
$\|E\|_\infty\le CP^2$, as in
Corollary~\ref{greenV4:bracket}.
\end{proof}

\begin{lemma}[Uniform outer asymptotics away from the central parameter]
\label{lowv4:outer}
Let $b=z/(2a)$ range over any compact subset of
$\{\operatorname{Re}b>-1/4\}\setminus\{0\}$.
For $d\in\{1,\nu\}$ define
\[
 H_d(x;b)=M\left(b,\tfrac12,\frac{ax^2}{2d}\right),\qquad
 \mathcal V_d(x;b)=\frac{H_d'(x;b)}{H_d(x;b)}-\frac{ax}d,
\]
and let $Y(x;b)=U(b,1/2,ax^2/2)$ be the polynomial thermal
branch. Uniformly for $x\ge1/2$ and large $a$,
\begin{align}
 \mathcal V_d(x;b)
 &=\frac{2b-1}{x}
   -\frac{2d}{ax^3}(1-b)(1-2b)+O(a^{-2}x^{-5}),
       \label{lowv4:Vexp}\\
 \frac{Y'}Y-ax&=-ax-\frac{2b}{x}+O(a^{-1}x^{-3}).
       \label{lowv4:Uexp}
\end{align}
The denominators in these formulas do not vanish on $x\ge1/2$.
Their values and inverses at $x=1+O(\log P/P)$ have at most
fixed polynomial factors in $a$ after their displayed Gaussian
or power factors are removed.

For the free fuel use $b_\mu=b-\mu/(2a)$. The exact outer
coefficient then satisfies
\begin{equation}\label{lowv4:cexp}
 a^2c_{\rm out}(2ab)
       =2(1-\nu)(1-b)(1-2b)+O(a^{-1}+\mu)
\end{equation}
uniformly on compact subsets of this region, with holomorphic
remainders on an open neighborhood of each such compact set.
\end{lemma}

\begin{proof}
The large positive argument expansions for $M$ and $U$ are
\begin{align*}
 M(b,\tfrac12,s)
 &=\frac{\Gamma(1/2)}{\Gamma(b)}e^ss^{b-1/2}
 \left[1+\frac{(1-b)(1/2-b)}s+
       \frac{(1-b)_2(1/2-b)_2}{2s^2}+O(s^{-3})\right]
       +O(s^{-\operatorname{Re}b}),\\
 U(b,\tfrac12,s)
 &=s^{-b}\left[1-\frac{b(b+1/2)}s+O(s^{-2})\right].
\end{align*}
These expansions, including uniform remainder bounds on compact
parameter sets, follow from the standard Kummer connection
formula and the large-argument remainder bounds
\cite[eqs.~(13.2.41) and (13.7.1)--(13.7.5)]{DLMF}.
Here $M=\Gamma(1/2)\mathbf M$ when the second parameter is $1/2$.
The compact set stays away from all nonpositive integer values
of $b$, so $1/\Gamma(b)$ is bounded away from zero.
The exponentially growing term of $M$ dominates uniformly,
and the leading term of $U$ is nonzero. The same expansions
hold at the shifted parameters appearing in the exact derivative
identities
$M_s(b,c,s)=(b/c)M(b+1,c+1,s)$ and
$U_s(b,c,s)=-bU(b+1,c+1,s)$.
Taking the quotient of the series therefore justifies the
logarithmic derivatives and their errors, without differentiating
an unspecified remainder. Put $s=ax^2/(2d)$ to obtain
\eqref{lowv4:Vexp}--\eqref{lowv4:Uexp}.

At $x=1$ the numerator of $c_{\rm out}$ is
\[
 \mathcal V_\nu(1;b_\mu)-\mathcal V_1(1;b)
 =\frac{2(1-\nu)}a(1-b)(1-2b)-\frac\mu a
                                      +O(a^{-2}+\mu a^{-2}),
\]
and its denominator is
$a+4b-1+O(a^{-1})$. Division proves
\eqref{lowv4:cexp}. Analyticity and uniformity hold on a slightly
larger compact set that still avoids zero. The possible zeros of
the even solutions deep in the cold interval are irrelevant to
these endpoint formulas and are not excluded by this lemma.
\end{proof}

\begin{theorem}[Low-annulus reduction and exactly two frame roots]
\label{lowv4:theorem}
For the actual constructed family, on
\begin{equation}\label{lowv4:region}
 \mathcal A_{\rho,B}:=
 \{z:\operatorname{Re}z\ge-c_{\rm strip}a,\quad
                       \rho a\le|z|\le Ba\},
\end{equation}
one has the operator-norm reduction
\begin{equation}\label{lowv4:reduction}
 \left\|\check S_z-S_0-c_{\rm out}(z)
                   w\langle\vartheta w,\cdot\rangle\right\|
          \le N(a)/P=o(a^{-2}).
\end{equation}
For sufficiently large $\beta$, $I-\check S_z$ fails to be
invertible at exactly two points of $\mathcal A_{\rho,B}$.
They are real, positive, simple characteristic values
\[
 z_1/a\longrightarrow1,\qquad z_2/a\longrightarrow2.
\]
Outside fixed sufficiently small discs in the $b=z/(2a)$
variable around $1/2$ and $1$, its inverse norm is $O(a^2)$.

\end{theorem}

\begin{proof}
The compact set of $b=z/(2a)$ in \eqref{lowv4:region} and a
small open neighborhood satisfy the preceding outer lemma.
In particular, at the analysis cut $x_c=1+(-Z-c_0)/P$,
\[
 |V_1|+|V_\nu|\le C,\quad |U+ax_c|\le C,\quad
 |V_1-U|\ge ca,\quad
 \operatorname{Re}(V_\nu+ax_c/(2\nu))\ge ca.
\]
These are the local outer estimates required in the transition
proof. We now replace its global even Riccati comparison, which
would be invalid in the presence of interior zeros.

On $[0,x_c]$ write the actual and free even fuel equations as
first-order two-dimensional systems for $(H,H')$.
Their matrix coefficients have norm at most $C_Ba$, because
$|z|\le Ba$ and the cold reaction is at most $P^{-N}$.
Their propagators and inverse propagators have norms at most
$e^{C_Ba}$. Variation of constants gives
\[
 \sup_{[0,x_c]}
  \left(|H_E-H_\nu|+|H_E'-H_\nu'|\right)
       \le e^{C_Ba}\sup_{[0,x_c]}E.
\]
The endpoint expansion in Lemma~\ref{lowv4:outer} gives
$|H_\nu(x_c)|\ge e^{a x_c^2/(2\nu)}a^{-C}$.
Thus $H_E(x_c)\ne0$ and
\[
 |V_E(x_c)-V_\nu(x_c)|\le P^{-10}
\]
after increasing the cold suppression exponent and the fixed
cut constant. All polynomial and $e^{Ca}$ factors are absorbed
because $\log P\asymp a$ and the cold suppression exponent
is arbitrary. The same fundamental-matrix upper bounds and
endpoint lower bounds give $|\iota|\le P^{-10}$ for the exact
integral \eqref{transv4:iota}. This estimate allows zeros of
$H_E$, $H_\nu$ or $g_1$ inside the integral; no division by
those interior values is made.

It follows that the actual native Robin coefficient has real
part at least $ca/P$ and modulus at most $Ca/P$.
The native potential still satisfies
$\operatorname{Re}Q_\beta-q_\beta\ge ca^2/P^2$
on $\eta\ge-Z$. Therefore Steps 2--5 of the transition proof
apply verbatim: Kato comparison with the finite barrier, the
far Gaussian supersolution, the resolvent comparison on the
cut half-line, and the exact cold-convolution identity use only
these endpoint and local estimates. The exact cold coefficient
satisfies $|\widehat c-c_{\rm out}|\le CaZ/P+P^{-9}$.
The global point and bracket bounds needed for Step 6 are now
supplied by Lemma~\ref{lowv4:kernels}; their dependence on $P$
is the same. The arbitrarily small profile mass tails therefore
complete \eqref{lowv4:reduction}.

It remains to count, rather than assume that scalar zeros are
coupled zeros. Put $e=\sqrt3w|\vartheta'|$, let
$Q=I-e\langle e,\cdot\rangle$, and set
\[
 G(z)=\check S_z-S_0
 =c_{\rm out}(z)w\langle\vartheta w,\cdot\rangle+
                  \mathcal E(z).
\]
By \eqref{lowv4:cexp} and \eqref{lowv4:reduction},
$\|G\|=O(a^{-2})$ uniformly on the annulus and a slightly
larger parameter neighborhood. The block
\[
 D(z)=Q(I-S_0-G(z))Q: e^\perp\longrightarrow e^\perp
\]
is therefore holomorphically invertible with bounded inverse.
The remaining scalar Schur complement is
\[
 s(z)=-\langle e,G(z)e\rangle
       -\langle e,G(z)QD(z)^{-1}QG(z)e\rangle.
\]
Since $\langle e,w\rangle\langle\vartheta w,e\rangle=3/2$,
\[
 s(z)=-\tfrac32c_{\rm out}(z)
                  +O(a^{-4}+N(a)/P).
\]
Consequently, uniformly on the compact $b$ region and an open
neighborhood,
\begin{equation}\label{lowv4:schurlimit}
 a^2s(2ab)\longrightarrow -3(1-\nu)(1-b)(1-2b).
\end{equation}
Here we used $\mu\to0$.
Choose two disjoint small discs centered at $1/2$ and $1$,
strictly inside the annulus. On each boundary the limit is
nonzero and has exactly one zero inside, counted with
multiplicity. Rouch\'e's theorem gives one simple zero of
$s(2ab)$ in each disc. Away from those discs the limiting
polynomial is bounded away from zero on the compact annulus,
so there are no other zeros. Complex conjugation preserves the
pencil, and uniqueness in each real-centered disc therefore
makes both zeros real. Shrinking the fixed discs proves the
stated limits and positivity. The block factorization shows
these are precisely the simple characteristic values of
$I-\check S_z$. The same factorization and
$|s|\ge ca^{-2}$ off the discs give the inverse bound.
\end{proof}

\begin{corollary}[Transfer to algebraically simple coupled eigenvalues]
\label{lowv4:coupled-spectrum}
On $X\oplus X$ let
\[
 \mathcal L\binom uv=
 \binom{A_\nu u+\mu u-E(u+fv)}
       {A_1v+\nu^{-1}E(u+fv)}
\]
with the product maximal Neumann domain. Its spectrum in
$\mathcal A_{\rho,B}$ consists exactly of the two real
algebraically simple eigenvalues $z_1,z_2$ of
Theorem~\ref{lowv4:theorem}. In particular
$z_1\sim a$ and $z_2\sim2a$.
\end{corollary}

\begin{proof}
For each fixed profile, $E$ and $Ef$ are bounded. The scalar
realizations have compact resolvent, so their boundedly coupled
product does also. On the annulus both scalar inverses are
holomorphic and bounded. Put $L=\nu^{-1}$ and $r=LEf$.
For a prescribed source $(g_u,g_v)$, define
\[
 h=(I-S_z)^{-1}
       \sqrt r\left(\Gamma_zg_v+L\Gamma_zE\Phi_zg_u\right),
\]
where $S_z$ acts on $X$. The change of variables identifies $S_z$
with the restriction of $\check S_z$ to the transformed half-line.
On the full line the zero extension is unitarily equivalent to
$S_z\oplus0$. The exact reconstruction is
\begin{align*}
 u&=\Phi_zg_u-\nu\Phi_z\sqrt r\,h,\\
 v&=\Gamma_zg_v+L\Gamma_zE\Phi_zg_u+K_z\sqrt r\,h.
\end{align*}
Indeed $h=\sqrt r\,v$, the fuel equation is
$(z-A_\nu-\mu+E)u+Ef\,v=g_u$, and substitution into the
thermal equation gives precisely the equation for $h$.
All reconstruction maps are bounded for fixed profile and map
into the appropriate operator domains: $\Phi_z$ maps into
the fuel domain and $K_z=\Gamma_z(I-E\Phi_z)$ maps into
the thermal domain. Therefore $z-\mathcal L$ is invertible
whenever $I-S_z$ is invertible.

Conversely, if $(I-S_z)h=0$ with $h\ne0$, set
$u=-\nu\Phi_z\sqrt r\,h$ and $v=K_z\sqrt r\,h$.
Then $(z-\mathcal L)(u,v)=0$, and
$\sqrt r\,v=S_zh=h$, so this is a nonzero eigenvector.
Conversely an eigenvector supplies such an $h$; if $h=0$,
the scalar fuel equation and then the thermal equation force
both components to vanish. This proves the exact spectral
correspondence on the annulus.

The scalar Schur complement in the preceding theorem has a
simple zero at each $z_j$. Its block factorization therefore
makes $(I-S_z)^{-1}$ meromorphic with a first-order pole and
rank-one residue there. The reconstruction formulas show that
$(z-\mathcal L)^{-1}$ has at most a first-order pole with
residue of rank at most one. That pole is nonremovable: otherwise
the resolvent identity would extend an inverse to $z_j$,
contradicting the nonzero eigenvector just constructed.
Thus its Riesz projection has rank one, proving algebraic simplicity.
\end{proof}

\section{Counting the central cluster with both scalar poles retained}
\label{centralv4:section}

Let $\mathcal H=L^2((0,\infty),m\,dx)$, $m=e^{-ax^2/2}$, and
use the common-space scalar operators
\[
 T=\mathcal A_\nu+\mu-E,\qquad A=\mathcal A_1,
 \qquad \mathcal A_d=d\partial_x^2-ax\partial_x.
\]
Put $r=\nu^{-1}Ef$, $B=-Ef$, and $C=\nu^{-1}E$, as bounded
multiplication operators for each frozen profile. The coupled operator is
\[
 \mathcal L=\begin{pmatrix}T&B\\ C&A+r\end{pmatrix}
\]
on the product of the common maximal Neumann domains. Set
\[
 \Phi_z=(z-T)^{-1},\quad \Gamma_z=(z-A)^{-1},\quad
 K(z)=\Gamma_z(I-E\Phi_z)r,\quad
 S(z)=\sqrt r\,\Gamma_z(I-E\Phi_z)\sqrt r.
\]
The identity $C\Phi_zB=-E\Phi_zr$ fixes all multiplication orders.
For the general operator argument principle see Gohberg and Sigal
\cite{GohbergSigal}. Here we compute the index directly on the boundary.

\begin{lemma}[A count formula that includes the scalar poles]
\label{centralv4:pole-count}
Let $\mathcal U$ be a bounded region with smooth Jordan boundary,
possibly with finitely many boundary components. Suppose $z-T$ and
$z-A$ are invertible on its boundary and $I-S(z)$ is invertible
there. Then $z-\mathcal L$ is invertible on the boundary, and
\begin{equation}\label{centralv4:countformula}
 n_{\mathcal L}(\mathcal U)
 =n_T(\mathcal U)+n_A(\mathcal U)
  +\operatorname{wind}_{\partial\mathcal U}
                         \det{}_2(I-S(z)).
\end{equation}
Each $n$ counts algebraic multiplicity.
\end{lemma}

\begin{proof}
The scalar and coupled operators have compact resolvents. For the
coupled operator this follows from the scalar compact resolvents
and boundedness of the matrix reaction multipliers: a sufficiently
large positive scalar shift gives a Neumann inverse, and the
resolvent identity preserves compactness.

The scalar common-space resolvents are Hilbert--Schmidt. For $A$
this follows directly from the eigenvalues $-2an$ of the Neumann
Ornstein--Uhlenbeck operator. For $T$, conjugate by $\sqrt m$ and
use the oscillator domain proved in Theorem~\ref{fuelv4:theorem}.
If $H_0=-\nu\partial_x^2+a^2(2-\nu)x^2/4$, then
the eigenvalues of $H_0$ grow linearly, so the eigenvalues of
$(H_0+1)^{-1}$ are square summable. The bounded map $(H_0+1)\widehat\Phi_z$, justified
by equivalence of the graph norms, gives
\[
 \widehat\Phi_z=(H_0+1)^{-1}[(H_0+1)\widehat\Phi_z]
                 \in\mathfrak S_2.
\]
These assertions require no uniform Hilbert--Schmidt norm bound.
Resolvent identities give holomorphy in $\mathfrak S_2$ near each
regular point and continuity in this norm along the contour.
In particular $K,S\in\mathfrak S_2$ there.

Write $A_1=\Gamma_z(I-E\Phi_z)\sqrt r$ and $A_2=\sqrt r$.
Then $K=A_1A_2$ and $S=A_2A_1$, so $I-K$ is invertible if and
only if $I-S$ is, by the elementary $AB/BA$ inverse identity.
Let $J=(I-K)^{-1}$. Block elimination gives the exact inverse
\begin{equation}\label{centralv4:blockinverse}
 (z-\mathcal L)^{-1}=
 \begin{pmatrix}
 \Phi_z+\Phi_zBJ\Gamma_zC\Phi_z&\Phi_zBJ\Gamma_z\\
 J\Gamma_zC\Phi_z&J\Gamma_z
 \end{pmatrix}.
\end{equation}
Thus the whole boundary is in the coupled resolvent set.

The Riesz projection of $\mathcal L$ inside $\mathcal U$ has
finite rank; its trace is the sum of the traces of its two
diagonal blocks. Subtract the two scalar Riesz projections.
The resulting diagonal integrands
\[
 \Phi_zBJ\Gamma_zC\Phi_z,
 \qquad (J-I)\Gamma_z=JK\Gamma_z
\]
are trace class and continuous in trace norm, since each has at
least two Hilbert--Schmidt factors and all remaining factors are
bounded. Hence trace can be interchanged with their contour
integrals. Cyclicity, using $JK=KJ$, gives
\begin{align*}
 &\operatorname{tr}(\Phi_zBJ\Gamma_zC\Phi_z+JK\Gamma_z)\\
 &\hspace{1cm}=
 \operatorname{tr}\bigl[J(\Gamma_zC\Phi_z^2B+\Gamma_zK)\bigr]
 =-\operatorname{tr}(JK'(z)).
\end{align*}
The last equality follows directly by differentiating
$K=\Gamma_z(r+C\Phi_zB)$ and using
$\Gamma_z'=-\Gamma_z^2$, $\Phi_z'=-\Phi_z^2$.
In particular
\[
 K'=-\Gamma_z^2(I-E\Phi_z)r+\Gamma_zE\Phi_z^2r
                                                        \in\mathfrak S_1.
\]
Although $K$ may have poles inside the contour, it is single-valued
near the contour, so $\oint K'\,dz=0$. This equality first follows
as an integral in $\mathfrak S_2$ of the derivative of a closed
loop. Its integrand is continuous in $\mathfrak S_1$, so injectivity
of $\mathfrak S_1\subset\mathfrak S_2$ gives the same equality in
trace norm. Consequently $\oint\operatorname{tr}K'\,dz=0$.

For a Hilbert--Schmidt operator the regularized determinant obeys
\[
 \frac d{dz}\log\det{}_2(I-K)
 =-\operatorname{tr}\bigl[((I-K)^{-1}-I)K'\bigr].
\]
Here this identity can be justified directly by finite-rank
compression. On the compact contour the compressions converge
uniformly to $K$ in Hilbert--Schmidt norm and to $K'$ in trace
norm; the compressed inverses converge uniformly since $I-K$
is invertible there. The finite-dimensional identity follows
from $\det{}_2(I-K)=\det(I-K)e^{\operatorname{tr}K}$, and its
limit proves the displayed formula. Thus
\[
 -\frac1{2\pi i}\oint\operatorname{tr}(JK')\,dz
     =\operatorname{wind}_{\partial\mathcal U}\det{}_2(I-K).
\]
Finally $\det{}_2(I-A_1A_2)=\det{}_2(I-A_2A_1)$: approximate
the Hilbert--Schmidt factor $A_1$ by finite-rank operators and
use the finite-dimensional identity and Hilbert--Schmidt
continuity of $\det{}_2$. Combining these calculations with the
trace of the Riesz projections proves
\eqref{centralv4:countformula}.
\end{proof}

\begin{theorem}[Exactly two eigenvalues in the central disc]
\label{centralv4:two}
Fix $\nu\in[1/2,1)$ and $0<\rho\le1/32$. For the constructed
reference family, for all sufficiently large $\beta$, the circle
$|z|=\rho a$ lies in the resolvent set of $\mathcal L$, and the
disc $|z|<\rho a$ contains exactly two eigenvalues counted with
algebraic multiplicity. The corresponding Riesz projection has
rank two. Both eigenvalues are $o(a)$ as $\beta\to\infty$, in
the sense that the maximum of their absolute values divided by
$a$ tends to zero.

\end{theorem}

\begin{proof}
Take $c_{\rm strip}=1/32$ in Theorem~\ref{lowv4:theorem}; the
entire circle $|z|=\rho a$ is then in its low-annulus region.
The restriction $\rho\le1/32$ ensures this full-circle inclusion,
not just inclusion of a right-hand arc.
The scalar fuel theorem and the thermal Gaussian spectrum give
\[
 n_T(\{|z|<\rho a\})=n_A(\{|z|<\rho a\})=1.
\]
Both scalar eigenvalues are the simple value zero.

Write $u=\sqrt V$, $v=\vartheta\sqrt V$, and
$c_*=2(1-\nu)/a^2$. The outer expansion
\eqref{lowv4:cexp}, with $b=z/(2a)$, gives
\[
 c_{\rm out}(z)=c_*\bigl((1-b)(1-2b)+o(1)\bigr)
                       \qquad(|b|=\rho/2).
\]
Since $|b|\le1/64$,
$|(1-b)(1-2b)-1|\le3/64+2/64^2<1/16$.
Thus, for large $\beta$, the entire loop $c_{\rm out}(z)$
lies in the disc
\[
 D_*:=\{c:|c-c_*|\le c_*/4\},
\]
which is convex and does not meet zero.

By the threshold lemma and the rank-one inversion formula,
\[
 \|(I-S_0-c\,u\langle v,\cdot\rangle)^{-1}\|\le Ca^2
                       \qquad(c\in D_*).
\]
The actual low-annulus reduction gives
\[
 \check S(z)=S_0+c_{\rm out}(z)u\langle v,\cdot\rangle
                        +\mathcal E(z),\qquad
 \sup_{|z|=\rho a}\|\mathcal E(z)\|\le N(a)/P=o(a^{-2}).
\]
Therefore the entire boundary homotopy
\[
 I-S_0-c_{\rm out}(z)u\langle v,\cdot\rangle-t\mathcal E(z),
 \qquad 0\le t\le1,
\]
is invertible. Its regularized determinant is a continuous
nonvanishing loop for each $t$: all terms are Hilbert--Schmidt
and continuous in that norm on the contour. Their
Hilbert--Schmidt differences need not be small; operator-norm
smallness is sufficient for the invertibility just used.
It follows that the actual determinant winding equals the model
winding. The model loop itself contracts through nonvanishing
determinants to the constant $c=c_*$, by the straight-line
contraction of $c_{\rm out}(z)$ inside $D_*$. Its winding is
therefore zero. Unitary conjugation and extension by zero leave
$\det{}_2$ unchanged. Lemma~\ref{centralv4:pole-count} now gives
$n_{\mathcal L}=1+1+0=2$.

For the last assertion fix any smaller $\rho'>0$. The same
argument gives exactly two eigenvalues in $|z|<\rho'a$ for
large $\beta$. Since this smaller disc is contained in the
original disc and both counts include algebraic multiplicity,
there are none in the intervening annulus. As $\rho'$ is
arbitrary, both members of the rank-two cluster are $o(a)$.
\end{proof}

Section~\ref{pocketv4:section} separates the two roots on shrinking contours at scales $a^4/P$ and $a^2/P$.

\section{Polynomial ordinary resolvent bounds on fixed low contours}
\label{fixedlowv4:section}

Use the actual constructed family and the common space
$X=L^2((0,\infty),m\,dx)$, $m=e^{-ax^2/2}$. Throughout this
section $N(a)$ denotes a fixed polynomial, whose degree and constants
may change between occurrences. The constants may depend on fixed
$\nu\in[1/2,1)$ and on the compact spectral set, but not on $\beta$.
Write $\Phi_z=(z-T)^{-1}$, $\Gamma_z=(z-A)^{-1}$, and
\[
 \mathcal K_z=\Gamma_z(I-E\Phi_z),\qquad
 r=\nu^{-1}Ef=P^2V_\beta,\qquad
 S_z=\sqrt r\,\mathcal K_z\sqrt r.
\]
Here $\mathcal K_z$ is the bracket before multiplication by $r$;
it is distinct from the operator $K(z)=\mathcal K_zr$ used in
Lemma~\ref{centralv4:pole-count}.

\begin{lemma}[A localized fuel column and global bracket rows]
\label{fixedlowv4:localized}
Fix $\rho>0$ and $B<\infty$. On
\[
 \operatorname{Re}z\ge-a/32,\qquad \rho a\le |z|\le Ba,
\]
one has
\begin{align}
 \|\Phi_z\sqrt r\|_{\mathfrak S_2(X)}
       +\|\mathcal K_z\sqrt r\|_{\mathfrak S_2(X)}
       &\le N(a)P^{-1/2}, \label{fixedlowv4:column}\\
 \|\sqrt r\,\Gamma_z\|_{\mathfrak S_2(X)}
       +\|\sqrt r\,\mathcal K_z\|_{\mathfrak S_2(X)}
       &\le C P^{1/2}a^{-3/4}. \label{fixedlowv4:row}
\end{align}
Also $\|\Phi_z\|+\|\Gamma_z\|+\|\mathcal K_z\|\le C/a$.
The same row estimate applies to
$\sqrt r\,\Gamma_zE\Phi_z=\sqrt r(\Gamma_z-\mathcal K_z)$.
\end{lemma}

\begin{proof}
\emph{1. The frame multiplier preserves the Gaussian first derivative.}
Lemma~\ref{framev4:lemma}, applied with $\delta=\min(\rho,1/8)$,
gives
\begin{equation}\label{fixedlowv4:Bfirst}
 \|B_zu\|_X\le C\|u\|_X,\qquad
 \|(B_zu)'\|_X\le C\|u'\|_X.
\end{equation}
Since $(z-\mathcal A_\nu-\mu)\Phi_z=I-E\Phi_z$,
\begin{equation}\label{fixedlowv4:Kidentity}
 \mathcal K_z=B_z\Phi_z.
\end{equation}
The scalar norm and real-form estimates in
Lemma~\ref{lowv4:kernels} imply
\[
 \|\Phi_zg\|_X\le Ca^{-1}\|g\|_X,\qquad
 \|(\Phi_zg)'\|_X\le Ca^{-1/2}\|g\|_X.
\]
For the second estimate, the conjugated form controls both the
ordinary derivative and $ax$ times the conjugated solution; their
sum is $\sqrt m\,\partial_x(\Phi_zg)$. The same estimates hold
for $\Gamma_zg$. Equations \eqref{fixedlowv4:Bfirst} and
\eqref{fixedlowv4:Kidentity} give them also for $\mathcal K_zg$.
If $v=\sqrt m\,u$, integration by parts gives
\[
 \|v'\|_2^2
 =\|u'\|_X^2+\frac a2\|u\|_X^2
                  -\frac{a^2}4\|xu\|_X^2
 \le\|u'\|_X^2+\frac a2\|u\|_X^2.
\]
This identity first holds on compactly supported smooth functions
and extends to the Gaussian form domain. The one-dimensional
point inequality $|v(x)|^2\le2\|v\|_2\|v'\|_2$ now gives
row $L^2$ bounds $Ca^{-3/4}$ for the kernels of $\Gamma_z$ and
$\mathcal K_z$ conjugated by $\sqrt m$. Since
\[
 \int_0^\infty r(x)\,dx
       =P\int V_\beta(\eta)\,d\eta\le CP,
\]
these row estimates give \eqref{fixedlowv4:row}. They also show
$\|\mathcal K_z\|\le C/a$ directly through
\eqref{fixedlowv4:Kidentity}.

\emph{2. A polynomial bound for the cold normalized solution.}
Choose an analysis cut $J=[-Z,Z]$, $Z=K\log P$, with $K$ fixed
large enough to make the profile tails arbitrarily small. Set
$x_c=x(-Z)$. Let $H_E$ be the even actual fuel solution used
in the low-annulus proof. We claim
\begin{equation}\label{fixedlowv4:coldratio}
 \int_0^{x_c}\left|
 \frac{H_E(x)}{H_E(x_c)}
          \sqrt{\frac{m(x)}{m(x_c)}}\right|^2dx\le N(a).
\end{equation}
Here $b_\mu=(z-\mu)/(2a)$ ranges over a compact subset of
$\{\operatorname{Re}b>-1/4\}\setminus\{0\}$ for large
$\beta$. For the free solution
$H_\nu(x)=M(b_\mu,1/2,ax^2/(2\nu))$, the compact-parameter
series coefficients obey
$|(b_\mu)_n/(1/2)_n|\le C(n+1)^D$ for some integer $D$.
The defining power series, followed by the elementary Poisson
moment bound, therefore gives
\[
 |H_\nu(x)|\le C e^{ax^2/(2\nu)}(1+ax^2)^D
                       \qquad(x\ge0).
\]
The endpoint Kummer asymptotic from Lemma~\ref{lowv4:outer}
gives $|H_\nu(x_c)|\ge e^{ax_c^2/(2\nu)}a^{-D'}$.
Thus the free version of the integrand's square root is at most
\[
 N(a)\exp\left[-a\left(\frac1{2\nu}-\frac14\right)
                                      (x_c^2-x^2)\right]
 \le N(a),\qquad 0\le x\le x_c.
\]
The actual-free fundamental-matrix comparison in the proof of
Theorem~\ref{lowv4:theorem} bounds their absolute difference
and derivative by $e^{Ca}\sup_{[0,x_c]}E$. Choosing the cold
suppression exponent sufficiently large makes the normalized
error, including the factor $e^{ax_c^2/4}$, at most $P^{-10}$.
It also preserves the stated endpoint lower bound. This proves
\eqref{fixedlowv4:coldratio}, without assuming the even solution
has no interior zeros.

\emph{3. The local fuel column.}
For source $y=x(\eta')$ with $\eta'\in J$, the cut-half-line
native Green function from the transition and low-annulus proofs
gives the exact common-weight kernel
\[
 \widehat\Phi_z(x(\eta),y)
      =\frac1{\nu P}\mathfrak R_\beta(\eta,\eta'),
                          \qquad \eta\ge-Z.
\]
The finite-barrier estimate and Gaussian restoration in
\eqref{transv4:domination}--\eqref{transv4:fuelintegral}
actually give the squared-integral bounds
\begin{equation}\label{fixedlowv4:Rsquared}
 |\mathfrak R_\beta(-Z,\eta')|\le CZ,\qquad
 \int_{-Z}^{\infty}|\mathfrak R_\beta(\eta,\eta')|^2d\eta
                                                       \le CZ^3.
\end{equation}
Indeed below the fixed hot level $h$ the interval has length
$O(Z)$ and the kernel is at most $CZ$. Between $h$ and
$H=\eta(2)$ it is bounded by $CZ$ times an exponential in
the distance from the source's projection onto $[h,H]$.
Beyond $H$ its bound is $CZ e^{-cP}e^{-a(x^2-4)/8}$ after
thermal Gaussian restoration, with a harmless $e^{Ca}$ already
absorbed into $e^{-cP}$. Its squared integral in $d\eta=Pdx$
is therefore negligible. This proves \eqref{fixedlowv4:Rsquared}.
It follows that
\[
 \int_{x_c}^{\infty}|\widehat\Phi_z(x,y)|^2dx
                       \le CZ^3/P^3.
\]
On $0\le x<x_c$ the source is absent, and the left boundary
condition forces the exact continuation
\[
 \widehat\Phi_z(x,y)
  =\frac{H_E(x)}{H_E(x_c)}
       \sqrt{\frac{m(x)}{m(x_c)}}\,
                         \widehat\Phi_z(x_c,y).
\]
Combining \eqref{fixedlowv4:coldratio} and the endpoint bound in
\eqref{fixedlowv4:Rsquared} yields
\begin{equation}\label{fixedlowv4:localcolumn}
 \int_0^{\infty}|\widehat\Phi_z(x,y)|^2dx
                  \le N(a)/P^2\qquad(\eta(y)\in J).
\end{equation}

\emph{4. Complete the Hilbert--Schmidt estimate.}
Multiplication by $\sqrt r$ commutes with thermal conjugation.
Thus the squared Hilbert--Schmidt norm of $\Phi_z\sqrt r$ is
\[
 \int_0^\infty r(y)
       \int_0^\infty|\widehat\Phi_z(x,y)|^2dx\,dy.
\]
The source part $\eta(y)\in J$ is at most $N(a)/P$ by
\eqref{fixedlowv4:localcolumn} and $\int r\le CP$.
On its complement use the global fuel column bound
$Ca^{-3/4}$ in Lemma~\ref{lowv4:kernels} and the profile tail
estimate $\int_{J^c}V_\beta\le P^{-N_0}$, with $N_0$ chosen
large. This part is at most $Ca^{-3/2}P^{1-N_0}\le P^{-1}$.
This proves the first term of \eqref{fixedlowv4:column}; the
second follows from \eqref{fixedlowv4:Kidentity} and the bounded
frame multiplier. Finally
$\Gamma_zE\Phi_z=\Gamma_z-\mathcal K_z$ is an exact bounded
operator identity, proving the last stated row estimate.
\end{proof}

\begin{theorem}[Polynomial coupled resolvent and fixed-contour projections]
\label{fixedlowv4:resolvent}
Fix $\rho>0$, $B<\infty$, and $\varepsilon>0$. On the fixed
low-annulus set
\[
 \operatorname{Re}z\ge-a/32,\quad
 \rho a\le|z|\le Ba,\quad
 \min\{|z/a-1|,|z/a-2|\}\ge\varepsilon,
\]
for all sufficiently large $\beta$,
\[
 \|(z-\mathcal L)^{-1}\|_{X^2\to X^2}\le N(a).
\]
In particular the central rank-two Riesz projection on any fixed
circle $|z|=\rho a$, $0<\rho\le1/32$, has norm at most $N(a)$.
The rank-one Riesz projections for the frame roots satisfy
the same bound on sufficiently small circles about $1$ and $2$
of fixed radius in the $z/a$ plane. These statements concern the aggregate
central projection, not its two individual members.
\end{theorem}

\begin{proof}
Theorem~\ref{lowv4:theorem} and its scalar Schur expansion give
$\|(I-S_z)^{-1}\|\le Ca^2$ on the displayed set.
In the reconstruction of Corollary~\ref{lowv4:coupled-spectrum},
the row estimate in Lemma~\ref{fixedlowv4:localized} gives
$\|h\|_X\le CP^{1/2}a^{5/4}\|(g_u,g_v)\|_{X^2}$.
The localized column estimate cancels this $P^{1/2}$ exactly:
both correction terms have norm at most
$N(a)\|(g_u,g_v)\|_{X^2}$. The remaining terms are at most
$C/a$ times the data norm because
$\Gamma_zE\Phi_z=\Gamma_z-\mathcal K_z$ and all three
scalar norms are $O(a^{-1})$. This proves the ordinary resolvent
bound, without estimating $E$ or $r$ separately in operator norm.

Each stated contour has length $O(a)$ and stays a fixed scaled
distance from zero and the two limiting frame roots. Integrating
the ordinary resolvent gives a projection norm at most $N(a)$.
The ranks follow separately from
Theorem~\ref{centralv4:two} and
Corollary~\ref{lowv4:coupled-spectrum}.
\end{proof}

\section{The weak eigenvalue and the remaining amplitude eigenvalue}
\label{pocketv4:section}

Fix $\nu\in[1/2,1)$. All constants and thresholds in this
section may depend on $\nu$. Use the actual reference family, scalar
operators, and exact inner conjugation of the preceding sections.
In particular,
\begin{equation}\label{pocketv4:parameters}
 P=\sqrt{2\pi a}\,e^{a/2}(1+o(1)),\qquad
 \mu=a\sqrt{\frac{2a}{\pi\nu}}e^{-a/(2\nu)}(1+O(a^{-1})),
 \qquad a\longrightarrow\infty.
\end{equation}
The relative error in the first formula is a polynomial in $a$
divided by $P$, plus the elementary Gaussian-tail error. These
are consequences of the constructed family, not extra spectral
assumptions. Define
\begin{gather*}
 G(s)=\sum_{n=1}^\infty\frac{s^n}{n(1/2)_n},\qquad
 \mathcal E_a=G(a/2),\qquad
 \mathcal E_{\nu,a}=G(a/(2\nu)),\\
 c_* =\frac{2(1-\nu)}{a^2},\qquad b=\frac z{2a}.
\end{gather*}
Thus $\mathcal E_a=(P/a)(1+O(a^{-1}))$ and
$\mathcal E_{\nu,a}/\mathcal E_a$
grows exponentially in $a$.

\begin{lemma}[Scalar kernels with their zero residues displayed]
\label{pocketv4:kernels}
For $0<|z|\le a/32$ the two conjugated scalar kernels satisfy
\begin{align}
 |\widehat\Phi_z(x,y)|+|\widehat\Gamma_z(x,y)|
 &\le C\bigl(a^{-1/2}+a^{1/2}/|z|\bigr),
       \label{pocketv4:globalpoint}\\
 \|\widehat\Phi_z(x,\cdot)\|_2+
 \|\widehat\Phi_z(\cdot,y)\|_2+
 \|\widehat\Gamma_z(x,\cdot)\|_2+
 \|\widehat\Gamma_z(\cdot,y)\|_2
 &\le C\bigl(a^{-3/4}+a^{1/4}/|z|\bigr).
       \label{pocketv4:globalrows}
\end{align}
If $Z=K\log P$, $x_c=1+(-Z-c_0)/P$, and
$|z|\ge c a^2/P$ for a fixed $c>0$, then additionally
\begin{equation}\label{pocketv4:localthermal}
 |\widehat\Gamma_z(x,y)|\le Ca^{-1/2}
                     \qquad(x,y\ge x_c).
\end{equation}
The constants in this last assertion may depend on $c,K$.
\end{lemma}

\begin{proof}
The common-space scalar theorem gives
\begin{gather*}
 \Phi_z=P_f/z+R_f(z),\qquad
 \Gamma_z=P_t/z+R_t(z),\\
 \|P_f\|+\|P_t\|\le C,\quad
 \|R_f(z)\|+\|R_t(z)\|\le C/a.
\end{gather*}
The regular parts are holomorphic on $|z|<a/16$.
Write the unweighted conjugate of $-T$ as $H$. Its real
form, and that of its adjoint, are
\[
 \operatorname{Re}\langle Hu,u\rangle
 =\nu\|u'\|_2^2+\frac{a^2(2-\nu)}4\|xu\|_2^2
   +\int E|u|^2-(a/2+\mu)\|u\|_2^2.
\]
The normalized right and left zero eigenvectors therefore
have derivative norms at most $C\sqrt a$. The half-line
Sobolev inequality bounds their point values by $Ca^{1/4}$.
Together with $\|P_f\|\le C$, their rank-one formula gives
point bound $C\sqrt a$ and row and column bounds $Ca^{1/4}$
for the conjugated residue. The same argument applies to
$P_t$, or follows from its explicit kernel below.

If $u=\widehat R_f(z)g$, then
$(z+H)u=(I-\widehat P_f)g$. Taking real parts, using
$\|u\|_2\le C\|g\|_2/a$ and $|z|\le a/32$, gives
\[
 \|u'\|_2\le Ca^{-1/2}\|g\|_2.
\]
The adjoint equation gives the same estimate for
$\widehat R_f(z)^*$. Consequently the regular kernel has
row and column bounds $Ca^{-3/4}$. The thermal case is
identical. For a point bound, fix $\tau=Da$ with $D$ large.
Lemma~\ref{greenV4:scalar}, after subtraction of the bounded
residue divided by $\tau$, gives point bound $Ca^{-1/2}$
and row and column bounds $Ca^{-3/4}$ for $R_f(\tau)$.
The identity on the invariant scalar complement is
\[
 R_f(z)=R_f(\tau)+(\tau-z)R_f(\tau)R_f(z).
\]
Cauchy--Schwarz in its kernel integral gives point bound
$Ca^{-1/2}$ for $R_f(z)$. This also constructs the continuous
kernel representative. The same argument applies to $R_t$.
Adding the residues proves
\eqref{pocketv4:globalpoint}--\eqref{pocketv4:globalrows}.

The thermal residue is exactly
\[
 \widehat P_t(x,y)=\frac{e^{-a(x^2+y^2)/4}}
                         {\int_0^\infty e^{-at^2/2}\,dt}.
\]
For $x,y\ge x_c$ its absolute value is at most
$C\sqrt a\,e^{-ax_c^2/2}\le Ca/P$, by
\eqref{pocketv4:parameters} and $a|x_c-1|=o(1)$.
Its contribution after division by $z$ is therefore at
most $C/a$. Combining it with the global regular point
bound proves \eqref{pocketv4:localthermal}.
\end{proof}

\begin{lemma}[The outer coefficient in a shrinking annulus]
\label{pocketv4:outer}
Fix $N_0\ge4$. On the annulus
\begin{equation}\label{pocketv4:annulus}
 \mathcal A_0=
 \left\{z:N_0\le |b|\mathcal E_a\le\frac{a^2}{1-\nu}\right\},
 \qquad b=z/(2a),
\end{equation}
the exact scalar coefficient has the representation
\begin{equation}\label{pocketv4:outerformula}
 c_{\rm out}(2ab)=
 \frac{1+c_*(1+b\mathcal E_a)(1+\epsilon_1(b))}
      {b\mathcal E_a(1+\epsilon_2(b))},
 \qquad
 |\epsilon_1|\le C/a,\quad
 |\epsilon_2|\le Ca^3\log a/\mathcal E_a.
\end{equation}
The remainders are holomorphic on a neighborhood of the
annulus and real on its real portions. There are no vanishing
endpoint denominators there. In particular, if
\[
 z_0=-\frac{2a}{\mathcal E_a}(1+c_*^{-1}),
\]
then, for every fixed $0<r\le1/4$, the positively oriented
circle $|z-z_0|=r|z_0|$ satisfies
\begin{equation}\label{pocketv4:weakcircle}
 |c_{\rm out}(z)|\ge c_r a^{-2},\qquad
 \operatorname{wind}c_{\rm out}(z)=1.
\end{equation}
On the positively oriented circle $|z|=2aN_0/\mathcal E_a$,
\begin{equation}\label{pocketv4:centralcircle}
 |c_{\rm out}(z)b\mathcal E_a-1|<1/2,
 \qquad \operatorname{wind}c_{\rm out}(z)=-1.
\end{equation}
These conclusions hold for all sufficiently large $a$.
\end{lemma}

\begin{proof}
Here we supply the small-parameter estimates; a fixed compact
set excluding $b=0$ would not suffice. Differentiating the
positive series defining $G$ gives the exact identity
\[
 G'(s)=\sqrt{\pi/s}\,e^s\operatorname{erf}\sqrt s.
\]
Integration by parts on $[1,s]$, with the bounded initial
part and the Gaussian tail separated, yields
\begin{align}
 G(s)&=\sqrt\pi e^ss^{-1/2}
                (1+(2s)^{-1}+3(4s^2)^{-1}+O(s^{-3})),
                        \label{pocketv4:Gexp}\\
 g(s):=2sG'(s)/G(s)&=2s-1-s^{-1}+O(s^{-2}).
                        \label{pocketv4:gexp}
\end{align}
The remainder in the integration-by-parts formula is bounded
by $Ce^ss^{-7/2}$, by splitting its last integral at $s/2$.
This proves the stated bounds without differentiating an
unspecified asymptotic remainder.

For $|b|\le1/4$, the Kummer power series gives
\begin{align}
 M(b,1/2,s)&=1+bG(s)+O(|b|^2\ell_b(s)G(s)),
                                      \label{pocketv4:Msmall}\\
 M_s(b,1/2,s)&=bG'(s)+O(|b|^2\ell_b(s)G'(s)),
 \ell_b(s)&=(1+\log(1+s))(1+s)^{|b|}.
                                      \label{pocketv4:Msmallprime}
\end{align}
Indeed
$(b)_n/n!=(b/n)\prod_{k=1}^{n-1}(1+b/k)$, and
\[
 \left|\prod_{k=1}^{n-1}(1+b/k)-1\right|
       \le C|b|(1+\log n)n^{|b|}.
\]
Insert this into the positive majorant series for $G$ and
$G'$. For $n\le\lceil2s\rceil+2$ the extra factor is
bounded by $C\ell_b(s)$; beyond that index the successive
positive coefficients have ratio at most $3/4$, and their
geometric tail, including the slowly increasing extra factor,
has the same bound. Bounded $s$ is immediate from the series.
This proves both estimates uniformly for complex $b$.

For the polynomial thermal branch, the integral
\eqref{outv4:recessive-integral}, with $t=u/s$, gives
$Y=s^{-b}(1+O(s^{-1}))$ and
$sY_s/Y=-b+O(s^{-1})$ uniformly for $|b|\le1/3$,
$s\ge a/4$. The differentiated integral gives the second
estimate directly. The denominator is nonzero for large $a$.
The error $sY_s/Y+b$ is holomorphic in $b$, vanishes at
$b=0$, and is $O(s^{-1})$ on the larger disc. The Cauchy
estimate therefore improves it to $O(|b|/s)$ for $|b|\le1/4$.
At $x=1$ this proves
\begin{equation}\label{pocketv4:thermalbranch}
 t:=Y'(1)/Y(1)=-2b(1+O(a^{-1})).
\end{equation}
More generally, since $s=ax^2/2$ and $ds/dx=2s/x$, we have
\[
 \frac{Y'(x)}{Y(x)}=-\frac{2b}{x}
       +O\left(\frac{|b|}{ax^3}\right)
 \qquad (x\ge x_c).
\]

Put $b_\mu=b-\mu/(2a)$, $g_1=g(a/2)$, and
$g_\nu=g(a/(2\nu))$. On the annulus,
$b_\mu/b=1+o(1)$ and
$|b_\mu|\mathcal E_{\nu,a}\to\infty$ exponentially,
by \eqref{pocketv4:parameters}. Equations
\eqref{pocketv4:Msmall}--\eqref{pocketv4:Msmallprime}
give, at $x=1$,
\[
 H_1=1+b\mathcal E_a(1+e_1),\quad
 H_1'=b\mathcal E_a g_1(1+e_2),\quad
 |e_1|+|e_2|\le C|b|\log a,
\]
and
\[
 h_\nu:=H_\nu'/H_\nu=g_\nu+\delta_\nu,
 \qquad
 |\delta_\nu|\le Ca|b_\mu|\log a+
                         \frac{Ca}{|b_\mu|\mathcal E_{\nu,a}}.
\]
Here $H_\nu=M(b_\mu,1/2,ax^2/(2\nu))$.
The bounds $|b|\mathcal E_a\ge N_0$ and
$|b_\mu|\mathcal E_{\nu,a}\to\infty$ ensure that both
even solutions have nonzero endpoint values. From
\eqref{pocketv4:gexp},
\[
 d:=g_\nu-g_1-a(1/\nu-1)
     =\frac{2(1-\nu)}a+O(a^{-2}),\qquad
 d/g_1=c_*(1+O(a^{-1})).
\]
The constants in the relative error may depend on $\nu$.

For clarity, the algebra for the coefficient is exact:
\[
 c_{\rm out}
 =\frac{(h_\nu-a(1/\nu-1))H_1-H_1'}{H_1'-tH_1}
 =\frac{R(b)}{b\mathcal E_a Q(b)},
\]
where the numerator and denominator in the middle fraction
are divided by $g_1$ and $b\mathcal E_ag_1$, respectively.
The displayed expansions imply
\[
 Q=1+O\left(|b|\log a+
                        \frac{1+|b|\mathcal E_a}{a\mathcal E_a}\right),
\]
and
\[
 R=1+\frac d{g_1}(1+b\mathcal E_a)+\mathcal R,
 \quad
 |\mathcal R|\le
 C\frac{|\delta_\nu|}{a}|1+b\mathcal E_a|
      +C|b|^2\mathcal E_a\log a.
\]
Since $|1+b\mathcal E_a|\ge(1-1/N_0)|b|\mathcal E_a$,
division by $c_*|1+b\mathcal E_a|$ is harmless. Its
resulting error tends to zero faster than every inverse
power of $a$, using the exponential growth of
$\mathcal E_a$ and $\mathcal E_{\nu,a}/\mathcal E_a$.
This proves \eqref{pocketv4:outerformula}, including its
holomorphic remainders on a slightly larger annulus.

Write $R_0(b)=1+c_*(1+b\mathcal E_a)$. Its only zero is
$b_0=-(1+c_*^{-1})/\mathcal E_a$. On
$|b-b_0|=r|b_0|$, one has $|R_0|=r(1+c_*)$, whereas
$|R-R_0|\le C/a$. Rouch\'e's theorem gives winding one
for $R$ and its unique simple zero inside that circle.
The factors $b\mathcal E_a$ and $Q$ have zero winding
there, and $|c_{\rm out}|\ge c_r c_*$ follows from the
same estimates. These circles and their interiors lie in
the annulus for large $a$.
On $|b|\mathcal E_a=N_0$, $R=1+o(1)$ and $Q=1+o(1)$.
Their windings vanish, while $b$ has winding one. This
proves \eqref{pocketv4:centralcircle}.
\end{proof}

\begin{theorem}[Actual reduction on shrinking contours]
\label{pocketv4:reduction}
On $\mathcal A_0$ the constructed profile satisfies
\begin{equation}\label{pocketv4:operatorerror}
 \left\|\check S_z-S_0-c_{\rm out}(z)
                         w\langle\vartheta w,\cdot\rangle\right\|
       \le N(a)/P,
\end{equation}
where $N$ is a fixed polynomial after $\nu,N_0$ and the
analysis cut are fixed. The estimate holds on a neighborhood
of every contour used in
\eqref{pocketv4:weakcircle}--\eqref{pocketv4:centralcircle}.
\end{theorem}

\begin{proof}
We check the inputs to the exact transition decomposition;
in particular we do not apply a fixed-away-from-zero
parameter expansion at a shrinking value of $z$.
Put $Z=K\log P$ and $J=[-Z,Z]$, choosing the fixed $K$
large enough below. The series estimates in the preceding
proof hold uniformly for $x=1+O(Z/P)$. They imply
\begin{equation}\label{pocketv4:endpoints}
\begin{gathered}
 |V_1|\le C(1+a/N_0),\quad |V_\nu|\le C,
 \quad |U+ax|\le C|b|/x,\\
 \quad |V_1-U|\ge ca,
 \quad \operatorname{Re}(V_\nu+ax/(2\nu))\ge ca.
\end{gathered}
\end{equation}
For example $H_1'/H_1=g_1+O(a/(|b|\mathcal E_a))
+O(a|b|\log a)$, while $H_\nu'/H_\nu=g_\nu+o(1)$.
In the denominator one uses the more precise identity
$H_1'- (Y'/Y)H_1=bG(ax^2/2)g(ax^2/2)(1+o(1))/x$;
its ratio to $H_1$ has modulus comparable to $a$.
The Riccati equations, used only near the endpoint where
the denominators do not vanish, give derivative bounds
$|V_1'|+|V_\nu'|+|U'|\le Ca^2$ there. Consequently the
spatial derivative of $(V_\nu-V_1)/(V_1-U)$ is at most
$Ca$, which allows replacement of $x_c$ by $1$ with
error $CaZ/P$.

On $[0,x_c]$, compare the even actual and free fuel
solutions by their two-dimensional first-order systems.
All coefficient matrices have norm at most $Ca$; both
propagators and their inverses have norm at most $e^{Ca}$.
The arbitrary cold suppression from
Lemma~\ref{extcutv4:tails} therefore gives
\[
 \|(H_E,H_E')-(H_\nu,H_\nu')\|_{L^\infty(0,x_c)}
       \le e^{Ca}\sup_{[0,x_c]}E.
\]
The endpoint lower bounds above, the same propagator
upper bounds, and an increase of $K$ give
\[
 |V_E(x_c)-V_\nu(x_c)|+|\iota|\le P^{-10}.
\]
Here $\iota$ is the exact cold integral
\eqref{transv4:iota}; its endpoint denominators are
nonzero, and its interior integrand does not divide by
the even solutions. Interior zeros are allowed. All
$e^{Ca}$ losses can be absorbed by a fixed sufficiently
large cold suppression exponent since $a\asymp\log P$.

Thus the native fuel Robin coefficient has real part at
least $ca/P$ and modulus at most $Ca/P$. Its potential is
\[
 Q_\beta=q_\beta+
 \frac{z-\mu-a/2}{\nu P^2}
       +\frac{a^2x^2}{4\nu^2P^2},
\]
and $\operatorname{Re}Q_\beta-q_\beta\ge ca^2/P^2$
on $x\ge x_c$ for large $a$. The fuel Green-function
comparison with the fixed barrier, its Gaussian exterior
bound, and comparison with $R_0$ in Steps 2--4 of
Theorem~\ref{transv4:theorem} consequently apply, with
the same polynomial-over-$P$ errors. They use
\eqref{pocketv4:endpoints}, positive native Robin real
part, and the profile estimates on $J$, all just checked.

There is one extra point in Step 5: a global scalar
resolvent bound $C/a$ is false this close to zero.
Instead, Lemma~\ref{pocketv4:kernels} gives the needed
\emph{local} temperature bound
\eqref{pocketv4:localthermal} for $x,t\ge x_c$.
Off the diagonal the differentiated thermal kernel in
that step is $\Gamma_z$ times
\[
 z-a-\mu/(1-\nu)-atV_1(t)\quad(t<x),\qquad
 z-a-\mu/(1-\nu)-atU(t)\quad(t>x).
\]
In its use here $x$ is on the inner strip. The first
factor is bounded by $Ca^2(1+t^2)$ using the near-endpoint
$V_1$ estimate; the second has the same bound globally
for $t\ge x_c$, using the integral estimate for $U$.
The conjugated differentiated kernel is therefore at
most $Ca^{3/2}(1+t^2)$. Combined with the weighted
fuel-kernel column estimate \eqref{transv4:fuelintegral}, this gives
the same $N(a)/P$ remainder in the exact decomposition
\[
 1_J\check S_z1_J
 =Z_\beta+\widehat c\,\phi_\beta
                      \langle\overline{\psi_\beta},\cdot\rangle
                  +\mathcal R_\beta,
\qquad \|\mathcal R_\beta\|\le N(a)/P.
\]
Here the rank-one kernel is
$\phi_\beta(\eta)\psi_\beta(\eta')$; the conjugate in
the inner-product notation preserves its holomorphic
dependence on $z$.
The exact cold identity and the endpoint comparisons give
$|\widehat c-c_{\rm out}|\le CaZ/P+P^{-9}$.
On the annulus, $|c_{\rm out}|\le C/N_0+Ca^{-2}$.
Replacing $Z_\beta,\phi_\beta,\psi_\beta$ by
$S_0,w,\vartheta w$ thus costs only $N(a)/P$, by the
relative extended-cut profile estimates and the local
Green comparisons. In particular the error is not
multiplied by a growing $1/z$ factor.

Finally the global scalar bracket obeys, by
\eqref{pocketv4:globalpoint}--\eqref{pocketv4:globalrows},
\[
 |\widehat K_z(x,y)|\le
 C(a^{-1/2}+\sqrt a/|z|)
 +CP^2(a^{-3/4}+a^{1/4}/|z|)^2.
\]
Since $|z|\ge2aN_0/\mathcal E_a\ge ca^2/P$,
$P|\widehat K_z(x,y)|\le CP^5$. The tail
Hilbert--Schmidt estimate is consequently
\[
 \|\check S_z-1_J\check S_z1_J\|_{\rm HS}
       \le CP^5
        \left(\int_{D_P\setminus J}q_\beta f_\beta\right)^{1/2},
\]
because the total reaction mass is bounded. Taking $K$
so that the tail mass is at most $P^{-16}$ makes this
$O(P^{-3})$. The model tails are exponentially small
in $Z$ and obey the same required bound after increasing
$K$. This proves \eqref{pocketv4:operatorerror}. Every
estimate was made on a slightly enlarged annulus; hence
it also supplies the asserted contour neighborhoods.
\end{proof}

\begin{theorem}[Two distinct simple real central eigenvalues]
\label{pocketv4:two}
For the constructed family and fixed $\nu\in[1/2,1)$,
the central cluster consists of two distinct real,
algebraically simple eigenvalues $\lambda_s$ and
$\lambda_{\rm amp}$. They satisfy
\begin{equation}\label{pocketv4:eigenvalues}
 \lambda_s=-\frac{a^4}{(1-\nu)P}(1+o(1))<0,
 \qquad
 |\lambda_{\rm amp}|\le\frac{2aN_0}{\mathcal E_a}
                         \le C a^2/P.
\end{equation}
\end{theorem}

\begin{proof}
Put $u=w$, $v=\vartheta w$, and
\[
 D(c)=\det{}_2(I-S_0-c\,u\langle v,\cdot\rangle).
\]
It is entire in $c$. The exact rank-one inverse formula
shows that its only zero is $c=0$. This zero is simple:
decompose along the normalized threshold vector $e$;
the invertible $e^\perp$ block leaves scalar Schur
complement $-c\langle e,u\rangle\langle v,e\rangle
+O(c^2)=-3c/2+O(c^2)$. The local determinant
factorization has a nonzero holomorphic remaining
factor. Consequently $D(c)/c$ is entire and nowhere
zero, and has an entire logarithm. For every closed
loop avoiding zero,
\begin{equation}\label{pocketv4:modelwind}
 \operatorname{wind}D(c(z))=\operatorname{wind}c(z).
\end{equation}
This argument does not require $c$ to be small on the loop.

On $|z-z_0|=r|z_0|$, for fixed $0<r\le1/4$,
the model inverse has norm at most $C_ra^2$ by
\eqref{pocketv4:weakcircle} and the rank-one formula.
On $|z|=2aN_0/\mathcal E_a$ it is bounded by $C_{N_0}$,
by \eqref{pocketv4:centralcircle}. The error in
\eqref{pocketv4:operatorerror} is smaller than the
inverse of either bound for large $a$. The straight-line
operator homotopy from the model to the actual operator
is therefore invertible along both contours. Its
regularized determinant has the same winding; all
operators are Hilbert--Schmidt and continuous in that
norm along the homotopy, as in the central count lemma.

The disc around $z_0$ contains no scalar eigenvalue:
it excludes zero and has radius and center $o(a)$,
whereas all other scalar eigenvalues are at most
$-2a+\mu$. Its model winding is one. The pole-aware
formula \eqref{centralv4:countformula} therefore gives
exactly one coupled eigenvalue there, counted with
algebraic multiplicity. It is algebraically simple;
complex conjugation and uniqueness in this real-centered
disc make it real and negative. The argument holds for
each fixed $r>0$, so $\lambda_s/z_0\to1$.
Equations \eqref{pocketv4:parameters} and
\eqref{pocketv4:Gexp} give the first formula in
\eqref{pocketv4:eigenvalues}.

The smaller circle about zero contains both simple
scalar zero modes. Its model winding is minus one.
The same exact count formula gives $1+1-1=1$
coupled eigenvalue inside, counted algebraically.
It is simple and real by the same conjugation argument.
This proves the bound for $\lambda_{\rm amp}$.
The two discs are disjoint for large $a$, since
$|z_0|/(2aN_0/\mathcal E_a)\asymp a^2$.
Both are contained in every fixed disc $|z|<\rho a$
for large $a$. The total central count
Theorem~\ref{centralv4:two} is two; hence these are
all members of the central cluster.
\end{proof}

\section{Polynomial norms for the two individual central projections}
\label{centralprojv4:section}

Use the common Gaussian space $X$, the exact scalar bracket
$\mathcal K_z=\Gamma_z(I-E\Phi_z)$, and the annulus
$\mathcal A_0$ of \eqref{pocketv4:annulus}. Throughout this
section $N(a)$ denotes a fixed polynomial, allowed to change
between occurrences. Constants may depend on the fixed
$\nu\in[1/2,1)$, the cut constant, and $N_0$.
Let
\[
 M_a=\int_0^\infty m(x)\,dx,\quad
 h_0=M_a^{-1/2},\quad
 h_1=\frac{ax^2-1}{\sqrt{2M_a}},\quad F=f/f(0).
\]
Thus $h_0,h_1$ are the first two normalized even Gaussian
Hermite functions in $X$, and $P_t=h_0\langle h_0,\cdot\rangle$.

\begin{lemma}[Gaussian profile closeness and the exact reaction mass]
\label{centralprojv4:profile}
For the constructed family,
\begin{align}
 \|F-1\|_X+\|F'\|_X&\le N(a)P^{-1/2},
                                 \label{centralprojv4:close}\\
 \int_0^\infty r(x)m(x)\,dx&=2aM_a,
 \qquad \|\sqrt r\,h_0\|_X=\sqrt{2a}.
                                 \label{centralprojv4:mass}
\end{align}
In particular, $\|F\|_X\asymp a^{-1/4}$ and one can write
$P_f=F\ell_f$ with $\|\ell_f\|_{X^*}\le N(a)$.
\end{lemma}

\begin{proof}
Choose a sufficiently large fixed logarithmic cut $x_c$.
On $[0,x_c]$ compare the equation for $F$ to its free even
solution
\[
 F_K(x)=M\left(-\frac\mu{2a},\frac12,
                                      \frac{ax^2}{2\nu}\right).
\]
Both have central value one and derivative zero.
The first-order propagator bound is $e^{Ca}$, while
$\sup_{[0,x_c]}E$ can be smaller than any prescribed
power of $P^{-1}$. Hence their difference and first
derivative are $O(P^{-10})$, after increasing the cut.
The small-parameter series estimates from
Lemma~\ref{pocketv4:outer}, the asymptotic formula for
$\mu$, and the elementary estimates for $G,G'$ imply
\[
 |F_K(x)-1|+|F_K'(x)|
 \le N(a)\exp\left[-\frac a{2\nu}(1-x^2)\right]
                         \qquad(0\le x\le x_c).
\]
For bounded $ax^2$ this follows directly from the series;
for $ax^2\ge1$ use $G(s)+G'(s)\le N(1+s)e^s$.
After squaring and multiplying by $m$, the exponential
factor is
\[
 e^{-a/\nu}e^{a(1/\nu-1/2)x^2}
 =e^{-a/2}e^{-a(1/\nu-1/2)(1-x^2)}\le Ce^{-a/2}.
\]
This proves \eqref{centralprojv4:close} on the cold interval.

On $[x_c,2]$, the near-front Kummer, reaction-zone, and
hot Riccati estimates give $|F|+|F'|\le N(a)$:
there $f\le N(a)$, $|f'|\le P N(a)$, and
$f(0)=\beta\nu\asymp P/a$. Since $m(x_c)\le N(a)/P$,
the same Gaussian norm bound follows on this interval.
On $[2,\infty)$, the already established polynomial
profile envelope gives $|F|\le C(1+x)^{1/4}$.
The hot logarithmic-derivative estimate gives
$|F'|\le CP(1+x)^{1/4}$. Integration against the Gaussian
from $x=2$ contributes at most $N(a)P^2e^{-2a}$ to the
squared derivative norm and at most $N(a)e^{-2a}$ to
the other squared norm. Both are $O(N(a)/P)$.
This proves \eqref{centralprojv4:close} globally.

The temperature equation is $(mw')'=m(2a-r)$.
Its boundary flux at zero vanishes. At infinity the hot
asymptotics give $w'=-2/x+o(x^{-1})$, so $mw'\to0$.
Both terms in the equation are integrable against $m$.
Integration proves \eqref{centralprojv4:mass}. Finally
$P_f$ has bounded norm and range spanned by $F$;
therefore $\|\ell_f\|=\|P_f\|/\|F\|_X\le N(a)$.
\end{proof}

\begin{lemma}[Localized fuel columns and their first Hermite moment]
\label{centralprojv4:fuelcolumn}
Uniformly on $\mathcal A_0$,
\begin{equation}\label{centralprojv4:fuelcolumnbound}
 \|\Phi_z\sqrt r\|_{\mathfrak S_2(X)}\le N(a),\qquad
 \|\langle h_1,\Phi_z\sqrt r\,\cdot\rangle\|_{X^*}
                                                    \le N(a)/P.
\end{equation}
\end{lemma}

\begin{proof}
Fix $J=[-Z,Z]$ with $Z=K\log P$, and write $m_c=m(x_c)$.
For a source $y=x(\eta')$, $\eta'\in J$, the cut-half-line
native Green comparison gives
\[
 \widehat\Phi_z(x(\eta),y)=\frac1{\nu P}
                              \mathfrak R_\beta(\eta,\eta'),
                         \qquad \eta\ge-Z,
\]
with
\begin{equation}\label{centralprojv4:localgreen}
 |\mathfrak R_\beta(-Z,\eta')|\le CZ,\quad
 \int_{-Z}^\infty|\mathfrak R_\beta|^2d\eta\le CZ^3,
 \quad
 \int_{-Z}^\infty(1+x(\eta)^2)
                         |\mathfrak R_\beta|d\eta\le CZ^2.
\end{equation}
The first and third estimates are part of the transition
comparison. The second follows from the same finite-barrier
bound on the interval of length $O(Z)$ below the fixed hot
level, its exponential bound up to $x=2$, and its restored
Gaussian bound beyond $2$. In particular,
\[
 |\widehat\Phi_z(x_c,y)|\le N(a)/P,
 \qquad
 \int_{x_c}^\infty|\widehat\Phi_z(x,y)|^2dx
                                             \le N(a)/P^3.
\]
On the cold side the continuation is exactly
\begin{equation}\label{centralprojv4:coldcontinue}
 \widehat\Phi_z(x,y)=A_y H_E(x)\sqrt{m(x)},\qquad
 A_y=\frac{\widehat\Phi_z(x_c,y)}{H_E(x_c)\sqrt{m_c}}.
\end{equation}
Here $H_E(0)=1$, and it differs by $O(P^{-N})$, in
value and derivative on $[0,x_c]$, from
$H_\nu=M(b_\mu,1/2,ax^2/(2\nu))$. The suppression
exponent $N$ may be chosen as large as needed below.
Set $\mathcal E_{\nu,c}=G(ax_c^2/(2\nu))$ and
$B_c=|b_\mu|\mathcal E_{\nu,c}$. The small-pocket
estimates give $B_c\to\infty$ exponentially and
\begin{equation}\label{centralprojv4:coldshape}
\begin{gathered}
 |H_E(x_c)|\ge cB_c,\\
 |H_E(x)|\le C+N(a)B_c
       e^{-a(x_c^2-x^2)/(2\nu)}+P^{-N}
                                      \quad(0\le x\le x_c).
\end{gathered}
\end{equation}
For this bound on $G(s)/G(s_c)$ one can use the positive
series for bounded $s$ and its exponential asymptotic for
large $s$; a polynomial in $a$ absorbs the joining interval.
Thus the squared $L^2$ norm of the cold continuation
ratio is at most
\[
 \int_0^{x_c}\left|
  \frac{H_E(x)}{H_E(x_c)}\sqrt{\frac{m(x)}{m_c}}
                    \right|^2dx
       \le N(a)\left(1+\frac1{B_c^2m_c}\right).
\]
The growing term uses
$\exp[-a(1/\nu-1/2)(x_c^2-x^2)]\le1$.
Consequently, since $m_c^{-1}\le N(a)P$,
\begin{equation}\label{centralprojv4:columnpoint}
 \int_0^\infty|\widehat\Phi_z(x,y)|^2dx
    \le N(a)\left(P^{-2}+P^{-1}B_c^{-2}\right)
                                        \qquad(\eta(y)\in J).
\end{equation}
Multiplying by $r(y)$ and integrating, with
$\int r(y)dy\le CP$, gives a polynomial bound for
this part of $\|\Phi_z\sqrt r\|_{\mathfrak S_2}^2$.

For the moment, the constant part must be cancelled
before estimating absolute values. The exact Gaussian
identity is
\begin{equation}\label{centralprojv4:constantmoment}
 \int_0^{x_c}h_1(x)m(x)\,dx
                    =-\frac{x_cm_c}{\sqrt{2M_a}}.
\end{equation}
The nonconstant part of $H_\nu$ is bounded by
$C|b_\mu|G(ax^2/(2\nu))$ times a polynomial in $a$.
The same ratio estimate used in
\eqref{centralprojv4:coldshape} gives
\[
 \int_0^{x_c}|h_1(x)|\,|H_\nu(x)-1|m(x)dx
                                      \le N(a)B_cm_c.
\]
Indeed, after dividing by $G(ax_c^2/(2\nu))m_c$,
its exponential factor is
$\exp[-a(1/\nu-1)(x_c^2-x^2)/2]\le1$;
all other factors are polynomial. The actual-free error
is arbitrarily small and can be absorbed into this bound.
Using \eqref{centralprojv4:constantmoment},
\eqref{centralprojv4:coldcontinue}, and $B_c\ge1$ gives
\[
 \left|\int_0^{x_c}\sqrt m\,h_1
                           \widehat\Phi_z(\cdot,y)dx\right|
                              \le N(a)\sqrt{m_c}/P.
\]
On $x\ge x_c$, one has
$|h_1(x)|\sqrt{m(x)}\le N(a)(1+x^2)\sqrt{m_c}$.
The last estimate in \eqref{centralprojv4:localgreen}
therefore bounds the remaining integral by
$N(a)\sqrt{m_c}/P^2$. We have proved the full moment
kernel bound
\[
 \left|\int_0^\infty\sqrt m(x)h_1(x)
                           \widehat\Phi_z(x,y)dx\right|
                                  \le N(a)\sqrt{m_c}/P.
\]
Its square, integrated against $r(y)dy$, is at most
$N(a)m_c/P\le N(a)/P^2$.

For sources outside $J$, the global scalar column bound
\eqref{pocketv4:globalrows} is at most $N(a)P$.
The same bound controls the moment kernel because
$\|h_1\|_X=1$. Since
$\int_{\eta(y)\notin J}r(y)dy=P\int_{J^c}V_\beta$,
the arbitrary mass-tail bound makes both squared source
integrals smaller than $P^{-4}$ after increasing $K$.
This proves both assertions of
\eqref{centralprojv4:fuelcolumnbound}.
\end{proof}

\begin{lemma}[The frame multiplier with its residue separated]
\label{centralprojv4:frame}
On $0<|z|\le a/32$ define
\[
 B_z=\Gamma_z(z-\mathcal A_\nu-\mu).
\]
Its bounded extension has the exact decomposition
\begin{equation}\label{centralprojv4:Bsplit}
 B_z=B_z^{\rm reg}+D/z,\qquad
 D=h_0\bigl[(1-\nu)a\sqrt2\langle h_1,\cdot\rangle
                            -\mu\langle h_0,\cdot\rangle\bigr].
\end{equation}
The regular operator is holomorphic at zero and obeys
\[
 \|B_z^{\rm reg}u\|_X\le C\|u\|_X,
 \qquad \|(B_z^{\rm reg}u)'\|_X\le C\|u'\|_X,
 \qquad B_z^{\rm reg}1=1.
\]
Moreover
\begin{equation}\label{centralprojv4:doublepole}
 DP_f=-P_tEP_f,\qquad
 \|DP_f\|+\|\sqrt r\,DP_f\|\le N(a)/P.
\end{equation}
\end{lemma}

\begin{proof}
On finite Hermite sums the algebraic identity
\eqref{framev4:Hermite-action} holds also for $0<|z|\le a/32$.
The $n=0$ diagonal pole and the $n=1$ shift give precisely $D/z$.
After subtracting these terms, the remaining denominators are bounded
below by fixed multiples of $an$ on the diagonal ($n\ge1$) and of
$n-1$ in the shift ($n\ge2$). The regular multiplier is thus bounded
there, is holomorphic at zero by the coefficient series in $z/a$,
and fixes $h_0$. The factor $(n-1)/n$ from the Gaussian derivative
seminorm gives the same bound on the form domain.

Since $TP_f=0$,
$(\mathcal A_\nu+\mu)P_f=EP_f$.
As $P_t\mathcal A_1=0$ and
$D=P_t[(1-\nu)\partial_x^2-\mu]$, this gives
$DP_f=-P_tEP_f$ exactly. With $P_f=F\ell_f$,
\eqref{centralprojv4:mass} gives
\[
 P_tEF=\frac{2\nu a}{f(0)}\,1,
 \qquad \frac a{f(0)}\le N(a)/P.
\]
The polynomial norm of $\ell_f$, the norm of the
constant function, and
$\|\sqrt r\,1\|_X=\sqrt{2aM_a}$ prove
\eqref{centralprojv4:doublepole}.
\end{proof}

\begin{proposition}[Ordinary resolvent bounds on shrinking contours]
\label{centralprojv4:resolvent}
On the weak circle $|z-z_0|=r|z_0|$, for any fixed
$0<r\le1/4$, and on the amplitude circle
$|z|=2aN_0/\mathcal E_a$, one has
\begin{equation}\label{centralprojv4:coupledresolvent}
 \|(z-\mathcal L)^{-1}\|_{X^2\to X^2}
                                      \le N(a)/|z|.
\end{equation}
Consequently the two individual central Riesz projections
satisfy
\begin{equation}\label{centralprojv4:projections}
 \|\Pi_s\|+\|\Pi_{\rm amp}\|\le N(a).
\end{equation}

\end{proposition}

\begin{proof}
We first prove, throughout $\mathcal A_0$,
\begin{align}
 \|\Phi_z\|+\|\Gamma_z\|+\|\mathcal K_z\|
                                      &\le N(a)/|z|,
                                 \label{centralprojv4:scalarordinary}\\
 \|\Phi_z\sqrt r\|_{\mathfrak S_2}
       +\|\mathcal K_z\sqrt r\|_{\mathfrak S_2}
                                      &\le N(a),
                                 \label{centralprojv4:columns}\\
 \|\sqrt r\,\Gamma_z\|_{\mathfrak S_2}
       +\|\sqrt r\,\mathcal K_z\|_{\mathfrak S_2}
                                      &\le N(a)/|z|.
                                 \label{centralprojv4:rows}
\end{align}
The exact bounded operator identity is
$\mathcal K_z=B_z\Phi_z$. Put
$\Phi_z=P_f/z+R_f(z)$ as before. Keeping every pole gives
\begin{equation}\label{centralprojv4:Ksplit}
 \mathcal K_z=B_z^{\rm reg}R_f(z)
       +\frac{B_z^{\rm reg}P_f+DR_f(z)}z
       +\frac{DP_f}{z^2}.
\end{equation}
In particular a genuine double pole is present; it is
not discarded. Since $\|D\|\le Ca$, $\|R_f\|\le C/a$,
and \eqref{centralprojv4:doublepole} holds, this identity
implies \eqref{centralprojv4:scalarordinary} whenever
$|z|\ge ca^2/P$.
For the columns apply \eqref{centralprojv4:Bsplit}
directly to $\Phi_z\sqrt r$. Its regular part is bounded
by Lemma~\ref{centralprojv4:fuelcolumn}. The first
Hermite part is at most $N(a)/(P|z|)$ by the moment
estimate, and the constant part is at most
$\mu N(a)/|z|$. These are polynomial because
$|z|\ge ca^2/P$ and $\mu P\to0$. This proves
\eqref{centralprojv4:columns}.

We spell out the rows to avoid losing an unnecessary
$P^{1/2}$ at a scalar pole. The regular scalar inverse
$R_f$ maps $X$ into its Gaussian first-derivative space
with bounds $C/a$ and $Ca^{-1/2}$. This follows from
the real form, as in Lemma~\ref{pocketv4:kernels};
the form also controls $ax$ times the conjugated output.
The same bounds hold for $B_z^{\rm reg}R_f$ by
Lemma~\ref{centralprojv4:frame}.
For any such output $u$, Gaussian conjugation satisfies
\[
 \|(\sqrt m\,u)'\|_2^2
 =\|u'\|_X^2+\frac a2\|u\|_X^2
                        -\frac{a^2}4\|xu\|_X^2
 \le\|u'\|_X^2+\frac a2\|u\|_X^2.
\]
The half-line point inequality therefore gives conjugated
kernel rows $Ca^{-3/4}$. Since $\int r\le CP$,
\begin{equation}\label{centralprojv4:regularrow}
 \|\sqrt r\,B_z^{\rm reg}R_f\|_{\mathfrak S_2}
                      \le C\sqrt P\,a^{-3/4}.
\end{equation}
The same bound applies to $\sqrt r\,R_t$.

For the residue term, write $P_f=F\ell_f$ and use
$B_z^{\rm reg}F=1+B_z^{\rm reg}(F-1)$.
By \eqref{centralprojv4:close} and the first-derivative
estimate, the conjugated point norm of the second term
is at most $N(a)/\sqrt P$. Therefore
\[
 \|\sqrt r\,B_z^{\rm reg}F\|_X^2
 \le 2\int rm+\frac{N(a)}P\int r\le N(a),
 \qquad
 \|\sqrt r\,B_z^{\rm reg}P_f\|_{\mathfrak S_2}\le N(a).
\]
The range of $D$ is spanned by $h_0$, and
$\|DR_f\|\le C$; hence
$\|\sqrt r\,DR_f\|_{\mathfrak S_2}\le N(a)$
by \eqref{centralprojv4:mass}. The double-pole row is
bounded by $N(a)/(P|z|^2)$ using
\eqref{centralprojv4:doublepole}. Inserting these bounds
in \eqref{centralprojv4:Ksplit} proves the bracket row
estimate in \eqref{centralprojv4:rows}: its regular
$N(a)\sqrt P$ bound is smaller than $N(a)/|z|$
on this exponentially small annulus. The thermal row
follows from $\Gamma_z=P_t/z+R_t$, the exact norm
$\|\sqrt r\,P_t\|=\sqrt{2a}$, and the regular row bound.

On either contour the small-pocket reduction and the
rank-one inverse formula give
$\|(I-S_z)^{-1}\|\le N(a)$.
In the reconstruction of Corollary~\ref{lowv4:coupled-spectrum},
the identity $\Gamma_zE\Phi_z=\Gamma_z-\mathcal K_z$ and the row estimate give
\[
 \|h\|_X\le N(a)\|(g_u,g_v)\|/|z|.
\]
The column and ordinary
estimates now prove \eqref{centralprojv4:coupledresolvent}.
On the centered amplitude circle, its length divided by
$|z|$ is $2\pi$. On the weak circle, $|z|\asymp|z_0|$
and its length is $2\pi r|z_0|$. Contour integration
therefore gives \eqref{centralprojv4:projections}.
The ranks and separation of the projections were proved
independently in Theorem~\ref{pocketv4:two}.
\end{proof}

\section{The sharp amplitude scale from the differentiated family}
\label{ampv4:section}

Write $S_\beta=(f,w)$, $F_0=(f,0)$,
$J_T=(0,1)$, and $D=-x\partial_x$. A dot means
$\beta\,d/d\beta$ at fixed physical $x$. Define
\[
 F_a=DS_\beta-2J_T,\qquad
 G=\dot S_\beta+\frac{\dot a}{2a}F_a,
 \qquad \gamma=\frac{\mu\dot a}{a}-\dot\mu.
\]
The symbol $F_0$ here is a two-component column, distinct
from the normalized scalar $F=f/f(0)$ used above.

\begin{lemma}[Exact family column and a quantitative core value]
\label{ampv4:family}
For the constructed $C^1$ family, $F_a,G$ belong to the
maximal Neumann domain of $\mathcal L$ and
\begin{align}
 \mathcal L F_a&=2aF_a+2\mu F_0,
 &\mathcal LG&=\gamma F_0,
 &|\gamma|&\le C\mu, \label{ampv4:identities}\\
 G_u(0)&=\beta\nu,
 &\|G\|_{X^2}&\le\beta N(a),
 &\|G\|_{X^2}&\ge c\beta a^{-1/4}.
                                      \label{ampv4:bounds}
\end{align}
More precisely, for each fixed $R>0$,
\begin{equation}\label{ampv4:core}
 \sup_{0\le x\le R/\sqrt a}
           \left|\frac{G_u(x)}{\beta\nu}-1\right|\longrightarrow0.
\end{equation}
\end{lemma}

\begin{proof}
We first record which parameter estimates are used.
The constructed matching branch satisfies
\[
 |\dot a|\le C,\qquad |\dot\mu|\le C\mu,
 \qquad |\dot P_b|\le CP_b.
\]
The regional parameter estimates are at fixed physical $x$,
including the cut-transport terms. They give
\[
 |\dot f|\le Ca f\quad\hbox{on the cold region},\qquad
 |\dot w|\le C(1+|\eta|_-),\qquad
 |\dot r|\le C(1+|\eta|)r.
\]
Since $r=\nu^{-1}e^wf$ and $f>0$, the last two imply
$|\dot f|\le C(1+|\eta|)f$ on the hot region.
On a fixed reaction strip the differentiated interval
estimates give a polynomial bound for $\dot f$.
No derivative of the scale defined by the maximum of $w$
is used here: the regional coordinates and their derivatives
use the explicit $P_b=P_*(a)$.

For a local proof of the core assertion, use the exact
cold representation
\[
 f(x)=\beta\nu K(x)e^{\chi(x)},\qquad
 K(x)=M\left(-\frac\mu{2a},\frac12,
                                      \frac{ax^2}{2\nu}\right).
\]
The correction has $\chi(0)=0$ and, on the constructed
cold interval, its value and physical parameter derivative
are $o(1)$. For example the cold contraction estimates give
$|\chi|\le CP_b q_-$ and
$|\dot\chi|\le CaZq_-$, with $q_-=O(\beta^{-6})$;
the fixed-physical derivative includes the interface
transport term. Its spatial derivative obeys
$|\chi'|\le CP_bq_-$.
On $0\le x\le R/\sqrt a$, the Kummer argument is bounded.
Its convergent power series and the parameter bounds give
\[
 K=1+O(\mu/a),\quad xK'=O(\mu/a),\quad
 \dot K=O(\mu/a).
\]
In the last formula the differentiation is at fixed $x$:
the parameter $-\mu/(2a)$ has derivative $O(\mu/a)$,
and $ax^2/(2\nu)$ has derivative $O(a^{-1})$ on this core.
Consequently
\[
 \frac{\dot f}{\beta\nu}=1+o(1),\qquad
 \frac{xf'}{\beta\nu}=o(1)
\]
uniformly there. These formulas prove
\eqref{ampv4:core}. At $x=0$ the exact normalization
$f(0)=\beta\nu$ and $f'(0)=0$ give $G_u(0)=\beta\nu$.
Integration on the rescaled core $y=\sqrt a\,x$ gives
$\|G\|_{X^2}\ge c\beta a^{-1/4}$.

For the upper norm bounds, the polynomial envelope gives
$\|f\|_X\le\beta N(a)$. On the cold interval $|\dot f|\le Caf$
and $|f'|\le CP$ by the Kummer estimate in the proof of
Lemma~\ref{highv4:coefficients}. Since $P\asymp\beta a$,
both $\dot f$ and $xf'$ have norm at most $\beta N(a)$ there.
On the interval from the cold cut to $x=2$,
$f\le N(a)$, $|f'|\le PN(a)$, and
$|\dot f|\le PN(a)$. Its Gaussian weight is at most
$N(a)/P$, so both $xf'$ and $\dot f$ have norm at most
$N(a)\sqrt P\le\beta N(a)$ there. On $x\ge2$, the
envelope and hot Riccati bound give
\[
 |xf'|+|\dot f|\le\beta PN(a)(1+x)^{5/4}.
\]
The Gaussian norm on this interval contributes a factor
at most $N(a)e^{-a}$, which absorbs the extra $P$.
The estimates for temperature are simpler:
$|\dot w|\le C(1+|\eta|_-)\le CP$,
$|xw'|\le PN(a)$ on $[0,2]$, and
$|xw'|\le C$ on $[2,\infty)$.
Thus $\|\dot S_\beta\|+\|F_a\|\le\beta N(a)$,
using $P\asymp\beta a$. This proves the upper bound
in \eqref{ampv4:bounds}.

These estimates also justify differentiation in $X^2$.
In a compact parameter neighborhood the pointwise
parameter derivatives have a common polynomial envelope
in $x$ times a finite parameter-dependent constant.
Gaussian dominated convergence then gives the strong
derivative. The regional $C^1$ dependence and the ODE
give the differentiated equations on every compact
spatial interval, with the differentiated Neumann
condition at zero. The equations and the displayed
Gaussian bounds put their right-hand sides in $X^2$.
The maximal-domain identification therefore puts
$\dot S_\beta$ and $F_a$ in the asserted domains.

It remains to check the exact coefficients and signs.
The steady equations are
\[
 \mathcal A_\nu f+\mu f-Ef=0,
 \qquad \mathcal A_1w+\nu^{-1}Ef-2a=0.
\]
Their parameter derivative is
\[
 \mathcal L\dot S_\beta=-\dot a F_a-\dot\mu F_0.
\]
The commutator $[\partial_x^2,D]=-2\partial_x^2$
and the chain rule for $E=e^w$ give
$\mathcal L(DS_\beta)=-2(\nu f'',w'')$.
As $\mathcal LJ_T=(-Ef,r)$, substitution of the steady
equations gives
$\mathcal LF_a=2aF_a+2\mu F_0$.
Combining these two identities gives precisely
$\mathcal LG=(\mu\dot a/a-\dot\mu)F_0$.
The bound on $\gamma$ follows from the parameter estimates.
\end{proof}

\begin{lemma}[A local estimate for the derivative]\label{local:interval}
Let $I$ have length $h$. Suppose $Y\in W^{2,1}(I)$ satisfies
$Y''=bY'+G$ on $I$, where
$Y$ may be vector valued with complex entries, $b$ is real diagonal
and $h\|b\|_\infty\le K$.
Then
\begin{equation}\label{directv4:tail-local-estimate}
 \|Y\|_\infty+h\|Y'\|_\infty
 \le C_K\bigl(h^{-1/2}\|Y\|_2+h\|G\|_1\bigr).
\end{equation}
The estimate includes both endpoints. If $Y$ is continuous and only
piecewise $W^{2,1}$, with a jump $J$ in $Y'$ at one interior point,
add $C_K h|J|$ to the bound.
\end{lemma}
\begin{proof}
Scale $I$ to $[0,1]$. Pick $u,v$ in the first and last quarters
with $|Y(u)|,|Y(v)|\le 2\|Y\|_2$. On each smooth piece, $y=Y_j$ satisfies
\[
 y'(x)=e^{\int_t^x b_j}y'(t)+\int_t^x e^{\int_s^x b_j}G_j(s)\,ds .
\]
A jump between $t$ and $x$ contributes at most $e^K|J|$ in modulus.
Integrating from $u$ to $v$ gives $y(v)-y(u)$ on the left and a
coefficient at least $e^{-K}/2$ on $y'(t)$. This bounds $Y'$,
and integration from $u$ bounds $Y$. Rescaling proves the claim.
\end{proof}

\begin{theorem}[Sharp amplitude size and core normalization]
\label{ampv4:theorem}
For the same fixed $\nu<1$, the amplitude eigenvalue
identified in Theorem~\ref{pocketv4:two} satisfies
\begin{equation}\label{ampv4:scale}
 |\lambda_{\rm amp}|\le N(a)\mu.
\end{equation}
It has a real eigenvector $\phi_{\rm amp}$ normalized by
$\phi_{{\rm amp},u}(0)=1$, with
\[
 N(a)^{-1}\le\|\phi_{\rm amp}\|_{X^2}\le N(a).
\]
Its dual row under this normalization has polynomial norm
in $(X^2)^*$.
\end{theorem}

\begin{proof}
Let $\Pi=\Pi_s+\Pi_{\rm amp}$ and $Q=I-\Pi$.
Fix a small $0<\rho\le1/32$ and define
\begin{equation}\label{ampv4:reducedinverse}
 \mathcal T=-\frac1{2\pi i}\int_{|z|=\rho a}
                      z^{-1}(z-\mathcal L)^{-1}\,dz.
\end{equation}
The fixed-low ordinary resolvent bound gives
$\|\mathcal T\|\le N(a)$. The resolvent identity gives
\[
 \mathcal L\mathcal T=\mathcal T\mathcal L=Q,
 \qquad \mathcal T\Pi=\Pi\mathcal T=0.
\]
For the second equality involving $\mathcal L$, its
domain is understood. To verify the first directly,
use $\mathcal L(z-\mathcal L)^{-1}
=z(z-\mathcal L)^{-1}-I$ under the contour integral.
The vanishing on the central subspace follows from the
finite-dimensional resolvent there: for a nonzero
eigenvalue inside the circle the residues at that value
and at zero cancel; a zero Jordan block contributes
only powers $z^{-k}$ with $k\ge2$. Thus no division
by $\lambda_{\rm amp}$ is involved.

Let $V=\Pi_{\rm amp}G$. Applying these commuting
projections and the reduced inverse to
\eqref{ampv4:identities} gives the exact reconstruction
\begin{equation}\label{ampv4:reconstruction}
 V=G-\gamma\lambda_s^{-1}\Pi_sF_0
                        -\gamma\mathcal T F_0.
\end{equation}
The individual projection bounds and the weak-root
asymptotic give
\[
 \|G-V\|_{X^2}\le\beta N(a)\mu P=o(\beta a^{-1/4}).
\]
The last assertion uses fixed $\nu<1$:
$\mu P$ decays exponentially in $a$, up to polynomial
factors. Lemma~\ref{ampv4:family} therefore gives
\[
 \beta/N(a)\le\|V\|_{X^2}\le\beta N(a).
\]
The range of $\Pi_{\rm amp}$ has algebraic dimension
one, so projecting the exact family equation gives
$\lambda_{\rm amp}V=\gamma\Pi_{\rm amp}F_0$.
Since $\|\Pi_{\rm amp}F_0\|\le\beta N(a)$, this
proves \eqref{ampv4:scale}, without division by
$\gamma$ or by $\lambda_{\rm amp}$.

On $[0,a^{-1/2}]$ the Gaussian weights are comparable to one and
$E(1+f)$ is smaller than every fixed inverse power of $P$.
If $(\mathcal L-\lambda)U=H$ there and $|\lambda|\le a/16$, the drift
is $O(\sqrt a)$ and the zeroth-order matrix is $O(a)$.
Applying \eqref{directv4:tail-local-estimate} with these zeroth-order
terms included in $G$ gives
\begin{equation}\label{ampv4:coretrace}
 |U_u(0)|\le C a^{1/4}
 \bigl(\|U\|_{L^2(0,a^{-1/2})}+a^{-1}\|H\|_{L^2(0,a^{-1/2})}\bigr).
\end{equation}

Apply \eqref{ampv4:coretrace} first to the weak
eigenvector $\Pi_sF_0$, and then to $\mathcal T F_0$,
which solves $\mathcal L\mathcal T F_0=QF_0$.
The already proved norm bounds give central values
bounded by $\beta N(a)$. Evaluating
\eqref{ampv4:reconstruction} at zero therefore yields
\[
 n:=V_u(0)=\beta\nu+O(\beta N(a)\mu P)
                           =\beta\nu(1+o(1)).
\]
Set $\phi_{\rm amp}=V/n$. All coefficients and
projections are real, so this is a real eigenvector.
Its norm and reciprocal have polynomial bounds.
Writing the rank-one projection as
$\Pi_{\rm amp}=\phi_{\rm amp}\psi_{\rm amp}$
gives
$\|\psi_{\rm amp}\|=\|\Pi_{\rm amp}\|/
\|\phi_{\rm amp}\|\le N(a)$, proving the row assertion.
\end{proof}

\section{The large intermediate range}
\label{largeinterv4:section}

Use the assembled reference family and the notation of
Theorem~\ref{transv4:theorem}. In particular $P$ is the
maximum-defined scale, $\check S_z$ is the common-weight
unitary Birman--Schwinger operator, and
$S_0$, $w=\sqrt{q\vartheta}$, and $c_{\rm out}(z)$ have their
previous exact meanings. Fix $\nu\in[1/2,1)$ and
$0<c_{\rm strip}\le1/32$. Constants may depend on these fixed values.

\begin{lemma}[Cold comparison without exponential spectral loss]
\label{largeinterv4:cold}
Fix a sufficiently large logarithmic cut $Z=K\log P$ and
$b=1+(-Z-c_0)/P$. Put $R=|z|$ and suppose
\[
 \operatorname{Re}z\ge-c_{\rm strip}a,\qquad R\ge A_0a^2,
\]
where $A_0\ge2$ is fixed. On $[0,b]$ suppose
$0\le E\le\varepsilon_E\le1$. Define $V_E,V_\nu,V_1$ and
$\iota$ as in Step 1 of the transition reduction. Then,
for all sufficiently large $a$,
\[
 |V_E|+|V_\nu|+|V_1|\le C(a+\sqrt R),\qquad
 \operatorname{Re}V_E,\operatorname{Re}V_\nu,
                 \operatorname{Re}V_1\ge-C,
\]
and
\begin{equation}\label{largeinterv4:cold-error}
 \sup_{[0,b]}|V_E-V_\nu|+|\iota|\le C\varepsilon_E .
\end{equation}
These constants do not increase with $R$.
\end{lemma}

\begin{proof}
The arguments of $\lambda_d=z-a-\mu_d$, with
$\mu_1=0,\mu_\nu=\mu$, satisfy
\[
 |\arg\lambda_d|\le\pi/2+\delta_R,\qquad
 \sin\delta_R\le Ca/R,\qquad |\lambda_d|\asymp R.
\]
The integrated transformed identities exclude zeros and put
each logarithmic derivative in the cone generated by $1$
and $\lambda_d$; for $V_E$ the extra real nonnegative $E$
only changes the coefficient of $1$.
The even Riccati bootstrap of the scalar outer theorem gives
$|V|\le C(a+\sqrt R)$ on this unit physical interval.
For $V_E$ the equation for its error relative to the same
free root has the additional forcing $E/\nu\le2$;
its variation-of-constants contribution is at most $C/\sqrt R$,
so the same strict bootstrap closes with unchanged constants.

The cone bound is sharper here than a fixed sector bound:
\[
 \operatorname{Re}V\ge-\sin\delta_R|V|
 \ge-C\frac aR(a+\sqrt R)\ge-C.
\]
For $D=V_E-V_\nu$ the exact equation is
\[
 D'+(ax/\nu+V_E+V_\nu)D=E/\nu,\qquad D(0)=0.
\]
The real part of its coefficient is at least $-C$. Since
$0\le x\le b\le1$, variation of constants gives
$|D(x)|\le C\varepsilon_E$. For the cold convolution ratio,
the logarithmic derivative of $g_1H_E$ is
$V_1+V_E+ax/\nu$, again with real part at least $-C$.
Therefore
\[
 \left|\frac{g_1(t)H_E(t)}{g_1(b)H_E(b)}\right|
 \le e^{C(b-t)}\le C\qquad(0\le t\le b).
\]
Integration against $E$ proves the bound for $\iota$.
In particular there is no factor $e^{C\sqrt R}$ to absorb.
\end{proof}

\begin{theorem}[An exact-outer reduction far above the drift scale]
\label{largeinterv4:lower}
Fix $A_0\ge2$. For all sufficiently large profile parameters,
uniformly on
\begin{equation}\label{largeinterv4:lower-region}
 \operatorname{Re}z\ge-c_{\rm strip}a,\qquad
 A_0a^2\le R=|z|\le P^2a^{-12},
\end{equation}
one has
\begin{align}
 \|\check S_z-S_0-c_{\rm out}(z)
                   w\langle\vartheta w,\cdot\rangle\|
       &\le Ca^{-4}+\frac{N(a)}P,\label{largeinterv4:lower-error}\\
 \|(I-\check S_z)^{-1}\|&\le C.
       \label{largeinterv4:lower-inverse}
\end{align}
Here $N$ is a fixed polynomial. In particular this supplies
an overlap with the bounded drift-transition theorem and
extends exclusion to $P^2/a^{12}$.
\end{theorem}

\begin{proof}
Choose a fixed logarithmic analysis cut $Z=K\log P$, with
$K$ large enough that every reaction-tail and cold-$E$ error
below is at most $P^{-10}$. This is allowed by
Lemma~\ref{extcutv4:tails}. Write
\[
 \kappa=\sqrt R/P,\qquad
 \delta=N_K(a)/P,\qquad \kappa\le a^{-6}.
\]
The exact decomposition in Step 4 of
Theorem~\ref{transv4:theorem} remains unchanged. We verify
all estimates whose earlier proof used $R\le C_0a^2$.

First, Lemma~\ref{largeinterv4:cold} makes the actual cold
logarithmic derivative and convolution errors $O(P^{-10})$.
The free outer roots have magnitude $O(\sqrt R)$ near $x=1$.
The forward and backward Riccati estimates in
Theorem~\ref{outv4:theorem} give, near this point,
\[
 |V_1|+|V_\nu|+|U|\le C\sqrt R,\qquad
 |V_1-U|\ge c\sqrt R,\qquad
 \operatorname{Re}(V_\nu+ax/(2\nu))\ge c\sqrt R.
\]
These estimates persist throughout the cut interval:
the Riccati derivatives are $O(R)$, and its physical length
$O(Z/P)$ satisfies $\sqrt R\,Z/P=\kappa Z=o(1)$.
The actual native Robin parameter consequently satisfies
\[
 \operatorname{Re}\theta_c\ge c\kappa,\qquad
 |\theta_c|\le C\kappa.
\]

The native fuel potential still has
$\operatorname{Re}Q_\beta\ge q_\beta$ on the cut half-line.
Only the lower bound $\operatorname{Re}z\ge-c_{\rm strip}a$
is used for this assertion. Thus the Kato finite-barrier
comparison, the far Gaussian supersolution, and the restored
common-weight estimate from Step 2 of the transition proof
remain valid, with exactly the same constants:
\begin{equation}\label{largeinterv4:integral}
 \int_{-Z}^{\infty}(1+x(\zeta)^2)
       |\mathfrak R_\beta(\zeta,\eta')|\,d\zeta\le CZ^2
       \quad(\eta'\in J).
\end{equation}
The supersolution at $x\ge2$ uses only a lower bound for
$\operatorname{Re}z$, so large positive real parts do not
cause a loss.

In the Green identity comparing $G_\beta$ and $R_0$,
the frame-potential difference now has bound
\[
 |Q_\beta-q-(q_\beta-q)|
 \le C\left(\frac R{P^2}
       +\frac{a^2}{P^2}(1+|t|/P)^2\right).
\]
The same weighted-column integration therefore gives
\[
 \|w(G_\beta-R_0)w\|_{J\to J}
 \le C(\delta+\kappa+\kappa^2 Z^3+P^{-10}),
\]
and its boundary-row version gives
\[
 \|(G_\beta(-Z,\cdot)-R_0(-Z,\cdot))w\|_{L^2(J)}
 \le C(\delta+\kappa Z+\kappa^2 Z^3+P^{-10}).
\]
The first Robin term costs $\kappa$; its boundary-row
version costs $\kappa Z$ because $G_\beta(-Z,-Z)=O(Z)$.
The common/native multiplier costs $O(aZ/P)\le C\kappa Z$.
Replacing $w$ by $w_\beta$ adds $O(\delta)$.

The free ratio
$(V_\nu-V_1)/(V_1-U)$ has derivative $O(\sqrt R)$ on the
cut: its numerator and denominator are $O(\sqrt R)$,
their derivatives are $O(R)$, and its denominator is
bounded below by $c\sqrt R$. Hence
\[
 |\widehat c-c_{\rm out}|\le C\kappa Z+P^{-9}.
\]
Likewise the logarithmic derivative of $Ym^{1/2}$ is
$O(\sqrt R)$, and its normalized value changes by
$O(\kappa Z)$ across $J$. Thus the direct fuel and
cold rank-one terms differ from their limiting expressions
by at most
$C(\delta+\kappa Z+\kappa^2Z^3+P^{-9})$.

For the remaining thermal derivative kernel, the global
scalar estimate gives $|\widehat\Gamma_z|\le CR^{-1/2}$.
The free recessive estimate gives
\[
 |U(t)|\le C(at+\sqrt R+t^{-1})\quad(t\ge b).
\]
The even derivative on the short interval $t<x(\eta)$
is $O(\sqrt R)$. The exact formula for $k_z$ consequently
gives
\[
 |\widehat k_z(x(\eta),t)|
 \le CR^{-1/2}(R+a^2t^2)
 \le C\sqrt R(1+t^2)\quad(t\ge b,\ \eta\in J).
\]
Combine this with \eqref{largeinterv4:integral} and the
unchanged prefactor $(1-\nu)/(\nu P)$ of the exact remainder:
\[
 \|\mathcal R_\beta\|_{J\to J}\le C\kappa Z^2.
\]
The global operator tails remain $O(P^{-2})$ by
Corollary~\ref{greenV4:tails}. We have proved
\[
 \|\check S_z-S_0-c_{\rm out}w\langle\vartheta w,\cdot\rangle\|
 \le C(\delta+\kappa Z^2+\kappa^2Z^3+P^{-2}).
\]
Since $Z=O(a)$ and $\kappa\le a^{-6}$, this proves
\eqref{largeinterv4:lower-error}.

Finally $|z-a|\asymp R\ge A_0a^2$, so the scalar outer
theorem gives $c\le|c_{\rm out}(z)|\le C$. The rank-one
inverse lemma therefore gives a uniformly bounded inverse
for the model operator. The proved error tends to zero,
so its Neumann perturbation proves
\eqref{largeinterv4:lower-inverse}.
\end{proof}

\section{Localized columns and the ordinary intermediate inverse}
\label{interresv4:section}

Keep the notation of Section~\ref{fixedlowv4:section}; in particular
$\mathcal K_z=\Gamma_z(I-E\Phi_z)$ is the scalar bracket, before
multiplication by $r=P^2V_\beta$. Fix $\nu\in[1/2,1)$ and
$0<c_{\rm strip}\le1/32$.

\begin{theorem}[An ordinary inverse without a positive power of $P$]
\label{interresv4:theorem}
There are fixed $M,C>0$ such that, for all sufficiently large
profile parameters, throughout
\[
 \operatorname{Re}z\ge-c_{\rm strip}a,\qquad
 Ma\le R=|z|\le P^2/a^{12},
\]
the ordinary coupled inverse exists and satisfies
\begin{equation}\label{interresv4:bound}
 \|(z-\mathcal L)^{-1}\|_{X^2\to X^2}
 \le \frac C R+
       C a^{1/2}\left(1+\frac{a^2}R\right)^2R^{-3/4}.
\end{equation}
In particular its norm is bounded by a fixed polynomial in $a$,
with no positive power of the reaction-zone scale $P$.

\end{theorem}

\begin{proof}
The bounded drift-transition and large-intermediate theorems have
overlapping ranges (choose the fixed upper transition constant
larger than $2A_0$). After increasing $M$, their conclusions give
\begin{equation}\label{interresv4:BS}
 \|(I-S_z)^{-1}\|\le
             C\left(1+\frac{a^2}R\right)^2.
\end{equation}
Here $|z-a|\asymp R$ and $|z-a|\ge M_0a$ after increasing
$M$ relative to the constant $M_0$ in the transition theorem.
We establish the stronger localized column estimate needed to
reconstruct an ordinary inverse.

Choose $Z=K\log P$ with a fixed sufficiently large $K$ and
$x_c=x(-Z)$. Let $H_E$ be the even cold fuel solution and put
$V_E=H_E'/H_E-ax/\nu$. The transformed energy identity excludes
zeros and places $V_E$ in the cone generated by $1$ and
$\lambda_\nu=z-a-\mu$. Its sector excess satisfies
$\sin\delta\le Ca/R$. The strict forward Riccati bootstrap
from Theorem~\ref{outv4:theorem}, with the additional forcing
$E/\nu\le1$ on the cold interval, gives
\[
 |V_E(x)|\le C(ax+\sqrt R),\qquad
 \operatorname{Re}V_E(x)\ge
            -C\frac aR(ax+\sqrt R),\quad 0\le x\le x_c.
\]
For completeness, the extra forcing enters the error equation
relative to the free algebraic root additively. Its Volterra
integral is bounded by $C/\sqrt R$, because the strict-bootstrap
real damping is at least $c\sqrt R$; this preserves the same
bootstrap constant when $M$ is increased. Unlike a comparison
of the full actual and free solutions, this estimate incurs no
exponential factor in $\sqrt R$.

Since $1/\nu-1/2\ge1/2$, enlarging $M$ gives
\[
 \operatorname{Re}\frac{d}{dx}\log(H_E\sqrt m)
  =\operatorname{Re}V_E+a(1/\nu-1/2)x
  \ge \frac{ax}4-C\frac a{\sqrt R}.
\]
Integrating from $x$ to $x_c$, using $x_c\to1$ and
$R\ge Ma\to\infty$, proves
\begin{equation}\label{interresv4:coldratio}
 \left|\frac{H_E(x)\sqrt{m(x)}}
                  {H_E(x_c)\sqrt{m(x_c)}}\right|
 \le\exp\left[-a(x_c-x)
       \left(\frac{x_c+x}{8}-\frac C{\sqrt R}\right)\right]
 \le e^{-ca(x_c-x)},\quad 0\le x\le x_c.
\end{equation}
Thus the squared $L^2(0,x_c)$ norm of this ratio is at most
$C/a$. This integrated estimate does not require its logarithmic
derivative to be pointwise positive near zero.

The cut-half-line comparison and Gaussian restoration used in
both transition theorems imply, uniformly for source $\eta'\in J$,
\[
 |\mathfrak R_\beta(-Z,\eta')|\le CZ,\qquad
 \int_{-Z}^\infty|\mathfrak R_\beta(\eta,\eta')|^2d\eta
                                                  \le CZ^3.
\]
These are exactly the finite-barrier squared estimates proved
in \eqref{fixedlowv4:Rsquared}; their proof needs only a
nonnegative real native Robin coefficient and
$\operatorname{Re}Q_\beta\ge q_\beta$, both valid throughout
the present range. The actual free-comparison arguments needed
to ensure that Robin property are already contained in the two
transition theorems.
For $y=x(\eta')$ these bounds and
\eqref{interresv4:coldratio} give
\[
 \int_0^\infty|\widehat\Phi_z(x,y)|^2dx
 \le C\left(\frac{Z^2}{aP^2}+\frac{Z^3}{P^3}\right).
\]
Indeed above $x_c$ the kernel is
$\mathfrak R_\beta/(\nu P)$ and $dx=d\eta/P$; below
$x_c$ it is the displayed normalized cold ratio times its
endpoint value. Multiply by $r(y)$ and integrate over the
source cut. Since $\int r\le CP$, the result is at most
$CZ^2/(aP)$, using $aZ/P\to0$. Outside the source cut the
global scalar column estimate $CR^{-3/4}$ and an arbitrary
profile mass-tail bound make the contribution smaller than
$P^{-2}$. Consequently
\begin{equation}\label{interresv4:column}
 \|\Phi_z\sqrt r\|_{\mathfrak S_2}
 +\|\mathcal K_z\sqrt r\|_{\mathfrak S_2}
       \le\frac{CZ}{\sqrt{aP}}\le C\sqrt{a/P}.
\end{equation}
For the second term use the exact identity
$\mathcal K_z=B_z\Phi_z$ and the bounded frame multiplier.

The Hermite proof of \eqref{fixedlowv4:Bfirst} works on the
entire present region, with constants independent of $R$:
$\Gamma_z\partial_x^2$ lowers the even index and its
coefficients are uniformly bounded. The global scalar energy
estimate yields
\[
 \|\Phi_z\|\le C/R,\qquad
 \|\partial_x\Phi_z\|\le C/\sqrt R,
\]
and hence the same two bounds for $\mathcal K_z=B_z\Phi_z$.
Thermal conjugation and the point inequality used in
Lemma~\ref{fixedlowv4:localized} give global bracket rows
$CR^{-3/4}$; the harmless term $a\|u\|^2$ is absorbed since
$R\ge Ma$. Therefore
\begin{equation}\label{interresv4:row}
 \|\sqrt r\,\Gamma_z\|_{\mathfrak S_2}
 +\|\sqrt r\,\mathcal K_z\|_{\mathfrak S_2}
 +\|\sqrt r\,\Gamma_zE\Phi_z\|_{\mathfrak S_2}
                                      \le C\sqrt P R^{-3/4}.
\end{equation}
The last term uses $\Gamma_zE\Phi_z=\Gamma_z-\mathcal K_z$.
All scalar terms without a reaction row or column have norm
$O(R^{-1})$.

Finally substitute \eqref{interresv4:BS},
\eqref{interresv4:column}, and \eqref{interresv4:row} into
the exact coupled reconstruction from
Corollary~\ref{lowv4:coupled-spectrum}. The product of the
localized column and source row is at most
$Ca^{1/2}R^{-3/4}$; their powers of $P$ cancel. The remaining
scalar terms are $O(R^{-1})$. This is
\eqref{interresv4:bound}.
\end{proof}

\section{Finite-profile convergence through the upper intermediate range}
\label{innerfinitev4:section}

Use the assembled family, the common Gaussian conjugation,
and the unitary inner coordinate from
Section~\ref{greenV4:section}. Set $\Omega=z/P^2$,
$\kappa=|\Omega|^{1/2}$, and
\[
 \mathcal{R}_\Omega=(-\partial_\eta^2+q+\Omega/\nu)^{-1},
 \qquad
 \mathcal{G}_\Omega=(-\partial_\eta^2+\Omega)^{-1},
 \qquad
 S_{\rm in}(\Omega)=w\mathcal{G}_\Omega
                           (I-q\mathcal{R}_\Omega)w .
\]
The inverses in this display are on $L^2(\mathbb R)$.
Their definition agrees with the inner operator in the
threshold and near-equal-diffusivity analysis.

\begin{theorem}[Uniform comparison on a shrinking inner annulus]
\label{innerfinitev4:theorem}
Fix $\nu\in[1/2,1]$, $C_*>0$, and $c_{\rm strip}>0$.
There is a fixed polynomial $N$ such that, for all sufficiently
large profile parameters,
\begin{equation}\label{innerfinitev4:region}
 \operatorname{Re}z\ge-c_{\rm strip}a,\qquad
 a^{-12}\le|\Omega|=|z|/P^2\le C_*
\end{equation}
implies
\begin{equation}\label{innerfinitev4:error}
 \|\check S_z-S_{\rm in}(\Omega)\|_{L^2(\mathbb R)\to L^2(\mathbb R)}
       \le \frac{N(a)}P .
\end{equation}
Here the actual half-line operator is extended by zero to
$\eta<c_0-P$. This result uses no coupled inverse and no
inner spectral count.
\end{theorem}

\begin{proof}
All estimates below are uniform in \eqref{innerfinitev4:region}.
Since $a\asymp\log P$, the assumptions imply
\[
 a^{-6}\le\kappa\le\sqrt{C_*},\qquad
 |\arg\Omega|\le3\pi/4
\]
for sufficiently large $a$. Powers of $\kappa^{-1}$ can
therefore be absorbed into fixed polynomials in $a$.

\emph{A polynomial-size coefficient interval.}
Fix a logarithmic cut $J=[-Z,Z]$, $Z=K\log P$, choosing
$K$ large later, and put $D=a^8$.
The interval $[-2D,2D]$ lies in the actual inner half-line.
We claim
\begin{equation}\label{innerfinitev4:coefficient}
 \sup_{|\eta|\le2D}|q_\beta(\eta)-q(\eta)|\le\frac{N(a)}P,
 \qquad 0\le q_\beta\le C \text{ globally}.
\end{equation}
The relative comparison in Lemma~\ref{extcutv4:relative}
proves the first bound on $J$. On $[-2D,-Z]$ the cold
suppression of Lemma~\ref{extcutv4:tails} makes both
$q_\beta$ and $q$ smaller than $P^{-2}$, after choosing
$K$ sufficiently large. On $[Z,2D]$ the physical coordinate
satisfies $x=1+O(D/P)$. The established hot estimate
$|w_{\rm phys}'(x)|\le C/x$ and the value at $Z$ give
\[
 q_\beta(\eta)=\tfrac12+
           O\!\left(\frac{N_K(a)}P+\frac DP\right).
\]
Here $w_{\rm phys}$ denotes the actual logarithmic temperature,
to distinguish it from the inner weight $\sqrt{q\vartheta}$.
Also $q(\eta)=1/2+O(e^{-cZ})$ on this hot interval.
Increasing $K$ proves \eqref{innerfinitev4:coefficient}.
The global bound follows from $E\le CP^2/(1+x)^2$.

\emph{Normalized actual scalar operators.}
On $I_\beta=(c_0-P,\infty)$, let the operators
$\mathcal R_\beta$ and $\mathcal G_\beta$ have inner-coordinate
kernels $\nu P\widehat\Phi_z(x,y)$ and
$P\widehat\Gamma_z(x,y)$, respectively.
They invert
\begin{align*}
 \mathcal{F}_\beta
  &=-\partial_\eta^2+b_\beta\partial_\eta
                  +q_\beta+\Omega/\nu+d_\beta,\\
 \mathcal{T}_\beta
  &=-\partial_\eta^2+\Omega+t_\beta,
\end{align*}
where, with $x=1+(\eta-c_0)/P$,
\[
 b_\beta=\frac{a(1-\nu)x}{\nu P},\quad
 d_\beta=\frac{a^2(2-\nu)x^2}{4\nu P^2}
                    -\frac a{2P^2}-\frac{\mu}{\nu P^2},
 \qquad
 t_\beta=\frac{a^2x^2}{4P^2}-\frac a{2P^2}.
\]
They have the conjugated maximal domains and a Neumann
condition at the left endpoint, since $x=0$ there.
The scalar coercivity in
\eqref{greenV4:L2-to-energy}, including its $L^2$ consequence,
gives
\begin{equation}\label{innerfinitev4:actual-norm}
 \|\mathcal{R}_\beta\|+\|\mathcal{G}_\beta\|
       \le C\kappa^{-2}.
\end{equation}
Indeed the normalized inverses are the unitary transforms
of $\nu P^2\Phi_z$ and $P^2\Gamma_z$, respectively.
On $|\eta|\le2D$ the three additional coefficients satisfy
\[
 \|b_\beta\|_\infty+
 \|d_\beta\|_\infty+\|t_\beta\|_\infty\le\frac{N(a)}P .
\]
The exact normalized bracket identity is
\begin{equation}\label{innerfinitev4:exact-bracket}
 \check S_z=w_\beta\mathcal{G}_\beta
                         (I-q_\beta\mathcal{R}_\beta)w_\beta.
\end{equation}
It follows either by rescaling the kernel composition or
by observing that $E\Phi_z$ rescales to
$q_\beta\mathcal{R}_\beta$.

\emph{Weighted bounds for the model scalar inverses.}
For $s\in\{1,\nu^{-1}\}$ and any bounded nonnegative potential
$Q$, the form of
$-\partial_\eta^2+Q+s\Omega$ satisfies, after rotation by
$e^{-i\arg\Omega/2}$,
\[
 \operatorname{Re}\left[
 e^{-i\arg\Omega/2}
 \int_{\mathbb R}\bigl(|u'|^2+(Q+s\Omega)|u|^2\bigr)\,d\eta\right]
 \ge c\{\|u'\|_2^2+\|Q^{1/2}u\|_2^2+\kappa^2\|u\|_2^2\}.
\]
If $\phi$ is real, bounded, and Lipschitz, with
$|\phi'|\le\gamma\kappa$, the conjugated form differs
by terms bounded by
\[
 C\gamma\kappa\|u'\|_2\|u\|_2+
 C\gamma^2\kappa^2\|u\|_2^2.
\]
This follows directly by replacing the two differentiated
factors by $u'-\phi'u$ and $u'+\phi'u$ in the form.
Choose $\gamma>0$ fixed and sufficiently small.
The same coercivity, with a smaller constant, holds for
this conjugated form. Lax--Milgram consequently gives
\begin{equation}\label{innerfinitev4:weighted-inverse}
 \|e^\phi\mathcal{R}_\Omega e^{-\phi}\|
       +\|e^\phi\mathcal{G}_\Omega e^{-\phi}\|\le C\kappa^{-2},
 \quad
 \|\partial_\eta(e^\phi\mathcal{R}_\Omega e^{-\phi})\|
       +\|\partial_\eta(e^\phi\mathcal{G}_\Omega e^{-\phi})\|
       \le C\kappa^{-1}.
\end{equation}
The derivative bound refers to the output derivative.
The same bound holds with $e^\phi\partial_\eta$ acting on
the unconjugated output, by the bound on $\phi'$.
One can first use smooth $\phi$ and then approximate a
Lipschitz function; no second derivative of $\phi$ is needed.

Take $\phi_n=\min\{\gamma\kappa\operatorname{dist}(\eta,J),n\}$.
The bounds are independent of $n$; monotone convergence
in the weighted output norms gives the untruncated weight
$\phi=\gamma\kappa\operatorname{dist}(\eta,J)$.
For a source $g$ supported on $J$, set
\[
 u=\mathcal{R}_\Omega g,\quad
 v=\mathcal{G}_\Omega g,\quad
 v_2=\mathcal{G}_\Omega(q\mathcal{R}_\Omega g).
\]
Since $q$ is bounded and commutes with the exponential weight,
\eqref{innerfinitev4:weighted-inverse} yields
\begin{align}
 \|e^\phi u\|_2+\|e^\phi v\|_2
       &\le C\kappa^{-2}\|g\|_2,&
 \|e^\phi u'\|_2+\|e^\phi v'\|_2
       &\le C\kappa^{-1}\|g\|_2,\label{innerfinitev4:model-tail}\\
 \|e^\phi v_2\|_2&\le C\kappa^{-4}\|g\|_2,&
 \|e^\phi v_2'\|_2&\le C\kappa^{-3}\|g\|_2.
       \label{innerfinitev4:composition-tail}
\end{align}
For the last line the bound for finite $\phi_n$ is applied
twice and then passed to the limit. This avoids any assumption
that the intermediate source is compactly supported.

\emph{A scalar cut-off parametrix.}
Choose a smooth real cutoff $\chi$ equal to one on
$[-D,D]$ and zero outside $[-2D,2D]$, with
$|\chi'|\le C/D$ and $|\chi''|\le C/D^2$.
A cut-off model solution is in the actual maximal domain:
it is compactly supported in the interior of $I_\beta$
and locally $H^2$. No boundary data are approximated.
For $u=\mathcal{R}_\Omega g$ the exact residual is
\begin{align}
 \mathcal{F}_\beta(\chi u)-g
  ={}&\chi b_\beta u'
      +\chi(q_\beta-q+d_\beta)u
      -2\chi'u'-\chi''u+b_\beta\chi'u .
       \label{innerfinitev4:residual}
\end{align}
Here $\chi g=g$ because $g$ is supported on $J$.
The coefficient errors on $[-2D,2D]$ have size $N(a)/P$.
On the support of $\chi'$ and $\chi''$,
\[
 e^{-\phi}\le e^{-\gamma\kappa(D-Z)}
              \le e^{-c a^2}.
\]
Indeed $\kappa\ge a^{-6}$, $D=a^8$, and $Z=O(a)$.
Together with \eqref{innerfinitev4:model-tail}, this gives
\[
 \|\mathcal{F}_\beta(\chi u)-g\|_2
 \le \left\{\frac{N(a)}P(\kappa^{-1}+\kappa^{-2})
           +C(1+\kappa^{-2})e^{-ca^2}\right\}\|g\|_2.
\]
The factors $D^{-1},D^{-2}$ only improve this bound.
Every fixed power of $a$ times $e^{-ca^2}$ is at most
$P^{-2}$ for all sufficiently large $a$, since $\log P=O(a)$.
Applying \eqref{innerfinitev4:actual-norm} proves
\begin{equation}\label{innerfinitev4:fuel-parametrix}
 \|\mathcal{R}_\beta g-\chi\mathcal{R}_\Omega g\|_2
       \le\frac{N(a)}P\|g\|_2 .
\end{equation}
Exactly the same argument, without the drift and $q$ terms,
gives
\begin{equation}\label{innerfinitev4:thermal-parametrix}
 \|\mathcal{G}_\beta g-\chi\mathcal{G}_\Omega g\|_2
       \le\frac{N(a)}P\|g\|_2 .
\end{equation}

For the composed term, first set $u=\mathcal{R}_\Omega g$.
By \eqref{innerfinitev4:fuel-parametrix} and the global
boundedness of $q_\beta$,
\begin{equation}\label{innerfinitev4:source-parametrix}
 \|q_\beta\mathcal{R}_\beta g-\chi qu\|_2
 \le C\|\mathcal{R}_\beta g-\chi u\|_2+
                 \|\chi(q_\beta-q)u\|_2
 \le \frac{N(a)}P\|g\|_2 .
\end{equation}
Apply $\mathcal T_\beta$ to $\chi v_2$.
Its main term is $\chi qu$, and its residual consists
of $\chi t_\beta v_2-2\chi'v_2'-\chi''v_2$.
Equation~\eqref{innerfinitev4:composition-tail} bounds this
residual by $N(a)\|g\|_2/P$. Inverting and using
\eqref{innerfinitev4:source-parametrix} proves
\[
 \|\mathcal{G}_\beta q_\beta\mathcal{R}_\beta g
             -\chi\mathcal{G}_\Omega q\mathcal{R}_\Omega g\|_2
       \le\frac{N(a)}P\|g\|_2 .
\]
Combining with \eqref{innerfinitev4:thermal-parametrix}
therefore gives, for every $g$ supported on $J$,
\begin{equation}\label{innerfinitev4:local-bracket}
 \|\mathcal{G}_\beta(I-q_\beta\mathcal{R}_\beta)g
    -\chi\mathcal{G}_\Omega(I-q\mathcal{R}_\Omega)g\|_2
       \le\frac{N(a)}P\|g\|_2 .
\end{equation}

\emph{Reaction weights and operator tails.}
Let $\Pi_J$ denote multiplication by the indicator of $J$.
On $J$, both $w_\beta$ and $w$ are bounded by a constant,
and $w_\beta/w=1+O(N_K(a)/P)$.
Apply \eqref{innerfinitev4:local-bracket} to
$g=w_\beta\Pi_Jh$ and multiply the output by $w_\beta\Pi_J$.
Since $\chi=1$ on $J$, the resulting local operator error
is at most $N(a)/P$. Replacing either remaining model
weight by $w$ costs the same size: the model bracket has
operator norm at most
$C(\kappa^{-2}+\kappa^{-4})$ by the scalar bounds and
$\|q\|_\infty\le1/2$.
Consequently
\begin{equation}\label{innerfinitev4:localized-error}
 \|\Pi_J(\check S_z-S_{\rm in}(\Omega))\Pi_J\|
       \le \frac{N(a)}P .
\end{equation}

For completeness both tails are controlled in exactly the
same norm. The global scalar bracket estimate, after
inner scaling, bounds its unweighted actual kernel by
\[
 C(\kappa^{-1}+\kappa^{-3}).
\]
The same bound holds for the model bracket.
To see the latter directly, the rotated scalar energy
norm is $\|u'\|_2^2+\|Q^{1/2}u\|_2^2+\kappa^2\|u\|_2^2$.
The one-dimensional Sobolev inequality makes a point
source have dual norm $C\kappa^{-1/2}$.
Thus scalar Green kernels are bounded by $C\kappa^{-1}$
and their rows and columns have $L^2$ norm
$C\kappa^{-3/2}$. Apply Cauchy--Schwarz to
$\mathcal G_\Omega q\mathcal R_\Omega$ to obtain
$C\kappa^{-3}$ for the composition.
This is the same point-source proof as in
Lemma~\ref{greenV4:scalar}, now on the whole line with
zero drift.

The squared Hilbert--Schmidt norm of either weighted
kernel outside $J\times J$ is therefore at most
\[
 C(\kappa^{-1}+\kappa^{-3})^2
 \left(\int_{\mathbb R}V_*\right)
 \left(\int_{\mathbb R\setminus J}V_*\right),
 \qquad V_*\in\{V_\beta,V\}.
\]
The total masses are bounded. Choose the fixed $K$ so that
both tail masses are at most $P^{-10}$, using
Lemma~\ref{extcutv4:tails} and the ideal exponential tails.
As $\kappa^{-3}\le a^{18}$, each tail operator has norm
at most $P^{-2}$ for large $a$.
Together with \eqref{innerfinitev4:localized-error} this
proves \eqref{innerfinitev4:error}.
No global $L^1$ norm of $w_\beta$ and no global positive
reaction moment has been used.
\end{proof}

\begin{corollary}[The full large intermediate interval]
\label{innerfinitev4:intermediate}
Fix $\nu$ with $1<\nu^{-1}<1+\varepsilon_*$, where
$\varepsilon_*$ is as in Theorem~\ref{innercountv4:theorem},
and fix $0<c_{\rm strip}\le1/32$.
For fixed $A_0\ge2$ there are $\delta_\nu>0$ and $C_\nu$
such that, for all sufficiently large profile parameters,
\[
 \|(I-\check S_z)^{-1}\|\le C_\nu
 \quad\text{when}\quad
 \operatorname{Re}z\ge-c_{\rm strip}a,\qquad
 A_0a^2\le |z|\le\delta_\nu P^2 .
\]
\end{corollary}

\begin{proof}
Theorem~\ref{largeinterv4:lower} covers the interval up to
$P^2a^{-12}$. On the remaining interval,
Lemma~\ref{innercountv4:analytic} gives continuity at
$k=\sqrt\Omega=0$ with limit
$S_0+c_\infty w\langle\vartheta w,\cdot\rangle$, where
$c_\infty=(\nu^{-1/2}-1)/2>0$.
Lemma~\ref{outv4:rankone} gives a bounded inverse for
one minus this limit. Choose $\delta_\nu>0$ so that the
inner inverse is uniformly bounded for
$0<|\Omega|\le\delta_\nu$, $|\arg\Omega|\le3\pi/4$.
Theorem~\ref{innerfinitev4:theorem} then gives a Neumann
perturbation with uniformly bounded inverse.
The boundary values coincide, so there is no uncovered scale.
The constant may depend on the fixed $\nu<1$.
\end{proof}

\begin{corollary}[Fixed inner contours and the exterior bound]
\label{innerfinitev4:contours}
On every fixed compact subset of
$\{\Omega\ne0:|\arg\Omega|<3\pi/4\}$
lying within the admissible strip after rescaling and on
which $I-S_{\rm in}(\Omega)$ is invertible, its uniformly
bounded inverse transfers to $I-\check S_{P^2\Omega}$
for sufficiently large profiles.
Moreover there is a fixed $C_{\rm ext}$ such that
\[
 \|(I-\check S_z)^{-1}\|\le2
 \quad\text{for}\quad
 \operatorname{Re}z\ge-c_{\rm strip}a,\qquad
 |z|\ge C_{\rm ext}P^2 .
\]
\end{corollary}

\begin{proof}
The first assertion follows by compactness, continuity of
the limiting inverse, and \eqref{innerfinitev4:error}.
For the second, the global actual kernel estimate and
the bounded total reaction mass give directly
\[
 \|\check S_z\|\le\|\check S_z\|_{\rm HS}
       \le C\left(\frac P{\sqrt{|z|}}
                       +\frac{P^3}{|z|^{3/2}}\right).
\]
Choose $C_{\rm ext}$ so that this is at most $1/2$.

\end{proof}

\section{The actual fast eigenvalue and its spectral projection}
\label{fasttransferv4:section}

Let $X=L^2((0,\infty),e^{-ax^2/2}\,dx)$, and use the
common maximal realization on $X^2$ of
\[
 \mathcal L=
 \begin{pmatrix}\mathcal A_\nu+\mu-E&-Ef\\
                 \nu^{-1}E&\mathcal A_1+\nu^{-1}Ef\end{pmatrix},
 \qquad
 \mathcal A_d=d\partial_x^2-ax\partial_x .
\]
The boundary conditions are Neumann at zero. Fix
$0<c_{\rm strip}\le1/32$ and a diffusivity with
$1<L=\nu^{-1}<1+\varepsilon_*$, where
$\varepsilon_*$ is from Theorem~\ref{innercountv4:theorem}.
Write $\Omega_1=\Omega_1(L)>0$ for its unique inner
unstable eigenvalue. All constants below may depend on
this fixed $L$.

\begin{lemma}[A high-scale reconstruction estimate]
\label{fasttransferv4:ordinary}
Suppose $\operatorname{Re}z\ge-c_{\rm strip}a$ and
$R=|z|\ge Ma$, with $M$ sufficiently large, and that
$I-S_z$ is invertible. Put $M_z=\|(I-S_z)^{-1}\|$.
Then
\begin{equation}\label{fasttransferv4:ordinary-bound}
 \|(z-\mathcal L)^{-1}\|_{X^2\to X^2}
       \le \frac C R+\frac{CP^2}{R^2}M_z .
\end{equation}
In particular a uniform Birman--Schwinger inverse for
$R\ge P^2a^{-12}$ gives a bound $Ca^{24}/P^2$.
For $R\asymp P^2$ the bound is $CP^{-2}$.
\end{lemma}

\begin{proof}
The scalar inverses $\Phi_z$ and $\Gamma_z$ exist by
Lemma~\ref{greenV4:scalar}, with norms at most $C/R$.
The frame multiplier in Lemma~\ref{framev4:lemma} is
bounded, and the exact identity
\[
 \mathcal K_z:=\Gamma_z(I-E\Phi_z)=B_z\Phi_z
\]
therefore gives $\|\mathcal K_z\|\le C/R$.
Also $\Gamma_zE\Phi_z=\Gamma_z-\mathcal K_z$.
The established profile coefficient bound gives
$r=\nu^{-1}Ef\le CP^2$, hence
$\|\sqrt r\|_{X\to X}\le CP$.
In the reconstruction of Corollary~\ref{lowv4:coupled-spectrum},
the free terms are bounded by $CR^{-1}\|(g_u,g_v)\|$ and
$\|h\|\le CPR^{-1}M_z\|(g_u,g_v)\|$.
Hence the corrections are bounded by $CP^2R^{-2}M_z\|(g_u,g_v)\|$,
which gives \eqref{fasttransferv4:ordinary-bound}.
\end{proof}

\begin{theorem}[Exact high-scale count and a uniformly bounded fast projection]
\label{fasttransferv4:theorem}
Fix $A_0\ge2$. For all sufficiently large profile parameters,
the spectrum of $\mathcal L$ in
\begin{equation}\label{fasttransferv4:region}
 \{\operatorname{Re}z\ge-c_{\rm strip}a,\quad |z|\ge A_0a^2\}
\end{equation}
consists of exactly one eigenvalue $\lambda_{\rm f}$.
It is real, positive, and algebraically simple, and
\begin{equation}\label{fasttransferv4:location}
 \left|\frac{\lambda_{\rm f}}{P^2}-\Omega_1\right|
       \le\frac{N(a)}P .
\end{equation}
There is a fixed $\rho>0$, depending on $L$, such that
$\rho<\Omega_1/4$ and the circle
\[
 \mathcal C_{\rm f}
       =\{z:|z/P^2-\Omega_1|=\rho\}
\]
contains only this eigenvalue in its interior and satisfies
\begin{equation}\label{fasttransferv4:contour}
 \sup_{\mathcal C_{\rm f}}\|(z-\mathcal L)^{-1}\|
           \le CP^{-2},\qquad
 \|\Pi_{\rm f}\|\le C,\qquad \operatorname{rank}\Pi_{\rm f}=1,
\end{equation}
where $\Pi_{\rm f}$ is its Riesz projection.
On the part of \eqref{fasttransferv4:region} outside the disk
$|z/P^2-\Omega_1|<\rho$, the ordinary inverse is bounded by
a fixed polynomial in $a$. More precisely, for
$|z|\ge P^2a^{-12}$ on that set it is at most
$Ca^{24}/P^2$; for the remaining part the estimate of
Theorem~\ref{interresv4:theorem} applies.
\end{theorem}

\begin{proof}
\emph{1. A fixed limiting contour and its thin negative collar.}
The limiting theorem gives exactly one eigenvalue in the
closed right half-plane, namely the simple $\Omega_1$.
By the scalar elimination and compactness argument in the proof of
Theorem~\ref{innercountv4:theorem}, $I-S_{\rm in}(\Omega)$ is therefore
invertible for $\operatorname{Re}\Omega\ge0$ and $\Omega\notin\{0,\Omega_1\}$.
Choose $\rho<\Omega_1/4$ small enough that
the closed disk
\[
 D=\{\Omega:|\Omega-\Omega_1|\le\rho\}
\]
lies in the positive half-plane and contains no other
limiting characteristic value. Choose
$0<\delta<\min\{\delta_\nu/2,(\Omega_1-\rho)/2\}$,
where $\delta_\nu$ is from
Corollary~\ref{innerfinitev4:intermediate}.
Let $C_{\rm ext}$ be increased, if necessary, so that
$C_{\rm ext}>2(\Omega_1+\rho+1)$ and the exterior inverse
in Corollary~\ref{innerfinitev4:contours} holds.

On the compact set
\[
 K_0=\{\operatorname{Re}\Omega\ge0,\ 
              \delta/2\le|\Omega|\le2C_{\rm ext},\
              |\Omega-\Omega_1|\ge\rho\},
\]
the limiting inverse is uniformly bounded.
It extends continuously to an open neighborhood of $K_0$:
the scalar resolvents and the sandwiched bracket are
holomorphic away from the negative real axis, and
invertibility is open in operator norm.
A finite compact cover therefore provides an
$\epsilon>0$ such that the inverse is uniformly bounded on
\[
 K_\epsilon=\{\operatorname{Re}\Omega\ge-\epsilon,\
              \delta\le|\Omega|\le C_{\rm ext},\
              |\Omega-\Omega_1|\ge\rho\}.
\]
One may reduce $\epsilon$ so that this set avoids the
negative real axis and lies in $|\arg\Omega|<3\pi/4$.
To justify the cover assertion directly, any sequence
in such sets with $\epsilon\downarrow0$ has a subsequence
converging in $K_0$; a neighborhood of that limit already
has a bounded inverse. This rules out every possible
failure of a sufficiently small collar.

For actual frequencies in \eqref{fasttransferv4:region},
$\operatorname{Re}\Omega\ge-c_{\rm strip}a/P^2$.
For large profiles this is larger than $-\epsilon$.
Theorem~\ref{innerfinitev4:theorem} and a Neumann
perturbation now give a uniformly bounded actual
Birman--Schwinger inverse whenever
\[
 \delta P^2\le|z|\le C_{\rm ext}P^2,\qquad
 |z/P^2-\Omega_1|\ge\rho .
\]
Corollary~\ref{innerfinitev4:intermediate} covers
$A_0a^2\le|z|\le\delta P^2$.
The exterior bound covers $|z|\ge C_{\rm ext}P^2$,
including arbitrarily large real and imaginary parts.
These three ranges overlap. Thus all of
\eqref{fasttransferv4:region} outside the disk is in the
coupled resolvent set by Lemma~\ref{fasttransferv4:ordinary}.

\emph{2. A scalar analytic count inside the fixed positive disk.}
At $\Omega_1$ the compact inner operator has a simple
eigenvalue one, by the analytic branch in
Theorem~\ref{innercountv4:theorem}. Let $p$ be its
rank-one Riesz projection and $q_0=I-p$. These bounded
projections need not be orthogonal.
For $F(\Omega)=I-S_{\rm in}(\Omega)$, the block
$q_0F(\Omega)q_0$ on $\operatorname{ran}q_0$ is
invertible near $\Omega_1$.
Reduce $\rho$ first, if needed, so that this is true on
a neighborhood of the closed disk $D$; Step 1 is then
applied with this final radius.

For each frozen profile define
$F_\beta(\Omega)=I-\check S_{P^2\Omega}$ on the same
space $L^2(\mathbb R)$.
It is holomorphic on a neighborhood of $D$.
Indeed the normalized scalar operators have a common
domain for this frozen profile and bounded holomorphic
inverses there; multiplication by the fixed reaction
weights preserves this holomorphy.
The global kernel bounds make the sandwiched operators
compact. Their norm convergence is uniform on a slightly
larger positive disk by
Theorem~\ref{innerfinitev4:theorem}.

Consequently $q_0F_\beta q_0$ is also invertible there
for sufficiently large profiles. Gaussian block elimination
reduces $F_\beta$ by holomorphic invertible left and right
factors to its invertible complementary block and the
one-dimensional Schur complement
\[
 d_\beta(\Omega)p
 =pF_\beta p-pF_\beta q_0
       (q_0F_\beta q_0)^{-1}q_0F_\beta p .
\]
Define $d(\Omega)$ by the same formula with $F$.
The inverse identity and the uniform complementary
bounds give, on the larger disk,
\begin{equation}\label{fasttransferv4:schur-error}
 |d_\beta-d|\le N(a)/P .
\end{equation}
The scalar $d$ has exactly one simple zero at $\Omega_1$.
This follows from the nonzero derivative of the simple
characteristic branch proved in the limiting theorem;
holomorphic block elimination multiplies its scalar
factor by a nonvanishing analytic factor.
Take $\rho$ smaller once more if required so that this
is its only zero in $D$.
Rouch\'e's theorem on $\partial D$, applied to
\eqref{fasttransferv4:schur-error}, gives exactly one
zero $\Omega_\beta$ of $d_\beta$ in $D$, counted with
multiplicity. It is therefore simple.
Since $|d(\Omega)|\ge c|\Omega-\Omega_1|$ on a
sufficiently small closed disk, its equation also gives
\[
 |\Omega_\beta-\Omega_1|\le N(a)/P .
\]

\emph{3. Algebraic multiplicity.}
The simple zero of $d_\beta$ gives a simple pole of $(I-S_z)^{-1}$
with rank-one residue. The scalar resolvents are holomorphic on $P^2D$,
so the reconstruction in Corollary~\ref{lowv4:coupled-spectrum}
gives a nonzero eigenvector and a coupled resolvent with at most a
simple pole of rank one. Its Riesz projection thus has rank one.

The coefficients of the actual operator are real.
Complex conjugation preserves the disk $P^2D$ and
pairs its eigenvalues. Its unique eigenvalue is
therefore real; positivity follows from
$\rho<\Omega_1/4$.
Putting $\lambda_{\rm f}=P^2\Omega_\beta$ proves
\eqref{fasttransferv4:location}.

\emph{4. Ordinary norms and the projection.}
Step 1 gives a uniformly bounded Birman--Schwinger
inverse outside the disk throughout the high-scale
region. For $R\ge P^2a^{-12}$,
\eqref{fasttransferv4:ordinary-bound} is at most
$Ca^{24}/P^2$. For the remaining range, use the
independently proved localized-column estimate
in Theorem~\ref{interresv4:theorem}, which bounds the
ordinary inverse by a polynomial in $a$.
On the circle $\mathcal C_{\rm f}$, $R\asymp P^2$;
the ordinary norm is therefore at most $CP^{-2}$.
Its length is $2\pi\rho P^2$, and integration gives
\[
 \|\Pi_{\rm f}\|
 \le \frac1{2\pi}
       \operatorname{length}(\mathcal C_{\rm f})
       \sup_{\mathcal C_{\rm f}}\|(z-\mathcal L)^{-1}\|
 \le C.
\]
Its rank was proved in Step 3. This completes all claims.
\end{proof}

\section{The complete near-axis frozen spectrum and an ordinary kernel}
\label{frozenallv4:section}

Throughout this section $\mathcal X=X^2$, where
$X=L^2((0,\infty),e^{-ax^2/2}dx)$, and the diffusivity is
fixed with $1<\nu^{-1}<1+\varepsilon_*$ as in
Theorem~\ref{innercountv4:theorem}. All conclusions concern
the constructed reference profiles for sufficiently large
parameters. A polynomial $N(a)$ may depend on this fixed
diffusivity, but contains no positive power of $P$.

\begin{theorem}[Five eigenvalues in a fixed negative strip]
\label{frozenallv4:five}
The spectrum of $\mathcal L$ in
$\operatorname{Re}z\ge-a/32$ consists of exactly five
distinct real algebraically simple eigenvalues. They satisfy
\begin{align*}
 \lambda_s&=-\frac{a^4}{(1-\nu)P}(1+o(1)),
 & \lambda_{\rm amp}&=\nu^{-1}\mu(1+o(1)),\\
 \lambda_1/a&\longrightarrow1,
 &\lambda_2/a&\longrightarrow2,\\
 \lambda_{\rm f}/P^2&=\Omega_1(\nu^{-1})+O(N(a)/P),
 &\Omega_1(\nu^{-1})&>0.
\end{align*}
Their Riesz projections obey
\[
 \|\Pi_s\|+\|\Pi_{\rm amp}\|+
       \|\Pi_1\|+\|\Pi_2\|\le N(a),
 \qquad \|\Pi_{\rm f}\|\le C.
\]
The weak eigenvalue is negative and the other four are positive.
\end{theorem}

\begin{proof}
Choose a small fixed $\rho\le1/32$.
The central-disc count, Theorem~\ref{pocketv4:two},
and Theorem~\ref{ampv4:theorem} give the two stated
central eigenvalues, including their reality, simplicity,
separation and finer scales. The positive amplitude asymptotic
is Corollary~\ref{ampoverlapv4:positive}, proved below without
using the complete spectrum theorem. The projection estimates are
those of Proposition~\ref{centralprojv4:resolvent}.
The fixed low annulus gives the two frame eigenvalues
by Corollary~\ref{lowv4:coupled-spectrum}, and their
projection norms follow from
Theorem~\ref{fixedlowv4:resolvent}.

Here is explicit coverage between these regions.
Take the fixed outer radius $B$ of the low annulus
larger than twice the constant $M$ required in
Theorem~\ref{interresv4:theorem}. That theorem gives
invertibility throughout $Ma\le|z|\le P^2/a^{12}$
in the same negative strip. Theorem~\ref{fasttransferv4:theorem}
gives exactly the one positive fast eigenvalue throughout
$|z|\ge A_0a^2$ in this strip, and its projection bound.
For large $a$, $A_0a^2<P^2/a^{12}$, so these ranges
overlap. They cover the entire half-plane
$\operatorname{Re}z\ge-a/32$.
\end{proof}

Put $\Pi=\Pi_s+\Pi_{\rm amp}$ and $Q=I-\Pi$.
The reduced resolvent
\[
 R_Q(z)=(z-\mathcal L|_{Q\mathcal X})^{-1}Q
\]
is defined across the two removed eigenvalues by
holomorphic continuation.

We will use the following contour identity. Write
$\mathcal R(w)=(w-\mathcal L)^{-1}$ and let $\Pi_\Gamma$ be the Riesz
projection for a positively oriented circle $\Gamma$ in the resolvent set.
For a fixed input $g$ and a linear map $\mathcal O$ bounded in the graph norm,
\begin{equation}\label{frozen:circle}
 \frac1{2\pi i}\int_\Gamma\frac{\mathcal O\mathcal R(w)g}{w-z}\,dw
 =\begin{cases}
 \mathcal O\mathcal R(z)(I-\Pi_\Gamma)g,& z\text{ inside }\Gamma,\\
 -\mathcal O\mathcal R(z)\Pi_\Gamma g,& z\text{ outside }\Gamma.
 \end{cases}
\end{equation}
Indeed, integrate the resolvent identity
$\mathcal R(w)/(w-z)=\mathcal R(z)/(w-z)-\mathcal R(w)\mathcal R(z)$
and continue the two restrictions holomorphically. For a circle of
radius $r$ the bound on the integral is
$r\,\sup_\Gamma\|\mathcal O\mathcal R(w)g\|/\operatorname{dist}(z,\Gamma)$.
The corresponding bound for $\mathcal O\Pi_\Gamma g$ is $r\sup_\Gamma\|\mathcal O\mathcal R(w)g\|$.
For each fixed profile the graph norm controls local point values by
Sobolev embedding and the weighted fuel norm since $E$ is bounded.

\begin{proposition}[An ordinary reduced strip bound]
\label{frozenallv4:strip}
On an open neighborhood of $|\operatorname{Re}z|\le a/128$,
$R_Q$ is holomorphic. For $\sigma\in[-a/128,a/128]$,
\begin{equation}\label{frozenallv4:decay}
 \|R_Q(\sigma+i\omega)\|_{\mathcal X\to\mathcal X}
       \le N(a)(a+|\omega|)^{-3/4}.
\end{equation}
It tends to zero uniformly across this strip as
$|\omega|\to\infty$. Its first two spectral derivatives
satisfy, for $j=0,1,2$,
\begin{equation}\label{frozenallv4:derivatives}
 \|\partial_\omega^jR_Q(\sigma+i\omega)\|
       \le j!N(a)^{j+1}(a+|\omega|)^{-3(j+1)/4}.
\end{equation}
Increasing $N$ once makes all three estimates simultaneous.
\end{proposition}

\begin{proof}
The preceding spectral theorem leaves no spectrum of the
restriction to $Q\mathcal X$ in the slightly larger strip
$|\operatorname{Re}z|\le a/64$ for large profiles.
For $|z|\le a/64$, apply \eqref{frozen:circle} on $|w|=a/32$
with $\mathcal O=I$. The fixed-low bound gives $\|R_Q(z)\|\le N(a)$.
For the remaining fixed low range in the narrow strip,
the fixed-low resolvent bound away from the two positive
frame discs, followed by $\|Q\|\le N(a)$, gives the
same conclusion. The power $(a+|\omega|)^{-3/4}$ in
this bounded multiple of $a$ can be inserted by increasing
the polynomial prefactor.

For $Ma\le R=|z|\le P^2/a^{12}$,
Theorem~\ref{interresv4:theorem} gives
\[
 \|(z-\mathcal L)^{-1}\|
 \le C/R+C\sqrt a(1+a^2/R)^2R^{-3/4}
 \le N(a)R^{-3/4}.
\]
For $R\ge P^2/a^{12}$, the strip does not meet the
fixed positive fast disc for sufficiently large profiles.
The high-scale reconstruction estimate therefore gives
$C/R+CP^2/R^2$, with a uniform Birman--Schwinger inverse.
In this range
\[
 P^2R^{-5/4}\le a^{15}/\sqrt P\le1
\]
for large $a$, so this bound is at most $CR^{-3/4}$.
The exterior estimate also gives decay to zero uniformly
in the real part. Multiplication by $Q$ proves
\eqref{frozenallv4:decay} in all ranges.

On its invariant range the reduced resolvent obeys the
usual identity $R_Q'(z)=-R_Q(z)^2$; on the removed range
both sides vanish. Hence
$\partial_z^jR_Q(z)=(-1)^j j!R_Q(z)^{j+1}$.
Taking norms proves \eqref{frozenallv4:derivatives}.
\end{proof}

\begin{corollary}[An ordinary two-sided kernel with polynomial norm]
\label{frozenallv4:kernel}
Let $b=1/128$ and $0<c<b$. The inverse Fourier transform
$K_Q=\mathcal F^{-1}[R_Q(i\,\cdot)]$, initially defined
as a tempered distribution with values in
$\mathcal B(\mathcal X)$, is represented by a Bochner
integrable function. For every fixed nonnegative integer $q$,
\begin{align}
 \int_{\mathbb R}|t|^q e^{ca|t|}\|K_Q(t)\|\,dt
       &\le N_q(a)a^{-q},\label{frozenallv4:kernel-L1}\\
 |t|e^{ba|t|}\|K_Q(t)\|&\le N(a),\qquad t\ne0.
                                      \label{frozenallv4:kernel-point}
\end{align}

\end{corollary}

\begin{proof}
On either line $\operatorname{Re}z=\pm ba$,
\eqref{frozenallv4:derivatives} supplies the band estimate of
Section~\ref{v3:dyadic-section} with
$B_j=N(a)R_j^{-3/4}$, $\theta=3/4$, and $n=2$.
By \eqref{v3:scaled-band}, the $L^1$ norm and
$\sup_t|t|\,\|G_j(t)\|$ of each inverse band are at most
$N(a)R_j^{-1/2}$. Their sum is polynomial in $a$.
The strip identity \eqref{v3:shift-identity} gives
\eqref{frozenallv4:kernel-point} and the zeroth moment with weight
$e^{ba|t|}$. Since $|t|^qe^{-(b-c)a|t|}\le C_q a^{-q}$,
\eqref{frozenallv4:kernel-L1} follows.
\end{proof}

\proofdivision{Adjoint estimates and evolution kernels}\label{div:kernels}
\section{Sharp dual estimates for burning sources}\label{directv4:sec:Bstatement}

\subsection{Setting}

Fix $L>1$ and put $\nu=L^{-1}$, $\kappa=1$. Write
\begin{gather*}
 m=e^{-a\xi^2/2},\qquad m_\nu=e^{-aL\xi^2/2},\qquad
 h=\frac m{m_\nu}=e^{a(L-1)\xi^2/2},\\
 X=L^2\bigl((0,\infty),m\,d\xi\bigr)^2 .
\end{gather*}
Let $\mathcal L=\mathcal L_\beta$ be the frozen operator, 
\[
 (u,v)\mapsto(\mathcal A_\nu u+\mu u-E(u+fv),\ \mathcal A_1v+LE(u+fv))
\]
 with
$\mathcal A_d=d\partial_\xi^2-a\xi\partial_\xi$, $E=e^{w_0}$ and $f$ the reference fuel. A row $\psi\in X^*$ is
represented by its density $(\psi_u,\psi_v)\in X$, $\psi(U)=\int_0^\infty(\psi_uu+\psi_vv)\,m\,d\xi$, and $\|\psi\|:=\|\psi\|_X$.

For the burning column $C_rg=(-1,L)\sqrt E\,g$,
\begin{equation}\label{directv4:eq:Crstar}
 C_r^*\psi=\sqrt E\,\varsigma,\qquad \varsigma:=-\psi_u+L\psi_v,\qquad \|C_r^*\psi\|_{L^2(m)}^2=\int_0^\infty E|\varsigma|^2m\,d\xi .
\end{equation}
We reserve $\varsigma$ for this scalar combination, separately from the
pinning row $\sigma=\ell\Pi$ used in the main argument.

The scales are as follows. $P$ is defined by $e^{w_f}=\nu P^2/2$, $w_f=\max w_0$; $\eta:=c_0+P(\xi-1)$, with $c_0$ the constant in
$\vartheta=c_0-\eta+o(1)$ at $-\infty$ (using the true scale $P$, with $P/P_b=1+O(\mathcal N(a)/P_b)$). We write
\[
 q_\beta(\eta):=E/(\nu P^2)\le\tfrac12,\qquad f_\beta(\eta):=f(\xi),\qquad q:=\tfrac12e^{-\vartheta},\qquad V:=q\vartheta .
\]
Fix $M>0$ and put $Z:=M\log P$, $I:=[-Z,Z]$ (in $\eta$), and $\xi_\pm:=\xi(\pm Z)$.

Generic constants $C$ depend only on $L$, $M$ and the constants in the hypotheses below. $\mathcal N(a)$ is a fixed positive polynomial in $a$,
which may change from line to line. ``$\beta\ge\beta_0$'' includes $a\ge a_0(L)$ and $P\ge P_0$.

\subsection{Profile and spectral hypotheses}

\begin{assumption}[Profile bounds for the direct argument]\label{directv4:hyp:H}
The functions $E$ and $f$ are positive and $C^2$ on $[0,\infty)$,
$0<E\le\nu P^2/2$, and the normalized reference fuel $U_0:=Lf/\beta$
satisfies the exact equations
\begin{equation}\label{directv4:fuel-hypothesis}
 \nu f''-a\xi f'+(\mu-E)f=0,\qquad
 U_0(0)=1,\quad U_0'(0)=0.
\end{equation}
For $\beta\ge\beta_0$, the following bounds hold:
\begin{enumerate}\renewcommand{\labelenumi}{\textup{(H\arabic{enumi})}}
\item \emph{Scales.} $e^{a/3}\le P\le e^{a}$; $\mathcal N(a)^{-1}P^{-L}\le\mu\le \mathcal N(a)P^{-L}$; $\mathcal N(a)^{-1}\le Pm(1)\le \mathcal N(a)$; $f>0$, and
$f\le f(0)=\beta/L\le P$ on $[0,\xi_-]$.
\item \emph{Inner convergence on the strip.} For $\eta\in I$,

\[
 |q_\beta(\eta)-q(\eta)|+|f_\beta(\eta)-\vartheta(\eta)|\le \mathcal N(a)P^{-1}(1+|\eta|)^{k_2}
,
\] with a fixed $k_2$.
\item \emph{Hot side.} There are fixed $\eta_h\in(0,Z)$, $c_h\in(0,1)$ and $c_f,C_f>0$ such that:
 \begin{enumerate}\renewcommand{\labelenumii}{(\roman{enumii})}
 \item $q_\beta(1-f_\beta)\ge c_h$ for $\eta\in[\eta_h,\eta(2)]$;
 \item $c_hP^2(1+\xi)^{-2}\le E\le C_fP^2(1+\xi)^{-2}$ for $\xi\ge2$;
 \item $f\le C_fe^{-c_f(\eta-\eta_h)}$ for $\eta\in[\eta_h,\eta(2)]$, and $Ef\le e^{-c_fP}(1+\xi)^{-1}$ for $\xi\ge2$.
 \end{enumerate}
\item \emph{Cold side.} $E\le C_fP^2e^{-Z}$ for $0\le\xi\le\xi_-$.
\end{enumerate}
\end{assumption}

Corollary~\ref{directv4:actual} verifies these hypotheses for the
constructed profiles.

\begin{assumption}[Adjoint eigen-data]\label{directv4:hyp:E}
The nonzero real row $\psi\in X^*$ has an $X$ density and satisfies
\[
 \psi(\mathcal L U)=\lambda\psi(U)\quad(U\in D(\mathcal L)),
 \qquad \lambda\in\mathbb R,\quad |\lambda|\le a/16.
\]
\end{assumption}

The one-dimensional adjoint equation gives a $C^2$ density with the
Neumann conditions derived below. Under the far-field bounds in
Hypotheses~\ref{directv4:hyp:H}, Lemma~\ref{directv4:tail-growth} gives
\begin{equation}\label{directv4:qualitative-growth}
 |\psi(\xi)|+|\psi'(\xi)|\le C_\psi(1+\xi),
 \qquad \xi\ge0.
\end{equation}
This qualitative bound makes the hot-side supremum finite, removes
the Gaussian fluxes at infinity, and permits comparison on the
unbounded interval. None of the quantitative estimates below depends
on $C_\psi$.

\subsection{Statement}

\begin{theorem}\label{directv4:thm:B}
Suppose that Hypotheses~\ref{directv4:hyp:H} and~\ref{directv4:hyp:E} hold, with
$M\ge M_0:=\max\{5,\,2L+2,\,1/c_f\}$. Put
$S_v:=\sup_{\xi\ge\xi_-}(1+\xi)^{-1}|\psi_v(\xi)|$. For $\beta\ge\beta_0$, depending on $L$, $M$ and the constants in (H), the following
hold.
\begin{enumerate}\renewcommand{\labelenumi}{\textup{(\alph{enumi})}}
\item 
\[
 \displaystyle \|C_r^*\psi\|_{L^2(m)}\le \mathcal N(a)\Bigl[\,|\lambda|\,\|\psi\|+P^{-3/2}S_v+P^{1-M/2}\|\psi\|\,\Bigr]
.
\]
\item $S_v\le \mathcal N(a)\bigl(P^{1/2}+|\lambda|\bigr)\|\psi\|$. Consequently 
\[
 \|C_r^*\psi\|_{L^2(m)}\le \mathcal N(a)\bigl(|\lambda|+P^{-1}\bigr)\|\psi\|
.
\]
\item Let $\mathcal N_0$ be a fixed polynomial. If, in addition, $|\lambda-\mu|\le \mathcal N_0(a)\mu$, then $S_v\le \mathcal N(a)\mu P\|\psi\|$ and
$\|C_r^*\psi\|_{L^2(m)}\le \mathcal N(a)\mu\|\psi\|$. Here $\mathcal N$ and $\beta_0$ depend also on $\mathcal N_0$.
\end{enumerate}
\end{theorem}

\begin{corollary}[The two small burning rows]\label{directv4:cor:239}
Suppose that Hypotheses~\ref{directv4:hyp:H} hold with $M\ge M_0$, and assume
the following spectral bounds.
\begin{itemize}
\item The two small eigenvalues are real and simple, with $|\lambda_s|\le \mathcal N(a)/P$ and $|\lambda_\mu|\le \mathcal N(a)\mu$.
\item Their left eigenvectors $\psi_s$, $\psi_\mu$ satisfy Hypotheses~\ref{directv4:hyp:E}.
\item The rows are fixed by $\psi_i(\phi_j)=\delta_{ij}$ for the chosen
right columns, and in that normalization
$\|\psi_s\|_X+\|\psi_\mu\|_X\le \mathcal N(a)$.
\end{itemize}
Then $\|C_r^*\psi_s\|_{L^2(m)}\le \mathcal N(a)/P$ and $\|C_r^*\psi_\mu\|_{L^2(m)}\le \mathcal N(a)\mu$.
\end{corollary}

For the constructed family, Proposition~\ref{centralprojv4:resolvent}
and Theorem~\ref{ampv4:theorem} supply the row norms. The identity
$\int mEf\varsigma=\lambda\int m\psi_v$ determines the coefficient
of $\vartheta'$ on the strip. For the amplitude row a Volterra
comparison on the cold side gives the additional gain on the hot side.

\subsection{Exact identities}\label{directv4:sec:exact}

\begin{lemma}[The adjoint system]\label{directv4:lem:adj}
Under Hypotheses~\ref{directv4:hyp:E}, $\psi_u'(0)=\psi_v'(0)=0$ and, on $(0,\infty)$,
\begin{align}
 &\psi_u''+(L-2)a\xi\,\psi_u'-V_1\psi_u+LE\varsigma=0,\label{directv4:eq:A1}\\
 &\psi_v''-a\xi\,\psi_v'-\lambda\psi_v+Ef\varsigma=0.\label{directv4:eq:A2}
\end{align}
where $V_1=a(L-1)(a\xi^2-1)+L(\lambda-\mu)$.
\end{lemma}

\begin{proof}
Testing first against smooth columns supported inside $(0,\infty)$
gives the adjoint equations in distributions. On each compact
interval the coefficients are $C^2$ and $m$ is positive; the
one-dimensional ODE regularity theorem therefore gives a classical
$C^2$ representative, which extends to the regular endpoint $0$.
For smooth compactly supported $U=(u,v)$ on $[0,\infty)$ with $u'(0)=v'(0)=0$,
\[
 \psi(\mathcal L U)=\int\bigl[\psi_u\mathcal A_\nu u+\psi_v\mathcal A_1v\bigr]m+\int\mu\psi_uu\,m+\int E(u+fv)\varsigma\,m .
\]
Since $m_\nu\mathcal A_\nu u=\nu(m_\nu u')'$ and $hm_\nu=m$,
\[
 \int\psi_u\mathcal A_\nu u\,m=\nu\int h\psi_u(m_\nu u')'=\int u\,\nu(m_\nu(h\psi_u)')'+\nu\,m_\nu(h\psi_u)'(0)\,u(0),
\]
and similarly $\int\psi_v\mathcal A_1v\,m=\int v(m\psi_v')'+\psi_v'(0)v(0)$. The relation $\psi(\mathcal L U)=\lambda\psi(U)$ for all such $U$
gives $\psi_v'(0)=0$ and $(h\psi_u)'(0)=\psi_u'(0)=0$. It also gives, in $\mathcal D'(0,\infty)$,
\[
 \nu(m_\nu(h\psi_u)')'+m(\mu-\lambda)\psi_u+mE\varsigma=0,\qquad (m\psi_v')'-\lambda m\psi_v+mEf\varsigma=0 .
\]
These are the equations \eqref{directv4:eq:A1}--\eqref{directv4:eq:A2}. For the first, use 
\[
 h^{-1}\mathcal A_\nu(hg)=\nu g''+\frac{(L-2)a\xi}Lg'+\frac{a(L-1)(1-a\xi^2)}Lg
\]

and multiply by $L$.
\end{proof}

\subsubsection{Growth of adjoint eigenfunctions at infinity}
\label{directv4:tail-section}

The qualitative growth condition needed for the direct adjoint argument
follows from Gaussian square integrability.  The proof below uses
comparison only on finite intervals.  Its constants need not be uniform
in the profile parameters.

\begin{lemma}[Qualitative adjoint tail bounds]\label{directv4:tail-growth}
Fix $a>0$, $L>1$, and $\mu\in\mathbb R$.  Suppose that $E$ and $Ef$ are
continuous and nonnegative and that, for $x\ge1$,
\begin{equation}\label{directv4:tail-coefficients}
 E(x)\le C_E(1+x)^{-2},\qquad
 (Ef)(x)\le C_F(1+x)^{-1}.
\end{equation}
Let $\lambda\in\mathbb R$, $|\lambda|\le a/16$, and let the real-valued pair
$(u,v)\in C^2([0,\infty))^2\cap L^2(m)^2$, where
$m(x)=e^{-ax^2/2}$, solve
\begin{align}
 u''+(L-2)axu'-A(x)u+L^2Ev&=0,
 \label{directv4:tail-fuel}\\
 v''-axv'-(\lambda-LEf)v-(Ef)u&=0.
 \label{directv4:tail-temperature}
\end{align}
Here $A(x)=a(L-1)(ax^2-1)+L(\lambda-\mu)+LE$.
There are $R\ge1$ and $C<\infty$ such that, for $x\ge R$,
\begin{equation}\label{directv4:tail-conclusion}
 |u(x)|\le Cx^{-3/2},\qquad |v(x)|\le Cx^{1/2},\qquad
 |u'(x)|+|v'(x)|\le Cx^{-1/2}.
\end{equation}
In particular, $|u|+|v|+|u'|+|v'|\le C(1+x)$ on the whole
half-line.  If $m_\nu=e^{-aLx^2/2}$ and $h=m/m_\nu$, then
\begin{equation}\label{directv4:tail-flux-limits}
 \lim_{x\to\infty}m(x)v'(x)=0,
 \qquad
 \lim_{x\to\infty}m_\nu(x)(h(x)u(x))'=0.
\end{equation}
\end{lemma}

\begin{proof}
The actual system has off-diagonal coefficients of opposite signs.
For comparison, use the cooperative majorant
\begin{align*}
 (\mathcal M Z)_1&=Z_1''+(L-2)axZ_1'-AZ_1+L^2EZ_2,\\
 (\mathcal M Z)_2&=Z_2''-axZ_2'-(\lambda-LEf)Z_2+(Ef)Z_1.
\end{align*}
Its off-diagonal coefficients $L^2E$ and $Ef$ are nonnegative.
At any point where the $i$th component of $(u,v)$ is nonzero,
the corresponding signed scalar equation implies
\begin{equation}\label{directv4:tail-majorant}
 (\mathcal M(|u|,|v|))_i\ge0.
\end{equation}
Indeed, the absolute value of a component is smooth near such a
point, and each signed coupling is bounded above in absolute value
by the corresponding coupling in $\mathcal M$.

\emph{A preliminary bound from $L^2(m)$.}
For $x\ge2$ set $Y(t)=(u,v)(x+t/x)$.  After division of the
equations by $x^2$, the coefficients in this local system are
uniformly bounded in $x$; here \eqref{directv4:tail-coefficients}
is more than sufficient.  Also
$m(x+t/x)/m(x)$ is bounded above and below independently of $x$
for $|t|\le1$.  Consequently
\[
 \int_{-1}^{1}|Y(t)|^2\,dt
 =x\int_{x-1/x}^{x+1/x}|(u,v)(s)|^2\,ds
 \le Cx e^{ax^2/2}\|(u,v)\|_{L^2(m)^2}^2.
\]
By \eqref{directv4:tail-local-estimate}, with the bounded zeroth-order
terms estimated in $L^1(-1,1)$ by $C\|Y\|_2$,
\begin{equation}\label{directv4:tail-preliminary}
 |u(x)|+|v(x)|+x^{-1}(|u'(x)|+|v'(x)|)
 \le Cx^{1/2}e^{ax^2/4}\|(u,v)\|_{L^2(m)^2}.
\end{equation}
This estimate is used only to justify the distant endpoint in a
finite-interval comparison.

\emph{Positive comparison functions.}
Put $q=1/2$, $r=q-2=-3/2$, and
\[
 B(x)=(x^r,x^q),\qquad
 G(x)=(e^{\gamma x^2},e^{\gamma x^2}),\qquad \gamma=3a/8.
\]
Both components of $B$ and $G$ are positive.  Direct differentiation
gives
\begin{align*}
 \frac{(\mathcal M B)_1}{x^r}
 &= -a^2(L-1)x^2+r(r-1)x^{-2}+(L-2)ar\\
 &\quad +a(L-1)-L(\lambda-\mu)-LE+L^2Ex^2,\\
 \frac{(\mathcal M B)_2}{x^q}
 &= q(q-1)x^{-2}-aq-\lambda+LEf+(Ef)x^{-2}.
\end{align*}
The first expression tends to $-\infty$, because $Ex^2$ is bounded.
The second is strictly negative for sufficiently large $x$, since
$aq+\lambda\ge7a/16$ and $Ef\to0$.  Thus $\mathcal M B<0$ componentwise on
$[R,\infty)$ after increasing $R$.

The coefficients of $x^2$ in
$e^{-\gamma x^2}(\mathcal M G)_1$ and
$e^{-\gamma x^2}(\mathcal M G)_2$ are respectively
\[
 (2\gamma-a)(2\gamma+(L-1)a)<0,
 \qquad 2\gamma(2\gamma-a)<0.
\]
The remaining terms in both expressions are bounded as $x\to\infty$.
Increasing $R$ once more gives $\mathcal M G<0$ on $[R,\infty)$.

\emph{Comparison on finite intervals.}
Choose $C$ so that $|(u,v)_i(R)|\le CB_i(R)$ for $i=1,2$.
For $\epsilon>0$ put
\[
 w= (|u|,|v|)-CB-\epsilon G.
\]
Its components are
nonpositive at $R$ and, by \eqref{directv4:tail-preliminary} and
$\gamma>a/4$, at every sufficiently large endpoint $T$.
We claim that $w\le0$ throughout $[R,T]$.
If not, let $k>0$ be the largest value of $w_i/B_i$, attained
at an interior point $x_0$ and a component $i$.  The selected
component of $(u,v)$ is nonzero there, since
$|(u,v)_i(x_0)|>CB_i(x_0)+\epsilon G_i(x_0)>0$.
Thus \eqref{directv4:tail-majorant} gives
$(\mathcal M w)_i(x_0)\ge0$, and $w_i$ is smooth near $x_0$.
At that point,
$(w_i/B_i)'=0$, $(w_i/B_i)''\le0$, and the other component
satisfies $w_j(x_0)\le kB_j(x_0)$.  Nonnegativity of the
off-diagonal coefficients therefore gives
\[
 (\mathcal M w)_i(x_0)
 \le k(\mathcal M B)_i(x_0)<0,
\]
which is a contradiction.  This proves the claim.
For any fixed $x\ge R$, choose $T>x$ large enough for this
comparison and then let $\epsilon\downarrow0$.  We obtain
\begin{equation}\label{directv4:tail-values}
 |u(x)|\le Cx^{-3/2},\qquad |v(x)|\le Cx^{1/2}.
\end{equation}

\emph{Derivative bounds and fluxes.}
Apply \eqref{directv4:tail-local-estimate} to $U(t)=u(x+t/x)$.
The rescaled zeroth-order coefficient is bounded, and $U=O(x^{-3/2})$.
The coupling term $-L^2E(x+t/x)v(x+t/x)/x^2$ is $O(x^{-7/2})$
by \eqref{directv4:tail-coefficients} and \eqref{directv4:tail-values}.
Thus $|U'(0)|\le Cx^{-3/2}$ and $|u'(x)|\le Cx^{-1/2}$.

The temperature equation is
\[
 (mv')'=m\bigl((\lambda-LEf)v+(Ef)u\bigr).
\]
Its right side is integrable by \eqref{directv4:tail-values}, so
$mv'$ has a finite limit $\ell$ at infinity.  If $\ell\ne0$,
then $v'$ eventually has a fixed sign and
$|v'(x)|\ge |\ell|e^{ax^2/2}/2$.  Integrating this inequality
contradicts the polynomial bound for $v$ in
\eqref{directv4:tail-values}; for example, the integral over
$[x-1/x,x]$ is bounded below by a positive constant times
$x^{-1}e^{ax^2/2}$.  Thus $\ell=0$, and
\[
 v'(x)=-m(x)^{-1}\int_x^\infty
       m(t)\bigl((\lambda-L(Ef)(t))v(t)+(Ef)(t)u(t)\bigr)\,dt.
\]
The integrand in absolute value is at most $Cm(t)t^{1/2}$ for
$t\ge R$.  Since
\[
 \int_x^\infty m(t)t^{1/2}\,dt
 \le x^{-1/2}\int_x^\infty t m(t)\,dt
 =a^{-1}x^{-1/2}m(x),
\]
we obtain $|v'(x)|\le Cx^{-1/2}$.  This proves
\eqref{directv4:tail-conclusion}.  Finally,
\[
 m_\nu(hu)'=m\bigl(u'+a(L-1)xu\bigr),
\]
whose right side tends to zero by
\eqref{directv4:tail-conclusion}.  The other limit in
\eqref{directv4:tail-flux-limits} was just proved.
\end{proof}

\subsubsection{Global flux identities}

\begin{lemma}[Fluxes and the global identities]\label{directv4:lem:flux}
Put $\Psi:=h\psi_u$. For every $\xi\ge0$,
\begin{align}
 m(\xi)\psi_v'(\xi)&=\int_0^\xi m(\lambda\psi_v-Ef\varsigma)=-\int_\xi^\infty m(\lambda\psi_v-Ef\varsigma),\label{directv4:eq:F1}\\
 \nu m_\nu(\xi)\Psi'(\xi)&=\int_0^\xi m\bigl((\lambda-\mu)\psi_u-E\varsigma\bigr)=-\int_\xi^\infty m\bigl((\lambda-\mu)\psi_u-E\varsigma\bigr),\label{directv4:eq:F2}
\end{align}
and in particular
\begin{equation}\label{directv4:eq:G}
 \textup{(G1)}\ \int_0^\infty mE\varsigma=(\lambda-\mu)\int_0^\infty m\psi_u,\qquad
 \textup{(G2)}\ \int_0^\infty mEf\varsigma=\lambda\int_0^\infty m\psi_v .
\end{equation}
\end{lemma}

\begin{proof}
\eqref{directv4:eq:A2} is $(m\psi_v')'=m(\lambda\psi_v-Ef\varsigma)$. Integrate from $0$, using $\psi_v'(0)=0$. The integrand is integrable,
because $E\le\nu P^2/2$, $Ef$ is continuous and bounded on $[2,\infty)$ by (H3)(iii), and $\psi\in X$; and $m\psi_v'\to0$ at infinity
by \eqref{directv4:qualitative-growth}. This gives the second
form and (G2). The proof of \eqref{directv4:eq:F2} and (G1) is the same, starting from
$\nu(m_\nu\Psi')'=m((\lambda-\mu)\psi_u-E\varsigma)$, with $m_\nu\Psi'=m(\psi_u'+a(L-1)\xi\psi_u)\to0$.
\end{proof}

(G1) and (G2) are the pairings of $\mathcal L^*\psi=\lambda\psi$ with the constant columns $(1,0)$ and $(0,1)$. Indeed
$\mathcal L(0,1)=C_r(\sqrt Ef)$ and $\mathcal L(1,0)=\mu(1,0)+C_r\sqrt E$.

\begin{lemma}[The equation for $\varsigma$]\label{directv4:lem:sigma}
\begin{equation}\label{directv4:eq:sigma}
\begin{gathered}
 \varsigma''+(L-2)a\xi\,\varsigma'-W\varsigma=F_{\varsigma},\\
 W:=V_1+LE(1-f),\qquad
 F_{\varsigma}:=L(L-1)a\xi\,\psi_v'-L(V_1-\lambda)\psi_v .
\end{gathered}
\end{equation}
In the variable $\eta$ (so that $\partial_\xi=P\partial_\eta$), and using $L\nu=1$,
\begin{equation}\label{directv4:eq:sigma-eta}
 \varsigma_{\eta\eta}+\tilde\varepsilon\,\varsigma_\eta-\tilde p\,\varsigma=\tilde F,
\end{equation}
where
\begin{gather*}
 \tilde\varepsilon=\frac{(L-2)a\xi}P,\qquad
 \tilde p=q_\beta(1-f_\beta)+\frac{V_1}{P^2},\\
 \tilde F=\frac{F_{\varsigma}}{P^2}
 =L(L-1)\frac{a\xi}P\psi_{v,\eta}-\frac{L(V_1-\lambda)}{P^2}\psi_v .
\end{gather*}
\end{lemma}

\begin{proof}
Put $\psi_u=L\psi_v-\varsigma$ in \eqref{directv4:eq:A1} and replace $L\psi_v''$ by $La\xi\psi_v'+L\lambda\psi_v-LEf\varsigma$ from \eqref{directv4:eq:A2}. The terms
in $\psi_v'$ add to $L(L-1)a\xi\psi_v'$; those in $\psi_v$ to $-L(V_1-\lambda)\psi_v$; and those in $\varsigma$ to

\[
 -\varsigma''-(L-2)a\xi\varsigma'+V_1\varsigma+LE\varsigma-LEf\varsigma
.
\] For \eqref{directv4:eq:sigma-eta}, divide by $P^2$ and use $LE/P^2=q_\beta$.
\end{proof}

At $\lambda=0$ and in the inner limit,
\eqref{directv4:eq:sigma-eta} becomes
$\varsigma''=q(1-\vartheta)\varsigma$. Linearizing the ground-state
equation $\vartheta''=q\vartheta$ gives this equation, with solution
$\vartheta'$ by translation invariance.

\subsection{The hot side}\label{directv4:sec:hot}

Throughout, $\xi_+=\xi(Z)$ and $A_+:=|\varsigma(\xi_+)|$. For $\xi\ge\xi_+$,
\begin{equation}\label{directv4:eq:Wlow}
\begin{gathered}
 V_1\ge\tfrac12a^2(L-1)\xi^2,\qquad W\ge\tfrac12(V_1+LE),\\
 W\ge\tfrac14a^2(L-1)\xi^2,\qquad W\ge\tfrac12c_hP^2(1+\xi)^{-2}.
\end{gathered}
\end{equation}
and $W\ge c_hP^2$ on $[\xi_+,2]$. Indeed, for $\xi\ge1$, 
\[
 V_1\ge a(L-1)(a\xi^2-1)-L(\frac a{16}+\mu)\ge\frac12a^2(L-1)\xi^2
\]
 once
$(L-1)(\frac a2-1)\ge\frac L{16}+\frac{L\mu}a$. On $[\xi_+,2]$, (H3)(iii) gives $f\le C_fe^{-c_f(Z-\eta_h)}\le\frac12$, so
$LE(1-f)\ge\frac12LE$; and (H3)(i) gives $LE(1-f)=P^2q_\beta(1-f_\beta)\ge c_hP^2$. On $[2,\infty)$, (H3)(iii) gives
$LEf\le Le^{-c_fP}\le\frac12V_1$, and (H3)(ii) gives $\frac12LE\ge\frac12c_hP^2(1+\xi)^{-2}$.

\begin{lemma}[The fuel row on the hot side]\label{directv4:lem:fuelhot}
For $\xi\ge\xi_+$,
\[
 |\psi_u(\xi)|\le|\psi_u(\xi_+)|+2LS_v(1+\xi),\qquad |\varsigma(\xi)|\le A_++6LS_v(1+\xi).
\]
\end{lemma}

\begin{proof}
Substituting $\varsigma=-\psi_u+L\psi_v$ in \eqref{directv4:eq:A1} gives $\mathsf L_u\psi_u=-L^2E\psi_v$, with
$\mathsf L_u:=\partial^2+(L-2)a\xi\partial-(V_1+LE)$. Its zeroth-order coefficient is negative on $[\xi_+,\infty)$, so a function
$w$ with $\mathsf L_uw\ge0$ on $(\xi_+,R)$ and $w\le0$ at both ends is $\le0$. Take

\[
 \Upsilon_\epsilon:=|\psi_u(\xi_+)|+2LS_v(1+\xi)+\epsilon e^{\gamma\xi^2}
,
\] with $\gamma:=c_La$ and $c_L:=(L-1)/(32(1+|L-2|))$. Then:
\begin{itemize}
\item 
\[
 \mathsf L_u(1+\xi)=(L-2)a\xi-(V_1+LE)(1+\xi)\le-\frac L2E(1+\xi)
,
\] since $V_1(1+\xi)\ge\frac12a^2(L-1)\xi^2(1+\xi)\ge|L-2|a\xi$;
\item 
\[
 \mathsf L_ue^{\gamma\xi^2}=[2\gamma+(4\gamma^2+2(L-2)a\gamma)\xi^2-V_1-LE]e^{\gamma\xi^2}<0
,
\] since
$4\gamma^2+2(L-2)a\gamma\le\frac18a^2(L-1)$ for this $c_L$;
\item $\mathsf L_u1=-(V_1+LE)<0$.
\end{itemize}
Hence 
\[
 \mathsf L_u\Upsilon_\epsilon\le-L^2ES_v(1+\xi)\le-L^2E|\psi_v|
,
\] and $\mathsf L_u(\pm\psi_u-\Upsilon_\epsilon)\ge0$. The function
$\pm\psi_u-\Upsilon_\epsilon$ is $\le0$ at $\xi_+$, and negative at large $R$ by \eqref{directv4:qualitative-growth}. So $|\psi_u|\le\Upsilon_\epsilon$, and $\epsilon\to0$
gives the first bound. For the second, $|\varsigma|\le|\psi_u|+L|\psi_v|$, $|\psi_v|\le S_v(1+\xi)$, and
$|\psi_u(\xi_+)|\le A_++L|\psi_v(\xi_+)|\le A_++3LS_v$.
\end{proof}

\begin{lemma}[The temperature slope on the hot side]\label{directv4:lem:psiv-hot}
For $\xi_+\le\xi\le2$,
\[
 |\psi_v'(\xi)|\le3a^{-1}|\lambda|S_v+CP^{1-c_fM}e^{-c_f(\eta(\xi)-Z)}(A_++S_v),
\]
and for $\xi\ge2$, 
\[
 |\psi_v'(\xi)|\le3a^{-1}|\lambda|S_v+Ca^{-1}e^{-c_fP}(A_++S_v)
.
\] Consequently, for $\xi\ge\xi_+$,
\begin{equation}\label{directv4:eq:psiv-hot-int}
 |\psi_v(\xi)-\psi_v(\xi_+)|\le3a^{-1}|\lambda|S_v\,(\xi-\xi_+)+CP^{-c_fM}(A_++S_v)(1+\xi-\xi_+).
\end{equation}
\end{lemma}

\begin{proof}
By the second form of \eqref{directv4:eq:F1}, 
\[
 |\psi_v'(\xi)|\le m(\xi)^{-1}\int_\xi^\infty m(|\lambda||\psi_v|+Ef|\varsigma|)
.
\]
\begin{itemize}
\item For $\xi\ge\frac12$, 
\[
 m(\xi)^{-1}\int_\xi^\infty m(t)(1+t)\,d t\le(1+\xi^{-1})/a\le3/a
,
\] and $|\psi_v(t)|\le S_v(1+t)$. This gives the
first term.
\item On $[\xi_+,2]$, $|\varsigma|\le A_++18LS_v$ by Lemma~\ref{directv4:lem:fuelhot}. Since $m$ is decreasing, for $\xi\le2$,
\begin{align*}
 m(\xi)^{-1}\int_\xi^2mEf|\varsigma|
 &\le(A_++18LS_v)\int_\xi^2Ef\,d t\\
 &=(A_++18LS_v)\,\nu P
              \int_{\eta(\xi)}^{\eta(2)}q_\beta f_\beta\,d\eta .
\end{align*}
By $q_\beta\le\frac12$ and (H3)(iii), the last integral is at most 
\[
 \frac{C_f}{2c_f}e^{-c_f(\eta(\xi)-\eta_h)}=CP^{-c_fM}e^{-c_f(\eta(\xi)-Z)}
.
\]
\item On $[2,\infty)$ one has
\[
 |\varsigma|\le A_++6LS_v(1+t),\qquad Ef\le e^{-c_fP}(1+t)^{-1}.
\]
The Gaussian tail inequality
\[
 m(\xi)^{-1}\int_{\max(\xi,2)}^\infty m\le1/(2a)
\]
bounds this part by $(A_++6LS_v)e^{-c_fP}/(2a)$.
For $\xi\le2$ it is smaller than the previous bound, since
\[
 P^{1-c_fM}e^{-c_f(\eta(\xi)-Z)}\ge Pe^{-c_f(c_0+P)}.
\]
\end{itemize}
For \eqref{directv4:eq:psiv-hot-int}, integrate: 
\[
 \int_{\xi_+}^{2}P^{1-c_fM}e^{-c_f(\eta(t)-Z)}\,d t\le P^{-c_fM}/c_f
,
\] and
$a^{-1}e^{-c_fP}\le P^{-c_fM}$.
\end{proof}

\begin{lemma}[Control by the temperature row on the hot side]\label{directv4:lem:hot}
Let $K_h:=2\sup_{\xi\ge\xi_+}|F_{\varsigma}|/(W(1+\xi)^5)$. If $c_fM\ge1$, then
\begin{equation}\label{directv4:eq:K}
 K_h\le C\,a^2P^{-2}S_v+C\,aP^{-1-c_fM}A_+,
\end{equation}
and, with $c_1:=\sqrt{c_h}/2$,
\begin{align}
 |\varsigma(\xi)|&\le A_++K_h(1+\xi)^5 &&(\xi\ge\xi_+),\label{directv4:eq:hot1}\\
 |\varsigma(\xi)|&\le A_+e^{-c_1P(\xi-\xi_+)}
        +\bigl(A_++3^5K_h\bigr)e^{-c_1P(2-\xi)}\notag\\
 &\quad+K_h(1+\xi)^5 &&(\xi_+\le\xi\le2).\label{directv4:eq:hot2}
\end{align}
\end{lemma}

\begin{proof}
\emph{The bound \eqref{directv4:eq:K}.} By Lemma~\ref{directv4:lem:psiv-hot}, $|\psi_v'|\le3a^{-1}|\lambda|S_v+CP^{1-c_fM}(A_++S_v)$ on $[\xi_+,\infty)$.
With $|\psi_v|\le S_v(1+\xi)$ and $|V_1-\lambda|\le Ca^2(1+\xi)^2$,
\[
 |F_{\varsigma}|\le Ca^2(1+\xi)^3S_v+CaP^{1-c_fM}(1+\xi)(A_++S_v).
\]
By \eqref{directv4:eq:Wlow}, $W(1+\xi)^5\ge\frac12c_hP^2(1+\xi)^3$. So $K_h\le Ca^2P^{-2}S_v+CaP^{-1-c_fM}(A_++S_v)$, and
$aP^{-1-c_fM}\le a^2P^{-2}$ when $c_fM\ge1$.

\emph{The maximum principle.} Write $\mathsf L:=\partial_\xi^2+(L-2)a\xi\partial_\xi-W$. Since $W>0$ on $[\xi_+,\infty)$, a function
$w$ with $\mathsf Lw\ge0$ on $(\xi_+,R)$ and $w\le0$ at both ends is $\le0$. Three barriers are used.
\begin{itemize}
\item For $\phi_5:=(1+\xi)^5$: 
\[
 \mathsf L\phi_5=[20(1+\xi)^{-2}+5(L-2)a\xi(1+\xi)^{-1}-W]\phi_5\le-\frac W2\phi_5
,
\] because
$\frac W2\ge\frac18a^2(L-1)\xi^2$ dominates $20+5|L-2|a$ for $a\ge a_0(L)$.
\item For $e^{\gamma\xi^2}$ with $\gamma=c_La$ as in Lemma~\ref{directv4:lem:fuelhot}: $\mathsf Le^{\gamma\xi^2}<0$, by $W\ge\frac14a^2(L-1)\xi^2$.
\item Constants: $\mathsf L1=-W<0$.
\end{itemize}
Put $\Upsilon_\epsilon:=A_++K_h\phi_5+\epsilon e^{\gamma\xi^2}$. Then 
\[
 \mathsf L\Upsilon_\epsilon\le-\frac W2K_h\phi_5\le-|F_{\varsigma}|
\]
 by the
choice of $K_h$. Hence 
\[
 \mathsf L(\pm\varsigma-\Upsilon_\epsilon)\ge\pm F_{\varsigma}+|F_{\varsigma}|\ge0
.
\] The function $\pm\varsigma-\Upsilon_\epsilon$ is $\le0$ at
$\xi_+$, and negative at large $R$ because $\varsigma$
grows at most linearly (Lemma~\ref{directv4:lem:fuelhot}). So
$|\varsigma|\le\Upsilon_\epsilon$ on
$[\xi_+,R]$, and $\epsilon\to0$ gives \eqref{directv4:eq:hot1}.

For \eqref{directv4:eq:hot2}, use 
\[
 A_+e^{-c_1P(\xi-\xi_+)}+(A_++3^5K_h)e^{-c_1P(2-\xi)}+K_h\phi_5
\]
 on $[\xi_+,2]$. Its endpoint values dominate
$|\varsigma|$ by \eqref{directv4:eq:hot1}, and

\[
 \begin{aligned}\mathsf Le^{\mp c_1P\xi}&=[c_1^2P^2\mp(L-2)a\xi c_1P-W]e^{\mp c_1P\xi}\\&\le[\tfrac14c_hP^2+2|L-2|ac_1P-c_hP^2]e^{\mp c_1P\xi}<0.\end{aligned}
\]
\end{proof}

\subsection{The reaction strip}\label{directv4:sec:strip}

\begin{lemma}[The inner fundamental system]\label{directv4:lem:fund}
Let $y_1:=\vartheta'$ and $y_2:=\vartheta'\int_0^\eta(\vartheta')^{-2}$. Then $y_1''=q(1-\vartheta)y_1$, $y_2''=q(1-\vartheta)y_2$, and
$y_1y_2'-y_1'y_2=1$. Moreover:
\begin{itemize}
\item $-1\le y_1<0$, and $|y_1|+|y_1'|\le Ce^{-\eta/\sqrt2}$ for $\eta\ge0$;
\item $|y_2|\le C(1+|\eta|)$ and $|y_2'|\le C$ for $\eta\le0$, and $|y_2|+|y_2'|\le Ce^{\eta/\sqrt2}$ for $\eta\ge0$;
\item $|y_1^{(i)}(s)\,y_2^{(j)}(t)|\le Ce^{-(s-t)/\sqrt2}$ for $0\le t\le s$ and $i,j\in\{0,1\}$.
\end{itemize}
\end{lemma}

\begin{proof}
$\vartheta'''=q(1-\vartheta)\vartheta'$ (differentiate $\vartheta^{\prime\prime}=q\vartheta$), $\vartheta'<0$, and the Wronskian is computed directly. The bounds follow from
$\vartheta'+1=O(|\eta|e^{\eta})$ at $-\infty$ and $\vartheta'=-(C_+/\sqrt2)e^{-\eta/\sqrt2}(1+o(1))$ at $+\infty$.
\end{proof}

\begin{lemma}[Structure on the strip]\label{directv4:lem:strip}
Under the assumptions of Theorem~\ref{directv4:thm:B} there is $\alpha\in\mathbb R$ such that, for $\eta\in I$,
\begin{equation}\label{directv4:eq:strip}
 |\varsigma(\eta)-L\alpha\vartheta'(\eta)|\le \mathcal N(a)(1+\eta^2)r_*,\qquad |\varsigma_\eta(\eta)-L\alpha\vartheta''(\eta)|\le \mathcal N(a)(1+|\eta|)r_*,
\end{equation}
where
\[
 r_*:=P^{-2}S_v+P^{-1}\bigl(|\lambda|\|\psi\|+|\alpha|\bigr)+P^{2-M}\|\psi\|+P^{-c_1M}|\alpha| .
\]
Moreover $A_++|\varsigma_\eta(Z)|\le \mathcal N(a)r_*$, and 
\[
 \Sigma:=\sup_I(|\varsigma|+|\varsigma_\eta|)\le C|\alpha|+\mathcal N(a)r_*
.
\]
\end{lemma}

\begin{proof}
\emph{Step 1 (the temperature slope on $I$).} By the first form of \eqref{directv4:eq:F1},

\[
 |\psi_{v,\eta}|=P^{-1}|\psi_v'|\le(Pm(\xi))^{-1}\bigl[|\lambda|\int_0^\xi m|\psi_v|+\int_0^\xi mEf|\varsigma|\bigr]
.
\]
\begin{itemize}
\item On $I$ the estimate $m(\xi)\ge m(1)/2$ and (H1) give
\[
 (Pm(\xi))^{-1}\le\mathcal N(a),\qquad
 \int m|\psi_v|\le Ca^{-1/4}\|\psi\|.
\]
\item On $[0,\xi_-]$, $Ef\le C_fP^3e^{-Z}$ by (H4) and (H1), so that part of the integral is at most $CP^{3-M}\|\psi\|$.
\item On $[\xi_-,\xi]$, 
\[
 \int mEf|\varsigma|\,d\xi=\nu P\int m\,q_\beta f_\beta|\varsigma|\,d\eta\le CPm(1)\sup_I|\varsigma|
,
\] because

\[
 \int_Iq_\beta|f_\beta|\le\int V+\mathcal N(a)P^{-1}Z^{k_2+2}\le C
\]
 by (H2).
\end{itemize}
Hence
\begin{equation}\label{directv4:eq:psiv-strip}
 \sup_I|\psi_{v,\eta}|\le \mathcal N(a)|\lambda|\|\psi\|+C\sup_I|\varsigma|+\mathcal N(a)P^{3-M}\|\psi\| .
\end{equation}

\emph{Step 2 (the forcing).} On $I$, $|V_1-\lambda|\le Ca^2$ and $|\psi_v|\le3S_v$. With \eqref{directv4:eq:psiv-strip},
\[
 \sup_I|\tilde F|\le \mathcal N(a)P^{-1}\bigl(|\lambda|\|\psi\|+\Sigma\bigr)+\mathcal N(a)P^{-2}S_v+\mathcal N(a)P^{2-M}\|\psi\| .
\]
On $[\xi_+,2]$, the proof of \eqref{directv4:eq:K} gives 
\[
 |\tilde F|=|F_{\varsigma}|/P^2\le Ca^2P^{-2}S_v+CaP^{-1-c_fM}A_+
,
\] and $A_+\le\Sigma$.
Let $\bar F$ be the supremum of $|\tilde F|$ over $-Z\le\eta\le\eta(2)$. Then
$\bar F\le \mathcal N(a)\bigl[r_{*,0}+P^{-1}\Sigma\bigr]$ with $r_{*,0}:=P^{-1}|\lambda|\|\psi\|+P^{-2}S_v+P^{2-M}\|\psi\|$.

\emph{Step 3 (decay into the hot side).} On $[\eta_h,\eta(2)]$ we have $\tilde p\ge c_h$ by (H3)(i) (and $V_1\ge0$), and
$|\tilde\varepsilon|\le2|L-2|a/P$. The maximum principle for
\eqref{directv4:eq:sigma-eta} with the barriers
$e^{-c_1(\eta-\eta_h)}$,
$e^{-c_1(\eta(2)-\eta)}$ and the constant $\bar F/c_h$ gives, on $[\eta_h,\eta(2)]$,
\[
 |\varsigma(\eta)|\le|\varsigma(\eta_h)|e^{-c_1(\eta-\eta_h)}+|\varsigma(\eta(2))|e^{-c_1(\eta(2)-\eta)}+\bar F/c_h .
\]
By \eqref{directv4:eq:hot1}, $|\varsigma(\eta(2))|\le\Sigma+3^5K_h$, and $\eta(2)-Z\ge P/2$.

\emph{Step 4 (the endpoint).} On an interval of length $2$, $\sup|g'|\le C(\sup|g|+\sup|g''|)$. Applied to $\varsigma$ on $[Z-1,Z+1]$, with

\[
 \varsigma_{\eta\eta}=\tilde F-\tilde\varepsilon\varsigma_\eta+\tilde p\varsigma
,
\] $|\tilde p|\le C$ and $|\tilde\varepsilon|\to0$, it gives

\[
 |\varsigma_\eta(Z)|\le C(\sup_{[Z-1,Z+1]}|\varsigma|+\bar F)
.
\] Hence, by Step~3,
\begin{equation}\label{directv4:eq:endpoint}
 |\varsigma(Z)|+|\varsigma_\eta(Z)|\le CP^{-c_1M}|\varsigma(\eta_h)|+C\bar F+C(\Sigma+K_h)e^{-c_1P/3} .
\end{equation}

\emph{Step 5 (variation of parameters).} On $I$ write \eqref{directv4:eq:sigma-eta} as $\varsigma_{\eta\eta}-q(1-\vartheta)\varsigma=\tilde r$ with

\[
 \tilde r:=\tilde F-\tilde\varepsilon\varsigma_\eta+(\tilde p-q(1-\vartheta))\varsigma
.
\] By (H2),

\[
 |\tilde p-q(1-\vartheta)|\le \mathcal N(a)P^{-1}(1+|\eta|)^{k_2+1}
,
\] so
\[
 \tilde R:=\sup_I|\tilde r|\le\bar F+\mathcal N(a)P^{-1}\Sigma .
\]
Let $\Gamma_1:=\varsigma y_2'-\varsigma_\eta y_2$ and $\Gamma_2:=y_1\varsigma_\eta-y_1'\varsigma$. Then $\varsigma=\Gamma_1y_1+\Gamma_2y_2$,
$\varsigma_\eta=\Gamma_1y_1'+\Gamma_2y_2'$, $\Gamma_1'=-y_2\tilde r$ and $\Gamma_2'=y_1\tilde r$. Define $\alpha$ by $L\alpha:=\Gamma_1(\eta_h)$, and put
$T:=\tilde R+|\varsigma(Z)|+|\varsigma_\eta(Z)|$.
\begin{itemize}
\item By Lemma~\ref{directv4:lem:fund}, 
\[
 |\Gamma_2(Z)|\le CP^{-M/\sqrt2}(|\varsigma(Z)|+|\varsigma_\eta(Z)|)
.
\]
\item For $\eta\in I$, $|\Gamma_2(\eta)|\le|\Gamma_2(Z)|+C\tilde R(1+|\eta|)$.
\item For $\eta\le\eta_h$, $|\Gamma_1(\eta)-L\alpha|\le C\tilde R(1+|\eta|)^2$.
\item For $\eta\ge\eta_h$, 
\[
 |(\Gamma_1(\eta)-L\alpha)y_1^{(i)}(\eta)|\le\tilde R\int_{\eta_h}^\eta|y_2(t)y_1^{(i)}(\eta)|\,d t\le C\tilde R
,
\] and

\[
 |\Gamma_2(\eta)y_2^{(i)}(\eta)|\le C\tilde R+C|\Gamma_2(Z)|e^{\eta/\sqrt2}
.
\] Here 
\[
 |\Gamma_2(Z)|e^{\eta/\sqrt2}\le C(|\varsigma(Z)|+|\varsigma_\eta(Z)|)
\]

on $I$.
\end{itemize}
Since $\varsigma-L\alpha y_1=(\Gamma_1-L\alpha)y_1+\Gamma_2y_2$ and 
\[
 \varsigma_\eta-L\alpha y_1'=(\Gamma_1-L\alpha)y_1'+\Gamma_2y_2'
,
\] and $y_1'=V$ decays
exponentially at $-\infty$,
\[
 \sup_I\frac{|\varsigma-L\alpha\vartheta'|}{1+\eta^2}+\sup_I\frac{|\varsigma_\eta-L\alpha\vartheta''|}{1+|\eta|}\le CT .
\]
Consequently $\Sigma\le C|\alpha|+CZ^2T$ and $|\varsigma(\eta_h)|\le C|\alpha|+CT$.

\emph{Closing.} All quantities are finite: $\varsigma\in C^1$ on the compact $I$, and $K_h<\infty$ by \eqref{directv4:eq:K}. Insert the bounds for $\Sigma$,
$|\varsigma(\eta_h)|$, $\bar F$ and $K_h$ into \eqref{directv4:eq:endpoint} and into $\tilde R\le\bar F+\mathcal N(a)P^{-1}\Sigma$. This gives
\begin{align*}
 T\le{}&\mathcal N(a)r_{*,0}
 +\bigl[\mathcal N(a)P^{-1}+Ce^{-c_1P/3}\bigr]
                   \bigl(C|\alpha|+CZ^2T\bigr)\\
 &+CP^{-c_1M}\bigl(C|\alpha|+CT\bigr)
                         +Ca^2P^{-2}S_ve^{-c_1P/3}.
\end{align*}
The coefficient of $T$ on the right is $o(1)$, because $Z^2\le M^2a^2$ by (H1). Hence $T\le \mathcal N(a)r_*$, which proves \eqref{directv4:eq:strip} and
the last two assertions.
\end{proof}

\subsection{The inner-mode coefficient}\label{directv4:sec:alpha}

\begin{lemma}\label{directv4:lem:alpha}
Under the assumptions of Theorem~\ref{directv4:thm:B},
\begin{equation}\label{directv4:eq:alpha}
 |\alpha|\le\bigl(2+o(1)\bigr)\frac{|\lambda|\,\bigl|\int_0^\infty m\psi_v\bigr|}{Pm(1)}+\mathcal N(a)\bigl[P^{-2}S_v+P^{-1}|\lambda|\|\psi\|+P^{3-M}\|\psi\|\bigr],
\end{equation}
and in particular 
\[
 |\alpha|\le \mathcal N(a)\bigl[|\lambda|\|\psi\|+P^{-2}S_v+P^{3-M}\|\psi\|\bigr]
.
\]
\end{lemma}

\begin{proof}
Split (G2) over $[0,\xi_-]$, $I$ and $[\xi_+,\infty)$.
\begin{itemize}
\item \emph{Strip.} On $I$, $|m(\xi(\eta))-m(1)|\le Cm(1)aZ/P$. So
\[
 \int_ImEf\varsigma\,d\xi=\nu Pm(1)\int_Iq_\beta f_\beta\varsigma\,d\eta+O\Bigl(\nu Pm(1)\frac{aZ}P\int_Iq_\beta|f_\beta||\varsigma|\,d\eta\Bigr),
\]
and the error is $Pm(1)\,O(\mathcal N(a)P^{-1}\Sigma)$. By (H2) and $\int_{\mathbb R\setminus I}|V\vartheta'|\le Ce^{-Z/\sqrt2}$,
\[
 \int_Iq_\beta f_\beta\vartheta'\,d\eta=\int V\vartheta'+O(\mathcal N(a)/P)=-\tfrac12+O(\mathcal N(a)/P),
\]
since $\int V\vartheta'=\int\vartheta''\vartheta'=-\tfrac12$. By \eqref{directv4:eq:strip} and $\int_Iq_\beta|f_\beta|(1+\eta^2)\le C$,
\[
 \int_ImEf\varsigma\,d\xi=\nu Pm(1)\bigl[-\tfrac L2\alpha+O(\mathcal N(a)|\alpha|/P)+O(\mathcal N(a)r_*)+O(\mathcal N(a)P^{-1}\Sigma)\bigr].
\]
\item \emph{Cold side.} 
\[
 |\int_0^{\xi_-}mEf\varsigma|\le C_fP^3e^{-Z}(1+L)\|\psi\|\,(\int m)^{1/2}\le CP^{3-M}\|\psi\|
.
\]
\item \emph{Hot side.} On $[\xi_+,2]$, $|\varsigma|\le A_++3^5K_h$ by \eqref{directv4:eq:hot1}, and $\int_{\xi_+}^2Ef\le CP^{1-c_fM}$ as in the proof of
Lemma~\ref{directv4:lem:psiv-hot}. On $[2,\infty)$, $|\varsigma|\le A_++K_h(1+\xi)^5$ and $Ef\le e^{-c_fP}(1+\xi)^{-1}$. So

\[
 |\int_{\xi_+}^\infty mEf\varsigma|\le Cm(1)P^{1-c_fM}(A_++K_h)
.
\]
\end{itemize}
Since $L\nu=1$, (G2) becomes 
\[
 \frac12Pm(1)\alpha=-\lambda\int m\psi_v+(\text{the errors above})
.
\] Divide by
$\frac12Pm(1)\ge(2\mathcal N(a))^{-1}$, and insert $r_*$, $\Sigma\le C|\alpha|+\mathcal N(a)r_*$, $A_+\le \mathcal N(a)r_*$ and \eqref{directv4:eq:K}. The terms with
$|\alpha|$ then carry one of the factors $\mathcal N(a)P^{-1}$, $P^{-c_1M}$, $P^{-c_fM}$, so they can be absorbed. This gives
\eqref{directv4:eq:alpha}. Finally $|\int m\psi_v|\le Ca^{-1/4}\|\psi\|$ and $Pm(1)\ge \mathcal N(a)^{-1}$.
\end{proof}

\subsection{The burning norm}\label{directv4:sec:proofA}

\begin{proof}[Proof of Theorem~\ref{directv4:thm:B}(a)]
Split $\|C_r^*\psi\|^2=\int mE\varsigma^2$ into three pieces.
\begin{itemize}
\item \emph{Cold.} 
\[
 \int_0^{\xi_-}mE\varsigma^2\le\sup_{[0,\xi_-]}E\cdot\|\varsigma\|_{L^2(m)}^2\le C_fP^{2-M}(1+L)^2\|\psi\|^2
.
\]
\item \emph{Strip.} By \eqref{directv4:eq:strip},
\begin{align*}
 \int_ImE\varsigma^2
 &=\nu P\int_Im\,q_\beta\varsigma^2\,d\eta\\
 &\le CPm(1)\int_Iq_\beta
   \bigl[\alpha^2(\vartheta')^2+\mathcal N(a)^2(1+\eta^2)^2r_*^2\bigr]\,d\eta\\
 &\le \mathcal N(a)\bigl(\alpha^2+r_*^2\bigr).
\end{align*}
since $\int_Iq_\beta(1+\eta^2)^2\le CZ^5\le \mathcal N(a)$ and $Pm(1)\le \mathcal N(a)$.
\item \emph{Hot.} By \eqref{directv4:eq:hot2}, \eqref{directv4:eq:hot1} and $E\le\nu P^2/2$,
\begin{align*}
 \int_{\xi_+}^\infty mE\varsigma^2
 &\le C\bigl[A_+^2P m(\xi_+)+(A_++K_h)^2P^2m(2)\bigr]\\
 &\quad+CK_h^2P^2\int_{\xi_+}^\infty m(1+\xi)^{10}\\
 &\le \mathcal N(a)\bigl[A_+^2+K_h^2P\bigr].
\end{align*}
Here $m(\xi)e^{-2c_1P(2-\xi)}\le m(2)$ on $[\xi_+,2]$, $m(2)=m(1)^4\le \mathcal N(a)P^{-4}$, and $\int_{\xi_+}^\infty m(1+\xi)^{10}\le Cm(1)/a$.
\end{itemize}
By Lemma~\ref{directv4:lem:strip}, $A_+\le \mathcal N(a)r_*$. By \eqref{directv4:eq:K}, $K_h\sqrt P\le Ca^2P^{-3/2}S_v+CaA_+$. Altogether,
\[
 \|C_r^*\psi\|\le \mathcal N(a)\bigl[|\alpha|+r_*+P^{-3/2}S_v+P^{1-M/2}\|\psi\|\bigr].
\]
Lemma~\ref{directv4:lem:alpha} and the definition of $r_*$ give (a), because $P^{2-M}\le P^{3-M}\le P^{1-M/2}$ for $M\ge4$.
\end{proof}

\subsection{The size of the temperature row}\label{directv4:sec:Sv}

\subsubsection{The generic bound}

\begin{lemma}\label{directv4:lem:Xlow}

\[
 |\psi_v(\xi_+)|\le \mathcal N(a)P^{1/2}\|\psi\|+\bigl(\tfrac3{16a}+CP^{-c_fM}\bigr)S_v+CP^{-c_fM}A_+
.
\]
\end{lemma}

\begin{proof}
Let $J:=[\xi_+,\xi_++a^{-1}]$. By \eqref{directv4:eq:psiv-hot-int} and $|\lambda|\le a/16$, $\psi_v$ varies on $J$ by at most
$\delta:=(\frac3{16a}+CP^{-c_fM})S_v+CP^{-c_fM}A_+$. Also $\int_Jm\ge e^{-1-o(1)}m(1)/a$. Hence

\[
 \|\psi\|\ge(\int_J\psi_v^2m)^{1/2}\ge(|\psi_v(\xi_+)|-\delta)_+e^{-1/2-o(1)}(m(1)/a)^{1/2}
,
\] and $(a/m(1))^{1/2}\le \mathcal N(a)P^{1/2}$ by (H1).
\end{proof}

\begin{proof}[Proof of (b)]
\begin{itemize}
\item On $I$: by \eqref{directv4:eq:psiv-strip}, 
\[
 \begin{aligned}\sup_I|\psi_v|&\le|\psi_v(\xi_+)|+2Z\sup_I|\psi_{v,\eta}|\\&\le|\psi_v(\xi_+)|+\mathcal N(a)(|\lambda|\|\psi\|+\sup_I|\varsigma|+P^{3-M}\|\psi\|).\end{aligned}
\]
\item For $\xi\ge\xi_+$: by \eqref{directv4:eq:psiv-hot-int}, 
\[
 (1+\xi)^{-1}|\psi_v(\xi)|\le|\psi_v(\xi_+)|+\frac3{16}S_v+CP^{-c_fM}(A_++S_v)
.
\]
\item By \eqref{directv4:eq:strip} and Lemma~\ref{directv4:lem:alpha}, 
\[
 A_+\le\sup_I|\varsigma|\le \mathcal N(a)\bigl[|\lambda|\|\psi\|+P^{-2}S_v+P^{3-M}\|\psi\|\bigr]
.
\]
\end{itemize}
Combining these with Lemma~\ref{directv4:lem:Xlow},
\[
 S_v\le\Bigl(\tfrac3{16}+\tfrac3{16a}+CP^{-c_fM}+\mathcal N(a)P^{-2}\Bigr)S_v+\mathcal N(a)\bigl(P^{1/2}+|\lambda|+P^{3-M}\bigr)\|\psi\| .
\]
The coefficient of $S_v$ is at most $\frac12$, and $S_v<\infty$ by \eqref{directv4:qualitative-growth}. Absorbing gives $S_v\le \mathcal N(a)(P^{1/2}+|\lambda|)\|\psi\|$.
Inserting this in (a) gives the second assertion, since $P^{-3/2}P^{1/2}=P^{-1}$ and $P^{1-M/2}\le P^{-1}$.
\end{proof}

\subsubsection{The amplitude bound}

The improvement comes from the fuel side. On the strip $\psi_u=h^{-1}\Psi$ with $h^{-1}\le \mathcal N(a)P^{1-L}$, and the natural fuel
density $\Psi$ is controlled by its centre value through a positive
Volterra comparison when $|\lambda-\mu|\le \mathcal N_0(a)\mu$. Since $\psi_v=(\psi_u+\varsigma)/L$,
the temperature row is then of size $P^{1-L}\le\mathcal N(a)\mu P$.

\begin{lemma}[The cold fuel row]\label{directv4:lem:cold}
Assume $|\lambda-\mu|\le C_0\mu$ with $C_0\le \mathcal N_0(a)$. Then 
\[
 \sup_{[0,\xi_-]}|\Psi|
 \le \mathcal N(a)(1+C_0)(1+P^{L+2-M})\|\psi\|.
\]
\end{lemma}

\begin{proof}
For $s\le\xi$ define
\[
 k(\xi,s):=m_\nu(s)\int_s^\xi\frac{\,d t}{\nu m_\nu(t)}\ge0,
 \qquad (\mathcal K\Phi)(\xi):=\int_0^\xi k(\xi,s)\Phi(s)\,d s,
\]
so $\mathcal A_\nu\mathcal K\Phi=\Phi$ with zero Cauchy data at $0$.
By \eqref{directv4:eq:F2} and $m\psi_u=m_\nu\Psi$,
\[
 \Psi=\Psi(0)+(\lambda-\mu)\mathcal K\Psi-g,\qquad g(\xi):=\int_0^\xi k(\xi,s)h(s)E(s)\varsigma(s)\,d s .
\]
\emph{The forcing.} Since $kh\le m(s)\,\xi/(\nu m_\nu(\xi))$ and $m_\nu(\xi_-)^{-1}\le m(1)^{-L}\le \mathcal N(a)P^L$, (H4) gives, on $[0,\xi_-]$,

\[
 |g|\le Cm_\nu(\xi_-)^{-1}P^{2-M}\|\psi\|\le \mathcal N(a)P^{L+2-M}\|\psi\|
.
\]

Put $H=|\Psi(0)|+\sup|g|$ and $\delta=|\lambda-\mu|$.
Positivity of the Volterra kernel yields $|\Psi|\le H\Phi_+$,
where $\Phi_+=1+\delta\mathcal K\Phi_+$. For $z=a\xi^2/(2\nu)$,
$\mathcal A_\nu e^z=ae^z$, whence $\mathcal K(e^z)=(e^z-1)/a$.
It follows that $\sup e^{-z}\Phi_+\le 1+(\delta/a)\sup e^{-z}\Phi_+\le 2$
for $\delta\le a/2$. Substitution gives
\[
 \Phi_+={}_1F_1\left(\frac{\delta}{2a};\frac12;z\right)
       \le 1+\frac{2\delta}{a}(e^z-1).
\]
The equality follows by writing $\mathcal A_\nu\Phi_+=\delta\Phi_+$
in the variable $z$. This comparison holds with any diffusivity
$d>0$ in place of $\nu$. By (H1), $\mu e^{aL/2}\le\mathcal N(a)$,
so $\Phi_+\le\mathcal N(a)(1+C_0)$ on the cold interval.

On $[0,a^{-1/2}]$ we have
$|\Psi-\Psi(0)|\le\sup|g|+H(\Phi_+-1)\le\tfrac12|\Psi(0)|+2\sup|g|$
for large $a$. Thus
\[
 \|\psi\|^2\ge\int_0^{a^{-1/2}}h^{-2}|\Psi|^2m
   \ge c a^{-1/2}(\tfrac12|\Psi(0)|-2\sup|g|)_+^2.
\]
Hence $|\Psi(0)|\le Ca^{1/4}\|\psi\|+4\sup|g|$ and the claim follows.
\end{proof}

\begin{proof}[Proof of (c)]
Write $C_0:=\mathcal N_0(a)$. Then $|\lambda|\le(1+C_0)\mu\le a/16$, and all the smallness conditions above hold for $\beta\ge\beta_0(\mathcal N_0)$.

\emph{Across the strip.} For $\xi\in[\xi_-,\xi_+]$, use \eqref{directv4:eq:F2} and 
\[
 m_\nu(\xi)^{-1}\le m_\nu(\xi_+)^{-1}=(1+o(1))m(1)^{-L}\le \mathcal N(a)P^L
.
\]
With $\int_{\xi_-}^{\xi}mE|\varsigma|\le CPm(1)Z\sup_I|\varsigma|$,
\[
 |\Psi'(\xi)|\le \mathcal N(a)P^L\bigl[C_0\mu\|\psi\|+P^{2-M}\|\psi\|+Pm(1)Z\sup_I|\varsigma|\bigr].
\]
Integrate over the $\xi$-length $2Z/P$ of $I$, and multiply by 
\[
 h^{-1}\le h^{-1}(\xi_-)=(1+o(1))m(1)^{L-1}\le \mathcal N(a)P^{1-L}
:
\]
\[
 \sup_I|\psi_u|\le \mathcal N(a)P^{1-L}|\Psi(\xi_-)|+\mathcal N(a)\bigl(\mu+P^{2-M}\bigr)\|\psi\|+\mathcal N(a)\sup_I|\varsigma| .
\]
\emph{The bound on $S_v$.} By Lemma~\ref{directv4:lem:cold}, $|\Psi(\xi_-)|\le \mathcal N(a)(1+P^{L+2-M})\|\psi\|$. Since $\psi_v=(\psi_u+\varsigma)/L$, and

\[
 \sup_I|\varsigma|\le \mathcal N(a)(|\lambda|\|\psi\|+P^{-2}S_v+P^{3-M}\|\psi\|)
,
\] we get
\[
 \sup_I|\psi_v|\le \mathcal N(a)\bigl(P^{1-L}+\mu+|\lambda|+P^{3-M}\bigr)\|\psi\|+\mathcal N(a)P^{-2}S_v .
\]
For $\xi\ge\xi_+$, by \eqref{directv4:eq:psiv-hot-int}, 
\[
 (1+\xi)^{-1}|\psi_v|\le\sup_I|\psi_v|+\bigl(3a^{-1}|\lambda|+CP^{-c_fM}\bigr)S_v+CP^{-c_fM}A_+
,
\]
and $3a^{-1}|\lambda|=o(1)$. Absorption gives
\[
 S_v\le\mathcal N(a)(P^{1-L}+\mu+|\lambda|+P^{3-M})\|\psi\|
     \le\mathcal N(a)\mu P\|\psi\|,
\]
by (H1), $|\lambda|\le(1+C_0)\mu$ and $M\ge L+2$. Part (a) gives
\[
 \|C_r^*\psi\|\le \mathcal N(a)\bigl[\mu+\mu P^{-1/2}+P^{1-M/2}\bigr]\|\psi\|\le \mathcal N(a)\mu\|\psi\|
,
\]
since $P^{1-M/2}\le P^{-L}\le \mathcal N(a)\mu$ for $M\ge2L+2$.
\end{proof}

\begin{proof}[Proof of Corollary~\ref{directv4:cor:239}]
Apply (b) to $\psi_s$ using $|\lambda_s|\le\mathcal N(a)/P$
and (c) to $\psi_\mu$ using $|\lambda_\mu-\mu|\le(\mathcal N(a)+1)\mu$.
The row norms are polynomial by hypothesis.
\end{proof}

\begin{corollary}[Sharp burning rows for the constructed family]
\label{directv4:actual}
Fix the constructed reference family with $\nu\in[1/2,1)$ and
$L=\nu^{-1}$. Choose a real weak eigenvector of unit $X$ norm,
and use the amplitude normalization of Theorem~\ref{ampv4:theorem}.
Let their real dual rows satisfy $\psi_i(\phi_j)=\delta_{ij}$.
Then
\[
 \|C_r^*\psi_s\|_{L^2(m)}\le\frac{\mathcal N(a)}P,
 \qquad
 \|C_r^*\psi_{\rm amp}\|_{L^2(m)}\le\mathcal N(a)\mu.
\]
\end{corollary}

\begin{proof}
The assembled profile is smooth and positive, satisfies the exact
fuel equation, and has $f(0)=\beta\nu$. The definition of the true
maximum scale gives $E\le\nu P^2/2$. The scale asymptotics give
$e^{a/3}\le P\le e^a$, $\mu=P^{-L}$ up to fixed polynomial
factors in $a$, and $Pm(1)=\sqrt{2\pi a}(1+o(1))$.
Choose a fixed $M$ larger than $\max(10,2L+2,1/c_f)$.
The extended-cut theorem gives
$\sup_{[0,\xi_-]}E\le CP^{2-M}=o(\mu)$.
The normalized fuel flux then satisfies
\[
 (m_\nu U_0')'=\nu^{-1}(E-\mu)m_\nu U_0<0
                         \quad\hbox{on }[0,\xi_-].
\]
Since $U_0'(0)=0$, it decreases there, giving
$0<f\le f(0)\le P$. This verifies (H1) and (H4),
including the monotonicity actually used by the cold comparison.

Lemma~\ref{extcutv4:relative} implies (H2): its relative
fuel error becomes an absolute error bounded by a polynomial
times $(1+|\eta|)/P$, since $\vartheta\le C(1+|\eta|)$;
the reaction ratio gives the corresponding absolute error for
$q_\beta$. All hot assertions (H3) are precisely the assembled
bounds \eqref{assemblev3:H3a}--\eqref{assemblev3:H3d}.
They in particular verify the far-field coefficients needed by
Lemma~\ref{directv4:tail-growth}. Thus a Gaussian $L^2$ adjoint
eigenvector has the required qualitative growth and zero fluxes;
these are consequences, not additional conditions on its row.

The two eigenvalues are real and algebraically simple by
Theorem~\ref{pocketv4:two}; they have
$|\lambda_s|\le\mathcal N(a)/P$ and
$|\lambda_{\rm amp}|\le\mathcal N(a)\mu$ by that theorem
and Theorem~\ref{ampv4:theorem}. The polynomial individual
projection norms give a dual row of polynomial norm for the
unit-norm weak vector. The amplitude theorem gives the same
bound in its core normalization. The rows are true adjoint
eigenvectors on the common maximal domain, and are real
because the operator, the simple real eigenvalues, and the
chosen right normalizations are real. Applying parts (b) and
(c) of Theorem~\ref{directv4:thm:B} proves the assertions.
For part (c), take
$\mathcal N_0(a)\ge1+|\lambda_{\rm amp}|/\mu$.
No norm bound of order $\mathcal N(a)\mu$ for the localized
trial residual is used anywhere in this argument.
\end{proof}

\section{The amplitude adjoint and its small remainder}
\label{ampadjv4:section}

Fix $\nu\in[1/2,1)$ and put $L=\nu^{-1}$.
Use the actual constructed family, the physical normalization
$\phi_{{\rm amp},u}(0)=1$, and the dual row
$\psi_{\rm amp}(\phi_{\rm amp})=1$ from
Theorem~\ref{ampv4:theorem}. In this section
$X=L^2((0,\infty),m\,dx)^2$ is the pair space. Set
\[
 U_0=f/f(0),\qquad h=m/m_\nu,
 \qquad H_0=(h^{-1}U_0,0).
\]
The real row is identified with its common-Gaussian density.
As usual $N(a)$ is a fixed polynomial, allowed to increase a
finite number of times.

\begin{theorem}[Actual amplitude-adjoint decomposition]
\label{ampadjv4:theorem}
Write $\psi=\psi_{\rm amp}$, $\lambda=\lambda_{
\rm amp}$ and $c=\psi_u(0)$. Then
\begin{equation}\label{ampadjv4:decomposition}
 \psi=cH_0+J,\qquad
 \|J\|_X+\sup_{0\le x\le2}|J(x)|\le N(a)\mu P,
 \qquad N(a)^{-1}\le |c|\le N(a).
\end{equation}
More precisely, for a sufficiently large fixed analysis cut
$x_c=x(-K\log P)$,
\begin{align}
 |J_u(x)|&\le N(a)\mu/m(x) &&(0\le x\le x_c),
                                      \label{ampadjv4:coldfuel}\\
 \sup_{0\le x\le x_c}|\psi_v(x)|&\le N(a)\mu P,
                                      \label{ampadjv4:coldtemp}\\
 |J(x)|&\le N(a)\mu P(1+x) &&(x\ge x_c).
                                      \label{ampadjv4:hot}
\end{align}
In particular the cold fuel remainder satisfies
\[
 \|1_{[0,x_c]}J_u\|_{L^2(m)}\le N(a)\mu\sqrt P.
\]
No sign of $c$ or of the amplitude eigenvalue is needed here.
\end{theorem}

\begin{proof}
The already proved normalization gives
\[
 \|\psi\|_X+\|\phi_{\rm amp}\|_X\le N(a),
 \qquad |\lambda|\le N(a)\mu,
 \qquad N(a)\mu P\longrightarrow0.
\]
The last assertion uses fixed $\nu<1$. The extended-cut lemma
allows the fixed number $K$ to be chosen as large as necessary.
In what follows choose it so that
\begin{equation}\label{ampadjv4:coldsuppression}
 E_c:=\sup_{[0,x_c]}E\le\mu P^{-4}.
\end{equation}
Indeed $E_c\le CP^{2-K}$ and $\mu\ge P^{-L}/N(a)$.
The direct adjoint theorem applies with this enlarged cut.
Its proof gives, with $x_+=x(K\log P)$,
\begin{equation}\label{ampadjv4:directinputs}
 \begin{gathered}
 \sup_{x\ge x_c}\frac{|\psi_v(x)|}{1+x}\le N(a)\mu P,
 \qquad
 \sup_{|\eta|\le K\log P}|-\psi_u+L\psi_v|
                                                   \le N(a)\mu,\\
 \sup_{[0,x_c]}|\Psi|\le N(a),\qquad
 \Psi=h\psi_u,\qquad |c|\le N(a).
 \end{gathered}
\end{equation}
The first line follows from Theorem~\ref{directv4:thm:B}(c)
and its strip estimate: the latter has bound
$N(a)(|\lambda|\|\psi\|+P^{-2}S_v+P^{3-K}\|\psi\|)$.
The second line is Lemma~\ref{directv4:lem:cold}, including
its centre-value estimate. All these bounds are for the actual
row, since Corollary~\ref{directv4:actual} discharges the hypotheses.

\emph{Cold fuel.}
For $d\in\{\nu,1\}$ let
\[
 (\mathcal V_dg)(x)=\int_0^x m_d(s)g(s)
           \int_s^x\frac{dt}{d\,m_d(t)}\,ds,
 \qquad m_d=e^{-ax^2/(2d)}.
\]
This positive Volterra operator solves
$\mathcal A_d\mathcal V_dg=g$ with zero value and derivative
at zero. Put $z_\nu(x)=ax^2/(2\nu)$. The exact identity
\begin{equation}\label{ampadjv4:weightedVolterra}
 \mathcal V_\nu(e^{z_\nu})=(e^{z_\nu}-1)/a
\end{equation}
follows by applying $\mathcal A_\nu$ to $e^{z_\nu}$.
Consequently $\mathcal V_\nu$ has norm at most $1/a$ in the weighted norm
\[
 \|g\|_*:=\sup_{[0,x_c]}e^{-z_\nu(x)}|g(x)|.
\]

The exact adjoint equation and the profile equation are
\[
 (\mathcal A_\nu+\mu-E)\Psi
      =\lambda\Psi-LhE\psi_v,
 \qquad (\mathcal A_\nu+\mu-E)U_0=0.
\]
Thus $D:=\Psi-cU_0$ has zero Cauchy data and satisfies
\begin{equation}\label{ampadjv4:Dvolterra}
 D=\mathcal V_\nu((E-\mu)D)
       +\mathcal V_\nu(\lambda\Psi-LhE\psi_v).
\end{equation}
The term $\mathcal V_\nu(\lambda\Psi)$ has weighted norm at most
$N(a)\mu/a$ by \eqref{ampadjv4:directinputs} and
\eqref{ampadjv4:weightedVolterra}. For the term containing $\psi_v$,
use $m_\nu h=m$ and $x_c\le1$ to obtain
\[
 |\mathcal V_\nu(hE\psi_v)(x)|
 \le CE_c e^{z_\nu(x)}\int_0^{x_c}m(s)|\psi_v(s)|\,ds
 \le N(a)E_c e^{z_\nu(x)}.
\]
This estimate uses only the Gaussian norm of $\psi_v$.
Multiplication by $E-\mu$, followed by $\mathcal V_\nu$,
has weighted norm at most $(E_c+\mu)/a<1/2$. Absorbing
this term in \eqref{ampadjv4:Dvolterra} proves
$|D(x)|\le N(a)\mu e^{z_\nu(x)}$. Since
$h^{-1}e^{z_\nu}=m^{-1}$, this is
\eqref{ampadjv4:coldfuel}. It also gives
\[
 \int_0^{x_c}|J_u|^2m\,dx
 \le N(a)\mu^2\int_0^{x_c}m^{-1}\,dx
 \le N(a)\mu^2P.
\]

\emph{Cold temperature.}
Write $v=\psi_v$, $d=v(0)$ and
$\varsigma=-\psi_u+L\psi_v$. The Neumann adjoint equation gives
\[
 v=d+\lambda\mathcal V_1v-\mathcal V_1(Ef\varsigma).
\]
On the cold interval $f\le f(0)\le P$, whereas
$\|\varsigma\|_{L^2(m)}\le N(a)$. The same integral estimate,
now with $d=1$, gives
\[
 \sup_{[0,x_c]}|\mathcal V_1(Ef\varsigma)|
 \le N(a)E_cP e^{a/2}\le N(a)E_cP^2=:\epsilon.
\]
Moreover $\|\mathcal V_1\|_{C\to C}\le N(a)P$ and hence
$\delta:=|\lambda|\|\mathcal V_1\|_{C\to C}\le N(a)\mu P=o(1)$.
For $V_c=\sup_{[0,x_c]}|v|$, the integral equation at an
arbitrary point and at $x_c$ gives, respectively,
\[
 V_c\le |d|+\delta V_c+\epsilon,
 \qquad |d|\le |v(x_c)|+\delta V_c+\epsilon.
\]
Since $|v(x_c)|\le N(a)\mu P$ by
\eqref{ampadjv4:directinputs}, absorption proves
\eqref{ampadjv4:coldtemp}. The forcing error is harmless
by \eqref{ampadjv4:coldsuppression}.

\emph{Strip and hot side.}
Equation~\eqref{ampadjv4:directinputs} implies
$|\psi_u|+|\psi_v|\le N(a)\mu P$ on $[x_c,x_+]$.
Lemma~\ref{directv4:lem:fuelhot} then extends this to
\[
 |\psi(x)|\le N(a)\mu P(1+x),\qquad x\ge x_c.
\]
The constructed fuel obeys
$U_0(x)\le N(a)(1+x)^{1/4}$ globally: this follows from
cold monotonicity, the logarithmic-strip comparison, and the
hot bound $f(x)\le f(2)(x/2)^{\mu/a}$ with $\mu/a\le1/4$.
Since $x_c=1+O(a/P)$ and $\mu\asymp P^{-L}$ up to
polynomial factors,
\[
 e^{-a(L-1)x_c^2/2}\le N(a)\mu P.
\]
Thus $|H_0(x)|\le N(a)\mu P(1+x)^{1/4}$ for $x\ge x_c$.
The upper bound on $|c|$ proves \eqref{ampadjv4:hot}.
Combining the cold estimates and the Gaussian integral of
$(1+x)^2$ proves the norm and local supremum bounds in
\eqref{ampadjv4:decomposition}.

Finally $\|H_0\|_X\le N(a)$ by the same profile bounds.
The dual normalization yields
\[
 1=c\langle H_0,\phi_{\rm amp}\rangle_X
                         +\langle J,\phi_{\rm amp}\rangle_X.
\]
The last term tends to zero by \eqref{ampadjv4:decomposition}.
Cauchy--Schwarz bounds the first pairing by $N(a)$, so
$|c|\ge N(a)^{-1}$ for all sufficiently large profiles.
\end{proof}

\section{Natural fuel overlaps of the amplitude column}
\label{ampoverlapv4:section}

Keep the definitions of $G$, $F_0$, $\gamma$ and the
core-normalized $\phi_{\rm amp}$ from
Section~\ref{ampv4:section}. Put $f_0=f(0)=\beta\nu$,
$U_0=f/f_0$, and
\[
 H_0=((m_\nu/m)U_0,0),\qquad
 I_0=\int_0^\infty m_\nu U_0^2\,dx,
 \qquad m_\nu=e^{-ax^2/(2\nu)}.
\]
The vector $H_0$ also denotes its row under the common
Gaussian pairing. The following estimates concern actual
parameter derivatives, not derivatives of an asymptotic error.

\begin{lemma}[Core overlap and the differentiated scalar coefficient]
\label{ampoverlapv4:lemma}
For the constructed family,
\begin{align}
 \|G_u/f_0-U_0\|_X&\le N(a)P^{-1/2},
                                      \label{ampoverlapv4:Gfuel}\\
 \|\phi_{{\rm amp},u}-U_0\|_X
       &\le N(a)(P^{-1/2}+\mu P),
                                      \label{ampoverlapv4:column}\\
 I_0&=\sqrt{\frac{\pi\nu}{2a}}(1+o(1)),
 \qquad H_0\phi_{\rm amp}=I_0(1+o(1)),
                                      \label{ampoverlapv4:overlap}\\
 \gamma/\mu&\longrightarrow\nu^{-1}>0.
                                      \label{ampoverlapv4:gamma}
\end{align}
All errors in the first three formulas remain negligible
after multiplication by any fixed polynomial in $a$.
\end{lemma}

\begin{proof}
The exact normalized cold representation is $U_0=Ke^\chi$,
with
\[
 K=M(b,1/2,s),\quad b=-\mu/(2a),
 \quad s=ax^2/(2\nu).
\]
Choose a fixed sufficiently wide logarithmic cold cut $x_c$.
On $[0,x_c]$ the power series for $M$, its parameter
derivative, and its spatial derivative give
\[
 |\dot K|+|xK'|\le N(a)\mu e^s.
\]
For clarity, $|\dot b|\le C\mu/a$ and
$|\dot s|\le C s/a$. The coefficient estimates
$|\partial_bM|\le N(a)e^s$ and
$|M_s|\le N(a)|b|e^s$ hold for $|b|\le1/8$ and
$0\le s\le Ca$, either directly by the absolutely
convergent series or its positive majorant. They prove
the stated differentiated bound without differentiating
an asymptotic expansion. The cold correction estimates
give $|\dot\chi|+|x\chi'|\le N(a)P^{-5}$ on the
original cold interval. Its recut subinterval therefore
has the same bound. As $K$ and $e^\chi$ are bounded there,
\[
 |\dot U_0|+|xU_0'|\le N(a)(\mu e^s+P^{-5}).
\]
Squaring and integrating against $m$ uses exactly
\[
 \mu^2e^{2s}m
 \le N(a)e^{-a/\nu}e^{a(1/\nu-1/2)x^2}
 \le N(a)e^{-a/2}\le N(a)/P,
 \qquad x\le x_c<1.
\]
Thus both Gaussian norms are at most $N(a)/\sqrt P$
on this interval.

On $[x_c,2]$ the regional physical derivative estimates
give $|\dot f|+|xf'|\le PN(a)$ and $f\le N(a)$.
Division by $f_0\asymp P/a$ gives polynomial bounds
for $\dot U_0$ and $xU_0'$. The Gaussian weight is
at most $N(a)/P$ there, proving the same norm bounds.
Beyond $2$, the actual algebraic envelope and hot
parameter estimates give
\[
 |\dot U_0|+|xU_0'|\le PN(a)(1+x)^{5/4}.
\]
The squared Gaussian integral is at most
$P^2N(a)e^{-2a}\le N(a)/P^2$, which is smaller.
Consequently $\|\dot U_0\|_X+\|xU_0'\|_X
\le N(a)/\sqrt P$ globally. Since $\dot f_0=f_0$,
\[
 G_u/f_0-U_0=\dot U_0-\frac{\dot a}{2a}xU_0',
\]
proving \eqref{ampoverlapv4:Gfuel}.

The exact amplitude reconstruction in
\eqref{ampv4:reconstruction} gives
$\|\Pi_{\rm amp}G-G\|\le\beta N(a)\mu P$.
Its core normalization is
$n=f_0(1+O(N(a)\mu P))$ by the proof of
Theorem~\ref{ampv4:theorem}. Dividing by $n$ proves
\eqref{ampoverlapv4:column}.

Lemma~\ref{centralprojv4:profile} gives
$\|U_0-1\|_X\le N(a)/\sqrt P$.
Since $m_\nu\le m$, Cauchy--Schwarz gives
$I_0=\int m_\nu+O(N(a)/\sqrt P)$.
The elementary Gaussian integral is
$\int_0^\infty m_\nu=\sqrt{\pi\nu/(2a)}$.
Moreover $\|H_0\|\le N(a)$ because $m_\nu^2/m\le m_\nu$.
Applying $H_0$ to \eqref{ampoverlapv4:column} proves
\eqref{ampoverlapv4:overlap}. All errors used here
decay exponentially in $a$ up to polynomial factors,
since the fixed diffusivity satisfies $\mu P\to0$.

Finally the actual matching parameter is
$\mu=\mu_K(a,\eta_z)$. Equations
\eqref{coldv3:Lambda-a}, \eqref{coldv3:mu-derivatives},
and \eqref{assemblev3:velocities} imply
\[
 \dot a\longrightarrow2,\qquad
 \frac{\dot\mu}{\mu}
 =\left(-\frac1{2\nu}+\frac3{2a}
                   +O(a^{-2}+a/P_b)\right)\dot a
       +O(a/P_b)|\dot\eta_z|
 \longrightarrow-\nu^{-1}.
\]
Here $\dot\eta_z=O(\epsilon Z^5)=o(1)$, and
$\dot a=-1/\Lambda_a+O(\epsilon Z^5)$.
The definition $\gamma/\mu=\dot a/a-\dot\mu/\mu$
therefore proves \eqref{ampoverlapv4:gamma}.
\end{proof}

\begin{corollary}[The amplitude eigenvalue is positive]
\label{ampoverlapv4:positive}
For every fixed $\nu\in[1/2,1)$ in the constructed central
splitting, the amplitude eigenvalue satisfies
\[
 \lambda_{\rm amp}=\nu^{-1}\mu(1+o(1))>0.
\]
In the core normalization the coefficient $c$ of
Theorem~\ref{ampadjv4:theorem} is positive and
$cI_0=1+o(1)$.
\end{corollary}

\begin{proof}
Write $\psi=\psi_{\rm amp}=cH_0+J$ as in
Theorem~\ref{ampadjv4:theorem}. Its exact dual normalization,
the remainder estimate, and \eqref{ampoverlapv4:overlap} give
\[
 1=c I_0(1+o(1))+J\phi_{\rm amp},\qquad
 |J\phi_{\rm amp}|\le N(a)\mu P=o(1).
\]
Thus $cI_0=1+o(1)$ and $c>0$ for large profiles.
Since $F_0=f_0(U_0,0)$ and $\|U_0\|_X\le N(a)$,
\[
 \frac{\psi(F_0)}{f_0}
 =cI_0+J(U_0,0)=1+o(1).
\]
Put $V=\Pi_{\rm amp}G=n\phi_{\rm amp}$.
The amplitude theorem gives $n/f_0=1+o(1)$.
Projecting the exact family equation yields
\[
 \lambda_{\rm amp} n=\gamma\psi(F_0).
\]
Dividing only by the nonzero normalization $n$ and by
$\mu>0$, and using \eqref{ampoverlapv4:gamma}, proves
$\lambda_{\rm amp}/\mu\to\nu^{-1}$.
No small eigenvalue is divided by in this argument.
\end{proof}

\section{Spatial estimates for the two central columns}
\label{centralspacev4:section}

Write $X=L^2((0,\infty),m\,dx)$, $m=e^{-ax^2/2}$,
and $D=-x\partial_x$. Fix $\nu\in[1/2,1)$, put $L=\nu^{-1}$,
and use the actual constructed profile and central splitting.
Normalize the real weak column by $\|\phi_s\|_{X^2}=1$,
and the amplitude column by $\phi_{{\rm amp},u}(0)=1$.
The dual rows have the corresponding dual normalization.
All polynomials denoted by $N(a)$ have fixed degree; their
constants can depend on the fixed diffusivity and on the fixed cuts.

\begin{lemma}[Static geometric pairings]
\label{centralspacev4:pinpair}
For $i\in\{s,{\rm amp}\}$,
\[
 |\psi_i(F_a)|\le N(a)\mu P.
\]
For the amplitude row, more precisely,
\[
 \psi_{\rm amp}(F_a)
        =-\frac{\mu f(0)}a(1+o(1)).
\]
\end{lemma}
\begin{proof}
The exact family identity is
$\mathcal L F_a=2aF_a+2\mu F_0$, where $F_0=(f,0)$.
Application of the exact eigenrow gives
\[
 (\lambda_i-2a)\psi_i(F_a)=2\mu\psi_i(F_0).
\]
Here $|\lambda_i|=o(a)$, so the divisor has magnitude at
least $a$ for large profiles. The proved polynomial row
norms and $\|F_0\|\le N(a)P$ give the first assertion.
For the second use
$\psi_{\rm amp}(F_0)/f(0)\to1$ from
Corollary~\ref{ampoverlapv4:positive}. No small eigenvalue
is divided by.
\end{proof}

\begin{lemma}[Local norms of the individual central projections]
\label{centralspacev4:local}
For every fixed $K$, the shrinking contours used in
Proposition~\ref{centralprojv4:resolvent} satisfy
\begin{equation}\label{centralspacev4:localresolvent}
 \sup_{|\eta|\le K\log P}
 |(z-\mathcal L)^{-1}g(x(\eta))|
       \le \frac{N_K(a)}{|z|}\|g\|_{X^2}.
\end{equation}
Consequently
\begin{equation}\label{centralspacev4:localmodes}
 \sup_{|\eta|\le K\log P}
 (|\phi_i|+|\partial_\eta\phi_i|)\le N_K(a),
 \qquad i\in\{s,{\rm amp}\}.
\end{equation}
Their physical Gaussian first-derivative norms are polynomial.
\end{lemma}

\begin{proof}
We supply the local source estimate needed in addition to the
ordinary bounds. Work on the pocket annulus $\mathcal A_0$,
where $ca^2/P\le |z|\le N(a)/P$, and choose a wider fixed
cut $J=[-Z,Z]$ containing the observation strip. Put
$x_c=x(-Z)$ and $F_z(x,y)=\widehat\Phi_z(x,y)$.
For $y$ in the logarithmic strip the proof of Lemma~\ref{centralprojv4:fuelcolumn}
gives the diagonal bound $|F_z(y,y)|\le N(a)/P$.
Testing the common real form on $F_z(\cdot,y)$ yields
\[
 \int E(x)|F_z(x,y)|^2\,dx+Q_\nu[F_z(\cdot,y)]
 \le |F_z(y,y)|+Ca\int |F_z(x,y)|^2\,dx.
\]
One may approximate the point mass in the one-dimensional form
dual. Integrate against $r(y)\,dy$. On the strip use $\int r\le CP$.
Outside a sufficiently wide strip use the global point bound \eqref{pocketv4:globalpoint} for
the scalar resolvent, polynomial in $P$, and the arbitrarily small
reaction mass. Thus \eqref{centralprojv4:fuelcolumnbound}
and the form estimate give
\begin{equation}\label{centralspacev4:fuelenergy}
 \|\sqrt E\Phi_z\sqrt r\|_{\mathfrak S_2}
 +\|\partial_x\Phi_z\sqrt r\|_{\mathfrak S_2}\le N(a).
\end{equation}
The energy controls physical derivatives, by
$\sqrt m\,u'=(\sqrt m\,u)'+ax\sqrt m\,u/2$.

We record a trace estimate for subsequent use. Choose a fixed
inner level on the hot side with physical coordinate $x_h$ such
that $E\ge cP^2$ on $[x_h,2]$. On $I=[x_h,x_h+P^{-1}]$
there is a point $y$ with
$|Y(y)|\le\sqrt P\|Y\|_{L^2(I)}\le C(Pm(1))^{-1/2}\|\sqrt E Y\|_X$.
For $|\eta(x)|\le K\log P$ the segment from $y$ to $x$ has
length at most $C_K\log P/P$ and $m\asymp m(1)$ on it.
Integrating $Y'$ and using Cauchy--Schwarz gives
\begin{equation}\label{centralspacev4:trace}
 |Y(x)|\le N_K(a)\bigl(\|\sqrt E Y\|_X+\|Y'\|_X\bigr).
\end{equation}
The same proof applies for $x_h\le x\le1+C/a$ with
$I=[x,x+P^{-1}]$. In particular \eqref{centralspacev4:fuelenergy}
implies
\begin{equation}\label{centralspacev4:localfuelcolumn}
 \sup_{|\eta|\le K\log P}|\Phi_z\sqrt r\,h|
                                             \le N(a)\|h\|_X.
\end{equation}

The localized frame column also obeys
\begin{equation}\label{centralspacev4:localframecolumn}
 \sup_{|\eta|\le K\log P}|\mathcal K_z\sqrt r\,h|
                                             \le N(a)\|h\|_X.
\end{equation}
To justify this without a new pole loss, use
$B_z=B_z^{\rm reg}+D_0/z$ from
Lemma~\ref{centralprojv4:frame}, writing $D_0$ for its
constant-range residue to distinguish it from spatial dilation.
The moment estimate of Lemma~\ref{centralprojv4:fuelcolumn}
gives $\|D_0\Phi_z\sqrt r/z\|\le N(a)$; its output is
constant, so it has the same polynomial local bound.
For the regular part, its physical representation is
\[
 B_z^{\rm reg}Y(x)=\nu Y(x)
                   +\int_0^\infty\mathcal F_z^{\rm reg}(x,y)Y(y)\,dy.
\]
The regular kernel inherits the fixed-low physical bounds
of \eqref{burnlowv4:framekernel} and
\eqref{burnlowv4:hotrow} uniformly for $|z|\le\rho a/2$.
Indeed on $|z|=\rho a$, subtract the explicit residue
kernel of $D_0/z$ from the physical frame kernel.
It is $m(y)$ times a polynomial of degree two in $y$,
with polynomial coefficients in $a$, so it satisfies the
same cold and hot Gaussian bounds. The difference is
holomorphic at zero, as follows either from the thermal
regular resolvent or the Hermite formula for $B_z^{\rm reg}$.
The operator-valued Cauchy formula on that fixed circle
therefore preserves each pointwise kernel bound, as well
as the hot weighted row bound. In particular its cold
kernel is polynomial on $0\le y\le x_c$, and its hot
weighted row has norm $N(a)\sqrt P$.

Take $Y=\Phi_z\sqrt r\,h$. For cold input the multiplier
$\sqrt r$ is arbitrarily small; the scalar norm and form
bounds, the regular-frame first-derivative bound, and local
Gaussian unconjugation make its contribution negligible.
For the retained input, $Y(y)=Y(x_c)H_E(y)/H_E(x_c)$
on $[0,x_c]$. Its endpoint is polynomial by
\eqref{centralspacev4:localfuelcolumn}, and the normalized
cold ratio is polynomial by the pocket Kummer shape bound.
This controls the cold frame integral. On a fixed middle
strip use \eqref{centralspacev4:localfuelcolumn}. On the
hot half-line, $E\ge cP^2/(1+y)^2$ and
\eqref{centralspacev4:fuelenergy} give
$\|Y/(1+y)\|_X\le N(a)/P$; pairing with the hot frame
row gives at most $N(a)/\sqrt P$. These estimates prove
\eqref{centralspacev4:localframecolumn}.

For unlocalized scalar inputs use the exact pole splits.
The regular scalar inverses and $B_z^{\rm reg}R_f$ have
Gaussian norm $C/a$ and first derivative norm $Ca^{-1/2}$.
The one-dimensional conjugated point inequality gives
physical local rows at most $N(a)\sqrt P$.
The residue $P_f=F\ell_f$ has polynomial local norm.
Also $B_z^{\rm reg}F=1+B_z^{\rm reg}(F-1)$ has polynomial
local norm, because $F-1$ and $F'$ have Gaussian norm
$N(a)/\sqrt P$. The ranges of $D_0R_f$ and $D_0P_f$
are constant, with norms $N(a)$ and $N(a)/P$ respectively.
Consequently the exact double-pole decomposition
\eqref{centralprojv4:Ksplit} gives
\begin{align*}
 \sup_{|\eta|\le K\log P}
 (|\Phi_zg|+|\Gamma_zg|+|\mathcal K_zg|)
 &\le N(a)\left(\sqrt P+|z|^{-1}
                          +(P|z|^2)^{-1}\right)\|g\|_X\\
 &\le\frac{N(a)}{|z|}\|g\|_X.
\end{align*}
The last inequality uses the stated pocket annulus bounds.
Combine these local rows with the exact reconstruction in
Proposition~\ref{centralprojv4:resolvent}, its source
coefficient bound $\|h\|\le N(a)\|g\|/|z|$, and
\eqref{centralspacev4:localfuelcolumn}--\eqref{centralspacev4:localframecolumn}.
This proves \eqref{centralspacev4:localresolvent}.
Contour integration gives polynomial local norms for both
individual projections, without division by either actual
central eigenvalue. Their normalized columns have polynomial
ordinary norms, so their local values are polynomial.
The rescaled coupled ODE on unit inner intervals has bounded
zeroth-order coefficients and drift $O(a/P)$. Lemma~\ref{local:interval}
gives the derivative estimate in \eqref{centralspacev4:localmodes}.

The same reconstruction gives Gaussian
physical first-derivative norms $N(a)/|z|$ on these contours.
The localized derivative follows from
\eqref{centralspacev4:fuelenergy}; the derivative seminorm
of $B_z$ is uniformly bounded because $D_0$ has constant
range. The regular scalar terms have the bounds just stated,
while differentiating their residue outputs introduces only
polynomial factors. Contour integration proves the final
assertion about the columns.
\end{proof}

\begin{lemma}[Fuel comparison on a finite interval]\label{hot:compact}
For fixed $H>0$ let $(z-\mathcal L)U=g$, $U=(u,v)$, with $|z|\le P$ and
$\|U\|_{X^2}+\|g\|_{X^2}\le N(a)P^{B_0}$ for fixed $B_0$.
Suppose $|g_u|\le N(a)P^{-H}$ on $[s,3]$, where
$s=x(K_g\log P)$ with fixed $K_g>0$ and $K_g\log P\ge\eta_h$.
Then for some fixed $B$ and $\gamma>0$,
\begin{equation}\label{prelowv4:hot-barrier}
 |u(x)|\le N(a)P^B\bigl(e^{-\gamma P(x-s)}+e^{-\gamma P(3-x)}\bigr)
               +N(a)P^{-H-2},\qquad s\le x\le3 .
\end{equation}
For $K-K_g$ sufficiently large and $x_h=x(K\log P)$,
\begin{equation}\label{prelowv4:hot-data}
 \sup_{[x_h,2]}(|u|+P^{-1}|u'|)\le N(a)P^{-H-2}.
\end{equation}
\end{lemma}
\begin{proof}
On each fixed compact interval the unweighted $L^2$ norms of $U,g$
are bounded by a power of $P$ since $a\asymp\log P$.
On subintervals of length $P^{-1}$ the drift is $O(a)$ and
the zeroth-order matrix is $O(P^2)$ by Lemma~\ref{highv4:coefficients}.
Thus \eqref{directv4:tail-local-estimate} bounds $|U|+P^{-1}|U'|$
by a fixed power of $P$ there.

By \eqref{assemblev3:H3a}--\eqref{assemblev3:H3d}, on $[s,3]$ we have
$E\ge cP^2$ and $Ef\le CP^2e^{-cP(x-s)}$, decreasing $c$ if necessary.
Kato's inequality gives
\begin{equation}\label{prelowv4:kato}
 [-\nu\partial_x^2+ax\partial_x+E+\operatorname{Re}z-\mu]|u|
 \le |g_u|+Ef|v|.
\end{equation}
For small $\gamma<c$ the operator on the left multiplies the two
exponentials in \eqref{prelowv4:hot-barrier} by
$E+\operatorname{Re}z-\mu-\nu\gamma^2P^2\mp ax\gamma P\ge c'P^2$.
Choose $B$ large enough to dominate the endpoint values and absorb
$Ef|v|$. The constant term absorbs $|g_u|$, giving
\eqref{prelowv4:hot-barrier} by comparison. Increasing $K-K_g$ makes
both exponentials, including their prefactors, $O(P^{-H-2})$
on $[x_h-P^{-1},2+P^{-1}]$ and $Ef|v|=O(P^{-H})$ there.
Apply Lemma~\ref{local:interval} to $u$ on intervals of length
$P^{-1}$ to obtain \eqref{prelowv4:hot-data}.
\end{proof}

\begin{lemma}[Comparison on the hot half-line]\label{hot:halfline}
Let $U$ be a classical solution of $(\lambda-\mathcal L)U=g$
on $[x_h,\infty)$, where $x_h=x(K\log P)>1/2$ is in the hot region,
$U=(u,v)\in X^2$ and $\lambda$ is real with $|\lambda|=o(a)$. Write $t=1+x$. Suppose $H>4$,
$1/4\le\alpha\le1$, $0\le\delta\le1$, and
\[
 \begin{gathered}
 f_h=f(x_h)\le P^{-H-4},\qquad P^H|u(x_h)|+|v(x_h)|\le N(a),\\
 |g_u|\le N(a)P^{-H}t^{\alpha+1/4},\qquad
 |g_v|\le N(a)\delta t^\alpha .
 \end{gathered}
\]
Then on this half-line
\begin{equation}\label{hot:halfline-bounds}
 \begin{aligned}
 |u|&\le N(a)P^{-H}t^{\alpha+1/4},&
 |u'|&\le N(a)P^{2-H}t^{\alpha-3/4},\\
 |v|&\le N(a)t^\alpha,&
 |v'|&\le N(a)(|\lambda|+\delta+P^{2-H})t^{\alpha-1}.
 \end{aligned}
\end{equation}
\end{lemma}
\begin{proof}
Set $t_u=t^{\alpha+1/4}$, $t_v=t^\alpha$ and
\[
 \mathcal M=\begin{pmatrix}
 -\nu\partial_x^2+ax\partial_x+E+\lambda-\mu &-Ef\\
 -LE&-\partial_x^2+ax\partial_x+\lambda-r
 \end{pmatrix}.
\]
Kato's inequality gives $\mathcal M(|u|,|v|)^{\mathsf T}
\le (|g_u|,|g_v|)^{\mathsf T}$. By \eqref{hotv3:powercomparison},
\eqref{assemblev3:H3b} and Lemma~\ref{highv4:coefficients},
$f\le f_h(x/x_h)^{\mu/a}\le C f_h t^{1/4}$, $E\le CP^2t^{-2}$
and $r=LEf=o(1)$. Since $x/t\ge1/3$,
$\mathcal M_{11}t_u\ge(ca+E)t_u$ and
$\mathcal M_{22}t_v\ge ca t_v$ for large $a$.

Choose a polynomial $M$ dominating the data and forcing constants
and put $Q_0=M(P^{-H}t_u,t_v)^{\mathsf T}$. The fuel cross term
is at most $MEP^{-H}t_u/2$ and the temperature cross term at most
$CMP^{2-H}t_v$. Thus $Q_0$ dominates the boundary values and
$\mathcal M Q_0>(|g_u|,|g_v|)^{\mathsf T}$.
Also $Q_G=e^{3a(x^2-x_h^2)/8}Q_0$ satisfies $\mathcal M Q_G>0$.
Indeed, for diffusivity $d\in\{\nu,1\}$ the added diagonal term
relative to the corresponding component is
$(3/4-9d/16)a^2 x^2+O(a)$.

Since $U\in X^2$, there are $R_n\to\infty$ with
$|U(R_n)|/\min_j Q_{G,j}(R_n)\to0$. For $\epsilon>0$ compare
with $Q_0+\epsilon Q_G$ on $[x_h,R_n]$ for large $n$.
In fact, set $Z=(|u|,|v|)^{\mathsf T}-Q_0-\epsilon Q_G$.
If $k=\max_{x,j} Z_j(x)/Q_{0,j}(x)>0$, a maximizing component
of $Z-kQ_0$ vanishes at an interior maximum. There its image under
$\mathcal M$ is nonnegative since the off-diagonal entries are
nonpositive, contradicting $\mathcal M(Z-kQ_0)<0$. Let $n\to\infty$ and then
$\epsilon\downarrow0$ to obtain the bounds for $u,v$.

For either component $y$ write $d y''-ax y'=B_y$. The equations give
\[
 B_u=(\lambda-\mu+E)u+Efv-g_u,\qquad B_v=\lambda v-LEu-rv-g_v.
\]
With $m_d=e^{-ax^2/(2d)}$, the flux $m_dy'$ has a limit since
$m_d B_y$ is integrable. A nonzero limit would contradict polynomial
growth. Hence
\[
 d m_d(x)y'(x)=-\int_x^\infty m_d B_y,\qquad
 \int_x^\infty m_d(y)(1+y)^q\,dy\le
 \frac{C_q}{ax}m_d(x)(1+x)^q
\]
for fixed $q$, by the substitution $y=x+s/(ax)$. The bounds for
$u,v$ and the displayed formulas for $B_u,B_v$ now give
\eqref{hot:halfline-bounds}.
\end{proof}

\begin{lemma}[Uniform hot control of an actual central column]
\label{centralspacev4:hot}
Let $U=(u,v)$ be either normalized central column. For every
fixed $H>0$ one may choose a fixed hot analysis cut
$x_h=x(K\log P)$ such that
\begin{align}
 |v(x)|&\le N(a)(1+x)^{1/4},\\
 |u(x)|+|u'(x)|&\le N(a)P^{-H}(1+x)^{1/2}
                    \qquad(x\ge x_h).
 \label{centralspacev4:hotpoint}
\end{align}
Moreover
\begin{equation}\label{centralspacev4:hottempderivative}
 |v'(x)|\le N(a)(|\lambda|+P^{-H})(1+x)^{-1/2},
                         \qquad x\ge x_h.
\end{equation}
The Gaussian-weighted hot fuel and reaction moments of any
fixed polynomial order can therefore be made arbitrarily
small inverse powers of $P$.
\end{lemma}

\begin{proof}
Fix $H_1>\max\{H+4,8\}$. Apply Lemma~\ref{hot:compact} to the
central column with $g=0$ and $z=\lambda$. Its ordinary norm is
polynomial and $|\lambda|=o(a)$. By increasing the fixed cut
and using \eqref{assemblev3:H3c}, we obtain
\begin{equation}\label{centralspacev4:hotboundary}
 |u(x_h)|\le N(a)P^{-H_1},\qquad
 f_h:=f(x_h)\le P^{-H_1-4},\qquad
 |v(x_h)|\le N(a).
\end{equation}
The last bound is Lemma~\ref{centralspacev4:local}.

Apply Lemma~\ref{hot:halfline} with $H_1$ in place of $H$,
$\alpha=1/4$ and $\delta=0$. We obtain the asserted bounds,
in fact $|u'|\le N(a)P^{2-H_1}(1+x)^{-1/2}$.
The same estimates give the Gaussian moments since
$E\le CP^2/(1+x)^2$ and $f\le C f_h(1+x)^{1/4}$.
We may increase $H_1$ for any prescribed moment and power of $P$.
\end{proof}

\begin{theorem}[The variation bounds needed for the small-mode drift]
\label{centralspacev4:variation}
For either normalized central column $\phi_i=(u_i,v_i)$,
\begin{align}
 \int_0^2|u_i'(x)|\,dx&\le N(a),
                                    \label{centralspacev4:fuelTV}\\
 \int_0^\infty (1+x)^Jm(x)|Dv_i(x)|\,dx&\le N_J(a)/P.
                                    \label{centralspacev4:tempTV}
\end{align}
Here $J\ge0$ is any fixed polynomial weight. Moreover, on a
sufficiently wide cold cut,
\begin{equation}\label{centralspacev4:naturalfuel}
 \sup_{0\le x\le x_c}m_\nu(x)|u_i'(x)|\le N(a)\mu.
\end{equation}
More generally the upper endpoint $2$ in the first bound
may be replaced by any fixed positive endpoint. Its hot
Gaussian-weighted derivative tail, with any fixed polynomial
spatial weight, has arbitrarily small inverse powers of $P$
after the analysis cut is enlarged.
\end{theorem}

\begin{proof}
Choose the cold cut $x_c=x(-K\log P)$ and hot cut $x_h$
large enough for the preceding lemmas and for
$E_c:=\sup_{[0,x_c]}E$ to have any prescribed inverse
power of $P$. Write $c=u(0)$ and
\[
 K_\lambda(x)=M\left(b_\lambda,\tfrac12,
                         \frac{ax^2}{2\nu}\right),
 \qquad b_\lambda=\frac{\lambda-\mu}{2a}.
\]
The local core elliptic estimate gives $|c|\le N(a)$.
The difference $W=u-cK_\lambda$ has zero Cauchy data and
\[
 W=\mathcal V_\nu\bigl((\lambda-\mu)W+E(u+fv)\bigr).
\]
Use the weighted Volterra norm of
\eqref{ampadjv4:weightedVolterra}. For the forcing,
$m_\nu\le m$, $f\le P$ on the cold side, and the
polynomial Gaussian column norm give
\[
 |\mathcal V_\nu(E(u+fv))(x)|
          \le N(a)E_cP e^{ax^2/(2\nu)}.
\]
Since $|\lambda-\mu|/a=o(1)$, absorption gives this same
bound for $W$. The differentiated integral equation then
gives $|W'(x)|\le N(a)E_cP e^{ax^2/(2\nu)}$.
Taking the cut large enough makes both its endpoint error
and $\int_0^{x_c}|W'|$ at most $P^{-10}$.

For the weak mode $b_\lambda<0$, with $-1/2<b_\lambda<0$.
Every nonconstant coefficient in the defining Kummer series
is negative, so $K_\lambda$ is decreasing. The proved weak
asymptotic and small-parameter Kummer estimates give
\begin{gather*}
 |b_\lambda|G(ax_c^2/(2\nu))\ge P^{L-1}/N(a)\longrightarrow\infty,\\
 K_\lambda(x_c)=1+b_\lambda G(ax_c^2/(2\nu))(1+o(1)).
\end{gather*}
Therefore $|K_\lambda(x_c)|\to\infty$.

Its actual endpoint $u(x_c)$ is polynomial by
Lemma~\ref{centralspacev4:local}. Thus the endpoint product
satisfies $|cK_\lambda(x_c)|\le N(a)$. Monotonicity gives
\[
 |c|\int_0^{x_c}|K_\lambda'|\,dx
       =|c|\{1-K_\lambda(x_c)\}\le N(a).
\]
This uses the large endpoint value, not a division by an
interior Kummer value, which can vanish.

For the amplitude mode, Corollary~\ref{ampoverlapv4:positive}
gives $b_\lambda=(L-1+o(1))\mu/(2a)>0$.
The profile scale and the Kummer zero condition give
\[
 \frac\mu{2a}G(ax_c^2/(2\nu))=1+o(1),
 \qquad K_\lambda(x_c)=L+o(1).
\]
Indeed the cut differs from the cold zero by $O(a/P)$ in
physical position, and its Kummer argument by $O(a^2/P)$;
the logarithmic derivative of $G$ is bounded there.
The small-parameter series remainder is relative $o(1)$.
All nonconstant coefficients are positive, so $K_\lambda$
is increasing. Since $c=1$ in this normalization, its
variation is bounded. This proves the cold part of
\eqref{centralspacev4:fuelTV} for both modes. For the sharper
pointwise weighted derivative, the differentiated Kummer series gives
$|K_\lambda'(x)|\le N(a)|b_\lambda|e^{ax^2/(2\nu)}$.
In the weak case the endpoint bound implies
$|c b_\lambda|\le N(a)/G(ax_c^2/(2\nu))\le N(a)\mu$.
In the amplitude case $c=1$ and $|b_\lambda|\le N(a)\mu$.
The already proved error derivative satisfies
$m_\nu|W'|\le N(a)E_cP\le N(a)\mu$ after increasing
the cold cut. These facts prove \eqref{centralspacev4:naturalfuel}.

On the reaction strip the inner derivative bound in
\eqref{centralspacev4:localmodes} gives variation at most
$N(a)\log P$, hence a polynomial. The hot estimate of
Lemma~\ref{centralspacev4:hot} completes the first assertion
on $[0,2]$, or any fixed interval, as well as its stated
Gaussian-weighted tail refinement.

For the temperature, the exact zero-endpoint flux is
\[
 mv'(x)=\int_0^x m\{\lambda v-LEu-rv\}\,dy.
\]
On the cold interval, Gaussian Cauchy--Schwarz and
$f\le P$ give
\[
 |mv'(x)|\le N(a)(|\lambda|+E_cP).
\]
Its integral against $x\,dx$ up to $x_c<1$ is at most
$N(a)/P$, since $|\lambda_s|\le N(a)/P$ and
$|\lambda_{\rm amp}|\le N(a)\mu\le N(a)/P$.
On the strip, $|v'|\le N(a)P$, its physical length is
$N(a)/P$, and $m\le N(a)/P$, so the weighted variation
is again $N(a)/P$. On the hot half-line use
\eqref{centralspacev4:hottempderivative} and the Gaussian
tail starting at $x_h=1+O(a/P)$. It is smaller still:
\[
 \int_{x_h}^\infty xm|v'|\,dx
       \le \frac{N(a)}P(|\lambda|+P^{-H})\le N(a)/P.
\]
Any fixed extra factor $(1+x)^J$ is bounded on the cold and
reaction intervals; on the hot interval it only changes the
polynomial factor in the Gaussian integral. This proves
\eqref{centralspacev4:tempTV}.
\end{proof}

\begin{corollary}[Sharp amplitude-row dilation pairings]
\label{centralspacev4:ampdrift}
In the stated actual normalizations,
\[
 |\psi_{\rm amp}(D\phi_s)|+
 |\psi_{\rm amp}(D\phi_{\rm amp})|\le N(a)\mu.
\]
These pairings are absolutely convergent; equivalently they
are obtained first with smooth spatial cutoffs and then by
letting the cutoff tend to infinity.
\end{corollary}
\begin{proof}
Use $\psi_{\rm amp}=cH_0+J$ from
Theorem~\ref{ampadjv4:theorem}, where $|c|\le N(a)$.
For the natural fuel pairing on the cold interval,
$U_0\le1$ and \eqref{centralspacev4:naturalfuel} give
\[
 \left|\int_0^{x_c}m_\nu U_0Du_i\,dx\right|\le N(a)\mu.
\]
On the reaction strip $m_\nu\le N(a)P^{-L}$,
$U_0\le N(a)/P$, and the fuel variation is polynomial,
so its contribution is at most $N(a)P^{-L-1}\le N(a)\mu$.
On the hot half-line, the profile power bound and the
arbitrarily small weighted derivative tail give the same
conclusion. Hence $|H_0(D\phi_i)|\le N(a)\mu$.

For the fuel part of the remainder, on $[0,x_c]$ use
$|J_u|\le N(a)\mu/m$ and the polynomial fuel variation.
Between $x_c$ and the hot analysis cut use
$|J_u|\le N(a)\mu P(1+x)$, $m\le N(a)/P$, and the
same variation bound. Both contributions are $N(a)\mu$.
Beyond that cut the arbitrarily small weighted fuel derivative
tail gives the same bound. Finally
$|J_v|=|\psi_{{\rm amp},v}|\le N(a)\mu P(1+x)$ globally,
so \eqref{centralspacev4:tempTV} with $J=1$ bounds its
pairing with $Dv_i$ by $N(a)\mu$. Combining these estimates
proves the result and the asserted absolute convergence.
\end{proof}

\begin{corollary}[Ordinary dilation norms]
\label{centralspacev4:dilationnorm}
The same normalized central columns satisfy
$\|D\phi_i\|_{X^2}\le N(a)$.
\end{corollary}
\begin{proof}
On $[0,2]$ multiplication by $x$ is bounded, and
Lemma~\ref{centralspacev4:local} gives a polynomial global
physical first-derivative norm. On $[2,\infty)$ apply
\eqref{centralspacev4:hotpoint} and
\eqref{centralspacev4:hottempderivative}; their derivative
bounds multiplied by $x$ have polynomial growth with
polynomial coefficients. The Gaussian integral is finite
and polynomially bounded. Combining the two regions proves
the assertion.
\end{proof}

\section{The burning source on a fixed low contour}
\label{burnlowv4:section}

Fix $\nu\in[1/2,1)$ and $0<\rho\le1/32$. Write
$X=L^2((0,\infty),m\,dx)$, $m=e^{-ax^2/2}$,
$\Gamma_\rho=\{z:|z|=\rho a\}$, and
\[
 C_rh=(-1,\nu^{-1})\sqrt E\,h,\qquad
 \mathcal K_z=B_z\Phi_z=\Gamma_z(I-E\Phi_z).
\]
A fixed polynomial in $a$ is denoted by $N(a)$, with constants
and degree allowed to depend on the fixed contour and observation
width. For $I_M=\{|\eta|\le M\log P\}$ use the observation norm
\[
 \|U\|_{Y_0}=\sup_{I_M}|U|
                 +a^{-1/4}\|\sqrt E\,U_u\|_X.
\]
All source operators below act on the common Gaussian space $X$.

\begin{lemma}[Scalar burning input and localized scalar samples]
\label{burnlowv4:scalar}
Uniformly for $z\in\Gamma_\rho$,
\begin{align}
 \|\Phi_z\sqrt E\|&\le Ca^{-1/2},&
 \|\sqrt E\Phi_z\sqrt E\|+\|\partial_x\Phi_z\sqrt E\|
                                                  &\le C,\label{burnlowv4:Eenergy}\\
 \|\Phi_z\sqrt r\|_{\mathfrak S_2}&\le N(a)P^{-1/2},&
 \|\sqrt E\Phi_z\sqrt r\|_{\mathfrak S_2}
       +\|\partial_x\Phi_z\sqrt r\|_{\mathfrak S_2}
                                                  &\le N(a),\label{burnlowv4:renergy}\\
 \sup_{x\in I_M}|\Phi_z\sqrt E h(x)|
       +\sup_{x\in I_M}|\Phi_z\sqrt r h(x)|
                                                  &\le N(a)\|h\|_X.
                                                    \label{burnlowv4:local}
\end{align}
The derivatives in these estimates are physical derivatives,
not derivatives of a conjugated output.
\end{lemma}

\begin{proof}
We record two consequences of the profile estimates that will
also be used below. The total unweighted reaction mass is
$\int r\,dx\le CP$. On any fixed logarithmic inner strip,
$f\le N(a)$ and $m\asymp m(1)$, with $Pm(1)\asymp\sqrt a$.
For every prescribed $A$, a fixed wider cut $J=[-Z,Z]$,
$Z=K\log P$, may be chosen so that
\begin{equation}\label{burnlowv4:tails}
 \sup_{\eta<-Z}\sqrt E+\sup_{\eta\notin J}\sqrt r
       \le P^{-A},\qquad \int_{\eta\notin J}V_\beta\,d\eta
       \le P^{-A}.
\end{equation}
For the pointwise hot reaction assertion, the hot Riccati and
power comparisons used in Lemma~\ref{extcutv4:tails} give
$f(x)\le CP^{-K/\sqrt2}(1+x)^{1/4}$ after that cut, while
$q_\beta\le C(1+x)^{-2}$. Thus
$r=P^2q_\beta f\le CP^{2-K/\sqrt2}$ there. On the cold
side use $q_\beta\le CP^{-K}$ and $f\le C\beta\le CP$.
Increasing $K$ proves the pointwise assertion. The mass
assertion is exactly the extended-cut tail estimate.

The scalar common-space norm is $C/a$ on this circle.
Taking real parts of the conjugated fuel form, for both
$\Phi_z$ and its adjoint on ordinary $L^2$ inputs, gives
\[
 \|\sqrt E\Phi_z\|+\|\sqrt E\Phi_z^*\|
                           \le Ca^{-1/2}.
\]
Here the adjoint uses the same real numerical form; the
adjoint of multiplication by $\sqrt E$ is itself. Consequently
$\|\Phi_z\sqrt E\|\le Ca^{-1/2}$. If
$u=\Phi_z\sqrt E h$, the same real form gives, after
thermal conjugation,
\[
 Q_\nu[\sqrt m\,u]+\|\sqrt E u\|_X^2
 \le \|h\|_X\|\sqrt E u\|_X+Ca\|u\|_X^2
 \le \tfrac12\|\sqrt E u\|_X^2+C\|h\|_X^2.
\]
The form energy controls the physical derivative as well,
since $\sqrt m\,u'=(\sqrt m\,u)'+ax\sqrt m\,u/2$.
This proves \eqref{burnlowv4:Eenergy}.

The first estimate of \eqref{burnlowv4:renergy} was proved
in Lemma~\ref{fixedlowv4:localized}. For the weighted energy
estimate let $F_z(x,y)=\widehat\Phi_z(x,y)$ be the
common-conjugated kernel. Its point-source form identity implies
\[
 Q_\nu[F_z(\cdot,y)]+\int E(x)|F_z(x,y)|^2dx
 \le |F_z(y,y)|+Ca\|F_z(\cdot,y)\|_2^2.
\]
A point source may be obtained by regularizing a delta; equivalently
use the resolvent identity from a positive coercive parameter to
construct its energy solution. Thus this test is legitimate also
on the negative part of the circle. Multiply by $r(y)$ and
integrate. For $\eta(y)\in J$, the native cut Green bound gives
$|F_z(y,y)|\le N(a)/P$; outside $J$ use the global scalar
point bound $Ca^{-1/2}$ and the arbitrarily small reaction mass.
Together with $\int r\le CP$ and the already proved column
bound, the right side is at most $N(a)$. The physical-derivative
identity just used proves the second estimate in
\eqref{burnlowv4:renergy}.

Apply \eqref{centralspacev4:trace} to $Y=\Phi_z\sqrt E h$
and $Y=\Phi_z\sqrt r h$. Equations \eqref{burnlowv4:Eenergy}
and \eqref{burnlowv4:renergy} control both terms on the right,
proving \eqref{burnlowv4:local}.
\end{proof}

\begin{lemma}[Local frame response and reaction sampling]
\label{burnlowv4:frame}
On $\Gamma_\rho$, for every fixed logarithmic strip,
\begin{align}
 \sup_{I_M}|B_z\Phi_z\sqrt E h|
       +\sup_{I_M}|B_z\Phi_z\sqrt r h|
                                         &\le N(a)\|h\|_X,
                                      \label{burnlowv4:framelocal}\\
 \|\sqrt r B_z\Phi_z\sqrt E\|_{X\to X}&\le N(a).
                                      \label{burnlowv4:sample}
\end{align}
\end{lemma}

\begin{proof}
The exact free-frame identity, integrated by parts before
making spatial cuts, is
\[
 B_zY(x)=\nu Y(x)+\int_0^\infty\mathcal F_z(x,y)Y(y)dy,
\quad
 \mathcal F_z=((1-\nu)z-\mu)\Gamma_z^{\rm phys}(x,y)
       -(1-\nu)a\partial_y[y\Gamma_z^{\rm phys}(x,y)].
\]
Here $\Gamma_z^{\rm phys}$ is the physical kernel against
Lebesgue measure, so its Gaussian weight is included in it.
There is no interior boundary term: this kernel is continuous
at $y=x$. At zero the factor $y$ removes the boundary term;
at infinity the identity follows first for compactly supported
functions, then by form-domain density. The latter extension
also follows from the absolutely convergent integrals bounded below.

For $x\in I_M$, the compact-parameter free Kummer formulas give
\begin{equation}\label{burnlowv4:framekernel}
 |\mathcal F_z(x,y)|\le
 \begin{cases}
 N(a),&0\le y\le1/2,\\
 C,&1/2\le y\le x,\\
 Ca(1+y)^3e^{-a(y^2-x^2)/2},&y\ge x.
 \end{cases}
\end{equation}
We give the cancellation behind this estimate. Put $b=z/(2a)$,
$H(y)=M(b,1/2,ay^2/2)$, and $Y_\infty(y)=U(b,1/2,ay^2/2)$.
Their constant weighted Wronskian has magnitude comparable to
$\sqrt a$ on this compact $b$ circle. For $y\le x$ the kernel
is $Y_\infty(x)H(y)m(y)$ divided by that Wronskian. On
$1/2\le y\le x$, the exponentially growing term of $H$ cancels
$m(y)$ and yields $|\Gamma_z^{\rm phys}|\le C/a$, while
\[
 \partial_y\log(H(y)m(y))=(2b-1)/y+O(a^{-1}y^{-3}).
\]
Hence $|\partial_y(y\Gamma_z^{\rm phys})|\le C/a$ there.
On $y\ge x$, the kernel uses $H(x)Y_\infty(y)m(y)$;
its Gaussian factor is the one in \eqref{burnlowv4:framekernel}
and $Y_\infty'/Y_\infty=-2b/y+O(a^{-1}y^{-3})$.
These give the last bound. On $0\le y\le1/2$, the uniform
Kummer power-series majorant and its differentiated version,
after multiplication by $m(y)$, have only polynomial losses.
This proves the first bound without a singular logarithmic
derivative near a possible cold zero.

Choose a fixed hot level $x_h=x(\eta_h)$ after which
$E(x)\ge cP^2/(1+x)^2$, supplied by the assembled hot bounds.
Equation \eqref{burnlowv4:framekernel} gives
\begin{equation}\label{burnlowv4:hotrow}
 \left(\int_{x_h}^{\infty}
     \frac{(1+y)^2|\mathcal F_z(x,y)|^2}{m(y)}dy\right)^{1/2}
                                                    \le N(a)\sqrt P.
\end{equation}
For $y\ge\max(x,x_h)$ this is the elementary Gaussian-tail
integral, bounded by $Ca^{1/2}m(x)^{-1/2}$ before absorption
into $N(a)\sqrt P$. If $x_h<x$, the remaining interval has
length $O(\log P/P)$ and $m(y)\asymp m(1)$, so its
contribution is smaller.

Take $Y=\Phi_z\sqrt E h$ or $Y=\Phi_z\sqrt r h$.
The preceding scalar energy estimates and the hot lower bound
imply
\[
 \|1_{[x_h,\infty)}Y/(1+x)\|_X
                         \le N(a)P^{-1}\|h\|_X.
\]
Thus \eqref{burnlowv4:hotrow} bounds the hot integral in the
frame formula by $N(a)P^{-1/2}\|h\|_X$.
On the cold interval $[0,x_c]$, first discard input supported
there: its multiplier is arbitrarily small by
\eqref{burnlowv4:tails}. The scalar norm and first-derivative
bounds, followed by the bounded first-derivative frame map
\eqref{fixedlowv4:Bfirst}, make its local contribution negligible
even after the factor $m(x)^{-1/2}$ is restored.
For the retained input $Y$ is homogeneous on $[0,x_c]$ and
\[
 Y(y)=Y(x_c)H_E(y)/H_E(x_c).
\]
The local scalar estimate bounds $Y(x_c)$ polynomially, and
the compact-parameter Kummer comparison gives
$\sup_{[0,x_c]}|H_E/H_E(x_c)|\le N(a)$.
Its integral against the first two branches of
\eqref{burnlowv4:framekernel} is polynomial. The interval
$[x_c,x_h]$ has length $O(\log P/P)$; the local scalar bound
and the coarse frame bound $N(a)$ give the same conclusion.
The direct term $\nu Y(x)$ is controlled by
\eqref{burnlowv4:local}. This proves
\eqref{burnlowv4:framelocal}.

For the reaction sample, use a wider fixed strip on which
that local estimate holds. The exact reaction mass identity
$\int rm\,dx=2aM_a$ from
Lemma~\ref{centralprojv4:profile} gives a polynomial bound
for its contribution. Outside the strip, use the arbitrarily
small pointwise $\sqrt r$ tail and
$\|B_z\Phi_z\sqrt E\|\le Ca^{-1/2}$.
This proves \eqref{burnlowv4:sample}.
\end{proof}

\begin{theorem}[Fixed-contour and jointly reduced burning bounds]
\label{burnlowv4:theorem}
For every fixed $M$, uniformly for $z\in\Gamma_\rho$,
\begin{align}
 \|(z-\mathcal L)^{-1}C_rh\|_{X^2}
                         &\le Ca^{-1/2}\|h\|_X,
                                      \label{burnlowv4:ambient}\\
 \|(z-\mathcal L)^{-1}C_rh\|_{Y_0}
                         &\le N(a)\|h\|_X,
                                      \label{burnlowv4:mixed}\\
 |\ell(z-\mathcal L)^{-1}C_rh|
                         &\le N(a)P^{-1}\|h\|_X.
                                      \label{burnlowv4:pin}
\end{align}
Let $\Pi=\Pi_s+\Pi_{\rm amp}$ and $Q=I-\Pi$. The same bounds
hold for $(z-\mathcal L)^{-1}QC_r$ throughout
$|z|\le\rho a/2$, with its analytic extension across the two
central eigenvalues. In particular the reduced inverse
$\mathcal T=(\mathcal L|_{QX^2})^{-1}Q$ satisfies the same
bounds after multiplication by $C_r$.
For the fixed-low filter
\[
 k_z=\frac P{z+P}\ell (z-\mathcal L)^{-1}QC_rh,
 \quad W_z=(z-\mathcal L)^{-1}QC_rh-k_zF_a,
 \quad v_z=zk_z,
\]
the $Y_0\times\mathbb C^2$ output norm is at most
$N(a)\|h\|_X$ on this half-disc.
\end{theorem}

\begin{proof}
The burning source structure is retained in the exact elimination.
Writing $Y=\Phi_z\sqrt E h$ and $p=\sqrt r\,v$, one obtains
\[
 p=\nu^{-1}(I-S_z)^{-1}\sqrt r B_zY,\qquad
 u=-Y-\nu\Phi_z\sqrt r\,p,\qquad
 v=\nu^{-1}B_zY+B_z\Phi_z\sqrt r\,p.
\]
The fixed-low inverse has norm $Ca^2$ on the chosen circle.
Lemma~\ref{burnlowv4:frame} therefore gives
$\|p\|_X\le N(a)\|h\|_X$. The scalar and frame local
bounds, and the two weighted-energy bounds, prove
\eqref{burnlowv4:mixed}. For the ordinary norm the direct
terms have bound $Ca^{-1/2}$, while the correction has
bound $N(a)P^{-1/2}$ by the localized fuel columns and
the bounded frame multiplier. The latter is smaller than
$a^{-1/2}$ for all sufficiently large profiles. This proves
\eqref{burnlowv4:ambient}. The already proved pin bound
$|\ell U|\le CP^{-1}\sup_{I_M}|U|$ proves
\eqref{burnlowv4:pin}.

Apply \eqref{frozen:circle} on $\Gamma_\rho$ to $C_rh$ with each
of the three observations. For $|z|\le\rho a/2$ this costs at
most a factor of two. At zero the resulting operator is $-\mathcal TC_r$.

Finally $|P/(z+P)|\le C$ on the half-disc,
$\|F_a\|_{Y_0}\le N(a)P$, and the pin has the factor $P^{-1}$.
Hence $|k_z|\le N(a)/P$, $|v_z|\le N(a)a/P$, and
$\|W_z\|_{Y_0}\le N(a)$ for unit input.
\end{proof}

\section{Prepared inputs and the fixed-low pinned row}
\label{prelowv4:section}

Use $X=L^2((0,\infty),m\,dx)$, $m=e^{-ax^2/2}$,
the common coupled operator, the normalized pin $\ell$,
$Q_p=I-F_a\ell$, and the observation $Y_0$ from
Sections~\ref{highv4:section} and \ref{burnlowv4:section}.
Constants may depend on a fixed logarithmic observation width.
The scale $P$ may be the maximum scale or the explicit scale
$P_b$ in the pin: their proved relative difference is $N(a)/P$,
which changes the estimates below only by that size.

Fix a compact set
\[
 \mathcal Z\Subset
 \{\zeta:\operatorname{Re}\zeta>-1/32,\quad
                         \zeta\notin\{0,1,2\}\}.
\]
All its parameters are fixed independently of the profile.
The notation $z/a\in\mathcal Z$ includes a small fixed circle
about zero and fixed circles about either frame root.
The interior of these circles is not included unless the
enclosed pole or poles are removed.

For a unit prepared source $g=(g_u,g_v)$ we use the following
bounds with fixed polynomial constants.
\begin{equation}\label{prelowv4:inputs}
 \|g\|_{X^2}\le N(a)P^{-1/2},\qquad
 \sup_{[0,3]}|g|\le N(a),\qquad
 |g_u(x)|\le N(a)P^{-H}(1+x)^J
       \quad(x\ge x(K_g\log P)).
\end{equation}
Here $H\ge6$, $J$, and $K_g$ are fixed, and the source is
even and smooth with the stated polynomial spatial bounds.
Increasing $K_g$ restricts the tail estimate to a smaller half-line,
so we may take $x(K_g\log P)$ in the hot region.
The estimate extends by continuity to the completion in
Section~\ref{filteredkernelv4:section}. Indeed, for a smooth even
source of finite norm one can cut off $g_v$ outside growing intervals
containing $[0,3]$. Only its Gaussian norm changes in the approximation,
and the bound on $g_u$ already gives polynomial growth.

\begin{lemma}[The translation mode on the strip]\label{strip:translation}
Let $Z=K\log P$ with $K$ fixed and sufficiently large. Suppose
$U=(u,v)$ solves $(z-\mathcal L)U=g$ on $[x(-Z),x(Z)]$.
Write $U(\eta)$ for $U(x(\eta))$ and similarly for $g$.
Assume that, with primes denoting $\eta$ derivatives,
\[
 \sup_{[-Z,Z]}(|U|+|U'|+|zU|+|g|)\le N(a),\qquad
 |U'(-Z)|+|u(Z)|+|u'(Z)|\le N(a)/P.
\]
Put $h=-\vartheta'$ and $\tau=u(0)/h(0)$, with $u$ evaluated at $\eta=0$.
Then
\begin{equation}\label{prelowv4:translation}
 \begin{gathered}
 U=\tau(h,-h)+O(N(a)/P)\quad\text{on }[-Z,Z],\\
 \ell U=\tau/P+O(N(a)/P^2),\qquad \sup_{[-Z,Z]}|Q_p U|\le N(a)/P .
 \end{gathered}
\end{equation}
\end{lemma}
\begin{proof}
For $d=u+v$ the reaction terms cancel, giving
\[
 d''=\frac{ax}{P}(\nu^{-1}u'+v')
   +\frac z{P^2}(\nu^{-1}u+v)-\frac{\mu u}{\nu P^2}
   -\frac{\nu^{-1}g_u+g_v}{P^2}.
\]
Integrating from $-Z$ and using $Z=O(a)$ gives
\begin{equation}\label{prelowv4:constant-sum}
 d=d_0+O(N(a)/P),\qquad |d'|\le N(a)/P,\qquad d_0=d(-Z).
\end{equation}
By Lemma~\ref{extcutv4:relative}, both $q_\beta-q$ and
$q_\beta f_\beta-q\vartheta$ are $O(N(a)/P)$ on the strip.
The fuel equation thus becomes
\begin{equation}\label{prelowv4:inner}
 u''-q(1-\vartheta)u=q\vartheta d_0+F,\qquad
 \|F\|_\infty\le N(a)/P.
\end{equation}
The drift costs $O(a/P)\sup|U'|$, and the divided spectral and
source terms are $O(N(a)/P^2)$. Since
$(q\vartheta)'=q(1-\vartheta)\vartheta'$, integration against
$\vartheta'$ gives
\[
 [\vartheta'u'-\vartheta''u]_{-Z}^Z
 =d_0\int_{-Z}^Z\vartheta' q\vartheta\,d\eta+
 \int_{-Z}^Z\vartheta'F\,d\eta .
\]
Both boundary terms are $O(N(a)/P)$ by the endpoint bounds and
the exponential decay of $\vartheta''(-Z)$ in $Z$. The last integral
has the same bound. By Section~\ref{foundationv3:inner},
\begin{equation}\label{uc8:half}
 \int_{-Z}^Z\vartheta'q\vartheta\,d\eta
 =\tfrac12[(\vartheta')^2]_{-Z}^Z\longrightarrow-\tfrac12.
\end{equation}
It follows that $|d_0|\le N(a)/P$.

Set $W=u-\tau h$ and $J=hu'-h'u$. Then $W(0)=0$,
$|J'|\le N(a)h/P$ and
\[
 W(\eta)=h(\eta)\int_0^\eta J(s)h(s)^{-2}\,ds .
\]
On $[-Z,0]$, $h\asymp1$ and $|J(-Z)|\le N(a)/P$.
Hence $|W|\le N(a)/P$ after absorbing powers of $Z$. On $[0,Z]$,
$h\asymp e^{-\eta/\sqrt2}$ and $|h'|\le Ch$. The endpoint bound
$|J(Z)|\le N(a)h(Z)/P$ gives, on integrating backwards,
$|J(s)|\le N(a)h(s)/P$. Since $h(\eta)\int_0^\eta h(s)^{-1}ds\le C$,
the same bound for $W$ follows. This proves the first assertion.

Finally, \eqref{extcutv4:ratios} and \eqref{extcutv4:logderivatives}
give $f_{\beta,\eta}=\vartheta'+O(N(a)/P)$ and
$\partial_\eta\log q_\beta=-\vartheta'+O(N(a)/P)$. Thus, since $x=1+O(Z/P)$,
\begin{equation}\label{strip:frame}
 F_a/P=(-xf_{\beta,\eta},-x\partial_\eta\log q_\beta-2/P)
      =(h,-h)+O(N(a)/P).
\end{equation}
Replacing $P$ in the pin by $P_b$ has the same error by the relative
scale bound and the induced shift on the strip. Apply
\eqref{highv4:pinbounds} to $U-(\tau/P)F_a$ and use $\ell F_a=1$
to obtain the other two assertions.
\end{proof}

\begin{theorem}[A fixed-low prepared gain]
\label{prelowv4:theorem}
For each fixed observation width $M$, uniformly for
$z/a\in\mathcal Z$ and all sufficiently large profiles,
\begin{equation}\label{prelowv4:conclusion}
 \|Q_p(z-\mathcal L)^{-1}g\|_{Y_0}
                +|\ell(z-\mathcal L)^{-1}g|
                 \le \frac{N(a)}P .
\end{equation}
The estimates hold on a fixed scaled complex neighborhood
of any smaller compact set of the same kind.
If $\Pi=\Pi_s+\Pi_{\rm amp}$ and $Q=I-\Pi$, the same
bounds hold for $(z-\mathcal L)^{-1}Qg$ throughout
$|z|\le\rho a/2$, after analytic continuation, where
$0<\rho<1/32$ is fixed.
The filtered quantities
\[
 k_z=\frac P{z+P}\ell(z-\mathcal L)^{-1}Qg,\qquad
 W_z=(z-\mathcal L)^{-1}Qg-k_zF_a,\qquad v_z=zk_z
\]
then have $Y_0\times\mathbb C^2$ norm at most $N(a)/P$
on that half-disc.
\end{theorem}

\begin{proof}
We first work on the compact set before removing poles.
Write $U=(u,v)=(z-\mathcal L)^{-1}g$.
The fixed-low ordinary bound and the input norm give
\begin{equation}\label{prelowv4:ordinary}
 \|U\|_{X^2}\le N(a)P^{-1/2}.
\end{equation}

\emph{1. A polynomial local amplitude.}
The global scalar and bracket row estimates in
Lemmas~\ref{lowv4:kernels} and \ref{fixedlowv4:localized}
give, after undoing common Gaussian conjugation,
\[
 \sup_{|x-1|\le C/a}
 (|\Phi_zg_u(x)|+|\Gamma_zg_v(x)|+
                       |\mathcal K_zg_u(x)|)\le N(a).
\]
Indeed their common-conjugated row norms are at most
$Ca^{-3/4}$, while
$m(x)^{-1/2}\le N(a)\sqrt P$ on this interval and
$\|g\|\le N(a)/\sqrt P$. The same row argument bounds
these direct terms on $0\le x\le1+C/a$.

Set
\[
 v_0=\Gamma_zg_v+\nu^{-1}(\Gamma_z-\mathcal K_z)g_u,
 \qquad h=(I-S_z)^{-1}\sqrt r\,v_0 .
\]
The global reaction rows in
\eqref{fixedlowv4:row} give
$\|\sqrt r\,v_0\|_X\le N(a)$.
The fixed-low Birman--Schwinger inverse is bounded by
$N(a)$ away from the frame discs, so $\|h\|_X\le N(a)$.
The exact reconstruction is
\[
 u=\Phi_zg_u-\nu\Phi_z\sqrt r\,h,\qquad
 v=v_0+\mathcal K_z\sqrt r\,h.
\]
The scalar and frame local columns proved in
\eqref{burnlowv4:local} and \eqref{burnlowv4:framelocal}
therefore give
\begin{equation}\label{prelowv4:local-amplitude}
 \sup_{|\eta|\le K\log P}|U|\le N_K(a)
\end{equation}
for every fixed $K$.

Here the scalar and frame estimates from the fixed-circle
proof are used on the present fixed compact spectral set.
Their proofs are unchanged: the scalar common inverse is
$C/a$, the cut Robin real part is $ca/P$, and the Kummer
parameter belongs to a compact subset avoiding zero and
the negative free poles. The frame kernel retains a
fixed polynomial in $y$ in its hot Gaussian estimate
when this compact set is enlarged. Its constants may
depend on $\mathcal Z$, as allowed.

We also need \eqref{prelowv4:local-amplitude} on one-sided
physical intervals of length $c/a$ at the cold and hot
analysis cuts. To the left of the cold cut, input multiplied by
$\sqrt r$ is arbitrarily small.
After discarding that input, the fuel response is exactly
its cut value times $H_E(x)/H_E(x_c)$.
The compact-parameter Kummer comparison bounds this ratio
by $N(a)$ on $[0,x_c]$. On the right of the hot cut,
the moving interval $[x,x+P^{-1}]$ in \eqref{centralspacev4:trace}
gives the same bound on $\Phi_z\sqrt r$ up to $x=1+C/a$.
The frame formula in \eqref{burnlowv4:framekernel}
holds uniformly for $|x-1|\le C/a$; its hot row is still
$N(a)\sqrt P$, since $m(x)\asymp m(1)$ there.
When $x_c-c/a\le x<x_c$, split the cold integral at $y=x$.
On $[0,x]$ the first two bounds in \eqref{burnlowv4:framekernel}
apply. On $[x,x_c]$ the third gives $|\mathcal F_z(x,y)|\le Ca$.
The latter interval has length at most $c/a$, and the Kummer ratio
bounds the fuel column by $N(a)$ throughout $[0,x_c]$.
These observations extend both localized columns, and
thus the full local amplitude, to the one-sided intervals.

\emph{2. Small hot fuel data and a global hot tail.}
Take $Z=K\log P$, $x_h=x(Z)$. By \eqref{prelowv4:inputs} and
\eqref{prelowv4:ordinary}, Lemma~\ref{hot:compact} applies for large
fixed $K-K_g$, since $|z|=O(a)$. Thus \eqref{prelowv4:hot-data}
holds throughout $[x_h,2]$.

For the remote Gaussian tail choose a smooth cutoff $\chi_h$
zero before $7/4$ and one for $x\ge2$. The equation for
$\chi_hu$ under $z-\mathcal A_\nu-\mu+E$ has source
\[
 \chi_h(g_u-Efv)-2\nu\chi_h'u'
                         -\nu\chi_h''u+ax\chi_h'u.
\]
On the cutoff support the preceding barrier and derivative
bounds make the commutators $N(a)P^{-H-1}$.
The prepared tail bounds $\|\chi_hg_u\|_X$ by $N(a)P^{-H}$.
The multiplier $Ef$ is smaller than every fixed inverse
power of $P$ for $x\ge7/4$: combine its exponential hot
decay up to $2$ with the hot power comparison beyond $2$.
Thus the last response source is negligible by
\eqref{prelowv4:ordinary}. The scalar ordinary and
weighted-energy estimates on the fixed low compact set give
\begin{equation}\label{prelowv4:remote-tail}
 \|1_{x\ge2}u\|_X+
            \|1_{x\ge2}\sqrt E\,u\|_X\le N(a)P^{-H}.
\end{equation}
Multiplication by $\chi_h$ preserves the scalar maximal
domain; all derivatives of the cutoff have compact support.

\emph{3. Incoming derivatives.}
At the cold endpoint $x_c=x(-Z)$, consider the left interval
of length $h=c/a$. Both reaction coefficients are arbitrarily
small there if $K$ is large.
For either component its scalar equation has the form
$d\,y''-ax\,y'=F$, where $d\in\{\nu,1\}$ and
$\sup|F|\le N(a)$, using the extended local amplitude of Step 1.
Since $ah=c$, Lemma~\ref{local:interval} gives
$|y'(x_c)|\le C(h^{-1}\sup|y|+h\sup|F|)\le N(a)$.
The hot fuel data are given by
\eqref{prelowv4:hot-data}. For the hot temperature derivative
use the right interval of length $c/a$ at $x_h$.
On it the fuel barrier and the small reference fuel make
$E(u+fv)$ polynomially bounded (in fact arbitrarily small
apart from the prepared $P^{-H}$ forcing).
The local amplitude of Step 1 and $\sup|g_v|\le N(a)$
give $|v'(x_h)|\le N(a)$ by the same estimate.
In inner variables the resulting endpoint data are
\begin{equation}\label{prelowv4:endpoints}
 |u_\eta(-Z)|+|v_\eta(-Z)|+|v_\eta(Z)|
       \le N(a)/P,\qquad
 |u(Z)|+|u_\eta(Z)|\le N(a)P^{-H-2}.
\end{equation}

On a strip enlarged by one unit in $\eta$, the drift is $O(a/P)$,
the zeroth-order terms are bounded by $N(a)|U|$ and the source by
$N(a)/P^2$. Lemma~\ref{local:interval} and \eqref{prelowv4:local-amplitude}
therefore give $|u_\eta|+|v_\eta|\le N(a)$.

\emph{4. The local estimate after pinning.}
Since $|z|=O(a)$, the local amplitude bound gives $|zU|\le N(a)$.
Thus \eqref{prelowv4:endpoints} and Lemma~\ref{strip:translation}
give
\begin{equation}\label{prelowv4:pinned-local}
 \sup_{|\eta|\le Z}|Q_pU|\le N(a)/P,\qquad
                         |\ell U|\le N(a)/P .
\end{equation}

\emph{5. The weighted fuel output.}
On the analysis strip, $m\asymp m(1)$ and
$Pm(1)\asymp\sqrt a$. Also
$\int_{-Z}^Z q_\beta\,d\eta\le CZ$.
Consequently
\[
 a^{-1/4}
   \|1_{|\eta|\le Z}\sqrt E\,(Q_pU)_u\|_X
 \le N(a)\sup_{|\eta|\le Z}|(Q_pU)_u|
 \le N(a)/P .
\]
On the cold complement, $\sqrt E$ is smaller than
any prescribed inverse power of $P$, and
\eqref{prelowv4:ordinary} bounds the response.
The fuel component of $F_a/P$ has polynomial common
norm by the profile slope estimates, so the same
cold-tail argument applies to its pin contribution.

On $[x_h,2]$, \eqref{prelowv4:hot-data} gives $|u|\le N(a)P^{-H-2}$.
The weighted measure of this interval obeys
$\int E m\,dx\le N(a)P$, so this contribution is
smaller than $N(a)/P$.
Beyond $2$, use \eqref{prelowv4:remote-tail}.
Finally the reference fuel slope has
$|F_{a,u}|/P\le C f$ on the hot side; its exponential
decay to $2$ and polynomial branch thereafter give an
arbitrarily small weighted hot contribution once $K$
is large. Multiply by $P|\ell U|\le N(a)$.
Thus the full weighted part of $Q_pU$ is $N(a)/P$.
Together with \eqref{prelowv4:pinned-local}, this proves
\eqref{prelowv4:conclusion} before pole removal.

\emph{6. Joint removal and the fixed-low filter.}
Enlarging the compact set slightly gives the asserted complex
neighborhood. Apply \eqref{frozen:circle} on $|w|=\rho a$, $0<\rho<1/32$,
to the original $g$ with observations $Q_p$ and $\ell$. The bound
\eqref{prelowv4:conclusion} thus holds for the reduced resolvent on
$|z|\le\rho a/2$.

On that half-disc, $|P/(z+P)|\le C$ and
\[
 W_z=Q_p(z-\mathcal L)^{-1}Qg
        +\frac z{z+P}F_a\ell(z-\mathcal L)^{-1}Qg.
\]
The first term has $Y_0$ size $N(a)/P$.
The second has size at most
$(Ca/P)\,N(a)P\,N(a)/P=N(a)/P$.
Also $|k_z|\le N(a)/P$ and
$|v_z|\le N(a)a/P$, which is of the same stated size
after increasing the polynomial. This proves the filter
claim and completes the theorem.
\end{proof}

\section{Global Agmon bounds in the common Gaussian space}
\label{agmonv4:section}

Let $m=e^{-ax^2/2}$, $T=\sqrt m$, and
$\mathcal A_d=d\partial_x^2-ax\partial_x$ on the Neumann
half-line, with $d\in[1/2,1]$ and $a\ge1$.
For bounded nonnegative $E$ and $0\le\mu\le a$ write
\[
 \Phi_z=(z-\mathcal A_d-\mu+E)^{-1},\qquad
 \widehat\Phi_z=T\Phi_zT^{-1}.
\]
The thermal case is $d=1$, $E=\mu=0$.
The existing maximal-domain identification is retained.

\begin{theorem}[A scalar kernel bound in a fixed complex sector]
\label{agmonv4:scalar}
Fix $0<\delta_0<\pi/8$. There are $M,c,C>0$,
independent of $E,a,d,\mu$, such that for
\[
 R=|z|\ge Ma,\qquad |\arg z|\le\pi/2+\delta_0
\]
the scalar inverse exists and its common-conjugated
Lebesgue kernel obeys
\begin{equation}\label{agmonv4:point}
 |\widehat\Phi_z(x,y)|
       \le CR^{-1/2}e^{-c\sqrt R|x-y|}.
\end{equation}
Its weighted rows and columns satisfy
\begin{equation}\label{agmonv4:row-column}
 \|e^{c\sqrt R|\cdot-y|}\widehat\Phi_z(\cdot,y)\|_2
 +\|e^{c\sqrt R|x-\cdot|}\widehat\Phi_z(x,\cdot)\|_2
                                      \le CR^{-3/4}.
\end{equation}
After increasing $M$ and reducing $c$, for $j=0,1,2$,
\begin{equation}\label{agmonv4:spectral-derivatives}
 |\partial_z^j\widehat\Phi_z(x,y)|
       \le C_jR^{-j-1/2}e^{-c\sqrt R|x-y|}.
\end{equation}
The same weighted row and column estimate for the $j$th
derivative has right side $C_jR^{-j-3/4}$.
There is no dependence on $\|E\|_\infty$ in these constants.
\end{theorem}

\begin{proof}
Use $H_d=-T\mathcal A_dT^{-1}$ and the quadratic form
$Q_d$ from Lemma~\ref{greenV4:scalar}.
Rotate by $e^{-i\theta}$, with
$\theta=\operatorname{sgn}(\operatorname{Im}z)\pi/4$.
For the scalar form the established numerical-range
calculation gives
\[
 \operatorname{Re}\left[e^{-i\theta}
          \langle u,(z+H_d+E-\mu)u\rangle\right]
 \ge cQ_d[u]+2^{-1/2}\|E^{1/2}u\|_2^2
                                      +(c_{\delta_0}R-Ca)\|u\|_2^2.
\]
Here $c_{\delta_0}>0$ because
$\operatorname{Re}(e^{-i\theta}z)
 \ge R\cos(\pi/4+\delta_0)$.
The coefficient of $Q_d$ is positive uniformly for
$d\in[1/2,1]$, since its imaginary numerical-range
constant is at most $1/\sqrt3$.
Increasing $M$ gives coercivity in the energy norm
\[
 \|u\|_{\mathcal V_R}^2
       =Q_d[u]+\|E^{1/2}u\|_2^2+R\|u\|_2^2.
\]

Following Agmon's exponential-weight method \cite{Agmon}, take
a real bounded Lipschitz function $\phi$ with
$|\phi'|\le\gamma\sqrt R$, where $\gamma>0$ is small
and fixed. Multiplication by $e^{\pm\phi}$ preserves
the form domain
$\mathcal V=\{u\in H^1(0,\infty):xu\in L^2\}$.
The form of
$e^\phi(z+H_d+E-\mu)e^{-\phi}$ is obtained by inserting
$e^{-\phi}u$ as the input and $e^\phi v$ as the test function in the original form.
For $v=u$, its difference from the original numerical
form is exactly
\[
 d\int\phi'(u'\bar u-u\bar u')-
 d\int(\phi')^2|u|^2-
 a(1-d)\int x\phi'|u|^2 .
\]
The absolute value is at most
\[
 C\gamma\sqrt R\,\|u'\|_2\|u\|_2+
 C\gamma^2R\|u\|_2^2+
 C\gamma a\sqrt R\,\|xu\|_2\|u\|_2
 \le C(\gamma+\gamma^2)
                     \{Q_d[u]+R\|u\|_2^2\}.
\]
Choose $\gamma$ small enough to absorb this in the
rotated coercivity. The constants are independent of
$\sup|\phi|$.

The conjugated form therefore has inverse from
$\mathcal V_R^*$ to $\mathcal V_R$ with norm bounded
uniformly. On $L^2$ it is exactly
$e^\phi\widehat\Phi_z e^{-\phi}$, by uniqueness, and
\[
 \|e^\phi\widehat\Phi_z e^{-\phi}\|_{2\to2}\le C/R,
 \quad
 \|\partial_x(e^\phi\widehat\Phi_z e^{-\phi})\|_{2\to2}
                                      \le C R^{-1/2}.
\]
Point evaluation has energy-dual norm at most $CR^{-1/4}$
by the half-line Sobolev inequality. Thus its point-source
solution has energy norm $CR^{-1/4}$, $L^2$ norm
$CR^{-3/4}$, and point values $CR^{-1/2}$.
The same estimates hold for the adjoint form, using the
opposite rotation; this supplies the corresponding rows.

For a fixed source point $y$, take
$\phi_n(x)=\gamma\sqrt R\min\{|x-y|,n\}$.
It is bounded and Lipschitz with $\phi_n(y)=0$.
The kernel of the conjugated inverse is
$e^{\phi_n(x)-\phi_n(y)}\widehat\Phi_z(x,y)$.
The point and column bounds just proved are uniform in
$n$. Letting $n\to\infty$ gives
\eqref{agmonv4:point} and its column estimate, by monotone
convergence for the latter.
Apply the same argument to the adjoint, centered at the
output point, to obtain the row estimate.
The point-source identification and joint continuity
are justified exactly as in Lemma~\ref{greenV4:scalar}.
The use of a form-conjugated inverse automatically
accounts for its transformed boundary condition;
no artificial Neumann condition is imposed after
multiplication by $e^\phi$.

Finally prove the same coercive bounds first on the larger
sector $|\arg z|\le\pi/2+2\delta_0$, which is allowed because
$2\delta_0<\pi/4$. Every point of the smaller sector with
$R\ge2Ma$ has a disk of radius $\epsilon R$, for fixed
$\epsilon>0$, contained in that larger sector and with
$|\zeta|\asymp R$.
The kernels are holomorphic there as point-source
solutions between the fixed energy dual and energy
spaces. Cauchy's formula, with the preceding uniform
exponential bounds on this disk, proves
\eqref{agmonv4:spectral-derivatives}.
For weighted columns use the fixed weight
$e^{c\sqrt R|\cdot-y|}$ on the disk and the same
Banach-valued Cauchy formula; do the same for rows.
Reducing $c$ makes this weight weaker than every
coercive weight on the disk. This proves all derivative
claims.
\end{proof}

\begin{corollary}[Compact bounded inputs and separated tails]
\label{agmonv4:physical}
Fix $0<A<B<\infty$. For $R\ge C_Ba^2$ in the sector
of Theorem~\ref{agmonv4:scalar},
\begin{equation}\label{agmonv4:physical-row}
 \sup_{0\le x\le A}|\Phi_zg(x)|
 \le \frac C R\sup_{0\le y\le B}|g(y)|
 +CR^{-3/4}e^{aA^2/4}
               e^{-c\sqrt R(B-A)}\|1_{y\ge B}g\|_X .
\end{equation}
In particular sources with
$\sup_{[0,3]}|g|\le N(a)$ and
$\|g\|_X\le N(a)P^{-1/2}$ satisfy
\[
 \sup_{|x-1|\le C/a}|\Phi_zg(x)|\le N(a)/R
\]
for $R\ge C_0a^2$, with a sufficiently large fixed $C_0$.
The same statements hold for $\Gamma_z$.
\end{corollary}

\begin{proof}
The physical kernel is
$\sqrt{m(y)/m(x)}\,\widehat\Phi_z(x,y)$.
For $x,y\in[0,B]$ its Gaussian factor is at most
$e^{aB|x-y|/2}$.
Increase $C_B$ to absorb this in half of the Agmon
exponent. Its integral in $y$ is then at most $C/R$.
For $y\ge B$ and $x\le A$ apply the weighted row bound
in \eqref{agmonv4:row-column} to the common-conjugated
input $\sqrt m\,g$, retain the separation $B-A$, and
undo the output Gaussian.
This gives \eqref{agmonv4:physical-row}.
For the final assertion take $A=1+C/a$ and $B=3$.
The constants are uniform because $A$ lies in a fixed
compact interval below $3$, and
$e^{aA^2/4}P^{-1/2}\le N(a)$ by
$Pm(1)\asymp\sqrt a$.
The remaining exponential dominates $R^{-1/4}$,
which proves the claim.
\end{proof}

\section{Free-frame rows above the drift scale}
\label{interframev4:section}

Fix $0<\delta_0<\pi/8$ and use the sector in
Theorem~\ref{agmonv4:scalar}. Write
\[
 B_z=\nu I+((1-\nu)z-\mu)\Gamma_z
                         +(1-\nu)a\Gamma_z x\partial_x .
\]
The physical thermal kernel is denoted by
$\Gamma_z^{\rm phys}(x,y)$ and is integrated against $dy$.

\begin{lemma}[A compact integral row and a Gaussian weighted row]
\label{interframev4:kernel}
For $R=|z|\ge C_0a^2$, with $C_0$ sufficiently large,
\[
 B_zY(x)=\nu Y(x)+\int_0^\infty\mathcal F_z(x,y)Y(y)\,dy,
\]
where
\[
 \mathcal F_z=((1-\nu)z-\mu)\Gamma_z^{\rm phys}
                   -(1-\nu)a\partial_y(y\Gamma_z^{\rm phys}).
\]
Uniformly for $x\in[1/2,3/2]$ and $y\ge0$,
\begin{equation}\label{interframev4:globalkernel}
 |\mathcal F_z(x,y)|
 \le C\sqrt R(1+y)^2
       \sqrt{\frac{m(y)}{m(x)}}e^{-c\sqrt R|x-y|}.
\end{equation}
For each fixed $B>3/2$, increasing $C_0$ if necessary,
\begin{equation}\label{interframev4:compact}
 |\mathcal F_z(x,y)|\le C_B\sqrt R e^{-c\sqrt R|x-y|}
       \quad(0\le y\le B),\qquad
 \sup_{x\in[1/2,3/2]}\int_0^B|\mathcal F_z(x,y)|dy\le C_B .
\end{equation}
For each fixed $s\ge0$ one also has
\begin{equation}\label{interframev4:weighted}
 \left(\int_0^\infty
        \frac{(1+y)^{2s}|\mathcal F_z(x,y)|^2}{m(y)}dy\right)^{1/2}
       \le C_s m(x)^{-1/2}R^{1/4}.
\end{equation}
If the integral is restricted to $y\ge B>x$, its right
side gains $C_{B,s}e^{-c\sqrt R(B-x)}$ after reducing $c$.
\end{lemma}

\begin{proof}
The integration-by-parts identity is the one used in
Lemma~\ref{burnlowv4:frame}: the kernel is continuous at
$y=x$, the factor $y$ removes the endpoint term at zero,
and form-domain approximation handles infinity.
The bounds below also establish absolute convergence
for the inputs to which the formula will be applied.

Let $G_z=\widehat\Gamma_z$ be the common-conjugated kernel.
Since the conjugated thermal operator is symmetric under
transposition, its equation in $y$ for $x>0$ is
\[
 -\partial_y^2G_z(x,y)
      +(z+a^2y^2/4-a/2)G_z(x,y)=\delta_x(y),
 \qquad \partial_yG_z(x,0)=0.
\]
We claim the spatial derivative bound
\begin{equation}\label{interframev4:derivative}
 |\partial_yG_z(x,y)|
 \le C\left(1+\frac{a(1+y)}{\sqrt R}\right)
                                      e^{-c\sqrt R|x-y|}.
\end{equation}
To verify it set
$h_y=c_1/(\sqrt R+a(1+y))$.
On an interval of length comparable to $h_y$ about $y$
the potential has modulus at most $C h_y^{-2}$.
Apply Lemma~\ref{local:interval} on this interval, using a right
interval at zero. The jump of $\partial_yG_z$ at $y=x$ has modulus one.
Thus for either one-sided derivative,
\[
 |\partial_y G_z(x,y)|
 \le C h_y^{-1}\sup_{|t-y|\le 2h_y}|G_z(x,t)|
      +C\mathbf 1_{\{|x-y|\le 2h_y\}} .
\]

The Agmon point bound gives
\[
 \sup_{|t-y|\le2h_y}|G_z(x,t)|
       \le CR^{-1/2}e^{-c\sqrt R|x-y|},
\]
after reducing $c$, since $h_y\sqrt R\le c_1$.
If the jump term occurs then
$\sqrt R|x-y|\le C$, so it has the same exponential bound.
This proves \eqref{interframev4:derivative} for $x>0$.
For $x=0$ pass to the limit at each $y>0$ by interior regularity
away from the diagonal, then take the right limit at $y=0$.

The physical kernel is
$\sqrt{m(y)/m(x)}G_z(x,y)$, whose $y$ derivative is
the same Gaussian factor times
$\partial_yG_z-ayG_z/2$.
Insert this and \eqref{interframev4:derivative} into
the exact frame kernel. Since $a\le C\sqrt R$,
the resulting coefficient is bounded by
$C\sqrt R(1+y)^2$, proving
\eqref{interframev4:globalkernel}.
On a fixed compact interval the physical Gaussian
factor costs at most $e^{C_Ba|x-y|}$.
Increasing $C_0$ absorbs it into half of the Agmon
exponent. Integration then proves
\eqref{interframev4:compact}.

For \eqref{interframev4:weighted} the exact common
Gaussian factor cancels the $m(y)$ in the denominator.
The remaining integral is bounded by
\[
 \frac{CR}{m(x)}
       \int_0^\infty(1+y)^{4+2s}
                      e^{-2c\sqrt R|x-y|}\,dy
 \le \frac{C_s R^{1/2}}{m(x)}.
\]
Here $x$ lies in a fixed compact interval and $R\ge1$.
The separated version follows by retaining half of
the exponential before integrating. Taking square roots
proves both assertions.
\end{proof}

\begin{corollary}[The prepared scalar frame row]
\label{interframev4:prepared}
Suppose
$\sup_{[0,3]}|g|\le N(a)$ and
$\|g\|_X\le N(a)P^{-1/2}$.
On the same sector, for $R\ge C_0a^2$,
\[
 \sup_{|x-1|\le C/a}
     (|\Phi_zg(x)|+|B_z\Phi_zg(x)|)\le N(a)/R .
\]
The constants may depend on the fixed $C$ in this
observation interval. The conclusion also applies to
$\Gamma_zg$.
\end{corollary}

\begin{proof}
The scalar Agmon estimate first gives
\begin{equation}\label{interframev4:prepared-compact}
 \sup_{0\le y\le2}|\Phi_zg(y)|\le N(a)/R .
\end{equation}
For its separated tail in
\eqref{agmonv4:physical-row}, choose $A=2$, $B=3$.
The factor $e^aP^{-1/2}$ is at most $e^{Ca}$.
By choosing $C_0$ sufficiently large,
$e^{-c\sqrt R}$ absorbs this factor and the quarter-power
loss, uniformly for $R\ge C_0a^2$.
This proves \eqref{interframev4:prepared-compact}.
Also $\|\Phi_zg\|_X\le N(a)/(R\sqrt P)$ by the global
scalar ordinary estimate.

Set $Y=\Phi_zg$ in the frame identity and split its
integral at $y=2$.
The compact $L^1$ row and \eqref{interframev4:prepared-compact}
bound the first part by $N(a)/R$.
For the second use the separated weighted row:
\[
 \left|\int_2^\infty\mathcal F_z(x,y)Y(y)\,dy\right|
 \le C m(x)^{-1/2}R^{1/4}e^{-c\sqrt R(2-x)}
                         \frac{N(a)}{R\sqrt P}
 \le N(a)/R .
\]
Here $x=1+O(1/a)$, so
$m(x)^{-1/2}/\sqrt P\le N(a)$ and $2-x$ is bounded
below. The direct term $\nu Y(x)$ has the same bound.
This proves the frame assertion.
\end{proof}

\section{Native Green columns in a fixed complex sector}
\label{nativesectorv4:section}

Fix $\nu\in[1/2,1]$. The constants below are uniform on this
interval unless otherwise indicated. There is a fixed
$0<\delta_0\le\pi/32$ for which the statements hold. Set
\[
 \Sigma_{\delta_0}=\{z\ne0:|\arg z|\le\pi/2+\delta_0\},
 \qquad R=|z|,\quad \kappa=\sqrt R/P,
 \quad \alpha=\tfrac12\arg z.
\]
We use $a\asymp\log P$, $0\le\mu\le1$, and
$x(\eta)=1+(\eta-c_0)/P$, where $c_0$ is bounded.
All assertions below concerning the actual profile invoke the
quantitative conclusions of Lemma~\ref{extcutv4:tails}.
In subscripts, $\nu$ and $1$ label the fuel and temperature
equations, respectively. We keep these labels distinct even when
the two diffusivities coincide.

\begin{lemma}[Cold Robin data in a fixed sector]
\label{nativesectorv4:robin}
There are fixed $A_0,C,c>0$ such that the following holds
for sufficiently large $a$. Suppose $z\in\Sigma_{\delta_0}$,
$R\ge A_0a^2$, $b\in[3/4,1]$, and
$0\le E\le\varepsilon_E\le1$ on $[0,b]$.
Let $H_E$ solve
\[
 \nu H_E''-axH_E'=(z-\mu+E)H_E,
 \qquad H_E(0)=1,\quad H_E'(0)=0,
\]
and define $V_E=H_E'/H_E-ax/\nu$. Let $V_\nu$ denote the
same quantity with $E=0$ and let $V_1$ be the logarithmic
derivative of the even solution of $g''+axg'=(z-a)g$.
These logarithmic derivatives are defined on $[0,b]$.
For $j\in\{E,\nu,1\}$ they satisfy
\begin{align}
 |V_j(x)|&\le C\sqrt R,\label{nativesectorv4:cold-size}\\
 \operatorname{Re}V_j(x)&\ge c\sqrt R
       \quad(C_0/\sqrt R\le x\le b),
       \label{nativesectorv4:cold-growth}
\end{align}
where $C_0$ is fixed. In particular
\begin{equation}\label{nativesectorv4:cold-perturbation}
 \sup_{[0,b]}|V_E-V_\nu|\le C\varepsilon_E/\sqrt R,
 \qquad
 \left|\int_0^b
   \frac{g_1(t)H_E(t)}{g_1(b)H_E(b)}E(t)\,dt\right|
       \le C\varepsilon_E/\sqrt R.
\end{equation}
With
\[
 \theta_c=\frac{V_E(b)+ab/(2\nu)}P,
\]
one has
\begin{equation}\label{nativesectorv4:robin-bound}
 |\theta_c|\le C\kappa,\qquad
 \operatorname{Re}(e^{-i\alpha}\theta_c)\ge c\kappa.
\end{equation}
\end{lemma}

\begin{proof}
For $d\in\{1,\nu\}$ write $\lambda_d=z-a-\mu_d$, where
$\mu_1=0$ and $\mu_\nu=\mu$. Multiplication of the
transformed even equation by its complex conjugate gives the
integrated identity of \eqref{outv4:energy}; for $V_E$ the
integrand has the additional nonnegative term $E|g_E|^2$.
Since $\lambda_d$ is not negative real, the identity excludes
zeros. It also puts each $V_j$ in the cone spanned by $1$
and $\lambda_d$. Thus
$\operatorname{Re}V_j\ge-\sin(2\delta_0)|V_j|$ for all
large $a$.

Put $Q_d(x)=(a^2x^2+4d\lambda_d)^{1/2}$ and
$v_{+,d}=(-ax+Q_d)/(2d)$, using the principal square root.
For $0\le x\le1$ and $R\ge A_0a^2$,
$|Q_d|\asymp\sqrt R$ and $\operatorname{Re}Q_d\ge c\sqrt R$.
The exact error equation for $e=V_j-v_{+,d}$ is
\[
 e'=-\left(V_j+\frac{Q_d+ax}{2d}\right)e
          +\frac{av_{+,d}}{Q_d}+\frac{E_j}{d},
 \qquad E_E=E,\quad E_\nu=E_1=0.
\]
Here the last term for $j=E$ is the only change from the
free Riccati equation. Bootstrap $|e|\le B\sqrt R$.
Choose $B$ first sufficiently large, then $\delta_0$
sufficiently small relative to $B$. The cone bound makes
the real part of the parenthesized coefficient at least
$c\sqrt R$. Variation of constants gives the strict estimate
\begin{equation}\label{nativesectorv4:even-root}
 |V_j(x)-v_{+,d}(x)|
 \le C\sqrt R e^{-c\sqrt R x}+C(a+1)/\sqrt R.
\end{equation}
This closes the bootstrap, with constants independent of
$R$. Increase $A_0$, if needed, so that
$\operatorname{Re}v_{+,d}\ge c\sqrt R$ on $[0,1]$.
Then choose $C_0$ sufficiently large in
\eqref{nativesectorv4:even-root}. The remaining error is
$o(\sqrt R)$ as $a\to\infty$. This proves
\eqref{nativesectorv4:cold-size}--\eqref{nativesectorv4:cold-growth}.

The coefficient in the exact equation
\[
 (V_E-V_\nu)'+(ax/\nu+V_E+V_\nu)(V_E-V_\nu)=E/\nu
\]
has real part at least $c\sqrt R$ after $C_0/\sqrt R$.
Before that point it is bounded below by $-C\sqrt R$;
that interval has length $C_0/\sqrt R$. Consequently its
forward integrating factor obeys, for every $0\le t\le x\le b$,
\[
 \left|\exp\left[-\int_t^x
 (as/\nu+V_E(s)+V_\nu(s))\,ds\right]\right|
       \le C e^{-c\sqrt R(x-t)}.
\]
The identical estimate holds with $V_\nu$ replaced by $V_1$.
Integrating the first factor against $E/\nu$ proves the
first assertion of \eqref{nativesectorv4:cold-perturbation};
the second factor is exactly the ratio in that formula.
Finally \eqref{nativesectorv4:even-root} at $b\ge3/4$ gives
\[
 V_E(b)+ab/(2\nu)=Q_\nu(b)/(2\nu)+O((a+1)/\sqrt R).
\]
The argument of $Q_\nu(b)$ lies between $0$ and
$\arg z/2$, up to an error $O(a/R)$, because adding a
nonnegative real number to $4\nu z$ decreases its absolute
argument. Hence its product with $e^{-i\alpha}$ has real
part at least $c\sqrt R$. This proves
\eqref{nativesectorv4:robin-bound}.
\end{proof}

\begin{theorem}[Sector Green columns and Gaussian restoration]
\label{nativesectorv4:green}
Fix $K>0$, put $Z=K\log P$, $J=[-Z,Z]$, and let
$b=x(-Z)$. Suppose $q_\beta$ is bounded and nonnegative on
$[-Z,\infty)$, with
\[
 q_\beta(\eta)\ge c_h>0\quad(h\le\eta\le H),
 \qquad H=\eta(2)=P+c_0,
\]
where $h,c_h$ are fixed and $Z>|h|+2$. Let
$z\in\Sigma_{\delta_0}$, $R\ge A_0a^2$, and suppose
$\theta_c$ satisfies \eqref{nativesectorv4:robin-bound}.
The operator
\begin{equation}\label{nativesectorv4:operator}
 \mathcal F_z=-\partial_\eta^2+q_\beta(\eta)
       +\frac{z-\mu-a/2}{\nu P^2}
       +\frac{a^2x(\eta)^2}{4\nu^2P^2},
 \qquad u'(-Z)=\theta_c u(-Z),
\end{equation}
has a Green kernel $G_z$, symmetric under transposition.
Its common-weight version
\[
 \mathfrak R_z(\eta,y)=
   \exp\{b_0[x(\eta)^2-x(y)^2]\}\,G_z(\eta,y),
 \qquad b_0=\frac{a(1-\nu)}{4\nu},
\]
satisfies, uniformly for $y\in J$,
\begin{align}
 \int_{-Z}^{\infty}(1+x(\eta)^2)
          |\mathfrak R_z(\eta,y)|\,d\eta&\le CZ^2,
             \label{nativesectorv4:L1}\\
 \int_{-Z}^{\infty}(1+x(\eta)^2)
          |\mathfrak R_z(\eta,y)|^2\,d\eta&\le CZ^3.
             \label{nativesectorv4:L2}
\end{align}
These bounds do not require $\operatorname{Re}Q_\beta\ge q_\beta$.
They hold throughout the fixed sector, including
$\operatorname{Re}z$ of size $-R$.
For the actual profile the hypotheses hold after increasing
the fixed logarithmic cut; its physical scalar kernel obeys
$\mathfrak R_z(\eta,y)=\nu P\widehat\Phi_z(x(\eta),x(y))$.
\end{theorem}

\begin{proof}
\emph{Unweighted and point-source energy.}
Multiplication of the form of \eqref{nativesectorv4:operator}
by $e^{-i\alpha}$ gives coercivity for
\[
 \mathcal E[u]=\|u'\|_2^2+\int q_\beta|u|^2
       +\kappa^2\|u\|_2^2
       +\int\frac{a^2x^2}{P^2}|u|^2
       +\kappa|u(-Z)|^2.
\]
Indeed $\operatorname{Re}(e^{-i\alpha}z)=R\cos\alpha$,
$\cos\alpha>2/3$, and the negative constant
$-(\mu+a/2)/(\nu P^2)$ is absorbed by $R/(\nu P^2)$.
The Robin contribution has the positive sign
$\theta_c|u(-Z)|^2$ and is controlled by
\eqref{nativesectorv4:robin-bound}. Lax--Milgram on the
confining form domain gives the inverse and its Green columns.
Transposition symmetry follows from the bilinear Green
identity, since the same Robin condition is imposed on both
arguments.

Set $\ell(t)=1+(h-t)_+$. Anchoring a one-dimensional
trace estimate in $[h,h+1]$, where $q_\beta\ge c_h$, gives
\begin{equation}\label{nativesectorv4:anchored-trace}
 |u(t)|^2\le C\ell(t)
       \int(|u'|^2+q_\beta|u|^2)\le C\ell(t)\mathcal E[u]
       \qquad(-Z\le t\le H-1).
\end{equation}
For $t\ge h$ use a unit interval inside $[h,H]$;
for $t<h$ integrate $u'$ from $t$ to the fixed anchor.
Thus the point source at $y\in J$ has dual energy norm
at most $C\sqrt{\ell(y)}$, and
$\mathcal E[G_z(\cdot,y)]^{1/2}\le C\sqrt{\ell(y)}$.
In particular $|G_z(t,y)|\le C\sqrt{\ell(t)\ell(y)}$
on the logarithmic cut.

\emph{A weight which survives the complex rotation.}
Put $t_y=\max(h,y)$ and choose a fixed sufficiently small
$\gamma>0$. Define a continuous, piecewise smooth weight by
\[
 \phi_y(\eta)=\gamma\min\{(\eta-t_y)_+,H-t_y\}
      +\gamma_\nu a(x(\eta)^2-4)_+,
 \qquad \gamma_\nu=\frac{3-\nu}{16\nu}.
\]
Its two nonzero derivative pieces have disjoint supports.
On $[t_y,H]$, $|\phi_y'|=\gamma$ and the losses are
absorbed by $q_\beta\ge c_h$. For $\eta>H$,
\[
 \phi_y'=2\gamma_\nu ax/P,\qquad
 \frac{|\phi_y'|^2}{a^2x^2/(4\nu^2P^2)}
       =(4\nu\gamma_\nu)^2
       =\left(\frac{3-\nu}{4}\right)^2\le\frac{25}{64}.
\]
To verify the permitted weight rather than appeal to a
real-parameter comparison, write $v=e^{\phi_y}u$.
The derivative portion of the rotated tested form is
\[
 \cos\alpha(|v'|^2-|\phi_y'|^2|v|^2)
   +2\sin\alpha\,\phi_y'\operatorname{Im}(v'\bar v).
\]
Combined with a real potential $W$, its two-by-two quadratic
form is strictly positive whenever
$|\phi_y'|^2<(\cos^2\alpha)W$.
Here $\cos\alpha>2/3>5/8$, so the displayed ratio has a
uniform strict margin for the quadratic confining potential.
The part $z/(\nu P^2)$ continues to contribute a positive
multiple of $\kappa^2|v|^2$. Therefore the weighted form
controls $c\mathcal E[v]$, with a constant independent of
$z,P,y$. The weight and its derivative vanish at $-Z$,
so no additional Robin term occurs.

Use the bounded Lipschitz weight $\min(\phi_y,n)$ first.
Its derivative satisfies the same bounds almost everywhere,
and its value at $y$ is zero. Weak compactness and monotone
convergence as $n\to\infty$ give
\begin{equation}\label{nativesectorv4:weighted-energy}
 \mathcal E[e^{\phi_y}G_z(\cdot,y)]^{1/2}
       \le C\sqrt{\ell(y)}.
\end{equation}
On $t_y\le\eta\le H$, the local unit-interval trace bound
consequently gives
\[
 |G_z(\eta,y)|\le C\sqrt{\ell(y)}
              e^{-\gamma(\eta-t_y)}.
\]
Near $H$ use a unit interval to its left; the change in the
weight over that interval is bounded. On the entire half-line,
$|v(\eta)|^2\le2\|v\|_2\|v'\|_2
\le C\kappa^{-1}\mathcal E[v]$, hence for $\eta\ge H$
\begin{equation}\label{nativesectorv4:far-native}
 |G_z(\eta,y)|\le C\kappa^{-1/2}\sqrt{\ell(y)}
       e^{-\gamma(H-t_y)}
       e^{-\gamma_\nu a(x(\eta)^2-4)}.
\end{equation}

\emph{Restoring the common Gaussian.}
On $[-Z,H]$ the logarithmic derivative of the gauge factor
is $2b_0x/P=O(a/P)$. It is $1+o(1)$ on the logarithmic
cut and costs at most $e^{C(a/P)(\eta-t_y)+CaZ/P}$ to its
right. Thus the hot-barrier decay above remains valid with
$\gamma$ replaced by $\gamma/2$.
For $\eta\ge H$ the exact difference of Gaussian exponents is
\[
 \gamma_\nu-\frac{1-\nu}{4\nu}
       =\frac{3\nu-1}{16\nu}\ge\frac1{16}.
\]
Since $H-t_y\ge P-O(Z)$, $\kappa^{-1/2}\le C\sqrt P$,
and $a\asymp\log P$, \eqref{nativesectorv4:far-native}
therefore gives
\begin{equation}\label{nativesectorv4:far-common}
 |\mathfrak R_z(\eta,y)|\le
       C e^{-cP}e^{-a(x(\eta)^2-4)/16}\qquad(\eta\ge H).
\end{equation}
All polynomial factors in $P,Z$ have been absorbed into
$e^{-cP}$; none has been transferred between inequivalent
Gaussian norms. Integrating the core bound
$C\sqrt{\ell(\eta)\ell(y)}$ on an interval of length $O(Z)$
gives $CZ^2$ in $L^1$ and $CZ^3$ for the squared $L^2$
norm. The hot exponential bound and
\eqref{nativesectorv4:far-common}, with $d\eta=P\,dx$,
add smaller contributions. This proves
\eqref{nativesectorv4:L1}--\eqref{nativesectorv4:L2}.

For the actual profile choose the logarithmic cut so that
its cold $E$ is at most one. Lemma~\ref{nativesectorv4:robin}
verifies the Robin input, and the extended-cut profile lemma
verifies the barrier input. The common-space scalar inverse
exists in this entire sector by Theorem~\ref{agmonv4:scalar}.
Its uniqueness
identifies the cut Green branch with the common-space scalar
inverse on compactly supported inputs; the exact gauge
calculation gives the final identity stated in the theorem.
\end{proof}

\section{Complex neighborhoods above the squared drift scale}
\label{sectorcoupledv4:section}

Use the sector and notation of Section~\ref{nativesectorv4:section},
and fix $\nu\in[1/2,1)$. The angle may be decreased once;
it is then independent of the profile parameter and of $z$.

\begin{lemma}[Outer coefficient in the wider sector]
\label{sectorcoupledv4:outer}
For a sufficiently large fixed $A_0$, uniformly for
$z\in\Sigma_{\delta_0}$ and $R=|z|\ge A_0a^2$, the
exact outer coefficient of Theorem~\ref{outv4:theorem} is
well defined, holomorphic, and satisfies
\[
 c_\nu\le |c_{\rm out}(z)|\le C_\nu.
\]
For $3/4\le x\le5/4$ its defining logarithmic derivatives
satisfy
\[
 |V_1(x)|+|V_\nu(x)|+|U(x)|\le C\sqrt R,
 \qquad |V_1(x)-U(x)|\ge c\sqrt R.
\]
For all $x\ge3/4$ one has
$|U(x)|\le C(ax+\sqrt R+x^{-1})$.
\end{lemma}

\begin{proof}
The even-root estimate \eqref{nativesectorv4:even-root}
holds on $[0,5/4]$ after increasing $A_0$ by a fixed factor.
In particular, with $\lambda=z-a$,
\[
 V_d(1)=\frac{-a+(a^2+4d\lambda_d)^{1/2}}{2d}
       +O(a/\sqrt R)+O(\sqrt R e^{-c\sqrt R}),
 \quad \lambda_1=\lambda,\quad\lambda_\nu=\lambda-\mu.
\]
For the recessive solution use
$Y(x)=U(z/(2a),1/2,ax^2/2)$, where $U$ here is Kummer's
standard function, and then set $g_-=e^{-ax^2/2}Y$.
The defining large-argument asymptotic and its differentiated
expansion give, for each fixed $a,z$,
\[
 Y(x)=(ax^2/2)^{-z/(2a)}(1+O(x^{-2})),\qquad
 Y'/Y=-z/(ax)+O(x^{-3})\quad(x\to\infty).
\]
These fixed-parameter formulas hold for every complex
$z/(2a)$ by \cite[eqs.~(13.2.6) and (13.7.3)]{DLMF}.

The transformed integrated energy identity on $[x,\infty)$
excludes a zero of $g_-$ because $\lambda$ is not negative
real. With
$Q(x)=(a^2x^2+4\lambda)^{1/2}$,
$v_-=(-ax-Q)/2$, and $e_-=g_-'/g_--v_-$, the exact equation is
\[
 e_-'=(Q-e_-)e_--av_-/Q.
\]
The fixed-parameter asymptotic starts the backward bootstrap
$|e_-|\le\varepsilon|Q|$ at infinity. Since
$\operatorname{Re}Q\ge c|Q|\ge c(ax+\sqrt R)$,
backward variation of constants gives
\[
 |e_-(x)|\le C a\int_x^\infty
       e^{-c\int_x^t(as+\sqrt R)\,ds}\,dt
       \le C/x\qquad(x\ge3/4).
\]
For large $a$ this is a strict improvement of the bootstrap,
so continuation proves the bound on the whole interval.
Consequently $V_1(1)-U(1)=Q(1)+O(1)$.

The exact root-difference identity \eqref{outv4:Delta}
is purely algebraic and remains valid in this sector.
It gives $|\Delta|\asymp_\nu\sqrt R$ when $R\ge A_0a^2$.
The numerator error is bounded by
$C(a+\mu)/\sqrt R+C\sqrt R e^{-c\sqrt R}$, which is
$o(\sqrt R)$ uniformly. Division by $Q(1)+O(1)$ proves
the assertion. Nonvanishing solutions and their Wronskians
depend holomorphically on $z$; the choice of the recessive
branch changes neither logarithmic derivative nor ratio.
\end{proof}

\begin{theorem}[Coupled sector reduction]
\label{sectorcoupledv4:reduction}
There is a sufficiently large fixed $A_0$ such that,
for all sufficiently large profile parameters,
\begin{equation}\label{sectorcoupledv4:region}
 z\in\Sigma_{\delta_0},\qquad
 A_0a^2\le R=|z|\le P^2a^{-12}
\end{equation}
implies
\begin{align}
 \|\check S_z-S_0-c_{\rm out}(z)
              w\langle\vartheta w,\cdot\rangle\|
     &\le Ca^{-4}+N(a)/P,
               \label{sectorcoupledv4:error}\\
 \|(I-\check S_z)^{-1}\|&\le C_\nu.
               \label{sectorcoupledv4:inverse}
\end{align}
In particular the coupled resolvent exists throughout this sector.
\end{theorem}

\begin{proof}
The algebraic cut decomposition of
Theorem~\ref{transv4:theorem} is an identity for every $z$
where its scalar factors are defined. The global sector
scalar theorem, Theorem~\ref{agmonv4:scalar}, gives those
factors and the same bounds
$|\widehat\Gamma|+|\widehat\Phi|\le CR^{-1/2}$.
The bracket and omitted-reaction-tail estimates consequently
remain
\[
 |\widehat{\Gamma(I-E\Phi)}|
   \le C(R^{-1/2}+P^2R^{-3/2}),\qquad
 \|\check S-\chi\check S\chi\|_{\rm HS}
   \le CP^3\sqrt{\text{omitted reaction mass}}.
\]
Fix a sufficiently large logarithmic cut $Z=K\log P$.
One may first restrict reaction multipliers to $|\eta|\le Z/4$;
the displayed tail estimate makes this error $P^{-10}$ by
increasing the fixed $K$. The native cut remains at $-Z$,
and all coefficient comparisons are made on $[-Z,Z]$.
This separation ensures exponential smallness whenever a
Green-identity integration leaves the coefficient-comparison
interval on its hot side. It does not change the exact cut
identity.

Put $\kappa=\sqrt R/P\le a^{-6}$ and
$\delta=N_K(a)/P$. Lemma~\ref{nativesectorv4:robin}
gives the actual cold data, with arbitrarily small errors
relative to the free data. Theorem~\ref{nativesectorv4:green}
replaces the real-part Kato estimate by
\[
 \int(1+x(t)^2)|\mathfrak R_z(t,y)|\,dt\le CZ^2,
 \qquad
 \int(1+x(t)^2)|\mathfrak R_z(t,y)|^2\,dt\le CZ^3.
\]
These estimates include the common Gaussian weight.

For clarity, the elementary bounds needed in the native
Green identity are
\[
 \|wG_z(\cdot,t)\|_{L^2(|\eta|\le Z/4)}
       \le C\sqrt{1+(-t)_+}\quad(-Z\le t\le Z),
 \quad |G_z(-Z,-Z)|\le CZ,
\]
with the hot-side exponential bounds proved in
\eqref{nativesectorv4:weighted-energy}.
They follow by transposition symmetry and the anchored
point-source estimate, since
$\int w^2(1+|\eta|)\,d\eta<\infty$ for the ideal profile.
For the limiting Green kernel $R_0$ its explicit product
formula gives $\|R_0(t,\cdot)w\|\le C$ for $t\le0$
and exponential decay for $t\ge0$. These estimates bound
all integrals in the same Green identity as before.
The Robin difference is $O(\kappa)$; its operator contribution
is at most $C\kappa\sqrt Z$, and its boundary-row contribution
at most $C\kappa Z$. The spectral and confining potential
difference is at most
$C\kappa^2(1+x(t)^2)$; integration against the preceding
columns costs at most $CZ^3$. The coefficient difference
$q_\beta-q$ gives $N(a)/P$ on the comparison interval,
and the exponentially weighted outside contribution is
$P^{-10}$. Hence
\begin{align*}
 \|w(G_z-R_0)w\|&\le
      C(\delta+\kappa\sqrt Z+\kappa^2Z^3+P^{-10}),\\
 \|(G_z(-Z,\cdot)-R_0(-Z,\cdot))w\|&\le
      C(\delta+\kappa Z+\kappa^2Z^3+P^{-10}).
\end{align*}
The common/native factor changes by $O(aZ/P)$ on the
logarithmic cut, and replacing $w$ by $w_\beta$ costs
$N(a)/P$.

Lemma~\ref{sectorcoupledv4:outer} gives the unchanged
$O(\sqrt R)$ logarithmic-derivative bounds near $x=1$.
Their Riccati equations give $O(R)$ derivative bounds.
Thus the exact cold coefficient $\widehat c$ differs from
$c_{\rm out}(z)$ by $O(\kappa Z)+P^{-9}$, and the
normalized factor $Y\sqrt m$ changes by $O(\kappa Z)$
across the cut. The remaining thermal derivative kernel
satisfies
\[
 |\widehat k_z(x(\eta),t)|
   \le CR^{-1/2}(R+a^2t^2)
   \le C\sqrt R(1+t^2),\qquad t\ge x(-Z),
\]
by the exact differentiated free Green formula and the
recessive estimate in Lemma~\ref{sectorcoupledv4:outer}.
Its integral against the restored native column, with the
exact prefactor $(1-\nu)/(\nu P)$, is therefore bounded
by $C\kappa Z^2$.

Combining these estimates yields
\[
 \|\check S-S_0-c_{\rm out}w\langle\vartheta w,\cdot\rangle\|
 \le C(\delta+\kappa Z^2+\kappa^2Z^3+P^{-2}).
\]
This is \eqref{sectorcoupledv4:error}, since $Z=O(a)$ and
$\kappa\le a^{-6}$. The outer coefficient is bounded above
and away from zero by Lemma~\ref{sectorcoupledv4:outer}.
The exact rank-one inverse formula and a Neumann perturbation
prove \eqref{sectorcoupledv4:inverse}. The exact coupled
resolvent reconstruction then proves resolvent existence.
\end{proof}

For $2A_0a^2\le|z|\le P^2/(2a^{12})$ and $|\arg z|\le\pi/2+\delta_0/2$, discs of radius $c|z|$ lie in \eqref{sectorcoupledv4:region}. Cauchy estimates on these discs apply to each operator norm bounded throughout the wider sector.

\section{Burning-source rows on intermediate complex neighborhoods}
\label{burninterv4:section}

Keep $\nu\in[1/2,1)$ fixed. Write
$\mathcal R(z)=(z-\mathcal L)^{-1}$ and
$C_rh=(-1,\nu^{-1})\sqrt E\,h$.
The pin satisfies $|\ell U|\le CP^{-1}\sup_{I_M}|U|$,
where $I_M=\{x:|c_0+P(x-1)|\le M\log P\}$, and
\[
 \|U\|_{Y_0}=\sup_{I_M}|U|
        +a^{-1/4}\|\sqrt E\,U_u\|_X.
\]
A polynomial $N(a)$ below may increase from line to line;
it does not depend on $z$ or $P$ except through $a$.

\begin{lemma}[Scalar burning columns and the free frame]
\label{burninterv4:scalar}
On the wider sector $z\in\Sigma_{\delta_0}$, uniformly for
$A_0a^2\le R=|z|\le C_*P^2$ with any fixed $C_*$,
\begin{align}
 \|\Phi_z\sqrt E\|&\le CR^{-1/2},&
 \|\sqrt E\Phi_z\sqrt E\|&\le C,
                  \label{burninterv4:energy-E}\\
 \|\Phi_z\sqrt r\|_{\rm HS}&\le N(a)R^{-1/2},&
 \|\sqrt E\Phi_z\sqrt r\|_{\rm HS}&\le N(a),
                  \label{burninterv4:energy-r}\\
 \sup_{I_M}(|\Phi_z\sqrt E h|+|B_z\Phi_z\sqrt E h|)
      &\le N(a)\|h\|_X,\label{burninterv4:local-E}\\
 \sup_{I_M}(|\Phi_z\sqrt r h|+|B_z\Phi_z\sqrt r h|)
      &\le N(a)\|h\|_X.\label{burninterv4:local-r}
\end{align}
The free frame $B_z=\Gamma_z(z-\mathcal A_\nu-\mu)$
is bounded on $X$, and
\begin{equation}\label{burninterv4:feedback}
 \|\sqrt r B_z\Phi_z\sqrt E\|\le N(a).
\end{equation}
The estimates hold on any fixed wider logarithmic output
interval after changing $N$.
\end{lemma}

\begin{proof}
The common scalar rotated form of
Theorem~\ref{agmonv4:scalar} controls
$Q+\|\sqrt E u\|^2+R\|u\|^2$. Applying the adjoint
energy estimate to $\Phi_z^*$ gives
$\|\Phi_z\sqrt E\|\le CR^{-1/2}$; testing the equation
with source $\sqrt E h$ gives the second assertion in
\eqref{burninterv4:energy-E} by Cauchy--Schwarz and
absorption of $\|\sqrt E u\|\|h\|$.

Choose logarithmic cuts sufficiently wide compared with
$I_M$. The established pointwise tail bounds permit us,
with an arbitrarily small $P^{-A}$ operator error, to
restrict $\sqrt r$ to a fixed logarithmic interval and
to discard $\sqrt E$ on the cold side of a larger cut
$x_c=x(-Z)$. The scalar norm and global point/row bounds
make these errors negligible in every estimate below.
For example the local scalar error is bounded by
$N(a)\sqrt P R^{-3/4}P^{-A}$; its energy error is
$CR^{-1/2}P^{-A}$. For the corresponding frame error,
$B_z$ preserves the Gaussian first-derivative norm with
uniform bound, by its even-Hermite formula and
$|z+2an|\ge c(R+an)$. The scalar energy estimate and the
half-line Sobolev bound then give the same negligible
local error after multiplication by $N(a)\sqrt P$.
All cut powers can therefore be chosen before taking $a$
large.

For a retained source point $y$ in the logarithmic interval,
Theorem~\ref{nativesectorv4:green} gives
$|\widehat\Phi_z(y,y)|\le N(a)/P$. The point-source
version of the common rotated form consequently gives
\[
 R\int|\widehat\Phi_z(x,y)|^2\,dx
       +\int E(x)|\widehat\Phi_z(x,y)|^2\,dx
       \le C|\widehat\Phi_z(y,y)|\le N(a)/P.
\]
Integrate against $r(y)\,dy$. The profile bound
$\int r(y)\,dy\le CP$ proves
\eqref{burninterv4:energy-r} on retained columns.
For the omitted columns the global point-source bounds
and arbitrarily small reaction mass give the same result.
For both scalar columns the same form estimates control
$\|(\sqrt m\,Y)'\|_2$ and $a\|xY\|_X$, hence
$\|Y'\|_X\le N(a)\|h\|_X$. Applying \eqref{centralspacev4:trace}
gives the local bounds on every fixed logarithmic strip,
including the cut $x_c$.

It remains to estimate the frame without losing the
burning structure. For either
$Y=\Phi_z\sqrt E h$ or $Y=\Phi_z\sqrt r h$, the preceding
bounds give, for $\|h\|=1$,
\[
 \|\sqrt E Y\|_X\le N(a),\qquad
 \sup_{I_K\cup\{x_c\}}|Y|\le N(a),
 \qquad \|Y\|_X\le N(a)R^{-1/2}.
\]
After discarding the small cold input, $Y$ is exactly
homogeneous on $[0,x_c]$, with its Neumann condition at
zero. Hence $Y(y)=Y(x_c)H_E(y)/H_E(x_c)$ there.
The proof of Lemma~\ref{nativesectorv4:robin} gives
\[
 |H_E(y)/H_E(x_c)|\le C e^{-c\sqrt R(x_c-y)},
               \qquad 0\le y\le x_c;
\]
the possible initial interval of length $C/\sqrt R$
only changes the constant.

Use the representation in Lemma~\ref{interframev4:kernel},
in which the factor $y$ in $y\Gamma_z^{\rm phys}$ removes the
boundary term at zero. Choose $A_0$ large enough for that lemma.
Let $x_h=x(h_1)$ with $h_1$ fixed sufficiently far on the hot side.
On $[0,x_h]$ the cold comparison and the local bound give
$|Y|\le N(a)$. Thus \eqref{interframev4:compact} bounds this
part of the integral by $N(a)$. On $[x_h,\infty)$ we have
$E(y)\ge cP^2/(1+y)^2$, so
$\|Y/(1+y)\|_{X(y\ge x_h)}\le N(a)/P$.
Using \eqref{interframev4:weighted} with $s=1$ yields
\[
 \int_{x_h}^\infty|\mathcal F_z(x,y)Y(y)|\,dy
 \le C m(x)^{-1/2}R^{1/4}N(a)/P
 \le N(a)R^{1/4}/\sqrt P\le N(a),
\]
since $R\le C_*P^2$. Together with $\nu Y(x)$ this proves
\eqref{burninterv4:local-E}--
\eqref{burninterv4:local-r}.

Finally apply the local frame bound on a sufficiently
wide logarithmic interval containing the reaction mass.
The exact profile identity $\int rm=2a\int m$ bounds
its weighted reaction norm by a polynomial in $a$.
Outside that interval the pointwise bound
$\sqrt r\le P^{-A}$ and the ordinary bound
$\|B_zY\|_X\le C\|Y\|_X$ control the remainder.
This proves \eqref{burninterv4:feedback}.
\end{proof}

\begin{theorem}[Intermediate burning bounds and spectral derivatives]
\label{burninterv4:theorem}
On the region \eqref{sectorcoupledv4:region},
\begin{align}
 \|\mathcal R(z)C_r\|_{X\to X^2}
       &\le N(a)R^{-1/2},\label{burninterv4:ambient}\\
 \|\mathcal R(z)C_r\|_{X\to Y_0}
       &\le N(a),&
 \|\ell\mathcal R(z)C_r\|&\le N(a)/P.
                  \label{burninterv4:mixed}
\end{align}
Let $Q_c=I-\Pi_s-\Pi_{\rm amp}$ be the joint central
complement, defined by a circle $|w|=\rho a$ with
$0<\rho\le1/32$. The same estimates hold with
$\mathcal R(z)C_r$ replaced by $\mathcal R(z)Q_cC_r$.
On the smaller sector and radius range specified after
Theorem~\ref{sectorcoupledv4:reduction}, for every fixed
integer $j\ge0$ these estimates hold for $\partial_z^j$
with the extra factor $j!C^jR^{-j}$.

For the filtered outputs
\[
 k(z)=\frac P{z+P}\ell\mathcal R(z)Q_cC_r,
 \quad W(z)=\mathcal R(z)Q_cC_r-k(z)F_a,
 \quad v(z)=zk(z),
\]
where $\|F_a\|_{Y_0}\le N(a)P$, one has
\[
 \|\partial_z^j W(z)\|_{X\to Y_0}
   +\|\partial_z^j k(z)\|
   +\|\partial_z^j v(z)\|
       \le j!C^jN(a)R^{-j}.
\]
These are actual complex-neighborhood estimates, with the
burning cancellation retained before taking norms.
\end{theorem}

\begin{proof}
For $Y=\Phi_z\sqrt E h$ set
\[
 p=\nu^{-1}(I-S_z)^{-1}\sqrt r B_zY.
\]
The exact coupled burning reconstruction is
\[
 u=-Y-\nu\Phi_z\sqrt r\,p,\qquad
 v=\nu^{-1}B_zY+B_z\Phi_z\sqrt r\,p.
\]
By Theorem~\ref{sectorcoupledv4:reduction} and
\eqref{burninterv4:feedback}, $\|p\|\le N(a)\|h\|$.
Lemma~\ref{burninterv4:scalar} now gives all of
\eqref{burninterv4:ambient}--\eqref{burninterv4:mixed},
including the weighted fuel part of $Y_0$.

For $|w|=\rho a$ and $R\ge A_0a^2$ the exterior estimate in
\eqref{frozen:circle} costs $O(a/R)$. By Theorem~\ref{burnlowv4:theorem},
the contribution of $\mathcal R(z)(I-Q_c)C_r$ is bounded by
$N(a)a^{1/2}/R$ in the ambient space, $N(a)a/R$ in $Y_0$ and
$N(a)a/(PR)$ for the pin. Each is within the asserted bound.

Every point of the smaller sector/radius region has a
disc of radius $cR$ contained in the wider region, with
comparable spectral modulus. Holomorphy and Banach-valued
Cauchy estimates give the derivative assertions for the
unfiltered rows. Finally
$|z+P|\ge c(P+R)$ on the whole wider sector. The pin bound
therefore gives $|k|\le N(a)/(P+R)$ and
$|zk|\le N(a)R/(P+R)$; its product with $F_a$ has
$Y_0$ norm at most $N(a)P/(P+R)$.
The same sectorial Cauchy argument, applied to these
already bounded filtered rows, proves the last assertion.
\end{proof}

\section{Burning rows between the low circle and squared drift scale}
\label{burntransitionv4:section}

Use the burning source, observation, and pin of
Section~\ref{burninterv4:section}. Fix $A_*>0$ and
$0<c_{\rm strip}\le1/32$.

\begin{lemma}[The frame estimate on the drift transition]
\label{burntransitionv4:scalar}
For sufficiently large fixed $M$, uniformly on
\begin{equation}\label{burntransitionv4:wide}
 \operatorname{Re}z\ge-c_{\rm strip}a,
 \qquad Ma\le R=|z|\le2A_*a^2,
\end{equation}
all conclusions of Lemma~\ref{burninterv4:scalar} hold,
with $N(a)$ in place of any fixed constant when necessary.
In particular, both local frame columns are bounded by
$N(a)$, and
$\|\sqrt r B_z\Phi_z\sqrt E\|\le N(a)$.
\end{lemma}

\begin{proof}
The scalar global rotated-form bounds hold in this region
by Lemma~\ref{greenV4:scalar}. The native logarithmic-cut
Green estimates and their actual Robin conditions were
proved in Theorem~\ref{transv4:theorem}. In particular,
$|G_z(\eta,\eta)|\le CZ$ and
$\operatorname{Re}\langle\mathcal F_z u,u\rangle$
controls $\|u'\|^2+\int q_\beta|u|^2$.
The latter follows from the positive native real potential
and $\operatorname{Re}\theta_c\ge ca/P$; here we are
within the original strip where that argument applies.
The scalar and point-source energy arguments in
Lemma~\ref{burninterv4:scalar} therefore give
\[
 \|\Phi\sqrt E\|\le CR^{-1/2},\quad
 \|\sqrt E\Phi\sqrt E\|\le C,\quad
 \|\Phi\sqrt r\|_{\rm HS}\le N(a)R^{-1/2},\quad
 \|\sqrt E\Phi\sqrt r\|_{\rm HS}\le N(a).
\]
The same estimates on the physical derivatives and
\eqref{centralspacev4:trace} give the local bounds $N(a)$
for $\Phi\sqrt E$ and $\Phi\sqrt r$, also at $b=x(-Z)$.
We discard the multiplier tails as in that lemma.
The Hermite formula bounds $B_z$ on $X$ and on the
Gaussian first-derivative seminorm uniformly in
\eqref{burntransitionv4:wide}.

Only the local frame estimate requires a new argument;
a fixed-sector estimate above $a^2$ must not be invoked
below its range. Let $Y$ be either retained scalar column
$\Phi\sqrt E h$ or $\Phi\sqrt r h$, with $\|h\|=1$.
It is homogeneous for $0\le y\le b$, and
$Y(y)=Y(b)H_E(y)/H_E(b)$ there.
The even transformed energy identities put
$V_1$ and $V_E$ in cones with excess angle at most $Ca/R$.
Their Riccati bounds on $[0,b]$ give
\[
 |V_j(y)|\le C(ay+\sqrt R),\qquad
 \operatorname{Re}V_j(y)
       \ge-C\frac aR(ay+\sqrt R),\quad j=1,E.
\]
For $M$ large the logarithmic derivative of the product
$g_1H_E$ consequently has real part at least
\[
 \operatorname{Re}(V_1+V_E+ay/\nu)
       \ge cay-Ca/\sqrt R.
\]
Since $b\ge3/4$, integration from $y$ to $b$ shows,
for all sufficiently large $a$,
\begin{equation}\label{burntransitionv4:cold-product}
 \left|\frac{g_1(y)H_E(y)}{g_1(b)H_E(b)}\right|
       \le C e^{-ca(b-y)},\qquad 0\le y\le b.
\end{equation}
The same estimate without $g_1$ also holds. This step
retains the two cold factors together; bounding them
separately would introduce an unnecessary exponential
loss for some complex parameters.

Use the exact physical frame kernel $F_z$ from
Lemma~\ref{burninterv4:scalar}. For $x\in I_M$ and
$y\le b$, its free Green factor separates as
\[
 \Gamma_z^{\rm phys}(x,y)
       =\Gamma_z^{\rm phys}(x,b)\,g_1(y)/g_1(b).
\]
The local Wronskian estimate in the outer theorem gives
$|\Gamma_z^{\rm phys}(x,b)|\le C/a$; ratios across
the logarithmic physical interval are bounded because
$|V_1|+|U|=O(a)$ there and its length is $O(Z/P)$.
Moreover the differentiated-frame coefficient is bounded
by $C(R+a^2y^2+a\sqrt R\,y+a)\le Ca^2$.
Thus \eqref{burntransitionv4:cold-product} gives
\[
 \left|\int_0^bF_z(x,y)Y(y)\,dy\right|
       \le Ca|Y(b)|\int_0^b e^{-ca(b-y)}\,dy
       \le N(a).
\]
This is the required cancellation between the cold
integration length and frame amplitude.

For the hot row, the recessive derivative satisfies
\[
 U(y)+ay/2=-\tfrac12\sqrt{a^2y^2+4(z-a)}+O(y^{-1}),
                  \qquad y\ge3/4.
\]
Throughout \eqref{burntransitionv4:wide}, the principal
square root has real part at least $cay$ on this interval.
Hence the common thermal kernel satisfies
\[
 |\widehat\Gamma_z(x,y)|\le
    \frac C a e^{-ca(y^2-x^2)}\quad(y\ge x,\ x\in I_M),
\]
with a possibly smaller positive $c$; on the short interval
$x_h\le y\le x$ it is bounded by $C/a$.
Combining this with the exact frame coefficient and
$R\le2A_*a^2$ gives
\[
 \left\|\frac{(1+y)F_z(x,y)}{\sqrt{m(y)}}
                          \right\|_{L^2(y\ge x_h)}
       \le N(a)\sqrt P\,\sqrt a.
\]
Here $x_h=x(h_1)$ is a fixed sufficiently hot inner level.
The established hot lower bound
$E(y)\ge cP^2/(1+y)^2$ and scalar energy give
$\|Y/(1+y)\|_{X(y\ge x_h)}\le N(a)/P$.
Their pairing is $N(a)\sqrt{a/P}$, hence at most $N(a)$.
On $[b,x_h]$ the frame is bounded by $Ca$ and the scalar
column by $N(a)$, so its contribution is $N(a)aZ/P$.
Together with the direct term $\nu Y(x)$ these estimates
prove both local frame bounds. Finally integrate their
squares against $rm$ on a wide logarithmic interval,
using $\int rm=2a\int m$, and use the pointwise reaction
tail and ordinary frame bound outside it. This proves
$\|\sqrt r B_z\Phi_z\sqrt E\|\le N(a)$.
\end{proof}

\begin{theorem}[Transition burning rows and polynomial Cauchy loss]
\label{burntransitionv4:rows}
For a sufficiently large fixed $B$ and all sufficiently
large profiles, on
\[
 \operatorname{Re}z\ge-\tfrac12c_{\rm strip}a,
 \qquad Ba\le R=|z|\le A_*a^2,
\]
one has, for $j=0,1,2$,
\begin{align*}
 \|\partial_z^j[\mathcal R(z)Q_cC_r]\|_{X\to X^2}
       &\le N(a)R^{-j-1/2},\\
 \|\partial_z^j[\mathcal R(z)Q_cC_r]\|_{X\to Y_0}
       &\le N(a)R^{-j},\\
 \|\partial_z^j[\ell\mathcal R(z)Q_cC_r]\|
       &\le N(a)P^{-1}R^{-j}.
\end{align*}
The same estimates hold without $Q_c$, and the filtered
row $(W,k,v)$ of Theorem~\ref{burninterv4:theorem} obeys
$N(a)R^{-j}$ in $Y_0\times\mathbb C^2$.
Here $Q_c$ is the joint central complement, and the same
polynomial can be chosen for all three displayed orders.
\end{theorem}

\begin{proof}
On the larger region \eqref{burntransitionv4:wide},
Theorem~\ref{transv4:theorem} gives
$\|(I-S_z)^{-1}\|\le Ca^2$.
Inserting Lemma~\ref{burntransitionv4:scalar} into the
exact burning reconstruction from
Theorem~\ref{burninterv4:theorem} gives its unprojected
ambient, mixed, and pin bounds for $j=0$, with a polynomial
$N(a)$. As in Theorem~\ref{burninterv4:theorem}, \eqref{frozen:circle}
bounds the central terms by $N(a)a^{1/2}/R$, $N(a)a/R$ and
$N(a)a/(PR)$, respectively. These suffice throughout
\eqref{burntransitionv4:wide}, where $R\ge Ma$.
The rational filter is bounded on the whole wider region
because $|z+P|\ge c(P+R)$ and $\|F_a\|_{Y_0}\le N(a)P$.
Thus its $j=0$ estimate also follows.

Take $B>2M$. Every point of the stated smaller region has
a disc of radius $c a$, with fixed $c>0$, contained in
\eqref{burntransitionv4:wide}; enlarge the harmless upper
constant there if necessary. Cauchy's formula initially
gives the factor $C_j a^{-j}$. Since $R\le A_*a^2$,
\[
 a^{-j}\le A_*^j a^j R^{-j}\qquad(j=0,1,2).
\]
The factor $a^j$ is absorbed into one fixed polynomial
$N(a)$ for these three orders.
\end{proof}

\section{The complete compact low-frequency burning band}
\label{burncompactv4:section}

\begin{corollary}[A compact thin strip with genuine neighborhoods]
\label{burncompactv4:rows}
Fix $B>1$, choose $0<\rho\le1/32$, and then fix
$0<\gamma<\min(\rho/16,c_{\rm strip}/8)$.
Let $Q_c=I-\Pi_s-\Pi_{\rm amp}$. For all sufficiently
large profiles, throughout a neighborhood of fixed width
$c a$ of
\[
 \{z:|\operatorname{Re}z|\le\gamma a,\quad|\operatorname{Im}z|\le Ba\},
\]
the reduced burning row and its filter are holomorphic.
For $j=0,1,2$ on this thin strip one has
\begin{align*}
 \|\partial_z^j[\mathcal R(z)Q_cC_r]\|_{X\to X^2}
       &\le N(a)a^{-j-1/2},\\
 \|\partial_z^j[\mathcal R(z)Q_cC_r]\|_{X\to Y_0}
       &\le N(a)a^{-j},\\
 \|\partial_z^j[\ell\mathcal R(z)Q_cC_r]\|
       &\le N(a)P^{-1}a^{-j}.
\end{align*}
The $j$th derivative in $z$ of the filtered row $(W,k,v)$ in
Theorem~\ref{burninterv4:theorem} has norm at most
$N(a)a^{-j}$ in $Y_0\times\mathbb C^2$.
The constant $c>0$ and polynomial $N$ may depend on the
fixed $B,\rho,\gamma$.
\end{corollary}

\begin{proof}
Consider the compact set
\[
 \mathcal K=\{\zeta:-2\gamma\le\operatorname{Re}\zeta\le2\gamma,
          \ \rho/8\le|\zeta|\le B+1\}.
\]
It lies in the scalar strip and stays a fixed distance
from zero and from the two frame roots tending to $1,2$.
Theorem~\ref{lowv4:theorem} therefore gives the same
polynomial Birman--Schwinger inverse as on the fixed low
circle. The scalar common inverse and point/row bounds
are respectively $C/a$, $Ca^{-1/2}$, and $Ca^{-3/4}$,
uniformly on this compact set. The actual native cut has
$\operatorname{Re}\theta_c\ge ca/P$ and positive native
real potential, exactly as in the low-annulus proof.

For $z/a\in\mathcal K$ the Kummer parameter $z/(2a)$ stays in
a compact set disjoint from the nonpositive integers. The coefficient
$1/\Gamma(z/(2a))$ is bounded away from zero, and only the value
of the even solution at the cut occurs in the denominator.
Thus the uniform estimates following \eqref{prelowv4:local-amplitude}
apply. Lemmas~\ref{burnlowv4:scalar} and~\ref{burnlowv4:frame} and the
reconstruction in Theorem~\ref{burnlowv4:theorem} give the three
unprojected bounds for $j=0$.

For $z/a\in\mathcal K$, \eqref{frozen:circle} on $|w|=\rho a/16$
preserves those bounds for the central contribution, since
$|z-w|\ge\rho a/16$. The interior estimate of
Theorem~\ref{burnlowv4:theorem} applies for $|z|\le\rho a/2$.
The two regions overlap and cover a neighborhood of width $ca$
of the stated strip, disjoint from the frame roots.

The filter has no additional pole there because
$|z+P|\asymp P$, and its $j=0$ bounds follow from
$\|F_a\|_{Y_0}\le N(a)P$ and the pin gain $P^{-1}$.
Finally discs of radius $ca$ contained in the proved
neighborhood give all first and second derivative bounds
by Banach-valued Cauchy estimates.
\end{proof}

\section{Prepared rows through the intermediate frequencies}
\label{preinterv4:section}

Use the prepared source unit ball specified by
\eqref{prelowv4:inputs}, with fixed $H\ge6$, $J$, and $K_g$.
All estimates below are operator estimates on this unit ball:
the same polynomial $N(a)$ works for every source in it.
In particular no preparation property is asserted for $Q_cg$.
The projections and filtered outputs are
\[
 Q_c=I-\Pi_s-\Pi_{\rm amp},\qquad
 k_z=\frac P{z+P}\ell\mathcal R(z)Q_cg,\qquad
 W_z=\mathcal R(z)Q_cg-k_zF_a,\qquad v_z=zk_z .
\]
Here $\mathcal R(z)=(z-\mathcal L)^{-1}$ and
$Q_p=I-F_a\ell$, with $\ell F_a=1$.

\begin{lemma}[Prepared amplitudes and the ambient gain]
\label{preinterv4:ambient}
On the wider sector of Theorem~\ref{sectorcoupledv4:reduction},
with $A_0$ increased by a fixed factor if necessary,
\begin{equation}\label{preinterv4:region}
 A_0a^2\le R=|z|\le P^2a^{-12},
\end{equation}
the unprojected response $U=(u,v)=\mathcal R(z)g$ satisfies
\begin{align}
 \|U\|_{X^2}&\le \frac{N(a)}{R\sqrt P},
                  \label{preinterv4:ambient-est}\\
 \sup_{I_K}|U|&\le \frac{N_K(a)}R,
                  \label{preinterv4:local}\\
 |\ell U|&\le\frac{N(a)}{PR}.
                  \label{preinterv4:phase}
\end{align}
The local bound holds for every fixed logarithmic width $K$.
It also holds on the two adjoining physical intervals of
length $c/\sqrt R$, with any fixed $c>0$, after increasing
the polynomial.
\end{lemma}

\begin{proof}
Write $\mathcal K=B_z\Phi_z=\Gamma_z(I-E\Phi_z)$ and set
\[
 v_0=\Gamma_zg_v+\nu^{-1}(\Gamma_z-\mathcal K)g_u,\qquad
 h=(I-S_z)^{-1}\sqrt r\,v_0.
\]
The direct scalar/frame estimate of
Corollary~\ref{interframev4:prepared} gives $|v_0|\le N/R$
on $|x-1|\le C/a$; its ordinary norm is at most
$N/(R\sqrt P)$ by the scalar and free-frame bounds.
On a sufficiently wide logarithmic interval the exact identity
\[
 \int_0^\infty r(x)m(x)\,dx=2a\int_0^\infty m(x)\,dx
\]
therefore bounds $\|\sqrt r\,v_0\|_X$ by $N/R$.
Outside the interval use $\sqrt r\le P^{-A}$ with an
arbitrarily large fixed $A$, together with the ordinary
bound for $v_0$. The sector Birman--Schwinger inverse yields
\begin{equation}\label{preinterv4:h}
 \|h\|_X\le N/R .
\end{equation}
The exact reconstruction is
\[
 u=\Phi_zg_u-\nu\Phi_z\sqrt r\,h,\qquad
 v=v_0+B_z\Phi_z\sqrt r\,h .
\]
The local columns of Lemma~\ref{burninterv4:scalar}
give \eqref{preinterv4:local} and hence
\eqref{preinterv4:phase}.

We record an ambient column gain, including the cold part.
For a retained reaction source point $y$ in a fixed
logarithmic interval, the restored native column bound gives
\[
 \int_{x_c}^\infty|\widehat\Phi_z(x,y)|^2\,dx
     \le \frac{N(a)}{P^3},\qquad
 |\widehat\Phi_z(x_c,y)|\le \frac{N(a)}P .
\]
The powers of $P$ here are exact: the restored native kernel
is $\nu P\widehat\Phi$, and $d\eta=P\,dx$.
The homogeneous cold factor satisfies
\[
 \left|\frac{H_E(x)\sqrt{m(x)}}
              {H_E(x_c)\sqrt{m(x_c)}}\right|
       \le C e^{-c\sqrt R(x_c-x)}\quad(0\le x\le x_c).
\]
Indeed its logarithmic derivative is
$V_E+ax(1/\nu-1/2)$; the cold root estimate makes its real
part at least $c\sqrt R$ outside an initial interval of
length $C/\sqrt R$, and the energy cone bounds its possible
growth on that initial interval by a fixed constant.
Consequently
\[
 \int_0^{x_c}|\widehat\Phi_z(x,y)|^2\,dx
       \le \frac{N(a)}{P^2\sqrt R}.
\]
Integrating in $y$ against $r(y)\,dy$ and using
$\int r(y)\,dy\le CP$ proves, on retained columns,
\[
 \|\Phi_z\sqrt r\|_{\rm HS}
   \le \frac{N(a)}{\sqrt P\,R^{1/4}}+\frac{N(a)}P
   \le \frac{N(a)}{\sqrt P}.
\]
The omitted columns obey the same, stronger, estimate by the
global Agmon column norm and the arbitrarily small omitted
reaction mass. The boundedness of $B_z$ gives
$\|B_z\Phi_z\sqrt r\|\le N/\sqrt P$.
Reconstruction and \eqref{preinterv4:h} now prove
\eqref{preinterv4:ambient-est}.

On the cold side,
after discarding an arbitrarily small cold input, a reaction
column is homogeneous and its physical factor is
$H_E(x)/H_E(x_c)$, bounded by $Ce^{-c\sqrt R(x_c-x)}$.
On the hot side, $c/\sqrt R\le C/a$, so the extension in
\eqref{centralspacev4:trace} applies to $\Phi\sqrt r$ with
the same bounds as in Lemma~\ref{burninterv4:scalar}.

For the frame column, use the compact physical $L^1$ kernel
of Lemma~\ref{interframev4:kernel}. On the cold interval,
convolution with the preceding homogeneous bound is
controlled by
$(1+\sqrt R|x-x_c|)e^{-c\sqrt R|x-x_c|}$, hence by a constant.
On the transition interval the native local bound applies.
On the hot interval $[x_h,\infty)$, with $x_h=x(h_1)$ as in
Lemma~\ref{burninterv4:scalar}, use
$\|\mathbf1_{[x_h,\infty)}Y/(1+x)\|_X\le N/P$
and the weighted frame row $N\sqrt P R^{1/4}$ for
$Y=\Phi\sqrt r\,h$ with $\|h\|=1$. The restricted norm follows
from $E\ge cP^2/(1+x)^2$ there and $\|\sqrt E Y\|_X\le N$.
The hot contribution is at most $N R^{1/4}/\sqrt P\le N$ in
\eqref{preinterv4:region}.
The direct prepared terms already have the required
extension by Corollary~\ref{interframev4:prepared}.
Multiplying the column estimates by \eqref{preinterv4:h}
finishes the assertion.
\end{proof}

\begin{lemma}[The pinned gain below the preparation scale]
\label{preinterv4:pin}
In the sector region \eqref{preinterv4:region}, if additionally
$R\le P$, then
\begin{equation}\label{preinterv4:pinned}
 \|Q_p\mathcal R(z)g\|_{Y_0}\le N(a)/P .
\end{equation}
\end{lemma}

\begin{proof}
Write $U=(u,v)=\mathcal R(z)g$ and fix $Z=K\log P$ with $K-K_g$ sufficiently large. By
\eqref{prelowv4:inputs}, \eqref{preinterv4:ambient-est} and $R\le P$,
Lemma~\ref{hot:compact} gives
\begin{equation}\label{preinterv4:hot-trace}
 \sup_{[x(Z),2]}(|u|+P^{-1}|u'|)\le N(a)P^{-H-2}.
\end{equation}
By Lemma~\ref{preinterv4:ambient}, $|U|\le N(a)/R$ on the
strip and on adjoining intervals of length $c/\sqrt R$. On the
cold interval both reaction coefficients are small. On the hot
interval \eqref{preinterv4:hot-trace} and \eqref{assemblev3:H3c}
bound $E(u+fv)$ by $N(a)P^{-H}$ after increasing $K$.
Since $a/\sqrt R$ is bounded and $|zU|+|g|\le N(a)$, applying
Lemma~\ref{local:interval} to both components on the left and to
$v$ on the right gives
\[
 |u'(x(-Z))|+|v'(x(-Z))|+|v'(x(Z))|\le N(a)/\sqrt R .
\]

On unit inner intervals in a slightly larger strip the drift is
$O(a/P)$, the zeroth-order coefficients are bounded by $N(a)$
and the divided source is $O(N(a)/P^2)$. By Lemma~\ref{local:interval}
and \eqref{preinterv4:local}, $|\partial_\eta U|\le N(a)/R$.
Also $|zU|\le N(a)$ by \eqref{preinterv4:local} even at
$R=P$. Dividing the physical endpoint derivatives by $P$ and using
\eqref{preinterv4:hot-trace} verifies the remaining hypotheses of
Lemma~\ref{strip:translation}. We obtain $|\tau|\le N(a)/R$
and $\sup_{[-Z,Z]}|Q_pU|\le N(a)/P$.

We finally check the weighted fuel component. On the
logarithmic core,
$\int E m\,dx\le N(a)$, so the same local cancellation
gives $a^{-1/4}\|\sqrt E(Q_pU)_u\|_X\le N/P$.
On the cold complement we use $\|F_a\|_{X^2}\le N(a)P$ from
the proof of \cref{ampv4:family}. The pin has norm $O(P^{-1})$
on bounded functions, so the local bound for $U$ gives
$|\ell U|\le N(a)/(PR)$. Thus
\[
 \|Q_p U\|_{X^2}\le \|U\|_{X^2}+N(a)/R.
\]
By the ambient estimate, multiplication on this set by
$\sqrt E$ gives the required bound after increasing $K$.
On the hot compact complement the preceding comparison
barrier bounds $u$ by $NP^{-H-2}$, while
$|(F_a)_u/P|\le Nf$ decays exponentially from the layer.

Beyond $2$ use the cutoff in the proof of \eqref{prelowv4:remote-tail}.
By \eqref{preinterv4:hot-trace} its commutators have norm at most
$N(a)P^{-H}$. The term $\chi_h g_u$ has the same bound by
\eqref{prelowv4:inputs}, and $\chi_h Efv$ is negligible by
\eqref{assemblev3:H3c}--\eqref{assemblev3:H3d} and \eqref{preinterv4:ambient-est}.
The scalar rotated energy estimate gives
$\|\sqrt E\,\chi_hu\|_X\le N(a)P^{-H}$. The profile tail estimate for
$\chi_h(F_a)_u/P$ used in the fixed-low proof completes the bound.
\end{proof}

\begin{theorem}[Prepared sector rows, filters, and derivatives]
\label{preinterv4:sector}
Throughout \eqref{preinterv4:region} in the wider sector,
\begin{align}
 \|Q_p\mathcal R(z)g\|_{Y_0}&\le N(a)/P,&
 |\ell\mathcal R(z)g|&\le N(a)/(PR).
                  \label{preinterv4:unpinned}
\end{align}
The same bounds hold with $\mathcal R(z)g$ replaced by
$\mathcal R(z)Q_cg$.
The filtered outputs satisfy
\begin{equation}\label{preinterv4:filtered}
 \|W_z\|_{Y_0}+|k_z|+|v_z|\le N(a)/P.
\end{equation}
On any smaller sector and the interior radius range
\[
 2A_0a^2\le R\le P^2/(2a^{12}),
\]
the $j$th spectral derivatives of the three filtered
outputs, for $j=0,1,2$, satisfy \eqref{preinterv4:filtered}
with the additional factor $R^{-j}$.
\end{theorem}

\begin{proof}
For $R\le P$ the pinned bound is
Lemma~\ref{preinterv4:pin}. For $R\ge P$, the local bound
$N/R$ is already at most $N/P$. The scalar energy estimate
and the prepared ambient input give
\[
 \|\sqrt E\,\Phi_zg_u\|_X\le \frac{N(a)}{\sqrt{RP}},
 \qquad
 \|\sqrt E\,\Phi_z\sqrt r\,h\|_X
       \le N(a)\|h\|_X\le N(a)/R ,
\]
by \eqref{burninterv4:energy-r}. Both are at most $N/P$
for $R\ge P$. Subtracting $F_a\ell U$ costs at most
$NP\cdot N/(PR)=N/R$ in $Y_0$.
This proves the unprojected bounds on the full region.

Apply \eqref{frozen:circle} on $|w|=\rho a$, $0<\rho<1/32$, to $g$.
By Theorem~\ref{prelowv4:theorem}, both
$\|Q_p\mathcal R(z)(I-Q_c)g\|_{Y_0}$ and
$|\ell\mathcal R(z)(I-Q_c)g|$ are bounded by $N(a)/(PR)$,
absorbing the circle length in $N(a)$.

Writing $U_c=\mathcal R(z)Q_cg$, one has exactly
\[
 W_z=Q_pU_c+\frac z{z+P}F_a\ell U_c .
\]
Since $|z+P|\ge c(R+P)$, the second term has norm
at most $N/(R+P)\le N/P$; also
$|k_z|\le N/(R(R+P))$ and
$|v_z|\le N/(R+P)\le N/P$.
This proves \eqref{preinterv4:filtered}.
Every point of the indicated smaller region has a complex
disc of radius $cR$ contained in the wider one, with
comparable modulus. The rows are holomorphic into the
fixed observation spaces by the common graph domain and
local elliptic regularity. Banach-valued Cauchy estimates
on these discs give the derivative assertions. In
particular they apply to the already filtered expressions,
including the rational factor $P/(z+P)$.
\end{proof}

\begin{theorem}[Prepared rows on the polynomial transition band]
\label{preinterv4:transition}
Fix $A_*>0$ and $0<c_{\rm strip}\le1/32$.
For a sufficiently large fixed $B$, on
\[
 \operatorname{Re}z\ge-\tfrac12c_{\rm strip}a,\qquad
 Ba\le R=|z|\le A_*a^2 ,
\]
the three filtered prepared outputs defined at the start
of this section satisfy
\[
 \|\partial_z^j W_z\|_{Y_0}
       +|\partial_z^j k_z|+|\partial_z^j v_z|
           \le \frac{N(a)}{P R^j},
                 \qquad j=0,1,2 .
\]
The unprojected and centrally reduced rows also obey
\[
 \|Q_p\mathcal R(z)g\|_{Y_0}\le N(a)/P,\qquad
 |\ell\mathcal R(z)g|\le N(a)/(PR),
\]
and the same estimates with $g$ replaced inside the
resolvent by $Q_cg$. The constants are uniform on the
same prepared unit ball \eqref{prelowv4:inputs}.
\end{theorem}

\begin{proof}
Work first on the wider strip/radius region
\eqref{burntransitionv4:wide}, taking its upper constant
large enough to contain the desired band with margin.
All frequencies in this paragraph have $R$ bounded
above by a fixed polynomial in $a$.

The global bracket row estimate already proved for the
transition in Theorem~\ref{interresv4:theorem} is
\[
 \|\widehat{\mathcal K}_z(x,\cdot)\|_{L^2}
       \le C R^{-3/4}\quad(x\ge0).
\]
It is the common-space row estimate for the scalar
frame bracket, before multiplication by $\sqrt r$;
it follows by applying the uniform Gaussian first-derivative
bound for $B_z$ to the scalar response, followed by the
common Sobolev point inequality. No adjoint frame
preservation property is needed.
Consequently its pairing with $\sqrt m\,g_u$,
followed by the output factor $m(x)^{-1/2}\le N\sqrt P$,
gives direct local bounds $N$ for $\mathcal K_zg_u$,
$\Phi_zg_u$, and $\Gamma_zg_v$ on
$|x-1|\le C/a$. The same argument in the ordinary
space gives $\|v_0\|\le N/\sqrt P$.
Together with the exact polynomial reaction mass and
pointwise reaction tails, it yields
$\|\sqrt r\,v_0\|\le N$.
The Birman--Schwinger inverse is at most $Ca^2$ here.
The local columns in Lemma~\ref{burntransitionv4:scalar}
therefore give $|U|\le N$ on every fixed logarithmic
interval. The ordinary bound of
Theorem~\ref{interresv4:theorem}, applied to the prepared
ambient input, gives $\|U\|_{X^2}\le N/\sqrt P$.
Since $R\le2A_*a^2$, all these bounds can equivalently
be written
\[
 |U|\le N/R,\qquad
 \|U\|_{X^2}\le N/(R\sqrt P),\qquad
 |\ell U|\le N/(PR)
\]
after increasing one fixed polynomial $N(a)$.

We detail the local extension needed for the endpoint
derivatives. For the retained reaction column, the cold
homogeneous factor has logarithmic derivative $O(a)$
near $x=1$ throughout this polynomial range, and is
bounded across a physical distance $c/a$.
On the adjoining hot interval apply the extension in
\eqref{centralspacev4:trace} with the same energy bounds.
For $b-c/a\le x<b$, with $b=x(-Z)$, split the
cold frame integral at $y=x$. On $[0,x]$ its free Green factor is
$\Gamma_z^{\rm phys}(x,x)g_1(y)/g_1(x)$ and the retained fuel column is
$Y(x)H_E(y)/H_E(x)$. The integrated logarithmic-derivative estimate
in the proof of \eqref{burntransitionv4:cold-product} applies with
endpoint $x\ge3/4$. Together with the local Wronskian bound $C/a$ and
the differentiated-frame coefficient bound $Ca^2$, it gives
$|F_z(x,y)Y(y)|\le Ca|Y(x)|e^{-ca(x-y)}$.
On $[x,b]$ the other Green branch is bounded by $C/a$, since its
local logarithmic derivative is $O(a)$ and $b-x\le c/a$.
Thus $|F_z|\le Ca$ there. The fuel bound $|Y|\le N(a)$ makes both
integrals $O(N(a))$. The hot frame Gaussian estimate
and its weighted row also remain valid, with only a
fixed change in constants. Thus the local response bound
extends to the two adjoining intervals of length $c/a$.
The direct scalar/bracket row argument above has the
same extension.

Apply the proof of Lemma~\ref{preinterv4:pin} with the adjoining
intervals of length $c/a$. Since $R\le 2A_*a^2<P$ for large $a$,
the fuel estimate \eqref{prelowv4:hot-data} applies. At the cold end
the reaction coefficients are small. At the hot end the same fuel
estimate and \eqref{assemblev3:H3c} bound $E(u+fv)$ by $N(a)P^{-H}$.
Since $|zU|+|g|\le N(a)$, Lemma~\ref{local:interval} bounds both
cold derivatives and the hot temperature derivative by $N(a)$.
For the cutoff beyond $2$, \eqref{greenV4:L2-to-energy} controls
the weighted fuel norm throughout \eqref{burntransitionv4:wide}.
The strip and tail estimates therefore give $\|Q_pU\|_{Y_0}\le N(a)/P$.

The joint central contour subtraction and the rational
filter are exactly those in
Theorem~\ref{preinterv4:sector}; they give all three
filtered outputs at most $N/P$ on the wider region.
For large $B$ each point of the smaller strip admits a disc of
radius $ca$ in the wider one. The Cauchy bounds give the required
derivatives since $a^{-j}\le (A_*a)^jR^{-j}$ for $j=0,1,2$.
\end{proof}

\section{The upper bridge for filtered source rows}
\label{upperbridgev4:section}

Fix a diffusivity in the near-equality range of
Theorem~\ref{innercountv4:theorem}. Constants in this section may
depend on that fixed diffusivity. Write $X=L^2(m)$ and use the
coupled space $X^2$, the pin $\ell$, and the observation $Y_0$
from the preceding source estimates.

\begin{lemma}[The inner comparison in a sector]
\label{upperbridgev4:comparison}
Fix $c_*>0$, $C_*>0$, and a sufficiently small fixed
$\delta_0>0$. The comparison
\[
 \|\check S_z-S_{\rm in}(z/P^2)\|\le N(a)/P
\]
holds throughout
\[
 |\arg z|\le\pi/2+\delta_0,\qquad
 c_*a^{-12}\le |z|/P^2\le C_*.
\]
\end{lemma}

\begin{proof}
We verify the additional inputs needed to use the parametrix proof
of Theorem~\ref{innerfinitev4:theorem} beyond its original strip.
Set $\Omega=z/P^2$, $\kappa=\sqrt{|\Omega|}$,
$D=a^8$, and $Z=K\log P$. The coefficient comparison on
$[-2D,2D]$ is independent of $z$ and remains
\[
 \sup_{|\eta|\le2D}
 (|q_\beta-q|+|b_\beta|+|d_\beta|+|t_\beta|)
                  \le N(a)/P.
\]
The normalized actual scalar inverses have norm at most
$C\kappa^{-2}$ by Theorem~\ref{agmonv4:scalar}, since
$|z|\ge c_*P^2a^{-12}\gg a$. The same theorem supplies
the normalized point-kernel and row/column estimates
$C\kappa^{-1}$ and $C\kappa^{-3/2}$ used to remove the
reaction tails. Thus no negative-strip scalar estimate is
being invoked at a point outside its domain.

The limiting scalar energy proof already applies whenever
$|\arg\Omega|\le3\pi/4$, and so applies on the present
smaller sector. Its conjugation with Lipschitz weights of
slope at most $\gamma\kappa$ gives the bounds
\eqref{innerfinitev4:weighted-inverse}--\eqref{innerfinitev4:composition-tail}.
In particular the cut-off residual is still exactly
\eqref{innerfinitev4:residual}, with norm at most
\[
 \left\{\frac{N(a)}P(\kappa^{-1}+\kappa^{-2})
       +C(1+\kappa^{-2})e^{-c\kappa(D-Z)}\right\}\|g\|_2
\]
for a source supported on $[-Z,Z]$. Here
$\kappa\ge\sqrt{c_*}a^{-6}$, so the exponential is
$e^{-c'a^2}$, and every negative power of $\kappa$ is a
fixed polynomial in $a$. Inversion therefore gives the
same $N(a)/P$ scalar-parametrix error. The composed thermal
term is treated by applying its scalar equation to the
cut-off model composition, as in
\eqref{innerfinitev4:source-parametrix}; the intermediate
source need not have compact support.

Finally the actual and model bracket kernels are bounded
by $C(\kappa^{-1}+\kappa^{-3})$. The bounded total reaction
mass and a tail mass at most $P^{-10}$ give a tail
Hilbert--Schmidt norm at most $N(a)P^{-5}$. On the retained
cut the relative reaction-weight error is $N(a)/P$.
These are precisely the local and tail estimates in the
last step of the original comparison proof. They prove
the stated norm estimate on the entire sector.
\end{proof}

\begin{lemma}[A coupled inverse on a fixed cone about the frequency axes]
\label{upperbridgev4:inverse}
For every fixed $C_*>0$ there are $\epsilon>0$ and a
polynomial $N$ such that, for all sufficiently large profiles,
\begin{equation}\label{upperbridgev4:wide-cone}
 |\operatorname{Re}z|\le\epsilon|\operatorname{Im}z|,
 \qquad \frac{P^2}{8a^{12}}\le R=|z|\le2C_*P^2
\end{equation}
implies
\begin{equation}\label{upperbridgev4:ordinary}
 \|(I-S_z)^{-1}\|\le C,\qquad
 \|(z-\mathcal L)^{-1}\|_{X^2\to X^2}\le N(a)P^{-2}.
\end{equation}
\end{lemma}

\begin{proof}
At $\Omega=0$ the analytic limiting family in
Lemma~\ref{innercountv4:analytic} has
\[
 I-S(0,L)=I-S_0-c_\infty
                 w\langle\vartheta w,\cdot\rangle,
 \qquad c_\infty=(\sqrt L-1)/2>0.
\]
This is invertible by Lemma~\ref{outv4:rankone}.
Its continuity in $k=\sqrt\Omega$ gives a uniformly
bounded inverse for $|\Omega|\le\delta$ in the fixed
sector, with $\delta>0$ depending on $L$.

On the two compact imaginary-axis segments
$\delta/2\le|\Omega|\le4C_*$ the limiting inverse is
bounded. Indeed the inner spectral theorem excludes every
nonzero imaginary eigenvalue, and scalar elimination and
compactness identify these with the characteristic values
of $I-S_{\rm in}$. Holomorphy off the negative real axis
and openness of invertibility extend this inverse to an
open neighborhood of the two segments. A finite compact
cover gives a single $\epsilon>0$ for which it remains
bounded when
\[
 |\operatorname{Re}\Omega|\le\epsilon|\operatorname{Im}\Omega|,
 \qquad \delta\le|\Omega|\le2C_*.
\]
Reduce $\epsilon$ so that this cone lies in the sector of
Lemma~\ref{upperbridgev4:comparison}. The small and compact
ranges overlap, and that lemma transfers the limiting
inverse with an $N(a)/P$ Neumann perturbation. This proves
the first assertion of \eqref{upperbridgev4:ordinary}.

For completeness the frame multiplier remains bounded in
this cone. In the even Hermite basis, the nonconstant
shift in $\Gamma_z\partial_x^2$ has coefficient
\[
 \frac{a\sqrt{n(n-1)}}{z+(n-2)a}\quad(n=2,4,\ldots).
\]
The cone avoids the negative real axis by a fixed angle,
so the denominator has modulus at least
$c(R+(n-2)a)$. The term $n=2$ is bounded as well because
$R\gg a$. The remaining term $\mu\Gamma_z$ has norm
at most $C\mu/R$. Hence $\|B_z\|\le C$ and
$\|\mathcal K_z\|\le C/R$. Scalar reconstruction as in
Lemma~\ref{fasttransferv4:ordinary} now yields
\[
 \|(z-\mathcal L)^{-1}\|
        \le C/R+CP^2/R^2\le N(a)/P^2.
\]
All scalar factors used here exist by the sector scalar
theorem. This proves the coupled inverse and its norm.
\end{proof}

\begin{theorem}[Prepared and burning rows across the upper bridge]
\label{upperbridgev4:rows}
Let $Q$ be any operator on $X^2$, independent of $z$, with
$\|Q\|\le N_Q(a)$. In particular it may be the complement
of the two central Riesz projections. Let $G$ be a source
space with $\|g\|_{X^2}\le N(a)P^{-1/2}\|g\|_G$.
For $g\in X^2$ put $R_g=(z-\mathcal L)^{-1}Qg$ and define
\[
 k_g=\frac P{z+P}\ell R_g,\qquad
 W_g=R_g-k_gF_a,\qquad v_g=zk_g,
 \qquad \mathcal M(z)g=(W_g,k_g,v_g).
\]
On the narrower cone
\begin{equation}\label{upperbridgev4:narrow-cone}
 |\operatorname{Re}z|\le\tfrac12\epsilon|\operatorname{Im}z|,
 \qquad \frac{P^2}{4a^{12}}\le R=|z|\le C_*P^2,
\end{equation}
one has, for $j=0,1,2$,
\begin{align}
 \|\partial_z^j\mathcal M(z)\|_{G\to Y_0\times\mathbb C^2}
       &\le N(a)P^{-3/2}R^{-j},\label{upperbridgev4:prepared}\\
 \|\partial_z^j\mathcal M(z)C_r\|_{X\to Y_0\times\mathbb C^2}
       &\le N(a)R^{-j},\label{upperbridgev4:burning}\\
 \|\partial_z^j[\ell(z-\mathcal L)^{-1}QC_r]\|_{X\to\mathbb C}
       &\le N(a)P^{-1}R^{-j}.\label{upperbridgev4:burning-pin}
\end{align}
In particular these are the required source gains on
the fixed thin vertical strip in this range of frequencies.
\end{theorem}

\begin{proof}
First work on the wider cone of
Lemma~\ref{upperbridgev4:inverse}, and write
$U=(z-\mathcal L)^{-1}h$. Conjugate both components
by $\sqrt m$. The exact real-form identity in
\eqref{highv4:formidentities}, the bound
$\|B(x)\|\le CP^2$, and $|\operatorname{Re}z|\le2C_*P^2$
give
\[
 Q_\nu[\sqrt m U_u]+Q_1[\sqrt m U_v]
 \le \|h\|\|U\|+CP^2\|U\|^2
 \le \frac{N(a)}{P^2}\|h\|^2.
\]
The scalar form domains in the resolvent reconstruction
justify this estimate, as does the maximal-domain cutoff
argument in Lemma~\ref{highv4:inverse}.
In particular
\[
 \|U\|\le N(a)P^{-2}\|h\|,
 \quad \|(\sqrt m U)'\|\le N(a)P^{-1}\|h\|.
\]
The half-line Sobolev inequality, together with
$m^{-1/2}\le N(a)\sqrt P$ on the observation strip, yields
\[
 \sup_{I_M}|U|\le N(a)P^{-1}\|h\|.
\]
The weighted fuel observation is bounded by the same
quantity because $\sqrt E\le CP$. Hence
\begin{equation}\label{upperbridgev4:observation}
 \|U\|_{Y_0}\le N(a)P^{-1}\|h\|,
 \qquad |\ell U|\le N(a)P^{-2}\|h\|.
\end{equation}

In this region $R\gg P$, so
$|P/(z+P)|\le CP/R$ and $|zP/(z+P)|\le CP$.
The pin bounds $\|F_a\|_{Y_0}\le N(a)P$ and
$|\ell U|\le CP^{-1}\|U\|_{Y_0}$ therefore imply
\[
 \|U-kF_a\|_{Y_0}+|k|+|zk|\le N(a)\|U\|_{Y_0}.
\]
Apply \eqref{upperbridgev4:observation} with $h=Qg$ and
the prepared embedding to obtain the $j=0$ case of
\eqref{upperbridgev4:prepared}. With $h=QC_rh_0$ use
$\|C_r\|\le CP$ instead; this gives
\eqref{upperbridgev4:burning} and the additional pin
factor in \eqref{upperbridgev4:burning-pin}.
No preservation of the prepared pointwise conditions by
$Q$ is needed: only its proved ambient norm is used.

Every point of \eqref{upperbridgev4:narrow-cone} has a
disc of radius $cR$ contained in the wider cone and radial
interval \eqref{upperbridgev4:wide-cone}, for a fixed
$c>0$. The inverse and the observed filter are holomorphic
there, with $|z+P|\asymp R$ throughout the disc.
The just-proved estimates are uniform on that disc.
Banach-valued Cauchy estimates give the factors $R^{-j}$
for $j=1,2$. This completes the proof.
\end{proof}

\section{Dyadic inversion}
\label{v3:dyadic-section}

We give the inversion estimates used for the frozen resolvents.
Let \(U,V\) be Banach spaces, let \(a\geq1\), and fix constants
\(b>c>0\). Choose an even function
\(\chi\in C_c^\infty(\mathbb R;[0,1])\), equal to one on
\([-1,1]\) and zero outside \([-2,2]\). Set
\[
 R_j=2^j a,\qquad
 \chi_0(\omega)=\chi(\omega/a),\qquad
 \chi_j(\omega)=\chi(\omega/R_j)-\chi(\omega/R_{j-1})
 \quad(j\geq1).
\]
Then \(\sum_{j\geq0}\chi_j=1\), with locally finite sum.
The low band has support \(|\omega|\leq2a\); for \(j\geq1\)
the support is contained in \(R_j/2\leq|\omega|\leq2R_j\).

On either line $\operatorname{Re}z=\sigma=\pm ba$, write
$G_j=\mathcal F^{-1}[\chi_j M(\sigma+i\,\cdot)]$. Suppose
$\|\partial_\omega^k M\|\le B_j R_j^{-\theta k}$ on this band
for $0\le k\le n$ and $0<\theta\le1$. The cutoff derivatives cost
$R_j^{-1}\le R_j^{-\theta}$, and the band has length at most $4R_j$.
Integration by parts $n$ times, together with the undifferentiated
bound, gives the first inequality below. Integration in
$u=R_j^\theta t$ gives the second for $q\ge0$ and $n>q+1$:
\begin{equation}\label{v3:scaled-band}
 \|G_j(t)\|\le\frac{C_n B_jR_j}{1+|R_j^\theta t|^n},
 \qquad
 \int |t|^q\|G_j(t)\|\,dt\le C_{n,q} B_jR_j^{1-\theta(q+1)} .
\end{equation}
For $n\ge2$, the first inequality also gives
$\sup_t|t|\,\|G_j(t)\|\le C_n B_jR_j^{1-\theta}$.

If $M$ is holomorphic on a neighborhood of the closed strip and
bounded there, its inverse transforms on the three lines satisfy,
as distributions on compactly supported smooth time tests,
\begin{equation}\label{v3:shift-identity}
 K=\mathcal F^{-1}[M(i\,\cdot)]
   =e^{\sigma t}\mathcal F^{-1}[M(\sigma+i\,\cdot)] .
\end{equation}
Indeed the Fourier--Laplace transform of a test function decays
to arbitrary order in frequency uniformly across the strip, so
the horizontal contour integrals tend to zero. The dyadic sum on
each line converges in tempered distributions by boundedness of $M$.
When the band moments in \eqref{v3:scaled-band} are summable for
an integer $q\ge0$, $\sum_j t^q G_j$ converges absolutely in
Bochner $L^1$ and represents $t^q\mathcal F^{-1}[M(\sigma+i\,\cdot)]$.
Each band is norm continuous and has separable range.
Taking $\sigma=-ba$ on $t>0$ and $\sigma=ba$ on $t<0$ supplies the
exponential weight for the full inverse.

\begin{lemma}[Dyadic inversion and time moments]
\label{v3:dyadic-lemma}
Suppose that \(M(z)\in\mathcal B(U,V)\) is holomorphic on an open
neighborhood of the closed strip \(|\operatorname{Re}z|\leq ba\).
Assume that \(M(z)\to0\) as \(|\operatorname{Im}z|\to\infty\),
uniformly in this strip. Suppose there are \(D\geq1\) and
nonnegative numbers \(A_j\), with \(\sum_{j\geq0}A_j<\infty\),
such that, for \(\sigma\in\{-ba,ba\}\), \(0\leq k\leq2\), and
\(\omega\in\operatorname{supp}\chi_j\),
\begin{equation}\label{v3:band-hyp}
 \|\partial_\omega^kM(\sigma+i\omega)\|_{\mathcal B(U,V)}
       \leq D A_jR_j^{-k}.
\end{equation}
Define the inverse on the imaginary axis initially as a tempered
distribution:
\[
 K(t)=\mathcal F^{-1}[M(i\,\cdot)](t),\qquad
 \mathcal F^{-1}h(t)=(2\pi)^{-1}
                  \int_{\mathbb R}e^{i\omega t}h(\omega)\,d\omega.
\]
Then \(K\) has an integrable \(\mathcal B(U,V)\)-valued representative.
For every integer \(q\geq0\),
\begin{align}
 \int_{\mathbb R}|t|^q e^{ca|t|}\|K(t)\|\,dt
   &\leq C_{q,b,c,\chi}D\,a^{-q}\sum_jA_j,
       \label{v3:kernel-moments}\\
 |t|e^{ba|t|}\|K(t)\|
   &\leq C_\chi D\sum_jA_j\qquad(t\ne0).
       \label{v3:kernel-pointwise}
\end{align}
Changing the representative at \(t=0\) does not affect these conclusions.
\end{lemma}

\begin{proof}
Apply \eqref{v3:scaled-band} with $\theta=1$, $n=2$ and $B_j=D A_j$.
In particular the band inverses satisfy
\begin{equation}\label{v3:dyadic-pointwise}
 \|G_j(t)\|\le \frac{C D R_j A_j}{1+(R_j t)^2}.
\end{equation}
Their $L^1$ norms and $\sup_t|t|\,\|G_j(t)\|$ sum to at most
$C D\sum_j A_j$. Identity \eqref{v3:shift-identity} therefore gives
\eqref{v3:kernel-pointwise} and the $q=0$ estimate with weight $e^{ba|t|}$.
Multiplication by $|t|^q e^{-(b-c)a|t|}\le C_{q,b,c}a^{-q}$ gives
\eqref{v3:kernel-moments}.
\end{proof}

\section{The all-frequency frozen filtered source kernels}
\label{filteredkernelv4:section}

This section concerns one frozen reference profile at a time.
The parameter is fixed during every Fourier inversion. The
estimates do not by themselves compare distinct profiles or
construct a time-dependent inverse.

Let $X=L^2(m)$, let $Q_c=I-\Pi_s-\Pi_{\rm amp}$, and
use $Y_0$, $C_r$, $F_a$, and $\ell$ as in the source-row
theorems. Fix $H\ge6$, $J$, and $K_g$ as in
\eqref{prelowv4:inputs}. A concrete prepared source space
$\mathcal G_\beta$ is the completion of smooth even
sources of finite norm
\[
 \|g\|_{\mathcal G_\beta}
  =P^{1/2}\|g\|_{X^2}
    +\sup_{0\le x\le3}|g(x)|
    +P^H\sup_{x\ge x(K_g\log P)}
                         (1+x)^{-J}|g_u(x)|.
\]
The completion is understood in the product of the indicated
weighted $L^2$ and uniform norms. Its elements have a unique
$X^2$ representative and the indicated continuous local
representatives. Allowing fixed polynomial factors in the
definition merely changes the polynomial $N(a)$ below.

For the exact frozen resolvent define
\[
 \begin{aligned}
 R_g(z)&=(z-\mathcal L)^{-1}Q_cg,
 &k_g(z)&=\frac P{z+P}\ell R_g(z),\\
 W_g(z)&=R_g(z)-k_g(z)F_a,
 &v_g(z)&=zk_g(z).
 \end{aligned}
\]
Use the continuous extension across the two removed central
eigenvalues, and put
\[
 \mathcal M(z)g=(W_g(z),k_g(z),v_g(z)),
 \qquad \mathcal Y=Y_0\times\mathbb C^2
\]
with the sum norm.

\begin{theorem}[Frozen source kernels]
\label{filteredkernelv4:theorem}
For each fixed diffusivity in the near-equality range of
Theorem~\ref{innercountv4:theorem}, there is a sufficiently
large profile threshold for which the following statements
hold. There are fixed $b>c>0$ and polynomials $N_q(a)$
such that the inverse Fourier transforms
\[
 K_{\rm prep}(t)=\mathcal F^{-1}[\mathcal M(i\,\cdot)](t),
 \qquad
 K_{\rm burn}(t)=\mathcal F^{-1}[\mathcal M(i\,\cdot)C_r](t)
\]
are operator-valued integrable kernels and, for every fixed
integer $q\ge0$,
\begin{align}
 \int_{\mathbb R}|t|^q e^{ca|t|}
       \|K_{\rm prep}(t)\|_{\mathcal G_\beta\to\mathcal Y}\,dt
     &\le \frac{N_q(a)}{P a^q},
                 \label{filteredkernelv4:prepared-L1}\\
 \int_{\mathbb R}|t|^q e^{ca|t|}
       \|K_{\rm burn}(t)\|_{X\to\mathcal Y}\,dt
     &\le \frac{N_q(a)}{a^q}.
                 \label{filteredkernelv4:burning-L1}
\end{align}
For $t\ne0$ their representatives may be chosen so that
\begin{align}
 |t|e^{ba|t|}\|K_{\rm prep}(t)\|
       &\le N(a)/P,\label{filteredkernelv4:prepared-point}\\
 |t|e^{ba|t|}\|K_{\rm burn}(t)\|
       &\le N(a).\label{filteredkernelv4:burning-point}
\end{align}
The raw burning pin multiplier
$\ell(z-\mathcal L)^{-1}Q_cC_r$ also has a kernel
$K_{\ell,\rm burn}$ satisfying the corresponding bounds
with $N_q(a)/(Pa^q)$ and $N(a)/P$.
The constants may depend on $\nu$.
\end{theorem}

\begin{proof}
We check both the band bounds and the analyticity required
for shifting the entire multiplier. First choose the compact
low-band constants in Corollary~\ref{burncompactv4:rows},
then fix $0<b<\min(\gamma,1/1024)$ and $0<c<b$.
The five-root spectrum in
Theorem~\ref{frozenallv4:five} and the central
projection bounds show that $R_g(z)$ is holomorphic on
an open neighborhood of $|\operatorname{Re}z|\le ba$.
The three positive frame/fast eigenvalues lie strictly
to its right, and the two central eigenvalues have been
removed. The factor $z+P$ has no zero near this strip.
Local and weighted observations of the resolvent are
holomorphic in their Banach output norms, as established
in the source estimates. No projection depending on $z$
is being differentiated.

Here is explicit coverage of the frequency ranges.
On a fixed small disk the joint Cauchy subtraction gives
the prepared and burning bounds from
Theorem~\ref{prelowv4:theorem} and the fixed-low burning
results. On the remaining compact scaled portion
$\rho a\le |z|\le Ba$ of the thin strip, the prepared
theorem applies on compact $z/a$ sets avoiding $0,1,2$.
For its joint subtraction use a central circle of smaller
fixed radius; the length-to-denominator ratio is bounded.
Choose the interior and exterior circles with overlapping
domains, so their estimates leave no annular gap.
Corollary~\ref{burncompactv4:rows} gives the same
coverage for burning data. All these bounds hold on
neighborhoods of radius $c_0a$, hence have two derivatives
with only polynomial losses in $a$.

For $Ba\le |z|\le A_*a^2$ use
Theorems~\ref{preinterv4:transition} and
\ref{burntransitionv4:rows}. The latter statements already
convert their radius-$c_0a$ Cauchy estimates to the form
$N(a)|z|^{-j}$ for $0\le j\le2$.
Above $A_0a^2$ use
Theorems~\ref{preinterv4:sector} and
\ref{burninterv4:theorem}. Choose the fixed transition
upper constant $A_*$ large enough to overlap the smaller
sector domain at its lower end.
At its upper end use the bridge in
Theorem~\ref{upperbridgev4:rows}.
The sector derivative bounds extend through $P^2/(2a^{12})$,
whereas the bridge starts at $P^2/(4a^{12})$; hence these
two derivative estimates overlap on a nonempty interval.
The bridge covers through a fixed multiple of $P^2$.
Choose that fixed multiple larger than the threshold in
Proposition~\ref{highv4:filtered}, which covers every
remaining frequency and supplies geometric high-band decay.
Every overlap is fixed before sending the profile parameter
to infinity.

More precisely, on the two lines $\operatorname{Re}z=\pm ba$
these results give, for $j=0,1,2$, a single polynomial
$N(a)$ and a fixed $C_*$ such that
\[
 \|\partial_\omega^j\mathcal M(\sigma+i\omega)\|
 \le \frac{N(a)}P(a+|\omega|)^{-j}
 \begin{cases}
  1,&a+|\omega|\le C_*P^2,\\
  (C_*P^2/(a+|\omega|))^{3/4},&a+|\omega|>C_*P^2.
 \end{cases}
\]
The corresponding bound for $\mathcal M(z)C_r$ has
$N(a)$ in place of $N(a)/P$. For the raw burning pin,
the prefactor is $N(a)/P$ on every band. Its low,
transition, sector, and bridge estimates retain this
additional pin factor, and its high estimate is
\eqref{highv4:burning-pin} with the same two derivatives.
The stronger prepared bridge and high gains are only
weakened when writing the displayed common bound.

Apply Lemma~\ref{v3:dyadic-lemma} to each of the three
operator-valued multipliers. On dyadic scales $R_j=2^ja$
the preceding display gives its hypotheses with gain
$g=P^{-1},1,P^{-1}$, respectively, and a polynomial
derivative constant. There are $O(\log P)=O(a)$ bands
below $C_*P^2$, and the remaining bounds form a geometric
series. The sum of the band amplitudes is therefore
$N(a)g$. The same high-frequency estimates show uniform
vanishing at infinity throughout the closed strip.
The lemma proves every asserted integrated, moment,
and pointwise estimate. Smooth-source statements extend
by the displayed operator bounds to the completed source
spaces.
\end{proof}

\section{Weak-adjoint dilation pairings from the actual cold equation}
\label{weakdriftv4:section}

Use the actual weak eigenvalue and row, in the normalization of
Section~\ref{centralspacev4:section}:
\[
 |\lambda_s|\le N(a)/P,\qquad \|\psi_s\|_{X^2}\le N(a).
\]
The functional is represented by its common-Gaussian density.
Write $\psi_s=(p,v)$,
\[
 m=e^{-ax^2/2},\quad m_\nu=e^{-ax^2/(2\nu)},\quad
 h=m/m_\nu,\quad \Psi=hp,\quad \varsigma=-p+Lv.
\]
All constants may depend on the fixed diffusivity and on fixed
logarithmic cuts. No parameter derivative of an eigenvector
is assumed in this section.

\begin{lemma}[A cold weighted density and polynomial global growth]
\label{weakdriftv4:density}
For a sufficiently wide fixed logarithmic cold cut
$x_c=x(-K\log P)$,
\begin{equation}\label{weakdriftv4:coldweight}
 |m(x)p(x)|\le N(a)m_\nu(x)+\frac{N(a)}P,
                         \qquad 0\le x\le x_c .
\end{equation}
The entire weak row also obeys
\begin{equation}\label{weakdriftv4:globalpoint}
 |p(x)|+|v(x)|\le N(a)(1+x),\qquad x\ge0 .
\end{equation}
The constants remain polynomial after the fixed analysis
cut is enlarged.
\end{lemma}

\begin{proof}
The actual direct adjoint theorem gives initially only the
coarser estimate
\[
 S_v:=\sup_{x\ge x_c}\frac{|v(x)|}{1+x}\le N(a)\sqrt P.
\]
This is enough to start the argument. The qualitative
far-field lemma ensures that $S_v$ is finite. We will
improve it after deriving the cold endpoint bound.

\emph{1. The cold Volterra equation.}
Let
\[
 (\mathcal V_dF)(x)=
       \int_0^x m_d(s)F(s)\int_s^x\frac{dt}{d\,m_d(t)}\,ds,
 \qquad m_d=e^{-ax^2/(2d)} .
\]
The exact adjoint fuel flux gives
\[
 \Psi=\Psi(0)+(\lambda_s-\mu)\mathcal V_\nu\Psi-G_\nu,
 \qquad G_\nu=\mathcal V_\nu(hE\varsigma).
\]
This identity is also valid if a cold Kummer solution
has a zero; no logarithmic derivative is used.
On $[0,x_c]$, set $E_c=\sup E$ and
$z_\nu(x)=ax^2/(2\nu)$. Since $m_\nu h=m$,
\[
 |G_\nu(x)|\le C E_c e^{z_\nu(x)}
                     \int_0^{x_c}m(s)|\varsigma(s)|\,ds
                   \le N(a)E_c e^{z_\nu(x)}.
\]
Here the endpoint is less than one, and
$\|\varsigma\|_{L^2(m)}\le N(a)$.
The profile cut can be chosen so wide that, for any
prescribed fixed $A$,
\begin{equation}\label{weakdriftv4:smallforcing}
 \sup_{[0,x_c]}|G_\nu|\le P^{-A}.
\end{equation}
Indeed $E_c\le CP^{2-K}$ and
$e^{z_\nu(x_c)}\le N(a)P^L$.

By the comparison in the proof of Lemma~\ref{directv4:lem:cold},
with $\delta=|\lambda_s-\mu|\le N(a)/P$,
\begin{equation}\label{weakdriftv4:majorant}
 |\Psi(x)|\le (|\Psi(0)|+\|G_\nu\|_\infty)
       \left(1+\frac{2\delta}a(e^{z_\nu(x)}-1)\right).
\end{equation}
The centre value is polynomial. On $[0,a^{-1/2}]$ the
Volterra norm of $|\lambda_s-\mu|\mathcal V_\nu$ tends
to zero, and the parenthetical factor in \eqref{weakdriftv4:majorant} is at most two.
The exact integral equation therefore gives
\[
 |\Psi(x)-\Psi(0)|
       \le \tfrac12|\Psi(0)|+2\|G_\nu\|_\infty
\]
for all large profiles on that interval.
There $h^{-2}m$ is bounded above and below by fixed
positive constants. Hence the common Gaussian norm gives
\[
 \|\psi_s\|^2\ge
 c a^{-1/2}\bigl(\tfrac12|\Psi(0)|
                         -2\|G_\nu\|_\infty\bigr)_+^2,
\]
so $|\Psi(0)|\le N(a)$.
Combining this with \eqref{weakdriftv4:majorant} and
$m p=m_\nu\Psi$ proves \eqref{weakdriftv4:coldweight}.
Moreover $m_\nu/m\le1$ and
$Pm(x_c)\asymp_{\rm pol}1$, so it also gives
\begin{equation}\label{weakdriftv4:coldpoint}
 \sup_{0\le x\le x_c}|p(x)|\le N(a).
\end{equation}

\emph{2. The cold temperature.}
Its exact integral equation is
\[
 v=v(0)+\lambda_s\mathcal V_1v-G_1,\qquad
 G_1=\mathcal V_1(Ef\varsigma).
\]
Since $f\le P$ on the cold interval,
\[
 |G_1(x)|\le N(a)E_cP e^{ax^2/2},
 \qquad \sup_{[0,x_c]}|G_1|\le N(a)E_cP^2 .
\]
This is arbitrarily small by the same choice of cut.
The centre-value argument just given, with $d=1$,
gives $|v(0)|\le N(a)$.
The same comparison with $\delta=|\lambda_s|$ bounds $|v(x)|$ by
\[
 (|v(0)|+\|G_1\|_\infty)\left(1+\frac{2|\lambda_s|}{a}e^{ax^2/2}\right)
 \le N(a)\qquad(0\le x\le x_c),
\]
since $e^{a/2}\le N(a)P$.

\emph{3. The strip and hot half-line.}
Combining Lemmas~\ref{directv4:lem:strip} and
\ref{directv4:lem:alpha}, with the initial bound
$S_v\le N\sqrt P$, yields on the fixed logarithmic strip
\[
 \sup(|\varsigma|+|\partial_\eta\varsigma|)
 \le N(a)\{|\lambda_s|\|\psi_s\|+P^{-2}S_v+
                                    P^{3-K}\|\psi_s\|\}
 \le N(a)/P.
\]
The strip temperature-flux bound
\eqref{directv4:eq:psiv-strip} then gives
$|\partial_\eta v|\le N(a)/P$.
Its cold endpoint is polynomial by the preceding step.
Integration over a length $2K\log P$ proves
$|v|+|p|\le N(a)$ throughout the strip, in particular
at $x_+=x(K\log P)$.

The exact hot flux estimate
\eqref{directv4:eq:psiv-hot-int} now gives, for $x\ge x_+$,
\[
 \frac{|v(x)|}{1+x}
 \le N(a)+\left(\frac{3|\lambda_s|}{a}
                              +CP^{-c_fK}\right)S_v
                         +CP^{-c_fK}A_+ ,
 \qquad A_+=|\varsigma(x_+)|\le N(a)/P .
\]
Taking the supremum, including the already controlled
strip, and absorbing the coefficient tending to zero
proves $S_v\le N(a)$.
Lemma~\ref{directv4:lem:fuelhot} then gives
\[
 |p(x)|\le |p(x_+)|+2LS_v(1+x)\le N(a)(1+x)
                                  \quad(x\ge x_+).
\]
Together with the cold and strip estimates this proves
\eqref{weakdriftv4:globalpoint}.
\end{proof}

\begin{theorem}[The weak-row dilation numerators]
\label{weakdriftv4:pairings}
For both actual normalized central columns,
\begin{equation}\label{weakdriftv4:result}
 |\psi_s(D\phi_s)|+|\psi_s(D\phi_{\rm amp})|
                  \le \frac{N(a)}P,\qquad D=-x\partial_x .
\end{equation}
All pairings are absolutely convergent.
Together with Corollary~\ref{centralspacev4:ampdrift},
this supplies the physical dilation entries of the
central two-by-two parameter-transport numerator.
\end{theorem}

\begin{proof}
Let $\phi_i=(u_i,v_i)$ be either column.
On $[0,x_c]$, \eqref{weakdriftv4:coldweight} implies
\[
 \int_0^{x_c}m|p\,Du_i|\,dx
 \le N(a)\int_0^{x_c}m_\nu|u_i'|\,dx
          +\frac{N(a)}P\int_0^{x_c}|u_i'|\,dx
 \le N(a)\mu+\frac{N(a)}P .
\]
The last step is precisely the natural-fuel derivative
bound and finite-interval variation estimate of
Theorem~\ref{centralspacev4:variation}. Since $\mu\le N/P$,
this is $N/P$.

Between $x_c$ and any fixed hot logarithmic analysis cut,
$m\le N(a)/P$, $x$ is bounded, and
\eqref{weakdriftv4:globalpoint} bounds $p$ polynomially.
The same finite-interval fuel variation therefore gives
$N/P$ on this interval. Beyond a sufficiently wide hot
cut, the central-column Gaussian-weighted fuel derivative
tail, with a fixed polynomial spatial weight, is an
arbitrarily small inverse power of $P$. The global
bound $|p|\le N(1+x)$ makes this remaining pairing at
most $N/P$ as well. This uses no unweighted total
variation at infinity.

Finally \eqref{weakdriftv4:globalpoint} and the
temperature estimate \eqref{centralspacev4:tempTV},
with polynomial weight $J=1$, give
\[
 \int_0^\infty m|v\,Dv_i|\,dx
       \le N(a)\int_0^\infty(1+x)m|Dv_i|\,dx
       \le N(a)/P.
\]
Adding fuel and temperature proves \eqref{weakdriftv4:result}
and absolute convergence. The sign convention for $D$
does not affect these absolute estimates.
\end{proof}

\section{The physical parameter derivative of the amplitude eigenvalue}
\label{ampparamv4:section}

Fix $\nu\in[1/2,1)$, put $L=\nu^{-1}$, and use the actual
constructed family. A dot means $\beta\partial_\beta$ at fixed
physical $x$. Write $E=e^w$, $r=LEf$, $D=-x\partial_x$,
$M(u,v)=(u,0)$, and
\[
 C_r h=(-1,L)\sqrt E\,h.
\]
The central columns and their dual rows have the normalizations
of Section~\ref{centralspacev4:section}. Define the physical
reaction-derivative factor
\begin{equation}\label{ampparamv4:reactionfactor}
 \mathcal B_\beta(u,v)
   =\sqrt E\{\dot w(u+fv)+\dot f\,v\}
   =\sqrt E\left\{\dot w\,u
                    +f\frac{\dot r}{r}v\right\}.
\end{equation}
The second equality is exact, since $r=LEf>0$.
No differentiation of an asymptotic error is involved.
The factor $\mathcal B_\beta$ is used on the operator domain
and on the central columns; no boundedness on the entire
Gaussian $L^2$ space is asserted.

\begin{lemma}[Reaction derivative on the actual central columns]
\label{ampparamv4:reaction}
For $i\in\{s,{\rm amp}\}$,
\begin{equation}\label{ampparamv4:reactionbound}
 \|\mathcal B_\beta\phi_i\|_{L^2(m)}\le N(a).
\end{equation}
All tails in this estimate are over the full half-line.
\end{lemma}
\begin{proof}
The actual fixed-physical-point bounds proved in
Theorem~\ref{assemblev3:theorem} are
\[
 |\dot w|\le C(1+|\eta|_-),\qquad
 |\dot r/r|\le C(1+|\eta|),
 \qquad \eta=c_0+P(x-1).
\]
They follow from the regional differentiated equations and
matching velocities; neither a derivative of $P=\sqrt{2\max E/\nu}$
nor a differentiated profile asymptotic is being used.
Choose fixed cold and hot cuts wide enough for the estimates below.

On the cold interval, $1+|\eta|\le CP$, $f\le P$, and $E$
can be smaller than any chosen fixed inverse power of $P$.
The polynomial Gaussian column norms therefore give
\[
 \|1_{x\le x_c}\mathcal B_\beta\phi_i\|
 \le N(a)P^2\sqrt{\sup_{[0,x_c]}E}\le N(a).
\]
On the logarithmic strip between the cuts, the actual column
values, $f$, $\dot w$, and $\dot r/r$ are polynomial by
Lemma~\ref{centralspacev4:local} and the displayed derivative
bounds. The profile scale gives
\[
 \int_{x_c}^{x_h}E m\,dx
 =\nu P\int_{\eta(x_c)}^{\eta(x_h)}q_\beta(\eta)m(x(\eta))\,d\eta
 \le N(a),
\]
because $q_\beta\le1/2$, $m\asymp m(1)$ there,
$Pm(1)\asymp\sqrt a$, and the inner length is $O(\log P)$.
This proves the strip contribution.

For the complete hot half-line use
Lemma~\ref{centralspacev4:hot}. The cut can be chosen so that,
for a fixed $H\ge4$ and all $x\ge x_h$,
\[
 \begin{aligned}
 |u_i(x)|&\le N(a)P^{-H}(1+x)^{1/2},\\
 |v_i(x)|&\le N(a)(1+x)^{1/4},\qquad
 f(x)\le P^{-H}(1+x)^{1/4}.
 \end{aligned}
\]
The last bound is the reference power comparison applied to
its arbitrarily small value at this enlarged cut. Also
$E\le CP^2/(1+x)^2$, $|\dot w|\le C$, and
$|\dot r/r|\le CP(1+x)$ there. Thus the two terms of
\eqref{ampparamv4:reactionfactor} obey
\[
 \sqrt E\,|\dot w u_i|
       \le N(a)P^{1-H}(1+x)^{-1/2},\qquad
 \sqrt E f|\dot r/r|\,|v_i|
       \le N(a)P^{2-H}(1+x)^{1/2}.
\]
Their Gaussian norms are polynomially bounded, including
$x\to\infty$. Combining all three regions proves
\eqref{ampparamv4:reactionbound}.
\end{proof}

\begin{lemma}[A fixed local operator domain and physical spectral derivatives]
\label{ampparamv4:domain}
At every sufficiently large base parameter $\beta_0$, put
$a_0=a(\beta_0)$ and
$\mathcal H_0=L^2((0,\infty),e^{-a_0x^2/2}\,dx)^2$.
For $\beta$ in a sufficiently small neighborhood of $\beta_0$,
the physical differential expression $\mathcal L_\beta$ has a
closed realization on $\mathcal H_0$ with the common domain
\[
 \mathcal D_0=\left\{U:\ v=e^{-a_0x^2/4}U\in H^2(0,\infty)^2,
                 \ x^2v\in L^2, \ v'(0)=0\right\}.
\]
The map $\beta\mapsto\mathcal L_\beta$ is $C^1$ from
$\mathcal D_0$ to $\mathcal H_0$, and its physical derivative is
\begin{equation}\label{ampparamv4:Ldot}
 \dot{\mathcal L}_\beta U
       =\dot a\,DU+\dot\mu\,MU+C_r\mathcal B_\beta U.
\end{equation}
Both actual central eigenvalues are locally $C^1$.
Their individual Riesz projections are locally $C^1$ as maps
$\mathcal H_0\to\mathcal D_0$. The actual amplitude column
with physical normalization $\phi_{{\rm amp},u}(0)=1$ is
locally $C^1$ into $\mathcal D_0$.
The neighborhood in this assertion may depend on the base
profile; no uniform quantitative bound for a projection
derivative is asserted here.
\end{lemma}

\begin{proof}
First, $E$ and $r$ are genuinely $C^1$ into $L^\infty$.
For clarity, on a compact parameter neighborhood the proved
hot bounds give, for $x\ge2$,
\[
 \begin{aligned}
 E(x)&\le C_Jx^{-2},& r(x)&\le C_Jx^{-7/4},\\
 |\dot E(x)|&\le C_Jx^{-2},& |\dot r(x)|&\le C_Jx^{-3/4}.
 \end{aligned}
\]
The derivatives are continuous on compact spatial intervals
by the regional $C^1$ construction, including the fixed-point
norm remainder justification in Lemma~\ref{hotregv4:Frechet},
and the matched physical interface derivatives. Their displayed
tails vanish uniformly on the parameter neighborhood. Splitting
at a large fixed spatial point proves continuity in $L^\infty$;
the pointwise fundamental theorem of calculus then proves
$L^\infty$ differentiability. This is also the argument in
Step 8 of Theorem~\ref{assemblev3:theorem}.

At the base parameter, the common-space scalar domain theorem
in Section~\ref{fuelv4:section}, and the thermal oscillator
domain, give exactly $\mathcal D_0$. The remaining matrix
entries are bounded multipliers: they are $E$, $Ef=r/L$,
$LE$, $r$, and $\mu$. Hence the full operator is closed on
this domain and its graph norm is equivalent to the displayed
oscillator norm.
The only unbounded varying coefficient is $-a x\partial_x$.
It is bounded from $\mathcal D_0$ to $\mathcal H_0$.
Conjugation by $e^{-a_0x^2/4}$ sends $x\partial_x$ to
$x\partial_x+(a_0/2)x^2$, and
\[
 \|xv'\|_2^2=-\operatorname{Re}\langle v'',x^2v\rangle
                         +\|v\|_2^2
 \le\tfrac12\|v''\|_2^2+\tfrac12\|x^2v\|_2^2+\|v\|_2^2.
\]
Integration by parts is first performed on a smooth oscillator
core and extended by its graph density. The scalar matching
functions are $C^1$, so all coefficients now give a $C^1$
map $\mathcal D_0\to\mathcal H_0$.

To check closedness and the resolvent statement directly, let
$z$ lie on a fixed compact contour in the base resolvent set.
Then $(z-\mathcal L_{\beta_0})^{-1}$ is bounded from
$\mathcal H_0$ to $\mathcal D_0$. For sufficiently nearby
parameters,
\[
 \| (\mathcal L_\beta-\mathcal L_{\beta_0})
                      (z-\mathcal L_{\beta_0})^{-1}\|<1/2
\]
uniformly on the contour. The Neumann inverse of the resulting
factorization gives a closed operator on $\mathcal D_0$ and
a $C^1$ resolvent in
$\mathcal L(\mathcal H_0,\mathcal D_0)$. Its derivative is
$\dot R(z)=R(z)\dot{\mathcal L}R(z)$.
Contour integration proves the same regularity of its Riesz
projections and local constancy of their finite ranks.

We verify that these branches are the actual central modes,
rather than just modes of a different Gaussian realization.
Every actual normalized central column for nearby parameters
has polynomial spatial growth together with its first derivative,
by Section~\ref{centralspacev4:section}. Its second derivative
has polynomial growth by the exact differential equation.
Consequently it belongs to $\mathcal D_0$ and has its actual
eigenvalue in the common realization. Choose the base central
contour $|z|=\rho a_0$; its rank is two and stays two nearby.
Both actual central eigenvalues remain inside it by their proved
size bounds. They are distinct and simple, so they exhaust that
rank. The two disjoint small contours around their base values
retain rank one, and therefore each contains exactly one of the
actual central eigenvalues. Their opposite signs identify them.
This proves the asserted identification without assuming prior
continuity of eigenvectors or differentiating an asymptotic formula.

For a rank-one branch choose a nonzero base column $V_0$ and
put $V_\beta=\Pi_i(\beta)V_0$. A fixed bounded functional
nonzero at $V_0$ expresses the eigenvalue as the quotient
of its values on $\mathcal L_\beta V_\beta$ and $V_\beta$;
these are $C^1$ quantities and the denominator stays nonzero.
For the amplitude branch, evaluation of the first component at
zero is bounded on $\mathcal D_0$ and equals one at the base
normalization. Division by $V_{\beta,u}(0)$ therefore gives
the actual $C^1$ core-normalized column.
Finally direct differentiation of the physical expression gives
\eqref{ampparamv4:Ldot}. Although $f$ itself is unbounded at
infinity, the operator entries and their derivatives use only
$E$ and $Ef=r/L$, which have the proved $L^\infty$ regularity.
\end{proof}

\begin{theorem}[Sharp physical amplitude eigenvalue derivative]
\label{ampparamv4:lambda}
For the actual family,
\begin{equation}\label{ampparamv4:lambdabound}
 |\dot\lambda_{\rm amp}|\le N(a)\mu.
\end{equation}
More generally both central input columns satisfy the sharp
amplitude-row numerator bound
\begin{equation}\label{ampparamv4:numerator}
 |\psi_{\rm amp}(\dot{\mathcal L}_\beta\phi_i)|
                 \le N(a)\mu,
 \qquad i\in\{s,{\rm amp}\}.
\end{equation}
\end{theorem}
\begin{proof}
By the exact derivative formula, the sharp dilation pairing of
Corollary~\ref{centralspacev4:ampdrift}, the proved bounds
$|\dot a|\le C$, $|\dot\mu|\le C\mu$, and the polynomial
ordinary row and column norms,
\[
 |\psi_{\rm amp}(\dot a D\phi_i+\dot\mu M\phi_i)|
                                                \le N(a)\mu.
\]
For the reaction term, the direct adjoint theorem and
Lemma~\ref{ampparamv4:reaction} give
\[
 |\psi_{\rm amp}(C_r\mathcal B_\beta\phi_i)|
 \le\|C_r^*\psi_{\rm amp}\|
                      \|\mathcal B_\beta\phi_i\|
 \le N(a)\mu.
\]
This proves \eqref{ampparamv4:numerator}.
At each base parameter, Lemma~\ref{ampparamv4:domain}
permits differentiation of
$\mathcal L\phi_{\rm amp}=\lambda_{\rm amp}\phi_{\rm amp}$
in its fixed local space. Apply the base eigenrow, held fixed
while performing this differentiation. The terms containing
$\dot\phi_{\rm amp}$ cancel, and dual normalization gives
\[
 \dot\lambda_{\rm amp}
       =\psi_{\rm amp}(\dot{\mathcal L}_\beta\phi_{\rm amp}).
\]
No derivative of the moving Gaussian measure occurs in this
identity: the row is applied at the base point, not differentiated.
Equation~\eqref{ampparamv4:lambdabound} follows.
\end{proof}

\begin{lemma}[Physical row derivatives and the one controlled connection]
\label{ampparamv4:functional}
The core-normalized amplitude eigenrow is locally $C^1$ as
a physical bounded functional on the fixed space $\mathcal H_0$.
Writing its actual density against $m_\beta=e^{-a(\beta)x^2/2}$
as $\psi_\beta$, the functional derivative satisfies
\begin{equation}\label{ampparamv4:rowconvention}
 (\dot\psi_{\rm phys})(U)
 =\int_0^\infty
       \left(\dot\psi_\beta-\tfrac12\dot a\,x^2\psi_\beta\right)
           \mathbin{\cdot} U\,m_\beta\,dx
\end{equation}
for compactly supported smooth inputs. The combined density
on the right represents the bounded functional derivative at
the base point. The formula does not identify that derivative
with the derivative of the density alone.

If $\phi_s(\beta)$ is any locally $C^1$ choice of the weak
column whose value at the base point is the stated normalized
column, then
\begin{equation}\label{ampparamv4:oneconnection}
 |\psi_{\rm amp}(\dot\phi_s)|\le N(a)\mu P.
\end{equation}
This contraction is unchanged by differentiable rescaling
that preserves the value of the weak column at the base point.
\end{lemma}
\begin{proof}
The physical amplitude row in the fixed space is explicitly
\[
 \ell_\beta U=[\Pi_{\rm amp}(\beta)U]_u(0).
\]
This is $C^1$ in $\mathcal H_0^*$ because the projection is
$C^1$ from $\mathcal H_0$ to $\mathcal D_0$ and the core
evaluation is bounded on $\mathcal D_0$.
It equals the actual normalized physical eigenrow. To verify
this last assertion with no Gaussian-space identification
assumed, the actual adjoint density and its spatial derivative
have polynomial growth by Lemma~\ref{directv4:tail-growth}.
Thus
$\chi_\beta=(m_\beta/m_{\beta_0})\psi_\beta$ represents a
bounded functional on $\mathcal H_0$ whenever
$a(\beta)>a_0/2$. Its adjoint eigenidentity on the smooth
Neumann core extends to $\mathcal D_0$ by graph density;
all boundary terms are justified by the polynomial bounds
and the fixed Gaussian. Its normalization on the actual
amplitude column is one. Uniqueness of the rank-one dual
row proves that this functional is $\ell_\beta$.

Its fixed-space density $\chi_\beta$ is consequently $C^1$
in $L^2(m_{\beta_0})$. On each compact spatial interval,
$\psi_\beta=(m_{\beta_0}/m_\beta)\chi_\beta$ is $C^1$
in local $L^2$. Differentiating this identity gives
\eqref{ampparamv4:rowconvention}; the combined expression
is the fixed-space derivative density and hence defines a
bounded functional globally. This argument asserts local
functional regularity, not a uniform norm estimate for its
parameter derivative.

For the second assertion differentiate the weak eigen-equation
in the same fixed local domain and apply the amplitude row.
Orthogonality to the weak column gives exactly
\[
 (\lambda_s-\lambda_{\rm amp})
             \psi_{\rm amp}(\dot\phi_s)
       =\psi_{\rm amp}(\dot{\mathcal L}_\beta\phi_s).
\]
The numerator is bounded by \eqref{ampparamv4:numerator}.
The proved eigenvalue asymptotics and $\mu P\to0$ imply
\[
 |\lambda_s-\lambda_{\rm amp}|
    =\frac{a^4}{(1-\nu)P}(1+o(1)),
\]
so its reciprocal is bounded by $N(a)P$. This proves
\eqref{ampparamv4:oneconnection}. A normalization derivative
adds a multiple of $\phi_s$, annihilated by the amplitude row.
\end{proof}

\section{The physical amplitude column and its diagonal connection}
\label{ampdiagv4:section}

All derivatives below are $\dot{}=\beta\partial_\beta$ at fixed
physical $x$. Use the actual core normalization
$\phi_{{\rm amp},u}(0)=1$, the dual normalization
$\psi_i\phi_j=\delta_{ij}$, and the common Gaussian space
$\mathcal X=L^2((0,\infty),m\,dx)^2$ at the parameter being
estimated. Write
\[
 \Pi=\Pi_s+\Pi_{\rm amp},\qquad Q=I-\Pi,\qquad
 \mathcal R_Q(z)=(z-\mathcal L)^{-1}Q,
\]
where the last expression is continued analytically across
the two central eigenvalues. Constants may depend on the fixed
diffusivity $\nu\in[1/2,1)$ and on fixed logarithmic cuts.

\begin{lemma}[Weak-row parameter numerators]
\label{ampdiagv4:weaknumerator}
For $i\in\{s,{\rm amp}\}$,
\begin{equation}\label{ampdiagv4:weaknumeratorbound}
 |\psi_s(\dot{\mathcal L}\phi_i)|\le N(a)/P.
\end{equation}
In particular $|\dot\lambda_s|\le N(a)/P$.
\end{lemma}
\begin{proof}
Use the exact identity
$\dot{\mathcal L}=\dot aD+\dot\mu M+C_r\mathcal B_\beta$
from Lemma~\ref{ampparamv4:domain}. The weak dilation bound
of Theorem~\ref{weakdriftv4:pairings}, $|\dot a|\le C$,
$|\dot\mu|\le C\mu$, and the polynomial ordinary row and
column bounds control the first two terms by $N(a)/P$.
Here $\mu P\to0$. The direct burning bound and
Lemma~\ref{ampparamv4:reaction} give
\[
 |\psi_s C_r\mathcal B_\beta\phi_i|
 \le \|C_r^*\psi_s\|\,
                   \|\mathcal B_\beta\phi_i\|
 \le N(a)/P.
\]
The fixed-domain differentiation of
Lemma~\ref{ampparamv4:domain} allows the base weak row to be
applied to the differentiated weak eigen-equation. Its column
derivative cancels, giving
$\dot\lambda_s=\psi_s\dot{\mathcal L}\phi_s$.
This does not require a particular differentiable normalization
of the weak column.
\end{proof}

\begin{lemma}[Polynomial derivative of the core-normalized column]
\label{ampdiagv4:column}
The actual physical amplitude column satisfies
\begin{equation}\label{ampdiagv4:columnbound}
 \|\dot\phi_{\rm amp}\|_{\mathcal X}\le N(a).
\end{equation}
This bound is uniform for large profiles. Its proof uses local
fixed-domain differentiability, without a uniform comparison
of Gaussian spaces at different parameters.
\end{lemma}
\begin{proof}
Fix a base parameter and abbreviate
$\lambda=\lambda_{\rm amp}$, $\phi=\phi_{\rm amp}$.
All norms and operators in this proof are at this base point.
The local common-domain result supplies the physical derivative
$\dot\phi$ in the operator domain. Decompose it as
\[
 \dot\phi=c\phi+d\phi_s+W,\qquad
 c=\psi_{\rm amp}\dot\phi,\quad d=\psi_s\dot\phi,
 \quad W=Q\dot\phi.
\]
Differentiating the eigen-equation and applying the weak row
and $Q$ gives the exact identities
\begin{equation}\label{ampdiagv4:decomposedderivative}
 d=\frac{\psi_s\dot{\mathcal L}\phi}{\lambda-\lambda_s},
 \qquad
 W=\mathcal R_Q(\lambda)\dot{\mathcal L}\phi.
\end{equation}
The denominator is bounded below by $a^4/(2(1-\nu)P)$,
by the proved central eigenvalue asymptotics. Thus
Lemma~\ref{ampdiagv4:weaknumerator} gives $|d|\le N(a)$.
This is the only small-eigenvalue division in this proof.

For $0<\rho\le1/64$ and $|z|\le\rho a/2$,
Proposition~\ref{frozenallv4:strip} and Theorem~\ref{burnlowv4:theorem}
give $\|\mathcal R_Q(z)\|+\|\mathcal R_Q(z)C_r\|\le N(a)$.
Consequently the exact derivative factorization, together
with Corollary~\ref{centralspacev4:dilationnorm} and
Lemma~\ref{ampparamv4:reaction}, gives
\begin{equation}\label{ampdiagv4:Qnorm}
 \|W\|_{\mathcal X}\le N(a).
\end{equation}
In this step $C_r$ is retained with its reduced resolvent;
its unrestricted multiplier norm is not used.

We need a polynomial estimate for $W_u(0)$ to recover $c$.
Choose $b=a^{-1/2}$; for large profiles $[0,b]$ lies strictly
inside the cold interval. The weights $m$ and $1$ are uniformly
comparable there. Also $E$, $Ef$ and their matrix coefficients
are bounded there by a fixed polynomial, in fact by arbitrarily
small inverse powers of $P$. Put $F=Q\dot{\mathcal L}\phi$.
On this interval
\[
 \|F\|_{L^2(0,b)^2}\le N(a).
\]
Indeed the localized norms of $\dot aD\phi$ and
$\dot\mu M\phi$ are polynomial. The reaction term is
$C_r\mathcal B_\beta\phi$ and $\sqrt E\le1$ here, so its
localized norm is polynomial as well. Finally
\[
 (I-Q)\dot{\mathcal L}\phi
 =\phi_s\,\psi_s\dot{\mathcal L}\phi
       +\phi\,\psi_{\rm amp}\dot{\mathcal L}\phi
\]
has polynomial localized norm by the proved numerator bounds
and polynomial column norms. No global norm estimate for
$\dot{\mathcal L}\phi$ is required.

Apply \eqref{ampv4:coretrace} to $(\mathcal L-\lambda)W=-F$
on $[0,b]$. The local bound for $F$ and \eqref{ampdiagv4:Qnorm}
give $|W_u(0)|\le N(a)$.

The core trace of $\phi_s$ is polynomial by the same local
estimate, already used in Theorem~\ref{centralspacev4:variation}.
Differentiating the exact normalization $\phi_u(0)=1$ gives
$\dot\phi_u(0)=0$. Hence
\[
 c=-d\phi_{s,u}(0)-W_u(0),\qquad |c|\le N(a).
\]
Together with \eqref{ampdiagv4:Qnorm}, the bound on $d$,
and the polynomial column norms, this proves
\eqref{ampdiagv4:columnbound}. Every quantitative bound was
obtained at the arbitrary base parameter; the size of the
neighborhood used to construct its derivative does not enter.
\end{proof}

\begin{lemma}[A natural-weight bound for the differentiated cold fuel]
\label{ampdiagv4:cold}
For a sufficiently wide fixed logarithmic cold cut,
\begin{equation}\label{ampdiagv4:coldbound}
 \sup_{0\le x\le x_c}m_\nu(x)
                |\dot\phi_{{\rm amp},u}(x)|\le N(a)\mu.
\end{equation}
The derivative here is at fixed physical $x$; the position
of the analysis cut is not differentiated.
\end{lemma}
\begin{proof}
Write $\phi_{\rm amp}=(u,v)$ and $\lambda=\lambda_{\rm amp}$.
The exact first eigen-equation is
\[
 \nu u''-axu'+(\mu-E-\lambda)u-Efv=0.
\]
Its physical derivative, justified in the fixed domain,
gives the zero-Cauchy-data Volterra equation
\begin{equation}\label{ampdiagv4:coldVolterra}
 \dot u=\mathcal V_\nu
       \bigl[(\lambda-\mu+E)\dot u+g_0+g_R\bigr],
\end{equation}
where
\[
 \begin{aligned}
 g_0&=\dot a\,x u'+(\dot\lambda-\dot\mu)u,\\
 g_R&=\dot E\,u+\dot{(Ef)}\,v+Ef\dot v.
 \end{aligned}
\]
Both $\dot u(0)=0$ and $\dot u'(0)=0$ follow by
differentiating the core and Neumann normalizations in the
operator domain. No derivative of a cut boundary condition is
being imposed.

Set $s(x)=ax^2/(2\nu)$ and
$\|g\|_* =\sup_{[0,x_c]}e^{-s(x)}|g(x)|$.
The positive Volterra kernel obeys the exact identity
\[
 \mathcal V_\nu(e^s)(x)=\frac{e^{s(x)}-1}{a},
 \qquad \|\mathcal V_\nu g\|_*\le a^{-1}\|g\|_*.
\]
It also maps the restricted common Gaussian space into this
weighted supremum with polynomial norm. Directly, $x_c<1$ and
\[
 \begin{aligned}
 e^{-s(x)}|\mathcal V_\nu g(x)|
 &\le C\int_0^{x_c}e^{-s(y)}|g(y)|\,dy\\
 &\le C\|g\|_{L^2(m;[0,x_c])}
       \left(\int_0^{x_c}e^{-2s(y)}m(y)^{-1}\,dy\right)^{1/2}
 \\
 &\le C\|g\|_{L^2(m;[0,x_c])}.
 \end{aligned}
\]
The constants are uniform since $2/\nu-1>0$.

The natural fuel derivative bound
\eqref{centralspacev4:naturalfuel} gives $\|xu'\|_*\le N(a)\mu$.
Also $u(0)=1$ and the polynomial fuel variation give
$\|u\|_*\le N(a)$. Theorem~\ref{ampparamv4:lambda}
and $|\dot\mu|\le C\mu$ therefore imply
$\|g_0\|_*\le N(a)\mu$.
Let $E_c=\sup_{[0,x_c]}E$. The actual physical profile
derivative bounds give, throughout this interval,
\[
 |\dot E|\le CP E_c,\qquad
 |\dot{(Ef)}|\le CP^2E_c,\qquad |Ef|\le PE_c.
\]
They use $|\dot w|+|\dot r/r|\le CP$ and $f\le P$.
By Lemma~\ref{ampdiagv4:column} and the ordinary column bounds,
\[
 \|g_R\|_{L^2(m;[0,x_c])}\le N(a)P^2E_c.
\]
Choose the fixed cut so wide that $E_c\le P^{-10}$.
The proved scale relations imply $\mu\ge P^{-3}$ for all
sufficiently large profiles: indeed
$\log\mu/\log P\to-1/\nu\ge-2$.
Thus $\|\mathcal V_\nu g_R\|_*\le N(a)\mu$.

Finally $(|\lambda-\mu|+E_c)/a=o(1)$.
Taking the weighted supremum in
\eqref{ampdiagv4:coldVolterra} and absorbing its first term
proves \eqref{ampdiagv4:coldbound}. This estimate uses the
actual parameter derivative equation and a weighted contraction;
it is not obtained by differentiating a profile remainder.
\end{proof}

\begin{theorem}[The sharp physical diagonal amplitude connection]
\label{ampdiagv4:theorem}
In the fixed physical core normalization,
\begin{equation}\label{ampdiagv4:connection}
 |\psi_{\rm amp}(\dot\phi_{\rm amp})|
                \le N(a)\mu P.
\end{equation}
Equivalently the derivative of the physical normalized dual
functional satisfies
\[
 |(\dot\psi_{{\rm amp},{\rm phys}})(\phi_{\rm amp})|
                \le N(a)\mu P.
\]
The physical dual derivative includes the Gaussian correction
in \eqref{ampparamv4:rowconvention}.
\end{theorem}
\begin{proof}
Use the proved actual adjoint decomposition
\[
 \begin{gathered}
 \psi_{\rm amp}=c_0H_0+J,\qquad
 H_0=((m_\nu/m)U_0,0),\quad U_0=f/f(0),\\
 |c_0|\le N(a),\qquad \|J\|\le N(a)\mu P.
 \end{gathered}
\]
On the cold interval $0<U_0\le1$. Lemma~\ref{ampdiagv4:cold}
therefore gives
\[
 \left|\int_0^{x_c}m_\nu U_0\dot u\,dx\right|
                                      \le N(a)\mu.
\]
The exterior estimate from the proof of
Theorem~\ref{ampadjv4:theorem} is
\[
 |H_0(x)|\le N(a)\mu P(1+x)^{1/4},\qquad x\ge x_c.
\]
Its common Gaussian norm on that full exterior half-line
is at most $N(a)\mu P$. By
Lemma~\ref{ampdiagv4:column}, both its pairing with
$\dot\phi_{\rm amp}$ and the pairing
$J\dot\phi_{\rm amp}$ are bounded by $N(a)\mu P$.
Adding the cold contribution proves
\eqref{ampdiagv4:connection}.
Finally differentiate the exact physical normalization
$\psi_{\rm amp}\phi_{\rm amp}=1$ using the fixed-space
functional regularity in Lemma~\ref{ampparamv4:functional}.
It gives
\[
 (\dot\psi_{{\rm amp},{\rm phys}})(\phi_{\rm amp})
               +\psi_{\rm amp}(\dot\phi_{\rm amp})=0,
\]
which proves the equivalent statement.
\end{proof}

\section{Adjoint dilation graphs and quantitative central projections}
\label{centralgraphv4:section}

Fix a diffusivity in the constructed near-equality range.
A dot denotes $\beta\partial_\beta$ at fixed physical $x$.
Use $X=L^2((0,\infty),m\,dx)$, $m=e^{-ax^2/2}$,
$D=-x\partial_x$, and the actual central columns and
physical dual functionals. The formal Gaussian adjoint of
$D$ is
\[
 D^*p=xp'+(1-ax^2)p.
\]
The assertions below justify this expression as a bounded
row action on the central densities. Constants denoted by
$N(a)$ are fixed polynomials and may change a finite number
of times.

\begin{lemma}[A free adjoint oscillator graph]
\label{centralgraphv4:free}
Let $\mathcal A_d=d\partial_x^2-ax\partial_x$, with
$d\in[1/2,1]$, $a\ge1$, and Neumann condition at zero.
For every $p$ in its common-Gaussian adjoint domain,
\begin{align}
 \|D^*p\|_X
   &\le C\|p\|_X+\frac Ca\|\mathcal A_d^*p\|_X,
                         \label{centralgraphv4:Dgraph}\\
 a\|x^2p\|_X
   &\le C\|p\|_X+\frac Ca\|\mathcal A_d^*p\|_X.
                         \label{centralgraphv4:moment}
\end{align}
The constant is uniform in $a$ and $d$.
Here $\mathcal A_d^*$ is the adjoint in the common
weight $m$, including when $d\ne1$.
\end{lemma}

\begin{proof}
Put $T=\sqrt m$, $b=a(1-d)$, $c=a^2(2-d)/4$, and
\[
 H_0=-d\partial_x^2+cx^2,\qquad
 H_d=-T\mathcal A_dT^{-1}=H_0+bx\partial_x-da/2.
\]
The common Neumann oscillator domain is
\[
 \mathcal D=\{v\in H^2(0,\infty):x^2v\in L^2,\ v'(0)=0\}.
\]
On this domain the adjoint expression is
\[
 H_d^*=H_0-bx\partial_x-a(1-d/2).
\]
It has the same domain. One way to verify this last point,
rather than presume it from a formal expression, is to use
the relative bound below for both signs of the drift.
Each expression is closed on $\mathcal D$, and for a
sufficiently large positive shift its inverse solves its
closed coercive form. The two forms are adjoints.
Integration by parts on the smooth oscillator core and
uniqueness of those shifted inverses then identify their
operator adjoints. There is no boundary change at zero,
since the drift coefficient $bx$ vanishes there.

For completeness, the exact oscillator identity is
\[
 \|H_0v\|^2
   =d^2\|v''\|^2+c^2\|x^2v\|^2
                +2dc\|xv'\|^2-2dc\|v\|^2 .
\]
Together with
$d^2\|v''\|^2+c^2\|x^2v\|^2
 \ge2dc(\|xv'\|^2-\|v\|^2)$,
it gives
\[
 \|xv'\|\le \frac{\|H_0v\|}{2\sqrt{dc}}+\|v\|,
 \qquad
 \frac b{2\sqrt{dc}}
   =\frac{1-d}{\sqrt{d(2-d)}}\le\frac1{\sqrt3}<1.
\]
Hence
\begin{equation}\label{centralgraphv4:H0}
 \|H_0v\|\le C\{\|H_d^*v\|+a\|v\|\}.
\end{equation}
The first oscillator identity also gives
\[
 \|v''\|+a^2\|x^2v\|+a\|xv'\|
       \le C\{\|H_0v\|+a\|v\|\}.
\]
The estimates hold first on the smooth core and then by
graph density. Finally
\[
 TD^*T^{-1}v=xv'+(1-ax^2/2)v .
\]
Insert \eqref{centralgraphv4:H0} and use the unitarity of
$T:X\to L^2$. This proves both assertions.
\end{proof}

\begin{lemma}[Actual central adjoint graph bounds]
\label{centralgraphv4:adjoint}
For $i\in\{s,{\rm amp}\}$,
\begin{equation}\label{centralgraphv4:adjoint-est}
 \|D^*\psi_i\|_{X^2}+\|x^2\psi_i\|_{X^2}\le N(a).
\end{equation}
Consequently $\psi_iD$, initially defined on the differential
domain, extends to a bounded functional on $X^2$ with
polynomial norm.
\end{lemma}

\begin{proof}
Let $\psi_i=(p,v)$ and $\varsigma=-p+Lv$. The exact
adjoint equations give
\[
 \mathcal A_\nu^*p=(\lambda_i-\mu)p-E\varsigma,\qquad
 \mathcal A_1^*v=\lambda_i v-Ef\varsigma .
\]
Their scalar free adjoint domains are indeed available:
the full reaction matrix is a bounded multiplier for each
fixed profile, so the domain of the full adjoint is the
product of the free adjoint domains. The equations also
show this directly through the maximal-domain
identification.

In addition to $\|\sqrt E\|_\infty\le CP$, the actual
profile satisfies
\begin{equation}\label{centralgraphv4:Ef2}
 \|\sqrt E f\|_\infty\le N(a)P.
\end{equation}
To see this globally, choose wide fixed logarithmic cuts.
On the cold interval $f\le P$ while $E$ is an arbitrarily
small inverse power of $P$. On the intervening logarithmic
strip $f$ is polynomial in $a$ and $E\le CP^2$.
Beyond the hot cut,
$f\le P^{-H}(1+x)^{1/4}$ and
$\sqrt E\le CP/(1+x)$; the resulting power of $1+x$ is
decreasing. These three regions prove
\eqref{centralgraphv4:Ef2} without assuming $f$ bounded
on the full half-line.

Write $b_i=\|\sqrt E\varsigma\|_X=\|C_r^*\psi_i\|_X$.
The preceding equations and multiplier bounds yield
\[
 \|\mathcal A_\nu^*p\|_X+\|\mathcal A_1^*v\|_X
 \le \sqrt2\,(|\lambda_i|+\mu)\|\psi_i\|_{X^2}+N(a)P b_i.
\]
The actual row normalization is polynomial, and the
proved burning bounds are
$b_s\le N(a)/P$, $b_{\rm amp}\le N(a)\mu$.
Since $|\lambda_i|=o(a)$ and $\mu P\to0$, application
of Lemma~\ref{centralgraphv4:free} gives
\eqref{centralgraphv4:adjoint-est}. The functional identity
$\psi_i(DU)=\langle D^*\psi_i,U\rangle_X$ follows first
for smooth compactly supported inputs and then by domain
approximation; its right side supplies the bounded extension.
\end{proof}

\begin{lemma}[The physical left derivative action]
\label{centralgraphv4:left}
The functional $\psi_i\dot{\mathcal L}$, initially on the
common local operator domain, extends to $X^2$ and obeys
\begin{equation}\label{centralgraphv4:left-est}
 \|\psi_i\dot{\mathcal L}\|_{(X^2)^*}\le N(a),
                       \qquad i\in\{s,{\rm amp}\}.
\end{equation}
This is a bound for the row applied to the operator
derivative; it is not yet a bound for the derivative
of the row.
\end{lemma}

\begin{proof}
Use the exact physical derivative
\eqref{ampparamv4:Ldot}. Its full reaction factor need
not be a bounded multiplier on all of $X^2$.
For the present left action split it exactly as
\[
 \dot{\mathcal L}
   =\dot a D+\dot\mu M+C_r\mathcal B_{\rm loc}
                                     +\mathcal E_{\rm far},
\]
where
\[
 \mathcal B_{\rm loc}(u,v)
   =\sqrt E\,\dot w\,u
       +1_{x\le2}\sqrt E f\,(\dot r/r)v,\qquad
 \mathcal E_{\rm far}(u,v)
       =(-1,L)1_{x>2}\dot{(Ef)}v .
\]
For every prescribed fixed $A$,
\begin{equation}\label{centralgraphv4:boundedfactor}
 \|\mathcal B_{\rm loc}\|_{X^2\to X}\le N(a)P,
 \qquad \|\mathcal E_{\rm far}\|_{X^2\to X^2}\le P^{-A}.
\end{equation}
Here are the tail details. On a sufficiently wide cold
cut $|\dot w|+|\dot r/r|\le CP$, $f\le P$, and $\sqrt E$
is as small an inverse power as desired. On the logarithmic
strip, these relative derivatives and $f$ are polynomial
in $a$, so the multiplier is at most $N(a)P$.
On the hot complement $|\dot w|\le C$; between the hot
cut and $2$, $f\le P^{-H}$ and $|\dot r/r|\le CP$, so
its second multiplier is at most $CP^{2-H}$.
Finally, on $x>2$ the actual profile satisfies
\[
 Ef\le e^{-cP}(1+x)^{-1},\qquad
 |\dot r/r|\le CP(1+x).
\]
Thus $|\dot{(Ef)}|\le CP e^{-cP}$ on the entire remote
half-line. This proves \eqref{centralgraphv4:boundedfactor};
no growing relative far-tail multiplier has been treated
as bounded on $X$.

Now use \eqref{centralgraphv4:adjoint-est},
$|\dot a|\le N(a)$, $|\dot\mu|\le N(a)\mu$, and the
polynomial row norms:
\[
 \|\psi_i\dot{\mathcal L}\|
 \le |\dot a|\|D^*\psi_i\|+|\dot\mu|\|\psi_i\|
             +b_i\|\mathcal B_{\rm loc}\|
             +P^{-A}\|\psi_i\|
 \le N(a).
\]
The identity and estimate hold on the common domain and
therefore give the stated continuous extension.
\end{proof}

\begin{theorem}[Quantitative physical central projection derivatives]
\label{centralgraphv4:projections}
In the local fixed-space realization of
Lemma~\ref{ampparamv4:domain}, the individual physical
Riesz projections satisfy
\begin{equation}\label{centralgraphv4:projection-est}
 \|\dot\Pi_s\|_{X^2\to X^2}
       +\|\dot\Pi_{\rm amp}\|_{X^2\to X^2}\le N(a).
\end{equation}
The norm is evaluated at the base parameter, so $X$ is
its actual Gaussian space. No Gaussian density derivative
is substituted for a physical functional derivative.
\end{theorem}

\begin{proof}
The local $C^1$ domain and projection statements are
Lemma~\ref{ampparamv4:domain}; the issue here is their
quantitative size. Put $\Pi_c=\Pi_s+\Pi_{\rm amp}$,
$Q_c=I-\Pi_c$, and
\[
 R_c(z)=(z-\mathcal L|_{Q_cX^2})^{-1}Q_c.
\]
The ordinary reduced theorem and the jointly reduced
burning theorem give at both central eigenvalues
\begin{equation}\label{centralgraphv4:reduced}
 \|R_c(\lambda_i)\|+\|R_c(\lambda_i)C_r\|\le N(a).
\end{equation}
Indeed $|\lambda_i|=o(a)$, so these points lie inside the
common fixed-low half-disc; no division by $\lambda_i$
is involved.

The actual right action has the structured form
\[
 \dot{\mathcal L}\phi_i=g_i+C_r h_i,\qquad
 g_i=\dot a D\phi_i+\dot\mu M\phi_i,\qquad
 h_i=\mathcal B_\beta\phi_i,\qquad
 \|g_i\|+\|h_i\|\le N(a).
\]
This is exactly Corollary~\ref{centralspacev4:dilationnorm}
and Lemma~\ref{ampparamv4:reaction}.
Differentiating the right and left spectral equations,
and using $\Pi_i\dot\Pi_i\Pi_i=0$, gives
\[
 Q_c\dot\Pi_i\Pi_i
       =R_c(\lambda_i)\dot{\mathcal L}\Pi_i,\qquad
 \Pi_i\dot\Pi_iQ_c
       =\Pi_i\dot{\mathcal L}R_c(\lambda_i).
\]
The first is polynomial by the structured right action,
\eqref{centralgraphv4:reduced}, and the row normalization.
The second is polynomial by Lemma~\ref{centralgraphv4:left}
and the ordinary part of \eqref{centralgraphv4:reduced}.

For the other central index $j\ne i$, the exact blocks are
\[
 \Pi_j\dot\Pi_i\Pi_i
       =\frac{\Pi_j\dot{\mathcal L}\Pi_i}{\lambda_i-\lambda_j},
 \qquad
 \Pi_i\dot\Pi_i\Pi_j
       =\frac{\Pi_i\dot{\mathcal L}\Pi_j}{\lambda_i-\lambda_j}.
\]
Their scalar numerators are already proved:
\[
 |\psi_s(\dot{\mathcal L}\phi_j)|\le N(a)/P,\qquad
 |\psi_{\rm amp}(\dot{\mathcal L}\phi_j)|\le N(a)\mu.
\]
Use Lemma~\ref{ampdiagv4:weaknumerator} for the weak row
and \eqref{ampparamv4:numerator} for the amplitude row.
The exact central gap is a polynomial multiple of $P^{-1}$,
and $\mu P\to0$. Thus division by that gap leaves a
polynomial bound after the row and column normalization
factors are included. The derivative of an idempotent
has only the blocks between its range and complement;
the displayed blocks exhaust those possibilities.
This proves \eqref{centralgraphv4:projection-est}.
\end{proof}

\begin{corollary}[Physical row derivatives and normalization]
\label{centralgraphv4:rows}
For either actual central row, independently of its
differentiable scalar normalization,
\begin{equation}\label{centralgraphv4:offrow}
 \|\dot\psi_i(I-\Pi_i)\|_{(X^2)^*}\le N(a)
\end{equation}
when its value at the base point has the stated
normalization. For a locally $C^1$ normalized column put
$\gamma_i=\psi_i(\dot\phi_i)$. Then exactly
\begin{equation}\label{centralgraphv4:rowformula}
 \dot\psi_i=\psi_i\dot\Pi_i-\gamma_i\psi_i .
\end{equation}
In particular the actual core-normalized amplitude row
has $\|\dot\psi_{\rm amp}\|\le N(a)$, using the separately
proved diagonal connection
$|\gamma_{\rm amp}|\le N(a)\mu P$.

If a physical row is written as
$\psi_iU=\int p_i(x)\cdot U(x)m(x)\,dx$, its derivative
in this statement is represented by
\[
 p_{i,\rm phys}^{\,\boldsymbol\cdot}
       =\dot p_i-\tfrac12\dot a\,x^2p_i.
\]
The term involving the Gaussian is essential. The graph
moment in \eqref{centralgraphv4:adjoint-est} also controls
that correction in $X^2$.
\end{corollary}

\begin{proof}
Differentiate $\psi_i\Pi_i=\psi_i$ and use
$\psi_i\dot\Pi_i\Pi_i=0$. This gives
$\dot\psi_i(I-\Pi_i)=\psi_i\dot\Pi_i$.
The base row norm and \eqref{centralgraphv4:projection-est}
prove \eqref{centralgraphv4:offrow}.
Differentiation of $\psi_i\phi_i=1$ gives
$\dot\psi_i\phi_i=-\gamma_i$, proving
\eqref{centralgraphv4:rowformula}. The amplitude diagonal
bound is the independent theorem in
Section~\ref{ampdiagv4:section}. Finally differentiate the
physical integral on compactly supported smooth inputs.
Lemma~\ref{ampparamv4:functional} identifies the combined density
with the derivative of the physical functional. Its proof applies
also to the weak row, using $F\Pi_s/(F\phi_s)$ with $F$ a fixed
functional nonzero on the base column, as in
Lemma~\ref{weakgaugev4:theorem}. The graph estimate supplies
the Gaussian moment needed to extend the identity.
\end{proof}

\section{A physical unit-norm gauge for the weak mode}
\label{weakgaugev4:section}

\begin{lemma}[The weak Gaussian normalization and its connection]
\label{weakgaugev4:theorem}
The actual real weak column can be chosen locally $C^1$
with $\|\phi_s(\beta)\|_{X_\beta^2}=1$ and a continuous
sign. In this normalization its physical dual row is
locally $C^1$, and at every sufficiently large base parameter
\begin{equation}\label{weakgaugev4:bounds}
 \|\dot\phi_s\|_{X^2}
   +|\psi_s(\dot\phi_s)|
   +\|\dot\psi_{s,\rm phys}\|_{(X^2)^*}\le N(a).
\end{equation}
Here the derivative of the row includes differentiation
of the Gaussian measure. The norm $X$ on the right and
in each derivative is the Gaussian space at that base
parameter.
\end{lemma}

\begin{proof}
Fix a base point $\beta_0$, put $a_0=a(\beta_0)$, and
work in the fixed space $\mathcal H_0$ of
Lemma~\ref{ampparamv4:domain}. Choose a real unit base
column $V_0$, and set
\[
 V_\beta=\Pi_s(\beta)V_0.
\]
This is a real $C^1$ section into the fixed operator
domain, with $V_{\beta_0}=V_0$.

We justify the moving Gaussian normalization instead of
assuming equivalence of distinct Gaussian norms.
The already proved actual central-column estimates give
a locally uniform polynomial pointwise envelope for the
actual unit-norm weak columns:
\[
 |\phi_s(\beta,x)|\le C_J(1+x)^M,\qquad \beta\in J,
\]
on some compact parameter neighborhood $J$ of $\beta_0$.
The constants $C_J,M$ in this qualitative local statement
may depend on the base profile. Indeed on the hot half-line
this is Lemma~\ref{centralspacev4:hot}, uniformly on $J$.
On the remaining fixed compact interval, the ordinary
norm, the coupled first-derivative energy estimate, and
one-dimensional Sobolev embedding give a uniform bound;
all coefficients and $P$ are bounded on $J$.

This envelope implies, uniformly among these columns,
\[
 \left|\|\phi_s(\beta)\|_{\mathcal H_0}^2
              -\|\phi_s(\beta)\|_{X_\beta^2}^2\right|
 \le C_J^2\int_0^\infty(1+x)^{2M}
                   |m_{\beta_0}(x)-m_\beta(x)|\,dx
 \longrightarrow0 .
\]
Every nonzero $V_\beta$ is a scalar multiple of the
actual weak column, since the Riesz range is its exact
one-dimensional eigenspace. Since
$\|V_\beta\|_{\mathcal H_0}\to1$, the preceding inequality
shows that this scalar multiple stays bounded and
bounded away from zero near $\beta_0$.
Consequently $V_\beta$ itself has a locally uniform
polynomial pointwise envelope.

Put
\[
 n(\beta)^2=\int_0^\infty|V_\beta(x)|^2m_\beta(x)\,dx.
\]
Then $n$ is positive and $C^1$. To verify the derivative,
split the difference quotient of $n^2$ into
\[
 \int (|V_\beta|^2-|V_{\beta_0}|^2)m_{\beta_0}
       +\int |V_\beta|^2(m_\beta-m_{\beta_0}).
\]
The first term is differentiable by the fixed-space
$C^1$ property. For the second, the polynomial envelope
and, after shrinking $J$,
\[
 \left|\frac{m_\beta-m_{\beta_0}}{\beta-\beta_0}\right|
       \le C_J x^2 e^{-a_0x^2/4}
\]
give dominated convergence. This proves at each point
the exact formula
\[
 \dot{n^2}
       =2\operatorname{Re}\int V_\beta\cdot\dot V_\beta\,m_\beta
           -\frac{\dot a}{2}\int x^2|V_\beta|^2m_\beta .
\]
More explicitly, at any nearby point $\beta$ the first
vector-difference term is the $\mathcal H_0$ pairing of
$(V_{\beta+h}-V_\beta)/h$ with
$(V_{\beta+h}+V_\beta)m_\beta/m_{\beta_0}$.
The former converges in $\mathcal H_0$ by $C^1$
regularity. The latter converges there by the polynomial
envelope and $2a(\beta)-a_0>0$. Thus the derivative
formula holds throughout the same neighborhood, without
rebasing its fixed Hilbert space.
The derivative is continuous. For its first integral,
the tail is uniformly small by Cauchy--Schwarz:
\[
 \left|\int_R^\infty V_\beta\cdot\dot V_\beta\,m_\beta\right|
 \le \|\dot V_\beta\|_{\mathcal H_0}
       \left(\int_R^\infty |V_\beta|^2
                            \frac{m_\beta^2}{m_{\beta_0}}\,dx\right)^{1/2}.
\]
The first factor is locally bounded and the second tends
uniformly to zero, since $a(\beta)\ge3a_0/4$ and the
polynomial envelope is uniform. On compact intervals
continuity follows from fixed-space $C^1$ regularity.
The second integral in the derivative formula is handled
by direct dominated convergence. Thus no bounded
similarity between distinct Gaussian spaces is used.

Define $\phi_s=V_\beta/n(\beta)$ and choose its sign
by this section. It is the real unit-norm actual column
and is locally $C^1$ into the fixed space.
The physical dual row is also $C^1$: for a fixed bounded
functional $F$ nonzero on the base column, write
\[
 \psi_s(\beta)=\frac{F\Pi_s(\beta)}{F\phi_s(\beta)}
\]
on a smaller neighborhood. This is the actual dual row
by its normalization and the rank-one spectral identity.

It remains to prove quantitative bounds; the preceding
argument established regularity only. Let
$\gamma_s=\psi_s(\dot\phi_s)$.
Differentiating $\Pi_s\phi_s=\phi_s$ gives
\[
 \dot\phi_s=\dot\Pi_s\phi_s+\gamma_s\phi_s .
\]
All quantities can be taken real. Differentiating the
unit Gaussian norm at the base point therefore gives
\[
 \gamma_s=\frac{\dot a}{4}\|x\phi_s\|_{X^2}^2
                    -\langle\phi_s,\dot\Pi_s\phi_s\rangle_{X^2}.
\]
The spatial moment is polynomial. For example, Gaussian
integration by parts gives
\[
 a\|x\phi_s\|_{X^2}^2
       =\|\phi_s\|_{X^2}^2
                -2\operatorname{Re}\langle D\phi_s,\phi_s\rangle_{X^2}
       \le1+2\|D\phi_s\|_{X^2},
\]
and Corollary~\ref{centralspacev4:dilationnorm} applies.
The quantitative projection estimate, $|\dot a|\le N(a)$,
and the unit norm now prove $|\gamma_s|\le N(a)$ and
$\|\dot\phi_s\|\le N(a)$.
Finally
\[
 \dot\psi_{s,\rm phys}
          =\psi_s\dot\Pi_s-\gamma_s\psi_s
\]
is the physical functional identity in
Corollary~\ref{centralgraphv4:rows}. Its right side has
polynomial norm, proving \eqref{weakgaugev4:bounds}.
\end{proof}

\section{The physical derivative of the compact pin}
\label{pinparamv4:section}

The differentiable scale used in this section is
$P_b=P_*(a)$, as in Section~\ref{highv4:section}; it is
not defined by maximizing a profile. Write
$\zeta=c_0+P_b(x-1)$ and
$x(\zeta)=1+(\zeta-c_0)/P_b$. The test function $\omega$
and the nonzero constant $d_0$ are those defining the pin.
To avoid confusion with the reference fuel value, denote
the pin normalization by $j_\beta=\ell_{\rm raw}F_a$.
Thus
\[
 \ell_{\rm raw}U=d_0^{-1}\int_0^\infty\omega(\zeta)U_v(x)\,dx,
 \qquad \ell=j_\beta^{-1}\ell_{\rm raw},\qquad
 j_\beta\longrightarrow1.
\]

\begin{lemma}[Differentiating the pin as a physical functional]
\label{pinparamv4:row}
At every sufficiently large base parameter the pin is locally
$C^1$ as a physical functional on a fixed Gaussian space.
For a fixed input $U$, its derivative is
\begin{align}
 \dot\ell_{\rm raw}U
  &=\frac{\dot P_b}{P_b d_0}
       \int_0^\infty(\zeta-c_0)\omega'(\zeta)U_v(x)\,dx,
                   \label{pinparamv4:exact}\\
 \dot\ell U
  &=j_\beta^{-1}\dot\ell_{\rm raw}U
           -j_\beta^{-1}\dot j_\beta\,\ell U.
                   \label{pinparamv4:normalized}
\end{align}
In particular $|\dot j_\beta|\le N(a)$ and
\begin{equation}\label{pinparamv4:localrow}
 |\ell U|+|\dot\ell U|
       \le\frac{N(a)}{P_b}\sup_{\operatorname{supp}\omega(\zeta)}|U|.
\end{equation}
Their ordinary dual norms are polynomial in $a$.
There is no derivative of $U$ in
\eqref{pinparamv4:exact}--\eqref{pinparamv4:normalized}.
\end{lemma}

\begin{proof}
At a fixed physical point,
$\dot\zeta=(\dot P_b/P_b)(\zeta-c_0)$ and
$|\dot P_b/P_b|\le C$. Differentiating the compactly
supported smooth kernel gives \eqref{pinparamv4:exact}.
For a sufficiently small parameter neighborhood all supports
lie in one fixed compact physical interval. Kernel convergence
and the fundamental theorem of calculus there prove $C^1$
dependence in the dual of each fixed Gaussian space, using
the physical Lebesgue kernel throughout.

We verify the normalization derivative using only first
parameter derivatives of the reference family. Set
$\widetilde w_\beta(\zeta)=w_\beta(x(\zeta))$ and use a
dot with a subscript $\zeta$ for the derivative at fixed
$\zeta$. On $|\zeta|\le2$, the regional $C^1$ construction
and the matched parameter bounds give
\[
 |\widetilde w_\zeta|+|\dot{\widetilde w}|_\zeta
       +|f|+|\dot f|_\zeta\le N(a).
\]

Since $(F_a)_v=-xP_b\widetilde w_\zeta-2$, the exact
change of variables in the pin is
\[
 j_\beta=d_0^{-1}\int\omega(\zeta)
             \left[-x(\zeta)\widetilde w_\zeta(\zeta)
                                      -\frac2{P_b}\right]d\zeta.
\]
Integrate the first term by parts in $\zeta$ before differentiating.
The derivative of its integral is
\[
 \int (\omega x)' \dot{\widetilde w}|_\zeta\,d\zeta
      -\int\omega\dot x\,\widetilde w_\zeta\,d\zeta ,
\]
where the prime denotes $\partial_\zeta$. Compact support and
$|\dot x|\le C/P_b$ there yield $|\dot j_\beta|\le N(a)$.
The identity $j_\beta\to1$ is the already established static
pin normalization, so $j_\beta^{-1}$ is bounded. This proves
\eqref{pinparamv4:normalized} and, from the support length
$O(P_b^{-1})$, \eqref{pinparamv4:localrow}.

Finally, on this support $m(x)\asymp m(1)$ and
$P_bm(1)\asymp\sqrt a$. The squared norm of each raw
Lebesgue kernel as a Gaussian dual density is bounded by
\[
 N(a)\int_{\operatorname{supp}\omega(\zeta)}m(x)^{-1}\,dx
                 \le N(a)/(P_bm(1))\le N(a).
\]
The same bound for the normalized row and its derivative
follows from the preceding normalization estimates.
\end{proof}

\section{A local fixed-low bound for actual central drift sources}
\label{driftsourcev4:section}

Use the actual profile, the common Gaussian space $X=L^2(m\,dx)$,
$m=e^{-ax^2/2}$, and the physical resolvents $\Phi_z$, $\Gamma_z$.
Fix $0<\rho\le1/32$ and a fixed observation width $M$.
All estimates below are uniform on $|z|=\rho a$; fixed logarithmic
cuts may be enlarged before increasing the base parameter.

\begin{lemma}[Compact fuel sources and their reacted mass]
\label{driftsourcev4:fuel}
Let $g_u=Du_i$, where $\phi_i=(u_i,v_i)$ is either of the
normalized actual central columns. Put $Y=\Phi_zg_u$.
Then
\begin{align}
 \sup_{I_M}|Y|&\le N(a)/P,\label{driftsourcev4:fuelpoint}\\
 \int_0^2 E(x)|Y(x)|\,dx&\le N(a),\label{driftsourcev4:mass}\\
 \|Y\|_X+\|\sqrt E Y\|_X&\le N(a).\nonumber
\end{align}
\end{lemma}

\begin{proof}
The already proved central spatial estimates give
\[
 \|g_u\|_X\le N(a),\qquad
 \int_0^2|g_u|\,dx\le N(a).
\]
For every fixed $H$ they also give a fixed hot cut
$x_h=1+O_H(\log P/P)$ such that
\begin{equation}\label{driftsourcev4:inputtail}
 |g_u(x)|\le N_H(a)P^{-H}(1+x)^{1/2},\qquad x\ge x_h.
\end{equation}
Indeed $g_u=-xu_i'$ and the hot derivative estimate has
$|u_i'|\le N_H(a)P^{-H}(1+x)^{-1/2}$.
Split $g_u=g_0+g_1$ at $x_h$, and set $Y_j=\Phi_zg_j$.
Thus $g_0$ has physical $L^1$ norm at most $N(a)$, whereas
$\|g_1\|_X\le N_H(a)P^{-H}$. Take $H>4$.
The scalar norm and real-form bounds applied to $g_u$ give
$\|Y\|_X+\|\sqrt E Y\|_X\le N(a)$.

We make explicit the physical kernel bounds for $g_0$.
Choose $K$ so large that $|\eta|\le K\log P$ contains both
$I_M$ and $x_h$, and let $x_c=x(-K\log P)$ be its left endpoint.
For $0\le y<x_c\le x$, transpose symmetry in the native fuel weight gives
\begin{equation}\label{driftsourcev4:coldphysical}
 \Phi_z^{\rm phys}(x,y)=\Phi_z^{\rm phys}(x,x_c)
       \frac{H_E(y)}{H_E(x_c)}
       \exp\!\left[\frac a{2\nu}(x_c^2-y^2)\right].
\end{equation}
Here the kernel is against $dy$, not against $m(y)dy$.
The fixed-low Kummer estimates give
\[
 |H_E(y)|\le N(a)e^{ay^2/(2\nu)},\qquad
 |H_E(x_c)|\ge e^{ax_c^2/(2\nu)}/N(a).
\]
The actual-free error is smaller than any needed inverse power
of $P$ after the cold cut is enlarged, as in
\eqref{fixedlowv4:coldratio}. Hence the last two factors in
\eqref{driftsourcev4:coldphysical} have modulus at most $N(a)$.
For both variables in the wider logarithmic strip the native
Green bound, restored to physical variables, gives
$|\Phi_z^{\rm phys}(x,y)|\le N(a)/P$.
Consequently
\begin{equation}\label{driftsourcev4:compactkernel}
 \sup_{x\in I_M,\ 0\le y\le x_h}
                       |\Phi_z^{\rm phys}(x,y)|\le N(a)/P.
\end{equation}
This proves the local assertion for $Y_0$.

We also require an integrated column bound, not just
\eqref{driftsourcev4:compactkernel}. For a source $y$ in the
wider logarithmic strip, the exact native representation is
\[
 \Phi_z^{\rm phys}(x,y)
       =\frac1{\nu P}
         e^{a(x^2-y^2)/(4\nu)}
                  G_\beta(\eta(x),\eta(y)),\qquad x\ge x_c.
\]
The finite-barrier estimate used in
\eqref{fixedlowv4:Rsquared} bounds $G_\beta$ by $N(a)$ on
any fixed larger logarithmic strip. Beyond a fixed larger hot
cut $x_+$ containing all these sources, it bounds the same kernel
by
\[
 N(a)\exp[-cP(x-x_+)],\qquad x_+\le x\le2.
\]
One may extend the barrier to $x=3$ before applying that estimate,
so $x=2$ stays away from its far endpoint. This uses the actual
hot bound $q_\beta\ge c/(1+x)^2$ on each fixed interval
$[x_+,3]$. The physical restoration is bounded on the logarithmic
strip. On $[x_+,2]$ its increasing factor is at most
$N(a)e^{Ca(x-x_+)}$, which is absorbed by half the preceding
exponential because $P/a\to\infty$. Since $E\le CP^2$, integration
over the strip of length $N(a)/P$ and over this exponential tail
gives
\begin{equation}\label{driftsourcev4:columnmass}
 \int_{x_c}^2E(x)|\Phi_z^{\rm phys}(x,y)|\,dx\le N(a),
 \qquad x_c\le y\le x_h.
\end{equation}
For $y<x_c$, formula \eqref{driftsourcev4:coldphysical} is valid
for all $x\ge x_c$ and transfers the same bound from the source
$x_c$. Thus \eqref{driftsourcev4:columnmass} holds for
$0\le y\le x_h$. Integrating against $|g_0(y)|$ gives
$\int_{x_c}^2 E|Y_0|\le N(a)$.

The remaining cold output interval is harmless independently
of the source position. The ordinary scalar norm gives
$\|Y_0\|_X\le N(a)$, and
\[
 \int_0^{x_c}E|Y_0|\,dx
 \le E_c\|Y_0\|_X
               \left(\int_0^{x_c}m^{-1}\,dx\right)^{1/2}
 \le N(a)E_c\sqrt P\le1.
\]
Here $E_c$ is an arbitrarily small inverse power after the
cold cut is chosen.

For $Y_1$ the scalar norm and real-form estimate give
\[
 \|Y_1\|_X+\|\sqrt E Y_1\|_X+\|Y_1'\|_X
                              \le N_H(a)P^{-H}.
\]
Hence \eqref{centralspacev4:trace} gives
$\sup_{I_M}|Y_1|\le N_H(a)P^{-H}$.
Moreover,
\[
 \int_0^2 E|Y_1|\,dx
 \le\|\sqrt E Y_1\|_X
              \left(\int_0^2 E/m\,dx\right)^{1/2}
 \le N_H(a)P^{3-H}.
\]
We used $E\le CP^2$ and $e^{2a}\le N(a)P^4$ on this fixed
interval.
These estimates prove \eqref{driftsourcev4:fuelpoint} and
\eqref{driftsourcev4:mass}.

\end{proof}

\begin{theorem}[Actual central drift sources have polynomial local response]
\label{driftsourcev4:theorem}
For $i\in\{s,{\rm amp}\}$ and each fixed $M$,
\begin{equation}\label{driftsourcev4:circle}
 \sup_{I_M}|(z-\mathcal L)^{-1}D\phi_i|\le N(a),
 \qquad |z|=\rho a.
\end{equation}
Put $Q=I-\Pi_s-\Pi_{\rm amp}$. The continued reduced resolvent
satisfies the same estimate throughout $|z|\le\rho a/2$:
\begin{equation}\label{driftsourcev4:reduced}
 \sup_{I_M}|\mathcal R_Q(z)D\phi_i|\le N(a),\qquad
 |\ell\mathcal R_Q(z)D\phi_i|\le N(a)/P.
\end{equation}
The source $D\phi_i$ is the actual physical derivative in space
at the fixed parameter. No parameter derivative of its asymptotic
expansion is used.
\end{theorem}

\begin{proof}
Set $g=(g_u,g_v)=D\phi_i$, $Y=\Phi_zg_u$, and
\[
 v_0=\Gamma_zg_v+\nu^{-1}\Gamma_zE Y.
\]
For $x\in I_M$ the free physical thermal kernel has the bounds
\begin{equation}\label{driftsourcev4:thermal}
 \begin{aligned}
 |\Gamma_z^{\rm phys}(x,y)|&\le N(a)&& (0\le y\le2),\\
 |\Gamma_z^{\rm phys}(x,y)|&\le N(a)P(1+y)^Jm(y)&& (y\ge0).
 \end{aligned}
\end{equation}
for some fixed $J$. These are direct consequences of the
compact-parameter Kummer formula in
\eqref{burnlowv4:framekernel}: on $y\le x$, the even numerator
is bounded by $N(a)e^{ay^2/2}$, and hence by $N(a)P$.
On $y\ge x$ the kernel contains the factor
\[
 H(x)U\bigl(z/(2a),1/2,ay^2/2\bigr)m(y).
\]
Here $|H(x)|\le N(a)P$, the weighted Wronskian has polynomial
inverse, and the recessive factor has fixed polynomial growth.
After multiplication by $m(y)$ the kernel is polynomial on
$[0,2]$; for $y\ge x$ its Gaussian decreases from the output
point. These observations prove both bounds, without dividing
by a possibly vanishing cold even solution.

The temperature variation estimate
\eqref{centralspacev4:tempTV} and the second bound in
\eqref{driftsourcev4:thermal} give
$\sup_{I_M}|\Gamma_zg_v|\le N(a)$.
For $\Gamma_z E Y$ use the first bound on $[0,2]$ and
Lemma~\ref{driftsourcev4:fuel}. On $y>2$, the second bound
in \eqref{driftsourcev4:thermal} and Cauchy--Schwarz give
\[
 \int_2^\infty|\Gamma_z^{\rm phys}(x,y) E(y)Y(y)|\,dy
 \le N(a)P\|\sqrt E Y\|_X
       \left(\int_2^\infty E(y)(1+y)^{2J}m(y)\,dy\right)^{1/2}
 \le N(a)P^2e^{-a}.
\]
Here $E\le CP^2$, $P^2 e^{-a}\le N(a)$, and
$m(y)\le e^{-2a}e^{-2a(y-2)}$ for $y\ge2$.
Thus
\[
 \sup_{I_M}|v_0|\le N(a).
\]
These estimates hold on every prescribed fixed wider logarithmic
strip by enlarging the cuts. Also $\|v_0\|_X\le N(a)$: this is
the ordinary identity
$\Gamma_zE\Phi_z=\Gamma_z-\mathcal K_z$ and the scalar norms,
applied to $\|g\|_{X^2}\le N(a)$.
The exact mass $\int rm\,dx=2aM_a$ and the arbitrarily small
pointwise $\sqrt r$ tail therefore give
\[
 \|\sqrt r\,v_0\|_X\le N(a).
\]
The exact coupled reconstruction is
\[
 h=(I-S_z)^{-1}\sqrt r\,v_0,\qquad
 u=Y-\nu\Phi_z\sqrt r\,h,\qquad
 v=v_0+\mathcal K_z\sqrt r\,h.
\]
The fixed-low Birman--Schwinger inverse is bounded by $Ca^2$.
The localized scalar and frame columns in
\eqref{burnlowv4:local} and \eqref{burnlowv4:framelocal} then
prove \eqref{driftsourcev4:circle}.
Now apply \eqref{frozen:circle} on $|\zeta|=\rho a$ with restriction
to the observation interval. For $|z|\le\rho a/2$ this preserves the
local estimate, and \eqref{highv4:pinbounds} gives the pin bound in
\eqref{driftsourcev4:reduced}.
\end{proof}

\section{Local physical central derivatives and geometric coefficients}
\label{pinmodesv4:section}

Use the real central columns, with the weak column normalized
in the actual Gaussian norm and the amplitude column normalized
by its first component at zero. All dots are physical
$\beta\partial_\beta$ derivatives. Let
\[
 \Pi=\Pi_s+\Pi_{\rm amp},\qquad Q=I-\Pi,\qquad
 R_Q(z)=(z-\mathcal L)^{-1}Q,
\]
with analytic continuation through the central eigenvalues.
For each fixed $K$ put $I_K=\{|\eta|\le K\log P\}$.
All norms without a spatial qualifier use the actual common
Gaussian weight at the base parameter.

\begin{lemma}[A local ordinary source estimate]
\label{pinmodesv4:ordinary}
For a fixed sufficiently small $\rho>0$,
\begin{equation}\label{pinmodesv4:ordinarybound}
 \sup_{I_K}|R_Q(z)g|
       \le N_K(a)\sqrt P\,\|g\|,
              \qquad |z|\le\rho a/2.
\end{equation}
The same estimate holds for the full resolvent on
$|z|=\rho a$.
\end{lemma}
\begin{proof}
Fix $0<\rho<1/32$. The argument through \eqref{prelowv4:local-amplitude}
uses only the first bound in \eqref{prelowv4:inputs}. On $|z|=\rho a$
apply that argument to $g/(\sqrt P\,\|g\|)$ for $g\ne0$. Rescaling
gives the full bound on the circle. Formula~\eqref{frozen:circle}
with restriction to $I_K$ gives \eqref{pinmodesv4:ordinarybound}.
\end{proof}

\begin{theorem}[Local physical column derivatives and the compact pin]
\label{pinmodesv4:theorem}
For either actual normalized central column and each fixed $K$,
\begin{equation}\label{pinmodesv4:localderivative}
 \sup_{I_K}|\dot\phi_i|\le N_K(a),
                  \qquad i\in\{s,{\rm amp}\}.
\end{equation}
If $c_i=\ell\phi_i$ for the compact geometric pin, then
\begin{equation}\label{pinmodesv4:c}
 |c_i|+|\ell\dot\phi_i|+|\dot c_i|\le N(a)/P.
\end{equation}
The derivative in \eqref{pinmodesv4:localderivative} is at
fixed physical position, evaluated on the base profile's
strip; it is not the derivative at a fixed inner coordinate.
\end{theorem}
\begin{proof}
Local fixed-domain differentiability is provided by
Lemma~\ref{ampparamv4:domain}, with the weak Gaussian
normalization justified in Lemma~\ref{weakgaugev4:theorem}.
At an arbitrary base parameter differentiate the exact
eigen-equation. For $j\ne i$ this gives
\[
 \begin{aligned}
 \dot\phi_i&=\gamma_i\phi_i+d_{ji}\phi_j+W_i,\\
 \gamma_i&=\psi_i\dot\phi_i,\qquad
 d_{ji}=\frac{\psi_j\dot{\mathcal L}\phi_i}
                          {\lambda_i-\lambda_j},\qquad
 W_i=R_Q(\lambda_i)\dot{\mathcal L}\phi_i.
 \end{aligned}
\]
Both diagonal coefficients are polynomial in the prescribed
normalizations, by Lemma~\ref{weakgaugev4:theorem} and
Theorem~\ref{ampdiagv4:theorem}. The off-diagonal coefficients
are polynomial as well: their numerators are $N(a)/P$ for
the weak row and $N(a)\mu$ for the amplitude row, whereas
$|\lambda_s-\lambda_{\rm amp}|$ is a fixed polynomial
multiple of $P^{-1}$. In particular $\mu P\to0$.
The actual columns themselves have polynomial strip values
by Lemma~\ref{centralspacev4:local}.

It remains to bound $W_i$ locally. Retain the exact
structured derivative:
\[
 W_i=\dot a\,R_Q(\lambda_i)D\phi_i
       +\dot\mu\,R_Q(\lambda_i)M\phi_i
       +R_Q(\lambda_i)C_r\mathcal B_\beta\phi_i.
\]
The first term is polynomial locally by
Theorem~\ref{driftsourcev4:theorem} and $|\dot a|\le C$.
For the second use Lemma~\ref{pinmodesv4:ordinary},
$|\dot\mu|\le C\mu$, and the polynomial column norm:
its local size is at most $N(a)\mu\sqrt P\le N(a)$.
The third term is polynomial locally by the jointly reduced
burning bound of Theorem~\ref{burnlowv4:theorem} and
$\|\mathcal B_\beta\phi_i\|\le N(a)$ from
Lemma~\ref{ampparamv4:reaction}.
Both central eigenvalues lie inside the fixed-low half-disc,
so all three continued reduced bounds apply. This proves
\eqref{pinmodesv4:localderivative}.

The pin uses the differentiable explicit scale $P_b$.
Its compact support is contained in a fixed observation
strip since $P_b/P=1+O(N(a)/P)$.
The local functional estimate in
Lemma~\ref{pinparamv4:row} gives
\[
 |\ell\dot\phi_i|\le N(a)/P,
 \qquad |(\dot\ell)\phi_i|\le N(a)/P.
\]
The first uses the just proved physical derivative bound;
the second uses the static column bound. Together with
$\dot c_i=(\dot\ell)\phi_i+\ell\dot\phi_i$ and the
static pin estimate they prove \eqref{pinmodesv4:c}.
No derivative of an eigenvector asymptotic has been taken.
\end{proof}

\begin{lemma}[Differentiating the reference fuel column]
\label{pinmodesv4:F0}
The physical column $F_0=(f,0)$ is locally $C^1$ in the
fixed Gaussian realization and obeys
\begin{equation}\label{pinmodesv4:F0bound}
 \|F_0\|+\|\dot F_0\|\le N(a)P.
\end{equation}
The spatial domain in this assertion is the full half-line.
\end{lemma}
\begin{proof}
On the cold interval the actual regional derivative bound is
$|\dot f/f|\le Ca$, and $f\le P$.
On any fixed enlarged logarithmic reaction strip, $f$ is
polynomial in $a$, and so are $|\dot w|$ and
$|\dot r/r|$. Since
$\dot f/f=\dot r/r-\dot w$, both $f$ and $\dot f$
are polynomial there.
For the full hot half-line choose a sufficiently wide
fixed cut. The actual power comparison and parameter bounds
give
\[
 f(x)\le P^{-H}(1+x)^{1/4},\qquad
 |\dot f/f|\le CP(1+x),\qquad x\ge x_h.
\]
Thus $|\dot f|\le CP^{1-H}(1+x)^{5/4}$ there.
Taking Gaussian norms in these three regions proves
\eqref{pinmodesv4:F0bound}, for example with fixed $H\ge4$.
For local fixed-space differentiability, the actual profiles
and derivatives are continuous on compact spatial intervals.
The same bounds on a compact parameter neighborhood give
a common polynomial envelope in $x$. Dominated convergence
in a fixed Gaussian weight, followed by the pointwise
fundamental theorem of calculus, proves the asserted $C^1$
dependence.
\end{proof}

\begin{corollary}[The physical derivatives of the geometric modal pairings]
\label{pinmodesv4:b}
Put $b_i=\psi_i(F_a)$ for $i\in\{s,{\rm amp}\}$.
Then
\begin{equation}\label{pinmodesv4:bbound}
 |b_i|+|\dot b_i|\le N(a)\mu P.
\end{equation}
The derivative is that of the physical pairing. In
particular it includes the moving Gaussian correction
when the dual is represented by a Gaussian density.
\end{corollary}
\begin{proof}
The exact frame identity gives
\[
 b_i=\frac{2\mu\,\psi_i(F_0)}{\lambda_i-2a}.
\]
The denominator has magnitude at least $a$ for large
profiles. The actual physical rows and their derivatives
have polynomial norms by
Corollary~\ref{centralgraphv4:rows} and
Lemma~\ref{weakgaugev4:theorem}.
Lemma~\ref{pinmodesv4:F0}, $|\dot\mu|\le C\mu$,
$|\dot a|\le C$, and the proved eigenvalue derivative
bounds therefore justify differentiation of this identity
and give
\[
 \begin{aligned}
 \dot b_i={}&
   \frac{2\dot\mu\,\psi_i(F_0)
        +2\mu\{\dot\psi_{i,\rm phys}(F_0)
                           +\psi_i(\dot F_0)\}}
                     {\lambda_i-2a}\\
 &-\frac{2\mu\,\psi_i(F_0)(\dot\lambda_i-2\dot a)}
                         {(\lambda_i-2a)^2}.
 \end{aligned}
\]
Each term is bounded by $N(a)\mu P$.
The undifferentiated bound is the same exact identity,
or Lemma~\ref{centralspacev4:pinpair}.
\end{proof}

\begin{corollary}[The geometric central normalization is differentiably invertible]
\label{pinmodesv4:gram}
Let $b=(b_s,b_{\rm amp})^{\mathsf T}$ and
$c=(c_s,c_{\rm amp})^{\mathsf T}$, and put
\[
 G=I-bc^{\mathsf T},\qquad \delta=1-c^{\mathsf T}b.
\]
These are exactly the pairing matrix and its determinant for
the pinned columns $\phi_j-c_jF_a$ against the original
central rows. For all sufficiently large profiles,
\begin{equation}\label{pinmodesv4:grambound}
 |\delta-1|+|\dot\delta|
       +\|G-I\|+\|\dot G\|\le N(a)\mu.
\end{equation}
In particular $|\delta|\ge1/2$,
\[
 G^{-1}=I+\frac{bc^{\mathsf T}}\delta,
 \qquad
 \|G^{-1}-I\|+\|\dot G^{-1}\|
       +|\dot{(\delta^{-1})}|\le N(a)\mu.
\]
The same scalar conclusions hold for either
$1-b_i c_i$ individually.
\end{corollary}
\begin{proof}
The exact pairing is
$\psi_i(\phi_j-c_jF_a)=\delta_{ij}-b_i c_j$.
Equations \eqref{pinmodesv4:c} and \eqref{pinmodesv4:bbound}
give
\[
 \|b\|+\|\dot b\|\le N(a)\mu P,
 \qquad \|c\|+\|\dot c\|\le N(a)/P.
\]
The product rule proves \eqref{pinmodesv4:grambound}.
Since $N(a)\mu\to0$, the stated lower bound on $\delta$
follows. The displayed rank-one inverse is an exact identity;
differentiating it with the lower bound on $\delta$ proves
all remaining assertions. No normalization denominator is
merely assumed to stay away from zero.
\end{proof}

\begin{corollary}[The central geometric row and its physical derivative]
\label{pinmodesv4:sigma}
Let $\sigma=\ell\Pi$, where
$\Pi=\Pi_s+\Pi_{\rm amp}$. Then
\begin{equation}\label{pinmodesv4:sigmabound}
 \|\sigma\|+\|\sigma D\|
                 +\|\dot\sigma_{\rm phys}\|\le N(a)/P.
\end{equation}
Here $\sigma D$, initially defined on the operator domain,
extends to a bounded physical functional on the common
Gaussian space. The derivative is also that of the physical
functional, including any moving-weight contribution.
\end{corollary}
\begin{proof}
The exact rank-two decomposition is
\[
 \sigma=\sum_{i\in\{s,{\rm amp}\}}c_i\psi_i,
 \qquad
 \dot\sigma_{\rm phys}
     =\sum_{i\in\{s,{\rm amp}\}}
           \bigl(\dot c_i\psi_i+c_i\dot\psi_{i,\rm phys}\bigr).
\]
Equation~\eqref{pinmodesv4:c} gives
$|c_i|+|\dot c_i|\le N(a)/P$. The ordinary row norms,
the adjoint dilation graph bounds of
Lemma~\ref{centralgraphv4:adjoint}, and the physical row
derivative bounds of Corollary~\ref{centralgraphv4:rows}
and Lemma~\ref{weakgaugev4:theorem} are polynomial.
Applying these bounds to the displayed sums and to
$\sigma D=\sum_i c_i\psi_iD$ proves
\eqref{pinmodesv4:sigmabound}.
\end{proof}

\section{Sharp amplitude pairings with the geometric column}
\label{geompairv4:section}

Use the actual family and the normalizations of
Section~\ref{centralspacev4:section}. Put
\[
 S=(f,w),\qquad F_0=(f,0),\qquad J_T=(0,1),
 \qquad D=-x\partial_x,\qquad F_a=DS-2J_T.
\]
Throughout this section $L=\nu^{-1}>1$ is fixed in the
near-one range already used for the actual spectrum.
All derivatives with a dot are at fixed physical $x$.

\begin{lemma}[Full weighted second-dilation integrals]
\label{geompairv4:variation}
The constructed profiles satisfy
\begin{align}
 \int_0^\infty(1+x)m(x)
          \bigl(|D^2f(x)|+|D^2w(x)|\bigr)\,dx
       &\le N(a),\label{geompairv4:commonvariation}\\
 \int_0^\infty m_\nu(x)\frac{f(x)}{f(0)}
                       |D^2f(x)|\,dx
       &\le N(a)\mu P.\label{geompairv4:naturalvariation}
\end{align}
In particular these bounds include the entire polynomial
fuel tail; they do not use unweighted total variation
of the fuel on the half-line.
\end{lemma}

\begin{proof}
Choose a sufficiently large fixed logarithmic cut, and
write $x_c=x(-K\log P)$ and $x_h=x(K\log P)$.
Increasing $K$ a fixed number of times is legitimate by
the cut-overlap result. The previously proved scale
relations give
\begin{equation}\label{geompairv4:scales}
 \mu\asymp_{\rm pol}P^{-L},\qquad
 \frac{e^{a/2}}P\asymp_{\rm pol}1,\qquad
 f(0)\asymp_{\rm pol}P,
 \qquad \mu P=o(1).
\end{equation}
Here $A\asymp_{\rm pol} B$ means that both $A/B$ and
$B/A$ are bounded by a fixed polynomial in $a$.
Choose the cold cut so that
$E_c:=\sup_{[0,x_c]}E\le\mu P^{-4}$.
The cold construction gives $0<f\le f(0)\le N(a)P$
there. The exact Neumann fuel flux therefore yields
\[
 \nu m_\nu(x)f'(x)
      =\int_0^x m_\nu(t)(E(t)-\mu)f(t)\,dt,
 \qquad
 m_\nu(x)|f'(x)|\le N(a)\mu P.
\]
On this interval $m/m_\nu=e^{a(L-1)x^2/2}$, and
$x_c=1+O(a/P)$, so \eqref{geompairv4:scales} implies
\begin{equation}\label{geompairv4:coldfirst}
 m|f'|\le N(a)\mu P^L\le N(a).
\end{equation}
Likewise the exact temperature flux gives
\[
 mw'(x)=\int_0^x m(t)(2a-r(t))\,dt,
 \qquad m|w'|\le N(a),\qquad r=LEf.
\]
For the latter bound use $r\le N(a)P E_c$ on
the cold interval, whose length is bounded.

The steady equations give the exact pointwise identities
\begin{align}
 D^2f&=(x+ax^3/\nu)f'
                        +\nu^{-1}x^2(E-\mu)f,
                         \label{geompairv4:secondfuel}\\
 D^2w&=(x+ax^3)w'+2ax^2-x^2r.
                         \label{geompairv4:secondtemperature}
\end{align}
On $[0,x_c]$, the preceding flux bounds and the bounded
length prove the contribution to
\eqref{geompairv4:commonvariation}. For the natural
integral use $f/f(0)\le1$, the natural fuel flux itself,
and $\mu\int_0^{x_c}m_\nu f\le N(a)\mu P$.
The cold absorption integral is smaller, since
$E_c\le\mu P^{-4}$. Thus the cold contribution to
\eqref{geompairv4:naturalvariation} is at most
$N(a)\mu P$.

On $[x_c,x_h]$ the enlarged logarithmic-strip bounds are
\[
 |f|+|f'|/P+|w'|/P\le N(a),\qquad
 x_h-x_c\le N(a)/P.
\]
Also
\[
 m\le N(a)/P,\qquad m_\nu\le N(a)\mu,
 \qquad f/f(0)\le N(a).
\]
The unweighted reaction mass already proved in
Proposition~\ref{momv4:theorem} is
\[
 \int_0^\infty Ef\,dx
   =\nu P\int_{c_0-P}^\infty q_\beta f_\beta\,d\eta
   \le CP.
\]
Consequently \eqref{geompairv4:secondfuel} and
\eqref{geompairv4:secondtemperature} give
\[
 \int_{x_c}^{x_h}(|D^2f|+|D^2w|)\,dx\le N(a)P.
\]
Multiplying by the preceding respective weights proves
both required strip contributions. This uses only the
zeroth reaction moment, not a global positive spatial
moment of the reaction.

It remains to retain the full hot half-line. For any
prescribed fixed $H>0$, take $K$ larger so that the
hot bounds and the polynomial-branch comparison give
\[
 0<f(x)\le P^{-H}(1+x)^{1/4},\qquad x\ge x_h.
\]
Indeed the exponential estimate first applies on
$[x_h,2]$, and the bound from $f(2)$ propagates by
Lemma~\ref{htail:comparison}. The hot Riccati construction
and its temperature representation give, on this
entire interval,
\[
 |f'|\le C(P+1)f/x,\qquad |w'|\le C/x,
 \qquad E\le CP^2/x^2.
\]
The selected $x_h$ lies to the right of the original
hot interface, so these are the actual half-line
estimates from Lemma~\ref{hotv3:construction}.
Substitution in the two exact identities gives
\begin{align*}
 |D^2f|
 &\le C\{(1+ax^2)(P+1)+P^2+\mu x^2\}
                   P^{-H}(1+x)^{1/4},\\
 |D^2w|
 &\le C(1+ax^2)+CP^{2-H}(1+x)^{1/4}.
\end{align*}
All fixed polynomial moments of either Gaussian are
bounded by a polynomial in $a$ for $a\ge1$.
Thus these estimates prove the remaining common-weight
integral. For the natural integral, use also
$f/f(0)\le N(a)P^{-H-1}(1+x)^{1/4}$.
Its hot contribution is at most $N(a)P^{1-2H}$,
which is bounded by $N(a)\mu P$ after taking
$2H>L$ and using \eqref{geompairv4:scales}.
All estimates are absolute and extend to infinity.
\end{proof}

\begin{theorem}[Geometric amplitude pairings and a weak-row bound]
\label{geompairv4:theorem}
For the actual central rows and the physical first
parameter derivative of the geometric column,
\begin{equation}\label{geompairv4:bounds}
 |\psi_{\rm amp}(DF_a)|
       +|\psi_{\rm amp}(\dot F_a)|\le N(a)\mu P,
 \qquad |\psi_s(\dot F_a)|\le N(a)P.
\end{equation}
Only first parameter derivatives of the family are used.
No second parameter derivative of $G$, its normalization,
or the spectral projections is required.
\end{theorem}

\begin{proof}
The actual adjoint decomposition is
\[
 \psi_{\rm amp}=cH_0+J,\qquad
 H_0=(m_\nu m^{-1}f/f(0),0),\qquad |c|\le N(a).
\]
The local and hot statements in
Theorem~\ref{ampadjv4:theorem} combine to give the
global pointwise bound
\[
 |J(x)|\le N(a)\mu P(1+x),\qquad x\ge0.
\]
Since $DF_a=D^2S$, Lemma~\ref{geompairv4:variation}
proves, by absolutely convergent integrals,
\[
 |H_0(DF_a)|\le N(a)\mu P,
 \qquad |J(DF_a)|\le N(a)\mu P.
\]
This proves the first amplitude bound without replacing
a full-tail pairing by a compact supremum estimate.

For the parameter derivative use the exact family
identities from Lemma~\ref{ampv4:family}. With
\[
 G=\dot S+\frac{\dot a}{2a}F_a,\qquad
 \gamma=\frac{\mu\dot a}{a}-\dot\mu,
 \qquad |\gamma|\le N(a)\mu,
\]
and $\mathcal T=(\mathcal L|_{Q_cX^2})^{-1}Q_c$,
the already proved exact reconstruction is
\begin{equation}\label{geompairv4:reconstruction}
 G=n\phi_{\rm amp}
      +\frac{\gamma}{\lambda_s}\psi_s(F_0)\phi_s
      +\gamma\mathcal T F_0.
\end{equation}
Here $|n|\le N(a)P$, $|\lambda_s|^{-1}\le N(a)P$,
$|\psi_s(F_0)|+\|\mathcal T F_0\|\le N(a)P$.
The amplitude drift bounds for the actual central
columns, proved in Corollary~\ref{centralspacev4:ampdrift},
are
\[
 |\psi_{\rm amp}(D\phi_s)|
       +|\psi_{\rm amp}(D\phi_{\rm amp})|
          \le N(a)\mu.
\]
For the reduced-inverse term use the adjoint graph bound
\eqref{centralgraphv4:adjoint-est}:
\[
 |\psi_{\rm amp}(D\mathcal T F_0)|
       =|(D^*\psi_{\rm amp})(\mathcal T F_0)|
       \le N(a)P.
\]
The domain justification is explicit: $\mathcal T$ maps
to the actual operator domain, the bounded reaction
coefficients leave the free oscillator domain unchanged,
and spatial dilation is bounded on that graph domain.
The adjoint identity therefore holds by density, without
a pointwise assumption on the derivative of the reduced
inverse. Applying it and the two column bounds to
\eqref{geompairv4:reconstruction} gives
\[
 |\psi_{\rm amp}(DG)|
       \le N(a)(\mu P+\mu^2P^2)
       \le N(a)\mu P,
\]
because $\mu P=o(1)$.

The physical derivative commutes with the fixed spatial
operator $D$ locally. We also justify the strong
$X^2$ derivative. On a compact parameter neighborhood
the regional bounds give continuity of $\dot S$, $F_a$
and $F_0$ in the fixed base Gaussian space by dominated
convergence. The differentiated equation is
$\mathcal L\dot S=-\dot aF_a-\dot\mu F_0$. Each component $Y$
of $\dot S$ therefore satisfies $dY''-axY'=g$ with $g$ of
polynomial growth. Since $Y$ also has polynomial growth, the limit
of $m_dY'$ at infinity must vanish. Indeed the limit exists by
integrability of $m_dg$, and a nonzero limit would force Gaussian
growth. Integrating from infinity gives a polynomial bound for
$Y'$ and then for $Y''$ by the equation. Together with $Y'(0)=0$
these bounds put $\dot S$ in the fixed base domain.
The common-domain estimate of Lemma~\ref{ampparamv4:domain}
gives continuity in the graph norm. Indeed, apply a fixed
resolvent shift locally; its inverse is continuous from
the base space to the graph domain by the same Neumann
factorization. Since $D$ is graph bounded, $D\dot S$
is continuous in the base space. The pointwise
fundamental theorem of calculus now shows that $F_a$
is strongly differentiable there, with
\[
 \dot F_a=D\dot S
          =DG-\frac{\dot a}{2a}DF_a.
\]
In particular no differentiation of
\eqref{geompairv4:reconstruction} has occurred.
This identity, the just-proved bounds, and
$|\dot a|\le N(a)$ prove the second amplitude bound.

Finally the same actual family lemma gives
$\|\dot S\|\le N(a)P$. The weak adjoint graph bound
then gives directly
\[
 |\psi_s(\dot F_a)|
       =|(D^*\psi_s)(\dot S)|\le N(a)P.
\]
Here too the equality is an adjoint-domain identity;
there is no inference from a Gaussian norm to a
pointwise reaction-strip derivative.
\end{proof}

\section{Prepared envelopes for the geometric derivatives}
\label{geomprepv4:section}

Use $S,F_a,G,F_0$ and $D$ from
Sections~\ref{ampv4:section} and \ref{geompairv4:section}.
The differentiable scale is $P_b=P_*(a)$; the scale
$P$ is used only in estimates and is comparable to $P_b$.
No derivative of $P$ is taken.

\begin{theorem}[Actual geometric prepared sources]
\label{geomprepv4:theorem}
Fix $H\ge6$ and $J\ge3$. There is a sufficiently large
fixed $K_g$, depending on these choices, such that in
the prepared source space $\mathcal G_\beta$ of
Section~\ref{filteredkernelv4:section},
\begin{equation}\label{geomprepv4:prepared}
 \left\|\frac{DF_a}{P_b^2}\right\|_{\mathcal G_\beta}
 +\left\|\frac{DG}{P_b^2}\right\|_{\mathcal G_\beta}
 +\left\|\frac{\dot F_a}{P_b^2}\right\|_{\mathcal G_\beta}
       \le N(a).
\end{equation}
In fact the first two unnormalized columns $V=DF_a,DG$
satisfy the stronger Gaussian estimate
\begin{equation}\label{geomprepv4:stronger}
 \begin{gathered}
 \|V\|_{X^2}\le N(a)P,\qquad
 \sup_{0\le x\le3}|V(x)|\le N(a)P^2,\\
 |V_u(x)|\le N(a)P_b^2P^{-H}(1+x)^3
 \quad(x\ge x(K_g\log P)).
 \end{gathered}
\end{equation}
The assertion uses one parameter derivative of $S$ and
none of $G$.
\end{theorem}

\begin{proof}
We prove the three terms in the prepared norm directly,
with the physical first-parameter family already constructed.
Fix a large cut $K$ and put
$x_c=x(-K\log P)$, $x_h=x(K\log P)$.
Choose the same $K$ for $K_g$ at the end.
The cut may be enlarged to make every stated fixed
power error as small as needed. We use
\[
 \begin{gathered}
 E_c:=\sup_{[0,x_c]}E\le\mu P^{-4},\qquad
 m(x_c)^{-1}\le N(a)P,\\
 m_\nu(x_c)^{-1}\le N(a)P^L,
 \qquad \mu\asymp_{\rm pol}P^{-L}.
 \end{gathered}
\]
All constants remain polynomial for a fixed cut.

\emph{Cold part of $DF_a$.}
The exact flux estimates in the proof of
Lemma~\ref{geompairv4:variation} give
\[
 m_\nu|f'|\le N(a)\mu P,\qquad
 m|w'|\le N(a),\qquad 0\le x\le x_c.
\]
The exact identities
\eqref{geompairv4:secondfuel}--\eqref{geompairv4:secondtemperature}
therefore imply
\begin{equation}\label{geomprepv4:coldDF}
 |(DF_a)_u|\le N(a)\mu P m_\nu^{-1},\qquad
 |(DF_a)_v|\le N(a)m^{-1}.
\end{equation}
The bounded terms in those identities are included
because $f\le N(a)P$, $E_c\ll\mu$, and
$m_\nu^{-1},m^{-1}\ge1$.
Both endpoint suprema are at most $N(a)P$.
For their Gaussian norms, the elementary endpoint bounds are
\[
 \int_0^{x_c}m_\nu^{-2}m\,dx
       \le N(a)P^{2L-1},\qquad
 \int_0^{x_c}m^{-1}\,dx\le N(a)P.
\]
For example, the first integrand is
$e^{a(L-1/2)x^2}$, whose maximum on this bounded
interval is at most $N(a)P^{2L-1}$ by the profile
scales and $x_c=1+O(a/P)$.
It follows that
\begin{equation}\label{geomprepv4:coldDFnorm}
 \|DF_a\|_{X^2([0,x_c])}\le N(a)\sqrt P.
\end{equation}

\emph{Cold part of $DG$.}
Write $G=(g,v)$, and use the exact first-family equation
\[
 \mathcal LG=\gamma F_0,\qquad |\gamma|\le N(a)\mu.
\]
The physical regional parameter bounds, together with
$G=\dot S+(\dot a/(2a))F_a$, give
\begin{equation}\label{geomprepv4:coldGsize}
 \sup_{[0,x_c]}(|g|+|v|)\le N(a)P.
\end{equation}
For clarity, $|\dot f|\le Ca f\le N(a)P$ and
$|\dot w|\le CP$ there. The preceding flux bounds
also give $|xf'|+|xw'|\le N(a)P$ up to this cut.

The exact component equations give
\begin{align*}
 \nu(m_\nu g')'
      &=m_\nu\{E(g+fv)+\gamma f-\mu g\},\\
 (mv')'&=-mLE(g+fv).
\end{align*}
Both derivatives vanish at zero. Since $f\le N(a)P$
and $E_cP^2\le N(a)\mu P$, the first Neumann flux
is bounded by $N(a)\mu P$ and the second by
$N(a)E_cP^2$. Hence
\begin{equation}\label{geomprepv4:coldDG}
 |(DG)_u|\le N(a)\mu Pm_\nu^{-1},\qquad
 |(DG)_v|\le N(a)E_cP^2m^{-1}.
\end{equation}
The same Gaussian endpoint calculations prove
\[
 \sup_{[0,x_c]}|DG|\le N(a)P,
 \qquad \|DG\|_{X^2([0,x_c])}\le N(a)\sqrt P.
\]

\emph{The logarithmic strip.}
On any fixed enlarged strip, the spatial profile bounds
and the steady ODE give
\[
 |f|+|f'|/P+|w'|/P\le N(a),\qquad
 |DF_a|\le N(a)P^2.
\]
The physical first-parameter bounds give
$|\dot S|\le N(a)$ on this strip, and consequently
$|G|\le N(a)P$. These are estimates on a strip wider
by one unit in $\eta$ than the one being observed.
In the coordinate $\eta=c_0+P(x-1)$ the equation
$\mathcal LG=\gamma F_0$ has diagonal drift $O(a/P)$, zeroth-order
coefficients bounded by $N(a)$ and forcing $O(N(a))$ after division
by $P^2$. Applying Lemma~\ref{local:interval} on unit intervals gives
\[
 |\partial_\eta G|\le N(a)P,\qquad |DG|\le N(a)P^2.
\]

The Gaussian measure of this entire strip is at most
$N(a)/P^2$: its length is $N(a)/P$ and $m\le N(a)/P$.
For either column $V=DF_a,DG$ this proves
\begin{equation}\label{geomprepv4:stripnorm}
 \|V\|_{X^2([x_c,x_h])}\le N(a)P.
\end{equation}

\emph{Full hot envelopes for $DF_a$.}
Choose a fixed number $B$ as large as needed below.
The actual hot estimates, after increasing $K$, give
\begin{equation}\label{geomprepv4:hotprofile}
 \begin{gathered}
 f\le P^{-B}(1+x)^{\alpha_{\rm tail}},\quad
 |f'|\le C(P+1)f/x,\\
 |w'|\le C/x,\quad E\le CP^2/x^2,
 \qquad x\ge x_h,\quad \alpha_{\rm tail}=\mu/a\le1/4.
 \end{gathered}
\end{equation}
The first inequality follows from the finite hot
exponential bound to $2$ and its propagation on the
polynomial branch past $2$.
The exact second-dilation identities give
\begin{align}
 |(DF_a)_u(x)|&\le N(a)P^{2-B}(1+x)^{\alpha_{\rm tail}+2},
                                      \label{geomprepv4:hotDFfuel}\\
 |(DF_a)_v(x)|&\le N(a)(1+x)^2
                  +N(a)P^{2-B}(1+x)^{\alpha_{\rm tail}}.
                                      \label{geomprepv4:hotDFtemperature}
\end{align}
These bounds imply a hot Gaussian norm at most $N(a)$
when $B\ge2$, and a bounded local supremum on $[x_h,3]$.
They give the desired prepared fuel tail once $B\ge H$
and $J\ge3$.

\emph{Full hot envelopes for $DG$.}
The actual hot first-parameter bounds can be used before
any spatial derivative is taken. Including the physical
cut transport, they state
\[
 |\dot w|\le N(a),\qquad
 |\dot f/f|\le N(a)\{\log P+P\log(x/R)\},
 \qquad x\ge x_h,
\]
where $R$ is the original hot interface, with
$1\le R\le x_h$ and $R=1+O(a/P)$.
These are the bounds in Step 6 of
Theorem~\ref{assemblev3:theorem}, using
$\dot f/f=\dot r/r-\dot w$.
Together with \eqref{geomprepv4:hotprofile} they give
\begin{equation}\label{geomprepv4:hotGsize}
 |g(x)|\le N(a)P^{1-B}(1+x)^{\alpha_{\rm tail}}(1+\log x),
 \qquad |v(x)|\le N(a).
\end{equation}
In particular $G$ has polynomial growth on the whole
hot half-line. Its exact component equations therefore
have the backward flux representations
\begin{align}
 \nu m_\nu(x)g'(x)
   &=-\int_x^\infty m_\nu(t)
        \{E(g+fv)+\gamma f-\mu g\}(t)\,dt,
                                  \label{geomprepv4:hotGfuel}\\
 m(x)v'(x)
   &=\int_x^\infty m(t)LE(t)(g(t)+f(t)v(t))\,dt.
                                  \label{geomprepv4:hotGtemperature}
\end{align}
To justify their endpoints, the polynomially bounded
right-hand sides are Gaussian integrable, so each
weighted first derivative has a finite limit. A nonzero
limit gives a Gaussian-growth component after one
integration, contradicting \eqref{geomprepv4:hotGsize}.
This proves the representations without differentiating
any asymptotic expression.

For $x\ge1$, $a\ge1$, fixed bounded $q$ and
$d\in\{\nu,1\}$, the elementary Mills estimate gives
\[
 m_d(x)^{-1}\int_x^\infty m_d(t)
          (1+t)^q(1+\log t)\,dt
 \le\frac{C_q}{ax}(1+x)^q(1+\log x).
\]
One proof sets $t=x+u$, bounds
$(1+t)/(1+x)\le1+u$ and
$1+\log t\le(1+\log x)(1+u)$, and integrates
the resulting fixed polynomial against $e^{-axu/(2d)}$.
The quadratic Gaussian factor absorbs any residual
fixed power for $u\ge1$.
Using this estimate in the two fluxes, with
\eqref{geomprepv4:hotprofile}--\eqref{geomprepv4:hotGsize},
gives the deliberately coarse but sufficient bound
\begin{equation}\label{geomprepv4:hotDG}
 |DG(x)|\le N(a)P^{3-B}(1+x)^{\alpha_{\rm tail}+1},\qquad x\ge x_h.
\end{equation}
For example the $E g$ term has size at most
$N(a)P^{3-B}(1+t)^{\alpha_{\rm tail}-2}(1+\log t)$;
the $\mu g$ term is at most
$N(a)\mu P^{1-B}(1+t)^{\alpha_{\rm tail}}(1+\log t)$.
The factor $x$ in $D$ cancels the Mills factor $x^{-1}$,
and $1+\log x\le C(1+x)$. The other two terms are
smaller. The temperature flux has the same $E g$
bound, and no term proportional to $\mu g$.

Choose $B\ge H+2$. Then
\eqref{geomprepv4:hotDG} gives a hot Gaussian norm
at most $N(a)$, a bounded local supremum up to $3$,
and the required prepared fuel tail after division
by $P_b^2\asymp P^2$. The same choice also suffices
for \eqref{geomprepv4:hotDFfuel}.

Combining the cold, strip and hot estimates proves
\eqref{geomprepv4:stronger}. In particular
\[
 \sqrt P\left\|\frac{V}{P_b^2}\right\|_{X^2}
       \le N(a)P^{-1/2}\le N(a),
\]
and the other two terms in the prepared norm have the
required bounds. The columns are smooth and even by
the actual profile equations and their first parameter
derivative, so they belong to the defining prepared
class, hence its stated completion.

Finally the exact physical identity already justified
in Theorem~\ref{geompairv4:theorem} is
\[
 \frac{\dot F_a}{P_b^2}
       =\frac{DG}{P_b^2}
          -\frac{\dot a}{2a}\frac{DF_a}{P_b^2}.
\]
Its scalar coefficient is polynomially bounded.
This proves the third prepared estimate, with no
parameter derivative of $G$ or of $\dot a$.
\end{proof}

\begin{remark}[Frozen estimate for the geometric forcing]
Theorem~\ref{filteredkernelv4:theorem} now applies to
these columns with a frozen prepared gain $N(a)/P$.
For example, if $\varepsilon=\beta_t/\beta$, the
moving geometric forcing has the exact source identity
\[
 b\beta_t\partial_\beta F_a
     =\varepsilon b P_b^2
        \left(\frac{DG}{P_b^2}
            -\frac{\dot a}{2a}\frac{DF_a}{P_b^2}\right).
\]
At one frozen profile its filtered output is therefore
bounded on the scale $N(a)|\varepsilon b|P$.

\end{remark}

\section{The pinned shapes of the actual central columns}
\label{centralpinv4:section}

Use the actual central columns, normalized as in
Section~\ref{centralspacev4:section}, the normalized compact pin
$\ell F_a=1$, and $Q_p=I-F_a\ell$. The norm here is precisely
\[
 \|U\|_{Y_0}=\sup_{I_M}|U|
                    +a^{-1/4}\|\sqrt E U_u\|_X,
 \qquad I_M=\{|c_0+P(x-1)|\le M\log P\}.
\]

\begin{theorem}[A static pinned central gain]
\label{centralpinv4:theorem}
For each fixed $M$, put $c_i=\ell\phi_i$ and
$\chi_i=\phi_i-c_iF_a$, for $i\in\{s,{\rm amp}\}$.
Then
\begin{equation}\label{centralpinv4:bound}
 |c_i|\le N(a)/P,\qquad
 \|\chi_i\|_{Y_0}\le N(a)/P.
\end{equation}
The assertion holds for the actual central eigenvectors;
it is not inferred by treating an eigenvector as a prepared
resolvent input.
\end{theorem}

\begin{proof}
Write $\phi_i=(u,v)$ and $\lambda=\lambda_i$. Choose a fixed
analysis cut $Z=K\log P$ larger than the observation width,
and write $x_c=x(-Z)$, $x_h=x(Z)$. Enlarge $K$ as needed to
make the cold reaction coefficients and hot fuel data smaller
than any prescribed fixed inverse power of $P$.

We first record the actual endpoint data. On the cold side,
\eqref{centralspacev4:naturalfuel} gives
$m_\nu|u'|\le N(a)\mu$. At $x_c=1+O(\log P/P)$ the proved
scale relation gives $m_\nu(x_c)\asymp_{\rm pol}\mu$.
Consequently $|u'(x_c)|\le N(a)$. The exact cold temperature
flux, estimated in the proof of
\eqref{centralspacev4:tempTV}, gives
\[
 |m(x_c)v'(x_c)|\le N(a)(|\lambda|+PE_c)\le N(a)/P.
\]
Here $|\lambda_s|\le N(a)/P$, $|\lambda_{\rm amp}|\le N(a)\mu$,
and $E_c$ is arbitrarily small. Since
$m(x_c)\asymp_{\rm pol}P^{-1}$, it follows that
$|v'(x_c)|\le N(a)$.
The actual hot column bounds of
Lemma~\ref{centralspacev4:hot} give, at a sufficiently wide
hot cut,
\[
 |u(x_h)|+|u'(x_h)|\le N(a)P^{-H},\qquad
 |v'(x_h)|\le N(a)(|\lambda|+P^{-H})\le N(a)/P.
\]
In inner variables they imply
\begin{equation}\label{centralpinv4:endpoints}
 |u_\eta(-Z)|+|v_\eta(-Z)|+|v_\eta(Z)|\le N(a)/P,
 \qquad |u(Z)|+|u_\eta(Z)|\le N(a)P^{-H}.
\end{equation}
The already proved local mode estimate also gives
\begin{equation}\label{centralpinv4:local}
 \sup_{[-Z,Z]}(|u|+|v|+|u_\eta|+|v_\eta|)\le N(a).
\end{equation}

Apply Lemma~\ref{strip:translation} with $z=\lambda_i$ and $g=0$.
The endpoint and local hypotheses follow from
\eqref{centralpinv4:endpoints}--\eqref{centralpinv4:local}, taking
$H\ge1$, and $|\lambda_i|\le N(a)/P$. Hence
\[
 c_i=\tau/P+O(N(a)/P^2),\qquad
 \sup_{[-Z,Z]}|\phi_i-c_iF_a|\le N(a)/P .
\]
Since $|\tau|\le N(a)$, this proves the scalar and local bounds
in \eqref{centralpinv4:bound}.

It remains to check the full weighted fuel norm. On the strip,
$m\asymp m(1)$, $Pm(1)\asymp\sqrt a$, $E=\nu P^2q_\beta$,
and $\int_{-Z}^Zq_\beta\,d\eta\le N(a)$. Consequently
\[
 a^{-1/4}\|1_{[-Z,Z]}\sqrt E\,\chi_{i,u}\|_X
                \le N(a)\sup_{[-Z,Z]}|\chi_{i,u}|
                \le N(a)/P.
\]
On $[0,x_c]$, use the arbitrarily small $\sqrt E$ bound,
the polynomial Gaussian column norm, and the polynomial
norm of $F_{a,u}/P$ from the profile slope bounds.
On $[x_h,\infty)$ the actual column and profile have,
for every fixed $H$ after enlarging the cut,
\[
 \begin{aligned}
 |u(x)|&\le N(a)P^{-H}(1+x)^{1/2},\\
 |F_{a,u}(x)|/P&\le Cf(x)\le N(a)P^{-H}(1+x)^{1/4}.
 \end{aligned}
\]
The second inequality follows from the actual hot Riccati
bound $|f'|\le C(P+1)f/x$. Since
$\sqrt E\le CP/(1+x)$ and $P|c_i|\le N(a)$, the full
hot Gaussian norm is $N(a)P^{1-H}$, at most $N(a)/P$
for $H$ sufficiently large. This handles the infinite tail
without an unweighted fuel moment and completes the proof.
\end{proof}

\section{The frozen artificial central range and its filter}
\label{artificialv4:section}

All parameters in this section are fixed. Put
$\Pi=\Pi_s+\Pi_{\rm amp}$, $Q=I-\Pi$, and
$\mathcal A=\mathcal LQ-a\Pi$. Thus the two physical central
eigenvalues are replaced by the artificial stable eigenvalue
$-a$ in $\mathcal A$. This is an auxiliary linear operator,
not a change to the original differential equation.
Let $\varpi\asymp P$ be any fixed filter rate with
$\varpi\ge2a$. In the frozen augmented system write
\[
 R_t=\mathcal A R,
 \qquad k_t=\varpi(\ell R-k),\qquad W=R-kF_a.
\]
The observations are $W$ in $Y_0$ and the scalars $k,k_t$.

\begin{lemma}[Explicit central impulse]
\label{artificialv4:impulse}
Let $\phi$ be either of the actual normalized central columns,
$c_\phi=\ell\phi$, and $\chi_\phi=\phi-c_\phi F_a$.
The solution with $R(0)=\phi$, $k(0)=0$ is
\begin{align}
 W_\phi(t)
   &=\chi_\phi e^{-at}
     +\frac{c_\phi F_a}{\varpi-a}
                   (\varpi e^{-\varpi t}-a e^{-at}),
                         \label{artificialv4:W}\\
 k_\phi(t)
   &=\frac{\varpi c_\phi}{\varpi-a}
                         (e^{-at}-e^{-\varpi t}),\qquad t\ge0.
                         \label{artificialv4:k}
\end{align}
For each fixed integer $q\ge0$ and $0<\omega<1/2$,
\begin{equation}\label{artificialv4:moment}
 \int_0^\infty t^q e^{\omega at}
       (\|W_\phi(t)\|_{Y_0}+|k_\phi(t)|+|k_\phi'(t)|)\,dt
           \le\frac{N_q(a)}{P a^q}.
\end{equation}

\end{lemma}

\begin{proof}
Since $\mathcal A\phi=-a\phi$, one has
$R(t)=e^{-at}\phi$. Solve the scalar filter with zero initial
condition to obtain \eqref{artificialv4:k}, then subtract
$kF_a$ to obtain \eqref{artificialv4:W}.
All required column bounds have now been proved for these
actual modes:
\[
 |c_\phi|\le N/P,\qquad \|\chi_\phi\|_{Y_0}\le N/P,
 \qquad \|F_a\|_{Y_0}\le NP.
\]
The first two are Theorem~\ref{centralpinv4:theorem};
the third is Lemma~\ref{highv4:coefficients}.
Using $\varpi-a\ge\varpi/2$ in the explicit formulas and
their first time derivative, the observation sum is bounded by
\[
 \frac{N(a)}P e^{-at}+N(a)e^{-\varpi t}.
\]
Fixed powers of $a$ in its coefficients are included in $N(a)$.
The elementary integral
$\int_0^\infty t^q e^{-bt}dt=q!b^{-q-1}$ and
$\varpi\ge2a$ prove \eqref{artificialv4:moment}.

\end{proof}

\begin{corollary}[Frozen filtered kernels for the full artificial operator]
\label{artificialv4:fullkernel}
Take any fixed $\varpi\asymp P$ with $\varpi\ge2a$, including
the explicit scale $P_b$, and set
\[
 R_{\mathcal A}(z)=(z-\mathcal A)^{-1}
       =R_Q(z)+\frac{\Pi}{z+a}.
\]
Define the three-component filtered multiplier by replacing
$R_Q$ with $R_{\mathcal A}$ and the filter rate $P$ with
$\varpi$ in
Section~\ref{filteredkernelv4:section}. Its prepared and
burning kernels have the same weighted integral and every
fixed time-moment gains as in
\eqref{filteredkernelv4:prepared-L1} and
\eqref{filteredkernelv4:burning-L1}. Its raw burning pin
kernel has the same gain $N_q(a)/(Pa^q)$. The pointwise bounds
\eqref{filteredkernelv4:prepared-point} and \eqref{filteredkernelv4:burning-point}
also hold for the full filtered kernels at rate $\varpi$, and the
corresponding bound for the full raw burning pin is $N(a)/P$.
The field observation in each assertion is exactly $Y_0$.
\end{corollary}

\begin{proof}
First the strong $Q$ kernel is preserved, with the same
gains, when the filter rate changes from $P$ to $\varpi$.
Indeed, abbreviating its three multipliers by $W_P,k_P,v_P$,
the exact identities for the new rate are
\[
 \begin{aligned}
 k_\varpi-k_P&=\frac{\varpi-P}{P(z+\varpi)}v_P,\\
 v_\varpi-v_P&=\frac{\varpi-P}{P}
                   \left(1-\frac{\varpi}{z+\varpi}\right)v_P,\\
 W_\varpi-W_P&=-F_a(k_\varpi-k_P).
 \end{aligned}
\]
The inverse transform of $(z+\varpi)^{-1}$ on the
imaginary axis is $1_{t\ge0}e^{-\varpi t}$, with weighted
$q$th absolute moment at most $N_q/\varpi^{q+1}$.
The inverse transform of $1-\varpi/(z+\varpi)$ is a finite
signed measure of uniformly bounded exponentially weighted
total variation. Its positive-order moments are at most
$N_q/\varpi^q$; its atom at zero contributes only to the
zeroth moment. These facts, $\|F_a\|_{Y_0}\le NP$,
$|\varpi-P|/P\le C$, and $\varpi\asymp P\gg a$
preserve each strong source gain. For time moments, apply
$|s+t|^q\le C_q\sum_{j=0}^q|s|^j|t|^{q-j}$ to the
convolutions. This argument needs no parameter derivative
of either rate and introduces no distributional term in
the final kernel: the finite measure is convolved with
an already integrable source kernel.

For the pointwise estimates set $H(t)=\varpi e^{-\varpi t}1_{t>0}$.
Suppose $\int\|K(t)\|\,dt\le D$ and
$|t|e^{ba|t|}\|K(t)\|\le D$ for $t\ne0$. Then
$|t|e^{ba|t|}\|(H*K)(t)\|\le CD$. For $t<0$, use $|t-u|\ge|t|$
for $u\ge0$. For $t>0$, the integral over $0\le u\le t/2$ uses
$t/(t-u)\le2$ and $\int_0^\infty H(u)e^{bau}\,du\le2$.
The rest is bounded, after weighting, by
$t\varpi e^{-(\varpi/2-ba)t}\|K\|_{L^1}\le CD$ since $\varpi\gg a$.
Apply this to $v_P$ in the rate-change identities above. The factors
$|\varpi-P|/P$ and $\|F_a\|_{Y_0}/\varpi$ preserve the two pointwise
gains up to a polynomial in $a$.

On the artificial central part, the
impulse for a source $g$ is the sum of the two impulses
in Lemma~\ref{artificialv4:impulse}, with scalar coefficients
$\psi_i(g)$. For unit prepared input,
\[
 |\psi_i(g)|\le N(a)\|g\|_{X^2}
                \le N(a)P^{-1/2}\|g\|_{\mathcal G_\beta}.
\]
For burning input the actual static dual bounds give
\[
 |\psi_s(C_r h)|\le N(a)P^{-1}\|h\|_X,
 \qquad
 |\psi_{\rm amp}(C_r h)|\le N(a)\mu\|h\|_X
                             \le N(a)P^{-1}\|h\|_X.
\]
Multiplying these estimates by
\eqref{artificialv4:moment} gives central contributions
$N_q/(P^{3/2}a^q)$ and $N_q/(P^2a^q)$ respectively,
which are smaller than the asserted full gains. For the pointwise
estimates the impulse per column is bounded by
$(N(a)/P)e^{-at}+N(a)e^{-\varpi t}$ for $t>0$ and vanishes for $t<0$.
Its $t e^{bat}$-weighted supremum is at most $N(a)/P$.
The artificial part of the raw pin kernel is explicitly
\[
 1_{t\ge0}e^{-at}\sum_i c_i\psi_i C_r.
\]
Its coefficient has norm at most $N(a)/P^2$, so the same exponential
gives both the moment and pointwise bounds. The reduced raw pin is
independent of the filter rate and satisfies the bounds of
Theorem~\ref{filteredkernelv4:theorem}. The additional central terms
are finite rank and Bochner integrable with the indicated weight. Adding them
to the strong kernels proves the assertion.
\end{proof}

\section{Physical spatial envelopes for the differentiated central columns}
\label{centralenvv4:section}

Fix the actual weak and amplitude normalizations used above.
All dots are $\beta\partial_\beta$ at fixed physical $x$.
Write $\phi_i=(u_i,v_i)$ and
$W_i=\dot\phi_i=(U_i,V_i)$, for $i\in\{s,{\rm amp}\}$.
The results in this section use the already proved physical
$C^1$ operator-domain realization, the polynomial ordinary
norms of $W_i$, and their polynomial values on every fixed
logarithmic reaction strip. No second parameter derivative
is taken.

\begin{lemma}[Actual forcing for the differentiated eigen-equation]
\label{centralenvv4:forcing}
At the fixed base parameter,
\begin{equation}\label{centralenvv4:equation}
 (\lambda_i-\mathcal L)W_i=F_i,
 \qquad F_i=(\dot{\mathcal L}-\dot\lambda_i)\phi_i.
\end{equation}
One has $\|F_i\|_{X^2}\le N(a)P$.
For every fixed $H$, a fixed sufficiently wide hot cut $x_h$
can be chosen such that on its entire exterior half-line,
\begin{equation}\label{centralenvv4:forcinghot}
 |F_{i,u}(x)|\le N_H(a)P^{-H}(1+x)^{1/2},\qquad
 |F_{i,v}(x)|\le \frac{N_H(a)}P(1+x)^{1/2}.
\end{equation}
On a sufficiently wide cold interval $[0,x_c]$ both components
of $F_i$ are bounded pointwise by $N(a)$. On each fixed
logarithmic strip they are bounded by $N(a)P^2$.
\end{lemma}

\begin{proof}
The common-domain differentiation gives the exact equation,
with
\begin{align*}
 F_{i,u}&=\dot a Du_i+(\dot\mu-\dot\lambda_i)u_i
                            -\dot E u_i-\dot{(Ef)}v_i,\\
 F_{i,v}&=\dot a Dv_i-\dot\lambda_i v_i
                         +L\dot E u_i+L\dot{(Ef)}v_i.
\end{align*}
The structured factorization is
$F_i=\dot aD\phi_i+\dot\mu M\phi_i-\dot\lambda_i\phi_i
+C_r\mathcal B_\beta\phi_i$.
Its ordinary part has norm $N(a)$, while
$\|C_r\|\le CP$ and
$\|\mathcal B_\beta\phi_i\|\le N(a)$, proving the crude
ordinary bound. This bound is used only to obtain preliminary
regularity on fixed physical intervals.

For the sharp hot statement take an arbitrarily wide fixed cut.
The proved spatial estimates give
\[
 \begin{aligned}
 |u_i|&\le N(a)P^{-H_1}(1+x)^{1/2},\\
 |u_i'|&\le N(a)P^{-H_1}(1+x)^{-1/2},\\
 |v_i|&\le N(a)(1+x)^{1/4}.
 \end{aligned}
\]
and
$|v_i'|\le N(a)(|\lambda_i|+P^{-H_1})(1+x)^{-1/2}$.
The derivative bound follows from \eqref{hot:halfline-bounds}
as in Lemma~\ref{centralspacev4:hot}.
Also
\[
 f\le P^{-H_1}(1+x)^{1/4},\quad
 E\le CP^2(1+x)^{-2},\quad
 |\dot w|\le C,\quad |\dot r/r|\le CP(1+x).
\]
Thus $|\dot E u_i|\le N(a)P^{2-H_1}(1+x)^{-3/2}$ and
$|\dot{(Ef)}v_i|\le N(a)P^{3-H_1}(1+x)^{-1/2}$.
Both $|\lambda_i|$ and $|\dot\lambda_i|$ are at most
$N(a)/P$. The explicit formulas for $F_i$ therefore prove
\eqref{centralenvv4:forcinghot} upon taking $H_1>H+4$.

On the cold interval the natural fuel derivative gives
\[
 |u_i'|\le N(a)\mu/m_\nu(x_c)\le N(a).
\]
The polynomial core trace and the finite fuel variation then
bound $|u_i|$ there. The cold temperature flux gives
$|v_i'|\le N(a)/(Pm(x_c))\le N(a)$, and its core trace
bounds $|v_i|$ as well. We used the already proved scale
relations $m_\nu(x_c)\asymp_{\rm pol}\mu$ and
$m(x_c)\asymp_{\rm pol}P^{-1}$.
The reaction derivative multipliers there satisfy
$|\dot E|\le CP E_c$ and
$|\dot{(Ef)}|\le CP^2E_c$. Choosing the cold cut so
$E_c$ is sufficiently small proves the cold assertion.
On a fixed logarithmic strip all values and inner derivatives
of $\phi_i$, as well as $f$, $\dot w$, and $\dot r/r$, are
polynomial. Since $E\le CP^2$ and $|D\phi_i|\le N(a)P$,
the last assertion follows.
\end{proof}

\begin{theorem}[Full hot envelopes and spatial first derivatives]
\label{centralenvv4:hot}
For every fixed $H>0$, a fixed hot cut
$x_h=x(K_H\log P)$ can be chosen so that
\begin{align}
 |U_i(x)|+|DU_i(x)|&\le N_H(a)P^{-H}(1+x)^{5/4},
                                      \label{centralenvv4:hotfuel}\\
 |V_i(x)|&\le N_H(a)(1+x),&
 |DV_i(x)|&\le \frac{N_H(a)}P(1+x),
                                      \label{centralenvv4:hottemp}
\end{align}
for every $x\ge x_h$. These estimates include $x\to\infty$.
\end{theorem}

\begin{proof}
Omit the column index and fix $H_2>\max\{H+4,8\}$.
By Lemma~\ref{centralenvv4:forcing}, $\|F\|_{X^2}\le N(a)P$
and $|F_u|\le N(a)P^{-H_2}$ on $[s,3]$ for a sufficiently wide
hot cut $s$. Apply Lemma~\ref{hot:compact} to
\eqref{centralenvv4:equation}, using $\|W\|_{X^2}\le N(a)$ and
$|\lambda|=o(a)$. The local bound in \eqref{pinmodesv4:localderivative}
and \eqref{assemblev3:H3c} then give, at a wider fixed cut,
\begin{equation}\label{centralenvv4:cutdata}
 |U(x_h)|\le N(a)P^{-H_2},\quad |V(x_h)|\le N(a),\quad
 f_h:=f(x_h)\le P^{-H_2-10}.
\end{equation}
At this cut and beyond, also arrange
$|F_u|\le N(a)P^{-H_2}(1+x)^{1/2}$ and
$|F_v|\le N(a)P^{-1}(1+x)^{1/2}$, by
Lemma~\ref{centralenvv4:forcing}. All choices are fixed
logarithmic cuts, made before increasing the profile parameter.

Apply Lemma~\ref{hot:halfline} with $H_2$ in place of $H$,
$\alpha=1$ and $\delta=P^{-1}$. We obtain
\begin{equation}\label{centralenvv4:hotvalues}
 |U(x)|\le N(a)P^{-H_2}(1+x)^{5/4},\qquad |V(x)|\le N(a)(1+x).
\end{equation}
Since $|\lambda|\le N(a)/P$, the derivative bounds give
$|U'|\le N(a)P^{2-H_2}(1+x)^{1/4}$ and $|V'|\le N(a)/P$.
Multiplication by $x$ proves
\eqref{centralenvv4:hotfuel}--\eqref{centralenvv4:hottemp}.
\end{proof}

\begin{theorem}[Polynomial dilation norm and compact physical envelope]
\label{centralenvv4:spatial}
For both central derivatives,
\begin{equation}\label{centralenvv4:spatialnorm}
 \|W_i'\|_{X^2}+\|DW_i\|_{X^2}
                         +\|\sqrt E U_i\|_X\le N(a),
\end{equation}
and
\begin{equation}\label{centralenvv4:compact}
 \sup_{0\le x\le3}|DW_i(x)|\le N(a)P.
\end{equation}
In particular the physical spatial envelopes in this theorem
are stronger than those obtained from the preliminary crude
operator-domain estimate.
\end{theorem}

\begin{proof}
Test \eqref{centralenvv4:equation} in the common Gaussian
space, or equivalently use the two thermally conjugated
scalar forms. The sum of their real numerical forms,
with $\int E|U|^2m$ retained on the left, controls
\[
 \|W'\|_{X^2}^2+a^2\|xW\|_{X^2}^2+\|\sqrt E U\|_X^2
\]
up to $Ca\|W\|^2$. The additional reaction terms on the right
are bounded by the integrals of
\[
 E f|U||V|+LE|U||V|+r|V|^2.
\]
We verify that these integrals, and the forcing pairing,
are polynomial. On the cold region $E$ and $r$ are
arbitrarily small multipliers, so the ordinary norm of $W$
suffices. On the fixed logarithmic strip, $|W|+f\le N(a)$
and $\int E m\,dx\le N(a)$; hence all three integrals
are polynomial. On the entire hot half-line use
Theorem~\ref{centralenvv4:hot}, the arbitrarily small
polynomial tail of $f$, and $E\le CP^2/(1+x)^2$.
All terms then have integrable Gaussian bounds of size at
most $N(a)$, after choosing the fixed cut sufficiently wide.

For the forcing write
\[
 F=F^{\rm ord}+(-1,L)J,\qquad
 J=\dot E u_i+\dot{(Ef)}v_i,
 \qquad \|F^{\rm ord}\|\le N(a).
\]
Its ordinary part pairs with $W$ at polynomial size.
On the cold region the multipliers in $J$ are arbitrarily
small and the original columns have polynomial norm.
On the logarithmic strip, $|J|\le N(a)E$ and $|W|\le N(a)$.
On the entire hot region $J$ has an arbitrarily small
polynomial envelope, as shown in the proof of
Lemma~\ref{centralenvv4:forcing}, while $W$ has the polynomial
envelope of Theorem~\ref{centralenvv4:hot}. These facts
bound $|\langle F,W\rangle|$ by $N(a)$.
Thus the real form proves
$\|W'\|+a\|xW\|+\|\sqrt E U\|\le N(a)$.
On $[0,2]$, $|xW'|\le2|W'|$. On $[2,\infty)$, the
explicit hot derivative bounds in the preceding theorem
give a polynomial Gaussian norm for $xW'$. This proves
\eqref{centralenvv4:spatialnorm}.
All tests are legitimate on the actual operator domain;
alternatively smooth cutoffs followed by form convergence
give the same identities.

For the pointwise dilation bound first consider the cold
interval. The conjugated function $\sqrt m W$ has polynomial
$H^1$ norm by the preceding form estimate, so
\[
 \sup_{[0,x_c]}|W|\le N(a)\sqrt P.
\]
The scalar equations there have the form
$dY''-axY'=G$ with $|G|\le N(a)\sqrt P$:
the zeroth-order reaction coefficients are arbitrarily small,
$|\lambda|+\mu=o(1)$, and the cold forcing is polynomial by
Lemma~\ref{centralenvv4:forcing}.
Lemma~\ref{local:interval} on intervals of length $c/a$ gives
$|Y'|+|DW|\le N(a)\sqrt P$ on $[0,x_c]$. On the logarithmic strip
use unit intervals in $\eta$. Here the drift is $O(a/P)$, and
$W$, the zeroth-order coefficients and $F/P^2$ are polynomially
bounded by the local column estimates and Lemma~\ref{centralenvv4:forcing}.
Hence $|\partial_\eta W|\le N(a)$ and $|DW|\le N(a)P$.
Theorem~\ref{centralenvv4:hot} covers the remaining interval up to $3$,
proving \eqref{centralenvv4:compact}.
\end{proof}

\begin{corollary}[The actual complementary modal derivative is a prepared source]
\label{centralenvv4:prepared}
Put $Q=I-\Pi_s-\Pi_{\rm amp}$ and $M_i=Q\dot\phi_i$.
For every fixed $H\ge6$ and $J\ge3$, choose a fixed hot
cut $x_g=x(K_g\log P)$ wide enough. Use the concrete
prepared norm from the frozen kernel theorem,
\[
 \|g\|_{\mathcal G_\beta}
  =\sqrt P\|g\|_{X^2}+\sup_{[0,3]}|g|
     +P^H\sup_{x\ge x_g}(1+x)^{-J}|g_u(x)|.
\]
Then
\begin{equation}\label{centralenvv4:preparedbound}
 \|D\dot\phi_i\|_{\mathcal G_\beta}
                  +\|DM_i\|_{\mathcal G_\beta}\le N(a)P.
\end{equation}
In addition $\|M_i\|_{X^2}\le N(a)$,
$\sup_{I_K}|M_i|\le N_K(a)$, and
$|\ell M_i|\le N(a)/P$.
The actual hot envelopes for $M_i$ and $DM_i$ are
\begin{align*}
 |M_{i,u}|+|DM_{i,u}|&\le N_H(a)P^{-H}(1+x)^{5/4},\\
 |M_{i,v}|&\le N_H(a)(1+x),\\
 |DM_{i,v}|&\le N_H(a)P^{-1}(1+x),\qquad x\ge x_g.
\end{align*}
Thus the source membership includes an actual physical
envelope on the entire half-line, not merely a Gaussian
norm statement.
\end{corollary}

\begin{proof}
The norm and envelope estimates for $D\dot\phi_i$ follow
directly from the two preceding theorems: the three terms
in the prepared norm have sizes at most $N(a)\sqrt P$,
$N(a)P$, and $N(a)$ respectively. Here $J\ge3>5/4$.
At this fixed parameter,
\[
 M_i=\dot\phi_i-
       \sum_{j\in\{s,{\rm amp}\}}\phi_j\,\psi_j(\dot\phi_i).
\]
All scalar coefficients in this finite sum are polynomial,
by the established physical column and row norms. Spatial
dilation does not differentiate these coefficients.
The original central columns satisfy the same required
hot fuel smallness, polynomial temperature bounds, and
polynomial Gaussian dilation norm. On the cold interval
their derivatives are polynomial by the flux estimates;
on the logarithmic strip $|D\phi_j|\le N(a)P$; and on
the hot interval their explicit derivative bounds apply.
Thus subtracting this finite sum preserves every stated
spatial norm and envelope, after enlarging the fixed cuts.
The local bound for $M_i$ follows from the actual local
bounds for $\dot\phi_i$ and $\phi_j$, and the compact pin
then supplies its $P^{-1}$ factor.
\end{proof}

\section{An ordinary-input frozen observation kernel}
\label{ordinarykernelv4:section}

Fix one actual profile and use its common Gaussian pairspace
$\mathcal X=L^2(m)^2$, the central projection
$\Pi=\Pi_s+\Pi_{\rm amp}$, $Q=I-\Pi$, and the reduced inverse
$R_Q(z)=(z-\mathcal L)^{-1}Q$.
The observation space is exactly $\mathcal Y=Y_0\times\mathbb C^2$
from Section~\ref{filteredkernelv4:section}. All input and output
spaces in this section are frozen at this one parameter.
For any fixed $\varpi\asymp P$ with $\varpi\ge2a$, put
\[
 \begin{aligned}
 U_g&=R_Q(z)g,&
 k_g&=\frac{\varpi}{z+\varpi}\ell U_g,\\
 W_g&=U_g-k_gF_a,& v_g&=zk_g,
 \end{aligned}
 \qquad \mathcal M_{\rm ord}(z)g=(W_g,k_g,v_g).
\]

\begin{lemma}[Coarse ordinary observation bounds on every band]
\label{ordinarykernelv4:bands}
There are fixed $b>0$ and $C_*>0$ such that the preceding
multiplier is holomorphic on a neighborhood of the closed
strip $|\operatorname{Re}z|\le ba$. With
$R=a+|\operatorname{Im}z|$, for every fixed integer $j\ge0$,
\begin{align}
 \|\partial_z^j\mathcal M_{\rm ord}(z)\|_{\mathcal X\to\mathcal Y}
    &\le N_j(a)P R^{-3(j+1)/4},
            &&R\le C_*P^2,\label{ordinarykernelv4:low}\\
 \|\partial_z^j\mathcal M_{\rm ord}(z)\|_{\mathcal X\to\mathcal Y}
    &\le N_j(a)P^{1/2}R^{-3/4-j},
            &&R\ge C_*P^2.\label{ordinarykernelv4:high}
\end{align}
The raw ordinary pin multiplier $\ell R_Q(z)$ satisfies
these same bounds with an additional factor $P^{-1}$.
\end{lemma}

\begin{proof}
The ordinary inverse estimates, with the frequency overlaps
verified in Theorem~\ref{filteredkernelv4:theorem}, give
\begin{align*}
 \|R_Q(z)\|&\le N(a)R^{-3/4} &&(R\le C_*P^2),\\
 \|R_Q(z)\|&\le N(a)R^{-1} &&(R\ge C_*P^2).
\end{align*}
The central eigenvalues have been removed and the remaining
three positive eigenvalues lie strictly to the right of a
sufficiently thin strip. Thus the inverse is holomorphic there,
including at its two removable central poles. Its equation is
$(z-\mathcal L)U_g=Qg$ at every point of the strip.

Here is an observation estimate which needs no prepared-input
or burning-input hypothesis. Normalize $\|g\|_{\mathcal X}=1$
and write $V=\sqrt m\,U_g$. The conjugated free operators and
their real form identity are those of
\eqref{highv4:formidentities}. Since $\|B\|_\infty\le CP^2$,
$\|Q\|\le N(a)$, and $|\operatorname{Re}z|\le ba$, testing
the equation gives
\[
 Q_\nu[V_u]+Q_1[V_v]
      \le CP^2\|V\|_2^2+N(a)\|V\|_2.
\]
This identity is valid on the common operator domain; form
approximation or the cutoffs used in Lemma~\ref{highv4:inverse}
justify it without any assumed infinity boundary term.
In particular
\[
 \|V'\|_2\le N(a)\bigl(P\|U_g\|_{\mathcal X}
                         +\|U_g\|_{\mathcal X}^{1/2}\bigr).
\]
On the fixed logarithmic observation strip,
$m^{-1/2}\le N(a)\sqrt P$. The half-line Sobolev inequality
therefore proves
\begin{equation}\label{ordinarykernelv4:trace}
 \sup_{I_K}|U_g|
 \le N(a)\left(P\|U_g\|_{\mathcal X}
             +\sqrt P\,\|U_g\|_{\mathcal X}^{3/4}\right).
\end{equation}
Also
$a^{-1/4}\|\sqrt E\,(U_g)_u\|\le N(a)P\|U_g\|$.
For $R\le C_*P^2$, the ordinary inverse bound yields
\[
 \|U_g\|_{Y_0}
 \le N(a)\left(P R^{-3/4}+\sqrt P R^{-9/16}\right)
 \le N(a)P R^{-3/4}.
\]
Indeed the ratio of the second term to the first is
$P^{-1/2}R^{3/16}\le C P^{-1/8}$.
For $R\ge C_*P^2$, the stronger observed high-frequency
inverse \eqref{highv4:mixed}, applied to $Qg$, gives instead
$\|U_g\|_{Y_0}\le N(a)\sqrt P R^{-3/4}$.

The pin and geometric-column bounds are
\[
 |\ell U|\le N(a)P^{-1}\|U\|_{Y_0},\qquad
 \|F_a\|_{Y_0}\le N(a)P.
\]
For every fixed $j\ge0$, the scalar filter factors on this strip
satisfy
\[
 \left|\partial_z^j\frac{\varpi}{z+\varpi}\right|
       \le C_jR^{-j},\qquad
 \left|\partial_z^j\frac{z\varpi}{z+\varpi}\right|
       \le C_jP R^{-j}.
\]
For $j=0$ these bounds follow directly from
$|z+\varpi|\ge c(\varpi+|\operatorname{Im}z|)$.
For $j\ge1$ they follow by explicit differentiation and
$\varpi\asymp P\gg a$. Thus the filtered output has the same
zeroth-order bounds as the observed inverse.

To obtain all spectral derivatives, use the exact identity
\[
 \partial_z^j R_Q(z)=(-1)^j j!R_Q(z)R_Q(z)^j.
\]
Apply the observed inverse estimate to the first factor and
the ordinary inverse estimate to each remaining factor.
The product rule for the filter preserves the lower decay
$R^{-3j/4}$ and the high decay $R^{-j}$, since $R\ge1$.
The extra raw-pin factor follows from the displayed pin bound.
The observed inverse is holomorphic in its Banach output
space: the resolvent is holomorphic into the common operator
domain, where local Sobolev observation and multiplication by
$\sqrt E$ are bounded. This also justifies all differentiated
observations used above.
\end{proof}

\begin{theorem}[Ordinary-input frozen kernels with an explicit loss]
\label{ordinarykernelv4:theorem}
For fixed $0<c<b$, the inverse Fourier transform
\[
 K_{\rm ord}(t)=\mathcal F^{-1}
               [\mathcal M_{\rm ord}(i\,\cdot)](t)
\]
is a Bochner integrable operator-valued kernel. For every
fixed integer $q\ge0$,
\begin{equation}\label{ordinarykernelv4:moments}
 \int_{\mathbb R}|t|^q e^{ca|t|}
       \|K_{\rm ord}(t)\|_{\mathcal X\to\mathcal Y}\,dt
       \le \frac{N_q(a)P}{a^q}.
\end{equation}
For $t\ne0$ a representative can be chosen with
\begin{equation}\label{ordinarykernelv4:point}
 |t|e^{ba|t|}\|K_{\rm ord}(t)\|\le N(a)P.
\end{equation}
The raw pin kernel obeys the same conclusions with $P$
replaced by $1$ on the right. The same conclusions hold
for the full artificial inverse
\[
 R_{\mathcal A}(z)=R_Q(z)+\frac{\Pi}{z+a},
 \qquad \mathcal A=\mathcal LQ-a\Pi,
\]
with the same rate $\varpi$ in its filter.
\end{theorem}

\begin{proof}
For $n=2$, Lemma~\ref{ordinarykernelv4:bands} gives the parameters
$(B_j,\theta)$ of \eqref{v3:scaled-band} as
$(N(a)P R_j^{-3/4},3/4)$ below $C_*P^2$ and
$(N(a)\sqrt P R_j^{-3/4},1)$ above it. Use the lower bounds on
bands crossing the threshold. The $L^1$ norm and
$\sup_t|t|\,\|G_j(t)\|$ are bounded by
$N(a)P R_j^{-1/2}$ on the lower bands and
$N(a)\sqrt P R_j^{-3/4}$ on the upper bands.
The two sums are at most $N(a)P$. By \eqref{v3:shift-identity}
this gives \eqref{ordinarykernelv4:point} and the zeroth moment with
weight $e^{ba|t|}$. The bound $|t|^q e^{-(b-c)a|t|}\le C_q a^{-q}$ gives
\eqref{ordinarykernelv4:moments} for every fixed $q$.
The raw pin has an additional factor $P^{-1}$ throughout.

For the artificial operator, its two central contributions
are the explicit impulses of Lemma~\ref{artificialv4:impulse},
multiplied by the bounded physical rows $\psi_i$, whose
ordinary norms are $N(a)$. Their weighted moments are
$N_q(a)/(Pa^q)$ and hence smaller than the asserted ordinary
bound. Their pointwise observation is bounded by
$N(a)P^{-1}e^{-at}+N(a)e^{-\varpi t}$; multiplication by
$|t|e^{ba|t|}$ gives a smaller bound as well. The raw pin
central kernel is
$1_{t\ge0}e^{-at}\ell\Pi$, with
$\|\ell\Pi\|\le N(a)/P$, so it also satisfies the asserted
raw-pin estimates. The artificial poles lie strictly left
of the chosen strip after reducing $b$ if necessary.
\end{proof}

\begin{corollary}[The actual ordinary field component]
\label{ordinarykernelv4:field}
The filtered kernels in Theorem~\ref{ordinarykernelv4:theorem}
can simultaneously be realized with their field component in
$\mathcal X$. Denote this actual field kernel by $K_W(t)$.
For every fixed integer $q\ge0$,
\begin{equation}\label{ordinarykernelv4:fieldmoment}
 \int |t|^q e^{ca|t|}\|K_W(t)\|_{\mathcal X\to\mathcal X}\,dt
       \le \frac{N_q(a)P}{a^q}.
\end{equation}
Its prepared and burning restrictions consequently satisfy
\begin{align}
 \int |t|^q e^{ca|t|}\|K_W(t)\|_{\mathcal G_\beta\to\mathcal X}\,dt
       &\le \frac{N_q(a)\sqrt P}{a^q},
                               \label{ordinarykernelv4:fieldprep}\\
 \int |t|^q e^{ca|t|}\|K_W(t)C_r\|_{X\to\mathcal X}\,dt
       &\le \frac{N_q(a)P^2}{a^q}.
                               \label{ordinarykernelv4:fieldburn}
\end{align}
The assertions hold for both the reduced and full artificial
inverse and for every allowed frozen rate $\varpi$.
These are bounds for the same physical field $W$ as in the
$Y_0$ observation, not for an independent realization.
\end{corollary}

\begin{proof}
First $\|F_a\|_{\mathcal X}\le N(a)P$. On the cold and
logarithmic regions the actual first spatial derivatives
are bounded by $N(a)P$; these are bounded physical intervals.
On the full hot half-line the actual bounds
$|xw'|\le N(a)$ and $|xf'|\le N(a)P f$, together with the
polynomial hot envelope for $f$, have Gaussian norm at most
$N(a)P$. These are the same cold slope and hot branch
estimates used in Lemma~\ref{highv4:coefficients}; hence no
unweighted supremum of the far-field fuel is assumed.

For the reduced inverse, include $U_g$ in $\mathcal X$ as
an additional observation in the band proof. Its ordinary
bounds are stronger than the observed bounds already used.
Since $\|F_a\|_{\mathcal X}\le N(a)P$ and the raw pin has
the additional $P^{-1}$ factor, subtraction of $k_gF_a$
preserves exactly \eqref{ordinarykernelv4:low} and
\eqref{ordinarykernelv4:high} in this extra output component,
including every spectral derivative. The proof of
Theorem~\ref{ordinarykernelv4:theorem} therefore applies in
the product output space $\mathcal X\times\mathcal Y$.
The two field components coincide on the common domain at
the multiplier level. Their inverse transforms consequently
have the same physical local representatives and weighted
fuel component by uniqueness of distributional Fourier
inversion. This proves \eqref{ordinarykernelv4:fieldmoment}
for the actual filtered field.

For the full artificial operator, the central response is
$e^{-at}\phi_i-k_{\phi_i}(t)F_a$ for $t\ge0$.
Here $\|\phi_i\|_{\mathcal X}\le N(a)$,
$|\ell\phi_i|\le N(a)/P$, and the explicit filter formula
\eqref{artificialv4:k} bounds its field norm by
$N(a)(e^{-at}+e^{-\varpi t})$.
Multiplying by the physical row $\psi_i$, of norm $N(a)$,
and integrating gives moments $N_q(a)/a^{q+1}$, smaller
than \eqref{ordinarykernelv4:fieldmoment}.
Finally use $\|g\|_{\mathcal X}\le P^{-1/2}\|g\|_{\mathcal G_\beta}$
and $\|C_r\|_{X\to\mathcal X}\le CP$ to obtain
\eqref{ordinarykernelv4:fieldprep}--\eqref{ordinarykernelv4:fieldburn}.
\end{proof}

\section{Sharper ambient field kernels for prepared and burning sources}
\label{ambientkernelv4:section}

Fix one actual profile and write $\mathcal X=X^2$,
$R_Q(z)=(z-\mathcal L)^{-1}Q$, and
$C_r h=(-1,L)\sqrt E\,h$. The prepared space is the concrete
$\mathcal G_\beta$ of Section~\ref{filteredkernelv4:section};
in particular its defining norm gives
\[
 \|g\|_{\mathcal X}\le P^{-1/2}\|g\|_{\mathcal G_\beta}.
\]
Only a single frozen Gaussian space is used in this section.
The full artificial inverse, when included, is
$R_{\mathcal A}(z)=R_Q(z)+\Pi/(z+a)$.

\begin{theorem}[Raw and filtered field moments without a positive power loss]
\label{ambientkernelv4:theorem}
There is a fixed $c>0$ for which the raw field kernels
\[
 U_{\rm prep}=\mathcal F^{-1}[R_Q(i\,\cdot)|_{\mathcal G_\beta}],
 \qquad
 U_{\rm burn}=\mathcal F^{-1}[R_Q(i\,\cdot)C_r]
\]
are Bochner integrable operator-valued functions into
$\mathcal X$. For each fixed integer $q\ge0$,
\begin{align}
 \int_{\mathbb R}|t|^q e^{ca|t|}
       \|U_{\rm prep}(t)\|_{\mathcal G_\beta\to\mathcal X}\,dt
       &\le \frac{N_q(a)}{\sqrt P\,a^q},
                        \label{ambientkernelv4:rawprep}\\
 \int_{\mathbb R}|t|^q e^{ca|t|}
       \|U_{\rm burn}(t)\|_{X\to\mathcal X}\,dt
       &\le \frac{N_q(a)}{a^q}.
                        \label{ambientkernelv4:rawburn}
\end{align}
For any allowed filter rate $\varpi\asymp P$, $\varpi\ge2a$,
let $W_{\rm prep}$ and $W_{\rm burn}$ be the actual field
components of the verified filtered source kernels. Then
\begin{equation}\label{ambientkernelv4:filtered}
 \int_{\mathbb R}|t|^q e^{ca|t|}
  \left(\|W_{\rm prep}(t)\|_{\mathcal G_\beta\to\mathcal X}
              +\|W_{\rm burn}(t)\|_{X\to\mathcal X}\right)\,dt
                  \le \frac{N_q(a)}{a^q}.
\end{equation}
All three assertions also hold with $R_Q$ replaced by
$R_{\mathcal A}$ and with its corresponding full filtered
kernels. These are estimates for the same physical fields
as their $Y_0$ observations, not separate solutions.
\end{theorem}

\begin{proof}
Choose the closed strip $|\operatorname{Re}z|\le ba$ thin
enough for all verified source bands, and set
$R=a+|\operatorname{Im}z|$. The ordinary inverse estimates
are
\[
 \|R_Q(z)\|\le
 \begin{cases}
 N(a)R^{-3/4},&R\le C_*P^2,\\
 N(a)R^{-1},&R\ge C_*P^2.
 \end{cases}
\]
The corresponding estimate for the burning input is
\begin{equation}\label{driftkernelv4:ambientburn}
 \|R_Q(z)C_r\|\le
 \begin{cases}
 N(a)R^{-1/2},&R\le C_*P^2,\\
 N(a)P/R,&R\ge C_*P^2.
 \end{cases}
\end{equation}
Here is its complete coverage. The fixed-low joint
subtraction and Corollary~\ref{burncompactv4:rows} give
the first estimate for $R=O(a)$. Theorems
\ref{burntransitionv4:rows} and \ref{burninterv4:theorem}
give it through the transition and sector ranges. On
the upper bridge use Lemma~\ref{upperbridgev4:inverse}:
the ordinary bound is $N(a)/P^2$, while
$\|Q C_r\|\le N(a)P$. Hence the burning bound there
is $N(a)/P\le N(a)R^{-1/2}$, since $R\le C_*P^2$.
Above that threshold the ordinary high-frequency
bound $N(a)/R$ and $\|C_r\|\le CP$ give the second
estimate. Choose $b$ small enough that all these
statements apply on a neighborhood of the closed strip.
All overlaps are the ones verified in
Theorem~\ref{filteredkernelv4:theorem}.

For every fixed integer $j\ge0$ the exact identities
\[
 \partial_z^j R_Q(z)=(-1)^j j!R_Q(z)^{j+1},\qquad
 \partial_z^j(R_Q(z)C_r)
       =(-1)^j j!R_Q(z)^j(R_Q(z)C_r)
\]
give all derivatives needed for inversion. Restriction
of the first identity to the prepared space uses only
the embedding above. Thus below $C_*P^2$ the two
derivative bounds are, respectively,
\[
 N_j(a)P^{-1/2}R^{-3(j+1)/4},\qquad
 N_j(a)R^{-1/2-3j/4},
\]
and above it they are
$N_j(a)P^{-1/2}R^{-1-j}$ and
$N_j(a)P R^{-1-j}$.

Apply \eqref{v3:scaled-band} with $n=2$ and $q=0$.
On the lower bands $\theta=3/4$; the $L^1$ bounds for the prepared
and burning inverses are respectively $N(a)P^{-1/2}R_j^{-1/2}$
and $N(a)R_j^{-1/4}$. On the upper bands $\theta=1$ gives
$N(a)P^{-1/2}R_j^{-1}$ and $N(a)P R_j^{-1}$.
The bands meeting $C_*P^2$ obey the lower estimates, including
for burning data since $P\lesssim R_j^{1/2}$ there.
Summing geometrically from $R_0=a$ in the lower range and from
$R_j\asymp P^2$ in the upper gives totals $N(a)P^{-1/2}$ and $N(a)$.
Identity \eqref{v3:shift-identity} transfers these $L^1$ bounds to
the raw inverses with weight $e^{ba|t|}$. The inequality
$|t|^qe^{-(b-c)a|t|}\le C_{q,b,c}a^{-q}$ gives
\eqref{ambientkernelv4:rawprep} and \eqref{ambientkernelv4:rawburn}.

Now retain the actual scalar filter output. Its prepared
kernel $k_{\rm prep}$ has moments
$N_q(a)/(Pa^q)$ by the full filtered theorem and its
proved change of filter rate. For burning input, the
raw pin kernel $\ell R_Q C_r$ has the same moment
bound. Convolution with
$1_{t\ge0}\varpi e^{-\varpi t}$ therefore gives
\begin{equation}\label{ambientkernelv4:k}
 \int |t|^q e^{ca|t|}
      \bigl(\|k_{\rm prep}(t)\|+\|k_{\rm burn}(t)\|\bigr)\,dt
                         \le \frac{N_q(a)}{Pa^q}.
\end{equation}
Indeed this scalar convolution measure has weighted
$j$th moment at most $C_j\varpi^{-j}$; expand
$|u+v|^q\le C_q\sum_{j=0}^q|u|^j|v|^{q-j}$
and use $\varpi\asymp P\gg a$.
Reduce $c$ if necessary so also $c<1/2$.

The verified geometric bound is $\|F_a\|_{\mathcal X}\le N(a)P$.
Since the filtered field is exactly
\[
 W_{\rm prep}=U_{\rm prep}-F_a k_{\rm prep},\qquad
 W_{\rm burn}=U_{\rm burn}-F_a k_{\rm burn},
\]
the raw bounds and \eqref{ambientkernelv4:k} prove
\eqref{ambientkernelv4:filtered} for the reduced operator.
At the multiplier level these are precisely the field
components used in the observed filtered theorem.
Taking the inverse transform in the product of the
ambient and observed output spaces, or uniqueness of
distributional Fourier inversion, identifies their
physical local representatives. Thus the bound is for
the actual field, including its weighted fuel component.

Finally add the two artificial central modes. Each
raw impulse is
\[
 1_{t\ge0}e^{-at}\phi_i\psi_i.
\]
The ordinary column and row norms are polynomial,
and their source coefficients satisfy
\[
 \|\psi_i|_{\mathcal G_\beta}\|\le N(a)/\sqrt P,
 \qquad \|\psi_i C_r\|\le N(a)/P.
\]
The second inequality uses the sharp weak and amplitude
burning rows and $\mu P\to0$. Direct integration of
the raw impulse preserves both raw bounds.
For its filtered field the exact formula is
\[
 1_{t\ge0}\left[
    e^{-at}\phi_i
       -\frac{\varpi c_i}{\varpi-a}
          (e^{-at}-e^{-\varpi t})F_a\right],
 \qquad c_i=\ell\phi_i.
\]
Since $|c_i|\le N(a)/P$, $\varpi-a\ge\varpi/2$,
and $\|F_a\|_{\mathcal X}\le N(a)P$, its norm is at
most $N(a)(e^{-at}+e^{-\varpi t})$. Multiplication
by the source coefficient and integration give
$N_q(a)/(\sqrt P\,a^{q+1})$ for prepared input and
$N_q(a)/(P a^{q+1})$ for burning input. Both are
smaller than \eqref{ambientkernelv4:filtered}.
This proves the full artificial assertions while
retaining its fast filter transient explicitly.
\end{proof}

\section{The correlated scalar input and its zero-time term}
\label{pairmeasurev4:section}

Fix one actual profile, the full artificial generator
$\mathcal A=\mathcal LQ-a\Pi$, and a rate $\varpi\asymp P$
with $\varpi\ge2a$. In the augmented coordinates
$R=W+kF_a$, consider the scalar input $(-F_a j,j)$:
\[
 \begin{aligned}
 W'&=\mathcal A W+k\mathcal A F_a
                     -F_a\varpi\ell W-F_a j,\\
 k'&=\varpi\ell W+j.
 \end{aligned}
\]
All coefficients are fixed here, and $\ell F_a=1$.

\begin{lemma}[Exact paired-input measure]
\label{pairmeasurev4:lemma}
For this correlated input, the zero-data causal response
has $R=0$ and
\[
 k(t)=\int_{-\infty}^t e^{-\varpi(t-s)}j(s)\,ds,
 \qquad W=-F_a k,\qquad k'=j-\varpi k.
\]
The kernel into $(W,k,k')$ is the operator-valued finite
measure
\begin{equation}\label{pairmeasurev4:kernel}
 d\mathsf K_{\rm pair}(t)
   =1_{t\ge0}e^{-\varpi t}(-F_a,1,-\varpi)\,dt
                              +(0,0,1)\,\delta_0(dt).
\end{equation}
For every fixed integer $q\ge0$, its weighted total
variation satisfies
\begin{equation}\label{pairmeasurev4:moments}
 \int |t|^q e^{ca|t|}\,
          d|\mathsf K_{\rm pair}|_{\mathcal Y}(t)
                    \le N_q(a)/a^q
\end{equation}
for any fixed sufficiently small $c>0$; use $|t|^0=1$
when $q=0$. The estimate also holds with the ordinary
$X^2$ norm of $W$ included in the output.
\end{lemma}

\begin{proof}
Adding $F_a k'$ to the first equation gives $R'=\mathcal A R$,
because the two scalar input columns cancel exactly.
The zero-data response has $R=0$, and hence
$\ell W=-k$. Solving $k'=-\varpi k+j$ gives the formulas
and the measure \eqref{pairmeasurev4:kernel}.
For bounded measurable $j$ this defines the response
almost everywhere, with the instantaneous term $j(t)$
retained in $k'$.

The actual profile bounds give
$\|F_a\|_{Y_0}+\|F_a\|_{X^2}\le N(a)P$.
The continuous part of the measure has $q$th moment
at most
\[
 N(a)P\int_0^\infty t^q e^{-(\varpi-ca)t}\,dt
       \le N_q(a)P\varpi^{-q-1}
       \le N_q(a)a^{-q}.
\]
The atom has norm one when $q=0$ and contributes zero
when $q\ge1$. These observations prove all the claims.
\end{proof}

For a forcing $j_s(t)$ with $|j_s(t)|\le C|t-s|$, the atom at the output time vanishes and the continuous part is estimated by the first moment in \eqref{pairmeasurev4:moments}.

\section{Prepared sources evaluated in a nearby profile's Gaussian space}
\label{mixedsourcev4:section}

We compare the same physical functions in two Gaussian spaces.
We use no bounded identification of the full Hilbert spaces. Use two sufficiently large profiles of the same constructed
family, indexed by $s,t$. Write
\[
 \begin{gathered}
 m_j(x)=e^{-a_jx^2/2},\qquad X_j=L^2(m_j\,dx),\\
 \eta_j(x)=c_0+P_j(x-1),\qquad
 x_j(K)=1+\frac{K\log P_j-c_0}{P_j},\quad j=s,t.
 \end{gathered}
\]
The notation $s,t$ need not denote time. For fixed $H,J,K$, put
\[
 \|g\|_{\mathcal G_j^{H,J,K}}
  =\sqrt{P_j}\|g\|_{X_j^2}+\sup_{[0,3]}|g|
      +P_j^H\sup_{x\ge x_j(K)}(1+x)^{-J}|g_u(x)|.
\]
This is the concrete prepared norm of
Section~\ref{filteredkernelv4:section}, with its fixed cutoff
made explicit. Each operator's source parameters $H,J,K$ are
chosen before the large-profile threshold and its kernel constants.

\begin{lemma}[Gaussian transfer for functions with physical envelopes]
\label{mixedsourcev4:gaussian}
Fix $R\ge1$, $\alpha,B,q_0\ge0$ and a polynomial $N_0$.
Assume
\begin{equation}\label{mixedsourcev4:near}
 |a_s-a_t|\le1,\qquad R^{-1}\le P_s/P_t\le R,
\end{equation}
and that the physical vector function $g_t$ satisfies
\begin{equation}\label{mixedsourcev4:envelopeinputs}
 \|g_t\|_{X_t^2}\le N_0(a_t)P_t^{-\alpha},\qquad
 |g_t(x)|\le N_0(a_t)P_t^B(1+x)^{q_0}\quad(x\ge0).
\end{equation}
Then for every fixed $q\ge0$,
\begin{equation}\label{mixedsourcev4:gaussianbound}
 \|(1+x)^qg_t\|_{X_s^2}\le N_q(a_s)P_s^{-\alpha}.
\end{equation}
More precisely, for each fixed $A>0$ there is a fixed physical
radius $R_0\ge3$, depending only on $A,B,q,q_0$, such that
\begin{equation}\label{mixedsourcev4:physicaltail}
 \|1_{x\ge R_0}(1+x)^qg_t\|_{X_s^2}
                                      \le N_A(a_s)P_s^{-A}.
\end{equation}
All constants are uniform for pairs satisfying
\eqref{mixedsourcev4:near}. No spatial or parameter derivative
of $g_t$ is assumed.
\end{lemma}

\begin{proof}
The actual profile scales give
$P_j\asymp\sqrt{a_j}e^{a_j/2}$ for sufficiently large profiles.
This follows from $P_j/P_b(a_j)\to1$ and the explicit formula
\[
 P_b(a)=2ae^{a/2}\int_0^1e^{-ay^2/2}\,dy.
\]
Only polynomial factors in $a_j$ would be needed for the
argument. Since $|a_s-a_t|\le1$, each fixed polynomial in
$a_t$ is bounded by a fixed polynomial in $a_s$.

On $[0,R_0]$ the physical weight ratio obeys
\[
 e^{-R_0^2/2}\le m_s/m_t\le e^{R_0^2/2}.
\]
Thus the compact part of the left side of
\eqref{mixedsourcev4:gaussianbound} is at most
\[
 (1+R_0)^q e^{R_0^2/4}N_0(a_t)P_t^{-\alpha}
                               \le N(a_s)P_s^{-\alpha}.
\]
This comparison is made only on the fixed compact interval.

For the full remote half-line use the second, physical
bound in \eqref{mixedsourcev4:envelopeinputs}. For fixed $r\ge0$
and $R_0\ge1$, Gaussian tail integration gives
\[
 \left(\int_{R_0}^\infty(1+x)^{2r}e^{-a_sx^2/2}\,dx\right)^{1/2}
      \le C_{r,R_0}a_s^{-1/2}e^{-a_sR_0^2/4}.
\]
For example set $x=R_0+y$, dominate the polynomial ratio by
a fixed polynomial in $1+y$, and integrate against
$e^{-a_sR_0y}$; its higher moments are bounded by a constant
times $a_s^{-1}$ since $a_s,R_0\ge1$.
Using the scale relation and $P_t\le RP_s$ gives
\[
 \|1_{x\ge R_0}(1+x)^qg_t\|_{X_s^2}
  \le N(a_s)P_s^B e^{-a_sR_0^2/4}
  \le N_{R_0}(a_s)P_s^{B-R_0^2/2}.
\]
Choose $R_0$ so $R_0^2/2>B+A$ to prove
\eqref{mixedsourcev4:physicaltail}. Choosing $A\ge\alpha$
and combining the compact and remote parts proves
\eqref{mixedsourcev4:gaussianbound}.
This argument is an estimate for the stated envelope class;
it is not a bounded embedding $X_t\hookrightarrow X_s$.
\end{proof}

\begin{lemma}[Ordered logarithmic cutoffs and strip observations]
\label{mixedsourcev4:cuts}
Under \eqref{mixedsourcev4:near}, choose fixed $K_{\rm in}>0$
and
\begin{equation}\label{mixedsourcev4:cutchoice}
 K_{\rm out}\ge4R(K_{\rm in}+|c_0|+1).
\end{equation}
For all sufficiently large profiles,
\begin{equation}\label{mixedsourcev4:cutorder}
 x_s(K_{\rm out})\ge x_t(K_{\rm in}).
\end{equation}
Also for each fixed $K>0$ there is a fixed $K'>0$, depending
only on $K,R,c_0$, such that
\begin{equation}\label{mixedsourcev4:striporder}
 \{x:|\eta_s(x)|\le K\log P_s\}
       \subset\{x:|\eta_t(x)|\le K'\log P_t\}.
\end{equation}
\end{lemma}

\begin{proof}
Increase the common threshold so $\log P_s,\log P_t\ge1$
and their ratio lies in $[1/2,2]$. This follows from the
bounded ratio of $P_s,P_t$.
For the cutoff order, multiply the desired inequality by
$P_s$. Its right side is at most
\[
 (P_s/P_t)(K_{\rm in}\log P_t-c_0)
       \le R(2K_{\rm in}+|c_0|)\log P_s.
\]
Its left side is
$K_{\rm out}\log P_s-c_0\ge(K_{\rm out}-|c_0|)\log P_s$,
which is larger by \eqref{mixedsourcev4:cutchoice}.
For the strip inclusion use the exact affine relation
\[
 \eta_t=c_0+(P_t/P_s)(\eta_s-c_0).
\]
Its right side has modulus at most
$RK\log P_s+(R+1)|c_0|$ on the first strip.
For example $K'=2RK+(R+1)|c_0|+1$ suffices.
Neither argument differentiates a coordinate or a source.
\end{proof}

\begin{theorem}[Nearby transfer of the actual prepared geometric and modal sources]
\label{mixedsourcev4:theorem}
Fix $H\ge6$, $J\ge3$, and $R\ge1$. The source cut
$K_{\rm in}$ can be chosen fixed and large enough that the
following holds. Choose any fixed $K_{\rm out}$ satisfying
\eqref{mixedsourcev4:cutchoice}. For either central index $i$,
let $g_t$ be one of the physical columns
\begin{equation}\label{mixedsourcev4:sources}
 \begin{gathered}
 \frac{D M_i(t)}{P_b(t)},\quad
 \frac{D\dot\phi_i(t)}{P_b(t)},\quad
 \frac{DF_a(t)}{P_b(t)^2},\quad
 \frac{DG(t)}{P_b(t)^2},\quad
 \frac{\dot F_a(t)}{P_b(t)^2},\\
 M_i(t)=Q_t\dot\phi_i(t).
 \end{gathered}
\end{equation}
For every pair of sufficiently large profiles satisfying
\eqref{mixedsourcev4:near},
\begin{equation}\label{mixedsourcev4:preparedtransfer}
 \|g_t\|_{\mathcal G_s^{H,J,K_{\rm out}}}\le N(a_s),
 \qquad
 \|g_t\|_{X_s^2}\le N(a_s)/P_s.
\end{equation}
For any fixed $q\ge0$ the second bound remains true with
$(1+x)^qg_t$ in place of $g_t$. The quantitative remote-tail
bound \eqref{mixedsourcev4:physicaltail} applies for every
fixed $A$. These estimates are symmetric upon interchanging
the two parameters and again using an ordered output cutoff.
The additional normalized input
\[
 g_{M,t}=M_i(t)/\sqrt{P_b(t)}
\]
satisfies
\begin{equation}\label{mixedsourcev4:Mprepared}
 \|g_{M,t}\|_{\mathcal G_s^{H,J,K_{\rm out}}}\le N(a_s),
 \qquad \|(1+x)^qg_{M,t}\|_{X_s^2}
                           \le N_q(a_s)/\sqrt{P_s}.
\end{equation}
It has the same arbitrary remote-tail property.
\end{theorem}

\begin{proof}
We verify the actual envelope inputs rather than assert that
membership in one prepared space automatically transfers.
The central spatial-derivative theorem gives
\[
 \begin{aligned}
 \|DM_i(t)\|_{X_t^2}+\|D\dot\phi_i(t)\|_{X_t^2}&\le N(a_t),\\
 \sup_{[0,3]}(|DM_i(t)|+|D\dot\phi_i(t)|)&\le N(a_t)P_t.
 \end{aligned}
\]
The geometric prepared theorem gives, for $V=DF_a,DG,\dot F_a$,
\[
 \|V(t)\|_{X_t^2}\le N(a_t)P_t,
 \qquad \sup_{[0,3]}|V(t)|\le N(a_t)P_t^2.
\]
The last column follows by its exact combination of $DG$ and
$DF_a$. Since $P_b(t)\asymp P_t$, every normalized input
in \eqref{mixedsourcev4:sources} therefore satisfies
\begin{equation}\label{mixedsourcev4:ownbounds}
 \|g_t\|_{X_t^2}\le N(a_t)/P_t,
 \qquad \sup_{[0,3]}|g_t|\le N(a_t).
\end{equation}

Their proofs also supply a uniform full physical envelope,
\begin{equation}\label{mixedsourcev4:globalpoint}
 |g_t(x)|\le N(a_t)(1+x)^3,\qquad x\ge0.
\end{equation}
Here are the tail details. After normalization by $P_b(t)$,
the modal source has hot temperature bound
$N(a_t)P_t^{-2}(1+x)$ and arbitrarily small hot fuel bound
with power $(1+x)^{5/4}$. For $DF_a/P_b^2$, the hot
temperature bound is $N(a_t)P_t^{-2}(1+x)^2$ plus an
arbitrarily small fuel-tail term, and the fuel power is at
most $(1+x)^{9/4}$. For $DG/P_b^2$, both hot components
are bounded by an arbitrarily small fixed inverse power of
$P_t$ times $(1+x)^{5/4}$. The exact formula for $\dot F_a$
preserves these bounds. These are the full-half-line
estimates in Sections~\ref{centralenvv4:section} and
\ref{geomprepv4:section}. Together with the compact bound
in \eqref{mixedsourcev4:ownbounds}, they prove
\eqref{mixedsourcev4:globalpoint}; no large $P_t$ factor is
needed in this normalized envelope.

Finally, for the fixed $H,J$ in the statement, those same
source theorems give a fixed common cut $K_{\rm in}$ with
\begin{equation}\label{mixedsourcev4:ownfueltail}
 |g_{t,u}(x)|\le N(a_t)P_t^{-H}(1+x)^J,
                      \qquad x\ge x_t(K_{\rm in}).
\end{equation}
Choose the largest of the finitely many cuts required for
the listed sources. It remains fixed independently of $s,t$.
The inputs are smooth even physical functions by their
actual differential equations and their first parameter
derivative.

Apply Lemma~\ref{mixedsourcev4:gaussian} with
$\alpha=1$, $B=0$, $q_0=3$ to obtain all asserted Gaussian
norms and remote-tail bounds. The compact supremum in the
output prepared norm is just the same physical supremum
in \eqref{mixedsourcev4:ownbounds}, hence at most $N(a_s)$.
By Lemma~\ref{mixedsourcev4:cuts}, the entire output hot
half-line lies inside the input hot half-line. Thus
\[
 P_s^H\sup_{x\ge x_s(K_{\rm out})}
       (1+x)^{-J}|g_{t,u}(x)|
       \le N(a_t)(P_s/P_t)^H\le N(a_s).
\]
The remaining prepared term is
$\sqrt{P_s}\|g_t\|_{X_s^2}\le N(a_s)/\sqrt{P_s}$.
These three estimates prove \eqref{mixedsourcev4:preparedtransfer}.
Finite norm of these smooth sources puts them in the defining
prepared class and hence in its completion. In particular the
frozen kernel theorem at profile $s$ applies to them once its
source cutoff is fixed to $K_{\rm out}$.

For the last normalized input we have
$\|M_i(t)\|_{X_t^2}\le N(a_t)$.
On the cold interval,
the conjugated $H^1$ bound in
Theorem~\ref{centralenvv4:spatial} gives physical supremum
$N(a_t)\sqrt{P_t}$. The original central columns subtracted
in $M_i$ have polynomial cold values. On every fixed
logarithmic strip, $M_i$ is polynomial; on the full hot
half-line, its temperature is bounded by $N(a_t)(1+x)$
and its fuel is arbitrarily small with a fixed polynomial
spatial envelope. Therefore
\[
 \|g_{M,t}\|_{X_t^2}\le N(a_t)/\sqrt{P_t},\qquad
 |g_{M,t}(x)|\le N(a_t)(1+x)^2\quad(x\ge0).
\]
Its compact supremum is polynomial, and its fuel has
\eqref{mixedsourcev4:ownfueltail} after enlarging the fixed
common input cut. Apply the Gaussian lemma with
$\alpha=1/2$, $B=0$, $q_0=2$. The same compact-supremum
and ordered-cutoff argument proves
\eqref{mixedsourcev4:Mprepared}. This argument is based on
the actual physical envelope, not only $\|M_i\|_X\le N$.
\end{proof}

\begin{corollary}[Unnormalized columns, local samples, and actual parameter range]
\label{mixedsourcev4:unnormalized}
Under the same nearby-pair assumptions,
\begin{align*}
 \|DM_i(t)\|_{X_s^2}+\|D\dot\phi_i(t)\|_{X_s^2}
                                      &\le N(a_s),\\
 \|DF_a(t)\|_{X_s^2}+\|DG(t)\|_{X_s^2}
                  +\|\dot F_a(t)\|_{X_s^2}&\le N(a_s)P_s,\\
 \|M_i(t)\|_{X_s^2}&\le N(a_s),\\
 \|M_i(t)\|_{\mathcal G_s^{H,J,K_{\rm out}}}
                                       &\le N(a_s)\sqrt{P_s}.
\end{align*}
These estimates also hold with any fixed polynomial spatial
weight in each Gaussian norm. For every fixed $K$,
\begin{equation}\label{mixedsourcev4:modalobservation}
 \sup_{|\eta_s|\le K\log P_s}|M_i(t)|\le N_K(a_s),
 \qquad |\ell_s M_i(t)|\le N(a_s)/P_s.
\end{equation}
The same local statement holds for $\phi_i(t)$ and
$\dot\phi_i(t)$. Replacing $P_b(t)$ in any normalized
source by $P_b(s)$ leaves the bounds unchanged up to a fixed
constant.

For the actual constructed family, the bounded-ratio assumption
in \eqref{mixedsourcev4:near} is automatic, with for example
$R=2$, when $|a_s-a_t|\le1$ and both profiles are sufficiently
large. It is retained explicitly above so the cutoff constants
and the range of the assertion are visible.
\end{corollary}

\begin{proof}
Multiplying \eqref{mixedsourcev4:preparedtransfer} by the
input normalization factors proves the first two lines,
since all ratios of $P_b(s),P_b(t),P_s,P_t$ are bounded.
Multiplying \eqref{mixedsourcev4:Mprepared} by
$\sqrt{P_b(t)}$ proves both bounds for $M_i(t)$, including
the weighted Gaussian versions.

The affine strip inclusion \eqref{mixedsourcev4:striporder}
transfers the already proved local values of $M_i(t)$,
$\phi_i(t)$ and $\dot\phi_i(t)$ without a spatial derivative.
The output pin has support in such a fixed strip and its
physical local row is at most $N(a_s)/P_s$, proving
\eqref{mixedsourcev4:modalobservation}.
Finally the explicit $P_b$ formula gives
$P_b(a)=\sqrt{2\pi a}e^{a/2}(1+o(1))$.
Together with $P/P_b\to1$, this gives
\[
 \max\{P_s/P_t,P_t/P_s\}\le e^{1/2}(1+o(1))<2
\]
uniformly for $|a_s-a_t|\le1$ as $\min\{a_s,a_t\}\to\infty$.
\end{proof}

\section{The reference temperature at nearby parameters}
\label{mixedreactv4:section}

Let $b=\log\beta$, and attach a subscript $b$ to
the actual profiles, coefficients and Gaussian spaces.
The physical point $x$ is held fixed in every comparison.
Thus $P_s,P_t,P_r$ denote the maximum-defined scales
at the indicated parameter values. Whenever a scale
is differentiated below it is the explicit function
$P_*(a)$, comparable to each corresponding $P$.
A polynomial $N$ may increase finitely many times.

\begin{lemma}[A common physical thermal shape]
\label{mixedreactv4:thermal}
Define, for $0\le x\le1$,
\[
 d_a(x)=\int_x^1 V_a(y)\,dy,\qquad
 V_a(y)=2a\int_0^y e^{a(y^2-z^2)/2}\,dz.
\]
For the constructed family, uniformly for sufficiently
large parameters,
\begin{align}
 cP_*(a)^2e^{-d_a(x)}\le E_b(x)
             &\le CP_*(a)^2e^{-d_a(x)},
                           &&0\le x\le1,\label{mixedreactv4:coldshape}\\
 cP_*(a)^2(1+x)^{-2}\le E_b(x)
             &\le CP_*(a)^2(1+x)^{-2},
                           &&x\ge1.\label{mixedreactv4:hotshape}
\end{align}
For $x<1$,
\begin{equation}\label{mixedreactv4:depthderivative}
 0\le\partial_a\log d_a(x)\le\frac12+\frac1a,
 \qquad 0\le\partial_a\log P_*(a)\le\frac12+\frac1a.
\end{equation}
Consequently, if $|a_r-a_s|\le1$ and both parameters
are sufficiently large, there is a fixed $\theta>0$
such that
\begin{equation}\label{mixedreactv4:halfratio}
 \frac{E_r(x)}{\sqrt{E_s(x)}}
 \le
 \begin{cases}
 CP_s e^{-\theta d_{a_s}(x)},&0\le x\le1,\\
 CP_s(1+x)^{-1},&x\ge1.
 \end{cases}
\end{equation}
The constants are uniform for this unit interval in $a$.
\end{lemma}

\begin{proof}
Here $V_a=W'$ in the cold construction, and
$V_a(1)=P_*(a)$. Put $P_*=P_*(a)$ and use its
original cold interface $\ell=1-(Z+c_0)/P_*$.
The exact cold representation is
\[
 w(x)=\vartheta_- -d_a(x)+d_a(\ell)+\varphi(x),
 \qquad \|\varphi\|_\infty=o(1),
\]
where $\vartheta_-$ denotes the edge temperature
called $\theta$ in the cold-region construction.
The actual middle-edge estimates give
\[
 \vartheta_-=
 \log(\nu P_*^2/2)-(Z+c_0)+o(1).
\]
Indeed $w=w_*-f+d$ at $-Z$,
$f(-Z)=c_0+\lambda(Z+s)+O(\epsilon Z+Ze^{-4Z/5})$,
$d=2\log\lambda+O(\epsilon)$, and all the
matching corrections times any displayed fixed power
of $Z$ tend to zero. On $[\ell,1]$,
$V_a(y)=P_*[1+O(a|1-y|)]$, and hence
\[
 d_a(\ell)=Z+c_0+O(a(Z+c_0)^2/P_*)=Z+c_0+o(1).
\]
These identities prove \eqref{mixedreactv4:coldshape}
on the cold region.

On the middle interval up to $x=1$, write
$\zeta=c_0+P_*(x-1)\le c_0$.
The preceding local calculation gives
$d_a(x)=c_0-\zeta+o(1)$ uniformly there.
The constructed middle profile satisfies
$f=\vartheta(\lambda(\zeta-s))+o(1)$ and $d=o(1)$.
The ideal profile has
$\vartheta(\zeta)=c_0-\zeta+O(1)$ for all
$\zeta\le c_0$, and the matching velocities are
not needed: its static errors obey
$|\lambda-1|Z+|s|=o(1)$.
Thus $|w-\log(\nu P_*^2/2)+d_a(x)|\le C$,
which proves the rest of the cold-side statement.
For $x\ge1$ in the middle interval, $f$ is bounded
by a fixed constant, so $E\asymp P_*^2$.
The actual hot construction gives
$E\asymp P_*^2/x^2$ from its interface to infinity.
These prove \eqref{mixedreactv4:hotshape}.

Differentiate the positive integral defining $V_a$.
Its logarithmic derivative is $1/a$ plus a positive
weighted average of $(y^2-z^2)/2$, which is between
zero and $1/2$ when $0\le z\le y\le1$.
Integration in $y$ proves the same upper bound for
the logarithmic derivative of $d_a$; evaluation
at $y=1$ gives the bound for $P_*$.
For $a\ge20$, integration across an interval of
length at most one gives
\[
 d_{a_r}(x)\ge\kappa d_{a_s}(x),\qquad
 e^{-11/20}\le P_*(a_r)/P_*(a_s)\le e^{11/20},
 \qquad \kappa=e^{-11/20}>1/2.
\]
Combine these comparisons with
\eqref{mixedreactv4:coldshape} and
\eqref{mixedreactv4:hotshape} to obtain
\eqref{mixedreactv4:halfratio} with
$\theta=\kappa-1/2>0$. The case $x=1$ follows
directly, since both depths vanish there.
\end{proof}

\section{An algebraic upgrade of the weighted fuel observation}
\label{depthobsv4:section}

We estimate the weight in the superexponential reaction term.
Lemma~\ref{coldtrajv5:scalarcut} verifies the hypothesis $z\ge-B$
for the reference temperature on the support of the physical cutoff.

Fix a real number $\rho\ge2$. Write $t_+=\max(t,0)$ and set
\[
 Q_B(z)=B\left[\left(1+\frac z{\rho B}\right)_+^\rho-1\right]-z,
 \qquad \kappa_\rho=(1-1/\rho)^\rho<e^{-1}<1/2.
\]
For large $a$, let $P\asymp_{\rm pol}e^{a/2}$ and
let $B=B(a)>0$ dominate every fixed polynomial in $a$.
Let $\Delta\to0$ satisfy $\Delta\log P\to0$.
On a measurable set $\mathcal V$, suppose
\begin{equation}\label{depthobsv4:assumptions}
 \begin{gathered}
 E=e^{w_f-d},\qquad d\ge0,\qquad z=A-d\ge-B,\\
 |A|\le N_0(a),\qquad e^{w_f/2}\le N_0(a)P,
 \end{gathered}
\end{equation}
where $N_0$ is one fixed polynomial. The functions $d,A,w_f$
may depend on the spatial variable; the bounds are uniform.
No upper bound on the physical size of $\mathcal V$ is needed.

\begin{lemma}[The exact law remainder on its negative interval]
\label{depthobsv4:scalar}
For each fixed $\epsilon>0$, for sufficiently large $a$,
\begin{equation}\label{depthobsv4:lawbound}
 0\le Q_B(A-d)
       \le (\kappa_\rho+\epsilon)d
                  +C_{\rho,\epsilon}\frac{A^2}{B}
\end{equation}
whenever \eqref{depthobsv4:assumptions} holds.
\end{lemma}

\begin{proof}
The argument of the power is positive because $z\ge-B$
and $\rho\ge2$. Convexity therefore gives $Q_B(z)\ge0$.
For $0\le u\le B$, the function $u\mapsto Q_B(-u)$ is
convex, vanishes at zero, and takes the value
$B\kappa_\rho$ at $B$. Its chord gives
\[
 Q_B(-u)\le\kappa_\rho u,\qquad 0\le u\le B.
\]
If $A-d\le0$ and $d\ge\kappa_\rho |A|/\epsilon$,
then $u=d-A\in[0,B]$ and this bound is at most
$(\kappa_\rho+\epsilon)d$.
In the remaining negative case,
$|A-d|\le(1+\kappa_\rho/\epsilon)|A|$.
In the positive case, $0\le A-d\le |A|$.
Both cases are handled by Taylor's formula:
\[
 |Q_B(z)|\le C_{\rho,\epsilon}z^2/B
       \quad\hbox{for }|z|\le(1+\kappa_\rho/\epsilon)|A|.
\]
The constant is uniform since $|A|/B\to0$ by the
polynomial bound on $A$. This proves the asserted inequality.
Finally $\log(1-1/\rho)<-1/\rho$ gives
$\kappa_\rho<e^{-1}$.
\end{proof}

\begin{theorem}[A pointwise observation upgrade with an arbitrarily small remainder]
\label{depthobsv4:upgrade}
For fixed $j,c_0\ge0$, put
\[
 \omega_*=1_{\mathcal V}\sqrt E\,
              e^{Q_B(A-d)}(1+d)^j e^{c_0\Delta d}.
\]
For every fixed $H>0$ there is a polynomial $N_H(a)$ such that
\begin{equation}\label{depthobsv4:point}
 \omega_*\le N_H(a)\sqrt E+P^{-H}
\end{equation}
on the whole half-line, interpreting $\omega_*=0$ off
$\mathcal V$. Consequently, for every $u\in X$ for which
the right side is finite,
\begin{equation}\label{depthobsv4:norm}
 \|\omega_*u\|_X
       \le N_H(a)\|\sqrt E u\|_X+P^{-H}\|u\|_X.
\end{equation}
These are pointwise multiplier inequalities, independent
of the signs or equations of $u$.
\end{theorem}

\begin{proof}
Choose fixed $\epsilon>0$ so
$\kappa_\rho+3\epsilon<1/2$. Lemma~\ref{depthobsv4:scalar}
and $A^2/B\to0$ show
\[
 \sqrt E e^{Q_B(A-d)}
       \le C N_0(a)P
             e^{-(1/2-\kappa_\rho-\epsilon)d}.
\]
For large $a$, $c_0\Delta\le\epsilon$, while
$(1+d)^j\le C_{j,\epsilon}e^{\epsilon d}$.
Thus for a fixed $c>0$,
\begin{equation}\label{depthobsv4:decay}
 \omega_*\le N(a)P e^{-cd}.
\end{equation}
Choose a fixed $A_H$ so large that $cA_H>H+2$.
On $d>A_H\log P$, \eqref{depthobsv4:decay} is at most
$P^{-H}$ for all sufficiently large profiles, because
every fixed polynomial in $a$ is eventually smaller than $P$.

On $d\le A_H\log P$, one has $|A-d|\le N_H(a)$.
Taylor's formula gives $Q_B(A-d)=o(1)$ uniformly there.
Also $c_0\Delta d=o(1)$, and $(1+d)^j\le N_H(a)$.
Hence on this shallow set $\omega_*\le N_H(a)\sqrt E$.
Combining the two sets gives \eqref{depthobsv4:point};
multiplication by $|u|$ and the triangle inequality in $X$
prove \eqref{depthobsv4:norm}.
\end{proof}

\section{Time separation along a slowly varying profile path}
\label{allpairv4:section}

We record a time separation estimate for later convolutions along a path of profiles.
Write $p_*(a)=P_*(a)=P_b(a)$ for the explicit scale, and use
the actual family parametrized by $a$, which is possible
because $0<c\le da/d\log\beta\le C$.
The maximum-defined scale $P(a)$ is only evaluated, never
differentiated. It satisfies $P(a)\asymp p_*(a)$.

\begin{lemma}[Time separation and absorption of fixed scale losses]
\label{allpairv4:separation}
Let $I$ be an interval and let $a:I\longrightarrow[a_0,\infty)$
be locally absolutely continuous. Fix $p>0$, $k\ge0$ and
$C_v>0$, and suppose almost everywhere that
\begin{equation}\label{allpairv4:speed}
 |a'(t)|\le C_v a(t)^k p_*(a(t))^{-p}.
\end{equation}
For $s,t\in I$ put $T=|s-t|$ and $A_{s,t}=\max(a(s),a(t))$.
If $|a(s)-a(t)|>1$, then
\begin{equation}\label{allpairv4:timegap}
 T\ge c\,p_*(A_{s,t})^p A_{s,t}^{-k}.
\end{equation}
For each fixed $\eta,J,D>0$ and $d\ge0$, increasing the
common lower threshold $a_0$ if necessary gives
\begin{equation}\label{allpairv4:absorption}
 e^{-\eta a(s)T}(1+A_{s,t})^d e^{D A_{s,t}}
                                      \le P(a(s))^{-J}
\end{equation}
for every such separated pair. The constants and threshold
are independent of the length of $I$ and of the particular
path satisfying \eqref{allpairv4:speed}.
\end{lemma}

\begin{proof}
Define an increasing primitive
\[
 H(A)=\int_{a_0}^A p_*(v)^p v^{-k}\,dv.
\]
On every compact time interval the absolutely continuous
chain rule gives $|(H\circ a)'|\le C_v$. Consequently
\[
 C_vT\ge |H(a(t))-H(a(s))|
   \ge\int_{A_{s,t}-1}^{A_{s,t}}p_*(v)^p v^{-k}\,dv.
\]
The explicit integral for $p_*$ gives
$0<\partial_a\log p_*\le 1/2+1/a$. Its ratio over a
unit interval is therefore bounded above and below by
fixed constants. The last integral is at least
$c p_*(A_{s,t})^p A_{s,t}^{-k}$, proving
\eqref{allpairv4:timegap}. This argument does not require
monotonicity of the path because the speed bound is absolute.

The scale formula $p_*(A)\asymp\sqrt A e^{A/2}$ implies
that $p_*(A)^p A^{-k}$ dominates every fixed power of $A$.
Also $\log P(a(s))\le C A_{s,t}$ for large parameters.
Since $a(s)\ge a_0\ge1$, the lower bound for $T$ shows
\[
 \eta a(s)T
  \ge D A_{s,t}+d\log(1+A_{s,t})+J\log P(a(s))
\]
once $A_{s,t}$, hence the uniform lower threshold, is large
enough. This is exactly \eqref{allpairv4:absorption}.
\end{proof}

\proofdivision{Comparison estimates for the physical solution}\label{div:regions}
\section{Temperature in the cold region and on the cutoff support}
\label{coldtrajv5:section}

Let $(F,T)$ be a nonnegative classical solution. We use the rescaled coordinate $x$,
physical time $\tau$ and chart time $s$.

Fix a real number $\rho\ge2$, $p=\rho/(\rho-1)>1$, and a constructed family with
$L>p$. Let $\beta(s)$ be positive and $C^1$, and put
\[
 \begin{gathered}
 e=\beta_s/\beta,\qquad
 \Delta=M_0(a)\beta^{1-p},\qquad P_b=P_*(a),\\
 B=\left(\frac{\beta}{\rho K}\right)^p,\qquad
 \mathcal W=2\log\beta+2\log\log\beta,\\
 A=e^{2h}=1+2b,\qquad
 c=2ab-h_s,\qquad a_{\rm eff}=a+c,\qquad
 \epsilon=e+A\mu .
 \end{gathered}
\]
Here $M_0$ is a fixed positive polynomial for large $a$.
All polynomial bounds below are fixed before the initial parameter
is increased. Assume on the time interval under consideration that
\begin{equation}\label{coldtrajv5:gauge}
 \begin{gathered}
 K\in[K_-,K_+],\qquad 0<K_-<K_+<\infty,\\
 0\le e\le N(a)\beta^{-p},\qquad
 |b|+|h|+|c|\le N(a)\Delta.
 \end{gathered}
\end{equation}
The actual family gives $a\asymp\log\beta$, $P\asymp\beta a$,
$P_b\asymp P$, $|\dot a|+|\dot P_b/P_b|\le C$,
$\mu\le N(a)P^{-L}$, and the regional physical first derivatives.
A dot denotes $\beta\partial_\beta$ at fixed $x$.
In particular every fixed polynomial times $(e+\mu)P$ tends to zero,
$(e+\mu)P\le N(a)\Delta$, $B/(N(a)P)\to\infty$, and
$\Delta\log P\to0$.

\begin{lemma}[Exact raw equations on the uncut physical region]
\label{coldtrajv5:raw}
Suppose the physical nonnegative classical solution satisfies
\[
 F_\tau=\nu F_{XX}-Fe^{T^\rho},\qquad
 T_\tau=T_{XX}+Fe^{T^\rho},\qquad \nu=L^{-1}.
\]
Let $q=\phi'(\Theta)$, $\phi(T)=T^\rho$, and suppose the chart obeys
\[
 \begin{gathered}
 \beta=Kq,\qquad B=\Theta^\rho,\qquad
 \lambda^2=e^{\mathcal W-B+2h},\\
 \tau_s=\lambda^2,\qquad -\lambda_s/\lambda=a_{\rm eff},\\
 B_s-\mathcal W_s=2aA,\qquad q_s/q=\epsilon.
 \end{gathered}
\]
At physical position $X=\lambda x$, write
\[
 F(\tau,X)=\frac{L}{q}(f+u)(s,x),\qquad
 T(\tau,X)=\Theta+\frac{w_0-\mathcal W+v-2h}{q}.
\]
Use $D=-x\partial_x$, $E=e^{w_0}$, and
$F_{a,v}=-xw_0'-2$. On any region where these are the raw,
uncut perturbations, put
\[
 \begin{gathered}
 y_h=w_0-\mathcal W-2h,\qquad
 Q_B(z)=B\left[\left(1+\frac z{\rho B}\right)_+^\rho-1\right]-z,\\
 \mathfrak R=E\{(f+u)e^{v+Q_B(y_h+v)}-f\}.
 \end{gathered}
\]
Since $q\Theta=\rho B$, the base $1+(y_h+v)/(\rho B)$ equals the nonnegative ratio $T/\Theta$.
With $A_{d,A}=d\partial_x^2-Ax\partial_x$, we obtain
\begin{align}
 u_s&=(A_{\nu,a_{\rm eff}}+\epsilon)u
       +e(f-\dot f)+2\mu bf+cDf-\mathfrak R,
                                      \label{coldtrajv5:u}\\
 v_s&=(A_{1,a_{\rm eff}}+\epsilon)v
       +cF_{a,v}+\epsilon y_h-e\dot w_0+L\mathfrak R.
                                      \label{coldtrajv5:v}
\end{align}
The actual scaled fuel satisfies
\begin{equation}\label{coldtrajv5:fullfuel}
 (f+u)_s=A_{\nu,a_{\rm eff}}(f+u)
       +[\epsilon-Ee^{v+Q_B(y_h+v)}](f+u).
\end{equation}
If the physical fuel is bounded above by $F_*$, then
$0\le f+u\le C\beta$, with $C=F_*L^{-1}K_-^{-1}$.
\end{lemma}

\begin{proof}
At fixed rescaled $x$, the physical time and scale derivatives give
$\partial_s=\lambda^2\partial_\tau-a_{\rm eff}X\partial_X$.
Multiplication of the physical fuel equation by $q/L$ gives
\eqref{coldtrajv5:fullfuel}: the reaction coefficient is exactly
$\lambda^2e^{T^\rho}=Ee^{v+Q_B(y_h+v)}$.
Subtract $f_s=e\dot f$ and use
$A_{\nu,a}f=(E-\mu)f$ and $\epsilon-\mu=e+2b\mu$ to get
\eqref{coldtrajv5:u}.
For temperature, $q\Theta_s=B_s$ and
$w_0''-axw_0'=2a-LEf$.
The remaining constant chart term is
$2a-B_s+\mathcal W_s+2h_s=-2c$;
together with $-cxw_0'$ it is $cF_{a,v}$.
This gives \eqref{coldtrajv5:v} with all signs and time terms retained.
Finally $q=\beta/K$ and the physical fuel cap prove the last assertion.
\end{proof}

\begin{theorem}[Cold depth from phase, strip, and initial values]
\label{coldtrajv5:depth}
Assume \eqref{coldtrajv5:gauge}, the raw equations above, even classical
regularity, and the fuel cap $0\le f+u\le C\beta$.
For a fixed sufficiently large $K_c$, set
\[
 \zeta(s)=1-\frac{K_c\log P_b(s)+c_0}{P_b(s)},\qquad
 d(s,x)=w_f(s)-w_0(s,x),\quad w_f=\max_x w_0.
\]
Assume the uncut chart is valid on $0\le x\le\zeta(s)$ and that
fixed polynomial envelopes satisfy
\[
 |v(s,\zeta(s))|\le N_{\rm bd}(a)\Delta,
 \qquad
 |v(s_0,x)|\le N_{\rm in}(a_0)\Delta_0(1+d(s_0,x)).
\]
There is a fixed polynomial $N_{\rm dep}$, depending only on these
specified bounds and profile constants, such that, after increasing
the common initial threshold,
\begin{equation}\label{coldtrajv5:depthbound}
 |v(s,x)|\le N_{\rm dep}(a)\Delta(1+d(s,x)),
                  \qquad 0\le x\le\zeta(s).
\end{equation}
It is independent of the length of the time interval and of a trial
interior depth constant. For any fixed prescribed $J>0$, the cut
can first be chosen so that also
\begin{equation}\label{coldtrajv5:smallreaction}
 |\mathfrak R(s,x)|\le P(s)^{-J}
               \quad(0\le x\le\zeta(s)).
\end{equation}
On this cold region $|y_h+v|/B\to0$ uniformly, so in particular
$y_h+v\ge-B$ for sufficiently large profiles.
\end{theorem}

\begin{proof}
We give the comparisons used in the proof. The constructed cold
thermal shape is comparable to
\[
 d_a(x)=\int_x^1 V_a(t)\,dt,\qquad
 V_a(t)=2a\int_0^t e^{a(t^2-r^2)/2}\,dr,
 \qquad V_a(1)=P_b.
\]
In particular $|d-d_a|\le C$ on $[0,1]$;
this is Lemma~\ref{mixedreactv4:thermal} and $P/P_b\to1$.
On the short interval from $\zeta$ to $1$,
$V_a=P_b[1+O(a(1-x))]$. Hence
\[
 d(\zeta)=K_c\log P_b+c_0+O(1),\qquad
 0\le d\le N(a)P\quad(0\le x\le\zeta).
\]
The monotonicity of $d_a$ also gives $d(x)\ge d_a(\zeta)-C$
throughout the cold interval. Since $f\le C\beta\le N(a)P$ and
$E=e^{w_f-d}\le CP^2e^{-d}$, a fixed sufficiently large cut makes
$r=LEf\le a$ throughout the cold interval. The reference temperature
flux then gives $w_0'\ge0$, so $d\ge d(\zeta)$ there.
The actual first-family bounds also give
$|y_h|+|\dot w_0|\le N(a)P$ on this interval.
These are reference estimates; no bound on the evolving $v$ has
been used to obtain them.

Put $\bar a=a+a^{-1}$, $\bar m(x)=e^{-\bar a x^2/2}$, and
\begin{equation}\label{coldtrajv5:G}
 G(s,x)=\int_x^{\zeta(s)}\bar m(t)^{-1}
                \int_0^t[\bar m(r)+r^2]\,dr\,dt.
\end{equation}
Then $G\ge0$, $G_x\le0$, $G_x(s,0)=0$, $G(s,\zeta)=0$, and
\begin{equation}\label{coldtrajv5:Gsource}
 -A_{1,\bar a}G=1+x^2/\bar m(x)=:\mathcal J(s,x).
\end{equation}
Let $G_{0,A}$ be the same positive integral with the $r^2$ term
omitted and with Gaussian drift $A$.
On $0\le r\le t\le1$, the ratio of the $a$ and $\bar a$ kernels
is bounded by a fixed constant. Also
$\int_0^t r^2dr\le N(a)\int_0^t\bar m(r)dr$.
Thus $G_{0,a}\le G\le N(a)G_{0,a}$.
The exact reference equation is
$-A_{1,a}d=2a-r$, and $a\le2a-r\le2a$ on the cold interval.
Integrating its zero Neumann flux proves
\[
 aG_{0,a}\le d(x)-d(\zeta)\le2aG_{0,a}.
\]
Consequently
\begin{equation}\label{coldtrajv5:Gcompare}
 1+G\le N(a)(1+d),\quad 1+d\le N(a)(1+G),\quad
 \sup_{[0,\zeta]}G\le N(a)P.
\end{equation}

The moving endpoint has the actual velocity bound
\[
 |\zeta_s|
  =\left|\frac{K_c\log P_b+c_0-K_c}{P_b}
                    (\log P_b)_s\right|\le N(a)e/P.
\]
Differentiation of the positive integral in \eqref{coldtrajv5:G}
at fixed endpoint bounds its $a$ derivative by $C G$;
all inserted factors $r^2,t^2$ are bounded. The endpoint integrand
has size at most $N(a)P$. Therefore
\begin{equation}\label{coldtrajv5:Gtime}
 |G_s|\le N(a)e(1+G).
\end{equation}
Only first chart derivatives occur here.

Choose a fixed positive polynomial $M(a)$ below and set
$Z=M(a)\Delta(1+G)$. Temporarily impose $|v|\le2Z$.
The reaction estimate under this trial bound is independent of its
fixed polynomial size after the initial parameter is increased.
Indeed $y_h=A_0-d$, with
$A_0=w_f-\mathcal W-2h$ polynomially bounded, and
$|v|\le N(a)\Delta(1+d)$ by \eqref{coldtrajv5:Gcompare}.
Since $d\le N(a)P$ and $B/(N(a)P)\to\infty$,
\[
 |y_h+v|/B=o(1),\qquad
 |Q_B(y_h+v)|\le C|y_h+v|^2/B=o(1)(1+d).
\]
Also $|v|=o(1)(1+d)$. The physical fuel cap now gives
\[
 |\mathfrak R|
    \le N(a)P^3\exp[-(1-o(1))d].
\]
Since $d\ge (K_c/2)\log P$ for sufficiently large profiles, choosing
$K_c$ large enough first proves \eqref{coldtrajv5:smallreaction}
under the trial bound. The eventual threshold may depend on the
fixed $M$, but the cut is independent of its size.

The remaining forcing in \eqref{coldtrajv5:v} is controlled without
any derivative of that forcing. The reference flux gives
$|xw_0'|\le2ax^2/m_1(x)$, hence
$|F_{a,v}|\le N(a)(1+x^2/\bar m)$.
The bounds on $y_h,\dot w_0$ and
$(e+\mu)P\le N(a)\Delta$ give
\begin{equation}\label{coldtrajv5:forcing}
 |cF_{a,v}+\epsilon y_h-e\dot w_0+L\mathfrak R|
                  \le N_F(a)\Delta\mathcal J(s,x).
\end{equation}
Here choose the prescribed reaction order $J$ large enough that
$P^{-J}=o(\Delta)$; for smaller desired $J$, prove a larger order.
The polynomial $N_F$ depends on the stipulated data, not on $M$.

The phase assumption implies $\bar a\ge a_{\rm eff}$ for all
sufficiently large profiles. Since $G_x\le0$,
\[
 -A_{1,a_{\rm eff}}G
   =-A_{1,\bar a}G-(\bar a-a_{\rm eff})xG_x\ge\mathcal J.
\]
Moreover $|(\log(M\Delta))_s|\le N(a)e$.
Equations \eqref{coldtrajv5:Gcompare}--\eqref{coldtrajv5:Gtime} imply
\[
 |Z_s|+|\epsilon|Z
       \le N(a)(e+\mu)P M(a)\Delta=o(M(a)\Delta).
\]
Thus, after increasing the threshold,
\[
 (\partial_s-A_{1,a_{\rm eff}}-\epsilon)Z
                      \ge\tfrac12 M(a)\Delta\mathcal J.
\]
Choose $M$ to dominate $2N_F$, the boundary polynomial, and the
initial polynomial after \eqref{coldtrajv5:Gcompare}, with strict
factors of two for the initial and boundary inequalities.
The scalar comparison principle applied to $v-Z$ and $-v-Z$
on $[0,\zeta(s)]$ proves $|v|\le Z$ while the doubled trial bound
holds. Both $v$ and $Z$ have zero Neumann derivative at zero.
The moving interval can be straightened by $x=\zeta(s)y$;
this introduces only its continuous first velocity as a drift.

Continuity excludes a first exit from the doubled bound on any
finite time interval on which the stipulated chart, phase, and
boundary assumptions hold. This proves \eqref{coldtrajv5:depthbound}
and the reaction and scalar-range assertions. The same constants
work for every finite interval. The choices are: a fixed reaction
order, a fixed cold cut, the fixed polynomial envelope, and finally
the large initial parameter.
\end{proof}

\begin{lemma}[Reference scalar validity through a fixed physical cutoff]
\label{coldtrajv5:scalarcut}
Assume the reference family, $K\in[K_-,K_+]$, and
$|h|\le N(a)\Delta$. For any fixed $R_{\rm phys}>0$ and fixed
$C_{\rm cut}>0$, put
\[
 \lambda=e^{(\mathcal W-B)/2+h},\qquad
 \Xi=R_{\rm phys}/\lambda,\qquad
 \mathcal V=\{0\le x\le C_{\rm cut}\Xi\}.
\]
For every sufficiently large profile,
\begin{equation}\label{coldtrajv5:refvalid}
 y_h=w_0-\mathcal W-2h\ge-B\quad\hbox{on }\mathcal V.
\end{equation}
In particular all hypotheses of
Theorem~\ref{depthobsv4:upgrade} hold for the reference argument
$z=y_h=A_0-d$, where $A_0=w_f-\mathcal W-2h$ and $d=w_f-w_0$.

\end{lemma}

\begin{proof}
The cold thermal representation of
Lemma~\ref{mixedreactv4:thermal} gives
$w_0\ge-N(a)P$ on $[0,1]$, since $0\le d_a\le P_b$.
The anchor and $h$ are polynomially bounded, whereas
$B/(N(a)P)\to\infty$. Thus $y_h\ge-B/2$ on $[0,1]$
for all sufficiently large profiles.
On $x\ge1$, the proved global thermal comparison gives
\[
 E(x)\ge cP_b^2(1+x)^{-2}.
\]
Also $\Xi\ge1$ for large profiles. For $x\le C_{\rm cut}\Xi$,
$1+x\le(C_{\rm cut}+1)\Xi$, so the exact scale identity yields
\begin{align*}
 y_h(x)
 &\ge 2\log P_b+\log c-2\log[(C_{\rm cut}+1)\Xi]
                                      -\mathcal W-2h\\
 &= -B+2\log P_b+\log c
                       -2\log[(C_{\rm cut}+1)R_{\rm phys}].
\end{align*}
The last three terms are nonnegative for sufficiently large profiles,
proving \eqref{coldtrajv5:refvalid}. Notice the exact cancellation
of the anchor and phase; no derivative of the maximum defining $P$
is used.

Finally $d\ge0$ by the definition of $w_f$,
$e^{w_f/2}=\sqrt{\nu/2}\,P$, and
$|A_0|\le N(a)$ from the actual scale relations and phase bound.
The parameter $B$ dominates every fixed polynomial in $a$, and
$\Delta\log P\to0$. These are exactly the remaining scalar
hypotheses of Theorem~\ref{depthobsv4:upgrade}.

\end{proof}

\section{Scalar gradient transport on a moving cold interval}
\label{coldgradv5:section}

\begin{theorem}[Gradient estimates from undifferentiated forcing]
\label{coldgradv5:theorem}
Fix $d>0$, $\gamma>0$ and $M<\infty$.
Let $a,\zeta$ be continuously differentiable on a time interval,
with $a\ge a_0$ and $1/2\le\zeta\le2$. Let $A,\epsilon$ be
continuous and suppose
\begin{equation}\label{coldgradv5:slow}
 |A-a|+|\epsilon|+|a_s|+|\zeta_s|
                    \le a^M e^{-\gamma a}.
\end{equation}
Write $m_d(s,x)=e^{-a(s)x^2/(2d)}$. Assume $z,z_x$ are continuous up to $s=s_0$,
that $z_s,z_{xs},z_{xx},z_{xxx}$ are continuous for $s>s_0$, and that
\[
 z_s=d z_{xx}-A(s)xz_x+\epsilon(s)z+G,
 \qquad z_x(s,0)=0,\qquad |z_x(s,\zeta(s))|\le H(s).
\]
Put $\|f\|_{\infty,s}=\sup_{0\le x\le\zeta(s)}m_d(s,x)|f(x)|$.
For positive $C^1$ functions $H,F_*$ suppose that
\[
 \|G(s)\|_{\infty,s}\le F_*(s),\qquad
 |\partial_s\log H|+|\partial_s\log F_*|\le a^M e^{-\gamma a}.
\]
Then for $a_0$ sufficiently large,
\begin{align}
 \|z_x(s)\|_{\infty,s}
 &\le N(a(s))\{F_*(s)+H(s)m_d(s,\zeta(s))\}
 \label{coldgradv5:bound}\\
 &\quad+N(a(s_0))e^{-c\int_{s_0}^s a(\sigma)\,d\sigma}
       \|z_x(s_0)\|_{\infty,s_0}.\nonumber
\end{align}
\end{theorem}

\begin{proof}
Put $w=z_x$. Its exact equation is
\[
 w_s=d w_{xx}-Axw_x-(A-\epsilon)w+\partial_xG.
\]
Let $S(s,t)$ denote the homogeneous evolution for $w$ with zero
Dirichlet data at the two endpoints. The corresponding weighted field $j=m_dw$ satisfies
\[
 j_s=dj_{xx}+b(s)xj_x+Vj,\qquad
 b=2a-A,\qquad V=(a-A)(1+ax^2/d)-a_sx^2/(2d)+\epsilon.
\]
By \eqref{coldgradv5:slow}, $b\ge a/2$ and $V\le\eta a$ for any
fixed $\eta>0$ once $a_0$ is sufficiently large.
Extend the initial nonnegative data by zero to the line and
dominate the potential by $\eta a$. The free equation
$j_s=dj_{xx}+b(s)xj_x$ has input-variable Gaussian mean
and variance
\[
 \varrho(s,t)x,\qquad
 2d\int_t^s\varrho(r,t)^2\,dr,
 \qquad \varrho(s,t)=\exp\!\left(\int_t^s b\right).
\]
These formulas follow by substituting
$j(s,x)=(e^{q(s,t)\partial_x^2}j(t,\cdot))(\varrho(s,t)x)$,
where $q_s=d\varrho^2$. When $s-t\ge c_3/a(s)$, the final
interval of length $c_3/a(s)$ gives variance at least
$c_4\varrho(s,t)^2/a(s)$; the slow bounds ensure local
comparability of $a$ there. The Gaussian mass of the input
interval, whose length is at most two, is therefore at most
$C\sqrt{a(s)}e^{-\int_t^s b}$. On shorter intervals it is at
most one. The positive free solution dominates the killed
solution on both moving boundaries. Absorbing the potential
and the endpoint polynomial by a smaller exponential rate yields
\begin{equation}\label{coldgradv5:homogeneous}
 \|S(s,t)\|_{\infty,t\to\infty,s}
             \le N(a(t))e^{-c_5\int_t^s a}.
\end{equation}
Here $|a_s|/a$ is smaller than any prescribed positive multiple
of $a$, so transferring a fixed polynomial between the endpoint
parameters only spends part of the exponential margin.

Next consider the response to $\partial_xG$. For the scalar
evolution $U_N(s,t)$ with Neumann conditions at both ends,
spatial differentiation gives the exact identity
\[
 \partial_xU_N(s,t)=S(s,t)\partial_x.
\]
The scalar term $\epsilon(s)$ is included in both evolutions.
Integration by parts in the source variable has no boundary
term, since the kernel of $S$ vanishes at both source endpoints.
We first prove a short-time estimate in the weighted supremum norm.
\begin{equation}\label{coldgradv5:short}
 \|\partial_xU_N(s,t)\|_{\infty,t\to\infty,s}
                  \le C(s-t)^{-1/2}
       \quad\text{if }0<s-t\le c_6/a(t)^2.
\end{equation}
To verify it, first freeze the interval. The reflected heat
kernel and its spatial derivative have weighted bounds
$Ce^{Ca^2\tau}$ and $C\tau^{-1/2}e^{Ca^2\tau}$.
Indeed $m_d(x)/m_d(y)\le e^{Ca|x-y|}$ on this bounded
interval, and completing the square in each reflected
Gaussian proves both estimates; each image distance is at
least $|x-y|$. The drift has size at most $Ca$.
Its differentiated Duhamel formula gives
$M(\tau)\le C+Ca\sqrt\tau M(\tau)$ for
$M(\tau)=\sup_{0<r\le\tau}\sqrt r\,
\|\partial_xU_N(t+r,t)\|$. Small $c_6$ permits absorption.
For the moving interval set $x=\zeta(s)y$. A scalar time
change removes the uniformly elliptic diffusion coefficient.
The new drift is still bounded by $Ca$, and the weight
parameter is $a\zeta^2$. Its time variation on this short
interval is bounded by \eqref{coldgradv5:slow}. The same
reflected-kernel and Volterra argument proves
\eqref{coldgradv5:short} between the actual endpoint weights.

Compose the short-time derivative operator with $S(s,r)$
for the remaining time, using
\eqref{coldgradv5:homogeneous}.
This gives an integrable forcing-to-gradient bound with only
polynomial factors in $a$, and decay
$e^{-c\int_t^s a}$ beyond the initial interval of length
$c_6/a(t)^2$. Its convolution against $F_*(t)$ is bounded
by $N(a(s))F_*(s)$. To see uniformity for long intervals,
absorb the logarithmic variation of $F_*$ and every endpoint
polynomial into half of that exponential; then use
$a\ge a_0>0$ to integrate. The short-time singularity
$\tau^{-1/2}$ is integrable.

It remains to retain the actual boundary trace. Put
$\alpha=a-a^{-1}$ and
\[
 J(s,x)=
 \frac{e^{\alpha x^2/(2d)}\int_0^x e^{-\alpha y^2/(2d)}\,dy}
 {e^{\alpha\zeta^2/(2d)}\int_0^\zeta e^{-\alpha y^2/(2d)}\,dy}.
\]
Then $J(0)=0$, $J(\zeta)=1$, $J,J_x\ge0$, and
$(d\partial_x^2-\alpha x\partial_x-\alpha)J=0$.
Differentiation of its positive integrals gives
$|J_s|\le N(a)(|a_s|+|\zeta_s|)J$.
Since $A-\alpha\ge1/(2a)$, the term
$(A-\alpha)(xJ_x+J)$ dominates the small time and scalar
errors. Hence $HJ$ is a positive supersolution for the
homogeneous gradient equation. Gaussian comparison in its
explicit formula gives
\[
 \|J(s)\|_{\infty,s}\le C m_d(s,\zeta(s)),
\]
since $\exp[-(a-\alpha)x^2/(2d)]\le1$ and $(a-\alpha)\zeta^2/(2d)\le C/a$.
Decomposing $w$ into the boundary, initial and forced responses and comparing
the boundary part with $\pm HJ$ proves \eqref{coldgradv5:bound}. One may
first start at $s_0+\delta$ and let $\delta\downarrow0$ by continuity of $z_x$
on the closed moving interval, after mapping it to $[0,1]$.
\end{proof}

\begin{lemma}[The derivative trace follows from wider strip values]
\label{coldgradv5:strip}
Under the raw chart and phase hypotheses of
Section~\ref{coldtrajv5:section}, fix two nested logarithmic
strips $I_{\rm in}(s)\Subset I_{\rm out}(s)$ whose widths
in $\eta=c_0+P_b(s)(x-1)$ differ by a fixed positive multiple
of $\log P_b$. Suppose the raw chart is uncut on the outer
strip and
\[
 \sup_{I_{\rm out}(s)}|(u,v)|\le N(a)\Delta,
 \qquad
 \sup_{I_{\rm out}(s_0)}|\partial_x(u,v)(s_0)|
                                  \le N(a_0)P_0\Delta_0.
\]
Then $\sup_{I_{\rm in}(s)}|\partial_x(u,v)|\le N(a)P\Delta$
uniformly down to $s=s_0$.
\end{lemma}

\begin{proof}
On the fixed outer logarithmic strip the actual profile bounds
give $f+|y_h|\le N(a)$, $E\le N(a)P^2$, and the required
spatial and first parameter derivatives are at most $N(a)P$.
Here $B^{-1}/\Delta\le N(a)/P$. Taylor's formula, applied
only to the polynomially bounded argument $y_h+v$, yields
$|Q_B(y_h+v)|\le N(a)/B$. Keeping the exact cancellation,
\[
 |(f+u)e^{v+Q_B(y_h+v)}-f|\le N(a)\Delta.
\]
The raw equations therefore have scalar forcing
$|G_u|+|G_v|\le N(a)P^2\Delta$ throughout this strip.
The common scalar $\epsilon(u,v)$ has the same bound.

At an inner-strip point take a backward parabolic cylinder
with spatial radius $r=c/[N_1(a)P_b]$ and time length $r^2$,
where $N_1$ is a sufficiently large fixed polynomial.
The slow scale bounds imply comparability of $P_b,\Delta$
throughout the cylinder. At fixed $x$,
$\partial_s\eta=(\partial_s\log P_b)(\eta-c_0)$.
Consequently its motion during this time is negligible
relative to the logarithmic strip margin, and an enlarged
cylinder is contained in the outer strip. After rescaling,
the drift has size $r|a_{\rm eff}x|\le C$ and the scalar
coefficient has size $r^2|\epsilon|\le C$.

For either component $z$, let $G_z$ include the term
$\epsilon z$. After scaling space by $r$ and time by $r^2$,
the drift is affine with coefficients $ra_{\rm eff}x$ and
$r^2a_{\rm eff}$, both $o(1)$. The elementary heat estimate
\eqref{hottempgradv5:affineunit}, proved independently below,
applies with diffusion $\nu$ or $1$. In the original variables
it gives, for $s>s_0$,
\[
 |z_x(s,x)|\le C\left(r^{-1}\sup|z|+r\sup|G_z|
  +\mathbf1_{\{s-s_0<r^2\}}\sup_{|y-x|\le 2r}|z_x(s_0,y)|\right).
\]
The first two suprema are over the enlarged cylinder truncated
at $s_0$. When the initial term occurs, its spatial section lies
in $I_{\rm out}(s_0)$, and $P_0\Delta_0\asymp P\Delta$.
All three terms are bounded by $N(a)P\Delta$. At $s=s_0$
the result follows directly from the initial hypothesis.
\end{proof}

\begin{corollary}[The actual cold raw forcing and gradients]
\label{coldgradv5:physical}
Assume the hypotheses of Theorem~\ref{coldtrajv5:depth}, with
the cold cut chosen for a sufficiently large fixed reaction
error order. In addition suppose the strip supplies
\[
 |u_x(s,\zeta(s))|+|v_x(s,\zeta(s))|\le N(a)P\Delta.
\]
Assume the corresponding initial weighted gradient bounds
\[
 \sup m_\nu|u_x(s_0)|\le N(a_0)\mu_0P_0\Delta_0,
 \qquad \sup m_1|v_x(s_0)|\le N(a_0)\Delta_0.
\]
Then on the entire moving cold interval, uniformly in its
time length,
\begin{align}
 |Du|&\le N(a)\mu P\Delta/m_\nu,
 & |Dv|&\le N(a)\Delta(1+x^2/m_1),\label{coldgradv5:physicalpoint}\\
 \|D(u,v)\|_{L^2(m_1;(0,\zeta))}
      &\le N(a)\sqrt P\Delta,
 &\int_0^\zeta m_\nu|Du|\,dx
      &\le N(a)\mu P\Delta,\label{coldgradv5:physicalmass}\\
 \|Du\|_{L^2(m_\nu;(0,\zeta))}
      &\le N(a)\sqrt\mu\,P\Delta.&&\nonumber
\end{align}

\end{corollary}

\begin{proof}
We verify the undifferentiated forcing, retaining the fuel
cancellation. Write $f=\beta\nu U_0$, so $U_0(0)=1$,
$U_0'(0)=0$ and
\[
 (\nu\partial_x^2-ax\partial_x+\mu-E)U_0=0.
\]
On the chosen cold cut, $E+|\dot E|$ is smaller than any
preselected inverse power of $P$. Choose that power so that
$E\ll\mu$ and $|\dot E|\le N(a)\mu$. Positivity and
the zero-flux formula give $0<U_0\le1$ and
$\sup m_\nu|U_0'|\le N(a)\mu$.
The actual first-family estimates give
$|\dot a|\le N(a)$ and $|\dot\mu|\le N(a)\mu$.
For $Z_0=\dot U_0$, differentiation at fixed $x$ gives
zero Cauchy data at zero and
\[
 (\nu\partial_x^2-ax\partial_x)Z_0
 =\dot a\,xU_0'+(\dot E-\dot\mu)U_0+(E-\mu)Z_0.
\]
Its zero-Cauchy integral operator is
\[
 (\mathcal VF)(x)=\nu^{-1}\int_0^x m_\nu(t)^{-1}
                              \int_0^t m_\nu(r)F(r)\,dr\,dt.
\]
It is bounded in the norm $\sup m_\nu|\cdot|$ on
$[0,\zeta]$, with no positive power of $P$: after bounding
the inner integral by $t\sup m_\nu|F|$, use
$m_\nu(x)/m_\nu(t)\le1$ for $t\le x$.
The multiplier $E-\mu=o(1)$ is absorbed in this norm.
Consequently $\sup m_\nu|Z_0|\le N(a)\mu$, and hence
\begin{equation}\label{coldgradv5:cancellation}
 \sup m_\nu\{|f-\dot f|+|Df|\}\le N(a)\mu P.
\end{equation}

Let $G_u,G_v$ be precisely the raw right sides of
\eqref{coldtrajv5:u} and \eqref{coldtrajv5:v}, with their
common scalar term $\epsilon u,\epsilon v$ retained in the
evolution. Equations \eqref{coldgradv5:cancellation},
\eqref{coldtrajv5:smallreaction}, and the phase hypotheses give
\[
 \sup m_\nu|G_u|\le N(a)\mu P\Delta,
 \qquad \sup m_1|G_v|\le N(a)\Delta.
\]
For the second inequality use
$m_1|F_{a,v}|\le N(a)$ and
$|y_h|+|\dot w_0|\le N(a)P$, together with
$(e+\mu)P\le N(a)\Delta$.
The choice of the cold cut absorbs the reaction errors into these bounds.

At that cut $m_1(\zeta)\asymp_{\rm pol}P^{-1}$ and
$m_\nu(\zeta)\asymp_{\rm pol}P^{-L}$, while
$\mu\asymp_{\rm pol}P^{-L}$. Thus the strip derivative
trace has the same weighted scales as the forcing.
Choose the upper envelopes using fixed powers of $a$,
$P_b$, $\mu$, and $\Delta$. Their logarithmic derivatives
are $N(a)e$. All coefficient hypotheses of
Theorem~\ref{coldgradv5:theorem} hold for a sufficiently
small fixed $\gamma>0$, because $p>1$.
Apply the theorem first with $d=\nu$ and then with $d=1$.
The initial term is absorbed into the current envelopes
by their slow logarithmic variation. This proves the
weighted pointwise derivative bounds. Multiplication by
$x$ gives \eqref{coldgradv5:physicalpoint}; near zero one
may use
$x/m_1\le N(a)(1+x^2/m_1)$, splitting at $x=a^{-1/2}$.

Finally the elementary bounded-interval Gaussian estimates are
\[
 \int_0^\zeta m_1^{-1}\,dx\le N(a)P,\qquad
 \int_0^\zeta m_\nu^{-1}\,dx\le N(a)P^L,\qquad
 \int_0^\zeta m_1m_\nu^{-2}\,dx\le N(a)P^{2L-1}.
\]
The pointwise bounds, these integrals, and
$\mu\asymp_{\rm pol}P^{-L}$ give
\eqref{coldgradv5:physicalmass} and the natural fuel
$L^2$ conclusion. The weighted fuel mass follows directly
by integration of its weighted supremum bound.
\end{proof}

\section{A reaction bridge for an unknown field with a coarse Gaussian reserve}
\label{reactbridgev5:section}

This section estimates linear coefficient differences on an arbitrary
physical field. It uses a coarse tail reserve, not a cold temperature
barrier or a relative-fuel bound. Whether a particular nonlinear
trajectory has the stated reserve remains a separate physical input.
At parameter $b=\log\beta$, write
\[
 X_b=L^2(e^{-a_bx^2/2}\,dx),\qquad
 \widetilde X_b=L^2(e^{-a_bx^2/4}\,dx).
\]
The latter is a stronger norm with a slower Gaussian decay.
Use the actual profile $E_b=e^{w_b}$, $f_b>0$ and
$r_b=LE_bf_b$. Write $P(b)$ for the maximum-defined scale at parameter $b$;
no derivative of that maximum is taken. At selected parameters
we abbreviate it by $P_s,P_t,P_r$. The explicit differentiable
scale is denoted by $p_*(a)=P_*(a)$ in the trajectory corollary;
this does not redefine the smooth scale denoted elsewhere by $P_b$.

For a fixed width $K$, put
\[
 I_{K,b}=\{x\ge0:|c_0+P(b)(x-1)|\le K\log P(b)\}.
\]
For $H>0$ define the input quantity
\begin{equation}\label{reactbridgev5:Z}
 \mathfrak Z_{H,K,b}(W)
  =\sup_{I_{K,b}}|W_v|
       +\|\sqrt{E_b}\,W_u\|_{X_b}
       +P(b)^{-H}\|W\|_{\widetilde X_b^2}.
\end{equation}
Suprema may be replaced by essential suprema. No spatial or
parameter derivative of $W$ occurs in this quantity.

\begin{lemma}[A polynomial-depth multiplier and a Gaussian reserve]
\label{reactbridgev5:reserve}
For $0\le x\le1$, let $d_b(x)=d_{a_b}(x)$ be the positive
free depth of Lemma~\ref{mixedreactv4:thermal}, and put
$d_b(x)=0$ for $x>1$. For every fixed $H>0$,
\begin{equation}\label{reactbridgev5:depthmult}
 (1+d_b)\sqrt{E_b}\le N_H(a_b)\sqrt{E_b}+P(b)^{-H}.
\end{equation}
For a sufficiently large pair with $|a_s-a_t|\le1$,
\begin{equation}\label{reactbridgev5:transfer}
 \|\sqrt{E_t}\,u\|_{X_s}
 \le N_H(a_s)\|\sqrt{E_t}\,u\|_{X_t}
                  +P_t^{-H}\|u\|_{\widetilde X_t}.
\end{equation}
For the same pairs one also has
$\|u\|_{X_s}\le\|u\|_{\widetilde X_t}$. These statements concern
functions for which the displayed right sides are finite.
\end{lemma}

\begin{proof}
On $[0,1]$, the actual thermal shape gives
\[
 \sqrt{E_b}\le CP(b)e^{-d_b/2}.
\]
Choose a fixed $A_H$ large enough. On
$d_b\le A_H\log P(b)$, $1+d_b$ is polynomial in $a_b$.
On its complement, $CP(b)(1+d_b)e^{-d_b/2}\le P(b)^{-H}$
for all sufficiently large profiles. This proves
\eqref{reactbridgev5:depthmult}; for $x>1$ it is immediate.
This argument needs no nonlinear law remainder or scalar-validity
assumption.

For \eqref{reactbridgev5:transfer}, choose a fixed physical
radius $R_0\ge2$. On $[0,R_0]$, the square root of the
Gaussian ratio is at most $e^{R_0^2/4}$.
On $x\ge R_0$, use $\sqrt{E_t}\le CP_t/(1+x)$ and
\[
 \left(\frac{e^{-a_sx^2/2}}{e^{-a_tx^2/4}}\right)^{1/2}
  =e^{-(a_s-a_t/2)x^2/4}
  \le e^{-a_tx^2/16}.
\]
The last inequality holds when $a_t\ge4$ and
$a_s\ge a_t-1$. The corresponding tail multiplier has
supremum at most
\[
 CP_t e^{-a_tR_0^2/16}
                  \le N_{R_0}(a_t)P_t^{1-R_0^2/8}.
\]
Take $R_0^2>8(H+2)$ and enlarge the threshold to absorb
the fixed polynomial. The compact and tail estimates prove
\eqref{reactbridgev5:transfer}. Finally $a_s\ge a_t/2$
gives the claimed ordinary embedding into $X_s$.
This is an embedding from the explicitly stronger reserve
space, not an asserted embedding $X_t\hookrightarrow X_s$.
\end{proof}

\begin{theorem}[Nearby unknown-field reaction difference]
\label{reactbridgev5:near}
Fix $H>0$. There is a fixed $K=K_H$ such that, for every
sufficiently large pair $|a_s-a_t|\le1$, every physical
column $W$ with finite \eqref{reactbridgev5:Z} satisfies
\begin{equation}\label{reactbridgev5:factor}
 \begin{split}
 H_{t,s}(W)
   &=E_s^{-1/2}\bigl[(E_t-E_s)W_u
                            +(E_tf_t-E_sf_s)W_v\bigr],\\
 \|H_{t,s}(W)\|_{X_s}
   &\le N_H(a_s)\delta\,
          e^{N_H(a_s)P_s\delta}\,
                     \mathfrak Z_{H,K,t}(W),
       \qquad \delta=|b_t-b_s|.
 \end{split}
\end{equation}
Thus the reaction part of $(\mathcal L_t-\mathcal L_s)W$
is exactly $C_{r,s}H_{t,s}(W)$ in $X_s^2$.
There is no sign assumption on $W$ and no use of an equation
for $W$.
\end{theorem}

\begin{proof}
Integrate the actual first parameter derivatives with the
physical input fixed:
\[
 H_{t,s}(W)=\int_{b_s}^{b_t}
    \frac{E_r}{\sqrt{E_s}}
       \left[\dot w_r W_u
              +f_r\frac{\dot r_r}{r_r}W_v\right]\,dr.
\]
Here $r$ in an integral subscript is a parameter value;
the coefficient $r_r=LE_rf_r$ is distinguished by its
subscript. The integral is oriented if $b_t<b_s$.
The derivative bounds are the physical ones already proved
for the constructed family.

Every intermediate profile has $|a_r-a_s|\le1$ because
$da/db>0$. All its scales are comparable to $P_s,P_t$.
The actual global bound $|\dot w_r(x)|\le N(a_r)P_r$ gives
\begin{equation}\label{reactbridgev5:timeexp}
 \frac{E_r(x)}{\sqrt{E_s(x)E_t(x)}}
          \le e^{N(a_s)P_s\delta},\qquad x\ge0.
\end{equation}
This estimate keeps the large exponential as an explicit
parameter-distance factor; it is not replaced by a fixed
polynomial bound.

For the fuel entry, the sharper spatial derivative bound is
\[
 |\dot w_r(x)|\le N(a_s)(1+d_t(x)),\quad 0\le x\le1,
 \qquad |\dot w_r(x)|\le C,\quad x\ge1.
\]
The positive free-depth integral gives
\[
 d_t(x)\ge cP_t\min(1-x,a_t^{-1}),\qquad
 P_t(1-x)\le Ca_t d_t(x).
\]
The first claim follows from the comparable intermediate
inner coordinates and $|\dot w_r|\le C(1+|\eta_r|_-)$.
Consequently \eqref{reactbridgev5:timeexp} and
Lemma~\ref{reactbridgev5:reserve} show that this integrand
has $X_s$ norm at most
\begin{equation}\label{reactbridgev5:fuel}
 N_H(a_s)e^{N_H(a_s)P_s\delta}
   \left[\|\sqrt{E_t}W_u\|_{X_t}
                  +P_t^{-H}\|W_u\|_{\widetilde X_t}\right].
\end{equation}
One may use the reserve lemma at a slightly larger fixed
tail order to absorb its finitely many polynomial constants.

The temperature entry does not need a cold temperature-depth
bound. Put
\[
 B_{r;s}(x)=\frac{E_r(x)f_r(x)}{\sqrt{E_s(x)}}
                             \frac{\dot r_r(x)}{r_r(x)}.
\]
Choose $K$ large and split at the two ends of $I_{K,t}$.
On this strip every intermediate inner coordinate has
size at most a fixed multiple of $\log P_s$. The actual
profile estimates and Lemma~\ref{mixedreactv4:thermal} give
\[
 |B_{r;s}|\le N_K(a_s)P_s,
 \qquad \int_{I_{K,t}}e^{-a_sx^2/2}\,dx
                                      \le N_K(a_s)/P_s^2.
\]
Its contribution is therefore at most
$N_K(a_s)\sup_{I_{K,t}}|W_v|$.

Below this strip, the same thermal comparison gives
\[
 |B_{r;s}(x)|
    \le N(a_s)P_s^2(1+d_s(x))e^{-\theta d_s(x)},
       \qquad \theta>0.
\]
Here $f_r\le N P_s$ and
$|\dot r_r/r_r|\le N(1+d_s)$ on the cold interval.
The depth below the chosen input strip is at least
$cK\log P_s$. Thus increasing the fixed $K$ makes this
multiplier at most $P_t^{-H}$, up to any preselected
additional inverse power needed for polynomial constants.
Its contribution is bounded by the reserve norm times
$P_t^{-H}$.

Above the strip, choose the same $K$ large enough that
the hot fuel estimates for every intermediate profile give
$f_r\le N P_s^{-H_1}(1+x)^{1/4}$ for any selected fixed
$H_1$. The half-ratio and physical relative derivative yield
\[
 |B_{r;s}(x)|\le N(a_s)P_s^{2-H_1}(1+x)^{1/4}.
\]
Multiplication by $(1+x)^{1/4}$ is uniformly bounded
from $\widetilde X_t$ to $X_s$: the positive Gaussian
margin $a_s-a_t/2\ge a_t/4$ absorbs this polynomial.
Taking $H_1>H+3$, then increasing the threshold, makes
the hot contribution at most $P_t^{-H}\|W_v\|_{\widetilde X_t}$.
All cutoff choices are fixed before the large-profile
threshold; bounded scale ratios let one input strip
contain all the required intermediate strips.
We have proved
\begin{equation}\label{reactbridgev5:temperature}
 \|B_{r;s}W_v\|_{X_s}
  \le N_H(a_s)\left[
       \sup_{I_{K,t}}|W_v|+P_t^{-H}\|W_v\|_{\widetilde X_t}\right].
\end{equation}
Integrating \eqref{reactbridgev5:fuel} and
\eqref{reactbridgev5:temperature} over a parameter interval
of length $\delta$ proves \eqref{reactbridgev5:factor}.
The uniform envelopes justify the integral in $X_s$ by
dominated convergence and Minkowski's inequality.
Finally $C_{r,s}$ is a bounded multiplier into $X_s^2$,
so its exact physical factorization is an equality there.
\end{proof}

\begin{corollary}[Reaction differences along a path of profiles]
\label{reactbridgev5:convolution}
Let the locally absolutely continuous time path $a(t)$ satisfy
\eqref{allpairv4:speed} with $p>1$. Fix a positive amplitude
$\mathcal A(a)$ with bounded logarithmic $a$ derivative.
Let $W(t,x)$ be jointly measurable and suppose, for fixed
$B_0,m$ and sufficiently large fixed $K$, that
\begin{align}
 \sup_{I_{K,t}}|W_v(t)|+
       \|\sqrt{E_t}W_u(t)\|_{X_t}
        &\le N(a_t)\mathcal A(a_t),
                             \label{reactbridgev5:smallinput}\\
 |W(t,x)|&\le N(a_t)\mathcal A(a_t)P_t^{B_0}(1+x)^m.
                             \label{reactbridgev5:coarseinput}
\end{align}
For either verified frozen reduced or full artificial filtered
kernel $K_s$, define the reaction difference column
\[
 \mathcal D^{\rm reac}_{t,s}W(t)
   =(-1,L)\bigl[(E_t-E_s)W_u(t)
                            +(E_tf_t-E_sf_s)W_v(t)\bigr].
\]
For every fixed integer $q\ge0$, and a fixed sufficiently
small $\sigma\ge0$,
\begin{equation}\label{reactbridgev5:convolutionbound}
 \begin{split}
 &\int_I |s-t|^q e^{\sigma a_s|s-t|}
    \|K_s(s-t)\mathcal D^{\rm reac}_{t,s}W(t)\|_{\mathcal Y_s}\,dt\\
 &\hspace{30mm}\le
       \frac{N_q(a_s)\mathcal A(a_s)}{P_s^p a_s^{q+1}}.
 \end{split}
\end{equation}
For every fixed $J>0$, the separated-pair part has the
stronger bound
\[
 \frac{N_{q,J}(a_s)\mathcal A(a_s)}{P_s^J a_s^q}.
\]
Here $\mathcal Y_s=Y_{0,s}\times\mathbb C^2$.
\end{corollary}

\begin{proof}
Enlarge $B_0$ to $\max\{B_0,0\}$ if necessary and choose $H>B_0+1$. Integrating \eqref{reactbridgev5:coarseinput} against the wider Gaussian gives
$\|W(t)\|_{\widetilde X_t^2}\le N(a_t)\mathcal A(a_t)P_t^{B_0}$.
Thus \eqref{reactbridgev5:Z} and \eqref{reactbridgev5:smallinput} give
$\mathfrak Z_{H,K,t}(W(t))\le N(a_t)\mathcal A(a_t)$.
For $|a_t-a_s|\le1$, the exact primitive estimate from
Section~\ref{allpairv4:section} gives
\[
 |b_t-b_s|\le N(a_s)P_s^{-p}|t-s|.
\]
Thus the exponential in \eqref{reactbridgev5:factor} is
at most
$\exp(N(a_s)P_s^{1-p}|t-s|)$.
Since $p>1$, its coefficient is smaller than any fixed
positive multiple of $a_s$ for large profiles. Spend
a fixed part of the burning kernel's exponential margin
on this factor. The nearby amplitude ratio is bounded,
and the burning operator kernel's $(q+1)$st moment
then gives the right side of
\eqref{reactbridgev5:convolutionbound}. The external
factor $|s-t|$ has been kept throughout.

For separated pairs set $A=\max(a_s,a_t)$.
The global reaction matrix has supremum at most
$N(A)p_*(A)^2$. Hypothesis
\eqref{reactbridgev5:coarseinput} therefore bounds the
reaction-difference source in the output Gaussian space by
\[
 \|\mathcal D^{\rm reac}_{t,s}W(t)\|_{X_s^2}
             \le N(A)\mathcal A(a_t)p_*(A)^{B_0+2}.
\]
This follows by direct Gaussian integration of its physical
polynomial envelope, not by comparing the two Hilbert
spaces. The separated time lower bound absorbs this fixed
power, the polynomial $N$, and the amplitude ratio into
an arbitrarily small exponential kernel margin, with any
desired inverse power of $P_s$. Apply the ordinary-input
kernel moments of Theorem~\ref{ordinarykernelv4:theorem}.
Taking the arbitrary far exponent larger than $p$ also
absorbs the extra factor $a_s$ and proves the full bound.

Joint measurability and the physical envelope give strongly
measurable sources in each fixed, separable space $X_s^2$;
on compact time intervals their dominating polynomial
envelopes have bounded coefficients. The preceding absolute
estimates justify the resulting Bochner integrals.
Restriction of the
ordinary operator kernel to $\mathcal G_s$ is an integrable
kernel into $\mathcal Y_s$, since
$\|g\|_{X_s^2}\le P_s^{-1/2}\|g\|_{\mathcal G_s}$.
Its Fourier transform is the prepared multiplier.
Uniqueness of the Banach-valued Fourier transform in
$L^1(\mathbb R;\mathcal L(\mathcal G_s,\mathcal Y_s))$
identifies these kernels outside one null set. Thus the
use of different input norms in the two regions changes
neither the output function nor its realization.
The same argument applies to the burning input by composition with the bounded operator $C_{r,s}$ at the fixed profile.

\end{proof}

\section{Fuel absorption in a moving strip}
\label{hotstripv5:section}

We first estimate the fuel at the inner boundary of the exterior region.
Use the chart of Lemma~\ref{coldtrajv5:raw}, with real $\rho\ge2$,
$\nu\in[1/2,1]$ and $T\ge0$. Thus
\[
 \mathcal F=f+u\ge0,\qquad
 \mathcal F_s=\nu\mathcal F_{xx}-a_{\rm eff}x\mathcal F_x
                    +(\epsilon-\mathcal A)\mathcal F,\qquad
 \mathcal A=E\exp\{v+Q_B(y_h+v)\}.
\]
The physical fuel cap supplies a fixed $C_F$ such that
$\mathcal F\le C_F\beta$. Set $P=P_b$. The profile and phase bounds give
\begin{equation}\label{hotstripv5:slow}
 \begin{gathered}
 P\asymp\beta a,\quad a\asymp\log\beta,\quad
 e=\beta_s/\beta\ge0,\quad e\le N(a)\beta^{-p},\\
 |(\log P)_s|\le Ce,\qquad
 |a_{\rm eff}|\le2a,\qquad
 |\epsilon|\le N(a)(e+\mu)=o(1).
 \end{gathered}
\end{equation}
All fixed cuts below are chosen before the large initial threshold.

For a fixed number $k>0$, define
\[
 x_k(s)=1+\frac{k\log P(s)-c_0}{P(s)}.
\]
Choose fixed $0<k_L<k_R$, and let
$I(s)=[x_{k_L}(s),x_{k_R}(s)]$. For large parameters $I(s)\subset[1,2]$
and the hot profile estimate gives $E\ge c_EP^2$ on $I(s)$.
Let $c_f$ be the decay constant in \eqref{assemblev3:H3c}. Choose
$\sigma>0$ with $\sigma<c_f/2$ and $\nu\sigma^2\le c_A/8$, where
$c_A=\exp(-1)c_E$.

\begin{theorem}[Interior fuel bound]\label{hotstripv5:comparison}
Assume that the raw chart is valid and $v\ge-1$ on the moving strip $I(s)$.
Suppose that $\mathcal F(s_0,x)\le N_{\rm in}(a_0)f(s_0,x)$ on $I(s_0)$
for a fixed positive polynomial $N_{\rm in}$. Let $J>0$ and
\[
 k_L<k_1\le k_2<k_R,\qquad
 \sigma\min\{k_1-k_L,k_R-k_2\}\ge J+2.
\]
For sufficiently large initial parameters,
\[
 \mathcal F(s,x)\le\tfrac12 P(s)^{-J}
 \qquad (x_{k_1}(s)\le x\le x_{k_2}(s))
\]
throughout the time interval, including $s=s_0$.
\end{theorem}
\begin{proof}
Since $1+(y_h+v)/(\rho B)=T/\Theta\ge0$, convexity gives
$Q_B(y_h+v)\ge0$. Thus $\mathcal A\ge c_AP^2$ on $I(s)$. Put
\[
 d_L=P(x-x_{k_L}),\qquad d_R=P(x_{k_R}-x),\qquad
 B_i=C_F\beta e^{-\sigma d_i}\quad(i=L,R).
\]
For $\mathscr P=\partial_s-\nu\partial_x^2+a_{\rm eff}x\partial_x
+\mathcal A-\epsilon$ we have $\mathscr P\mathcal F=0$ and
\[
 \frac{\mathscr P B_i}{B_i}
 = e-\sigma(d_i)_s-\nu\sigma^2P^2
   -\sigma a_{\rm eff}x(d_i)_x+\mathcal A-\epsilon .
\]
Here $(d_L)_x=P$, $(d_R)_x=-P$, and
$(d_L)_s=(\log P)_s[P(x-1)-k_L]$,
$(d_R)_s=(\log P)_s[k_R-P(x-1)]$. By \eqref{hotstripv5:slow}
the time and drift terms are $O(e\log P+aP)=o(P^2)$.
Consequently $\mathscr P B_i\ge(c_A/2)P^2 B_i$.

At either endpoint $B_L+B_R\ge C_F\beta$. At $s=s_0$ write
$P_0=P_b(s_0)$ and $c_*=c_f/2$. Since the scale
$(2\max E/\nu)^{1/2}$ is at least $P_0/2$, \eqref{assemblev3:H3c} gives
$f(s_0,x)\le C\exp[-c_*P_0(x-1)]$ on the strip. It follows that
\[
 \frac{\mathcal F(s_0,x)}{B_L(s_0,x)}
 \le \frac{C N_{\rm in}(a_0)}{C_F\beta_0}
 P_0^{-c_*k_L}e^{-(c_*-\sigma)d_L(s_0,x)}=o(1).
\]
Comparison on the moving interval, which has $C^1$ endpoints,
gives $\mathcal F\le B_L+B_R$. Between the two interior cuts,
$B_L+B_R\le2C_F\beta P^{-J-2}\le\tfrac12P^{-J}$ for large parameters.
\end{proof}

\section{An exterior barrier for the fuel}
\label{hotfuelv5:section}

Use the constructed reference family and the raw chart of
Section~\ref{coldtrajv5:section}. Fix a real $\rho\ge2$,
$p=\rho/(\rho-1)$, $L=\nu^{-1}>p$, and put
\[
 \begin{gathered}
 e=\beta_s/\beta,\quad
 \Delta=M_0(a)\beta^{1-p},\quad \delta=N_0(a)\Delta,\quad
 P_b=P_*(a),\\
 B=\left(\frac{\beta}{\rho K}\right)^p,\quad
 \mathcal W=2\log\beta+2\log\log\beta,\quad
 W_h=\mathcal W+2h,\\
 a_{\rm eff}=a+c,\quad c=2ab-h_s,\quad
 \epsilon=e+(1+2b)\mu,\quad
 \lambda=e^{(W_h-B)/2}.
 \end{gathered}
\]
The fixed polynomials $M_0,N_0$ are positive for large $a$.
Assume the phase and chart hypotheses
\eqref{coldtrajv5:gauge} and those of Lemma~\ref{coldtrajv5:raw},
including $K\in[K_-,K_+]$. In particular
\[
 \begin{gathered}
 B_s=2a_{\rm eff}+(W_h)_s,
 \quad |(W_h)_s|=o(a),\quad a_{\rm eff}=a+o(a),\\
 |\partial_s\log\delta|+|\partial_s\log P_b|\le N(a)e.
 \end{gathered}
\]
All small terms here and below are uniform when the stated
phase bounds hold and the initial parameter is increased.

Fix a physical outer radius $R_e>0$, a fixed exponent $J\ge0$,
and a constant $C_*>0$. Choose a fixed hot cut $K_h$ below and set
\[
 b_h(s)=1+\frac{K_h\log P_b(s)-c_0}{P_b(s)},\qquad
 X_e(s)=\frac{R_e}{\lambda(s)}.
\]
For large initial parameter $1\le b_h\le2<X_e$. The raw
comparison will concern the finite moving interval $[b_h,X_e]$.
Write
\[
 \begin{gathered}
 y_h=w_0-W_h,\qquad H=1+\frac{y_h}{\rho B},\qquad
 E_0=E e^{Q_B(y_h)},\\
 E=e^{w_0},\qquad r=LEf,
 \end{gathered}
\]
where $Q_B$ is defined in Lemma~\ref{coldtrajv5:raw}.

\begin{lemma}[Hot profile bounds and scalar range]
\label{hotfuelv5:profile}
For any fixed $A_*>0$, $K_h$ can be chosen so that on $x\ge b_h$
the actual family satisfies, with $\alpha=\mu/a\to0$ and
$\alpha\le1/4$,
\begin{align}
 &E\asymp P_b^2x^{-2},\qquad
 |\dot w_0|\le C,\qquad y_h=-2\log x+O(1),
                                      \label{hotfuelv5:reference}\\
 &0\le r(x)\le P_b^{-A_*}x^{-2+\alpha},\qquad
 |r'(x)|\le CP_b r(x)/x,               \label{hotfuelv5:r}\\
 &\left|w_0'(x)+\frac2x\right|
       \le\frac C{ax^3}+\frac{P_b^{-A_*}}a x^{-3+\alpha},
 \qquad |w_0''(x)|\le Cx^{-2}.         \label{hotfuelv5:derivatives}
\end{align}
After increasing the threshold, $w_0'<0$ and
\[
 |F_{a,v}|=|xw_0'+2|
       \le\frac C{ax^2}+P_b^{-A_*}x^{-7/4}.
\]
On the full cutoff interval $b_h\le x\le X_e$,
\begin{equation}\label{hotfuelv5:Hrange}
 1-\rho^{-1}\le H\le1+C/B,
 \qquad E\le E_0\le CP_b^2,
 \qquad \partial_xE_0<0.
\end{equation}
The dot in \eqref{hotfuelv5:reference} is the actual first
family derivative at fixed $x$.
\end{lemma}

\begin{proof}
Choose $K_h$ so that $b_h$ is beyond the original hot construction
interface. The global hot estimates give $E\asymp P_b^2x^{-2}$,
$|w_0'|\le C/x$, and $|\dot w_0|\le C$ there. These are actual
regional bounds, including the interface transport in the parameter
derivative; see Lemma~\ref{hotv3:construction} and Step~6 of
Theorem~\ref{assemblev3:theorem}.
The scale relations give
\[
 2\log P_b-\mathcal W
   =2\log\frac{P_b}{\beta\log\beta}=O(1).
\]
Since $h=o(1)$, the first assertions in
\eqref{hotfuelv5:reference} follow uniformly for all $x\ge b_h$.

The hot fuel estimate at $b_h$ is an arbitrarily high fixed
inverse power of $P_b$ after increasing $K_h$. The exact power
comparison \eqref{hotv3:powercomparison} then gives
$f(x)\le f(b_h)(x/b_h)^\alpha$ for all $x\ge b_h$.
Combine this with the bound for $E$ to make the first estimate
in \eqref{hotfuelv5:r} hold with its stated constant.
For its derivative, write $-f'/f=\varrho_r+\sigma$ as in the
hot construction. Rationalization of its displayed root gives
$|\varrho_r|\le CP_b/x+C\mu/(ax)$, while
$|\sigma|\le C/x$. Hence $|f'/f|\le CP_b/x$.
Since $r'/r=w_0'+f'/f$, this proves the second estimate.

Here is the cancellation needed for the second thermal derivative.
Let
\[
 (T_ag)(x)=e^{ax^2/2}\int_x^\infty e^{-at^2/2}g(t)\,dt,
 \qquad v_a=-2aT_a1.
\]
The actual zero-flux representation is $w_0'=v_a+T_ar$.
The elementary Gaussian bound is
$T_a(t^{-q})(x)\le a^{-1}x^{-q-1}$ for $q\ge0$.
It and \eqref{hotv3:Mills} prove the first derivative assertion.
For curvature, the positive integral representation
\[
 v_a(x)=-\frac2x\Phi((ax^2)^{-1}),\qquad
 \Phi(t)=\int_0^\infty e^{-z-tz^2/2}\,dz
\]
has $|\Phi|\le1$, $|\Phi'|\le1$, so $|v_a'|\le C/x^2$.
Integration by parts, with its Gaussian boundary term zero, gives
\[
 T_ar=\frac r{ax}+T_a\left(\frac r{ax}\right)',
 \qquad
 (T_ar)'=axT_a\left(\frac r{ax}\right)'.
\]
By \eqref{hotfuelv5:r},
\[
 \left|\left(\frac r{ax}\right)'\right|
       \le\frac{CP_b^{1-A_*}}a x^{-4+\alpha},\qquad
 |(T_ar)'|\le\frac{CP_b^{1-A_*}}a x^{-4+\alpha}.
\]
One may prove the lemma with a larger suppression order first;
take it greater than $A_*+3$. The last expression is then
bounded by $Cx^{-2}$, with the asserted reaction bounds also
retained. This proves \eqref{hotfuelv5:derivatives} without
estimating the two canceling terms $axT_ar$ and $r$ separately.
The assertions about $w_0'$ and $F_{a,v}$ follow since $\alpha\le1/4$.

The hot lower bound and $x\le R_e/\lambda$ give
\[
 y_h\ge2\log P_b-2\log(R_e/\lambda)-C-W_h
      =-B+2\log P_b-2\log R_e-C\ge-B.
\]
The upper bound $y_h\le C$ follows from
\eqref{hotfuelv5:reference} and $x\ge1$. This proves the
range for $H$. On this range the power function is convex,
so $Q_B(y_h)\ge0$ and $E_0\ge E$. Furthermore
\[
 \partial_x\log E_0=H^{\rho-1}w_0'<0.
\]
At $b_h$, $y_h=O(1)$ and $Q_B(y_h)=O(B^{-1})$.
Thus $E_0(b_h)\asymp P_b^2$ and the upper bound in
\eqref{hotfuelv5:Hrange} follows by monotonicity.
\end{proof}

\begin{lemma}[Material derivative and strict fuel supersolution]
\label{hotfuelv5:material}
Let $k_f=1/2$ and define on $[b_h,X_e]$
\begin{equation}\label{hotfuelv5:barrier}
 \overline F(s,x)
   =C_*a(s)\delta(s)^2P_b(s)^{-J}
            E_0(s,x)^{-1}\left(\frac{b_h(s)}x\right)^{k_f}.
\end{equation}
There is a fixed $c_\rho>0$ such that, after increasing the
initial threshold,
\begin{equation}\label{hotfuelv5:super}
 (\partial_s-\nu\partial_x^2+a_{\rm eff}x\partial_x
                                  -\epsilon)\overline F
                   \ge c_\rho a\overline F.
\end{equation}
The estimate is uniform in time and involves only the reference profile and the chart.
\end{lemma}

\begin{proof}
Write $\mathcal M=\partial_s+a_{\rm eff}x\partial_x$.
The exact identities are
\[
 \log E_0=W_h+B(H^\rho-1),\qquad
 \mathcal M y_h=-B_s+\mathcal E_h,\qquad
 \mathcal E_h=e\dot w_0+a_{\rm eff}(xw_0'+2).
\]
Differentiation gives
\begin{equation}\label{hotfuelv5:materialidentity}
 \mathcal M\log E_0
  =(W_h)_s+B_s\{(\rho-1)(1-H)H^{\rho-1}-1\}
                         +H^{\rho-1}\mathcal E_h.
\end{equation}
Indeed $B_s=2a_{\rm eff}+(W_h)_s$ follows from the two
raw chart identities. Also $h_s=2ab-c$ gives
$|(W_h)_s|\le N(a)(e+a\Delta)=o(a)$, and therefore
$B_s=2a+o(a)>0$. Lemma~\ref{hotfuelv5:profile} gives
$\mathcal E_h=o(a)$ uniformly on the entire cutoff interval.
For every $H\ge0$,
\[
 (\rho-1)(1-H)H^{\rho-1}\le
 k_\rho:=\left(1-\frac1\rho\right)^\rho<e^{-1}.
\]
Using the bounded range \eqref{hotfuelv5:Hrange} in the last
term of \eqref{hotfuelv5:materialidentity}, we obtain
\begin{equation}\label{hotfuelv5:materialdecay}
 \mathcal M\log E_0\le-2(1-k_\rho)a+o(a).
\end{equation}

The cut has $|b_{h,s}/b_h|\le N(a)e/P_b$. Hence
\[
 \left|\partial_s\log(a\delta^2P_b^{-J}b_h^{k_f})\right|
                                                        \le N(a)e=o(a).
\]
Equations \eqref{hotfuelv5:barrier} and
\eqref{hotfuelv5:materialdecay} yield
\[
 \mathcal M\log\overline F
       \ge\{2(1-k_\rho)-k_f\}a-o(a).
\]
The brace is strictly positive since $k_f=1/2$.

For the diffusion term put $\ell=\log\overline F$.
At fixed time,
\[
 \begin{split}
 \ell_x&=-k_f/x-H^{\rho-1}w_0',\\
 \ell_{xx}&=k_f/x^2-H^{\rho-1}w_0''
       -\frac{\rho-1}{\rho B}H^{\rho-2}(w_0')^2.
 \end{split}
\]
The explicit range of $H$ and Lemma~\ref{hotfuelv5:profile}
therefore give $|\ell_x|\le C/x$ and
$|\ell_{xx}|\le C/x^2$. In particular
$|\overline F_{xx}/\overline F|
 =|\ell_{xx}+\ell_x^2|\le C/x^2$.
Since $\epsilon=o(a)$ and $x\ge1$, dividing the left side of
\eqref{hotfuelv5:super} by $\overline F$ proves the result.
For example, after increasing the threshold one may take
$c_\rho=\{2(1-k_\rho)-k_f\}/2$.
\end{proof}

\begin{theorem}[Exterior fuel comparison]
\label{hotfuelv5:theorem}
Assume that a nonnegative classical physical solution is represented
by the uncut raw chart on $b_h(s)\le x\le X_e(s)$, and that its
physical fuel cap gives $0\le\mathcal F:=f+u\le C_F\beta$ there.
Suppose
\begin{align}
 \mathcal F(s,b_h(s))&\le\overline F(s,b_h(s)),
                                      \label{hotfuelv5:innerdata}\\
 \mathcal F(s_0,x)&\le\overline F(s_0,x)
                  \quad(b_h(s_0)\le x\le X_e(s_0)).
                                      \label{hotfuelv5:initialdata}
\end{align}
Then, for sufficiently large initial parameter,
\begin{equation}\label{hotfuelv5:conclusion}
 0\le\mathcal F(s,x)\le\overline F(s,x)
                   \quad(b_h(s)\le x\le X_e(s))
\end{equation}
uniformly for every time interval on which the stated assumptions
hold. The physical fuel cap supplies the outer boundary inequality.
\end{theorem}

\begin{proof}

At $x=X_e=R_e/\lambda$, the actual hot comparison gives
\[
 y_h=-B+2\log P_b-2\log R_e+O(1),\qquad
 H=1-\rho^{-1}+O(a/B).
\]
Also $W_h=O(a)$, $|\log\delta|=O(a)$ and
$\log X_e=(B-W_h)/2+\log R_e$. Substitution into the exact
formula for $\overline F$ yields
\[
 \log\overline F(s,X_e)
   =\left\{1-\left(1-\frac1\rho\right)^\rho
                                      -\frac{k_f}2\right\}B+O(a).
\]
All constants in the remainder depend only on the fixed choices,
including $J,C_*,R_e,M_0,N_0$. The coefficient of $B$ is at least
$1-e^{-1}-1/4>0$. Since $B/a\to\infty$, this proves
$\overline F(s,X_e)\ge C_F\beta(s)$ for all sufficiently
large profiles.

By \eqref{coldtrajv5:fullfuel}, since $\mathcal A\mathcal F\ge0$,
\[
 (\partial_s-\nu\partial_x^2+a_{\rm eff}x\partial_x-\epsilon)\mathcal F\le0.
\]
The strict supersolution \eqref{hotfuelv5:super}, the initial
condition, the inner condition, and the outer boundary just proved
give \eqref{hotfuelv5:conclusion} by the scalar parabolic comparison
principle on the moving interval with $C^1$ endpoints.
\end{proof}

\begin{corollary}[A sufficient prepared initial fuel condition]
\label{hotfuelv5:initial}
If at the initial chart time
\[
 0\le\mathcal F(s_0,x)\le N_{\rm in}(a_0)f_{\beta_0}(x)
       \quad(b_h(s_0)\le x\le X_e(s_0))
\]
for a fixed positive polynomial $N_{\rm in}$, then
\eqref{hotfuelv5:initialdata} follows by choosing $K_h$ sufficiently
large and then increasing the initial threshold.
\end{corollary}

\begin{proof}
The exact power comparison implies $f'/f\le\alpha/x$.
The logarithmic spatial derivative of $f/\overline F$ is
\[
 \partial_x\log\frac f{\overline F}
   =\frac{f'}f+H^{\rho-1}w_0'+\frac{k_f}x
   \le\frac{\alpha+k_f-2(1-\rho^{-1})^{\rho-1}+o(1)}x.
\]
Here the error is uniform on $[b_h,X_e]$ by
\eqref{hotfuelv5:derivatives}--\eqref{hotfuelv5:Hrange}.
Since $\alpha\to0$ and $(1-\rho^{-1})^{\rho-1}\ge e^{-1}$, the numerator is
strictly negative for large profiles. Thus $f/\overline F$ decreases
throughout this interval. At its inner endpoint
\[
 \overline F(b_h)\asymp a\delta^2P_b^{-J-2},\qquad
 \delta=N(a)\beta^{1-p}.
\]
The positive polynomial factors here are fixed, and $P_b\asymp\beta a$.
The hot reference fuel at $b_h$ can be made at most $P_b^{-D}$
for any fixed $D$ by enlarging $K_h$. Choose $D>J+2p+1$.
This makes $N_{\rm in}(a)f(b_h)\le\overline F(b_h)$ for all
sufficiently large profiles. Monotonicity of the ratio proves the
claimed initial condition on the whole interval.
\end{proof}

\section{The exterior temperature supersolution}
\label{hotflatv5:section}

We continue the temperature barrier to the whole exterior by flattening
its spatial argument beyond a fixed physical radius.
Use the chart and phase hypotheses of
Section~\ref{coldtrajv5:section}, with $\rho\ge2$,
$p=\rho/(\rho-1)$, $L>p$, and fixed physical radius $R>0$.
Write
\[
 \mathcal W_h=\mathcal W+2h,\qquad
 q=\rho\Theta^{\rho-1},\qquad B=\Theta^\rho,\qquad
 y_h=w_0-\mathcal W_h.
\]
The time variables are chart time $s$ and physical time $\tau$;
$X$ denotes physical position. In particular
\begin{equation}\label{hotflatv5:clocks}
 \tau_s=\lambda^2=e^{\mathcal W_h-B},\qquad
 -\lambda_s/\lambda=a_{\rm eff},\qquad
 B_s=pB\epsilon=2a_{\rm eff}+(\mathcal W_h)_s.
\end{equation}
Choose a fixed positive polynomial $N_\delta$ and put
\[
 \begin{gathered}
 \delta=N_\delta(a)\Delta,\qquad \Delta=M_0(a)\beta^{1-p},\qquad
 b_h=1+\frac{K_h\log P_b-c_0}{P_b},\qquad k=\frac12,\\
 V(s,x)=\delta(s)\left[2-(b_h(s)/x)^k\right],\qquad x\ge b_h(s).
 \end{gathered}
\]
Choose $K_h$ sufficiently large for Lemma~\ref{hotfuelv5:profile}
with $R_e=6R$ and fix it before increasing the initial parameter.

\begin{lemma}[Reference estimates on a fixed physical annulus]
\label{hotflatv5:reference}
Uniformly on
\[
 4R/\lambda(s)\le x\le6R/\lambda(s),
\]
the actual constructed reference profile satisfies
\begin{align}
 y_h(s,x)&=-B+2\log P_b-2\log(\lambda x)+O(1),
                                      \label{hotflatv5:depth}\\
 |w_0'|+x|w_0''|&\le C/x,\qquad
 |xw_0'+2|=o(1),\qquad |\dot w_0|\le C.
                                      \label{hotflatv5:spatial}
\end{align}
Also $a_{\rm eff}/a\to1$, $(\mathcal W_h)_s=o(a)$,
$B_s/a\to2$, and
\begin{equation}\label{hotflatv5:slow}
 \delta\to0,\qquad |\delta_s|\le Ce\delta,\qquad
 |(b_h)_s/b_h|\le N(a)e.
\end{equation}
All limits are uniform as the minimum parameter along the path tends to infinity.
\end{lemma}

\begin{proof}
By \eqref{hotfuelv5:reference}, $w_0=2\log P_b-2\log x+O(1)$
and $|\dot w_0|\le C$. Substituting $2\log\lambda=\mathcal W_h-B$
gives \eqref{hotflatv5:depth}. The spatial bounds in
\eqref{hotflatv5:spatial} follow from \eqref{hotfuelv5:derivatives}.

The phase identities give
\[
 (\mathcal W_h)_s=e\dot{\mathcal W}+2h_s,
 \qquad h_s=2ab-c,
 \qquad |b|+|c|\le N(a)\Delta.
\]
As $\dot{\mathcal W}=2+2/\log\beta$ and every fixed polynomial
times $\Delta$ tends to zero, $(\mathcal W_h)_s=o(a)$ and
$a_{\rm eff}/a\to1$. Equation~\eqref{hotflatv5:clocks} yields
$B_s/a\to2$. Differentiating the explicit $\delta$ and $b_h$,
using $a_s=e\dot a$ and $(P_b)_s=e\dot P_b$, proves
\eqref{hotflatv5:slow}.
\end{proof}

\begin{theorem}[Explicit physical exterior supersolution]
\label{hotflatv5:theorem}
There is a fixed smooth nondecreasing function $\ell$ such that
\[
 \begin{gathered}
 \ell(X)=X\quad(0\le X\le4R),\qquad
 \ell(X)=6R\quad(X\ge8R),\\
 0\le\ell'\le1,\qquad |\ell''|\le C/R.
 \end{gathered}
\]
For $X\ge\lambda(s)b_h(s)$ define
\begin{equation}\label{hotflatv5:barrier}
 \overline T(\tau(s),X)
  =\Theta(s)+\frac{y_h(s,z)+V(s,z)}{q(s)},
       \qquad z=\ell(X)/\lambda(s).
\end{equation}
Fix a physical fuel cap $F_*<\infty$. For all sufficiently large
parameters and every $X\ge4R$, let
\[
 \sigma_-=\tfrac12(1-1/\rho),\qquad
 \sigma_\rho=1-1/(2\rho)<1.
\]
Then
\begin{align}
 \sigma_-\Theta\le\overline T&\le\sigma_\rho\Theta,
                                      \label{hotflatv5:fraction}\\
 \partial_\tau\overline T&\ge c_\rho a/(q\lambda^2),\qquad
 |\partial_X^2\overline T|\le C/(qR^2),
                                      \label{hotflatv5:derivatives}\\
 \partial_\tau\overline T-\partial_X^2\overline T
                   -F_*e^{\overline T^\rho}&>0.
                                      \label{hotflatv5:super}
\end{align}
For $\lambda b_h\le X\le4R$, formula~\eqref{hotflatv5:barrier} agrees with
the physical reconstruction of the unflattened candidate $V$.
It is smooth across $X=4R$ and $X=8R$.
\end{theorem}

\begin{proof}
An explicit construction avoids a time-dependent interpolation.
Put $j(t)=e^{-1/t}$ for $t>0$ and $j(t)=0$ for $t\le0$.
On $0<t<1$ define
\[
 \zeta(t)=\frac{j(1-t)}{j(t)+j(1-t)},
\]
and extend it by $1$ on $t\le0$ and by $0$ on $t\ge1$.
This is smooth, takes values in $[0,1]$, and
$\zeta(t)+\zeta(1-t)=1$. Let $\ell(X)=X$ up to $4R$ and,
for $X\ge4R$, set
\[
 \ell(X)=4R+4R\int_0^{(X-4R)/(4R)}\zeta(t)\,dt.
\]
All derivatives match at $4R$; since $\int_0^1\zeta=1/2$,
the function is $6R$ from $8R$ onward. The stated derivative
bounds follow directly. In particular, for all $X\ge4R$ its
profile argument lies in the annulus of
Lemma~\ref{hotflatv5:reference}.

Using $q\Theta=\rho B$, \eqref{hotflatv5:depth} and
$|V|\le2\delta$ gives uniformly on this whole exterior
\[
 \frac{\overline T}{\Theta}
   =1-\frac1\rho+O_R\left(\frac{\log P_b+1+\delta}{B}\right)
       \longrightarrow1-\frac1\rho.
\]
This proves \eqref{hotflatv5:fraction}, including positivity.

At a fixed physical point $X$, one has $z_s=a_{\rm eff}z$.
Set $\theta=(b_h/z)^k$ and
\[
 \mathrm{Err}=e\dot w_0+a_{\rm eff}(zw_0'+2).
\]
The chart identities give the exact derivative
\begin{equation}\label{hotflatv5:timederivative}
 \begin{split}
 q\,\partial_s\overline T
   ={}&\mathrm{Err}+\delta_s(2-\theta)
          +k\delta\theta\left(a_{\rm eff}-(b_h)_s/b_h\right)\\
      &-\epsilon\bigl(y_h+V\bigr).
 \end{split}
\end{equation}
Indeed the material derivative of $y_h$ is $-B_s+\mathrm{Err}$;
it cancels $q\Theta_s=B_s$ when differentiating the reconstruction.
No derivative of $\mathrm{Err}$ is taken.

By Lemma~\ref{hotflatv5:reference},
$\mathrm{Err}=o(a)$ and the two terms involving $\delta$
derivatives are $o(a)$. Also
\[
 -\epsilon(y_h+V)
    =\epsilon B+o(a)=B_s/p+o(a)=(2/p+o(1))a.
\]

Thus $\partial_s\overline T\ge c_\rho a/q$.
Dividing by $\tau_s=\lambda^2$ proves the first part of
\eqref{hotflatv5:derivatives}.

The exact curvature is
\[
 \partial_X^2\overline T
   =q^{-1}\left[(w_0''+V_{xx})(\ell'/\lambda)^2
                      +(w_0'+V_x)\ell''/\lambda\right].
\]
Since $|V_x|\le C\delta/z$, $|V_{xx}|\le C\delta/z^2$,
$4R\le\ell\le6R$ and $\lambda z=\ell$, the spatial bounds
in Lemma~\ref{hotflatv5:reference} prove the curvature assertion.
The two ratios to the positive time derivative satisfy
\[
 \frac{|\overline T_{XX}|}{c_\rho a/(q\lambda^2)}
       \le\frac{C\lambda^2}{aR^2}\longrightarrow0,
\]
and
\[
 \frac{F_*e^{\overline T^\rho}}{c_\rho a/(q\lambda^2)}
   \le\frac{CF_*q}{a}
       \exp\{\mathcal W_h-(1-\sigma_\rho^\rho)B\}
                      \longrightarrow0.
\]
The last limit uses $\mathcal W_h=O(a)$, $\log q=O(a)$,
and $B/a\to\infty$. This proves the strict inequality
\eqref{hotflatv5:super}. The construction of $\ell$ proves
the stated matching and smoothness.
\end{proof}

\begin{corollary}[Comparison on the exterior half-line]
\label{hotflatv5:comparison}
Let $(F,T)$ be a nonnegative classical physical solution, bounded on
each compact time slab, with $0\le F\le F_*$. Suppose the physical
reconstruction of $V$ is a supersolution of
$T_\tau=T_{XX}+Fe^{T^\rho}$ on
\[
 \lambda(s)b_h(s)\le X\le4R,
\]
with the needed inner boundary inequality at $X=\lambda(s)b_h(s)$.
Assume initial domination by that reconstruction on the initial
inner interval and by \eqref{hotflatv5:barrier} for $X\ge4R$.
Then $T\le\overline T$ on the entire moving exterior half-line.
In particular the actual raw chart perturbation satisfies
\[
 v(s,x)\le V(s,x)\le2\delta(s),
             \qquad b_h(s)\le x\le4R/\lambda(s).
\]
A sufficient explicit far-initial condition is
\begin{equation}\label{hotflatv5:initial}
 \sup_{X\ge4R}T(\tau(s_0),X)\le\sigma_-\Theta(s_0).
\end{equation}

\end{corollary}

\begin{proof}
Theorem~\ref{hotflatv5:theorem} supplies a strict supersolution
on $X\ge4R$ for every actual fuel coefficient bounded by $F_*$.
Its spatial jets match the inner candidate. The joined function
is therefore a supersolution on the whole moving exterior domain.
On each compact time slab the scalar reaction is locally Lipschitz
over the bounded ranges of the solution and the barrier. The usual
scalar comparison applies with the given initial and inner boundary
data. On the unbounded domain it can be proved by subtracting
$\varepsilon e^{C(\tau-\tau_0)}(1+X^2)$ from the solution--barrier difference,
choosing $C$ greater than the slab's Lipschitz constant plus two, using a finite
distant endpoint, and letting $\varepsilon\downarrow0$.

The chart conclusion follows from the exact equality of the barrier
and the unflattened reconstruction through $4R$.
Finally \eqref{hotflatv5:fraction} proves the sufficiency of
\eqref{hotflatv5:initial}.
\end{proof}

\section{Exterior temperature bounds}
\label{hottempv5:section}

Use the raw chart of Lemma~\ref{coldtrajv5:raw}, with fixed
$p=\rho/(\rho-1)<L$, the phase assumptions
\eqref{coldtrajv5:gauge}, and a fixed physical radius $R>0$.
The physical solution is nonnegative and classical, and is bounded
on every compact time interval before its maximal existence time.
Assume its fuel has the fixed physical cap $F_*$. Write
$\mathcal F=f+u$, $\Xi=R/\lambda$, and
\[
 \mathcal W_h=\mathcal W+2h,\qquad y_h=w_0-\mathcal W_h,
 \qquad E_0=E e^{Q_B(y_h)},\qquad
 G(v)=e^{v+Q_B(y_h+v)-Q_B(y_h)}.
\]
All comparisons below concern raw, uncut fields. Choose a sufficiently
wide fixed hot cut
\[
 b_h=1+(K_h\log P_b-c_0)/P_b.
\]
The polynomial envelopes and cuts are fixed before the initial
parameter is increased.

\begin{lemma}[The sign of the exterior reference forcing]
\label{hottempv5:forcing}
For any fixed $A_*>0$, enlarge $K_h$ first. The actual profile then
satisfies, on $x\ge b_h$,
\begin{gather}
 |y_h+2\log x|\le C_0,\qquad |\dot w_0|\le C_0,
                                      \label{hottempv5:hotshape}\\
 0\le r=LEf\le P_b^{-A_*}x^{-7/4},\qquad
 |F_{a,v}|\le \frac{C_0}{ax^2}+P_b^{-A_*}x^{-7/4}.
                                      \label{hottempv5:tailshape}
\end{gather}
Let
\[
 g=-r-e\dot w_0+\epsilon y_h+cF_{a,v}.
\]
There is a fixed $C_1$ such that
\begin{align}
 g&\le\epsilon(C_1-2\log x)+|c|
                   \left(\frac{C_1}{ax^2}+P_b^{-A_*}x^{-7/4}\right),
                                      \label{hottempv5:gupper}\\
 g&\ge-P_b^{-A_*}x^{-7/4}-\epsilon(C_1+2\log x)
              -|c|\left(\frac{C_1}{ax^2}+P_b^{-A_*}x^{-7/4}\right).
                                      \label{hottempv5:glower}
\end{align}
In particular the non-phase part of the upper forcing is at most
$-\epsilon$ once $x\ge R_*=\exp((C_1+1)/2)$.
\end{lemma}
\begin{proof}
Lemma~\ref{hotfuelv5:profile} gives \eqref{hottempv5:hotshape} and
\eqref{hottempv5:tailshape} since $\alpha\le1/4$. Use $0\le e\le\epsilon$
and retain the sign of $\epsilon y_h$ in both bounds. For the upper
bound we use $-r\le0$.
\end{proof}

Let $\delta=M(a)\Delta$ for a fixed positive polynomial $M$
to be selected large enough to dominate the stipulated strip and
phase envelopes. The actual parameter bounds give
\begin{equation}\label{hottempv5:slow}
 \begin{gathered}
 |\delta_s|\le C e\delta,\qquad
 |(b_h)_s/b_h|\le N(a)e/P_b,\qquad
 a_{\rm eff}/a\longrightarrow1,\\
 \delta\longrightarrow0,\qquad
 \frac{\epsilon}{a\delta}\longrightarrow0,\qquad
 \frac{|\delta_s|+\epsilon\delta}{\epsilon}\longrightarrow0.
 \end{gathered}
\end{equation}
For example the last line uses
$\epsilon=e+(1+2b)\mu$, $\mu\le N(a)P_b^{-L}$ and
$e\le N(a)\beta^{-p}$, with fixed $L>p>1$.
These limits are uniform over the allowed phase and speed bounds.

Put $\theta=(b_h/x)^{1/2}$, $\psi=\theta^{-1}$ and define
\[
 V_+=\delta(2-\theta),\qquad V_-=-C_-\delta\psi,
 \qquad
 \mathscr L=\partial_s-\partial_x^2
                           +a_{\rm eff}x\partial_x-\epsilon.
\]

\begin{theorem}[Hot value comparisons]
\label{hottempv5:theorem}
Fix the boundary polynomial $N_{\rm bd}$ and the phase bounds.
Take $C_-\ge1$ fixed and choose $M=N_\delta$ to dominate
$N_{\rm bd}$ and the polynomial bound for $|c|/\Delta$.
With this choice of $\delta$, assume the exterior fuel comparison of
Theorem~\ref{hotfuelv5:theorem} has been initialized, so that,
for a fixed $J\ge0$ and $C_F'>0$,
\begin{equation}\label{hottempv5:fuelinput}
 0\le\mathcal F\le C_F'a\delta^2P_b^{-J}E_0^{-1}\theta
                  \quad(b_h\le x\le8\Xi).
\end{equation}
Assume the chart is valid through the fixed physical radius $8R$,
and $|v(s,b_h)|\le N_{\rm bd}(a)\Delta$.
Let $\overline T$ be the smooth flattened physical function from
Theorem~\ref{hotflatv5:theorem}, constructed from
$\Theta+(y_h+V_+)/q$, equal to that function through $X=4R$.
Suppose the initial inequalities are
\begin{equation}\label{hottempv5:initial}
 T(\tau_0,X)\le\overline T(\tau_0,X)
                    \quad(X\ge\lambda_0 b_h(s_0)),\qquad
 v(s_0,x)\ge V_-(s_0,x)\quad(b_h(s_0)\le x\le4\Xi_0).
\end{equation}
Then, for all sufficiently large initial parameters,
\begin{equation}\label{hottempv5:bounds}
 -C_-\delta(x/b_h)^{1/2}\le v(s,x)
     \le\delta\{2-(b_h/x)^{1/2}\}\le2\delta,
                       \qquad b_h\le x\le4\Xi.
\end{equation}
Moreover $T\le\overline T$ on $X\ge\lambda b_h$.
\end{theorem}
\begin{proof}
The raw temperature equation is exactly
\begin{equation}\label{hottempv5:raw}
 \mathscr L v=LE_0G(v)\mathcal F+g.
\end{equation}
The reference scalar-range theorem gives $y_h\ge-B$ through
every fixed physical enlargement used here. Thus
$H=1+y_h/(\rho B)\ge1-1/\rho$. By
\eqref{hottempv5:hotshape}, also $H\le1+o(1)$ on this hot region.
For $0\le V_+\le2\delta$ the exact identity
\[
 \partial_z\log G(z)=(H+z/(\rho B))^{\rho-1}
\]
therefore shows $G(V_+)\le C_\rho$ uniformly. The physical
function represented by $V_+$ is positive. Using
\eqref{hottempv5:fuelinput}, its reaction contribution is at most
\begin{equation}\label{hottempv5:reactionupper}
 LE_0G(V_+)\mathcal F\le C a\delta^2P_b^{-J}\theta.
\end{equation}

\emph{The upper chart comparison.} Exact differentiation gives
\begin{align}
 \mathscr L V_+
   &=\tfrac12\delta\left(a_{\rm eff}-(b_h)_s/b_h\right)\theta
       +\tfrac34\delta\theta/x^2
       +(\delta_s-\epsilon\delta)(2-\theta),
                                      \label{hottempv5:plusres}\\
 \mathscr L V_-
   &=-C_-\delta\psi\left\{
       \tfrac12\left(a_{\rm eff}-(b_h)_s/b_h\right)
       +\tfrac1{4x^2}+\delta_s/\delta-\epsilon\right\}.
                                      \label{hottempv5:minusres}
\end{align}
In particular
\[
 \mathscr L V_+\ge\tfrac13a\delta\theta-C\epsilon\delta.
\]
By the choice of $M$ we have $|c|\le\delta$. Since $x\ge b_h\ge1$,
\[
 |c|\left(\frac{C_1}{ax^2}+P_b^{-A_*}x^{-7/4}\right)
                         =o(a\delta\theta)
\]
uniformly on the whole exterior. Choose $A_*$ large once, and
then increase the initial threshold. Also
$a\delta^2P_b^{-J}\theta=o(a\delta\theta)$.

On the fixed interval $[b_h,R_*]$, the remaining upper forcing
is at most $C\epsilon=o(a\delta\theta)$, and
$\epsilon\delta=o(a\delta\theta)$. On $[R_*,8\Xi]$,
\eqref{hottempv5:gupper} instead has the favorable term
$-\epsilon$, which dominates $C\epsilon\delta$ for large
profiles. These two regions prove
\begin{equation}\label{hottempv5:strictupper}
 \mathscr L V_+-g-LE_0G(V_+)\mathcal F>0
                           \quad(b_h\le x\le8\Xi).
\end{equation}

For the unflattened physical function $T_+=\Theta+(y_h+V_+)/q$,
the exact change of variables gives
\[
 q\lambda^2\{(T_+)_\tau-(T_+)_{XX}
                         -F e^{T_+^\rho}\}
       =\mathscr L V_+-g-LE_0G(V_+)\mathcal F.
\]
By \eqref{hottempv5:strictupper}, $T_+$ is a supersolution through $4R$.
At the inner boundary $V_+=\delta\ge |v|$, and the first inequality
in \eqref{hottempv5:initial} gives initial domination.
Corollary~\ref{hotflatv5:comparison} yields $T\le\overline T$ and
the upper bound in \eqref{hottempv5:bounds}.

\emph{The lower comparison.} Equation
\eqref{hottempv5:minusres} and \eqref{hottempv5:slow} give
\[
 \mathscr L V_-\le-\tfrac13 C_-a\delta\psi.
\]
The function $(1+\log x)x^{-1/2}$ is bounded on $[1,\infty)$.
Consequently \eqref{hottempv5:glower}, the phase bound and
$\epsilon/(a\delta)\to0$ show
$g\ge-o(a\delta\psi)$, after taking $A_*>p+1$ to control
the reference reaction tail. Thus
$\mathscr L V_-\le g\le\mathscr L v$, since the actual
reaction in \eqref{hottempv5:raw} is nonnegative.
At $b_h$, $v\ge-\delta\ge V_-$ for $C_-\ge1$.
At $x=4\Xi$, physical positivity gives
\[
 v\ge-\rho B-y_h\ge-C_\rho B.
\]
Here $y_h=-B+O(\log P_b)$ at that fixed physical radius.
In contrast,
\[
 \delta(4\Xi/b_h)^{1/2}
     =\exp\{B/4+O(\log\beta)\}\gg B,
\]
because $\lambda^2=e^{\mathcal W_h-B}$.
Hence the outer lower inequality is automatic for large profiles.
The second initial inequality in \eqref{hottempv5:initial} and
comparison on this moving finite interval prove the lower bound.
\end{proof}

\begin{corollary}[A coarse bound in the wider Gaussian space]
\label{hottempv5:reserve}
In addition to Theorem~\ref{hottempv5:theorem}, suppose the cold
depth conclusion of Theorem~\ref{coldtrajv5:depth} holds and the
intervening logarithmic strip has $|v|\le N(a)\Delta$.
Then the actual physical temperature satisfies
\begin{equation}\label{hottempv5:physicalcap}
 0\le T(\tau,X)\le C\Theta(s),\qquad X\in\mathbb R,
\end{equation}
for an even solution (or on the half-line in the present formulation).
Let $U=(u,v)$ be the corresponding raw perturbation on any fixed
physical cutoff $0\le x\le C_{\rm cut}\Xi$, where the chart is
valid. For a cutoff $0\le\chi_s\le1$ supported in that region,
there is a fixed polynomial $N$ such that
\begin{equation}\label{hottempv5:rawreserve}
 |\chi_s U(s,x)|\le N(a)P_b^p(1+x),\qquad
 \|\chi_s U\|_{L^2(e^{-ax^2/4})^2}\le N(a)P_b^p.
\end{equation}
Therefore, for every fixed $H>2p$, its reserve term in
\eqref{reactbridgev5:Z} is at most $N(a)\Delta$.

\end{corollary}
\begin{proof}
On the cold interval, the actual reference bounds give
$|y_h|\le N(a)P_b$ and $|v|\le N(a)\Delta(1+d)$ with
$d\le N(a)P_b$. Since $P_b/B$ times every fixed polynomial
tends to zero, $T/\Theta=1+(y_h+v)/(\rho B)$ is bounded there.
On the intervening strip the same assertion follows from
$|y_h|\le N(a)$ and its stipulated temperature values.
On the hot region through $4R$, use \eqref{hottempv5:bounds}
and $y_h\le C_0$. Beyond that radius, the flattened physical
supersolution is at most $C\Theta$. This proves
\eqref{hottempv5:physicalcap}; the lower inequality is physical
nonnegativity.

The raw identities now imply
\[
 |u|\le C\beta+f,\qquad |v|\le C\rho B+|y_h|.
\]
On the cold and reaction regions $f\le N(a)P_b$ and
$|y_h|\le N(a)P_b$. On the hot half-line the actual reference
envelopes give $f\le N(a)P_b(1+x)^{1/4}$ and
$|y_h|\le C(1+\log(1+x))$. Finally
$B=(\beta/(\rho K))^p\le N(a)P_b^p$. These facts prove the
pointwise estimate in \eqref{hottempv5:rawreserve}. Integration
against the wider Gaussian proves its norm estimate uniformly
for $a\ge1$. Since $\Delta\asymp_{\rm pol}P_b^{1-p}$,
$P_b^{-H}N(a)P_b^p\le N(a)\Delta$ for $H>2p$.
Equivalence of $P_b$ with the maximum-defined scale allows use
of \eqref{reactbridgev5:Z} without differentiating that scale.
\end{proof}

\begin{proposition}[Nonnegative compact initial data for the comparisons]
\label{hottempv5:initialdata}
At a fixed sufficiently large initial parameter, choose an even smooth
physical cutoff $0\le\chi\le1$ with $\chi=1$ on $|X|\le R$ and
$\chi=0$ on $|X|\ge2R$. Define
\begin{equation}\label{hottempv5:basedata}
 \begin{split}
 F_0(X)&=\frac{L}{q_0}\chi(X)f_0(|X|/\lambda_0),\\
 T_0(X)&=\chi(X)\left\{
       \Theta_0+\frac{y_{h,0}(|X|/\lambda_0)}{q_0}\right\}.
 \end{split}
\end{equation}
These are smooth bounded nonnegative initial functions, with
$\|F_0\|_\infty\le C$ independently of the large initial parameter
and $\|T_0\|_\infty\le C\Theta_0$.
They satisfy all initial value comparisons used in the absorbing
strip, exterior fuel, and hot temperature arguments, after their
fixed cuts and envelope polynomials have been chosen as above.
Their cold and reaction-strip raw perturbations and first spatial
derivatives vanish initially.

Theorem~\ref{rc9:admissible} verifies the initial comparisons for perturbations of these base data used in the selection argument.
\end{proposition}
\begin{proof}
The reference is even and smooth at zero by its Neumann equations.
The compact cutoff therefore gives smooth bounded functions.
On the cold region $|y_{h,0}|\le N(a_0)P_{b,0}=o(B_0)$.
On the reaction strip its value has a polynomial bound in $a_0$.
On the remaining part of the support the reference scalar-range
theorem gives $y_{h,0}\ge-B_0$. Consequently the temperature
inside braces is positive throughout $|X|\le2R$, and is at most
$C\Theta_0$. Thus $T_0$ is nonnegative and has the stated cap.

The cold fuel is at most $C\beta_0$, and the fuel in the matching
region is smaller. Beyond $x=2$, the actual hot bound is
\[
 f_0(x)\le C e^{-cP_{b,0}}(x/2)^{\mu_0/a_0}.
\]
On $x\le2R/\lambda_0$ one has $\log(1+x)\le C B_0$ and
\[
 (\mu_0/a_0)B_0\le N(a_0)\beta_0^{p-L}\longrightarrow0.
\]
Thus $f_0\le C\beta_0$ over the support, and
$\beta_0/q_0=K_0$ is bounded. This proves the uniform physical
fuel cap.

Every fixed logarithmic strip and the entire cold region lie in
$|X|<R$ at this initial parameter. There $\chi=1$, hence $u_0=v_0=0$
and their spatial derivatives vanish. Everywhere on the supported
exterior, $\mathcal F_0=\chi f_0\le f_0$, which verifies the
initial hypothesis of Theorem~\ref{hotstripv5:comparison}.
Corollary~\ref{hotfuelv5:initial} gives the initial exterior fuel
domination, after its hot cut has been made sufficiently wide.

On the support, $q_0T_{\rm ref}=\rho B_0+y_{h,0}>0$ and
\[
 v_0=(\chi-1)(\rho B_0+y_{h,0})\le0.
\]
The flattened physical upper barrier agrees with
$T_{\rm ref}+V_+/q_0$ through $4R$, so it dominates $T_0$ there.
Beyond $2R$ the initial temperature is zero and the upper barrier
is positive. This proves its global initial inequality.

For the lower chart inequality, $v_0=0$ on $x\le R/\lambda_0$.
On $R/\lambda_0\le x\le4R/\lambda_0$, including the part where
$\chi=0$, the reference shape gives $|v_0|\le C_\rho B_0$.
But
\[
 \delta_0\left(\frac{R}{\lambda_0b_h(s_0)}\right)^{1/2}
             =\exp\{B_0/4+O(\log\beta_0)\}\gg B_0.
\]
Hence $v_0\ge-C_-\delta_0(x/b_h(s_0))^{1/2}$ on this whole
exterior for any fixed $C_-\ge1$ at sufficiently large parameters.
All claimed initial value conditions follow.
\end{proof}

\section{Temperature gradients in the hot region}
\label{hottempgradv5:section}

Under the assumptions of Theorem~\ref{hottempv5:theorem}, write
\[
 P=P_b,\qquad \Xi=R/\lambda,\qquad D=-x\partial_x,\qquad
 X_s=L^2(e^{-a(s)x^2/2}\,dx),
\]
and retain the raw chart through physical radius $8R$. In particular,
the physical temperature is nonnegative. The polynomial envelopes,
cuts, and initial Lipschitz bounds below are fixed before the initial
parameter is increased. As usual $N(a)$ denotes a fixed polynomial,
which may increase between estimates.

\begin{lemma}[A local gradient estimate for linear drift]
\label{hottempgradv5:localheat}
Suppose $z$ is a classical scalar solution of
\[
 z_t-z_{yy}+A(t)y z_y=H
\]
on an enlarged backward cylinder centered at $(s,x)$, of spatial
radius $2r$ and time length $4r^2$, truncated at an initial time
$s_0$ if necessary. Suppose throughout it that
\[
 r|A(t)y|\le c_*,\qquad r^2|A(t)|\le c_*,
\]
where $c_*>0$ is a sufficiently small fixed constant. If the
cylinder is interior in time, then
\begin{equation}\label{hottempgradv5:localestimate}
 |z_x(s,x)|\le C\left(r^{-1}\sup|z|+r\sup|H|\right).
\end{equation}
If the cylinder meets $s_0$, the right hand side may additionally
include the supremum of $|z_x(s_0,\cdot)|$ on its initial spatial
section. Constants do not involve a time derivative of $A$ or a
spatial derivative of $H$.

In unit coordinates, let $U_t=dU_{yy}-(b_0(t)+b_1(t)y)U_y+F$
on $[t_0,t_1]\times[-2,2]$, where $d$ lies in a fixed compact
subinterval of $(0,\infty)$, $|b_0|+|b_1|\le c_*$ and
$0<T=t_1-t_0\le1$. Then
\begin{equation}\label{hottempgradv5:affineunit}
 |U_y(t_1,0)|\le C\bigl(\sup|U|+\sup|F|
          +\mathbf1_{\{T<1\}}\sup_{|y|\le2}|U_y(t_0,y)|\bigr).
\end{equation}
\end{lemma}
\begin{proof}
For the unit estimate take $\phi(t,y)=m(t)y+h(t)$ with
$\phi_t=b_0+b_1\phi$ and $\phi(t_1,y)=y$. Since $T\le1$,
$m=1+O(c_*)$ and $|h|\le Cc_*$. Thus $\phi(t,[-3/2,3/2])
\subset[-2,2]$ for small $c_*$. Setting $W(t,y)=U(t,\phi(t,y))$
and $d\vartheta=d\,m^{-2}dt$ gives
$W_\vartheta=W_{yy}+\widetilde F$, with
$|\widetilde F|\le C\sup|F|$ and elapsed heat time comparable to $T$.

Localize $W$ by a smooth cutoff $\chi$ supported in $(-3/2,3/2)$
and equal to one on $[-1,1]$. The heat equation for $\chi W$ has
source $\chi\widetilde F+\chi''W-2\partial_y(\chi'W)$.
In the differentiated heat formula the first derivative of the
Gaussian has $L^1$ norm $C\tau^{-1/2}$ at elapsed time $\tau$.
For the divergence term the off-diagonal $L^1$ norm of the second
derivative is at most $C\tau^{-1}e^{-c/\tau}$, since $\chi'$ is
supported away from zero. Both bounds are time integrable.
For $T=1$ the initial heat term contributes $C\sup|U|$.
For $T<1$ transfer its derivative to the cutoff initial datum,
whose Lipschitz norm is at most $C(\sup|U|+\sup|U_y(t_0)|)$.
At $t_1$, $\phi$ is the identity. This proves \eqref{hottempgradv5:affineunit}.

For \eqref{hottempgradv5:localestimate} restrict the given cylinder
to its last $r^2$ time units, truncating at $s_0$ when necessary.
With $y=x+r\eta$ and $t=s+r^2\tau$, the unit coefficients are
$d=1$, $b_0=rA(t)x$, $b_1=r^2A(t)$ and $F=r^2H$.
Their drift sum is at most $2c_*$, so take the original smallness
constant accordingly. Divide \eqref{hottempgradv5:affineunit}
by $r$; the initial gradient is needed only if $s-s_0<r^2$.
At $s=s_0$ the initial bound applies directly.

\end{proof}

\begin{lemma}[An undifferentiated forcing bound after hot comparison]
\label{hottempgradv5:forcing}
Under Theorem~\ref{hottempv5:theorem}, the exact raw equation has
the form
\begin{equation}\label{hottempgradv5:equation}
 v_s-v_{xx}+a_{\rm eff}xv_x=H,\qquad
 H=\epsilon v+LE_0G(v)\mathcal F+g,
\end{equation}
where
$g=-r-e\dot w_0+\epsilon y_h+cF_{a,v}$.
After choosing the fixed hot cut sufficiently wide,
\begin{equation}\label{hottempgradv5:Hbound}
 |H(s,x)|\le N(a)a\delta(1+x)^{1/2}
                  \qquad(b_h\le x\le4\Xi).
\end{equation}
\end{lemma}
\begin{proof}
The reference scalar range and the physical nonnegativity give
\[
 H_{\rm ref}=1+\frac{y_h}{\rho B}\ge1-\rho^{-1},\qquad
 H_{\rm ref}+\frac{v}{\rho B}\ge0.
\]
Along this physical branch the exact reaction factor obeys
\[
 \partial_v\log G(v)=
       \left(H_{\rm ref}+\frac{v}{\rho B}\right)^{\rho-1}\ge0.
\]
The actual upper bound $v\le2\delta$ has already been proved in
Theorem~\ref{hottempv5:theorem}. Hence $G(v)\le G(2\delta)\le C$.
The initialized fuel inequality \eqref{hottempv5:fuelinput} yields
\[
 0\le LE_0G(v)\mathcal F
       \le Ca\delta^2P^{-J}(b_h/x)^{1/2}.
\]
For every fixed desired $A_*>0$, Lemma~\ref{hottempv5:forcing}
gives, after the corresponding cut is fixed,
\[
 |g|\le P^{-A_*}x^{-7/4}+C\epsilon(1+\log x)
       +|c|\left(\frac C{ax^2}+P^{-A_*}x^{-7/4}\right).
\]
Now $(1+\log x)/(1+x)^{1/2}$ is bounded for $x\ge1$,
$\epsilon/(a\delta)\to0$, $|c|\le N(a)\delta$, and
$\delta\to0$. Since $\delta$ is a fixed polynomial times
$\beta^{1-p}$, increasing $A_*$ once makes
$P^{-A_*}/(a\delta)\to0$. Finally
$|v|\le C\delta(1+x)^{1/2}$ controls $\epsilon v$.
These estimates prove \eqref{hottempgradv5:Hbound} using no
derivative of any nonlinear forcing.
\end{proof}

\begin{theorem}[Hot dilation gradients with explicit initial data]
\label{hottempgradv5:theorem}
Assume all hypotheses and conclusions of
Theorem~\ref{hottempv5:theorem}. Fix $K_g>K_h$ and put
\[
 b_g(s)=1+\frac{K_g\log P(s)-c_0}{P(s)}.
\]
In addition assume the initial Lipschitz bounds
\begin{align}
 |v_x(s_0,x)|&\le N_{\rm in}(a_0)P_0\delta_0,
 &&b_h(s_0)\le x\le b_h(s_0)+3/a_0,
                                      \label{hottempgradv5:initialnear}\\
 |v_x(s_0,x)|&\le N_{\rm in}(a_0)\delta_0(1+x)^{3/2},
 &&b_h(s_0)+1/a_0\le x\le4\Xi_0.
                                      \label{hottempgradv5:initialfar}
\end{align}
Then, for sufficiently large initial parameter, uniformly down
to $s=s_0$,
\begin{align}
 |Dv(s,x)|&\le N(a)P\delta,
 &&b_g\le x\le b_h+2/a,
                                      \label{hottempgradv5:near}\\
 |Dv(s,x)|&\le N(a)\delta(1+x)^{5/2},
 &&b_h+2/a\le x\le2\Xi.
                                      \label{hottempgradv5:far}
\end{align}
For every fixed $q\ge0$ these imply
\begin{equation}\label{hottempgradv5:gaussian}
 \big\|\mathbf1_{[b_g,2\Xi]}(1+x)^qDv\big\|_{X_s}
                       \le N_q(a)\sqrt P\,\delta.
\end{equation}

\end{theorem}
\begin{proof}
At a target point freeze the local radius as follows, with a fixed
sufficiently large polynomial $N_1$ and a sufficiently small $c_*>0$:
\[
 r=\frac{c_*}{N_1(a)P}\quad
       (b_g\le x\le b_h+2/a),\qquad
 r=\frac{c_*}{N_1(a)ax}\quad(x\ge b_h+2/a).
\]
Use a backward cylinder of spatial radius $2r$ and time length
$4r^2$, truncated at $s_0$. The slow chart bounds give
\[
 |a_s|\le Ce,\qquad |(\log P)_s|\le Ce,\qquad
 |\delta_s|\le Ce\delta,\qquad
 |(b_h)_s|\le N(a)e/P,
\]
with $e=o(1)$ and $a_{\rm eff}/a\to1$.
Consequently $a,P,\delta$ are comparable to their target values
throughout this cylinder, and
$r|a_{\rm eff}(t)y|$, $r^2|a_{\rm eff}(t)|$ satisfy the
smallness requirements of Lemma~\ref{hottempgradv5:localheat}.

We check the moving boundaries rather than using values outside
their established region. In the near collar,
\[
 b_g-b_h=(K_g-K_h)\log P/P\gg r.
\]
The motion of $b_h$ over $4r^2$ is negligible relative to this
gap. In the far region $x-b_h\ge2/a$, whereas
$2r\le2c_*/(N_1ax)$ and the same cut motion is negligible.
Thus the whole cylinder is above the earlier inner cut.
At the outer end, $\Xi_s=a_{\rm eff}\Xi$ gives
\[
 \Xi(t)=\Xi(s)\exp\left(-\int_t^s a_{\rm eff}(\sigma)
                                      \,d\sigma\right).
\]
Here $\int_t^s|a_{\rm eff}|\le Ca r^2=o(1)$, so
$4\Xi(t)\ge3\Xi(s)$ for large parameters. Since the target
satisfies $x\le2\Xi(s)$, its enlarged cylinder lies below
$4\Xi(t)$. The weights $(1+y)^{1/2}$ and $(1+x)^{1/2}$
are comparable on the cylinder.

Apply Lemma~\ref{hottempgradv5:localheat}, using the already
proved value bound and \eqref{hottempgradv5:Hbound}. In the
near collar $x$ is uniformly bounded, and the resulting bound is
$|v_x|\le N(a)P\delta$. In the far region it is
\[
 |v_x|\le N(a)ax\delta(1+x)^{1/2}
                   +N(a)\delta(1+x)^{1/2}/x
          \le N(a)\delta(1+x)^{3/2}.
\]
Multiplication by $x$ proves \eqref{hottempgradv5:near} and
\eqref{hottempgradv5:far} for interior cylinders.

For cylinders meeting $s_0$, the same containment checks hold.
A near target's initial section lies below $b_h(s_0)+3/a_0$,
and a far target's initial section lies above
$b_h(s_0)+1/a_0$. This follows from $2r\ll1/a$, the negligible
cut motion, and parameter comparability; the overlap in
\eqref{hottempgradv5:initialnear}--\eqref{hottempgradv5:initialfar}
absorbs the collar threshold. The initial term in the local
gradient lemma is therefore bounded by the same respective
quantities. This proves the assertions down to $s_0$.

For the Gaussian estimate use
$P\asymp\sqrt a\,e^{a/2}$ up to fixed polynomial factors.
Since $b_g=1+O(\log P/P)$, the collar has Gaussian measure
at most $N(a)/P$. Its contribution to
\eqref{hottempgradv5:gaussian} is at most
$N_q(a)\sqrt P\,\delta$.
For every fixed $q$, a Gaussian tail integral gives
\[
 \left\|\mathbf1_{[b_h+2/a,\infty)}
                   (1+x)^{q+5/2}\right\|_{X_s}
                          \le N_q(a)/\sqrt P.
\]
The far contribution is thus only $N_q(a)\delta/\sqrt P$.
This proves \eqref{hottempgradv5:gaussian}.
\end{proof}

\begin{proposition}[Initial gradients of the compact reference datum]
\label{hottempgradv5:initialdata}
The concrete base initial datum of
Proposition~\ref{hottempv5:initialdata} satisfies
\eqref{hottempgradv5:initialnear} and
\eqref{hottempgradv5:initialfar} for sufficiently large initial
parameter.
\end{proposition}
\begin{proof}
Its initial raw temperature perturbation vanishes through
$x=\Xi_0$. On $\Xi_0\le x\le2\Xi_0$ it is
\[
 v_0=(\chi-1)(\rho B_0+y_{h,0}),\qquad
 Dv_0=(D\chi)(\rho B_0+y_{h,0})+(\chi-1)Dy_{h,0}.
\]
The fixed physical cutoff has $|D\chi|\le C$.
The actual reference shape and flux estimates on this sampled
physical annulus give $|y_{h,0}|\le CB_0$ and
$|Dy_{h,0}|\le C$. Hence $|Dv_0|\le CB_0$ there.
Beyond the annulus, through $4\Xi_0$, one has
$Dv_0=-Dy_{h,0}$ and the same fixed bound applies.
The exact relation $\lambda_0^2=e^{\mathcal W_{h,0}-B_0}$ gives
\[
 \delta_0\Xi_0^{5/2}
       =\exp\{5B_0/4+O(\log\beta_0)\}\gg B_0.
\]
After division by $x$, the far Lipschitz inequality follows.
The near initial derivative is zero. The two overlapping regions
of the theorem are therefore both covered.
\end{proof}

\section{Fuel gradients in the hot region}
\label{hotfuelgradv5:section}

Throughout this section $P=P_b$ denotes the differentiable
matched scale and $D=-x\partial_x$.

Use the raw chart of Lemma~\ref{coldtrajv5:raw}, its phase
hypotheses, and the actual nonnegative physical solution. In particular
\begin{equation}\label{hotfuelgradv5:equation}
 \begin{gathered}
 \mathcal F=f+u\ge0,\qquad
 \mathcal F_s=\nu\mathcal F_{xx}-a_{\rm eff}x\mathcal F_x
                         +(\epsilon-\mathcal A)\mathcal F,\\
 \mathcal A=E\exp\{v+Q_B(y_h+v)\}=E_0G(v),\qquad
 E_0=E e^{Q_B(y_h)} .
 \end{gathered}
\end{equation}
Here $\rho\ge2$, $p=\rho/(\rho-1)$, $L=\nu^{-1}>p$,
$\delta=N_\delta(a)\Delta$, where $\Delta=M_0(a)\beta^{1-p}$, and
\[
 P\asymp\beta a,\quad a\asymp\log\beta,\quad
 |a_s|+|(\log P)_s|\le N(a)e=o(1),\quad
 a_{\rm eff}=a+o(a),\quad \epsilon=o(1).
\]
Choose two fixed logarithmic cuts and two fixed physical radii:
\begin{equation}\label{hotfuelgradv5:buffers}
 \begin{gathered}
 b_j(s)=1+\frac{K_j\log P(s)-c_0}{P(s)},\quad j=0,1,
                    \qquad K_1>K_0,\\
 0<R_g<R_e,\qquad X_e(s)=R_e/\lambda(s).
 \end{gathered}
\end{equation}
The cut $K_0$ will be chosen sufficiently wide for the fixed
suppression order below. The value domain starts at $b_0$;
the gradient output starts at the later cut $b_1$.

Assume the actual exterior fuel value estimate
\begin{equation}\label{hotfuelgradv5:value}
 0\le\mathcal F(s,x)\le\overline F(s,x)
   :=C_*a\delta^2P^{-J}E_0^{-1}(b_0/x)^{1/2},
             \qquad b_0(s)\le x\le X_e(s),
\end{equation}
as provided by Theorem~\ref{hotfuelv5:theorem} with its data
hypotheses. Here $J\ge0$ is a fixed order chosen before the cuts
and the initial threshold. Suppose also that
\begin{equation}\label{hotfuelgradv5:potential}
             0\le\mathcal A(s,x)\le CP(s)^2
                 \qquad(b_0(s)\le x\le X_e(s)).
\end{equation}
The actual upper comparison $v\le2\delta$ implies
\eqref{hotfuelgradv5:potential}: physical nonnegativity and the
reference scalar range give $G(v)\le G(2\delta)\le C$, whereas
$E_0\le CP^2$ by Lemma~\ref{hotfuelv5:profile}.
It suffices to have these value and coefficient bounds on a
slightly larger physical region than the intended gradient output;
the fixed radii in \eqref{hotfuelgradv5:buffers} make that ordering
explicit.

\begin{lemma}[Barrier comparability and valid backward cylinders]
\label{hotfuelgradv5:cylinders}
The actual barrier satisfies
\begin{equation}\label{hotfuelgradv5:logvariation}
 |\partial_x\log\overline F|\le C/x,\qquad
 |\partial_s\log\overline F|\le Ca
             \quad(b_0\le x\le X_e).
\end{equation}
For each point $(s,x)$ with $b_1(s)\le x\le R_g/\lambda(s)$
put
\begin{equation}\label{hotfuelgradv5:radius}
                r=\frac{c}{P(s)+a(s)x},
\end{equation}
with a sufficiently small fixed $c>0$. For large parameters,
the backward cylinder of spatial radius $2r$ and time length
$r^2$, truncated at the actual initial time if necessary, lies
in the value domain. On this cylinder
$\overline F(t,y)\asymp\overline F(s,x)$. In the rescaled equation
the drift satisfies the hypotheses of \eqref{hottempgradv5:affineunit}
and the potential is bounded uniformly.
\end{lemma}
\begin{proof}
The spatial bound in \eqref{hotfuelgradv5:logvariation} is
proved in Lemma~\ref{hotfuelv5:material}. For the time bound,
the exact material identity there and the bounded range of
$H=1+y_h/(\rho B)$ give
$|(\partial_s+a_{\rm eff}x\partial_x)\log E_0|\le Ca$.
All barrier-envelope and cut logarithmic velocities are bounded
by $N(a)e$. Thus the material derivative of
$\log\overline F$ is bounded by $Ca$. Subtract
$a_{\rm eff}x\partial_x\log\overline F$, also bounded by $Ca$,
to obtain the time bound. No asymptotic remainder is differentiated.

The inner gap is
$b_1-b_0=(K_1-K_0)\log P/P$, much larger than $r$ near the cut.
The cut velocity is $O(N(a)e/P)$, so its displacement during
$r^2$ is smaller than $r$. The scales $a,P$ vary by factors
$1+o(1)$ on that time interval. At the outer boundary,
\[
 \frac{\lambda(t)}{\lambda(s)}
   =\exp\left[\int_t^s a_{\rm eff}(\tau)\,d\tau\right]=1+o(1)
\]
because $ar^2\le Ca/P^2=o(1)$. The fixed gap $R_e-R_g$
therefore leaves room for the entire cylinder at its earliest
time as well. These observations prove domain containment.

Under $y=x+rY$ and $t=s+r^2T$, the drift is exactly affine
in $Y$. Its constant part is bounded by
$r|a_{\rm eff}|x\le Cc$ and its slope by
$r^2|a_{\rm eff}|\le Cc^2$. Its potential is bounded by
$r^2(|\epsilon|+\mathcal A)\le C$.
Take $c$ small enough for \eqref{hottempgradv5:affineunit}.
Finally \eqref{hotfuelgradv5:logvariation} bounds the spatial
logarithmic oscillation by $Cr/x$ and the temporal logarithmic
oscillation by $Car^2$, proving the comparison.
\end{proof}

\begin{theorem}[Hot fuel and compensated fuel gradients]
\label{hotfuelgradv5:theorem}
Assume \eqref{hotfuelgradv5:value}--\eqref{hotfuelgradv5:potential}
and, at the initial time $s_0$, the actual spatial bound
\begin{equation}\label{hotfuelgradv5:initialgradient}
 |\partial_x\mathcal F(s_0,y)|
   \le N_{\rm in}(a_0)(P_0+a_0y)\overline F(s_0,y)
             \quad(b_0(s_0)\le y\le X_e(s_0)),
\end{equation}
where $N_{\rm in}$ is a fixed polynomial.
The earlier hot cut $K_0$ can be chosen so that, on
$b_1(s)\le x\le R_g/\lambda(s)$ and for all $s\ge s_0$,
\begin{align}
 |D\mathcal F|+|Du|
     &\le N(a)x(P+ax)\overline F,\label{hotfuelgradv5:barriergradient}\\
 |Du|&\le N(a)\delta^2P^{-J-1}
                 \{x^{5/2}+(a/P)x^{7/2}\},
                                      \label{hotfuelgradv5:polynomial}\\
 \sqrt E e^{Q_B(y_h)}|Du|
     &\le N(a)\delta^2P^{-J}
                 \{x^{3/2}+(a/P)x^{5/2}\}.
                                      \label{hotfuelgradv5:compensated}
\end{align}
All constants are independent of the time-interval length.
Only the scalar-valid physical cutoff is used in the compensated
assertion.
\end{theorem}
\begin{proof}
At $s=s_0$ use \eqref{hotfuelgradv5:initialgradient} directly.
For $s>s_0$, on the cylinders of Lemma~\ref{hotfuelgradv5:cylinders}, use
\eqref{hottempgradv5:affineunit} with $d=\nu$ and forcing
$r^2(\epsilon-\mathcal A)\mathcal F$, bounded in absolute value by
$C\overline F(s,x)$. When the full cylinder lies
after $s_0$, its value supremum is at most
$C\overline F(s,x)$. When it touches $s_0$,
\eqref{hotfuelgradv5:initialgradient} and cylinder comparability
bound the rescaled initial derivative by
$N(a)\overline F(s,x)$. Rescaling the local gradient estimate
back gives
$|D\mathcal F|\le N(a)x(P+ax)\overline F$.

The proof of Corollary~\ref{hotfuelv5:initial} is parameterwise.
In particular, after choosing $K_0$ wide enough, it gives
\begin{equation}\label{hotfuelgradv5:referencesubtraction}
                       f(s,x)\le\overline F(s,x)
\end{equation}
at every parameter, by monotonicity of $f/\overline F$ and the choice
of reference suppression order greater than $J+2p+1$. The Riccati bound
gives $|Df|\le CPf$ on the full hot half-line.
Since $x\ge1$, this proves the assertion for $Du=D\mathcal F-Df$
in \eqref{hotfuelgradv5:barriergradient}.

Use $E_0\ge E\ge cP^2/x^2$ in the barrier to obtain
\eqref{hotfuelgradv5:polynomial}. For the compensated bound use
the exact identity
\[
 \frac{\sqrt E e^{Q_B(y_h)}}{E_0}=\frac1{\sqrt E}.
\]
Multiplying \eqref{hotfuelgradv5:barriergradient} by its
numerator and using $1/\sqrt E\le Cx/P$ gives
\eqref{hotfuelgradv5:compensated} after absorbing $a$ into $N(a)$.
\end{proof}

\begin{corollary}[Initial cutoff reference fuel]\label{hotfuelgradv5:initial}
Suppose the actual initial scaled fuel is
$\mathcal F(s_0,x)=\chi(\lambda_0x)f_{\beta_0}(x)$,
where $0\le\chi\le1$ is a fixed smooth physical cutoff with
bounded derivative. After the cut choice in
\eqref{hotfuelgradv5:referencesubtraction}, it satisfies
\eqref{hotfuelgradv5:initialgradient}.
\end{corollary}
\begin{proof}
The actual hot derivative bound gives
\[
 |\partial_x\mathcal F(s_0,x)|
 \le C(P_0/x+\lambda_0)f_{\beta_0}(x)
 \le C(P_0+a_0x)\overline F(s_0,x).
\]
We used $x\ge1$, $\lambda_0\le1$ for large profiles, and
\eqref{hotfuelgradv5:referencesubtraction}.

\end{proof}

\begin{corollary}[Fuel bound for the cutoff field]\label{hotfuelgradv5:prepared}
Under Theorem~\ref{hotfuelgradv5:theorem}, take a fixed smooth physical
cutoff $\chi$ supported in $|X|<R_g$, and set
$g_u=D(\chi(\lambda x)u)/(P\Delta)$. For $x\ge b_1$,
\[
 |g_u(x)|\le N(a)\Delta P^{-J-2}(1+x)^{7/2},\qquad
 \sqrt P\,\|\mathbf1_{[b_1,\infty)} g_u\|_{X_s}
 \le N(a)\Delta P^{-J-2}.
\]
In particular, for $J\ge H$ and $J_{\rm sp}\ge4$ this gives the
fuel tail of order $H$ at any prepared cut beyond $b_1$.
\end{corollary}
\begin{proof}
By \eqref{hotfuelgradv5:value} and \eqref{hotfuelgradv5:referencesubtraction},
$|u|\le2\overline F$ on the hot part of the support. Since
$|D(\chi(\lambda x))|\le C$ and $E_0\ge cP^2/x^2$, the cutoff term
obeys the bound in \eqref{hotfuelgradv5:polynomial} as well. Divide
by $P\Delta$ and use $\delta=N_\delta(a)\Delta$ for the pointwise estimate.
The norm bound follows by integrating its square with
\[
 \int_1^\infty (1+x)^7e^{-ax^2/2}\,dx\le C e^{-a/2}\le N(a)/P .
\]
The same integration with $m_\nu=e^{-aLx^2/2}$ uses
$e^{-aL/2}\le N(a)\mu$ in place of $e^{-a/2}$.
\end{proof}

\section{Dilation of the physical perturbation after localization}
\label{rawprepv5:section}

We apply the regional estimates to the localized perturbation $U=(u,v)$.
Write $P=P_b$, $\Xi=R/\lambda$, and $\Delta=M_0(a)\beta^{1-p}$.
All envelopes denoted by $N(a)$ are fixed polynomials.

\begin{theorem}[The actual cutoff raw dilation is prepared]
\label{rawprepv5:theorem}
Fix $H\ge6$ and $J_{\rm sp}\ge4$. Suppose an even nonnegative
classical physical solution satisfies the chart and phase hypotheses
of Section~\ref{coldtrajv5:section}. Assume the initialized cold
depth and hot value comparisons, and the initial derivative
hypotheses in the cold, strip, and hot gradient results. The wider
reaction strip is assumed to satisfy $|U|\le N(a)\Delta$ and to
contain, with a fixed logarithmic margin, both the cold cut and the
later hot gradient cut. The hot value region extends through
physical radius $4R$; the chart and comparison data
are available on its larger regions as stipulated in the hot results.

Choose the hot fuel suppression order sufficiently large depending
on $H$, and then choose all logarithmic cuts. Let $\chi$ be a fixed
even smooth physical cutoff, equal to one on $|X|\le R$, supported
in $|X|<2R$, and taking values in $[0,1]$. Set
\[
 U^\chi(s,x)=\chi(\lambda(s)x)U(s,x),\qquad
 g_s=\frac{D U^\chi(s)}{P_s\Delta_s}.
\]
For some fixed sufficiently wide hot cut $K$, the prepared norm
of Section~\ref{mixedsourcev4:section} satisfies
\begin{equation}\label{rawprepv5:prepared}
 \|g_s\|_{\mathcal G_s^{H,J_{\rm sp},K}}\le N(a_s).
\end{equation}
More explicitly,
\begin{align}
 \|D U^\chi\|_{X^2}&\le N(a)\sqrt P\Delta,
 &\sup_{[0,3]}|D U^\chi|&\le N(a)P\Delta,
                                             \label{rawprepv5:ordinary}\\
 \int_0^\infty m_\nu|D U_u^\chi|\,dx
      &\le N(a)\mu P\Delta,
 &\|D U_u^\chi\|_{L^2(m_\nu)}
      &\le N(a)\sqrt\mu P\Delta.             \label{rawprepv5:natural}
\end{align}
The same physical function has the global polynomial envelope
\begin{equation}\label{rawprepv5:envelope}
 |g_s(x)|\le N(a_s)(1+x)^4\qquad(x\ge0).
\end{equation}
Its common Gaussian norm remains $N_q(a_s)/\sqrt{P_s}$ after
multiplication by any fixed power $(1+x)^q$.
All conclusions hold uniformly down to the actual initial time.
\end{theorem}

\begin{proof}
The assumptions permit one common ordered choice of cuts. Fix the
suppression order first; the absorbing-strip and profile bounds allow
arbitrary fixed larger logarithmic widths. Choose the inner strip to
contain the cold cut and the hot gradient cut, and the stipulated
outer strip wider still. The strip gradient lemma then covers any
gap between the cold and hot gradient regions.

On the cold interval Corollary~\ref{coldgradv5:physical} gives
the common norm and both natural fuel estimates in
\eqref{rawprepv5:ordinary}--\eqref{rawprepv5:natural}.
It also gives the compact pointwise bound $N(a)P\Delta$:
$m_1^{-1}\le N(a)P$ there, and
$\mu m_\nu^{-1}\le N(a)$ by the cold endpoint weight.
The cutoff is identically one throughout this interval.

On the intervening strip Lemma~\ref{coldgradv5:strip} gives
$|DU|\le N(a)P\Delta$. Its length is $N(a)/P$, while
$m_1\le N(a)/P$ and $m_\nu\le N(a)P^{-L}$.
Consequently its common norm is at most $N(a)\Delta$.
Its natural fuel integral is at most $N(a)\mu\Delta$, and
its natural fuel norm is at most
$N(a)\sqrt\mu\sqrt P\Delta$; both are bounded by the
right sides in \eqref{rawprepv5:natural}. Here and below
$\mu\asymp_{\rm pol}P^{-L}$ means comparison up to fixed
polynomials in $a$, not up to a hidden power of $P$.

Theorem~\ref{hottempgradv5:theorem} gives common norm
$N(a)\sqrt P\delta$, compact supremum $N(a)P\delta$,
and, beyond its near collar, pointwise bound
$N(a)\delta(1+x)^{5/2}$. Theorem~\ref{hotfuelgradv5:theorem},
with suppression order $J_f$, gives
\[
 |Du|\le N(a)\delta^2P^{-J_f-1}(1+x)^{7/2}
\]
through the larger fixed physical region. Its common and natural
norms are smaller than the required bounds. In all these formulas
$\delta=N_\delta(a)\Delta$, so replacement by $\Delta$ costs
only a fixed polynomial.

In the physical annulus $\Xi\le x\le2\Xi$, differentiate the
cutoff exactly:
\[
 D U^\chi=\chi DU+(D\chi)U,\qquad |D\chi|\le C.
\]
The hot temperature value bound gives
$|v|\le N(a)\delta(1+x)^{1/2}$. For fuel, the parameterwise
reference comparison $f\le\overline F$ and the
actual comparison $0\le f+u\le\overline F$ give
$|u|\le2\overline F$ there. Since
$E_0\ge cP^2/x^2$, this is at most
$N(a)\delta^2P^{-J_f-2}x^{3/2}$. Thus the cutoff derivative
terms have lower spatial powers than the derivative terms and
satisfy the same bounds. Outside $2\Xi$ the cutoff field vanishes.
This proves \eqref{rawprepv5:ordinary}--\eqref{rawprepv5:natural}.

Divide by $P\Delta$. The compact supremum is polynomial and
the common norm is $N(a)/\sqrt P$. On the hot tail,
\[
 |g_{s,u}(x)|\le N(a)\Delta P^{-J_f-2}(1+x)^{7/2}.
\]
Choose, for example, $J_f\ge H$ and increase the initial threshold
so $\Delta\le1$. Because $J_{\rm sp}\ge4$, this proves the
fuel-tail term of \eqref{rawprepv5:prepared}. The cold and strip
pointwise estimates, the hot collar estimate, and the two hot
polynomial bounds prove \eqref{rawprepv5:envelope}. Finally the
cold and strip regions lie in a fixed compact interval; polynomial
moments there are harmless. On the hot region use its displayed
polynomial bounds and Gaussian integration. Equivalently apply
Lemma~\ref{mixedsourcev4:gaussian} with the two parameters equal.
This gives the asserted weighted common norms.
For each fixed $s$, the field $g_s$ is continuous, even and compactly
supported. Convolution with smooth even approximate identities of
compact support converges uniformly on a common compact enlargement
of the support and hence in all three terms of the prepared norm.
\end{proof}

\section{Transfer to the filtered field}
\label{filteredprepv6:section}

Write $Z=(u,v)$ for the raw perturbation, to distinguish it from
the auxiliary field used below, and put
\[
 \begin{gathered}
 P=P_b,\qquad D=-x\partial_x,\qquad m=e^{-ax^2/2},\\
 X=L^2(m\,dx),\qquad
 \widetilde X=L^2(e^{-ax^2/4}\,dx).
 \end{gathered}
\]
All vector norms use two copies of these scalar spaces. Fixed
polynomials denoted by $N(a)$ may change from line to line.
All cuts and suppression orders are fixed before increasing the
initial profile parameter. The maximum-defined scale and $P_b$
are equivalent in the estimates; fixed logarithmic strips may
be widened when passing between them.

Use the actual central columns and dual rows, normalized as in
Section~\ref{centralspacev4:section}, and the compact pin
$\ell F_a=1$. Define, at each fixed time,
\begin{equation}\label{filteredprepv6:definitions}
 \begin{gathered}
 V=\chi_{\rm phys}(\lambda x)Z,\qquad U_{\rm aux}=V+bF_a,
 \qquad q_i=\psi_iU_{\rm aux},\qquad c_i=\ell\phi_i,\\
 C=\sum_i c_iq_i,\qquad R=QU_{\rm aux},\qquad
 \chi_i=\phi_i-c_iF_a,\qquad W=R-kF_a,\\
 d=b-k-C,\qquad i\in\{s,{\rm amp}\}.
 \end{gathered}
\end{equation}
Here $Q=I-\Pi_s-\Pi_{\rm amp}$. The exact algebra is
\begin{equation}\label{filteredprepv6:identity}
                 W=V-\sum_iq_i\chi_i+dF_a.
\end{equation}
In particular $W=V-\sum_iq_i\chi_i$ requires the separate
phase/filter constraint $b=k+C$. Neither the definition of
$q_i$ nor the scalar filter equation alone implies it.

\begin{lemma}[Prepared spatial derivatives of the actual pinned columns]
\label{filteredprepv6:pinned}
Fix $H\ge6$ and $J_{\rm sp}\ge4$. For a sufficiently wide
fixed hot cut $K$, both actual pinned central columns satisfy
\begin{align}
 \|D\chi_i\|_{\mathcal G^{H,J_{\rm sp},K}}&\le N(a),
                         \label{filteredprepv6:pinnedprepared}\\
 \|(1+x)^qD\chi_i\|_{X^2}&\le N_q(a)/\sqrt P
                         \quad(q\ge0\text{ fixed}),
                         \label{filteredprepv6:pinnedgaussian}\\
 |D\chi_i(x)|&\le N(a)(1+x)^3,\qquad
 \sup_{[0,3]}|D\chi_i|\le N(a),
                         \label{filteredprepv6:pinnedenvelope}\\
 |(D\chi_i)_u(x)|&\le N(a)P^{-H}(1+x)^3
                         \quad(x\ge x(K)),
                         \label{filteredprepv6:pinnedtail}
\end{align}
where $x(K)=1+(K\log P-c_0)/P$.
With $m_\nu=e^{-aLx^2/2}$, they also obey
\begin{equation}\label{filteredprepv6:pinnednatural}
 \int_0^\infty m_\nu|(D\chi_i)_u|\,dx\le N(a)\mu,
 \qquad
 \|(D\chi_i)_u\|_{L^2(m_\nu)}\le N(a)\sqrt\mu.
\end{equation}
The prepared norm is the concrete norm of
Section~\ref{mixedsourcev4:section}, namely
\[
 \|g\|_{\mathcal G^{H,J,K}}
 =\sqrt P\|g\|_{X^2}+\sup_{[0,3]}|g|
       +P^H\sup_{x\ge x(K)}(1+x)^{-J}|g_u(x)|.
\]
\end{lemma}
\begin{proof}
Choose a fixed widened logarithmic strip with endpoints
$x_c<1<x_h$, large enough for all desired cold and hot
suppression orders. Theorem~\ref{centralpinv4:theorem} gives
\[
 |c_i|\le N(a)/P,\qquad
 \sup_{[x_c,x_h]}|\chi_i|\le N(a)/P.
\]
This small value bound is available on any fixed wider strip.
The exact family identity and eigen-equation imply
\begin{equation}\label{filteredprepv6:pinnedequation}
 (\mathcal L-\lambda_i)\chi_i
       =c_i(\lambda_i-2a)F_a-2\mu c_iF_0.
\end{equation}
Divide this equation by $P^2$ in
$\eta=c_0+P(x-1)$. Its principal coefficients are fixed
positive constants, its first-derivative coefficients are
$O(a/P)$, and its zeroth-order coefficients are bounded
by a fixed polynomial in $a$. On this strip,
\[
 |F_a|\le N(a)P,\qquad |F_0|\le N(a),\qquad
 |\lambda_i|\le N(a)/P.
\]
The divided forcing therefore has size at most $N(a)/P^2$.
Each component satisfies $Y_j''=b_jY_j'+F_j$ with $|b_j|\le C$
and $|F_j|\le N(a)/P$. By Lemma~\ref{local:interval} on unit intervals,
\[
 |\partial_\eta\chi_i|\le N(a)/P,
                \qquad |D\chi_i|\le N(a)
\]
on the smaller observation strip. Its common Gaussian
measure is at most $N(a)/P^2$, giving norm $N(a)/P$.

On the cold interval, \eqref{centralspacev4:naturalfuel}
and the exact thermal flux in the proof of
Theorem~\ref{centralspacev4:variation} give
\[
 m_\nu|u_i'|\le N(a)\mu,\qquad
 |mv_i'|\le N(a)(|\lambda_i|+PE_c)\le N(a)/P.
\]
Here $E_c$ is made arbitrarily small by the fixed cold cut.
The latter is a pointwise flux estimate, not an inference
from the integrated variation bound. With
\eqref{geomprepv4:coldDF} and $|c_i|\le N(a)/P$, it yields
\begin{equation}\label{filteredprepv6:coldpinned}
 |(D\chi_i)_u|\le N(a)\mu m_\nu^{-1},\qquad
 |(D\chi_i)_v|\le N(a)P^{-1}m^{-1}.
\end{equation}
The endpoint weights satisfy
$m_\nu(x_c)\asymp_{\rm pol}\mu$ and
$m(x_c)\asymp_{\rm pol}P^{-1}$, so these also give
polynomial compact suprema. The actual Gaussian endpoint
integrals are
\[
 \int_0^{x_c}m m_\nu^{-2}\,dx\le N(a)P^{2L-1},
 \qquad \int_0^{x_c}m^{-1}\,dx\le N(a)P.
\]
Since $\mu\asymp_{\rm pol}P^{-L}$, the squared common
norm of each term in \eqref{filteredprepv6:coldpinned}
is at most $N(a)/P$. The cold natural mass is $N(a)\mu$;
the natural squared norm is at most $N(a)\mu$, using
$\int_0^{x_c}m_\nu^{-1}\,dx\le N(a)/\mu$.

On the entire hot half-line,
Lemma~\ref{centralspacev4:hot} and \eqref{hot:halfline-bounds}
give arbitrary fixed suppression of $u_i,u_i'$, and
\[
 |Dv_i(x)|\le N(a)(|\lambda_i|+P^{-H_1})(1+x)^{1/2}
                     \le N(a)P^{-1}(1+x)^{1/2}.
\]
The exact profile derivative estimates
\eqref{geomprepv4:hotDFfuel}--\eqref{geomprepv4:hotDFtemperature}
give, for arbitrarily large fixed $B$ after the cut is chosen,
\[
 \begin{aligned}
 |(DF_a)_u|&\le N(a)P^{2-B}(1+x)^{9/4},\\
 |(DF_a)_v|&\le N(a)(1+x)^2
                       +N(a)P^{2-B}(1+x)^{1/4}.
 \end{aligned}
\]
Multiplication by $c_i=O(N(a)/P)$ and an increase of
$B,H_1$ prove \eqref{filteredprepv6:pinnedtail} and the
stronger hot temperature estimate
$|(D\chi_i)_v|\le N(a)P^{-1}(1+x)^2$.
All these estimates hold to infinity. Gaussian integration
from $x_h=1+O(\log P/P)$ proves the required common and
natural norms, including any fixed polynomial moment.
The strip natural norms are smaller than those in
\eqref{filteredprepv6:pinnednatural}, because its length
is $N(a)/P$ and $m_\nu\le N(a)\mu$ there.
Combining the three regions proves the lemma.
\end{proof}

\begin{lemma}[Physical envelopes of the pinned and geometric columns]
\label{filteredprepv6:columns}
The actual columns satisfy
\begin{align}
 |\chi_i(x)|&\le N(a)(1+x)^{1/2},
 &\|\chi_i\|_{\widetilde X^2}&\le N(a),
 &\|\chi_i\|_{Y_0}&\le N(a)/P,
                                      \label{filteredprepv6:chivalues}\\
 |F_a(x)|&\le N(a)P(1+x),
 &\|F_a\|_{\widetilde X^2}&\le N(a)P,
 &\|F_a\|_{Y_0}&\le N(a)P.
                                      \label{filteredprepv6:Favalues}
\end{align}
Here $Y_0$ is exactly the strip plus ordinary weighted-fuel
norm in Section~\ref{centralpinv4:section}; no boosted or
relative-fuel observation is included.
\end{lemma}
\begin{proof}
On the cold interval, the central core trace and fuel
variation bound give $|u_i|\le N(a)$. The polynomial core
temperature trace, the pointwise flux $|mv_i'|\le N(a)/P$,
and $\int_0^{x_c}m^{-1}\,dx\le N(a)P$ similarly give
$|v_i|\le N(a)$. The actual profile fluxes give
$|F_a|\le N(a)P$ there. Hence $|c_iF_a|\le N(a)$.
On the logarithmic strip use the pinned value theorem
and the profile slope bound. On the full hot half-line,
Lemma~\ref{centralspacev4:hot} gives
$|\phi_i|\le N(a)(1+x)^{1/2}$; the profile Riccati and
thermal flux bounds give
\[
 |F_{a,u}|/P\le Cf\le N(a)(1+x)^{1/4},
                     \qquad |F_{a,v}|\le C.
\]
These prove the physical envelopes and their wider-Gaussian
norms. The $Y_0$ bound for $\chi_i$ is exactly
Theorem~\ref{centralpinv4:theorem}.

For $F_a$, its strip supremum is $N(a)P$.
On that strip $m\le N(a)/P$, $dx=d\eta/P$, and
$E\le N(a)P^2$, so
$a^{-1/4}\|\sqrt E F_{a,u}\|_X\le N(a)P$ there.
On the cold side, use arbitrary fixed suppression of $E$
and the polynomial Gaussian norm of $F_a$. On the hot
side, use arbitrary fixed suppression of $f$, the preceding
Riccati bound, and $\sqrt E\le CP/(1+x)$.
Both exterior contributions are smaller. This proves
\eqref{filteredprepv6:Favalues}.
\end{proof}

\begin{lemma}[A raw reserve and the ordinary modal budget]
\label{filteredprepv6:rawreserve}
Assume the regional hypotheses of
Theorem~\ref{rawprepv5:theorem}, including the initialized
actual hot fuel and temperature comparisons. Then
\begin{equation}\label{filteredprepv6:rawbound}
 |V(x)|\le N(a)P\Delta(1+x)^2,\qquad
 \|V\|_{X^2}+\|V\|_{\widetilde X^2}\le N(a)P\Delta.
\end{equation}
If also the stipulated phase bound $|b|\le N(a)\Delta$
holds, the coefficients in \eqref{filteredprepv6:definitions}
satisfy
\begin{equation}\label{filteredprepv6:modalbudget}
                         \sum_i|q_i|\le N(a)P\Delta.
\end{equation}
\end{lemma}
\begin{proof}
The cold scalar gradient theorem, applied in the proof of
Corollary~\ref{coldgradv5:physical}, gives the weighted
\emph{first} derivative estimate
\[
                 |u_x|\le N(a)\mu P\Delta/m_\nu.
\]
At the cold cut $\zeta$ the wider strip gives
$|u(\zeta)|\le N(a)\Delta$. Integrating the displayed
first derivative from $x$ to $\zeta$ and using
$\int_0^\zeta m_\nu^{-1}\,dx\le N(a)/\mu$ gives
$\sup_{[0,\zeta]}|u|\le N(a)P\Delta$.

The cold depth theorem gives
$|v|\le N(a)\Delta(1+w_f-w_0)\le N(a)P\Delta$ there.
On the intervening strip both components are $N(a)\Delta$.

Through the physical cutoff support, the actual hot value
comparison gives $|v|\le N(a)\Delta(1+x)^{1/2}$.
The actual fuel comparison and the parameterwise reference
comparison in \eqref{hotfuelgradv5:referencesubtraction}
give
\[
 |u|\le2\overline F
      \le N(a)\Delta^2P^{-J_f-2}(1+x)^{3/2}.
\]
This is smaller than the envelope in
\eqref{filteredprepv6:rawbound}. Outside the physical
support $V$ vanishes. Integrating the resulting global
polynomial envelope against either Gaussian proves both
norm bounds.

The actual dual norms are polynomial. The exact geometric
pairing of Lemma~\ref{centralspacev4:pinpair} gives
\[
                       |\psi_iF_a|\le N(a)\mu P.
\]
It follows from the family identity
with a divisor of order $a$, not a small eigenvalue.
Consequently
\[
 |q_i|\le N(a)\|V\|_{X^2}+N(a)\mu P|b|
                                      \le N(a)P\Delta.
\]
This proves the modal budget without any modal evolution
estimate or derivative of its coefficients.
\end{proof}

\begin{theorem}[Prepared filtered dilation with its exact defect budget]
\label{filteredprepv6:theorem}
Under the raw hypotheses of Lemma~\ref{filteredprepv6:rawreserve},
use \eqref{filteredprepv6:definitions}, put
$Q_{\rm coef}=\sum_i|q_i|$, and set
\[
 \mathfrak B=1+\frac{Q_{\rm coef}}{P\Delta}
                         +\frac{P|d|}{\Delta}.
\]
After choosing one sufficiently wide fixed common hot cut,
\begin{align}
 \left\|\frac{DW}{P\Delta}\right\|_{\mathcal G^{H,J_{\rm sp},K}}
                           &\le N(a)\mathfrak B,
                                      \label{filteredprepv6:transfer}\\
 \left\|(1+x)^q\frac{DW}{P\Delta}\right\|_{X^2}
                           &\le N_q(a)\mathfrak B/\sqrt P,
                                      \label{filteredprepv6:transfermoments}\\
 \left|\frac{DW(x)}{P\Delta}\right|
                           &\le N(a)\mathfrak B(1+x)^4.
                                      \label{filteredprepv6:transferenvelope}
\end{align}
Furthermore
\begin{align}
 \|W\|_{\widetilde X^2}
       &\le N(a)(P\Delta+Q_{\rm coef}+P|d|),
                                      \label{filteredprepv6:reserve}\\
 |W(x)|&\le N(a)(P\Delta+Q_{\rm coef}+P|d|)(1+x)^2,
                                      \label{filteredprepv6:valueenvelope}\\
 \|W\|_{Y_0}&\le\|V\|_{Y_0}
                         +N(a)Q_{\rm coef}/P+N(a)P|d|.
                                      \label{filteredprepv6:observation}
\end{align}
In particular, if $|b|\le N(a)\Delta$ and
$|d|\le N(a)\Delta/P$, then $DW/(P\Delta)$ is prepared
with polynomial norm, and $\|W\|_{\widetilde X^2}\le N(a)P\Delta$.
The exact constraint $d=0$ is sufficient. Under these budgets,
the raw natural fuel estimates are preserved:
\begin{equation}\label{filteredprepv6:filterednatural}
 \int_0^\infty m_\nu|DW_u|\,dx\le N(a)\mu P\Delta,
 \qquad
 \|DW_u\|_{L^2(m_\nu)}\le N(a)\sqrt\mu\,P\Delta.
\end{equation}
A raw bound $\|V\|_{Y_0}\le N(a)\Delta$, if supplied,
therefore transfers to $W$ on the same scale. This last raw
weighted observation is kept as a separate premise here.
\end{theorem}
\begin{proof}
All coefficients in \eqref{filteredprepv6:identity} depend
only on time, so its spatial derivative is exactly
\[
              DW=DV-\sum_iq_iD\chi_i+dDF_a.
\]
The raw term is prepared by Theorem~\ref{rawprepv5:theorem}.
The pinned terms use Lemma~\ref{filteredprepv6:pinned}.
For the final term use the actual prepared source
$DF_a/P^2$ from Theorem~\ref{geomprepv4:theorem}:
\[
       \frac{dDF_a}{P\Delta}
            =\frac{Pd}{\Delta}\frac{DF_a}{P^2}.
\]
The triangle inequality proves \eqref{filteredprepv6:transfer}.
The same regional proof for $DF_a$ gives a polynomial
physical envelope for $DF_a/P^2$ and weighted Gaussian
norm at most $N_q(a)/\sqrt P$; equivalently use its actual
source envelopes in Section~\ref{mixedsourcev4:section}.
Together with the corresponding raw and pinned bounds
this proves \eqref{filteredprepv6:transfermoments} and
\eqref{filteredprepv6:transferenvelope}.

The undifferentiated identity and
Lemmas~\ref{filteredprepv6:columns}--\ref{filteredprepv6:rawreserve}
give \eqref{filteredprepv6:reserve}--\eqref{filteredprepv6:observation}.
With the stated phase and defect bounds, the modal budget
is Lemma~\ref{filteredprepv6:rawreserve}, so all normalized
right sides are polynomial. In particular
\[
 P^{-H}\|W\|_{\widetilde X^2}
                      \le N(a)P^{1-H}\Delta.
\]
For every fixed $H>1$ this is $o(\Delta)$ after the
polynomial constants have been fixed.

For \eqref{filteredprepv6:filterednatural}, use the raw
natural estimates and \eqref{filteredprepv6:pinnednatural}.
The cold formula \eqref{geomprepv4:coldDF}, together with
the strip and arbitrarily suppressed hot bounds, gives
\[
 \int m_\nu|(DF_a)_u|\,dx\le N(a)\mu P,
 \qquad
 \|(DF_a)_u\|_{L^2(m_\nu)}\le N(a)\sqrt\mu\,P^{3/2}.
\]
For example its strip amplitude is $N(a)P^2$, its length
is $N(a)/P$, and its natural weight is $N(a)\mu$;
the strip squared norm is thus at most $N(a)\mu P^3$.
This accounts for the displayed factor $P^{3/2}$; the cold
and hot contributions are smaller. After multiplication by
$|d|\le N(a)\Delta/P$, the defect contribution
is at most $N(a)\sqrt\mu\sqrt P\Delta$, smaller than the
retained right side in \eqref{filteredprepv6:filterednatural}.
The natural mass defect is smaller as well. This completes
the natural estimates and the proof.
\end{proof}

For nearby parameters $\lvert a_s-a_t\rvert\le1$ with $P_s\asymp P_t$,
Lemma~\ref{mixedsourcev4:gaussian} applied to
\eqref{filteredprepv6:transfermoments}--\eqref{filteredprepv6:transferenvelope}
with $\alpha=1/2$ and $B=0$ transfers $DW(t)/(P_t\Delta_t)$ to the prepared
space at $s$. The compact supremum is unchanged, and Lemma~\ref{mixedsourcev4:cuts}
places the output cut in the input tail.

\begin{proposition}[Exact Gram compatibility and the scalar filter]
\label{filteredprepv6:compatibility}
At a fixed profile put
\[
 d_i=\psi_iF_a,\qquad \sigma=\sum_i c_i\psi_i=\ell\Pi,
 \qquad \delta_G=1-\sigma F_a=1-\sum_i c_i d_i.
\]
Then $|\delta_G-1|\le N(a)\mu$ and
$|\delta_G|^{-1}\le2$ for sufficiently large profiles.
Given $V,k$, the unique algebraic solution of the exact
constraint $b=k+\sigma(V+bF_a)$ is
\begin{equation}\label{filteredprepv6:Gram}
 b=\frac{k+\sigma V}{\delta_G},\qquad
                     q_i=\psi_iV+b d_i.
\end{equation}
Under \eqref{filteredprepv6:rawbound}, a polynomial bound
$|k|\le N(a)\Delta$ implies such a bound for $b$.
Conversely a polynomial phase bound for $b$ and the exact
constraint give one for $k$.

If the scalar filter equation is imposed, the identities below hold.
For the bound on $k_s$ assume in addition that
$\sup_{\{x\,:\,c_0+P_b(x-1)\in\operatorname{supp}\omega\}}|V_v|\le N(a)\Delta$,
as follows from the strip bound in {\rm(TI2)} of
Section~\ref{rc9:regional}. Then
\begin{equation}\label{filteredprepv6:filter}
 k_s=P(\ell R-k)=P\ell W=P\ell V,
                              \qquad |k_s|\le N(a)\Delta.
\end{equation}
The matched initial condition $k_0=\ell R_0$, under exact
compatibility, is equivalent to $\ell V_0=0$.
\end{proposition}
\begin{proof}
The estimates $|c_i|\le N(a)/P$ and
$|d_i|\le N(a)\mu P$ give the denominator bound; it is
the same finite-rank Gram denominator as in
Corollary~\ref{pinmodesv4:gram}. Solving the displayed
scalar linear equation gives \eqref{filteredprepv6:Gram}.
The actual row bound $\|\sigma\|\le N(a)/P$ and
\eqref{filteredprepv6:rawbound} give
$|\sigma V|\le N(a)\Delta$. This proves the implication
from $k$ to $b$. The converse follows from $k=\delta_G b-\sigma V$
under the same bound \eqref{filteredprepv6:rawbound}.

Since $\ell\chi_i=0$ and $\ell F_a=1$, exact
compatibility gives $\ell W=\ell V$ and
$\ell R-k=\ell W$. The pin acts only on $V_v$, so
\eqref{pinparamv4:localrow} and the assumed bound on its support give
$P|\ell V|\le N(a)\Delta$. This proves \eqref{filteredprepv6:filter}.
Its initial version gives the stated equivalence.
\end{proof}

\section{Exact localization and the small physical cutoff residual}
\label{cutresv6:section}

Write $Z=(u,v)$ for the actual raw perturbation of
Lemma~\ref{coldtrajv5:raw}. Let $\chi_s(x)=\chi(\lambda(s)x)$,
where $0\le\chi\le1$ is a fixed smooth even physical cutoff equal to one
on $|X|\le R$ and supported in $|X|<2R$. Put
$V=\chi_s Z$, $U=V+bF_a$, and $\Xi=R/\lambda$.
The notation in this section distinguishes the raw field $Z$
from the auxiliary field $U$.
Use $S=(f,w_0)$, $F_0=(f,0)$, $J_T=(0,1)$,
$F_a=DS-2J_T$, $D=-x\partial_x$, and
$\mathbf r=(-1,L)^{\mathsf T}$.

For a vector $Y=(u_Y,v_Y)$ in the scalar-valid region set
\begin{align*}
 \mathcal N_{\exp}(Y)
  &=\mathbf r E\{f(e^{v_Y}-1-v_Y)+u_Y(e^{v_Y}-1)\},\\
 \mathcal L_h(Y)
  &=\mathbf r E(f+u_Y)e^{v_Y}
          \{e^{Q_B(y_h+v_Y)}-1\},\\
 \mathcal N(Y)&=\mathcal N_{\exp}(Y)+\mathcal L_h(Y),
 \qquad y_h=w_0-\mathcal W-2h.
\end{align*}
Only products supported on the physical cutoff use
$\mathcal L_h$. The exponential part alone is defined everywhere.
Finally set
\[
 R_{\rm geo}=eF_0+\epsilon(0,w_0-\mathcal W)-e\dot S,
 \qquad E_{11}(u,v)=(u,0),\qquad
 \mathsf d=\operatorname{diag}(\nu,1).
\]

\begin{lemma}[The exact localized equation]
\label{cutresv6:identity}
Under the actual chart identities, $U$ satisfies
\begin{align}
 U_s={}&(\mathcal L_\beta+\epsilon I)U+cDV
       +\mathcal N_{\exp}(V)+\chi_s\mathcal L_h(V)
       +R_{\rm geo}-\mu E_{11}V \nonumber\\
 &\quad+be\dot F_a+b(2h_s-\epsilon)F_a
       -2\epsilon hJ_T+\mathcal I_{\rm cut},
                                      \label{cutresv6:evolution}
\end{align}
where the full residual is
\begin{align}
 \mathcal I_{\rm cut}={}&-\mathsf d(\chi_s''Z+2\chi_s' Z_x)
       +\chi_s\mathcal N_{\exp}(Z)-\mathcal N_{\exp}(V)
       \nonumber\\
 &+\chi_s\{\mathcal L_h(Z)-\mathcal L_h(V)\}
       -(1-\chi_s)\{cF_a+2\mu bF_0+R_{\rm geo}
                                      -2\epsilon hJ_T\}.
                                      \label{cutresv6:residual}
\end{align}
All spatial derivatives of $\chi_s$ are with respect to $x$.
The far reference term on the second line is part of the identity.
\end{lemma}

\begin{proof}
The raw equations are equivalently
\[
 Z_s=(\mathcal L_\beta+\epsilon I)Z+cDZ-\mu E_{11}Z
     +cF_a+2\mu bF_0+R_{\rm geo}-2\epsilon hJ_T
     +\mathcal N(Z).
\]
This follows by subtracting $E(u+fv)$ from the exact scalar
reaction remainder and including it in $\mathcal L_\beta$.
The cutoff satisfies
$\partial_s\chi_s+a_{\rm eff}x\chi_s'=0$ exactly.
Multiplication of the raw equation by $\chi_s$ therefore cancels
all drift commutators; diffusion leaves
$-\mathsf d(\chi_s''Z+2\chi_s'Z_x)$.
Now differentiate $U=V+bF_a$, use
$\mathcal L_\beta F_a=2aF_a+2\mu F_0$, and use
$\partial_sF_a=e\dot F_a$ at fixed $x$.
The remaining coefficient of $F_a$ is
\[
 c+b_s-2ab-\epsilon b
    =b_s-h_s-\epsilon b=b(2h_s-\epsilon),
\]
because $c=2ab-h_s$ and $b_s=(1+2b)h_s$.
The terms proportional to $2\mu bF_0$ cancel except for their
cutoff remainder. Add and subtract the two displayed nonlinear
terms of $V$. This gives
\eqref{cutresv6:evolution}--\eqref{cutresv6:residual}.
For $x\ge2\Xi$, $V=0$ and $U=bF_a$; the far reference term
is required to recover $U_s=b_sF_a+be\dot F_a$ there.
\end{proof}

\begin{theorem}[Cutoff error in the actual Gaussian source spaces]
\label{cutresv6:small}
Assume the regional hypotheses of
Theorem~\ref{rawprepv5:theorem}, including its initial derivative
conditions, and the physical temperature cap of
Corollary~\ref{hottempv5:reserve}. Then for every fixed
$j\ge0$ and $H>0$, after increasing the initial threshold,
\begin{equation}\label{cutresv6:smallbound}
 \|(1+x)^j\mathcal I_{\rm cut}\|_{\widetilde X^2}
      \le \exp\{C_jB-c_j a\Xi^2\}\le P^{-H},
 \qquad \widetilde X=L^2(e^{-ax^2/4}\,dx).
\end{equation}
In particular the same estimate holds in the common Gaussian
source space. All bounds hold down to the actual initial time.
No estimate for a differentiated Gaussian graph norm is asserted.
\end{theorem}

\begin{proof}
The three commutator and nonlinear-difference terms in
\eqref{cutresv6:residual} are supported on
$\Xi\le x\le2\Xi$. On this annulus, the exact scale formula
and the hot reference estimates imply
\[
 \log\Xi=B/2+O(a),\qquad
 |y_h|\le C B,\qquad f\le N(a)P.
\]
For the last bound use the actual hot power comparison with
exponent $\mu/a$: its accumulated logarithm is bounded by
$N(a)\beta^{p-L}\to0$ since $L>p$.
The physical fuel cap gives $|u|\le N(a)P$ there. The physical
temperature cap and $q\Theta=\rho B$ give $|v|\le CB$.
The two hot gradient theorems, with the cutoff annulus lying
inside their output domains, give
\[
 |Z_x|\le \exp(CB)\qquad(\Xi\le x\le2\Xi).
\]
Indeed their pointwise bounds are fixed powers of $P$ and $1+x$,
and $\log x=B/2+O(a)$ on this annulus. The bounds hold at the
initial time because their initial derivative hypotheses are part
of the present assumptions. Thus the diffusion commutator has
pointwise size at most $\exp(CB)$; here
$|\chi_s'|\le C\lambda$ and $|\chi_s''|\le C\lambda^2$.

We also check the nonlinear expressions on their actual domain.
On the annulus the reference physical temperature
$T_{\rm ref}=\Theta+y_h/q$ is positive and at most $C\Theta$
by Lemma~\ref{coldtrajv5:scalarcut} and the hot reference shape.
The temperature represented by $V$ is exactly
\[
 \Theta+\frac{y_h+\chi_s v}{q}
       =(1-\chi_s)T_{\rm ref}+\chi_s T.
\]
It is consequently nonnegative and at most $C\Theta$.
Likewise $f+\chi_su=(1-\chi_s)f+\chi_s(f+u)$ is
nonnegative and bounded by $N(a)P$. Both the raw and cutoff
law expressions therefore lie on the physical branch, and
\[
 E\exp\{v_Y+Q_B(y_h+v_Y)\}
       =\lambda^2\exp(T_Y^\rho)\le\exp(CB)
                  \qquad(Y=Z,V).
\]
The separate exponential pieces also have this bound, using
$|v_Y|\le CB$, $E\le CP^2$, and $f+|u_Y|\le N(a)P$.
All nonlinear differences on the annulus have pointwise size
at most $\exp(CB)$.

The far term is supported on $x\ge\Xi$. It contains only the
reference columns and scalar coefficients. The proved full hot
envelopes give, for one fixed finite exponent $m$,
\[
 |F_a|+|F_0|+|\dot S|+|(0,w_0-\mathcal W)|
                    \le N(a)P^m(1+x)^m\qquad(x\ge\Xi).
\]
For example $|f|\le N(a)P(1+x)^{1/4}$,
$|\dot f|\le N(a)P^2(1+x)^{5/4}$, and the temperature
reference grows at most logarithmically. These are actual
physical first-parameter estimates; no asymptotic error is
differentiated. The phase hypotheses bound $b,c,h,\epsilon,e$
by fixed powers of $P$ and polynomials in $a$. Hence the far
term has the same type of polynomial envelope.

Gaussian tail integration now gives, for every fixed $j$,
the first inequality of \eqref{cutresv6:smallbound}. In detail
the norm on the annulus costs at most a fixed power of $\Xi$
times $e^{CB}e^{-a\Xi^2/8}$; its power is absorbed into $e^{C_jB}$.
The far reference polynomial has a bound of the same form by
integrating the Gaussian from $\Xi$ to infinity. Since
$\Xi^2=R^2e^{B-\mathcal W-2h}$ and $\mathcal W+2h=O(a)$,
the quantity $a\Xi^2$ dominates both $B$ and every fixed multiple
of $\log P$. This proves the last inequality for any prescribed
$H$. The common weight decays faster than the wider weight,
so its conclusion follows as well.
\end{proof}

\section{Frozen convolutions of actual trajectory sources}
\label{trajsourcev6:section}

We freeze the operators at the output time and allow the input
fields to evolve within the stated bounds.
Let $a(t)$ obey \eqref{allpairv4:speed}, with $p>1$,
and let $K_s(T)$ be either the verified reduced frozen filtered
kernel or its full artificial extension, with rate comparable to
$P_s$. Write $K_s^W$ for its field component and
$\mathcal Y_s=Y_{0,s}\times\mathbb C^2$.

\begin{theorem}[Prepared and burning inputs with physical envelopes]
\label{trajsourcev6:theorem}
Let $\mathcal A(a)>0$ have bounded logarithmic $a$ derivative.
All input functions are jointly measurable. Fix finite envelope
powers and polynomials, uniformly along the path.

For a prepared input $G_t$, assume
\begin{equation}\label{trajsourcev6:preparedinputs}
 \|G_t\|_{\mathcal G_t^{H,J,K_{\rm in}}}
       \le N(a_t)\mathcal A(a_t),\qquad
 |G_t(x)|\le N(a_t)\mathcal A(a_t)P_t^M(1+x)^m.
\end{equation}
Choose the fixed output source cut after the input cut using
Lemma~\ref{mixedsourcev4:cuts}. Then for each fixed integer
$q\ge0$ and sufficiently small fixed $\sigma\ge0$,
\begin{align}
 \int_I |s-t|^qe^{\sigma a_s|s-t|}
       \|K_s(s-t)G_t\|_{\mathcal Y_s}\,dt
       &\le\frac{N_q(a_s)\mathcal A(a_s)}{P_s a_s^q},
                                      \label{trajsourcev6:preparedY}\\
 \int_I |s-t|^qe^{\sigma a_s|s-t|}
       \|K_s^W(s-t)G_t\|_{X_s^2}\,dt
       &\le\frac{N_q(a_s)\mathcal A(a_s)}{a_s^q}.
                                      \label{trajsourcev6:preparedX}
\end{align}
For a scalar burning input $h_t$, assume instead
\begin{equation}\label{trajsourcev6:burninputs}
 \|h_t\|_{X_t}\le N(a_t)\mathcal A(a_t),\qquad
 |h_t(x)|\le N(a_t)\mathcal A(a_t)P_t^M(1+x)^m.
\end{equation}
Put $C_{r,t}h=(-1,L)^{\mathsf T}\sqrt{E_t}\,h$.
Then
\begin{equation}\label{trajsourcev6:burning}
 \int_I |s-t|^qe^{\sigma a_s|s-t|}
 \left(\|K_s(s-t)C_{r,t}h_t\|_{\mathcal Y_s}
       +\|K_s^W(s-t)C_{r,t}h_t\|_{X_s^2}\right)dt
       \le\frac{N_q(a_s)\mathcal A(a_s)}{a_s^q}.
\end{equation}
For each of these integrals, its separated part
$|a_t-a_s|>1$ is smaller than
$N_{q,J'}(a_s)\mathcal A(a_s)/(P_s^{J'}a_s^q)$ for every
fixed $J'>0$. The assertions remain true on measurable subsets
of the time interval.
\end{theorem}

\begin{proof}
First take $|a_t-a_s|\le1$. The Gaussian transfer lemma,
applied to $G_t/\mathcal A(a_t)$ with exponent $\alpha=1/2$,
gives its common norm $N(a_s)/\sqrt{P_s}$. Its compact
supremum is unchanged. The ordered output hot cut and scale
comparability preserve its fuel-tail requirement. Thus this
unchanged physical function has prepared norm $N(a_s)$.
The amplitude ratio is bounded for nearby parameters.
The prepared moments of the actual observed and ambient filtered
kernels prove \eqref{trajsourcev6:preparedY} and
\eqref{trajsourcev6:preparedX} on this part of the integral.
The ambient gain is that of
Section~\ref{ambientkernelv4:section}; it is the field component
of the same kernel.

For burning inputs, Gaussian transfer with $\alpha=0$ gives
$\|h_t\|_{X_s}\le N(a_s)\mathcal A(a_s)$ nearby.
The actual first physical parameter estimates imply globally
\[
 |\partial_b\log E_b(x)|\le N(a_b)P_b,
                         \qquad b=\log\beta.
\]
On the cold region this is the physical thermal derivative
bound, on the matching region it is polynomial, and on the
hot half-line it is uniformly bounded. Integrate along the
parameter interval between $a_s$ and $a_t$ to obtain
\[
 \left|\sqrt{E_t/E_s}\right|
       \le\exp\{N(a_s)P_s|b_t-b_s|\}.
\]
The reciprocal-speed primitive used in
Lemma~\ref{allpairv4:separation}, now between the two nearby
endpoint parameters, gives
\[
 |b_t-b_s|\le N(a_s)P_s^{-p}|t-s|.
\]
This argument does not require the intervening path to be
monotone: the absolute derivative of that primitive is bounded.
Consequently the exact factorization
\[
 C_{r,t}h_t=C_{r,s}\bigl(\sqrt{E_t/E_s}\,h_t\bigr)
\]
has scalar input norm at most
$N(a_s)\mathcal A(a_s)e^{N(a_s)P_s^{1-p}|t-s|}$.
Since $p>1$, the additional exponential consumes an arbitrarily
small fixed portion of the burning kernel's exponential margin.
The observed and ambient burning moments give
\eqref{trajsourcev6:burning} on the nearby part. No derivative
of $h_t$ or of the evolving physical field has been taken.

For separated pairs set $A=\max(a_s,a_t)$. The physical
polynomial envelopes give ordinary input norms in $X_s^2$
bounded by a fixed polynomial in $A$ times $e^{DA}\mathcal A(a_s)$.
For the burning column use also $\sqrt{E_t}\le CP_t$;
no division by $\sqrt{E_s}$ is used on this part. The amplitude
ratio contributes only another $e^{C|a_t-a_s|}$.
The time-separation lemma absorbs all such factors into an
arbitrary inverse power of $P_s$ using a spare exponential rate.
The ordinary observed and ambient kernel moments have only
fixed polynomial losses in $P_s$, which are absorbed by increasing
that inverse power. This proves every separated assertion.

By uniqueness of the operator-valued Fourier transform, as in the proof of Corollary~\ref{reactbridgev5:convolution}, the ordinary, prepared and burning actions agree on common inputs. The
operator-norm moment bounds justify integration of time-dependent inputs.
Joint measurability and the physical envelopes give strongly
measurable functions in each fixed Gaussian space. The absolute
norm estimates therefore also prove Bochner integrability.
\end{proof}

\begin{corollary}[The principal operator difference on a controlled field]
\label{trajsourcev6:difference}
Suppose $W_t$ is a jointly measurable physical field such that,
for fixed sufficiently wide observation and source cuts,
\begin{gather}
 \sup_{I_{K,t}}|W_t|+\|\sqrt{E_t}(W_t)_u\|_{X_t}
                  \le N(a_t)\Delta_t,
                                      \label{trajsourcev6:Wobservation}\\
 |W_t(x)|\le N(a_t)P_t\Delta_t(1+x)^2,
                                      \label{trajsourcev6:Wenvelope}\\
 \left\|\frac{DW_t}{P_t\Delta_t}\right\|_{\mathcal G_t}
                  \le N(a_t),\qquad
 |DW_t(x)|\le N(a_t)P_t\Delta_t(1+x)^4.
                                      \label{trajsourcev6:Wderivative}
\end{gather}
Then for each fixed $q\ge0$ and sufficiently small $\sigma\ge0$,
\begin{align}
 &\int_I |s-t|^qe^{\sigma a_s|s-t|}
 \|K_s(s-t)(\mathcal L_t-\mathcal L_s)W_t\|_{\mathcal Y_s}\,dt
 \nonumber\\
 &\hspace{22mm}\le
 \frac{N_q(a_s)\Delta_s}{a_s^{q+1}}
       \{P_s^{-p}+\mu_sP_s^{2-p}\},
                                      \label{trajsourcev6:differenceY}\\
 &\int_I |s-t|^qe^{\sigma a_s|s-t|}
 \|K_s^W(s-t)(\mathcal L_t-\mathcal L_s)W_t\|_{X_s^2}\,dt
 \nonumber\\
 &\hspace{22mm}\le
 \frac{N_q(a_s)\Delta_s}{a_s^{q+1}}
       \{P_s^{1-p}+\mu_sP_s^{2-p}\}.
                                      \label{trajsourcev6:differenceX}
\end{align}
All displayed factors in braces tend to zero when $p>1$ and
$L>1$, since $\mu_s\le N(a_s)P_s^{-L}$.

\end{corollary}

\begin{proof}
The difference is exactly the sum of
$(a_t-a_s)DW_t$, $(\mu_t-\mu_s)E_{11}W_t$, and
the reaction-difference column of
Corollary~\ref{reactbridgev5:convolution}.
For nearby pairs, the primitive estimate above gives
\[
 |a_t-a_s|\le N(a_s)P_s^{-p}|t-s|,\qquad
 |\mu_t-\mu_s|\le N(a_s)\mu_sP_s^{-p}|t-s|.
\]
The second inequality uses the actual first derivative of $\mu$.
The derivative input in \eqref{trajsourcev6:Wderivative}
transfers to the output prepared class by the same argument as in
the theorem. Its scalar amplitude is therefore at most
$N(a_s)P_s^{1-p}\Delta_s|t-s|$.
The $(q+1)$st prepared moment gives the first term in braces
in \eqref{trajsourcev6:differenceY}, and the ambient prepared
moment gives the first term in \eqref{trajsourcev6:differenceX}.

The physical envelope gives directly
$\|W_t\|_{X_s^2}\le N(a_s)P_s\Delta_s$ for nearby parameters.
The mass difference is consequently an ordinary source of size
$N(a_s)\mu_sP_s^{1-p}\Delta_s|t-s|$.
Its ordinary observed and ambient moments cost at most one
factor $P_s$, giving the second terms in both displays.
For the reaction difference apply
Corollary~\ref{reactbridgev5:convolution} with amplitude
$\Delta$ and physical power $B_0=1$. The same proof works for
the ambient field, since its burning and ordinary moments have
the required gains. Its bound $N\Delta_sP_s^{-p}/a_s^{q+1}$
is included in both displays.

For separated pairs the physical envelopes of $W_t,DW_t$,
the global polynomial bounds of the reference reaction matrix,
and the amplitude ratio give only fixed exponential losses in
$\max(a_s,a_t)$. The time-separation lemma absorbs these using
the ordinary moments, exactly as in the preceding theorem.
The resulting arbitrary inverse power is smaller than either
displayed right side. In every nearby term the true external
factor $|s-t|$ has been retained before applying the next moment.
This proves the bounds for integers $q\ge0$. For $q=j+\theta$, $j\in\mathbb N_0$,
$0<\theta<1$, apply H\"older's inequality to the moments of orders $j$ and $j+1$
with weights $1-\theta$ and $\theta$. The resulting power of $a_s$ is $-q-1$.
\end{proof}

\evolutiongroup{The perturbation equation and its source terms}\label{evo:formulation}
\section{The moving coordinates and their estimates}
\label{fimiv7:scope}

We write the equation for perturbations of the reference profile in a moving chart.
We first derive the exact evolution equations and then estimate their source terms.
The estimates apply on a chart interval satisfying the bounds in \cref{fimiv7:standing},
with constants independent of its terminal time.

\subsection{Notation}
Chart time is $s$, the family parameter is $\beta(s)$, and a dot on a
reference quantity is $\beta\partial_\beta$ at fixed $x$. The exponents
are
\[
 p=\frac{\rho}{\rho-1},\qquad L=\nu^{-1},\qquad 1<p<L<\tfrac32,
\]
so $\rho>3$. The reference family gives $a\asymp\log\beta$,
$P=P_b\asymp\beta a$, $0<\mu\le N(a)P^{-L}$, and
\[
 \Delta=M_0(a)\beta^{1-p},\quad
 e=\frac{\beta_s}{\beta},\quad A=e^{2h}=1+2b,\quad
 \epsilon=e+A\mu,\quad c=2ab-h_s,\quad a_{\rm eff}=a+c.
\]
Here $N(a)$, $N_q(a)$ denote fixed polynomials in $a$, changing from
line to line, never containing a positive power of $P$; $o(1)$ denotes a
quantity tending to zero as the initial parameter $\beta_0\to\infty$,
uniformly on every interval on which the standing hypotheses hold.
The raw ambient scale is $P\Delta$ (Lemma~\ref{fimiv7:rawX} below). The
letter $\mathcal S$ is reserved for the smaller ambient scale
$\mathcal S:=\Delta+P\Delta^2$ of the tube \cref{uc8:tube} of Part~\ref{evo:bounds}.
At a fixed profile $X=L^2((0,\infty),e^{-ax^2/2}dx)$, $X^2$ its square,
$\widetilde X=L^2(e^{-ax^2/4}dx)$, $m=e^{-ax^2/2}$, $m_\nu=e^{-aLx^2/2}$,
$E=e^{w_0}$, $D=-x\partial_x$, $S=(f,w_0)$, $F_0=(f,0)$, $J_T=(0,1)$,
$F_a=DS-2J_T$, $\mathbf r=(-1,L)^{\mathsf T}$, $C_rh=\mathbf r\sqrt E\,h$,
$E_{11}(u,v)=(u,0)$, $E_{22}(u,v)=(0,v)$. The frozen linearization is
\[
 \mathcal L_\beta\binom uv
 =\binom{A_{\nu,a}u+\mu u-E(u+fv)}{A_{1,a}v+LE(u+fv)},
 \qquad A_{d,a}=d\partial_x^2-ax\partial_x,
\]
whose fuel diagonal contains $+\mu$ (\sref{lowv4:coupled-spectrum}).
The observation norm is exactly that of \sref{centralpinv4:section},
\[
 \|U\|_{Y_0}=\sup_{I_M}|U|+a^{-1/4}\|\sqrt E\,U_u\|_X,
 \qquad I_M=\{|c_0+P(x-1)|\le M\log P\},
\]
and the prepared source norm is that of \sref{filteredkernelv4:section},
\[
 \|g\|_{\mathcal G}
 =\sqrt P\|g\|_{X^2}+\sup_{[0,3]}|g|
    +P^H\sup_{x\ge x(K)}(1+x)^{-J}|g_u(x)|.
\]
Here $x(K)=1+(K\log P-c_0)/P$. In a bound at the source's own profile,
including {\rm(T1)} below and {\rm(T3$^+$)} of \cref{uc8:tube}, the tail
uses $K_{\rm in}$. A bound for input to a frozen kernel uses $K_{\rm out}$
of {\rm(K4)} in Section~\ref{rc9:data}. At the same profile
$\|g\|_{\mathcal G^{\rm out}}\le\|g\|_{\mathcal G^{\rm in}}$.
Augmented outputs live in $\mathcal Y=Y_0\times\mathbb C^2$ with the sum
norm of $(W,k,k')$. The profile pair $S=(f,w_0)$ occurs only inside
$F_a=DS-2J_T$ and $\dot S$; elsewhere the letter $S$ is the terminal
chart time of a chart interval $[s_0,S]$. The central columns $\phi_i$, rows $\psi_i$
($i\in\{s,{\rm amp}\}$), the pin $\ell$ with $\ell F_a=1$,
$c_i=\ell\phi_i$, $\chi_i=\phi_i-c_iF_a$, $\Pi=\Pi_s+\Pi_{\rm amp}$,
$Q=I-\Pi$, and the artificial generator $\mathcal A=\mathcal LQ-a\Pi$
are those of \sref{centralpinv4:theorem} and \sref{artificialv4:section}.
The filter rate is $\varpi=P$ throughout.

\subsection{Hypotheses on a chart interval}
\label{fimiv7:standing}
On a chart interval $[s_0,S]$ we assume:
\begin{itemize}
\item[(H1)] the chart gauge \sref{coldtrajv5:gauge}:
 $K\in[K_-/2,K_+]$, $0\le e\le N(a)\beta^{-p}$,
 $|b|+|h|+|c|\le N(a)\Delta$;
\item[(H2)] the regional hypotheses of \sref{rawprepv5:theorem}
 (cold, strip and hot value and first-derivative comparisons, initial
 derivative conditions) and the physical temperature cap
 \sref{hottempv5:reserve}, exactly as used in
 \sref{filteredprepv6:theorem} and \sref{cutresv6:small};
\item[(H3)] the exact constraint gauge $d=b-k-\sum_ic_iq_i=0$ of
 \sref{filteredprepv6:compatibility}, i.e. $b=(k+\sigma V)/\delta_G$,
 together with the scalar filter $k_s=P(\ell R-k)$ and the matched
 initial value $k(s_0)=\ell R(s_0)$.
\end{itemize}
In each regional estimate take its fixed compact range for $K$
to be $[K_-/2,K_+]$. This contains all values reached from
$K_0\in[K_-,K_+]$ by Lemma~\ref{fimiv7:chart}.
The tube quantities are, with constants independent of $S$,
\begin{align}
 &\text{(T1)}\quad
 \Bigl\|\frac{DW_t}{P_t\Delta_t}\Bigr\|_{\mathcal G_t}\le C_D,\qquad
 |DW_t(x)|\le C_DP_t\Delta_t(1+x)^4,\nonumber\\
 &\text{(T2)}\quad
 \sup_{I_{M,t}}|W_t|+a_t^{-1/4}\|\sqrt{E_t}\,W_{t,u}\|_{X_t}
      \le C_Z\Delta_t,\nonumber\\
 &\text{(T3)}\quad
 |W_t(x)|+|R_t(x)|\le C_PP_t\Delta_t(1+x)^2,\nonumber\\
 &\text{(T4)}\quad |k_t|\le K\Delta_t,\qquad |k_t'|\le K_1\Delta_t,
 \nonumber\\
 &\text{(T5)}\quad \textstyle\sum_i|q_i(t)|\le Q_*P_t\Delta_t,\nonumber\\
 &\text{(T6)}\quad \|R_t\|_{X_t^2}\le X_*P_t\Delta_t.
 \label{fimiv7:tube}
\end{align}
Under (H1)--(H3), \sref{filteredprepv6:transfer} and
\sref{filteredprepv6:transferenvelope} with zero defect give (T1) and (T3).
By \sref{filteredprepv6:rawreserve}, \sref{filteredprepv6:valueenvelope}
and \cref{fimiv7:rawX}, the field norm and the sum of the modal coefficients
are bounded by $N(a)P\Delta$.
In Part~\ref{evo:bounds} we use the sharper bounds of \cref{uc8:tube}.
The two central estimates give (T5) with small $Q_*$, and the bound
$X_*\mathcal S$ gives (T6) since $\mathcal S/(P\Delta)=P^{-1}+\Delta\to0$.
The parameter dependence of $X_*$ is specified in Section~\ref{rc9:mainsec}.

\begin{lemma}[The raw ambient scale]
\label{fimiv7:rawX}
Under (H1)--(H3), $\|R\|_{X^2}\le N(a)P\Delta$ and
$\|W\|_{X^2}\le N(a)P\Delta$.
\end{lemma}
\begin{proof}
$R=Q(V+bF_a)$, $\|Q\|\le1+\|\Pi\|\le N(a)$ by
\sref{frozenallv4:five}, $\|V\|_{X^2}\le N(a)P\Delta$ by
\sref{filteredprepv6:rawbound}, $|b|\le N(a)\Delta$ and
$\|F_a\|_{X^2}\le N(a)P$ by \sref{filteredprepv6:Favalues}. Then
$W=R-kF_a$ with $|k|\le N(a)\Delta$ from
\sref{filteredprepv6:compatibility}.
\end{proof}

The source estimates in Section~\ref{fimiv7:table} are normalized by $P\Delta$.
The amplitude equation contains a term of size $N(a)e\|R\|_{X^2}$.
The estimate in \cref{uc8:ambient} makes it $o(eP\Delta)$, as required for the outward motion.

\section{The chart and the exact raw vector equation}
\label{fimiv7:corrections}

\subsection{The chart fixes the velocity}
\begin{lemma}[Exact speed and fuel normalization]
\label{fimiv7:chart}
Let $q=\rho\Theta^{\rho-1}$, $B=\Theta^\rho$, $\beta=Kq$,
$\mathcal W=2\log\beta+2\log\log\beta$,
$\dot{\mathcal W}=2+2/\log\beta$, and assume the chart identities
$e=\beta_s/\beta$, $q_s/q=\epsilon=e+A\mu$, $B_s-\mathcal W_s=2aA$.
Then, whenever $pB\ne\dot{\mathcal W}$,
\begin{equation}\label{fimiv7:speed}
 e=A\,\frac{2a-pB\mu}{pB-\dot{\mathcal W}},\qquad
 \frac{K_s}{K}=-A\mu .
\end{equation}
If $1<p<L$, $a\asymp\log\beta$, $0<\mu\le N(a)\beta^{-L}$, and $K,A$
lie in fixed positive compact intervals, then for $\beta$ beyond a
threshold depending on these intervals, $p,L$ and the fixed profile bounds,
\begin{equation}\label{fimiv7:speedbounds}
 \frac{Aa}{pB}\le e\le\frac{4Aa}{pB},\qquad
 e=\frac{2Aa}{pB}\Bigl[1+O\Bigl(\frac{pB\mu}a+\frac{\dot{\mathcal W}}{pB}\Bigr)\Bigr],
\end{equation}
so $e>0$ and $e\asymp a\beta^{-p}$. Moreover
\begin{equation}\label{fimiv7:Kbeta}
 -\frac{d\log K}{d\log\beta}
  =\frac{\mu(pB-\dot{\mathcal W})}{2a-pB\mu}\le\frac{pB\mu}{a},
\end{equation}
where the integral of the upper bound against $d\beta/\beta$ over
$[\beta_0,\infty)$ tends to zero as $\beta_0\to\infty$.
Hence $K(s_0)=K_0$ implies $K_0/2<K\le K_0$ on every existence
interval with $A$ in its compact range, by a first-exit argument. For a
prescribed positive bounded $C^1$ phase factor $A(s)$ on $[s_0,\infty)$ the parameter
system is global. It satisfies $\beta\to\infty$ exactly when
$\int_{s_0}^\infty A(s)\,ds=\infty$.
\end{lemma}
\begin{proof}
$B=(\beta/(\rho K))^p$ gives $B_s=pB\,q_s/q=pB(e+A\mu)$, and
$\mathcal W_s=\dot{\mathcal W}e$. Substituting into
$B_s-\mathcal W_s=2aA$ and solving for $e$ gives the first identity
of \eqref{fimiv7:speed}; $\beta=Kq$ gives $K_s/K=e-q_s/q=-A\mu$.
On the compact $K$ range, $B\asymp\beta^p$; since $p<L$,
$pB\mu/a\le N(a)\beta^{p-L}\to0$ and $\dot{\mathcal W}/(pB)\to0$.
Beyond a threshold with $pB\mu\le a$ and $\dot{\mathcal W}\le pB/2$ the
numerator of $e/A$ lies in $[a,2a]$ and the denominator in $[pB/2,pB]$,
which is \eqref{fimiv7:speedbounds}. Eliminating $s$ between the two
equations of \eqref{fimiv7:speed} gives \eqref{fimiv7:Kbeta}; the phase
factor cancels. Since $a\asymp\log\beta$ and $p<L$, we may choose
$\beta_0$ so large that
\[
 \int_{\beta_0}^\infty N(a)\beta^{p-L}\,\frac{d\beta}{\beta}<\log 2.
\]
This excludes a first exit through $K_0/2$. Monotonicity excludes
an exit through $K_0$. For global existence set $\sigma(s)=\int_{s_0}^s A(t)\,dt$.
The exact parameter equations in $\sigma$ are those with phase factor one.
The bounds $c(\log\beta)\beta^{1-p}\le d\beta/d\sigma\le
C(\log\beta)\beta^{1-p}$ exclude finite-$\sigma$ escape and force
$\beta\to\infty$ on an infinite $\sigma$ interval. The compact bound on
$K$ holds in this variable as well. Since $A$ is bounded, finite $s$
gives finite $\sigma$, which proves the assertion. The identity
$2\log\lambda=\mathcal W+2h-B$ also gives
$-(\log\lambda)_s=aA-h_s=a+c$ for $c=2ab-h_s$, consistent with the
scale identity of \sref{coldtrajv5:raw}.
\end{proof}

The chart equations determine the velocity $e$. The central coefficients
$q_i=\psi_iU_{\rm aux}$ are the pairings of the evolving auxiliary field.
Their evolution equations in \cref{uc8:centralODE} control the weak mode
and identify the amplitude as one of the four selected coordinates.

\subsection{\texorpdfstring{The exact raw vector form retains $\mu E_{22}$}{The raw perturbation equation}}
\begin{lemma}[Exact raw vector equation]
\label{fimiv7:rawvector}
On the uncut physical region the raw perturbation $Z=(u,v)$ of
\sref{coldtrajv5:raw} satisfies
\begin{equation}\label{fimiv7:rawvec}
 Z_s=[\mathcal L_\beta+cD+\epsilon I-\mu E_{11}]Z
     +G_{\rm chart}+\mathcal N(Z),
\end{equation}
\[
 G_{\rm chart}=e(F_0-\dot S)+2\mu bF_0+cF_a+\epsilon(0,y_h),
 \qquad
 \mathcal N(Z)=\mathbf r\{\mathfrak R-E(u+fv)\}
 =\mathcal N_{\exp}(Z)+\mathcal L_h(Z),
\]
with $y_h=w_0-\mathcal W-2h$ and $\mathcal N_{\exp},\mathcal L_h$ as in
\sref{cutresv6:section}. Equivalently the operator correction to
$\mathcal L_\beta$ is $cD+(e+2b\mu)I+\mu E_{22}$.
For the uncut modal identity, suppose that $Z\in D(\mathcal L_\beta)$
and that \eqref{fimiv7:rawvec} holds in $X^2$.
Let $\psi(s)$ be a dual eigenvector of $\mathcal L_{\beta(s)}$
with eigenvalue $\lambda(s)$, differentiable along the chart, and write
$\dot\psi=\beta\partial_\beta\psi$. Then
\begin{equation}\label{fimiv7:modal}
 \frac{d}{ds}\psi(Z)=(\lambda+e+2b\mu)\psi(Z)+\mu\psi((0,v))
 +c\,\psi(DZ)+\psi(G_{\rm chart})+\psi(\mathcal N(Z))+e\dot\psi(Z).
\end{equation}
\end{lemma}
\begin{proof}
Write the fuel equation~\eqref{coldtrajv5:u} as
$u_s=(A_{\nu,a}+cD+\epsilon)u+e(f-\dot f)+2\mu bf+cDf-\mathfrak R$,
using $A_{\nu,a_{\rm eff}}=A_{\nu,a}+cD$. Add and subtract
$\mu u-E(u+fv)$: the fuel row of
$[\mathcal L_\beta+cD+\epsilon-\mu E_{11}]Z$ is
$(A_{\nu,a}+cD+\epsilon)u-E(u+fv)$, the fuel row of $G_{\rm chart}$ is
$e(f-\dot f)+2\mu bf+cDf$ because $F_{a,u}=Df$, and
$-\mathfrak R+E(u+fv)$ is the fuel row of $\mathcal N(Z)$. The
temperature equation~\eqref{coldtrajv5:v} is
$v_s=(A_{1,a}+cD+\epsilon)v+cF_{a,v}+\epsilon y_h-e\dot w_0+L\mathfrak R$;
the temperature row of $[\mathcal L_\beta+cD+\epsilon-\mu E_{11}]Z$ is
$(A_{1,a}+cD+\epsilon)v+LE(u+fv)$, that of $G_{\rm chart}$ is
$-e\dot w_0+cF_{a,v}+\epsilon y_h$, and
$L\{\mathfrak R-E(u+fv)\}$ is that of $\mathcal N(Z)$. Since
$\epsilon-\mu E_{11}=e+2b\mu+\mu(I-E_{11})=e+2b\mu+\mu E_{22}$, the
two descriptions of the correction agree. Pairing
\eqref{fimiv7:rawvec} with $\psi$ and using
$\psi(\mathcal L_\beta Z)=\lambda\psi(Z)$ and
$\partial_s[\psi(Z)]=\psi(Z_s)+e\dot\psi(Z)$ gives \eqref{fimiv7:modal}.
\end{proof}

The term $\mu E_{22}U$ and the corresponding terms $\mu\psi_i((0,v))$
of the modal equations must be retained; \eqref{fimiv7:modal} contains
them. The localized equation in \sref{cutresv6:section} has the same form
(\sref{cutresv6:identity} retains $-\mu E_{11}V$ in the $\epsilon I$
convention); all equations below are derived from it.

The operator bounds used below are the frozen kernel theorems
\sref{filteredkernelv4:theorem}, \sref{artificialv4:fullkernel},
\sref{ambientkernelv4:theorem}, \sref{pairmeasurev4:lemma}, the
pinned-column estimate in \sref{centralpinv4:theorem}, and the pinned
derivative bound in \sref{filteredprepv6:pinned}, each with its stated
hypotheses. No resolvent norm is inferred from spectral distance. Of
the weak eigenvalue $\lambda_s=-a^4/((1-\nu)P)(1+o(1))$
(\sref{frozenallv4:five}) only the sign and the order are used. The pin
is the smooth moving pin; its parameter derivative is bounded
in Lemma~\ref{fimiv7:pinderivative} from its definition.

\section{The nonlinear source estimates}
\label{fimiv7:nonlinear}

We estimate the nonlinear reaction density for use in \sref{trajsourcev6:theorem}.
Fix one time
on the chart. Let $\chi=\chi(\lambda x)$ be the fixed smooth physical
cutoff, $\mathcal F=f+u\ge0$ the actual scaled fuel, $d=w_f-w_0\ge0$
the pocket depth, $y_h=A_0-d$ with $A_0=w_f-\mathcal W-2h$, and
\[
 R_{\rm nl}=E\{(f+u)e^{v+Q_B(y_h+v)}-f-u-fv\},\qquad
 h_\chi=\chi\sqrt E\,\{(f+u)e^{v+Q_B(y_h+v)}-f-u-fv\},
\]
so that $\chi\mathbf rR_{\rm nl}=C_rh_\chi$ exactly. Choose a cold cut
$\zeta<1$ and a hot value cut $b_h>1$ with the logarithmic strip
$[\zeta,b_h]$ inside the stipulated wider strip; the suppression orders
$S_0$, $J$ are fixed first, then the cuts. Write $\delta=N_\delta(a)\Delta$
for the exterior barrier. On $[0,b_h]$ use
$\delta_c=N_{\rm cold}(a)\Delta$ with $N_{\rm cold}$ fixed large enough
that {\rm(N1)}, {\rm(N2)} give $|v|\le\delta_c(1+d)$.
We have $\delta_c\log P=o(1)$ since $p>1$.

\subsection*{Regional inputs}
\begin{itemize}
\item[(N1)] Cold, $0\le x\le\zeta$: $|v|\le N(a)\Delta(1+d)$, $d\le N(a)P$,
 $\sup m_\nu|u_x|\le N(a)\mu P\Delta$, $E\le P^{-S_0}$ with $S_0\ge4$.
 (\sref{coldtrajv5:depth}; the weighted first-derivative estimate in the
 proof of \sref{coldgradv5:physical}, before multiplication by $x$.)
\item[(N2)] Strip, $\zeta\le x\le b_h$: $|u|+|v|\le N(a)\Delta$,
 $|{\rm strip}|\le N(a)/P$, $m\le N(a)/P$, $E\le CP^2$, $f\le N(a)$.
 (The stipulated strip values of (H2) and the profile bounds.)
\item[(N3)] Hot, $b_h\le x\le2R/\lambda$: $0\le\mathcal F\le\overline F$,
 $f\le\overline F$, with
 $\overline F=C_*a\delta^2P^{-J}E_0^{-1}(b_h/x)^{1/2}$,
 $E_0=E\,e^{Q_B(y_h)}\ge E$, $cP^2x^{-2}\le E\le CP^2x^{-2}$,
 $-N(a)\delta(x/b_h)^{1/2}\le v\le2\delta$, and the physical cap
 $T\ge0$. (The hot fuel and temperature comparisons of (H2),
 \sref{hotfuelgradv5:referencesubtraction}, \sref{hottempv5:reserve}.)
\item[(N4)] Depth observation: for fixed $j,c\ge0$ and any fixed $H$,
 $\omega_{j,c}:=1_{\operatorname{supp}\chi}\sqrt E\,e^{Q_B(y_h)}(1+d)^je^{c\delta_c d}
 \le N_H(a)\sqrt E+P^{-H}$. (\sref{depthobsv4:upgrade} with $\delta_c$ in
 place of its small parameter; the hypotheses $|A_0|\le N(a)$,
 $e^{w_f/2}\le N(a)P$, $y_h\ge-B$ on $\operatorname{supp}\chi$ are the
 verified scalar-depth inputs.)
\item[(N5)] Reference fuel: $\|f\|_X\le N(a)P$, $\|\sqrt Ef\|_X\le N(a)$,
 and on $\operatorname{supp}\chi\cap\{x\le b_h\}$,
 $|y_h+v|/B\le N(a)(1+d)/B=o(1)$.
\end{itemize}
In (N5) the first bound is Gaussian integration of $f\le C\beta$ on
$[0,\zeta]$, $f\le N(a)$ on the strip and the hot suppression of $f$;
the second follows from the exact zero-flux identity
$\int_0^\infty Efm_\nu=\mu\int_0^\infty fm_\nu$, the flux bound
$|m_\nu f'|\le N(a)\mu P$ integrated over a logarithmic interval
around $x=1$ (length $N(a)/P$, $m_\nu^{-1}\le N(a)P^L$,
$\mu P^L\le N(a)$), and the hot suppression; the third is
$d\le N(a)P$ and $B/(N(a)P)\to\infty$.

\begin{theorem}[Same-profile burning density]
\label{fimiv7:burningdensity}
Under {\rm(N1)--(N5)},
\begin{align}
 \|\chi u\|_X&\le N(a)P\Delta, \label{fimiv7:coarsefuel}\\
 \|\sqrt E\,\chi u\|_X&\le N(a)\Delta, \label{fimiv7:weightedfuel}\\
 \|h_\chi\|_X&\le N(a)\bigl(\Delta^2+B^{-1}\bigr), \label{fimiv7:hnorm}\\
 |h_\chi(x)|&\le N(a)P^2\bigl(\Delta^2+B^{-1}\bigr)(1+x)
 \qquad(x\ge0). \label{fimiv7:henvelope}
\end{align}
\end{theorem}
\begin{proof}
\emph{Coarse fuel.} For $0\le x\le\zeta$, (N1) and the strip value at
$\zeta$ give
$|u(x)|\le|u(\zeta)|+N\mu P\Delta\int_x^\zeta m_\nu^{-1}
 \le N\Delta+N\mu P\Delta\cdot N P^L\le NP\Delta$,
using $\int_0^\zeta m_\nu^{-1}\le N(a)P^L$ and $\mu P^L\le N(a)$. On
the strip $|u|\le N\Delta$. On the hot cutoff
$|u|\le\mathcal F+f\le2\overline F\le N\delta^2P^{-J-2}x^{3/2}$ by
(N3) and $E_0\ge E\ge cP^2x^{-2}$. Gaussian integration of these three
envelopes gives \eqref{fimiv7:coarsefuel}.

\emph{Weighted fuel.} Cold: $E\le P^{-S_0}$ and the coarse bound give a
contribution $NP^{1-S_0/2}\Delta\le N\Delta$. Strip: $|u|\le N\Delta$ and
$\int_{\rm strip}Em\,dx\le CP^2\cdot(N/P)(N/P)\le N$, so the strip
contributes $N\Delta$; this uses the strip length and weight, not a
pointwise $P$. Hot: $\sqrt E|u|\le2\sqrt E\,\overline F\le
N\delta^2P^{-J-1}x^{1/2}$, whose $X$ norm over $[b_h,\infty)$ is at most
$N\delta^2P^{-J-3/2}\le N\Delta$ because $\int_{b_h}^\infty xm\,dx\le
m(b_h)/a\le N/P$. This is \eqref{fimiv7:weightedfuel}, on the full
cutoff including the annulus.

\emph{Cold and strip remainder.} On $[0,b_h]$, (N5) gives
$|y_h+v|/B=o(1)$. Since $Q_B(z)=B[(1+z/(\rho B))^\rho-1]-z$ is convex on $z\ge-\rho B$
with $Q_B(0)=Q_B'(0)=0$ and $Q_B'(z)=(1+z/(\rho B))^{\rho-1}-1$, one has
$Q_B\ge0$ and, on $|z|\le o(1)B$,
$0\le Q_B(z)\le Cz^2/B\le N(a)B^{-1}(1+d)^2$ for $z=y_h+v$. Put
$g(v)=v+Q_B(y_h+v)-Q_B(y_h)$; then $g'(t)=(1+(y_h+t)/(\rho B))^{\rho-1}
\in[0,2]$ on the segment between $0$ and $v$, so $|g(v)|\le2|v|\le
2\delta_c(1+d)$ and
\[
 e^{v+Q_B(y_h+v)}\le e^{Q_B(y_h)}e^{2\delta_c(1+d)}.
\]
The exact decomposition
\[
 (f+u)e^{v+Q_B(z)}-f-u-fv
 =u(e^v-1)+f(e^v-1-v)+(f+u)e^v\bigl(e^{Q_B(z)}-1\bigr)
\]
with $|e^v-1|\le|v|e^{|v|}$, $|e^v-1-v|\le Cv^2e^{|v|}$,
$0\le e^{Q}-1\le Qe^{Q}$ and $Q_B(y_h)\ge0$ gives
\begin{equation}\label{fimiv7:taylor}
 |h_\chi|\le N\chi\sqrt E\,e^{Q_B(y_h)}e^{2\delta_c(1+d)}
 \Bigl\{\Delta(1+d)|u|+\Delta^2(1+d)^2f+B^{-1}(1+d)^2(f+|u|)\Bigr\}
\end{equation}
on $[0,b_h]$. Taking the $X$ norm, (N4) with $j\in\{1,2\}$,
\eqref{fimiv7:weightedfuel}, \eqref{fimiv7:coarsefuel} and (N5) give
$\|\omega_{j,c}\chi u\|_X\le N_H\|\sqrt E\chi u\|_X+P^{-H}\|\chi u\|_X
\le N\Delta$ for $H\ge2$, and $\|\omega_{j,c}\chi f\|_X\le N$; hence
$\|1_{[0,b_h]}h_\chi\|_X\le N(\Delta^2+B^{-1}(1+\Delta))$.

\emph{Hot remainder.} On $[b_h,2R/\lambda]$ write exactly
$h_\chi=\chi\sqrt E\{\mathcal F(e^{v+Q_B(y_h+v)}-1)-fv\}$. With
$T=\Theta+(y_h+v)/q$ and $T_{\rm ref}=\Theta+y_h/q$,
$e^{g(v)}=e^{T^\rho-T_{\rm ref}^\rho}$; for $v\le0$ this is $\le1$, and
for $0\le v\le2\delta$ we have $T\le\Theta+(A_0+2\delta)/q\le C\Theta$ since $y_h=A_0-d$.
Thus $T^\rho-T_{\rm ref}^\rho\le\rho T^{\rho-1}v/q\le C\delta$ in the latter case by $q=\rho\Theta^{\rho-1}$.
In either case $e^{g(v)}\le C$. Hence
$\sqrt E\,\mathcal Fe^{v+Q_B(y_h+v)}=E_0e^{g(v)}\mathcal F/\sqrt E
\le CE_0\overline F/\sqrt E\le N\delta^2P^{-J-1}x^{1/2}$, and the same
bound holds for $\sqrt E\mathcal F$ because $E_0\ge E$. For the last
term, $\sqrt Ef|v|\le\sqrt E\,\overline F\,N\delta(x/b_h)^{1/2}
\le N\delta^3P^{-J-1}x$. Therefore
$|1_{\rm hot}h_\chi|\le N\delta^2P^{-J-1}(x^{1/2}+\delta x)$ and
$\|1_{\rm hot}h_\chi\|_X\le N\delta^2P^{-J-3/2}$. No Taylor expansion in
$v$ is used on the hot region, where $v$ may be large and negative.
Adding the two regions proves \eqref{fimiv7:hnorm}.

\emph{Envelope.} On $[0,b_h]$ use \eqref{fimiv7:taylor} with
$|u|\le NP\Delta$, $f\le NP$: since $\sqrt E=e^{w_f/2}e^{-d/2}\le NPe^{-d/2}$
and $Q_B(y_h)\le N(1+d)^2/B=o(d)+O(1)$, the prefactor is at most
$NPe^{-d/4}$ and every fixed power of $(1+d)$ is absorbed, giving
$|h_\chi|\le NP^2(\Delta^2+B^{-1})$. On the hot region
$N\delta^2P^{-J-1}(x^{1/2}+\delta x)\le N(\Delta^2+B^{-1})(1+x)$.
Outside $\operatorname{supp}\chi$ the density vanishes. This is
\eqref{fimiv7:henvelope}.
\end{proof}

\begin{corollary}[The nonlinear source along a trajectory]
\label{fimiv7:allpairinterface}
Let $\mathcal A(a):=M_0(a)^2\beta(a)^{2-2p}+(\rho K_+)^p\beta(a)^{-p}$,
where $\beta(a)$ is the inverse of the family map $a(\beta)$. Then
$\mathcal A$ has bounded logarithmic $a$-derivative,
$\Delta^2+B^{-1}\le\mathcal A(a)$ on the chart, and along any chart
interval on which {\rm(N1)--(N5)} hold at every time the density
$h_t=h_\chi(t)$ satisfies the burning input hypotheses
\sref{trajsourcev6:burninputs} with $M=2$, $m=1$. Consequently, for
every fixed $q\ge0$ and the frozen filtered and ambient kernels of the
output profile $s$,
\begin{equation}\label{fimiv7:nonlinearcost}
 \int_I|s-t|^qe^{\sigma a_s|s-t|}
 \Bigl(\|K_s(s-t)C_{r,t}h_t\|_{\mathcal Y_s}
 +\|K^W_s(s-t)C_{r,t}h_t\|_{X_s^2}\Bigr)dt
 \le\frac{N_q(a_s)}{a_s^q}\bigl(\Delta_s^2+B_s^{-1}\bigr).
\end{equation}
Furthermore the nonlinear source of the localized equation
\sref{cutresv6:evolution} is exactly
\begin{equation}\label{fimiv7:nonlinearsplit}
 \mathcal N_{\exp}(V)+\chi\mathcal L_h(V)
 =C_rh_\chi
 -\bigl[\chi\mathcal N_{\exp}(Z)-\mathcal N_{\exp}(V)\bigr]
 -\chi\bigl[\mathcal L_h(Z)-\mathcal L_h(V)\bigr],
\end{equation}
where the two brackets are the annulus terms of
\sref{cutresv6:residual} and are included in the bound
\sref{cutresv6:smallbound}.
\end{corollary}
\begin{proof}
$\beta\mapsto a$ has $\dot a=\beta\,da/d\beta\in[c,C]$ for the actual
family, so $d\log\mathcal A/da$ is bounded. Since $K\le K_+$,
$B^{-1}=(\rho K/\beta)^p\le(\rho K_+)^p\beta^{-p}$. The input bounds
are \eqref{fimiv7:hnorm} and \eqref{fimiv7:henvelope}; the ratio
satisfies $1\le\mathcal A(a_t)/(\Delta_t^2+B_t^{-1})\le(2K_+/K_-)^p$ because $K_t\in[K_-/2,K_+]$. The
estimate in \sref{trajsourcev6:theorem} then gives
\eqref{fimiv7:nonlinearcost}; its proof supplies the coefficient
$\sqrt{E_t/E_s}$ through the
pointwise bound $|\partial_b\log E_b|\le N(a_b)P_b$ and the primitive
estimate $|b_t-b_s|\le N(a_s)P_s^{-p}|t-s|$, which costs a spare part
of the burning kernel's exponential margin because $p>1$. Identity
\eqref{fimiv7:nonlinearsplit} is $\chi\mathbf rR_{\rm nl}=
\chi[\mathcal N_{\exp}(Z)+\mathcal L_h(Z)]$ rearranged.
Writing $\mathcal N_V=\mathcal N_{\exp}(V)+\chi_s\mathcal L_h(V)$
as in Section~\ref{fimiv7:problem}, the sum of source rows A2 and A9 in
Table~\ref{fimiv7:tab-sources} has the exact form
\begin{align*}
 \mathcal N_V+\mathcal I_{\rm cut}
 &= C_r h_\chi-\mathsf d(\chi_s''Z+2\chi_s'Z_x)\\
 &\quad -(1-\chi_s)\{cF_a+2\mu bF_0+R_{\rm geo}-2\epsilon hJ_T\},
 \qquad \mathsf d=\operatorname{diag}(\nu,1).
\end{align*}
Indeed the two differences in \eqref{fimiv7:nonlinearsplit} enter
\sref{cutresv6:residual} with opposite signs. Thus the only nonlinear
source in their sum is the burning density just estimated. The term
involving \(2\mu bF_0\) in this sum is supported outside the inner
physical cutoff.
\end{proof}

Two remarks. First, the central static burning rows
$|\psi_{\rm amp}(C_rh)|\le N(a)\mu\|h\|_X$ and
$|\psi_s(C_rh)|\le N(a)P^{-1}\|h\|_X$ (\sref{directv4:cor:239}, whose
hypotheses hold for the constructed family by \sref{directv4:actual})
make the central impulse part of the
nonlinear source cost $N(a)P^{-1}\cdot P^{-1}(\Delta^2+B^{-1})$,
smaller than \eqref{fimiv7:nonlinearcost}. Second, since $p<2$,
$B^{-1}/\Delta^2\le N(a)\beta^{p-2}\to0$; the law term is retained
explicitly because it is not quadratic in $(u,v)$.

\section{The exact augmented problem on a chart interval}
\label{fimiv7:problem}

\subsection{Unknowns, gauge, and the exact phase equation}
On $[s_0,S]$ the unknowns are the chart parameters $(\beta,K,h)$ and
the raw field $Z$. From them, at each time, with the current profile's
columns, rows and pin,
\[
 V=\chi_sZ,\qquad U=V+bF_a,\qquad q_i=\psi_iU,\qquad
 R=QU,\qquad W=R-kF_a,\qquad i\in\{s,{\rm amp}\},
\]
where $k$ is the filter variable with $k'=P(\ell R-k)$. The gauge
(H3) determines $b$ algebraically, $b=(k+\sigma V)/\delta_G$, hence
$h=\frac12\log(1+2b)$ and $A=1+2b$. The exact identity
\sref{filteredprepv6:identity} becomes $W=V-\sum_iq_i\chi_i$, and
\sref{filteredprepv6:filter} gives $k'=P\ell W=P\ell V$. The velocity
$e$ is given by \eqref{fimiv7:speed}, and $K'=-A\mu K$.
Differentiating the gauge constraint determines the phase velocity $h_s$
and hence $c=2ab-h_s$.

Write the localized equation~\eqref{cutresv6:evolution} as
\begin{equation}\label{fimiv7:Uequation}
 U_s=(\mathcal L_\beta+\epsilon I)U+\mathcal G_U,\qquad
 \mathcal G_U=cDV+\mathcal N_V+R_{\rm geo}-2\epsilon hJ_T
 -\mu E_{11}V+be\dot F_a+b(2h_s-\epsilon)F_a+\mathcal I_{\rm cut},
\end{equation}
with $\mathcal N_V:=\mathcal N_{\exp}(V)+\chi_s\mathcal L_h(V)$,
$R_{\rm geo}-2\epsilon hJ_T=e(F_0-\dot S)+\epsilon(0,y_h)$, and
$\mathcal I_{\rm cut}$ the full residual \sref{cutresv6:residual}.

\begin{lemma}[Exact phase equation]
\label{fimiv7:phase}
Under {\rm(H3)}, with $\sigma=\sum_ic_i\psi_i$,
$\dot\sigma=\sum_i(\dot c_i\psi_i+c_i\dot\psi_i)$ (physical derivatives
as in \sref{centralgraphv4:rows}), and $\delta_G=1-\sigma F_a$,
\begin{equation}\label{fimiv7:bs}
 b_s=k_s+\sum_ic_i(\lambda_i+\epsilon)q_i+\sigma(\mathcal G_U)
     +e\,\dot\sigma(U),
\end{equation}
and consequently, with $b_s=Ah_s$ and $c=2ab-h_s$,
\begin{equation}\label{fimiv7:hs}
 h_s\bigl[A+\sigma(DV)-2b(1-\delta_G)\bigr]=\mathfrak h,
\end{equation}
\begin{multline*}
 \mathfrak h=k_s+\sum_ic_i(\lambda_i+\epsilon)q_i+2ab\,\sigma(DV)
 +\sigma\bigl(\mathcal N_V+e(F_0-\dot S)+\epsilon(0,y_h)-\mu E_{11}V
 +\mathcal I_{\rm cut}\bigr)\\
 +be\,\sigma(\dot F_a)-b\epsilon(1-\delta_G)
 +e\,\dot\sigma(U).
\end{multline*}
This relation is implicit since $\mathcal I_{\rm cut}$ contains
$-c(1-\chi_s)F_a$. We isolate this term in \eqref{rc9:phaseeq}.
Under {\rm(H1)--(H3)} and \eqref{fimiv7:tube},
\begin{equation}\label{fimiv7:hsbound}
 |h_s|\le N(a)C_Z\Delta+o(1)\,(C_D+Q_*+K)\Delta+N(a)(e+\mu),
 \qquad |c|\le2a|b|+|h_s|,
\end{equation}
where the $o(1)$ and the polynomials are independent of $S$. Moreover
$|b|\le K_b\Delta$ with $K_b:=K+N(a)Q_*$, and $|c|+|h_s|\le N(a)\varsigma$ with
$\varsigma:=(C_Z+K_b+C_D)\Delta+\epsilon$.
\end{lemma}
\begin{proof}
Differentiate $b\delta_G=k+\sigma V$:
$b_s\delta_G+be\dot\delta_G=k_s+\sigma(V_s)+e\dot\sigma(V)$, with
$\dot\delta_G=-\dot\sigma(F_a)-\sigma(\dot F_a)$. From $U=V+bF_a$,
$V_s=U_s-b_sF_a-be\dot F_a$, and \eqref{fimiv7:Uequation} gives
$\sigma(V_s)=\sum_ic_i(\lambda_i+\epsilon)q_i+\sigma(\mathcal G_U)
-b_s(1-\delta_G)-be\sigma(\dot F_a)$, because
$\psi_i(\mathcal L_\beta U)=\lambda_iq_i$ and $\sigma F_a=1-\delta_G$.
Collecting $b_s$ on the left, the coefficient is
$\delta_G+1-\delta_G=1$; the two terms $\pm be\sigma(\dot F_a)$ cancel
and $be\dot\sigma(F_a)+e\dot\sigma(V)=e\dot\sigma(U)$. This is
\eqref{fimiv7:bs}. Expanding $\sigma(\mathcal G_U)$ with
$\sigma F_a=1-\delta_G$, substituting $c=2ab-h_s$ in $c\,\sigma(DV)$ and
$b_s=Ah_s$, and moving the $h_s$ terms to the left gives
\eqref{fimiv7:hs}.

For the bound: $|c_i|\le N/P$ and $\|\psi_i\|_{(X^2)^*}\le N$ by
\sref{pinmodesv4:c} and \sref{centralspacev4:section};
$|k_s|=P|\ell W|\le N\sup_{\rm pin}|W_v|\le NC_Z\Delta$ by
\sref{highv4:pinbounds}; $|\lambda_i|\le N/P$ gives
$|\sum c_i(\lambda_i+\epsilon)q_i|\le N(P^{-1}+\epsilon)Q_*\Delta$;
$\|DV\|_{X^2}\le\|DW\|_{X^2}+\sum|q_i|\|D\chi_i\|_{X^2}
\le N(C_D+Q_*)\sqrt P\Delta$ by (T1), (T5) and
\sref{filteredprepv6:pinnedgaussian}, so
$2a|b||\sigma(DV)|\le N(C_D+Q_*)\Delta^2$;
$|\sigma(\mathcal N_V)|\le(N/P)[NP^{-1}\|h_\chi\|_X+NP^{-H}]
\le N(\Delta^2+B^{-1})/P^2$ by the central burning rows and
\eqref{fimiv7:nonlinearsplit}, \sref{cutresv6:smallbound};
$|\sigma(e(F_0-\dot S)+\epsilon(0,y_h))|\le(N/P)N(e+\epsilon)NP
=N(e+\mu)$ by Lemma~\ref{fimiv7:P32}; $\mu|\sigma(E_{11}V)|\le N\mu\Delta$;
$|\sigma(\mathcal I_{\rm cut})|\le NP^{-H-1}$;
$|be\sigma(\dot F_a)|\le N\Delta e(N/P)NP^{3/2}=Ne\sqrt P\Delta$ by
\sref{geomprepv4:prepared}; $|b\epsilon(1-\delta_G)|\le N\mu\epsilon\Delta$
by \sref{filteredprepv6:compatibility}; and
$e|\dot\sigma(U)|\le e\|\dot\sigma\|_{(X^2)^*}(\|V\|_{X^2}+|b|\|F_a\|_{X^2})
\le e(N/P)NP\Delta=Ne\Delta$ by \sref{pinmodesv4:sigma} and
\sref{filteredprepv6:rawbound}. The bracket in \eqref{fimiv7:hs} is
$A+O(N(C_D+Q_*)\Delta/\sqrt P)+O(N\mu\Delta)\ge1/2$. Since
$e\sqrt P/\Delta$, $\Delta$, $\mu$ and $(e+\mu)/\Delta$ are $o(1)$
under (H1) (recall $e\le N\beta^{-p}$, $\Delta=M_0\beta^{1-p}$), this
proves \eqref{fimiv7:hsbound}. Finally $b=k+\sum_ic_iq_i$ by {\rm(H3)}, so that
$|b|\le K\Delta+N(a)P^{-1}\cdot Q_*P\Delta$ by {\rm(T4)}, {\rm(T5)}; and
$|c|\le2a|b|+|h_s|$, $o(1)(Q_*+K)\le K_b$ and $e+\mu\le2\epsilon$ (because
$\epsilon=e+A\mu$ with $A\ge\frac12$) give the last assertion.
\end{proof}

Thus the phase velocity is slaved to the pin value of $W$ and to the
modal coefficients; the gauge bound $|c|\le N(a)\Delta$ of (H1) is
reproduced by the tube with a polynomial constant whenever (T2), (T4),
(T5) hold with polynomial constants. This is the phase half of
persistence and it costs no moving inverse. The strip half is (T2).

\begin{lemma}[Parameter derivative of the compact pin]
\label{fimiv7:pinderivative}
Let $\ell$ be the pin of \sref{highv4:coefficients},
$\ell U=I_\omega(U)/I_\omega(F_a)$ with
$I_\omega(U)=\int_0^\infty\omega(c_0+P(x-1))U_v(x)\,dx$, $\omega$ a
fixed smooth function supported in $(-1,1)$, and let
$|I_\omega(F_a)|\ge|d_0|/2$ (true for large $\beta$). Suppose
$\sup_{|c_0+P(x-1)|\le1}|\dot F_{a,v}|\le N(a)P^{1+\theta}$ for some
$\theta\in\{0,1\}$. Then for every $U$ with $U_v$ continuous on the pin,
\begin{equation}\label{fimiv7:pindot}
 \bigl|(P\ell)^{\boldsymbol\cdot}\,U\bigr|
 \le N(a)P^{\theta}\sup_{|c_0+P(x-1)|\le1}|U_v|,
\end{equation}
where $(P\ell)^{\boldsymbol\cdot}U=\beta\partial_\beta[P_\beta\ell_\beta U]$
at fixed $U$. For the constructed reference family, \eqref{fimiv7:pindot}
holds with $\theta=0$.
\end{lemma}
\begin{proof}
$\dot I_\omega(U)=\int\omega'(\eta)\dot P(x-1)U_v\,dx$ with
$|\dot P(x-1)|=(\dot P/P)|\eta-c_0|\le C$ on $\operatorname{supp}\omega$,
so $|\dot I_\omega(U)|\le(C/P)\sup_{\rm pin}|U_v|$. Likewise
$|\dot I_\omega(F_a)|\le(C/P)\sup_{\rm pin}|F_{a,v}|+(C/P)\sup_{\rm pin}|\dot F_{a,v}|
\le C+N(a)P^\theta$, using $|F_{a,v}|\le CP$ on the pin. Then
$(P\ell U)^{\boldsymbol\cdot}=\dot P\,\ell U+P[\dot I_\omega(U)I_\omega(F_a)
-I_\omega(U)\dot I_\omega(F_a)]/I_\omega(F_a)^2$, and
$|\dot P|\le CP$, $|I_\omega(U)|\le(C/P)\sup_{\rm pin}|U_v|$ give
\eqref{fimiv7:pindot}. Here $\dot P$ is the derivative of the
differentiable scale $P_b=P_*(a)$ and $\dot a$ is bounded.
For this family the change of variables to the fixed inner coordinate
in \sref{pinparamv4:localrow} gives
$|\ell U|+|\dot\ell U|\le N(a)P^{-1}\sup_{\rm pin}|U_v|$.
Applying the product rule to $P\ell$ proves the last assertion.
\end{proof}

\subsection{Exact projected, filtered and divided equations}
\begin{lemma}[Exact projected evolution]
\label{fimiv7:projected}
With $\dot\phi_i,\dot\psi_i$ the physical parameter derivatives of the
central columns and rows, $M_i=Q\dot\phi_i$, and
$\mathcal G_U$ as in \eqref{fimiv7:Uequation},
\begin{align}
 R'&=(\mathcal L_\beta+\epsilon)R+Q\mathcal G_U
    -e\sum_i\phi_i\,\dot\psi_i(R)-e\sum_iq_iM_i,
    \label{fimiv7:Req}\\
 k'&=P(\ell R-k)=P\ell W .\label{fimiv7:keq}
\end{align}
Define $J>0$ by $J(s_0)=1$ and $J'/J=\epsilon$ and put $\bar R=R/J$, $\bar k=k/J$,
$\bar W=\bar R-\bar kF_a$, $H=J^{-1}[Q\mathcal G_U-e\sum\phi_i\dot\psi_i(R)
-e\sum q_iM_i]$. Then
\begin{equation}\label{fimiv7:divided}
 \bar R'=\mathcal A\bar R+H,\qquad
 \bar k'=P\ell\bar W-\epsilon\bar k,\qquad
 \mathcal A=\mathcal LQ-a\Pi,
\end{equation}
with every operator at the current parameter.
\end{lemma}
\begin{proof}
$R'=QU_s+(\partial_sQ)U$ and $Q\mathcal L_\beta=\mathcal L_\beta Q$
give $R'=(\mathcal L_\beta+\epsilon)R+Q\mathcal G_U+(\partial_sQ)U$.
Since $Q^2=Q$, $\partial_sQ=(\partial_sQ)Q+Q(\partial_sQ)$, hence
$Q(\partial_sQ)Q=0$ and $(\partial_sQ)Q=\Pi(\partial_sQ)Q$. With
$\partial_sQ=-e\dot\Pi$, $\dot\Pi=\sum_i(\dot\phi_i\psi_i+\phi_i\dot\psi_i)$
and $\psi_i(R)=0$: $(\partial_sQ)R=-e\Pi\dot\Pi R=-e\sum_i\phi_i\dot\psi_i(R)$.
For $\Pi U=\sum_jq_j\phi_j$: $(\partial_sQ)\phi_j=Q(\partial_sQ)\phi_j
=-eQ\dot\Pi\phi_j=-eQ\dot\phi_j$, using $Q\phi_i=0$ and
$\psi_i(\phi_j)=\delta_{ij}$. Adding gives \eqref{fimiv7:Req}. The
filter equation is (H3) with $\ell F_a=1$. Finally
$\mathcal A\bar R=\mathcal L\bar R$ because $\Pi\bar R=0$, and dividing
\eqref{fimiv7:Req}--\eqref{fimiv7:keq} by $J$ gives
\eqref{fimiv7:divided}.
\end{proof}

No estimate was used. The term $-e\sum\phi_i\dot\psi_i(R)$ is the
exact form of $(\partial_sQ)R$ and lies in the central range; the term
$-e\sum q_iM_i$ is the exact form of $(\partial_sQ)\Pi U$ and lies in
the $Q$ range. Neither uses a derivative of $q_i$. After division by
$J$ there is no separate $\epsilon\bar W$ source; the common scalar has
been removed and only the correlated pair term $-\epsilon\bar k$ in the
filter equation remains.

\subsection{The frozen augmented operator and its spectral data}
At the output parameter $s$ define on pairs $(W,k)$
\begin{equation}\label{fimiv7:Bs}
 B_s(W,k)=\bigl(\mathcal A_s(W+kF_s)-F_sP_s\ell_sW,\;P_s\ell_sW\bigr),
\end{equation}
so that $(W,k)\mapsto(R,k)=(W+kF_s,k)$ conjugates $B_s$ to the
block-triangular operator $\mathfrak B_s(R,k)=(\mathcal A_sR,\,P_s(\ell_sR-k))$.
For a field source $(g,0)$ the frozen system
$(W,k)'=B_s(W,k)+(g,0)$ is exactly the artificial filtered system of
\sref{artificialv4:section} with $\varpi=P_s$, whose resolvent on the
imaginary axis is the three-component multiplier
$\mathcal M(z)g=(W_g,k_g,zk_g)$ of \sref{filteredkernelv4:section} with
$R_Q$ replaced by $R_{\mathcal A}$ (\sref{artificialv4:fullkernel}). For
a pair source $(-F_sj,j)$ it is the system of \sref{pairmeasurev4:section}.

\begin{lemma}[Spectral data of $B_s$]
\label{fimiv7:spectral}
The spectrum of $B_s$ on $X_s^2\times\mathbb C$ is
$\sigma(\mathcal A_s)\cup\{-P_s\}$, where
$\sigma(\mathcal A_s)=(\sigma(\mathcal L_s)\setminus\{\lambda_s,\lambda_{\rm amp}\})
\cup\{-a_s\}$. By \sref{frozenallv4:five} its part in
$\operatorname{Re}z\ge-a_s/32$ consists of the three simple positive
eigenvalues
$\lambda_1\sim a_s$, $\lambda_2\sim2a_s$, $\lambda_{\rm f}\sim\Omega_1P_s^2$;
the rest of the spectrum, which contains the artificial eigenvalue
$-a_s$ (acting on the two-dimensional central range) and $-P_s$, lies in
$\operatorname{Re}z<-a_s/32$.
For $j\in\{1,2,{\rm f}\}$, with $\phi_j,\psi_j$ the eigenvector and dual
row of $\mathcal L_s$ normalized by $\psi_j\phi_j=1$,
\begin{equation}\label{fimiv7:eigvec}
 \Phi_j=(\phi_j-k_jF_s,\;k_j),\qquad k_j=\frac{P_s\ell_s\phi_j}{\lambda_j+P_s},
 \qquad \Psi_j(W,k)=\psi_j(W+kF_s),
\end{equation}
are a right eigenvector and left eigenrow of $B_s$ for $\lambda_j$ with
$\Psi_j\Phi_j=1$. The eigenvalue $-P_s$ has eigenvector $(-F_s,1)$; the
artificial eigenvalue $-a_s$ has eigenvectors
$(\phi_i-k_iF_s,k_i)$, $k_i=P_s\ell_s\phi_i/(P_s-a_s)$, $i\in\{s,{\rm amp}\}$.
The unstable projection is $P_s^+=\sum_j\Phi_j\Psi_j$ and
$P_s^-=I-P_s^+$. The augmented coordinates satisfy
\begin{equation}\label{fimiv7:coordinates}
 \Psi_j(W,k)=\psi_j(W)+k\,\psi_j(F_s),\qquad
 \Phi_j=\Bigl(\chi_j+\frac{\lambda_j}{\lambda_j+P_s}(\ell_s\phi_j)F_s,\;k_j\Bigr),
 \quad \chi_j:=\phi_j-(\ell_s\phi_j)F_s,
\end{equation}
and the $k'$ component of $\Phi_j$ is $\lambda_jk_j$.
\end{lemma}
\begin{proof}
In the $(R,k)$ coordinates $\mathfrak B_s$ is triangular with diagonal
blocks $\mathcal A_s$ and $-P_s$; this gives the spectrum, and $(0,1)$
is an eigenvector of $\mathfrak B_s$ for $-P_s$. (Whether $-P_s$ also
belongs to $\sigma(\mathcal A_s)$ is immaterial: only the three unstable
eigenvalues, the eigenvector for $-P_s$ and the bound
$\operatorname{Re}z<-a_s/32$ for the rest of the spectrum are used.)
The eigenvector equation
$(\mathcal A_sR,P_s(\ell_sR-k))=\lambda(R,k)$ with $R=\phi_j$ gives
$k=P_s\ell_s\phi_j/(\lambda_j+P_s)$; the left eigenrow $(\psi,\kappa)$
satisfies $\kappa(-P_s)=\lambda\kappa$, so $\kappa=0$ and
$\psi\mathcal A_s=\lambda\psi$. Translating to $(W,k)$ and using
$\ell_sF_s=1$ gives \eqref{fimiv7:eigvec}--\eqref{fimiv7:coordinates}.
For $\mathcal A_s\phi_j=\lambda_j\phi_j$ we used $\Pi_s\phi_j=0$, which
holds since $\lambda_j\notin\{\lambda_s,\lambda_{\rm amp}\}$. The
artificial eigenvectors are the central columns with $\mathcal A_s\phi_i=-a_s\phi_i$.
\end{proof}

\subsection{The exact output-frozen equation}
\begin{lemma}[Finite-rank cancellation into the output central range]
\label{fimiv7:defect}
Let $t\mapsto(\bar W_t,\bar k_t)$ solve \eqref{fimiv7:divided} along the
chart and fix an output parameter $s$. Put
\begin{equation}\label{fimiv7:Est}
 E_{st}=(P_t\ell_t-P_s\ell_s)\bar W_t-\epsilon_t\bar k_t .
\end{equation}
Then exactly
\begin{equation}\label{fimiv7:frozeneq}
 (\bar W,\bar k)'(t)=B_s(\bar W_t,\bar k_t)+(H_t+J_{st},0)+(-F_sE_{st},E_{st}),
\end{equation}
with
\begin{align}
 J_{st}={}&(\mathcal L_t-\mathcal L_s)\bar W_t
 +\bar k_t\{2a_tF_t+2\mu_tF_t^0-2a_sF_s-2\mu_sF_s^0\}\nonumber\\
 &+(\mathcal L_s+a_s)\Pi_s\bigl[\bar R_t-\bar k_t(F_t-F_s)\bigr]
 -\bar k_te_t\dot F_t-(F_t-F_s)\bar k_t' .\label{fimiv7:J}
\end{align}
Moreover, for the raw field,
\begin{equation}\label{fimiv7:ambient}
 \bar R'=\mathcal A_s\bar R+H_t+(\mathcal L_t-\mathcal L_s)\bar R
         +(\mathcal L_s+a_s)\Pi_s\bar R .
\end{equation}
\end{lemma}
\begin{proof}
The $k$-component of \eqref{fimiv7:frozeneq} is \eqref{fimiv7:divided}
rewritten with $P_t\ell_t=P_s\ell_s+(P_t\ell_t-P_s\ell_s)$. For the field,
$\bar W'=\bar R'-\bar k'F_t-\bar k\,e_t\dot F_t$, so
\[
 J_{st}=\bar W'-\mathcal A_s(\bar W+\bar kF_s)+F_sP_s\ell_s\bar W-H_t+F_sE_{st}
 =(\mathcal A_t-\mathcal A_s)\bar R_t+\mathcal A_s\bar k_t(F_t-F_s)
   -\bar k_te_t\dot F_t-(F_t-F_s)\bar k_t',
\]
where we used $\bar W+\bar kF_s=\bar R-\bar k(F_t-F_s)$ and
$-(P_t\ell_t\bar W)F_t+\epsilon_t\bar kF_t+F_sP_s\ell_s\bar W+F_sE_{st}
=-(F_t-F_s)(P_t\ell_t\bar W-\epsilon_t\bar k)=-(F_t-F_s)\bar k'$.
Now $(\mathcal A_t-\mathcal A_s)\bar R+\mathcal A_s\bar k(F_t-F_s)
=(\mathcal A_t-\mathcal A_s)\bar W+\bar k(\mathcal A_tF_t-\mathcal A_sF_s)$,
and with $\mathcal A_j=\mathcal L_j-(\mathcal L_j+a_j)\Pi_j$ the
$t$-rank terms combine to $-(\mathcal L_t+a_t)\Pi_t(\bar W+\bar kF_t)
=-(\mathcal L_t+a_t)\Pi_t\bar R_t=0$, while the $s$-rank terms are
$(\mathcal L_s+a_s)\Pi_s(\bar W+\bar kF_s)=(\mathcal L_s+a_s)\Pi_s[\bar R-\bar k(F_t-F_s)]$.
The remaining $(\mathcal L_t-\mathcal L_s)\bar W+\bar k(\mathcal L_tF_t-\mathcal L_sF_s)$
with $\mathcal L_jF_j=2a_jF_j+2\mu_jF^0_j$ gives \eqref{fimiv7:J}.
For \eqref{fimiv7:ambient}, $\mathcal A_t\bar R=\mathcal L_t\bar R$
since $\Pi_t\bar R=0$, and $\mathcal L_t\bar R=\mathcal A_s\bar R
+(\mathcal L_t-\mathcal L_s)\bar R+(\mathcal L_s+a_s)\Pi_s\bar R$.
\end{proof}

The identity \eqref{fimiv7:J} places every finite-rank coefficient
defect, geometric and projective, in the exact output central range
$\operatorname{ran}\Pi_s$, where the proved impulse gain $N/P$ of
\sref{artificialv4:impulse} applies; no changing range is treated as the
output range. The ambient form \eqref{fimiv7:ambient} avoids estimating
$(F_t-F_s)\bar k'$ and $\bar k\dot F$ in $X$.

\subsection{The frozen representation}
The stable modes evolve forward from $s_0$. On a chart interval $[s_0,S]$ one may also express the unstable modes in terms of their values at $S$.

\begin{proposition}[Exact representation with endpoint maps]
\label{fimiv7:representation}
Let $(\bar W,\bar k)$ solve \eqref{fimiv7:divided} classically on
$[s_0,S]$, fix $s\in[s_0,S]$, and write
$\mathfrak F_s(t)=(H_t+J_{st},0)+(-F_sE_{st},E_{st})$. Then
\begin{equation}\label{fimiv7:VOC}
 (\bar W,\bar k)(s)=e^{B_s(s-s_0)}P_s^-(\bar W,\bar k)(s_0)
 +\sum_{j}e^{-\lambda_{j,s}(S-s)}\Psi_j^{(s)}\bigl((\bar W,\bar k)(S)\bigr)\Phi_j^{(s)}
 +\int_{s_0}^S\mathsf K_s(s-t)\mathfrak F_s(t)\,dt,
\end{equation}
\begin{equation}\label{fimiv7:kernel}
 \mathsf K_s(t)=e^{B_st}P_s^-\,1_{t>0}-\sum_je^{\lambda_{j,s}t}\Phi_j^{(s)}\Psi_j^{(s)}\,1_{t<0}.
\end{equation}
\end{proposition}
\begin{proof}
Apply $P_s^-$ and $P_s^+$, which commute with the time-independent
$B_s$, to \eqref{fimiv7:frozeneq}: the stable part is a linear
inhomogeneous equation with generator $B_sP_s^-$, integrated forward
from $s_0$; the unstable part is a three-dimensional linear equation
with the diagonal matrix $(\lambda_{j,s})$ in the basis $\Phi_j^{(s)}$,
integrated backward from $S$. The semigroup $e^{B_st}P_s^-$ on
$X_s^2\times\mathbb C$ exists because, in the $(R,k)$ coordinates,
$\mathcal A_s$ is the sum of the sectorial Gaussian
Ornstein--Uhlenbeck realization of \sref{highv4:section}, a bounded reaction
multiplier and a bounded finite-rank correction, and the filter equation is a scalar ODE; a classical solution
of the inhomogeneous equation is given by the variation-of-constants
formula in $X_s^2\times\mathbb C$. Summing gives \eqref{fimiv7:VOC}
with \eqref{fimiv7:kernel}.
\end{proof}

\begin{lemma}[Identification of the kernel]
\label{fimiv7:identification}
For a field source let $(W,k)=\mathsf K_s(\cdot)(g,0)$. The observation
$(W,k,\partial_tk)$ is the inverse Fourier transform on the imaginary
axis of the artificial filtered multiplier
$z\mapsto\mathcal M_{\mathcal A}(z)g=(W_g,k_g,zk_g)(z)$ of
\sref{artificialv4:fullkernel} with $\varpi=P_s$; hence the prepared and
burning moment bounds \sref{filteredkernelv4:prepared-L1},
\sref{filteredkernelv4:burning-L1}, the ambient bounds
\sref{ambientkernelv4:filtered}, \sref{ambientkernelv4:rawprep},
\sref{ambientkernelv4:rawburn}, \sref{ambientkernelv4:k}, and the all-pair
versions \sref{trajsourcev6:theorem} apply to the interior term of
\eqref{fimiv7:VOC} with output observation in $\mathcal Y_s$ and
$X_s^2$. For a pair source $(-F_sj,j)$ the corresponding observation has kernel
$d\mathsf K_{\rm pair}$ of \sref{pairmeasurev4:kernel} with
$\varpi=P_s$, including its atom $(0,0,1)\delta_0$ in the $k'$
component.
\end{lemma}
\begin{proof}
On the stable range the resolvent $(z-B_s)^{-1}P_s^-$ is the Laplace
transform of $e^{B_st}P_s^-$ for $\operatorname{Re}z>-ca_s$, and on
the unstable range $(z-\lambda_j)^{-1}$ is the Fourier transform of
$-e^{\lambda_jt}1_{t<0}$. The frozen kernel is defined as the
inverse Fourier transform of the multiplier on the imaginary axis,
which lies in the resolvent set by \sref{frozenallv4:five}; the two
tempered distributions have the same Fourier transform and coincide.
The multiplier identity $(z-B_s)^{-1}(g,0)=(W_g,k_g)(z)$ with
$v_g=zk_g$ is the frozen system solved in Fourier variables:
$R_g=(z-\mathcal A_s)^{-1}g$, $k_g=P_s\ell_sR_g/(z+P_s)$, $W_g=R_g-k_gF_s$.
The pair statement is \sref{pairmeasurev4:lemma}.

For clarity, the prepared estimates also apply directly to physical
inputs through the ordinary Gaussian space. Fix the output profile,
write $x_g=1+(K_g\log P-c_0)/P$, and let $g$ have finite concrete norm
\[
 M(g)=\sqrt P\,\|g\|_{X^2}+\sup_{[0,3]}|g|
       +P^H\sup_{x\ge x_g}(1+x)^{-J}|g_u(x)|.
\]
Essential suprema suffice. To approximate $g$, truncate at $n$, erase
the $1/n$ neighborhoods of $x_g$ and $3$, reflect evenly at zero and
convolve with an even nonnegative unit mollifier of radius less than
$1/(4n)$. For each $n$ choose this radius sufficiently small to approximate
the truncated field in $X^2$ to within $1/n$. The erased sets shrink to
two points, so the smooth compactly supported fields $g_n$ converge to
$g$ in $X^2$. Across either erased interval the convolution has no
contribution from the opposite side. It therefore preserves the bound
on $[0,3]$ and preserves the weighted fuel bound on $[x_g,\infty)$ up
to a factor $1+O_J(1/n)$. Hence $\limsup_n M(g_n)\le M(g)$.
The preliminary estimate in Lemma~\ref{hot:compact} uses only
local $L^2$ norms of the source beyond $3$.
In the hot part of the proof of \sref{preinterv4:ambient},
the estimate for the column $Y=\Phi_z\sqrt r\,h$ used in the frame
integral is $\|\mathbf1_{[x_h,\infty)}Y/(1+x)\|_X\le N(a)/P$
for $\|h\|_X=1$. \sref{burninterv4:section} proves this estimate on the
domain of that integral. Our input cut $K_g=K_{\rm out}$ is positive.
For fixed profile and resolvent parameter, ordinary resolvent convergence
holds in the graph norm, which controls local $H^2$ and the weighted
fuel observation since $\sqrt E$ is then bounded. Thus each uniform
prepared resolvent estimate extends to $g$ with its original constant.
Equivalently, for the time kernels, use the ordinary kernel of
\sref{ordinarykernelv4:theorem} on $X^2$ at each lag outside the common
null set of the operator-valued kernels. Its restriction to the
prepared completion agrees there with the prepared kernel by uniqueness
of the Fourier transform, as in \sref{trajsourcev6:theorem}. Passing from
$g_n$ to $g$ gives the same operator majorant at this lag, including
for inputs depending on time. Measurability follows from the ordinary
Gaussian realization. This argument needs no uniform approximation of a
discontinuous input in a supremum norm.
\end{proof}

We next estimate the three terms in \eqref{fimiv7:VOC}.

\section{Three frozen source lemmas}
\label{fimiv7:frozenlemmas}

All three statements concern one output profile $s$ and use only
the frozen estimates. They show how
the correlated filter forcing, the undifferentiated $F_a$ row, and the
large-value chart fields enter the source table.

\subsection{The correlated scalar pair and its atom}
\begin{lemma}[Pair response, direct term, and first moment]
\label{fimiv7:pair}
In \eqref{fimiv7:frozeneq} the pair source $(-F_sE_{st},E_{st})$ has
the zero-data causal response
\[
 k_{\rm pair}(t)=\int_{-\infty}^te^{-P_s(t-r)}E_{sr}\,dr,\qquad
 W_{\rm pair}=-F_sk_{\rm pair},\qquad
 k_{\rm pair}'=E_{st}-P_sk_{\rm pair},
\]
so that its kernel into $(W,k,k')$ is
$d\mathsf K_{\rm pair}=1_{t\ge0}e^{-P_st}(-F_s,1,-P_s)\,dt+(0,0,1)\delta_0$,
with weighted total variation moments $N_q(a_s)/a_s^q$ in $\mathcal Y_s$
and in $X_s^2$ for $W$. The direct contribution to $\bar k'(s)$ is
$E_{ss}=-\epsilon_s\bar k_s$: the parameter-difference part of
$E_{st}$ vanishes at $t=s$. Under {\rm(T2)}, {\rm(T4)} and
Lemma~\ref{fimiv7:pinderivative} with exponent $\theta$, for nearby
$t$ ($|a_t-a_s|\le1$),
\begin{equation}\label{fimiv7:Ebound}
 |E_{st}|\le N(a_s)P_s^{\theta}\,e_s|t-s|\,C_Z\Delta_s+\epsilon_tK\Delta_t,
\end{equation}
and the pair contribution to the output at time $s$ obeys
\begin{equation}\label{fimiv7:paircost}
 \|W_{\rm pair}(s)\|_{Y_{0,s}}+|k_{\rm pair}(s)|+|k_{\rm pair}'(s)|
 \le N(a_s)\bigl[e_sP_s^{\theta-1}C_Z+\epsilon_sK\bigr]\Delta_s .
\end{equation}
Separated times $|a_t-a_s|>1$ contribute $N(a_s)P_s^{-J'}\Delta_s$ for
any fixed $J'$.
\end{lemma}
\begin{proof}
The response and the measure are \sref{pairmeasurev4:lemma} with
$\varpi=P_s$; adding $F_sk'$ to the field equation cancels the two
input columns, so $R_{\rm pair}=0$ and $\ell_sW_{\rm pair}=-k_{\rm pair}$.
Its moments use $\|F_s\|_{Y_0}+\|F_s\|_{X^2}\le N(a_s)P_s$
(\sref{filteredprepv6:Favalues}) and $\int_0^\infty t^qe^{-(P_s-ca_s)t}dt
\le N_q/P_s^{q+1}$; the atom contributes only to the zeroth moment.
For \eqref{fimiv7:Ebound} write $(P_t\ell_t-P_s\ell_s)\bar W_t=
\int_s^t(P\ell)^{\boldsymbol\cdot}_r\bar W_t\,d\log\beta_r$; the
integrand is bounded by Lemma~\ref{fimiv7:pinderivative} applied at
the intermediate parameter $r$ to the fixed field $\bar W_t$, whose
values on the $r$-pin lie in the wider observation strip of $t$, so
$\sup|\bar W_{t,v}|\le C_Z\Delta_t$ there; $|\log\beta_t-\log\beta_s|
\le N(a_s)e_s|t-s|$ by \sref{allpairv4:speed} (the reciprocal-speed
primitive, valid without monotonicity). Nearby amplitudes satisfy
$\Delta_t\le N\Delta_s$. For \eqref{fimiv7:paircost} integrate the
causal exponential against \eqref{fimiv7:Ebound}: the first-moment
factor $|t-s|$ gives $\int_0^\infty\tau e^{-P_s\tau}d\tau=P_s^{-2}$, so
$|k_{\rm pair}(s)|\le NP_s^{\theta-2}e_sC_Z\Delta_s+\epsilon KN\Delta_s/P_s$;
multiply by $\|F_s\|_{Y_0}\le NP_s$ for $W$; and
$k'_{\rm pair}(s)=E_{ss}-P_sk_{\rm pair}(s)$ with $|E_{ss}|\le\epsilon_sK\Delta_s$.
Only $t\le s$ occurs in the causal integral. By {\rm(H1)} and
\cref{coldv3:matching,matchv3:parameter-C1}, $P_t\le P_s$.
On the output pin we therefore have
\[
 |c_0+P_t(x-1)|\le |c_0|+(P_t/P_s)(1+|c_0|)
 \le 1+2|c_0|<M\log P_t.
\]
Thus {\rm(T2)} and $J(t)\ge1$ give
$|P_s\ell_s\bar W_t|+|P_t\ell_t\bar W_t|\le C C_Z\Delta_t$
also for separated times. Use {\rm(T4)} for the remaining term of
\eqref{fimiv7:Est} and apply \sref{allpairv4:absorption} to half
of $e^{-P_s(s-t)}$, retaining the other half for integration.
\end{proof}

For the constructed family $\theta=0$, so the cost of the pair is
$N[(e_s/P_s)C_Z+\epsilon_sK]\Delta_s=o(1)(C_Z+K)\Delta_s$. The atom is
retained: it is exactly the $-\epsilon_s\bar k_s$ term of the a priori
norm of $\bar k'$ and nothing else.

\subsection{\texorpdfstring{The frozen $F_a$ row}{The frozen scaling row}}
\begin{lemma}[Undifferentiated $F_a$ source at one profile]
\label{fimiv7:Farow}
At the output profile put $d_i=\psi_iF_a$ and
$D_F=2\mu F_0-\sum_{i}(\lambda_i+a)d_i\phi_i$. Then
$\mathcal AF_a=2aF_a+D_F$, and on the resolvent strip of
\sref{filteredkernelv4:theorem}
\begin{equation}\label{fimiv7:Faresolvent}
 R_{\mathcal A}(z)F_a=\frac{F_a+R_{\mathcal A}(z)D_F}{z-2a}.
\end{equation}
For the field source $(F_a,0)$ of the frozen augmented system, the
three output multipliers of the first term are
\begin{equation}\label{fimiv7:Famultipliers}
 W:\ F_a\frac{z}{(z+P)(z-2a)},\qquad
 k:\ \frac{P}{(z+P)(z-2a)},\qquad
 k':\ \frac{zP}{(z+P)(z-2a)},
\end{equation}
whose inverse transforms are finite combinations of
$-1_{t<0}e^{2at}$ and $1_{t>0}e^{-Pt}$ with no atom. The observed
kernel of the source $(F_a,0)$ into $\mathcal Y$ has weighted moments at
most $N_q(a)/a^q$, and its raw ambient kernel into $X^2$ has moments at
most $N_q(a)P/a^q$. A scalar coefficient $\gamma(t)$ multiplying $F_{a,t}$
along a nearby path therefore costs $N\sup|\gamma|$ in $\mathcal Y_s$
and $NP\sup|\gamma|$ in $X_s^2$ after the difference
$F_{a,t}-F_{a,s}=\int_s^t\dot F_{a,r}\,d\log\beta_r$ is charged to the
prepared row $\dot F_a/P^2$, at the additional observed cost
$Ne_sP_s\sup|\gamma|$ and ambient cost $Ne_sP_s^{3/2}\sup|\gamma|$.
For the projected row, replacing $Q_tF_t$ by $Q_sF_s$ costs at most
\[
 N(e_sP_s+\mu_s\sqrt{P_s})\sup|\gamma|\quad\text{in }\mathcal Y_s,
 \qquad N(e_sP_s^{3/2}+\mu_s P_s)\sup|\gamma|\quad\text{in }X_s^2 .
\]
These estimates also hold on the causal part of the nearby time interval.
\end{lemma}
\begin{proof}
$\mathcal LF_a=2aF_a+2\mu F_0$ (the family identity, see
\sref{centralspacev4:pinpair}) and $\mathcal A=\mathcal LQ-a\Pi$ give
$\mathcal AF_a=\mathcal LF_a-(\mathcal L+a)\Pi F_a
=2aF_a+2\mu F_0-\sum_i(\lambda_i+a)d_i\phi_i$. Apply
$R_{\mathcal A}(z)$ to $(z-\mathcal A)F_a=(z-2a)F_a-D_F$ to get
\eqref{fimiv7:Faresolvent}. The augmented system with source
$(F_a,0)$ has $R(z)=R_{\mathcal A}(z)F_a$, $k(z)=P\ell R(z)/(z+P)$,
$W=R-kF_a$; for the first term $\ell F_a=1$ gives
\eqref{fimiv7:Famultipliers}. Partial fractions:
\[
 \frac{z}{(z+P)(z-2a)}=\frac{2a}{P+2a}\frac1{z-2a}+\frac P{P+2a}\frac1{z+P},
 \;
 \frac{zP}{(z+P)(z-2a)}=\frac P{P+2a}\Bigl[\frac{2a}{z-2a}+\frac P{z+P}\Bigr],
\]
and $P/((z+P)(z-2a))=\frac P{P+2a}[\frac1{z-2a}-\frac1{z+P}]$. On the
imaginary axis $1/(z-2a)$ is the transform of the anticausal
$-1_{t<0}e^{2at}$ and $1/(z+P)$ of $1_{t>0}e^{-Pt}$; their weighted
$q$th moments are $N_q/a^{q+1}$ and $N_q/P^{q+1}$. With
$\|F_a\|_{Y_0}\le NP$ (\sref{filteredprepv6:Favalues}) the $W$ moments
are $NP[\frac{2a}{P}N_q/a^{q+1}+N_q/P^{q+1}]\le N_q/a^q$; the $k$
moments are $N_q/a^{q+1}$ and the $k'$ moments are
$2aN_q/a^{q+1}+PN_q/P^{q+1}\le N_q/a^q$. The multipliers decay at
infinity, so no atom appears.

For the second term, $F_0/P^{3/2}$ is prepared with norm $N$
(Lemma~\ref{fimiv7:P32}), so $2\mu F_0$ is a prepared source of amplitude
$2\mu P^{3/2}$ and its observed kernel (prepared gain $N_q/(Pa^q)$,
\sref{filteredkernelv4:prepared-L1} via \sref{artificialv4:fullkernel}) has
moments $N_q\mu\sqrt P/a^q$; the central part
$-\sum(\lambda_i+a)d_i\phi_i$ has coefficients $|(\lambda_i+a)d_i|\le NaP\mu$
by $|d_i|\le N\mu P$ (\sref{filteredprepv6:rawreserve}) and its impulse
response has moments $N_q/(Pa^q)$ (\sref{artificialv4:impulse}), giving
$N_q\mu/a^q$. Convolving with the anticausal kernel of $1/(z-2a)$
(moments $N_q/a^{q+1}$) and using $\mu\sqrt P\to0$ proves the observed
gain $N_q/a^q$. For the ambient gain, $\|F_a\|_{X^2}\le NP$ gives
$N_qP/a^q$ for the first term; the second uses the ordinary kernel of
$R_{\mathcal A}$ with moments $N_q/a^q$ (\sref{frozenallv4:kernel} plus
the artificial part $1_{t\ge0}e^{-at}\Pi$) and $\|D_F\|_{X^2}\le N\mu P$.
For a fixed output $s$, write $M_j(K)=\int_{\mathbb R}|\tau|^j
 e^{ca_s|\tau|}\|K(\tau)\|\,d\tau$ for the prepared-input operator norm,
with $c>0$ in the common moment range. The full raw and scalar filter kernels satisfy
$M_j(K_R)\le N_j/(a_s^j\sqrt{P_s})$ and
$M_j(K_k)\le N_j/(a_s^jP_s)$ for $j=0,1$ by \sref{ambientkernelv4:rawprep}
and \sref{ambientkernelv4:k}, including the artificial central impulses.
Lemma~\ref{uc8:Fanorm}, proved below from the profile fluxes, gives $\|F_s\|_{X_s^2}\le N\sqrt{P_s}$.
Thus $K_W=K_R-F_s K_k$ satisfies $M_j(K_W)\le N_j/(a_s^j\sqrt{P_s})$.
Restricting the operator-norm integrals to $\tau>0$ preserves these bounds.

For nearby $t$, integrate $\dot F_r$ between the two endpoint values of
$\log\beta$. The prepared estimate \sref{geomprepv4:prepared}, the Gaussian and cut
transfer of \sref{mixedsourcev4:gaussian} and \sref{mixedsourcev4:cuts} for each
intermediate profile, and the speed estimate give
$\|F_t-F_s\|_{\mathcal G_s^{\rm out}}\le Ne_s|t-s|P_s^2$.
The observed first moment is at most $N/(a_sP_s)$, and the filtered
field first moment just obtained is at most $N/(a_s\sqrt{P_s})$.
These prove the two difference estimates for $F_t-F_s$.
Finally
\[
 Q_tF_t-Q_sF_s=(F_t-F_s)-\Pi_tF_t+\Pi_sF_s .
\]
At each endpoint $|\psi_iF|\le N\mu P$ and
$\|\phi_i\|_{\mathcal G^{\rm in}}\le N\sqrt P$ by \sref{filteredprepv6:rawreserve}
and \sref{mixedsourcev4:modalobservation}. The same nearby transfer,
using the polynomial envelopes of the columns, gives
$\|\Pi_tF_t\|_{\mathcal G_s^{\rm out}}+\|\Pi_sF_s\|_{\mathcal G_s^{\rm out}}
 \le N\mu_s P_s^{3/2}$.
The observed zeroth moment $N/P_s$ and $M_0(K_W)\le N/\sqrt{P_s}$
give the two stated projection terms. Since $\mu_s/e_s\to0$ for $p<L$
by the chart speed bounds, these terms fit the respective difference costs.
\end{proof}

\subsection{\texorpdfstring{Fields prepared at the $P^{3/2}$ scale}{Preparation at scale P to the three-halves}}
\begin{lemma}[$P^{3/2}$-prepared fields]
\label{fimiv7:P32}
Fix $H\ge6$ and $J\ge4$ in the prepared norm and choose the hot cut $K$ so that
the hot fuel suppression order of the reference family exceeds $H+2$.
Then at every profile of the family
\begin{equation}\label{fimiv7:P32profiles}
 \Bigl\|\frac{F_0}{P^{3/2}}\Bigr\|_{\mathcal G}
 +\Bigl\|\frac{\dot S}{P^{3/2}}\Bigr\|_{\mathcal G}
 +\Bigl\|\frac{(0,y_h)}{P^{3/2}}\Bigr\|_{\mathcal G}\le N(a),
\end{equation}
and, under {\rm(H1)--(H3)} and \eqref{fimiv7:tube}, along the chart
\begin{equation}\label{fimiv7:P32fields}
 \Bigl\|\frac{V}{P^{3/2}\Delta}\Bigr\|_{\mathcal G}
 +\Bigl\|\frac{E_{11}V}{P^{3/2}\Delta}\Bigr\|_{\mathcal G}
 +\Bigl\|\frac{W}{P^{3/2}\Delta}\Bigr\|_{\mathcal G}
 +\Bigl\|\frac{R}{P^{3/2}\Delta}\Bigr\|_{\mathcal G}\le N(a)(1+Q_*+K).
\end{equation}
All these fields have the physical envelope $N(a)P^2(1+x)^2$ times
their amplitude, so \sref{trajsourcev6:theorem} applies to them as
prepared trajectory inputs. Consequently a scalar multiplier
$\gamma_t$ with $|\gamma_t|\le\gamma_*$ times any of them has observed
cost $N\gamma_*\sqrt P\,(\text{amplitude})$ and filtered ambient cost
$N\gamma_*P^{3/2}(\text{amplitude})$.
\end{lemma}
\begin{proof}
The three defining quantities are checked for each field. For
$F_0=(f,0)$: $\|f\|_X\le NP$ (Section~\ref{fimiv7:nonlinear}, (N5)),
$\sup_{[0,3]}f\le C\beta\le NP$, and beyond the hot cut
$f\le P^{-H_1}(1+x)^{1/4}$ for any prescribed $H_1>H+2$
(\sref{geomprepv4:hotprofile}). Thus the prepared norm of $F_0/P^{3/2}$ is at most
$\sqrt P\,NP/P^{3/2}+NP/P^{3/2}+P^{H-H_1-3/2}\le N$.
For $\dot S=(\dot f,\dot w_0)$, the cold estimates for
$f=\beta\nu U_0$ give $|\dot f|\le N(a)P$ in the pocket.
Since $r=Le^{w_0}f$, \eqref{assemblev3:parameter-functions} gives
\[
 \frac{|\dot f|}{f}\le\frac{|\dot r|}{r}+|\dot w_0|
                   \le C(1+|\eta|).
\]
Here one may use either profile scale, since $P/P_b\to1$.
On the logarithmic strip $f\le N(a)$ and hence $|\dot f|\le N(a)$.
Beyond the hot cut, $1+|\eta|\le CP(1+x)$ and the fuel suppression gives
$|\dot f|\le N(a)P^{-H-1}(1+x)^{5/4}$. This suffices for $J\ge4$
as in Section~\ref{rc9:data}. Also $|\dot w_0|\le N(a)P$ everywhere
by \eqref{assemblev3:parameter-functions}. Thus
$\|\dot S\|_{X^2}+\sup_{[0,3]}|\dot S|\le N(a)P$. For
$(0,y_h)$, the pocket and strip bounds give $|y_h|\le N(a)P$ there.
On the hot half-line $y_h=-2\log x+O(1)$ beyond the fixed hot cut.
Thus $|y_h|\le N(a)P+C\log(1+x)$ globally, which gives the required Gaussian
and compact supremum bounds. Its fuel component vanishes.
For $V$: \sref{filteredprepv6:rawbound} gives $\|V\|_{X^2}\le NP\Delta$,
$|V|\le NP\Delta(1+x)^2$. On the hot part of the cutoff support,
$|V_u|\le\chi_s(\mathcal F+f)\le2\overline F
\le N\Delta^2P^{-J_f-2}(1+x)^{3/2}$ with $J_f$ chosen beyond $H$.
For $x>2R/\lambda$, $V=0$. Thus $\|V/(P^{3/2}\Delta)\|_{\mathcal G}\le N$. $E_{11}$ removes
the temperature entry and does not increase any of the three terms.
For $W=V-\sum q_i\chi_i$: $|q_i|\le Q_*P\Delta$ and
\sref{filteredprepv6:chivalues} give $\|\chi_i\|_{\widetilde X^2}\le N$,
$|\chi_i|\le N(1+x)^{1/2}$, with the hot fuel of $\chi_i$ arbitrarily
suppressed (\sref{filteredprepv6:pinnedtail} for $D\chi_i$ and
\sref{centralspacev4:hot} for $\phi_i$); hence the three terms for
$W/(P^{3/2}\Delta)$ are at most $N(1+Q_*)$. For $R=W+kF_a$ add
$|k|\le K\Delta$ times the bounds $\|F_a\|_{X^2}\le NP$,
$\sup_{[0,3]}|F_a|\le NP$, and the suppressed hot fuel of $F_a$
(\sref{geomprepv4:hotprofile}). The envelopes follow from the same
pointwise bounds. The costs are the prepared gains $N/P$ and $N$ of
\sref{trajsourcev6:preparedY}--\sref{trajsourcev6:preparedX} applied to
the amplitude $\gamma_*P^{3/2}(\text{amplitude})$.
\end{proof}

The point of the $P^{3/2}$ scale is that the prepared norm charges
$\sqrt P\|g\|_{X^2}$ while the observed gain is $N/P$: a field with
Gaussian norm $NP$ costs only $N\sqrt P$ in $Y_0$, against the
ordinary loss $NP$ of a generic $X^2$ source. This is what makes the
chart drift sources $e(F_0-\dot S)$ and $\epsilon(0,y_h)$
and the mass source $-\mu E_{11}V$ affordable: their observed costs
are $N(e+\mu)\sqrt P$ and $N\mu\sqrt P\Delta$, both $o(\Delta)$
because $(e+\mu)\sqrt P/\Delta\le N(a)a^{1/2}\beta^{-1/2}\to0$.

\section{The source terms and the interior estimate}
\label{fimiv7:table}

The forcing of the output-frozen equation \eqref{fimiv7:frozeneq} is
\[
 \mathfrak F_s(t)=\bigl(H_t+J_{st},\,0\bigr)+\bigl(-F_sE_{st},\,E_{st}\bigr),
 \qquad
 H_t=J^{-1}\Bigl[Q_t\mathcal G_U-e\sum_i\phi_i\dot\psi_i(R)-e\sum_iq_iM_i\Bigr],
\]
with $\mathcal G_U$ the localized source of \eqref{fimiv7:Uequation} and
$J_{st}$ the five-term defect \eqref{fimiv7:J}. Every term is assigned a
class, an amplitude, and the frozen kernel gain of its class at the
output profile; the estimate in \sref{trajsourcev6:theorem} and the
separation estimate in \sref{allpairv4:separation} convert the gains into
costs of the time integral in \eqref{fimiv7:VOC}. Costs are stated for
the observed output in $\mathcal Y_s$ normalized by $\Delta_s$ and for
the filtered field $W$ in $X_s^2$ normalized by $P_s\Delta_s$.
Each nearby prepared input is estimated first in $\mathcal G_t^{\rm in}$
and then in $\mathcal G_s^{\rm out}$ by \cref{ct17:transfer}(a).
Two bookkeeping facts are used throughout: the division by $J$
changes no power, since $|J(s)/J(t)|\le\exp(\sup\epsilon\,|t-s|)$ and
$\sup\epsilon\ll a_s$ uses only a spare fraction of each kernel's
exponential margin. For a prepared source $g$, the correction
$\Pi_t g=\sum_i\phi_i(t)\psi_i(t)(g)$ is prepared at $t$: each
$\phi_i/\sqrt{P_t}$ has prepared norm $N(a_t)$
(\sref{centralenvv4:prepared}, \sref{mixedsourcev4:modalobservation})
and $|\psi_i(t)(g)|\le N(a_t)P_t^{-1/2}\|g\|_{\mathcal G_t^{\rm in}}$.
For a burning source the exact input is the sum $C_{r,t}h_t-\Pi_t C_{r,t}h_t$.
Use the burning estimate on the first term and the prepared estimate on the
second. Indeed \sref{directv4:cor:239} and $\mu_t\le N(a_t)/P_t$ give
\[
 \|\Pi_t C_{r,t}h_t\|_{\mathcal G_t^{\rm in}}
 \le N(a_t)P_t^{-1/2}\|h_t\|_{X_t}.
\]
Since $\phi_i=\chi_i+c_iF_a$ with $|c_i|\le N(a)/P$, the global bounds
\sref{filteredprepv6:chivalues}, \sref{filteredprepv6:Favalues} give
$|\phi_i(x)|\le N(a)(1+x)$ and hence the required physical envelope. At nearby
profiles the extra costs per unit burning amplitude are thus
$N(a_s)P_s^{-3/2}$ in the observation and $N(a_s)P_s^{-1/2}$ in the
ambient field. At separated profiles the ordinary estimate and time
separation apply to both terms.

\begin{lemma}[The cutoff residual is a prepared source]
\label{fimiv7:cutprepared}
Under {\rm(H1), (H2)}, for every fixed $H'$ there is a choice of the fixed
cut and suppression orders with
$\|\mathcal I_{\rm cut}\|_{\mathcal G}\le P^{-H'}$, provided the hot
fuel gradient envelope of {\rm(H2)} on the annulus has a fixed power
$m_1<J+1$ in $(1+x)$. (In the application $m_1=\frac52$ and $J\ge4$;
see \cref{rc9:closure}.)
\end{lemma}
\begin{proof}
The Gaussian term is \sref{cutresv6:smallbound} with $j=0$ (the common
weight is smaller than $e^{-ax^2/4}$). The compact supremum vanishes
since $\mathcal I_{\rm cut}$ is supported in $x\ge\Xi\gg3$. For the
tail term only the fuel component on $x\ge\Xi$ matters. The far term's
fuel component $-(1-\chi_s)(cF_{a,u}+2\mu bf+e(f-\dot f))$ is bounded by
the hot suppression of $f,\dot f,F_{a,u}$ beyond the hot cut
(\sref{geomprepv4:hotprofile}, Lemma~\ref{fimiv7:P32}), by
$P^{-H_1}(1+x)^{5/2}$ with $H_1$ arbitrary. On the annulus
$\Xi\le x\le2\Xi$, where $\log\Xi=B/2+O(a)$: the diffusion commutator's
fuel part is $-\nu(\chi_s''u+2\chi_s'u_x)$ with
$|\chi_s'|\le C_R/\Xi$, $|\chi_s''|\le C_R/\Xi^2$ and
$|u|\le NP$ on the annulus by the physical fuel cap and the reference bound in
\sref{cutresv6:small}. With $|u_x|\le NP^m(1+x)^{m_1}$, its weighted
size is at most $NP\Xi^{-J-2}+NP^m\Xi^{m_1-J-1}$,
which is $\le P^{-B'}$ for any $B'$ when $m_1<J+1$, since
$\Xi\ge P^{A}$ for every fixed $A$; the nonlinear fuel differences
contain the factors $Ee^{v_Y+Q_B(y_h+v_Y)}=\lambda^2e^{T_Y^\rho}$ or
$E$. For $R\le |X|\le2R$, $x=|X|/\lambda$ and
$w_0=2\log P-2\log x+O(1)$ give
$y_h=-B+2\log P-2\log |X|+O(1)$, since $\lambda^2=e^{\mathcal W_h-B}$.
The cut temperature is a convex combination of the physical and reference temperatures,
both nonnegative on the annulus.
The hot upper bound $v\le2\delta$ thus gives for both fields
$T_Y\le(1-\rho^{-1})\Theta+O_R((\log P+\delta)/q)$.
Using $q\Theta=\rho B$, $\log P=O(a)$, and $\Theta^\rho=B$ yields
$\lambda^2e^{T_Y^\rho}\le e^{-B(1-(1-\rho^{-1})^\rho)+O_R(a)}\le\Xi^{-c}$,
and $E\le CP^2\Xi^{-2}$; together with $f+|u_Y|\le N(a)P$ and
$|v_Y|\le CB$ these give fuel components $\le\Xi^{-c'}$ on the annulus.
Multiplying by $P^H$ and taking $H'$ smaller than the available orders
proves the claim.
\end{proof}

\begin{table}[ht]
\centering\footnotesize
\renewcommand{\arraystretch}{1.25}
\resizebox{\textwidth}{!}{%
\begin{tabular}{@{}lllll@{}}
\hline
term & class & amplitude & gain ($\mathcal Y$; $X^2$) & $\mathcal Y$-cost$/\Delta_s$\\
\hline
\multicolumn{5}{@{}l}{\emph{A. autonomous sources in }$Q_t\mathcal G_U$}\\
A1 $cDV$ & prepared & $N\varsigma\cdot(C_D{+}Q_*)P\Delta$ & $N/P$; $N$ & $N\varsigma(C_D{+}Q_*)$\\
A2 $\mathcal N_V$ & burning $+$ prep. & $N(\Delta^2{+}B^{-1})$; $P^{-H}$ & $N$; $N$ & $N(\Delta{+}1/(B\Delta))$\\
A3 $e(F_0{-}\dot S)$ & $P^{3/2}$-prepared & $eP^{3/2}$ & $N/P$; $N$ & $Ne\sqrt P/\Delta$\\
A4 $\epsilon(0,y_h)$ & $P^{3/2}$-prepared & $\epsilon P^{3/2}$ & $N/P$; $N$ & $N\epsilon\sqrt P/\Delta$\\
A5 (bulk cancellation) & --- & $0$ & --- & $0$\\
A6 $-\mu E_{11}V$ & $P^{3/2}$-prepared & $\mu P^{3/2}\Delta$ & $N/P$; $N$ & $N\mu\sqrt P$\\
A7 $be\dot F_a$ & prepared ($\dot F_a/P^2$) & $K_b\Delta eP^2$ & $N/P$; $N$ & $NePK_b$\\
A8 $b(2h_s{-}\epsilon)F_a$ & frozen $F_a$ row & $K_b\Delta\cdot N\varsigma$ & $N$; $NP$ & $NK_b\varsigma$\\
A9 $\mathcal I_{\rm cut}$ & prepared & $P^{-H'}$ & $N/P$; $N$ & $P^{-H'}/\Delta$\\
\multicolumn{5}{@{}l}{\emph{B. moving-projection sources in }$H_t$}\\
B1 $-e\sum\phi_i\dot\psi_i(R)$ & central impulse & $eX_*P\Delta$ & $N/P$; $N$ & $NeX_*$\\
B2 $-e\sum q_iM_i$ & prepared ($M_i/\sqrt P$) & $eQ_*P^{3/2}\Delta$ & $N/P$; $N$ & $Ne\sqrt PQ_*$\\
\multicolumn{5}{@{}l}{\emph{C. output-frozen defects }$J_{st}$ (nearby pairs; first moment retained)}\\
C1 $(\mathcal L_t{-}\mathcal L_s)\bar W_t$ & \sref{trajsourcev6:difference} & $(C_D{+}C_Z{+}C_P)\Delta$ & --- & $N(C_D{+}C_Z{+}C_P)(P^{-p}{+}\mu P^{2-p})$\\
C2 $\bar k\,\Delta_{st}(2aF{+}2\mu F^0)$ & prepared ($F,\dot F,F^0,\dot F^0$)$/P^2$ & $K\Delta\cdot e|t{-}s|aP^2$ & $N/P$; $N$ & $NePK$\\
C3 $(\mathcal L_s{+}a_s)\Pi_s[\bar R_t{-}\bar k(F_t{-}F_s)]$ & output central impulse & $ae|t{-}s|(X_*P\Delta{+}KP^{3/2}\Delta)$ & $N/P$; $N$ & $Ne(X_*{+}\sqrt PK)$\\
C4 $-\bar ke\dot F_t$ & prepared ($\dot F_a/P^2$) & $K\Delta eP^2$ & $N/P$; $N$ & $NePK$\\
C5 $-(F_t{-}F_s)\bar k'$ & prepared ($\dot F_a/P^2$) & $(K_1{+}\epsilon K)\Delta\cdot e|t{-}s|P^2$ & $N/P$; $N$ & $NeP(K_1{+}\epsilon K)$\\
\multicolumn{5}{@{}l}{\emph{D. correlated scalar pair}}\\
D $(-F_sE_{st},E_{st})$ & pair measure, atom in $k'$ & \eqref{fimiv7:Ebound} & $N$ & $N(eP^{\theta-1}C_Z{+}\epsilon K)$\\
\hline
\end{tabular}}
\caption{Source table for the interior term of \eqref{fimiv7:VOC}. In the rows
A1, A7, A8, $|b|\le K_b\Delta$ and $|c|+|h_s|\le N\varsigma$ with $K_b=K+N(a)Q_*$,
$\varsigma=(C_Z+K_b+C_D)\Delta+\epsilon$ (Lemma~\ref{fimiv7:phase}). Every
entry in the last column tends to zero under {\rm(H1)}: the
powers, up to fixed polynomial factors in $a$, are
$e\sqrt P/\Delta\asymp_{\rm pol}\beta^{-1/2}$,
$\mu\sqrt P\asymp_{\rm pol} P^{1/2-L}$,
$\mu\sqrt P/\Delta\le N(a)\beta^{p-L-1/2}$,
$eP\asymp_{\rm pol}\beta^{1-p}$,
$\mu P^{2-p}\asymp_{\rm pol} P^{2-p-L}$,
$1/(B\Delta)\asymp_{\rm pol}\beta^{-1}$, $\Delta$,
$P^{-p}$, and $\epsilon\le e+N\mu$.
Separated pairs add
$N(a_s)P_s^{-J'}$ to every row. The $X^2$ gains in this table estimate the filtered field $W$.}
\label{fimiv7:tab-sources}
\end{table}

\begin{theorem}[Interior estimate uniform in the time interval]
\label{fimiv7:interior}
Assume {\rm(H1)--(H3)} and \eqref{fimiv7:tube} on $[s_0,S]$, the
frozen results cited in Sections~\ref{fimiv7:nonlinear}--\ref{fimiv7:frozenlemmas},
and the conditions of Lemma~\ref{fimiv7:cutprepared}. Put
\begin{equation}\label{fimiv7:theta}
 \vartheta(\beta):=N(a)\Bigl[\Delta+\frac{(e+\mu)\sqrt P}{\Delta}+\mu\sqrt P
 +eP+P^{-p}+\mu P^{2-p}+\frac1{B\Delta}+P^{-H'}\Bigr],
 \qquad\vartheta(\beta)\to0 .
\end{equation}
Then for every $s\in[s_0,S]$,
\begin{align}
 J(s)\Bigl\|\int_{s_0}^S\mathsf K_s(s-t)\mathfrak F_s(t)\,dt\Bigr\|_{\mathcal Y_s}
 &\le\vartheta(\beta_s)\,\mathfrak C\,\Delta_s,
 \label{fimiv7:interiorY}\\
 J(s)\Bigl\|\int_{s_0}^S\mathsf K^W_s(s-t)\mathfrak F_s(t)\,dt\Bigr\|_{X_s^2}
 &\le\vartheta(\beta_s)\,\mathfrak C\,P_s\Delta_s,
 \label{fimiv7:interiorX}
\end{align}
with $\mathfrak C=1+C_P+K_1+X_*+(1+C_D+C_Z+K+Q_*)^2$.
The polynomials in $\vartheta$ and the thresholds do not depend on
$S$, on $s_0$, or on the particular trajectory.
\end{theorem}
\begin{proof}
Each row of Table~\ref{fimiv7:tab-sources} is a statement of the form
``source of class $\mathcal C$ with amplitude $\mathfrak a_t$ along the
path''; the costs are
$\int|s-t|^qe^{\sigma a_s|s-t|}\|\mathsf K_s(s-t)(\cdot)\|dt$ with $q=1$ for each term retaining
$\delta_b\le N(a_s)e_s|t-s|$ and $q=0$ for the other terms.
In particular C4 and the $-\epsilon_t\bar k_t$ part of D use $q=0$,
whereas C2, C3, C5 and the pin difference of D use $q=1$.
The corresponding bounds are the
products of the amplitude at $s$, the class gain, and $N_q/a_s^q$;
For nearby profiles the bounds for the amplitudes are comparable up to a polynomial in $a_s$. Indeed $e_t\asymp a_t\beta_t^{-p}$ uniformly by \cref{fimiv7:speedbounds}, and $\epsilon_t\le e_t+2\mu_t$. Use this reference expression for the speed in the amplitude bounds. The factors $a\beta^{-p},\Delta,\mu,P$ have bounded logarithmic derivatives with respect to $\log\beta$ for large profiles.
We verify the classes.
A1: $DV=DW+\sum q_iD\chi_i$ is prepared with norm
$(C_D+NQ_*)P\Delta$ by (T1), (T5), \sref{filteredprepv6:pinnedprepared},
and $|c|\le N\varsigma$ by Lemma~\ref{fimiv7:phase}; the prepared
gains are \sref{trajsourcev6:preparedY}--\sref{trajsourcev6:preparedX}.
A2: Corollary~\ref{fimiv7:allpairinterface} and Lemma~\ref{fimiv7:cutprepared}.
A3, A4, A6 use Lemma~\ref{fimiv7:P32}. Row A5 is zero:
the raw contribution $2\mu b\chi F_0$ and the term $-2\mu bF_0$ from
$-b\mathcal LF_a$ sum to $-2\mu b(1-\chi)F_0$, already present in A9
by \sref{cutresv6:residual}. A7: \sref{geomprepv4:prepared}
and $|b|\le K_b\Delta$.
A8: Lemma~\ref{fimiv7:Farow} and Lemma~\ref{fimiv7:phase}
($|b|\le K_b\Delta$, $|2h_s-\epsilon|\le N\varsigma$); the nearby
difference $Q_tF_t-Q_sF_s$ costs $N(e_sP_s+\mu_s\sqrt{P_s})$
in the observation and $N(e_sP_s^{3/2}+\mu_sP_s)$ in the field, times
the scalar amplitude. These fit the displayed gains since
$e_sP_s\to0$, $\mu_s/e_s\to0$. A9: Lemma~\ref{fimiv7:cutprepared}.
B1: $|\dot\psi_i(R)|\le\|\dot\psi_i\|_{(X^2)^*}\|R\|_{X^2}\le NX_*P\Delta$
by \sref{centralgraphv4:rows}, \sref{weakgaugev4:theorem} and (T6); the
column $\phi_i(t)$ is transferred to $s$ by
$\phi_i(t)=\phi_i(s)+\int\dot\phi_i\,d\log\beta$ with $\phi_i/\sqrt P$,
$\dot\phi_i/\sqrt P$ prepared (\sref{centralenvv4:prepared},
\sref{mixedsourcev4:Mprepared}), the current part having impulse gain
$N/P$ (\sref{artificialv4:impulse}) and the difference part prepared
gain $N\delta_b/\sqrt P$.
For the difference part of B1, $\dot\phi_i=M_i+\sum_j\phi_j\psi_j(\dot\phi_i)$
with polynomial scalar coefficients by \sref{centralgraphv4:rows}
and \sref{weakgaugev4:bounds}. Both $M_i/\sqrt P$ and $\phi_j/\sqrt P$
are prepared at nearby output profiles, by \sref{mixedsourcev4:Mprepared}
and the transfer above. B2 uses the same bound for $M_i/\sqrt P$ and (T5).
C1: \sref{trajsourcev6:difference} with the hypotheses (T1)--(T3).
C2: $2a_tF_t+2\mu_tF^0_t-2a_sF_s-2\mu_sF^0_s=\int_s^t
(2\dot aF+2a\dot F+2\dot\mu F^0+2\mu\dot F^0)_r\,d\log\beta_r$, each
column divided by $P^2$ prepared with norm $N$ (\sref{geomprepv4:prepared}
and Lemma~\ref{fimiv7:P32}), $|\dot a|\le C$, $|\dot\mu|\le N\mu$.
C3: $\psi_{i,s}(\bar R_t)=\int_t^s\dot\psi_{i,r}(\bar R_t)\,d\log\beta_r$
because $\psi_{i,t}(\bar R_t)=0$; $\|\bar R_t\|_{X_r^2}\le NX_*P\Delta$ for
nearby $r$ by the Gaussian transfer \sref{mixedsourcev4:gaussian} with
the envelope (T3); $|\psi_{i,s}(\bar k(F_t-F_s))|\le K\Delta N\delta_b\|\dot F\|_{X^2}$
with $\|\dot F_a\|_{X^2}\le NP^{3/2}$; the range is exactly
$\operatorname{ran}\Pi_s$ and $(\mathcal L_s+a_s)$ multiplies the two
columns by $\lambda_{i,s}+a_s\le2a_s$; the impulse gain is $N/P$.
C4, C5: \sref{geomprepv4:prepared}; $\bar k'=k'/J-\epsilon k/J$.
D: Lemma~\ref{fimiv7:pair}.
For the ambient column replace the observed gains by the filtered
field gains \sref{ambientkernelv4:filtered} (prepared and burning: $N$),
the impulse $X^2$ response $N$, and the $F_a$-row ambient gain $NP$ of
Lemma~\ref{fimiv7:Farow}. This bounds the field component $W$ in \eqref{fimiv7:interiorX}. The raw-field estimate in Theorem~\ref{uc8:ambient} follows from $R=W+kF_a$ and the separate bound on $kF_a$ there.
Separated pairs: \sref{allpairv4:separation} and the ordinary moments.
Summing the rows gives \eqref{fimiv7:interiorY}--\eqref{fimiv7:interiorX}: every product
of tube constants in the last column of the table is, after $K_b=K+N(a)Q_*$ and
$\varsigma$ are written out, a monomial of $(1+C_D+C_Z+K+Q_*)^2$ or of
$1+C_P+K_1+X_*$, and its coefficient is at most a polynomial in $a$ times one of the
terms in the bracket of \eqref{fimiv7:theta} (for the rows A1 and A8 note that
$\epsilon\le2(e+\mu)\le2(e+\mu)\sqrt P/\Delta$; for A9, that $H'$ is arbitrary).
\end{proof}

The interior convolution is $o(1)$ relative to the two observation bounds, uniformly
in $S$, by exponential decay of the kernels. The endpoint terms in \eqref{fimiv7:VOC}
determine the scale $\Delta$. The factor $N/\sqrt P$ for prepared sources in the proof of
\cref{fimiv7:Farow} also gives decay relative to $\mathcal S=\Delta+P\Delta^2$ in \cref{uc8:ambient}.

\section{Unstable coordinates in the moving frame}
\label{fimiv7:endpoints}

We estimate the three unstable residues of the frozen kernel and derive equations for their moving coordinates. Their forcing is estimated in \cref{uc8:E3frame,uc8:fast}.

\subsection{Unstable residues from the frozen kernel}
\begin{lemma}[Observed products of unstable columns and rows]
\label{fimiv7:residues}
At one profile, with $\Phi_j,\Psi_j$ as in \eqref{fimiv7:eigvec} (any
normalization with $\Psi_j\Phi_j=1$),
\begin{align}
 \|\Phi_j\Psi_j(\,\cdot\,,0)\|_{\mathcal G\to\mathcal Y}&\le N(a)/P,
 &\|\Phi_j\Psi_j(C_r\,\cdot\,,0)\|_{X\to\mathcal Y}&\le N(a),
 &j\in\{1,2\},\label{fimiv7:frameres}\\
 \|\Phi_{\rm f}\Psi_{\rm f}(\,\cdot\,,0)\|_{\mathcal G\to\mathcal Y}&\le N(a)P,
 &\|\Phi_{\rm f}\Psi_{\rm f}(C_r\,\cdot\,,0)\|_{X\to\mathcal Y}&\le N(a)P^2 .
 \label{fimiv7:fastres}
\end{align}
In particular, for every prepared $g$ and burning $h$,
$|\psi_j(g)|\,(\|\chi_j\|_{Y_0}+|\ell\phi_j|+\lambda_j|k_j|)\le N(a)P^{-1}\|g\|_{\mathcal G}$
and $|\psi_j(C_rh)|\,(\|\chi_j\|_{Y_0}+|\ell\phi_j|+\lambda_j|k_j|)\le N(a)\|h\|_X$
for $j\in\{1,2\}$.
\end{lemma}
\begin{proof}
For $t<0$, \eqref{fimiv7:kernel} gives
$\mathsf K(t)(g,0)=-\sum_je^{\lambda_jt}\Phi_j\Psi_j(g,0)$.
By Lemma~\ref{fimiv7:identification}, observing $(W,k,\partial_t k)$
gives the full filtered kernel at the evolution rate $P_b$.
Corollary~\ref{artificialv4:fullkernel} gives its pointwise prepared
bound at that rate. The finite sum and its observation are continuous
for $t<0$, so the bound for a representative gives
$\|\sum_je^{-\lambda_j\tau}A_j\|_{\mathcal G\to\mathcal Y}\le N(a)e^{-ba\tau}/(P\tau)$
for every $\tau>0$, where $A_j=\Phi_j\Psi_j(\cdot,0)$. Put
$x_j=e^{-\lambda_j/a}$; by \sref{frozenallv4:five}, for large profiles
$x_1\in[e^{-1.1},e^{-0.9}]$, $x_2\in[e^{-2.2},e^{-1.8}]$, and
$x_{\rm f}\le e^{-cP^2/a}$. Evaluating at $\tau=1/a$ and $\tau=2/a$,
\[
 x_1A_1+x_2A_2=F_1-x_{\rm f}A_{\rm f},\qquad
 x_1^2A_1+x_2^2A_2=F_2-x_{\rm f}^2A_{\rm f},
 \qquad\|F_1\|+\|F_2\|\le N(a)a/P,
\]
and the $2\times2$ Vandermonde determinant $x_1x_2(x_2-x_1)$ is bounded
away from zero, so $\|A_1\|+\|A_2\|\le N(a)/P+Cx_{\rm f}\|A_{\rm f}\|$.
Evaluating at $\tau=1/P^2$, where $e^{-\lambda_{\rm f}/P^2}\ge e^{-2\Omega_1}$
and $e^{-\lambda_{1,2}/P^2}\le1$,
$\|A_{\rm f}\|\le C(\|F(1/P^2)\|+\|A_1\|+\|A_2\|)\le N(a)P+C(\|A_1\|+\|A_2\|)$.
Combining, $\|A_1\|+\|A_2\|\le N(a)/P+Ce^{-cP^2/a}N(a)P\le N(a)/P$ and
$\|A_{\rm f}\|\le N(a)P$. The burning case uses
the pointwise burning bound of Corollary~\ref{artificialv4:fullkernel} in the same way with the gains
$N(a)$ in place of $N(a)/P$. The last assertion is the definition of the
$\mathcal Y$ norm applied to $\Phi_j$ via \eqref{fimiv7:coordinates},
using $\|F_a\|_{Y_0}\le NP$ for the term
$\frac{\lambda_j}{\lambda_j+P}(\ell\phi_j)F_a$, whose $Y_0$ norm is at
most $Na|\ell\phi_j|$.
\end{proof}

\subsection{The reduced resolvent at the frame roots}
\begin{lemma}[Observed reduced resolvent at $\lambda_1,\lambda_2$]
\label{fimiv7:reduced}
For $j\in\{1,2\}$ let $S_j=(\lambda_j-\mathcal L)^{-1}(I-\Pi_j)$ be the
reduced resolvent. Then for every prepared $g$ and every $z$ with
$|z-\lambda_j|\le\varepsilon a/2$, where $0<\varepsilon<1/8$ is fixed,
\begin{equation}\label{fimiv7:reducedbound}
\begin{gathered}
 \|Q_p(z-\mathcal L)^{-1}(I-\Pi_j)g\|_{Y_0}+|\ell(z-\mathcal L)^{-1}(I-\Pi_j)g|
 \le N(a)P^{-1}\|g\|_{\mathcal G},\\
 \|(z-\mathcal L)^{-1}(I-\Pi_j)\|_{X^2\to X^2}\le N(a).
\end{gathered}
\end{equation}
Moreover $\|Q_p\Pi_jg\|_{Y_0}+|\ell\Pi_jg|\le N(a)P^{-1}\|g\|_{\mathcal G}$,
i.e. $|\psi_j(g)|(\|\chi_j\|_{Y_0}+|\ell\phi_j|)\le N(a)P^{-1}\|g\|_{\mathcal G}$.
\end{lemma}
\begin{proof}
Since $\lambda_j/a\to j$, the circle
$\Gamma_j=\{|z-\lambda_j|=\varepsilon a\}$ lies in
$\varepsilon/2\le |z/a-j|\le 2\varepsilon$ for large $\beta$.
Applying \sref{prelowv4:theorem} on this fixed scaled annulus gives
$\|Q_p(z-\mathcal L)^{-1}g\|_{Y_0}+|\ell(z-\mathcal L)^{-1}g|\le N(a)P^{-1}\|g\|_{\mathcal G}$,
and \sref{fixedlowv4:resolvent} gives $\|(z-\mathcal L)^{-1}\|\le N(a)$
there. By \sref{frozenallv4:five}, $\Gamma_j$ encloses only $\lambda_j$.
Apply \eqref{frozen:circle} with $\mathcal O=I,Q_p,\ell$ on this circle.
The factor is at most two on $|z-\lambda_j|\le\varepsilon a/2$,
giving \eqref{fimiv7:reducedbound}. For $\mathcal O\Pi_jg$ the factor
$\varepsilon a$ is absorbed in $N(a)$. Finally
$Q_p\Pi_jg=\psi_j(g)Q_p\phi_j=\psi_j(g)\chi_j$ and
$\ell\Pi_jg=\psi_j(g)\ell\phi_j$.
\end{proof}

\begin{corollary}[Structure of the $\lambda_2$ column]
\label{fimiv7:lambda2}
Put $\phi_2=\Pi_2F_a$. This column is nonzero for large $\beta$,
and with this choice $\psi_2(F_a)=1$. We have
$\phi_2=F_a+\varrho_2$ with
\begin{equation}\label{fimiv7:rho2}
\begin{gathered}
 \varrho_2=-(I-\Pi_2)F_a=2\mu(2a-\mathcal L)^{-1}(I-\Pi_2)F_0,\\
 \|\varrho_2\|_{X^2}\le N(a)\mu P,\qquad
 \|Q_p\varrho_2\|_{Y_0}+|\ell\varrho_2|\le N(a)\mu\sqrt P .
\end{gathered}
\end{equation}
Consequently $\ell\phi_2=1+O(N\mu\sqrt P)$, $\chi_2=\phi_2-(\ell\phi_2)F_a$
satisfies $\|\chi_2\|_{Y_0}\le N(a)\mu\sqrt P$, and in this
normalization the augmented column has
\begin{equation}\label{fimiv7:Phi2}
 \|\Phi_2\|_{\mathcal Y}\le N(a)a,\qquad k_2=\frac{P(1+O(N\mu\sqrt P))}{\lambda_2+P},
 \qquad \lambda_2k_2=2a(1+o(1)).
\end{equation}
\end{corollary}
\begin{proof}
$(\mathcal L-2a)F_a=2\mu F_0$ and $\Pi_2$ commutes with $\mathcal L$, so
$(\mathcal L-2a)(I-\Pi_2)F_a=2\mu(I-\Pi_2)F_0$; since $\lambda_2/a\to2$
(\sref{frozenallv4:five}), the point $2a$ satisfies
$|2a-\lambda_2|\le\varepsilon a/2$ for large $\beta$, so that
Lemma~\ref{fimiv7:reduced} applies at $z=2a$ to the
prepared source $F_0$ of norm $NP^{3/2}$ (Lemma~\ref{fimiv7:P32}) and
gives \eqref{fimiv7:rho2}. Since $\ell F_a=1$ and $N\mu\sqrt P=o(1)$,
we have $\ell\Pi_2F_a=1+o(1)$. Thus $\phi_2\ne0$ and the chosen
normalization is valid. Also $\chi_2=\varrho_2-(\ell\varrho_2)F_a$, whose $Y_0$ norm is
$\|Q_p\varrho_2\|_{Y_0}\le N\mu\sqrt P$. Finally
$\Phi_2=(\chi_2+\frac{\lambda_2}{\lambda_2+P}(\ell\phi_2)F_a,\,k_2)$ with
$\|F_a\|_{Y_0}\le NP$ gives \eqref{fimiv7:Phi2}.
\end{proof}

We record the resulting approximation in $Y_0\times\mathbb C$.
By Section~\ref{uc8:frame}, $|\lambda_2-2a|\le N(a)/P$. Hence
$k_2=1+O(N\mu\sqrt P+Na/P)$. Since the field component of $\Phi_2$ is
$\chi_2+(\lambda_2 k_2/P)F_a$, we obtain
\[
 \bigl\|\Phi_2-(2aF_a/P,1)\bigr\|_{Y_0\times\mathbb C}
 \le N(a)(\mu\sqrt P+P^{-1})\le N(a)\mu\sqrt P ,
\]
where the last inequality uses $L<3/2$. Its coordinate
$\Psi_2(W,k)=\psi_2(W)+k$ is the filter variable corrected by the
$\psi_2$-content of $W$. No corresponding identity is available for
$\lambda_1$ or $\lambda_{\rm f}$, and none is needed in this part: only
the products of Lemma~\ref{fimiv7:residues} enter. The pinned structure
of both frame eigenvectors is proved in Part~\ref{evo:bounds} (\cref{uc8:pinned}).

\subsection{Exact unstable coordinates in the moving frame}
Normalize the unstable columns and rows along the chart by
\begin{equation}\label{fimiv7:normalization}
 \Psi_j^{(t)}\Phi_j^{(t)}=1,
\end{equation}
with $\Phi_j^{(t)}$ locally $C^1$ in $t$ (possible since the eigenvalues
are simple and the family is $C^1$ in the realization of
\sref{ampparamv4:domain}; see \cref{rc9:reg}). A normalization by the
observation norm, $\|\Phi_j^{(t)}\|_{\mathcal Y_t}=1$, is not
differentiable in general and is not used; Part~\ref{evo:bounds} works with the
gauge-free coordinates of \cref{uc8:exactODE}. Define the moving-frame
coordinates
\begin{equation}\label{fimiv7:zeta}
 \zeta_j(t)=\Psi_j^{(t)}\bigl((\bar W,\bar k)(t)\bigr)=\psi_j^{(t)}(\bar R_t),
 \qquad j\in\{1,2,{\rm f}\}.
\end{equation}

\begin{proposition}[Exact unstable equations and stable representation]
\label{fimiv7:unstableODE}
Along a classical solution of \eqref{fimiv7:divided},
\begin{equation}\label{fimiv7:zetaODE}
 \zeta_j'=\lambda_j(t)\zeta_j+\psi_j^{(t)}(H_t)+e_t\,\dot\psi_j^{(t)}(\bar R_t),
\end{equation}
and with $\gamma_j=\psi_j(\dot\phi_j)$ and $S_j$ the reduced resolvent,
\begin{equation}\label{fimiv7:rowderivative}
 \dot\psi_j(\bar R)=-\gamma_j\zeta_j+\psi_j\bigl(\dot{\mathcal L}S_j\bar R\bigr),
 \qquad S_j=(\lambda_j-\mathcal L)^{-1}(I-\Pi_j),\qquad
 \dot{\mathcal L}=\dot aD+\dot\mu E_{11}+\dot{\mathsf B},
\end{equation}
where $\mathsf B$ is the reaction multiplier matrix of $\mathcal L$.
At every $s\in[s_0,S]$,
\begin{equation}\label{fimiv7:split}
 (\bar W,\bar k)(s)=e^{B_s(s-s_0)}P_s^-(\bar W,\bar k)(s_0)
 +\int_{s_0}^se^{B_s(s-t)}P_s^-\mathfrak F_s(t)\,dt
 +\sum_j\zeta_j(s)\Phi_j^{(s)} .
\end{equation}
\end{proposition}
\begin{proof}
$\zeta_j'=\psi_j(\bar R')+e\dot\psi_j(\bar R)$ and
$\psi_j(\bar R')=\psi_j(\mathcal A\bar R+H)=\lambda_j\zeta_j+\psi_j(H)$,
using $\Pi\bar R=0$ and $\psi_j\mathcal A=\psi_j\mathcal L Q=\lambda_j\psi_j$.
Differentiating $\psi_j(\mathcal L-\lambda_j)=0$ gives
$\dot\psi_j(\mathcal L-\lambda_j)=\dot\lambda_j\psi_j-\psi_j\dot{\mathcal L}$
on the domain; apply it to $S_j\bar R$, for which
$(\mathcal L-\lambda_j)S_j\bar R=-(I-\Pi_j)\bar R$ and
$\psi_j(S_j\bar R)=0$, to get
$\dot\psi_j((I-\Pi_j)\bar R)=\psi_j(\dot{\mathcal L}S_j\bar R)$; and
$\dot\psi_j(\Pi_j\bar R)=\zeta_j\dot\psi_j(\phi_j)=-\gamma_j\zeta_j$ from
$\psi_j\phi_j\equiv1$. Adding the two parts gives
\eqref{fimiv7:rowderivative}. For \eqref{fimiv7:split},
$P_s^+(\bar W,\bar k)(s)=\sum_j\Phi_j^{(s)}\Psi_j^{(s)}((\bar W,\bar k)(s))
=\sum_j\zeta_j(s)\Phi_j^{(s)}$ by definition of the coordinates, and the
stable part is the forward variation-of-constants formula of
Proposition~\ref{fimiv7:representation}.
\end{proof}

\begin{lemma}[Comparison of the initial and moving scales]
\label{fimiv7:initial}
Under the chart bounds, for each fixed $b>0$ and all sufficiently large $\beta_0$,
\[
  \Delta(s_0)J(s)e^{-ba_s(s-s_0)}\le\Delta(s),\qquad s\ge s_0
\]
on the chart interval.
\end{lemma}
\begin{proof}
By \eqref{fimiv7:speedbounds}, $e=2Aa/(pB)(1+o(1))$ uniformly,
where $A=1+o(1)$. The logarithmic growth of $B$ is at least $pe$,
whereas that of $a$ is $e\dot a/a=o(e)$. Thus $a/B$ decreases and
$e(s)\le 2e(s_0)$ for large initial profiles.
Since $J'/J=e+A\mu$ and $\Delta=M_0(a)\beta^{1-p}$,
\[
 \frac{d}{ds}\log\frac{J}{\Delta}
   =pe+A\mu-e\dot a\,\frac{M_0'(a)}{M_0(a)}.
\]
Here $M_0$ is a fixed positive polynomial at large $a$, so
$M_0'/M_0=O(1/a)$. The right side tends uniformly to zero as $\beta_0\to\infty$
by the chart bounds. It is therefore at most $ba(s_0)\le ba_s$ throughout
the interval. Integration and $J(s_0)=1$ give the inequality.
\end{proof}

\evolutiongroup{Estimates for the perturbation in forward time}\label{evo:bounds}
\section{Conventions and profile hypotheses}
\label{uc8:scope}

We control the two central coefficients and the three unstable coordinates.
The weak coefficient stays inside its prescribed bound. The amplitude coefficient and
the three unstable coordinates are outgoing at the boundary and will be selected
through the initial data. For the remaining field the forward estimate is
\cref{uc8:ambient}.

\subsection{Conventions}
Notation is that of Part~\ref{evo:formulation}. In particular $1<p<L=\nu^{-1}<\frac32$, $\nu\in(\frac23,1)$,
$a\asymp\log\beta$, $P=P_b\asymp\beta a$, $\mu\asymp_{\rm pol}P^{-L}$,
$\Delta=M_0(a)\beta^{1-p}$, $e=\beta_s/\beta\asymp a\beta^{-p}$, $\epsilon=e+A\mu$,
$m=e^{-ax^2/2}$, $m_\nu=m^L$, $X=L^2(m\,dx)$, the observation norm $Y_0$ on the strip
$I_M=\{|\eta|\le M\log P\}$, $\eta=c_0+P(x-1)$, the prepared norm $\mathcal G$, the pin
$\ell$ with $\ell F_a=1$, $Q_p=I-F_a\ell$, and $\mathcal Y=Y_0\times\mathbb C^2$.
$N(a)$ denotes fixed polynomials. We also write
\[
 N_\sharp=N(a)\,P^{o(1)}
\]
for a polynomial times a factor $P^{\omega(\beta)}$ with $\omega(\beta)\to0$. The frame estimate in Section~\ref{uc8:frame} allows the factor arising from $\lambda_1$ to be bounded uniformly for each fixed admissible $\nu$. The estimates retain the larger allowance in $N_\sharp$. All functions are real.

Unbarred variables are used: $U=V+bF_a$, $q_i=\psi_i(U)$, $R=QU$, $W=R-kF_a$, with
\begin{equation}\label{uc8:Ueq}
 U_s=(\mathcal L_\beta+\epsilon)U+\mathcal G_U,\qquad
 R_s=(\mathcal L_\beta+\epsilon)R+H^\natural,\qquad
 H^\natural=Q\mathcal G_U-e\sum_i\phi_i\dot\psi_i(R)-e\sum_iq_iM_i,
\end{equation}
which are \cref{fimiv7:Uequation} and \cref{fimiv7:Req}. The division by $J$ is used only
inside frozen kernel representations.

\subsection{Profile hypotheses}
\label{uc8:profile}
The frozen statements below use the profile bounds (H1)--(H4) of
\sref{directv4:hyp:H}, verified for the constructed family in \sref{directv4:actual}, on
strips $|\eta|\le Z$, $Z=K\log P$, with $K$ as large as needed:
\begin{itemize}
\item[(H1)] $N^{-1}\le Pm(1)\le N$, $N^{-1}P^{-L}\le\mu\le NP^{-L}$, and $0<f\le f(0)\le P$ on
 $[0,x(-Z)]$;
\item[(H2)] with $q_\beta=E/(\nu P^2)\le\frac12(1+N(a)/P)^2$ (\sref{assemblev3:scales}; the
 bound $\frac12$ is exact for the scale defined by the maximum of $E$),
 $f_\beta(\eta)=f(x)$, $q=\frac12e^{-\vartheta}$:
 $|q_\beta-q|+|f_\beta-\vartheta|\le N(a)P^{-1}(1+|\eta|)^{k_2}$ on $|\eta|\le Z$, where the
 inner profile solves $\vartheta''=q\vartheta$, $\vartheta=c_0-\eta+o(1)$ at $-\infty$,
 $\vartheta\to0$ at $+\infty$;
\item[(H3)] $q_\beta(1-f_\beta)\ge c_h$ for $\eta_h\le\eta\le\eta(2)$;
 $c_hP^2(1+x)^{-2}\le E\le C_fP^2(1+x)^{-2}$ for $x\ge2$;
 $f\le C_fe^{-c_f(\eta-\eta_h)}$ for $\eta_h\le\eta\le\eta(2)$ and $Ef\le e^{-c_fP}(1+x)^{-1}$
 for $x\ge2$;
\item[(H4)] $E\le C_fP^2e^{-Z}$ on $[0,x(-Z)]$.
\end{itemize}
For (H5) we use \eqref{strip:frame}, with $h=-\vartheta'$.
The bounds in (H6) follow from the proof of Lemma~\ref{centralenvv4:forcing}.
On the strip $|\dot w_0|+|\dot r/r|\le N(a)$ with $r=LEf$.
On the hot half-line $|\dot w_0|\le C$ and $|\dot r/r|\le CP(1+x)$.
On the cold interval $|\dot E|\le CPE$ and $|\dot{(Ef)}|\le CP^2E$ pointwise. Indeed,
\eqref{assemblev3:parameter-functions} gives
$|\dot r/r|\le C(1+|\eta|)\le CP$ on the cold interval, where $f\le P$
by {\rm(H1)}, and $\dot{(Ef)}=Ef\,\dot r/r$. In (H7) we assume $\|F_a\|_{X^2}+\|F_0\|_{X^2}+\|\dot S\|_{X^2}
\le N(a)P$, $\|DF_a\|_{X^2}+\|DG\|_{X^2}\le N(a)P$ and $\sup_{[0,3]}|\dot F_a|\le N(a)P^2$
(\sref{filteredprepv6:Favalues}, \sref{geomprepv4:stronger}, \sref{geomprepv4:prepared},
\cref{fimiv7:P32}), where $G=\dot S+(\dot a/2a)F_a$, so that $\dot F_a=D\dot S=DG-(\dot a/2a)DF_a$
and $\|\dot F_a\|_{X^2}\le N(a)P$.

We recall from Section~\ref{foundationv3:inner} that $h=-\vartheta'$
decreases from one to zero and $h(\eta)\asymp e^{-\eta/\sqrt2}$ for $\eta\ge0$.

\section{Four elementary tools}
\label{uc8:tools}

Write $A_d=d\partial_x^2-ax\partial_x$ and $m_d=e^{-ax^2/(2d)}$, so $m_1=m$, $m_\nu=m^L$, and
$d(m_dy')'=m_dA_dy$. All functions in this section are real.

\begin{lemma}[Cold comparison]
\label{uc8:coldcomp}
Let $d\in\{\nu,1\}$, $0<x_c\le1$, $\lambda'>0$, and let $y\in C^2[0,x_c]$ satisfy $y'(0)=0$
and $(\lambda'-A_d)y=g$.
\begin{enumerate}
\item[(a)] If $0<\theta\le1$ and $\kappa_0:=\lambda'-\theta a>0$, then for $0\le x\le x_c$
\begin{align*}
 |y(x)|&\le\Bigl(\frac{m_d(x_c)}{m_d(x)}\Bigr)^{\theta}|y(x_c)|
 +\frac{\sup_{[0,x_c]}|g|}{\kappa_0\,m_d(x)^{\theta}},\\
 |y'(x_c)|&\le\frac{\lambda'}{d}\,m_d(x_c)^{\theta-1}|y(x_c)|
 +\Bigl(1+\frac{\lambda'}{\kappa_0}\Bigr)\frac{\sup|g|}{d\,m_d(x_c)} .
\end{align*}
\item[(b)] If $\Theta\ge\max(1,\lambda'/a)$ and $y(x_c)>0$, then
 $y(x)\ge(m_d(x_c)/m_d(x))^{\Theta}y(x_c)-\sup|g|/\lambda'$ on $[0,x_c]$.
\end{enumerate}
\end{lemma}
\begin{proof}
For $\omega_\theta=m_d^{-\theta}$ one computes
$(\lambda'-A_d)\omega_\theta=\omega_\theta[\lambda'-\theta a+\theta(1-\theta)a^2x^2/d]$.
(a) This is at least $\kappa_0\omega_\theta$. Put
$C_*=|y(x_c)|/\omega_\theta(x_c)+\sup|g|/\kappa_0$ and $Y_\pm=C_*\omega_\theta\mp y$. Then
$(\lambda'-A_d)Y_\pm\ge C_*\kappa_0\omega_\theta-|g|\ge0$ (as $\omega_\theta\ge1$),
$Y_\pm(x_c)\ge0$ and $Y_\pm'(0)=0$. At a negative interior minimum, or at a negative
minimum at $0$ (where $Y_\pm''(0)\ge0$ by evenness), $A_dY_\pm\ge0$ and so
$(\lambda'-A_d)Y_\pm\le\lambda'Y_\pm<0$, a contradiction; hence $Y_\pm\ge0$, which is the
first bound (use $C_*\omega_\theta(x)\le(m_d(x_c)/m_d(x))^\theta|y(x_c)|+\sup|g|/(\kappa_0m_d(x)^\theta)$).
For the derivative integrate $d(m_dy')'=m_d(\lambda'y-g)$ from $0$ to $x_c$ and insert the
first bound: $\int_0^{x_c}m_d|y|\le|y(x_c)|m_d(x_c)^\theta\int_0^{x_c}m_d^{1-\theta}
+(\sup|g|/\kappa_0)\int_0^{x_c}m_d^{1-\theta}$ and $\int_0^{x_c}m_d^{1-\theta}\le x_c\le1$.
(b) For $\Theta\ge1$ and $\Theta\ge\lambda'/a$ the bracket is nonpositive, so
$(\lambda'-A_d)\omega_\Theta\le0$. The function
$Y=y-y(x_c)\omega_\Theta/\omega_\Theta(x_c)+\sup|g|/\lambda'$ satisfies
$(\lambda'-A_d)Y\ge g+\sup|g|\ge0$, $Y(x_c)\ge0$, $Y'(0)=0$, and the same minimum principle
gives $Y\ge0$.
\end{proof}

\begin{lemma}[Polynomial maximum principle on a half-line]
\label{uc8:hotmax}
Let $x_1\ge\frac12$, $d\in(0,1]$, $k\ge0$, $a\ge16(1+k^2)$, $\lambda'\ge a/8$, and let
$c_*\ge0$ be continuous on $[x_1,\infty)$. Let $y\in C^2[x_1,\infty)$ satisfy
$|y(x)|\le C_y(1+x)^{k_0}$ for some finite $C_y,k_0$ and $(\lambda'+c_*-A_d)y=g$ with
$|g(x)|\le G(1+x)^k$. Then
\[
 |y(x)|\le(1+x)^k\max\Bigl(\frac{|y(x_1)|}{(1+x_1)^k},\frac{2G}{\lambda'}\Bigr),\qquad x\ge x_1 .
\]
\end{lemma}
\begin{proof}
$\omega=(1+x)^k$ satisfies $(\lambda'+c_*-A_d)\omega\ge\omega(\lambda'-dk^2)\ge(\lambda'/2)\omega$,
and $\omega_2=e^{ax^2/(4d)}$ satisfies
$(\lambda'+c_*-A_d)\omega_2=\omega_2[\lambda'+c_*-a/2+a^2x^2/(4d)]\ge0$ for $x\ge\frac12$,
$a\ge8$. With $C_0$ the maximum in the statement, the functions
$C_0\omega+\epsilon\omega_2\mp y$ are supersolutions, are nonnegative at $x_1$, and are
positive for large $x$ because $y$ is polynomially bounded; the minimum principle on
$[x_1,x_n]$, $x_n\to\infty$, and then $\epsilon\to0$ give the claim.
\end{proof}

\begin{lemma}[Decay on the strip]
\label{uc8:strip}
Let $y\in C^2[\eta_0-\ell,\eta_0+\ell]$ satisfy $y_{\eta\eta}=by_\eta+cy+G$ with
$c\ge c_1>0$ and $|b|\le\sqrt{c_1}$. Then
$|y(\eta_0)|\le2e^{-\sqrt{c_1}\ell/2}\sup|y|+\sup|G|/c_1$.
\end{lemma}
\begin{proof}
With $\kappa=\sqrt{c_1}/2$, $M=\sup|y|$, $G_*=\sup|G|$ and
$\omega=M\cosh(\kappa(\eta-\eta_0))/\cosh(\kappa\ell)+G_*/c_1$, one has
$\omega''-b\omega'-c\omega\le M\cosh(\cdot)[\kappa^2+|b|\kappa-c_1]/\cosh(\kappa\ell)-G_*\le-G_*$,
so $-(\omega\mp y)''+b(\omega\mp y)'+c(\omega\mp y)\ge0$ with nonnegative boundary values;
the minimum principle ($c>0$) gives $|y(\eta_0)|\le\omega(\eta_0)$.
\end{proof}

In inner variables the system $(z-\mathcal L)Y=g$ reads, with $Y=(y_u,y_v)$ and
$'=P\partial_\eta$,
\begin{equation}\label{uc8:innersystem}
\begin{aligned}
 y_{u,\eta\eta}&=\frac{ax}{\nu P}y_{u,\eta}+\frac{z-\mu}{\nu P^2}y_u
     +q_\beta(y_u+f_\beta y_v)-\frac{g_u}{\nu P^2},\\
 y_{v,\eta\eta}&=\frac{ax}{P}y_{v,\eta}+\frac{z}{P^2}y_v
     -q_\beta(y_u+f_\beta y_v)-\frac{g_v}{P^2},
\end{aligned}
\end{equation}
because $E=\nu P^2q_\beta$ and $LE=P^2q_\beta$. On $|\eta|\le Z$ and for $|z|\le P$ the
diagonal drift is bounded by one, and the zeroth-order coefficients
are bounded by $N(a)$ by (H2), since $f_\beta\le C(1+Z)$.
Lemma~\ref{local:interval} on a unit interval gives
\begin{equation}\label{uc8:stripderivative}
 |Y_\eta(\eta_0)|\le N(a)\sup_{|\eta-\eta_0|\le1}|Y|+CP^{-2}\sup_{|\eta-\eta_0|\le1}|g| .
\end{equation}

\begin{lemma}[Weighted energy estimate]
\label{uc8:energy}
Let $\lambda\ge0.9a$ and let $Y=(y_u,y_v)\in C^2$ with $Y'(0)=0$, $Y$ and $Y'$ polynomially
bounded, satisfy $(\lambda-\mathcal L)Y=g$. Let the strip width $M$ in $Y_0$ be at least a
fixed $M_1(L,c_f)$. Then
\begin{align}
 \tfrac\lambda4\|Y\|_{X^2}^2+\nu\|Y'\|_{X^2}^2
 &\le\|g\|_{X^2}\|Y\|_{X^2}+N(a)\|Y\|_{Y_0}^2+\mathcal H_1,\label{uc8:en1}\\
 \tfrac\lambda4\|xY\|_{X^2}^2+\nu\|xY'\|_{X^2}^2
 &\le\|xg\|_{X^2}\|xY\|_{X^2}+\|Y\|_{X^2}^2+N(a)\|Y\|_{Y_0}^2+\mathcal H_{x^2},
 \label{uc8:en2}
\end{align}
where, for $w\in\{1,x^2\}$,
$\mathcal H_w=(L+1)\int_{\eta>M\log P}wE|y_u||y_v|m\,dx
\le N(a)P\|Y\|_{Y_0}\|\sqrt wY\|_{X^2}$. Consequently
\begin{equation}\label{uc8:Dbound}
 \|xY\|_{X^2}+\|DY\|_{X^2}\le N(a)\bigl[\|(1+x)g\|_{X^2}+\|Y\|_{X^2}+P\|Y\|_{Y_0}\bigr].
\end{equation}
If in addition $|y_u|\le\sigma_u(1+x)^J$ and $|y_v|\le\sigma_v(1+x)^J$ for $\eta\ge M\log P$,
then $\mathcal H_w\le N(a)P\sigma_u\sigma_v$.
\end{lemma}
\begin{proof}
For a scalar $y$ with $y'(0)=0$ and Gaussian decay of the boundary terms,
\[
 \int(-dy''+axy')wy\,m=
 \begin{cases}
  d\|y'\|^2+(1-d)\tfrac a2\int y^2(ax^2-1)m,& w=1,\\[2pt]
  d\|xy'\|^2-d\|y\|^2+da\|xy\|^2+(1-d)a\bigl[\tfrac a2\|x^2y\|^2-\tfrac32\|xy\|^2\bigr],& w=x^2,
 \end{cases}
\]
by integration by parts ($\int xyy'm=-\frac12\|y\|^2+\frac a2\|xy\|^2$,
$\int x^3yy'm=-\frac32\|xy\|^2+\frac a2\|x^2y\|^2$). Multiply the fuel equation
$\lambda y_u-A_\nu y_u-\mu y_u+E(y_u+fy_v)=g_u$ by $wy_um$, the temperature equation
$\lambda y_v-A_1y_v-LE(y_u+fy_v)=g_v$ by $wy_vm$, and add. The reaction terms give
$\int wEy_u^2m\ge0$ and a remainder bounded by
$L\int wE|y_u||y_v|m+\int wEf(|y_u||y_v|+Ly_v^2)m$. On the cold part $\eta<-M\log P$,
$E(1+f)\le C_fP^{3-M}$ by (H1), (H4); on the strip $E(1+f)\le N(a)P^2$, $w\le4$ and
$\int_{I_M}m\,dx\le N(a)P^{-2}$, so the strip contributes $N(a)\sup_{I_M}|Y|^2$; on the hot
part $Ef\le CP^{2-c_fM}$ by (H3) (no bound for $f$ alone is needed), so the terms
containing $Ef$ are at most $P^{-3}\|\sqrt wY\|^2$, which leaves $\mathcal H_w$. Since
$(1-\nu)\frac a2+\mu+2P^{-3}\le\frac34\lambda$ (case $w=1$) and
$\frac32(1-\nu)a+\mu+2P^{-3}\le\frac34\lambda$ (case $w=x^2$) for $\nu\ge\frac23$,
$\lambda\ge0.9a$ and large $\beta$, the negative terms are absorbed and
\eqref{uc8:en1}--\eqref{uc8:en2} follow. For $\mathcal H_w$ use
$\int_{\rm hot}wE|y_u||y_v|m\le\|\sqrt Ey_u\|_X\|w\sqrt Ey_v\|_X$, $w\sqrt E\le CP\sqrt w$,
and $\|\sqrt Ey_u\|_X\le a^{1/4}\|Y\|_{Y_0}$; under the pointwise assumptions use instead
$E\le CP^2$ and $\int_{\rm hot}(1+x)^{2J+2}m\le N(a)/P$. Finally \eqref{uc8:en2} gives
$\|xY\|\le N(\|xg\|+P\|Y\|_{Y_0}+\|Y\|)$ and then
$\|xY'\|^2\le N(\|xg\|+P\|Y\|_{Y_0}+\|Y\|)^2$, which is \eqref{uc8:Dbound}.
\end{proof}

\section{\texorpdfstring{The two frame eigenvectors are pinned multiples of $F_a$}{Pinning the two frame eigenvectors}}
\label{uc8:frame}

Let $j\in\{1,2\}$, and let $\phi_j=(u,v)$ be a real eigenvector of $\mathcal L$ for the frame
eigenvalue $\lambda_j$ of \sref{frozenallv4:five}; thus $0.9a\le\lambda_j\le2.1a$ for large
profiles, $\lambda_1/a\to1$, $\lambda_2/a\to2$. Put $c_j=\ell\phi_j$,
$\chi_j=\phi_j-c_jF_a$, and
\[
 \delta_j=\Bigl(1-\frac{\lambda_j-\mu}{a}\Bigr)_++\frac2{\log P},\qquad
 \varpi_j=(N_0P)^{L\delta_j},
\]
where $N_0(a)$ is the polynomial with $m(1)\ge(N_0P)^{-1}$ from {\rm(H1)}. Since $\lambda_2/a\to2$, we have $\varpi_2\le e^{2L}N_0^{2L/\log P}$ for large $a$, so $\varpi_2$ is bounded.

To bound $\varpi_1$ we need a rate of convergence for $\lambda_1/a$. We estimate both frame eigenvalues at once. For each fixed admissible $\nu<1$, the reduction in \sref{lowv4:theorem} gives
\[
 |\lambda_1-a|+|\lambda_2-2a|\le N_\nu(a)/P .
\]
Here and below $N_\nu$ denotes a fixed polynomial whose coefficients may depend on $\nu$.
To prove the estimate, set $b=z/(2a)$ and $b_j=j/2$.
At $x=1$ let $V_d(b)$ be the logarithmic derivative of the even solution $g_d$ of
$d g_d''+axg_d'=(2ab-a)g_d$, with $g_d(0)=1$.
The numerator of the scalar outer coefficient is $V_\nu(b-\mu/(2a))-V_1(b)$.
The expansion in \sref{lowv4:outer} holds holomorphically on fixed disks about both $b_j$.
By Cauchy's estimate it gives $|\partial_b V_\nu|\le C$ on smaller disks.
The shift by $\mu/(2a)$ therefore costs at most $C\mu/a$.

At $b_1$ the solution is identically one for both diffusivities. At $b_2$ differentiating the even equation gives
$d g_d'''+axg_d''=0$ and $g_d''(0)=a/d$. Thus
\[
 g_d''(x)=(a/d)e^{-ax^2/(2d)},\qquad
 g_d(x)-xg_d'(x)=e^{-ax^2/(2d)} .
\]
Consequently $V_d(b_2)=1-e^{-a/(2d)}/g_d(1)$, where $g_d(1)\ge1$.
The denominator in the outer coefficient has size comparable to $a$ on both disks by \sref{lowv4:outer}. Since $P\asymp \sqrt a\,e^{a/2}$ and $\mu\le N_\nu(a) P^{-1/\nu}$, this gives $|c_{\rm out}(2ab_j)|\le N_\nu(a)/P$.

In the proof of \sref{lowv4:theorem} the perturbation of the limiting compact operator is the sum of a fixed rank-one operator times $c_{\rm out}$ and an error of norm $N_\nu(a)/P$. At $b_j$ both terms have norm at most $N_\nu(a)/P$. The complementary inverse is uniformly bounded, so the scalar Schur complement $s(2ab_j)$ has the same bound, including its quadratic term. The holomorphic functions $b\mapsto a^2s(2ab)$ converge locally uniformly to $-3(1-\nu)(1-b)(1-2b)$ by the same theorem. Their derivatives converge on smaller disks. On a fixed real interval about each $b_j$ the derivative therefore has constant sign and modulus at least $c_\nu>0$. The corresponding real root $\lambda_j/(2a)$ lies in that interval for large $a$. The mean value theorem gives $|\lambda_j-ja|\le 2a^3|s(2ab_j)|/c_\nu$, which proves the estimate. In particular $\delta_1\log P\le2+o(1)$ and both $\varpi_j$ remain bounded.

We first impose the following growth condition.
\begin{itemize}
\item[(Q)] $|\phi_j(x)|+|\phi_j'(x)|\le C_\phi(1+x)$ for some finite $C_\phi$
 (not quantitative).
\end{itemize}
The comparison uses {\rm(Q)} only to ensure that the suprema on the hot
half-line are finite. The estimates are independent of $C_\phi$.
In Section~\ref{uc8:reduced} the following condition would likewise
justify the integrations by parts for resolvent solutions.
\begin{itemize}
\item[(Q$'$)] if $g$ is smooth and polynomially bounded and $Y\in D(\mathcal L)$ solves
 $(\lambda-\mathcal L)Y=g$ with $\lambda\ge a/8$, then $Y$ and $Y'$ are polynomially
 bounded (not quantitatively).
\end{itemize}
Proposition~\ref{rc9:Qfree} proves the required estimates on the Gaussian
operator domain and removes both growth conditions.

\begin{theorem}[Pinned structure of the frame eigenvectors]
\label{uc8:pinned}
Assume {\rm(H1)--(H5)} with $K$ sufficiently large and {\rm(Q)}. Then $c_j\ne0$ and
\begin{align}
 \sup_{|\eta|\le Z}|\phi_j|&\le3P|c_j|,
 &\|\chi_j\|_{Y_0}&\le N(a)\varpi_j|c_j|,\label{uc8:pin1}\\
 N(a)^{-1}\sqrt P|c_j|&\le\|\phi_j\|_{X^2}\le N(a)\sqrt P|c_j|,
 &\|D\phi_j\|_{X^2}&\le N(a)P|c_j|,\label{uc8:pin2}\\
 \|\phi_j\|_{\mathcal G}&\le N(a)P|c_j|,
 &\|D\phi_j\|_{\mathcal G}&\le N(a)P^2|c_j|,\label{uc8:pin3}
\end{align}
and for every fixed $H$, after enlarging $K$, with $J=1$ and for $\eta\ge Z$,
\begin{equation}\label{uc8:hotsharp}
 |u(x)|+|xu'(x)|\le P^{1-H}|c_j|(1+x)^J,\quad
 |v'(x)|\le N(a)P|c_j|(1+x)^J,\quad
 |v(x)|\le N(a)\varpi_j|c_j|(1+x)^J .
\end{equation} Consequently the
augmented column $\Phi_j=(\phi_j-k_jF_a,k_j)$, $k_j=Pc_j/(\lambda_j+P)$, and the row
$\psi_j$ with $\psi_j\phi_j=1$ satisfy
\begin{equation}\label{uc8:rj}
 \tfrac12|c_j|\le\|\Phi_j\|_{\mathcal Y}\le N(a)\varpi_ja|c_j|,\qquad
 \mathfrak r_j:=\|\Phi_j\|_{\mathcal Y}\|\psi_j\|_{(X^2)^*}\le\frac{N(a)\varpi_ja}{\sqrt P}.
\end{equation}
\end{theorem}

\begin{proof}
Write $x_c=x(-Z)$, $x_Z=x(Z)$, $\mathfrak A_0=\sup_{|\eta|\le Z}(|u|+|v|)$,
$\mathfrak A=\sup_{|\eta|\le Z}(|u|+|v|+|u_\eta|+|v_\eta|)$, and $\tilde D=u+v$. The
equations are
\begin{equation}\label{uc8:eig}
 (\lambda_j-\mu-A_\nu)u=-E(u+fv),\qquad(\lambda_j-A_1)v=LE(u+fv),
\end{equation}
and, multiplying the first by $L$ and adding,
\begin{equation}\label{uc8:Dtilde}
 (\lambda_j-A_1)\tilde D=-(L-1)(\lambda_ju+axu')+L\mu u .
\end{equation}

\emph{Step 1: cold side.} On $[0,x_c]$, $|E(u+fv)|\le C_fP^{3-K}(|u|+|v|)$ by {\rm(H1)},
{\rm(H4)}. Apply Lemma~\ref{uc8:coldcomp}(a) to both equations with $\theta=1-\delta_j$; then
$\kappa_0\ge2a/\log P\ge2$ and $m_d(x_c)^{\theta-1}\le m_\nu(1)^{-\delta_j}\le\varpi_j$.
With $\mathfrak M=\sup_{[0,x_c]}(|u|+|v|)$ this gives
$\mathfrak M\le|u(x_c)|+|v(x_c)|+(N_0P)^LC_fP^{3-K}\mathfrak M$, hence
$\mathfrak M\le2\mathfrak A_0$ for $K\ge L+5$. Taking $K>L+6$ makes
$2N_0^LC_fP^{L+3-K}\le P^{-3}$ for large $P$. Thus
$|y(x)|\le(m_d(x_c)/m_d(x))^{\theta}|y(x_c)|+P^{-3}\mathfrak A_0$ for $y=u$ ($d=\nu$) and
$y=v$ ($d=1$), and
\begin{equation}\label{uc8:coldend}
 |u'(x_c)|+|v'(x_c)|\le N(a)\varpi_ja\,\mathfrak A_0,\qquad\text{i.e.}\qquad
 |u_\eta(-Z)|+|v_\eta(-Z)|\le N(a)\varpi_j\mathfrak A_0/P .
\end{equation}

\emph{Step 2: hot side.} On $x\ge x_Z$ one has $Ef\le P^{-H-3}$ by
{\rm(H3)} for $K$ large (no bound for $f$ alone is used). Let $M_u=\sup_{x\ge x_Z}|u|(1+x)^{-1}$,
$M_D=\sup_{x\ge x_Z}|\tilde D|(1+x)^{-1}$, finite by {\rm(Q)}. The fuel equation in the
form $(\lambda_j-\mu+E-A_\nu)u=-Ef(\tilde D-u)$ and Lemma~\ref{uc8:hotmax} (with $k=1$,
$c_*=E\ge0$) give $M_u\le\max(|u(x_Z)|,P^{-H-3}(M_D+M_u))$. Since $u'\in L^2(m)$ and $(m_\nu u')'$ is integrable,
$m_\nu u'\to0$ at infinity and
$\nu m_\nu u'(x)=-\int_x^\infty m_\nu[(\lambda_j-\mu+E)u+Ef(\tilde D-u)]$; with
$\int_x^\infty m_\nu(1+y)\,dy\le2m_\nu(x)(1+x)/(aLx)$ this gives
$ax|u'(x)|\le2[(\lambda_j+C_fP^2)M_u+P^{-H-3}(M_D+M_u)](1+x)$. Inserting into
\eqref{uc8:Dtilde} and applying Lemma~\ref{uc8:hotmax} to $\tilde D$,
$M_D\le\max(|\tilde D(x_Z)|,N(a)P^2M_u+P^{-H}M_D)$. Hence
\[
 M_u\le2|u(x_Z)|+2P^{-H-3}|\tilde D(x_Z)|,\qquad
 M_D\le2|\tilde D(x_Z)|+N(a)P^2|u(x_Z)| .
\]
On $[Z/2,3Z/2]$ the first line of \eqref{uc8:innersystem} with $y_v=\tilde D-u$, $g=0$, is
$u_{\eta\eta}=\frac{ax}{\nu P}u_\eta+[q_\beta(1-f_\beta)+\frac{\lambda_j-\mu}{\nu P^2}]u
+q_\beta f_\beta\tilde D$, with zeroth-order coefficient at least $c_h$ and
$|q_\beta f_\beta|\le C_fe^{-c_f(Z/2-\eta_h)}$ by {\rm(H3)}. Lemma~\ref{uc8:strip} with
$\ell=Z/2$ gives, for $K$ large,
$|u(Z)|\le P^{-H-6}\sup_{[Z/2,3Z/2]}(|u|+|\tilde D|)\le P^{-H-6}C(\mathfrak A_0+M_u+M_D)$.
Combining, $|u(x_Z)|\le P^{-H-5}\mathfrak A_0$, and therefore, for $x\ge x_Z$,
\begin{equation}\label{uc8:hotbounds}
 |u(x)|\le P^{-H-2}\mathfrak A_0(1+x),\quad|xu'(x)|\le N(a)P^{-H}\mathfrak A_0(1+x),\quad
 |\tilde D(x)|+|v(x)|\le7\mathfrak A_0(1+x).
\end{equation}
At $x=x_Z$, \eqref{uc8:hotbounds} and $u_\eta=u'/P$ give
$|u(Z)|+|u_\eta(Z)|\le P^{-H}\mathfrak A_0$. Finally
$m\tilde D'(x)=-\int_x^\infty m[\lambda_j\tilde D+(L-1)(\lambda_ju+ayu')-L\mu u]$ yields
$|\tilde D'(x)|+|v'(x)|\le N(a)\mathfrak A_0(1+x)$ on $x\ge x_Z$.

\emph{Step 3: the strip.} By Step~1, \eqref{uc8:hotbounds} and
\eqref{uc8:stripderivative} on the enlarged strip,
$\mathfrak A\le N(a)\mathfrak A_0$. Since $\phi_j$ is a nonzero
solution of the linear system, uniqueness gives $\mathfrak A_0>0$.
Apply Lemma~\ref{strip:translation} to
\[
 U=\frac{\phi_j}{\varpi_j\mathfrak A_0},\qquad z=\lambda_j,\qquad g=0 .
\]
Indeed, $\varpi_j\ge1$ and $\lambda_j=O(a)$ give the interior bounds.
The endpoint bounds follow from \eqref{uc8:coldend} and Step~2 with
$H\ge1$. The profile comparisons used in the lemma follow from
{\rm(H2)} and {\rm(H5)}. Rescaling and writing
$\tau=u|_{\eta=0}/h(0)$, we obtain
\begin{equation}\label{uc8:translation}
 (u,v)=\tau(h,-h)+\rho,\qquad\sup_{|\eta|\le Z}|\rho|\le N(a)\varpi_j\mathfrak A_0/P .
\end{equation}
As $h\le1$ and $N(a)\varpi_j/P=o(1)$,
$\mathfrak A_0\le 2|\tau|+N(a)\varpi_j\mathfrak A_0/P$.
Hence $\mathfrak A_0\le(2+o(1))|\tau|$ and $\tau\ne0$.

\emph{Step 4: the pin.} The other two bounds in \eqref{prelowv4:translation}
give
\[
 c_j=\frac{\tau}{P}+O\!\left(\frac{N(a)\varpi_j|\tau|}{P^2}\right),
 \qquad \sup_{|\eta|\le Z}|\chi_j|\le N(a)\varpi_j|\tau|/P .
\]
Thus $P|c_j|=(1+o(1))|\tau|$, so $\mathfrak A_0\le3P|c_j|$
and $\sup_{|\eta|\le Z}|\chi_j|\le N(a)\varpi_j|c_j|$.

\emph{Step 4$'$: the hot temperature.} Adding the two components of
\eqref{uc8:translation} gives $|\tilde D(x_Z)|\le N\varpi_j\mathfrak A_0/P$.
The inequality
$M_D\le2|\tilde D(x_Z)|+N(a)P^2|u(x_Z)|$ of Step~2, with $|u(x_Z)|\le P^{-H-5}\mathfrak A_0$,
therefore gives $M_D\le N\varpi_j\mathfrak A_0/P\le N\varpi_j|c_j|$, and
$|v|\le|\tilde D|+|u|$ gives the last bound of \eqref{uc8:hotsharp}; the first two are
\eqref{uc8:hotbounds} and the end of Step~2. For the fuel estimate use Step~2 with
$H+1$ in place of $H$, so that $N(a)P^{-1}=o(1)$ absorbs the polynomial factor.

\emph{Step 5: norms.} Weighted fuel part of $\|\chi_j\|_{Y_0}$: on the strip
$\{|\eta|\le Z\}$, where the pointwise bound of Step~4 holds,
$\int_{|\eta|\le Z}Em\,dx\le N(a)$ (as in \sref{centralpinv4:theorem}), giving
$N\sup|\chi_{j,u}|$; on the cold part $\sqrt E\le P^{-3}$ and
$\|\chi_{j,u}\|_X\le N\mathfrak A_0+|c_j|\|F_a\|_X\le NP|c_j|$; on the hot part
$\sqrt E\le CP$, $|u|\le P^{-H-2}\mathfrak A_0(1+x)$ and $|F_{a,u}|\le CPf$ is suppressed.
This proves \eqref{uc8:pin1}. Upper bound in \eqref{uc8:pin2}: by Step~1,
$\|y\|_{L^2(m;[0,x_c])}^2\le2y(x_c)^2m_d(x_c)^{2\theta}\int_0^{x_c}m_d^{-2\theta}m+P^{-5}\mathfrak A_0^2
\le N(a)\mathfrak A_0^2m(x_c)$, since $m_d^{-2\theta}m$ is increasing with logarithmic derivative
at least $a/2$ near $x_c$ (here $2\theta L>2\theta>1$); with $1/(NP)\le m(x_c)\le N/P$ the cold part
is $N\mathfrak A_0/\sqrt P$; the strip part is $\mathfrak A_0(\int_{I}m)^{1/2}\le N\mathfrak A_0/P$,
and the hot part is $N\mathfrak A_0m(x_Z)^{1/2}$ by \eqref{uc8:hotbounds}. Lower bound:
by \eqref{uc8:translation}, $|v(x_c)|\ge|\tau|h(-Z)-N\varpi_j|\tau|/P\ge\frac12h(0)|\tau|$.
Lemma~\ref{uc8:coldcomp}(b) with $d=1$, $\lambda'=\lambda_j$, $\Theta=\max(1,\lambda_j/a)\le2.1$
applied to $\operatorname{sgn}(v(x_c))v$ gives $|v(x)|\ge e^{-3}|v(x_c)|-P^{-3}\mathfrak A_0$ for $x_c-1/a\le x\le x_c$ (there
$m(x_c)/m(x)\ge e^{-1}$), hence
$\|v\|_X^2\ge(8e^{6}a)^{-1}v(x_c)^2m(x_c)\ge N^{-1}\tau^2/P$, using $m(x_c)\ge m(1)$. With
$|\tau|\ge\frac12P|c_j|$ this is the lower bound. For $D\phi_j$ apply
Lemma~\ref{uc8:energy} with $g=0$, taking $K\ge M$: for $\eta\ge Z$ use
\eqref{uc8:hotbounds}, and for $M\log P\le\eta\le Z$ use \eqref{uc8:translation} with
$h\le CP^{-M/\sqrt2}$; then $\|\phi_j\|_{Y_0}\le N\mathfrak A_0$ and
$\mathcal H_w\le N\mathfrak A_0^2$, so
$\|\phi_j'\|_X+\|x\phi_j'\|_X\le N(\|\phi_j\|_X+\mathfrak A_0)\le NP|c_j|$.
For \eqref{uc8:pin3}: $\sqrt P\|\phi_j\|_X\le NP|c_j|$,
$\sup_{[0,3]}|\phi_j|\le N\mathfrak A_0$ and the fuel tail is \eqref{uc8:hotbounds};
$\sup_{[0,3]}|D\phi_j|$ is at most $3P\sup|\partial_\eta\phi_j|\le NP\mathfrak A_0$ on the
strip, at most $N\varpi_ja\mathfrak A_0$ on the cold part (integrate
$d(m_dy')'=m_d(\lambda'y-g)$ from $0$ to $x$ and use Step~1), and at most
$N\mathfrak A_0$ on $[x_Z,3]$; its fuel tail is \eqref{uc8:hotbounds}.

\emph{Step 6: the augmented column.} $\Phi_j=(\chi_j+\frac{\lambda_j}{\lambda_j+P}c_jF_a,k_j)$
by \cref{fimiv7:coordinates}, $\|F_a\|_{Y_0}\le NP$, so
$\|\Phi_j\|_{\mathcal Y}\le N\varpi_j|c_j|+N\lambda_j|c_j|+|k_j|(1+\lambda_j)\le N\varpi_ja|c_j|$,
while $\|\Phi_j\|_{\mathcal Y}\ge|k_j|\ge\frac12|c_j|$. Finally
$\|\psi_j\|_{(X^2)^*}=\|\Pi_j\|/\|\phi_j\|_X\le N(a)/(N^{-1}\sqrt P|c_j|)$ by
\sref{frozenallv4:five}, which gives \eqref{uc8:rj}.
\end{proof}

\section{Reduced resolvents at the unstable roots and the row-derivative estimate}
\label{uc8:reduced}

\subsection{The causal kernel and its Laplace transform}
Fix a profile. Recall $\mathcal A=\mathcal LQ-a\Pi$, the augmented operator $B$ of
\cref{fimiv7:Bs}, its unstable eigenpairs $(\Phi_i,\Psi_i)$, $i\in\{1,2,{\rm f}\}$
(\cref{fimiv7:spectral}), $P^+=\sum_i\Phi_i\Psi_i$, $P^-=I-P^+$.

\begin{lemma}[Analytic semigroup, causal kernel, Laplace transform]
\label{uc8:laplace}
$\mathcal A$ and $B$ generate analytic semigroups on $X^2$ and $X^2\times\mathbb C$.
Let $K_Q$ be the reduced kernel of Corollary~\ref{frozenallv4:kernel}.
The full field kernel is $K_{\mathcal A}(t)=K_Q(t)+1_{t>0}e^{-at}\Pi$.
For $t>0$ it equals $e^{\mathcal At}(I-\Pi_1-\Pi_2-\Pi_{\rm f})$,
and the augmented state kernel is $\mathsf K(t)=e^{Bt}P^-$.
For $t<0$ the respective kernels are $-\sum_i e^{\lambda_it}\Pi_i$ and
$-\sum_i e^{\lambda_it}\Phi_i\Psi_i$. For $\operatorname{Re}z\ge0$,
$z\notin\{\lambda_1,\lambda_2,\lambda_{\rm f}\}$,
\begin{equation}\label{uc8:laplaceformula}
 (z-\mathcal A)^{-1}=\int_0^\infty e^{-zt}K_{\mathcal A}(t)\,dt+\sum_i\frac{\Pi_i}{z-\lambda_i},
 \qquad
 (z-B)^{-1}=\int_0^\infty e^{-zt}\mathsf K(t)\,dt+\sum_i\frac{\Phi_i\Psi_i}{z-\lambda_i},
\end{equation}
the integrals converging absolutely in every operator norm in which the cited kernel
theorems give an integrable bound.
\end{lemma}
\begin{proof}
In the Hermite basis of $L^2(m)$, $A_1$ is diagonal with eigenvalues $-an$ and
$ax\partial_x=-A_1+aS$ with $Sh_n=\sqrt{n(n-1)}h_{n-2}$ (the computation preceding
\sref{highv4:section}); thus $A_\nu=A_1-(1-\nu)aS$, and $(1-\nu)aS$ is $A_1$-bounded with
relative bound $1-\nu$. Choose $\delta>0$ so small that $1-\nu<\cos\delta$.
For $z\ne0$ with $|\arg z|\le\pi/2+\delta$ the shift satisfies
\[
 (1-\nu)\|aS(z-A_1)^{-1}\|
 \le (1-\nu)\sup_{n\ge1}\frac{an}{|z+an|}
 \le \frac{1-\nu}{\cos\delta}<1 .
\]
The Neumann series gives the sectorial resolvent bound for $A_\nu$.
Sectoriality extends to the bounded perturbations
$\mathcal L$ (the multiplier matrix has norm at most $CP^2$,
\sref{highv4:coefficients}), $\mathcal A$ (finite rank) and $B$ (a bounded scalar
extension). For an analytic semigroup the growth bound of the restriction to a spectral
subspace equals its spectral bound; by \sref{frozenallv4:five} and
\cref{fimiv7:spectral} the spectrum of $B$ on $\operatorname{ran}P^-$ lies in
$\operatorname{Re}z\le-a/32$. Therefore $e^{Bt}P^-$ decays exponentially (with a
non-quantitative constant), the function equal to $e^{Bt}P^-$ for $t>0$ and to
$-\sum e^{\lambda_it}\Phi_i\Psi_i$ for $t<0$ is a tempered distribution whose Fourier
transform is the resolvent on the imaginary axis, and it coincides with the frozen kernel defined as the inverse Fourier transform of the same multiplier
(this is \cref{fimiv7:identification}, with its qualitative ingredient made explicit).
The same argument applies to $\mathcal A$. The resolvent identity
$(z-\mathcal A)^{-1}=R_Q(z)+\Pi/(z+a)$ of
Corollary~\ref{artificialv4:fullkernel} gives the stated causal correction.
For $\operatorname{Re}z$ large,
$(z-B)^{-1}P^-=\int_0^\infty e^{-zt}e^{Bt}P^-dt$; both sides are analytic in
$\operatorname{Re}z>-ca$ and the integral converges absolutely there in each norm with an
integrable kernel bound, so the identity extends; adding $(z-B)^{-1}P^+$ gives
\eqref{uc8:laplaceformula}.
\end{proof}

Only the \emph{qualitative} decay of the stable semigroup is taken from the spectrum; every
quantitative bound below comes from a kernel theorem.

\begin{lemma}[Raw observed kernels]
\label{uc8:rawobs}
For a field source $g$ put $\mathfrak K(t)g=(Q_pK_{\mathcal A}(t)g,\ \ell K_{\mathcal A}(t)g)
\in Y_0\times\mathbb C$. In terms of the filtered kernel $(W,k,k')(t)$ with filter rate $P$,
$\ell K_{\mathcal A}g=k+k'/P$ and $Q_pK_{\mathcal A}g=W-(k'/P)F_a$. Hence, for prepared $g$
and burning $h$,
\begin{align*}
 \int_{\mathbb R}e^{ca|t|}\|\mathfrak K(t)g\|\,dt+\sup_{t\ne0}|t|e^{ba|t|}\|\mathfrak K(t)g\|
 &\le\frac{N(a)}P\|g\|_{\mathcal G},\\
 \int_{\mathbb R}e^{ca|t|}\|\mathfrak K(t)C_rh\|\,dt+\sup_{t\ne0}|t|e^{ba|t|}\|\mathfrak K(t)C_rh\|
 &\le N(a)\|h\|_X,
\end{align*}
and the pin component of $\mathfrak K(t)C_rh$ satisfies both bounds with $N(a)P^{-1}\|h\|_X$.
\end{lemma}
\begin{proof}
The identities follow from $k'=P(\ell R-k)$ and $W=R-kF_a$.
Apply the integral and pointwise bounds of Corollary~\ref{artificialv4:fullkernel}
at the evolution filter rate $P=P_b$. Since $\|F_a\|_{Y_0}/P\le N(a)$,
recovering $Q_pK_{\mathcal A}$ from $W$ and $k'$ preserves each gain up to
a polynomial in $a$. The same corollary gives the extra factor $P^{-1}$
for the raw burning pin.
\end{proof}

\begin{proposition}[Reduced resolvents at the frame roots]
\label{uc8:Sj}
For $j\in\{1,2\}$ let $S_j=(\lambda_j-\mathcal L)^{-1}(I-\Pi_j)$ and
$S_j^{\mathcal A}=\lim_{z\to\lambda_j}[(z-\mathcal A)^{-1}-\Pi_j/(z-\lambda_j)]$. Then
$S_j^{\mathcal A}=S_jQ+\Pi/(\lambda_j+a)$, in particular $S_j^{\mathcal A}R=S_jR$ for
$R\in\operatorname{ran}Q$, and
\begin{align}
 \|Q_pS_j^{\mathcal A}g\|_{Y_0}+|\ell S_j^{\mathcal A}g|&\le\frac{N(a)}P\|g\|_{\mathcal G},
 \label{uc8:Sjprep}\\
 \|Q_pS_j^{\mathcal A}C_rh\|_{Y_0}\le N(a)\|h\|_X,&\qquad
 |\ell S_j^{\mathcal A}C_rh|\le\frac{N(a)}P\|h\|_X,\label{uc8:Sjburn}\\
 \|S_j^{\mathcal A}\|_{X^2\to X^2}&\le N(a).\label{uc8:SjX}
\end{align}
\end{proposition}
\begin{proof}
$(z-\mathcal A)^{-1}=(z-\mathcal L)^{-1}Q+\Pi/(z+a)$ and $\Pi_j\Pi=0$ give the relation with
$S_j$. By \eqref{uc8:laplaceformula},
$S_j^{\mathcal A}=\int_0^\infty e^{-\lambda_jt}K_{\mathcal A}(t)dt+\sum_{i\ne j}\Pi_i/(\lambda_j-\lambda_i)$.
The integral term is bounded by the $L^1$ bounds of Lemma~\ref{uc8:rawobs}, restricted to
$t>0$. For the residues, the anticausal part of $\mathfrak K(t)g$ is
$-\sum_ie^{\lambda_it}\psi_i(g)(\chi_i,c_i)$; evaluating the pointwise bound of
Lemma~\ref{uc8:rawobs} at $t=-1/a,-2/a$ and $-1/P^2$ and solving the
Vandermonde system exactly as in \cref{fimiv7:residues} gives
$|\psi_i(g)|(\|\chi_i\|_{Y_0}+|c_i|)\le NP^{-1}\|g\|_{\mathcal G}$ for $i\in\{1,2\}$ and
$\le NP\|g\|_{\mathcal G}$ for $i={\rm f}$; divide by $|\lambda_j-\lambda_i|\ge a/2$,
respectively $\ge cP^2$. The burning case is identical, with the pin component treated
separately. For \eqref{uc8:SjX} use \sref{frozenallv4:kernel-L1}, the explicit central part
$1_{t\ge0}e^{-at}\Pi$, and $\|\Pi_i\|\le N(a)$, $\|\Pi_{\rm f}\|\le C$.
\end{proof}

This also gives the estimate of \cref{fimiv7:reduced} at $z=\lambda_j$ and the corresponding burning estimates.

\subsection{The reaction density}
For $Y=(y_u,y_v)$ put
$h[Y]=(\dot Ey_u+\dot{(Ef)}y_v)/\sqrt E$, so that the reaction part $\dot{\mathsf B}$ of
$\dot{\mathcal L}=\dot aD+\dot\mu E_{11}+\dot{\mathsf B}$ \cref{fimiv7:rowderivative} is
$\dot{\mathsf B}Y=C_rh[Y]$.

\begin{lemma}\label{uc8:hY}
Under {\rm(H1)--(H4)}, {\rm(H6)} and for $M$ large,
$\|h[Y]\|_X\le N(a)\|Y\|_{Y_0}+P^{-3}\|(1+x)Y\|_{X^2}$, and
$\|\dot{\mathsf B}\|_{L^\infty}\le N(a)P^2$.
\end{lemma}
\begin{proof}
On the strip $|\dot E|/\sqrt E=|\dot w_0|\sqrt E\le N\sqrt E$ and
$|\dot{(Ef)}|/\sqrt E=\sqrt Ef|\dot r/r|\le N\sqrt E$ ($f\le N$), so the strip part is at
most $N\|\sqrt Ey_u\|_X+N(\int_{I_M}Em)^{1/2}\sup_{I_M}|y_v|\le Na^{1/4}\|Y\|_{Y_0}$,
using $\int_{I_M}Em\,dx\le N(a)$. On the cold interval the pointwise
bounds in {\rm(H6)} give
$|h[Y]|\le C\sqrt E(P|y_u|+P^2|y_v|)$.
By {\rm(H4)}, $\sqrt E\le P^{-6}$ for $M$ large. On the hot part $|\dot E|/\sqrt E\le C\sqrt E$ and
$|\dot{(Ef)}|/\sqrt E\le\sqrt EfCP(1+x)\le P^{-3}(1+x)$. The $L^\infty$ bound follows from
the same pointwise bounds and $E+Ef\le CP^2$.
\end{proof}

\subsection{The frame rows}
\begin{proposition}[Row-derivative estimate for the frame rows]
\label{uc8:E3frame}
Assume {\rm(H1)--(H7)} and {\rm(Q)}. Let $j\in\{1,2\}$ and let $R\in\operatorname{ran}Q$ be
smooth with $R,R'$ polynomially bounded. Then
\begin{equation}\label{uc8:E3bound}
 \|\Phi_j\|_{\mathcal Y}\,\bigl|\psi_j(\dot{\mathcal L}S_jR)\bigr|
 \le N(a)\varpi_j\Bigl[\|(1+x)R\|_{X^2}+\frac{\|R\|_{\mathcal G}}{\sqrt P}\Bigr].
\end{equation}
\end{proposition}
\begin{proof}
Put $\varpi_0=\ell S_jR$, $Y=Q_pS_jR=S_jR-\varpi_0F_a$, $\mathfrak a_X=\|(1+x)R\|_{X^2}$,
$\mathfrak a_{\mathcal G}=\|R\|_{\mathcal G}$. By Proposition~\ref{uc8:Sj},
$\|Y\|_{Y_0}+|\varpi_0|\le NP^{-1}\mathfrak a_{\mathcal G}$ and
$\|Y\|_{X^2}\le N\mathfrak a_X+|\varpi_0|\|F_a\|_{X^2}\le N(\mathfrak a_X+\mathfrak a_{\mathcal G})$.
Since $\dot{\mathcal L}=\dot aD+\dot\mu E_{11}+\dot{\mathsf B}$ and $\dot{\mathsf B}Y=C_rh[Y]$,
\[
 \dot{\mathcal L}S_jR=\dot aDY+C_rh[Y]+\dot\mu E_{11}Y+\varpi_0\,\dot{\mathcal L}F_a .
\]
\emph{(1) The drift term.} We have $Y\in D(\mathcal L)$ since
$S_jR,F_a\in D(\mathcal L)$. The identity
$(\lambda_j-\mathcal L)Y=\tilde g$ holds with
$\tilde g=(I-\Pi_j)R-\varpi_0[(\lambda_j-2a)F_a-2\mu F_0]$, because
$\mathcal LF_a=2aF_a+2\mu F_0$. Here
$\|(1+x)\Pi_jR\|_{X^2}=|\psi_j(R)|\|(1+x)\phi_j\|_{X^2}\le N\sqrt P\,\mathfrak a_X$
(by $\|\Pi_j\|\le N$ and $\|x\phi_j\|_X\le NP|c_j|\le N\sqrt P\|\phi_j\|_X$, from
\eqref{uc8:en2} with $g=0$ and \eqref{uc8:pin2}), and
$\|(1+x)F_a\|_{X^2}+\|(1+x)F_0\|_{X^2}\le NP$ by the envelopes of
\sref{filteredprepv6:Favalues}. Hence
$\|(1+x)\tilde g\|_{X^2}\le N\sqrt P\mathfrak a_X+Na\mathfrak a_{\mathcal G}$, and
\eqref{uc8:Dbound}, justified on this domain by
Proposition~\ref{rc9:Qfree}(ii), gives
$\|DY\|_{X^2}\le N[\sqrt P\mathfrak a_X+a\mathfrak a_{\mathcal G}]$. By \eqref{uc8:rj},
$\|\Phi_j\|_{\mathcal Y}|\psi_j(\dot aDY)|\le C\mathfrak r_j\|DY\|_{X^2}
\le N\varpi_ja^2[\mathfrak a_X+\mathfrak a_{\mathcal G}/\sqrt P]$.

\emph{(2) The reaction term.} By the burning residue bound \cref{fimiv7:frameres} and
Lemma~\ref{uc8:hY},
\[
 \|\Phi_j\|_{\mathcal Y}|\psi_j(C_rh[Y])|
 \le N\|h[Y]\|_X\le N\mathfrak a_{\mathcal G}/P
    +P^{-3}N[\sqrt P\,\mathfrak a_X+a\,\mathfrak a_{\mathcal G}],
\]
where the weighted norm of $Y$ is bounded as in (1). Also $|\dot\mu|\mathfrak r_j\|Y\|_{X^2}$ is smaller.

\emph{(3) The $F_a$ term.} Differentiating $\mathcal LF_a=2aF_a+2\mu F_0$ along the family,
$\dot{\mathcal L}F_a=(2a-\mathcal L)\dot F_a+2\dot aF_a+2\dot\mu F_0+2\mu\dot F_0$, hence
\begin{equation}\label{uc8:LdotFa}
 \psi_j(\dot{\mathcal L}F_a)=(2a-\lambda_j)\psi_j(\dot F_a)+2\dot a\psi_j(F_a)
 +2\dot\mu\psi_j(F_0)+2\mu\psi_j(\dot F_0).
\end{equation}
With {\rm(H7)}, $\|\Phi_j\|_{\mathcal Y}|\psi_j(\dot{\mathcal L}F_a)|
\le\mathfrak r_j[3a\|\dot F_a\|_{X^2}+C\|F_a\|_{X^2}+N\mu P]\le N\varpi_ja^2\sqrt P$, and
$|\varpi_0|\le N\mathfrak a_{\mathcal G}/P$, so this term is at most
$N\varpi_ja^2\mathfrak a_{\mathcal G}/\sqrt P$. Adding (1)--(3) proves \eqref{uc8:E3bound}.
\end{proof}

\subsection{The fast row}
Normalize $\|\phi_{\rm f}\|_{X_\beta^2}=1$ with a continuous sign and
$\psi_{\rm f}\phi_{\rm f}=1$ (the $X$-gauge), and let $\gamma_{\rm f}=\psi_{\rm f}(\dot\phi_{\rm f})$,
$S_{\rm f}=(\lambda_{\rm f}-\mathcal L)^{-1}(I-\Pi_{\rm f})$.

\begin{lemma}[The fast eigenpair in the $X$-gauge]
\label{uc8:fast}
Under {\rm(H1)--(H6)}: $\|\psi_{\rm f}\|_{(X^2)^*}\le C$, $\|S_{\rm f}\|_{X^2\to X^2}\le CP^{-2}$,
$\|\Phi_{\rm f}\|_{\mathcal Y}\le N(a)P$, $|\gamma_{\rm f}|\le N(a)$, and for every smooth $R$
with polynomially bounded $R,R'$,
\begin{equation}\label{uc8:E3fast}
 |\psi_{\rm f}(\dot{\mathcal L}S_{\rm f}R)|\le N(a)\|(1+x)R\|_{X^2}.
\end{equation}
\end{lemma}
\begin{proof}
$\|\psi_{\rm f}\|=\|\Pi_{\rm f}\|\le C$ and
$\sup_{\mathcal C_{\rm f}}\|(z-\mathcal L)^{-1}\|\le CP^{-2}$ by
\sref{fasttransferv4:contour}; $(z-\mathcal L)^{-1}(I-\Pi_{\rm f})$ is holomorphic inside
$\mathcal C_{\rm f}$, so the maximum principle gives $\|S_{\rm f}\|\le C(1+C)P^{-2}$.
Let $Y=S_{\rm f}R$, $g=(I-\Pi_{\rm f})R$. In the unweighted identity of
Lemma~\ref{uc8:energy} the reaction terms cost at most $CP^2\|Y\|^2$.
For the $x^2$ identity use $x^2E\le CP^2$ everywhere and
$x^2Ef\le4\|Ef\|_\infty\le CP^2$ on $x\le2$. On $x\ge2$, {\rm(H3)} gives
$Ef\le e^{-c_fP}$, so the remaining terms cost at most
$Ce^{-c_fP}\|xY\|^2$. Since $\lambda_{\rm f}\asymp P^2$, this and the
$O(a+\mu)\|xY\|^2$ terms in the scalar identity are absorbed into
$\lambda_{\rm f}\|xY\|^2/2$. The two identities give
\[
 \nu\|Y'\|^2\le\|g\|\|Y\|+CP^2\|Y\|^2,\qquad
 \tfrac12\lambda_{\rm f}\|xY\|^2+\nu\|xY'\|^2\le\|xg\|\|xY\|+CP^2\|Y\|^2 .
\]
Both identities hold on the operator domain by the Hermite approximation
in Proposition~\ref{rc9:Qfree}(ii). With $\|Y\|\le CP^{-2}\|g\|$ this gives $\|xY'\|\le CP^{-1}\|(1+x)g\|$; the same identity
with $g=0$ gives $\|x\phi_{\rm f}\|\le C$ and $\|D\phi_{\rm f}\|\le CP$. Hence
$\|DS_{\rm f}R\|\le CP^{-1}\|(1+x)R\|$, and
$\|\dot{\mathsf B}S_{\rm f}R\|\le NP^2\cdot CP^{-2}\|R\|$ by Lemma~\ref{uc8:hY}; this proves
\eqref{uc8:E3fast}. Differentiating $\int|\phi_{\rm f}|^2e^{-ax^2/2}=1$ and using
$\dot\phi_{\rm f}=S_{\rm f}\dot{\mathcal L}\phi_{\rm f}+\gamma_{\rm f}\phi_{\rm f}$,
$\gamma_{\rm f}=\frac{\dot a}4\|x\phi_{\rm f}\|^2-\langle\phi_{\rm f},S_{\rm f}\dot{\mathcal L}\phi_{\rm f}\rangle$,
which is bounded by $C+CP^{-2}(CP+NP^2)$. Finally, on unit $\eta$-intervals inside the strip
the system \eqref{uc8:innersystem} with $z=\lambda_{\rm f}$, $g=0$ has bounded
coefficients, so by the Caccioppoli and Sobolev inequalities
$\sup|\phi_{\rm f}|\le N(\int|\phi_{\rm f}|^2d\eta)^{1/2}$ over the doubled interval, and
$\int|\phi|^2d\eta=P\int|\phi|^2dx\le N_0P^2\|\phi\|_X^2$ there. Thus
$\sup_{I_M}|\phi_{\rm f}|\le NP$, $a^{-1/4}\|\sqrt E\phi_{{\rm f},u}\|_X\le CP$,
$|\ell\phi_{\rm f}|\le N$, $|k_{\rm f}|\le N/P$, $|\lambda_{\rm f}k_{\rm f}|\le NP$, and
$\|\Phi_{\rm f}\|_{\mathcal Y}\le NP$.
\end{proof}

Throughout, eigenpairs are differentiated in the local fixed-space $C^1$ realization of
\sref{ampparamv4:domain}; for a simple isolated eigenvalue,
$\dot\phi=S\dot{\mathcal L}\phi+\gamma\phi$, $\dot\psi=\psi\dot{\mathcal L}S-\gamma\psi$,
$\dot\Pi=S\dot{\mathcal L}\Pi+\Pi\dot{\mathcal L}S$, with $S$ the reduced resolvent and
$\gamma=\psi(\dot\phi)$.

\section{Gauge-free unstable coordinates and their outgoing property}
\label{uc8:unstable}

Let $c_j=\ell\phi_j$ for $j\in\{1,2\}$. Define along the chart
\begin{equation}\label{uc8:coords}
 \mathfrak a_j:=\ell\bigl(\Pi_jR\bigr)=c_j\,\psi_j(R)\quad(j=1,2),\qquad
 \mathfrak z_{\rm f}:=\psi_{\rm f}(R)\quad\text{($X$-gauge)} .
\end{equation}
The numbers $\mathfrak a_j$ do not depend on the normalization of $(\phi_j,\psi_j)$: they are
the pin values of the spectral components of $R$. Since $\psi_i\Pi=0$ for the three unstable
rows, $\psi_i(R)=\psi_i(U)$.

\begin{lemma}[Exact equations]
\label{uc8:exactODE}
Along a classical solution of \eqref{uc8:Ueq},
\begin{align}
 \mathfrak a_j'&=(\lambda_j+\epsilon+e\varkappa_j)\mathfrak a_j+\mathfrak f_j,
 &\mathfrak f_j&=c_j\psi_j(H^\natural)+e\,c_j\psi_j(\dot{\mathcal L}S_jR),
 \label{uc8:aODE}\\
 \mathfrak z_{\rm f}'&=(\lambda_{\rm f}+\epsilon-e\gamma_{\rm f})\mathfrak z_{\rm f}+\mathfrak f_{\rm f},
 &\mathfrak f_{\rm f}&=\psi_{\rm f}(H^\natural)+e\,\psi_{\rm f}(\dot{\mathcal L}S_{\rm f}R),
 \label{uc8:zODE}
\end{align}
where
$\varkappa_j=[\dot\ell(\phi_j)+\ell(S_j\dot{\mathcal L}\phi_j)]/c_j$ is independent of the
normalization, and $\psi_i(H^\natural)=\psi_i(\mathcal G_U)-e\sum_{i'}q_{i'}\psi_i(\dot\phi_{i'})$
($i'$ central). The unstable part of the augmented state and of $R$ are
\begin{equation}\label{uc8:Pplus}
 P^+(W,k)=\sum_{j=1,2}\frac{\mathfrak a_j}{c_j}\Phi_j+\mathfrak z_{\rm f}\Phi_{\rm f},
 \qquad\Bigl\|\frac{\mathfrak a_j}{c_j}\Phi_j\Bigr\|_{\mathcal Y}\le N(a)\varpi_ja|\mathfrak a_j|,
 \quad\|\mathfrak z_{\rm f}\Phi_{\rm f}\|_{\mathcal Y}\le N(a)P|\mathfrak z_{\rm f}|,
\end{equation}
and $\|\Pi_jR\|_{X^2}\le N(a)\sqrt P|\mathfrak a_j|$, $\|\Pi_{\rm f}R\|_{X^2}=|\mathfrak z_{\rm f}|$.
\end{lemma}
\begin{proof}
$\frac d{ds}\ell_\beta(\Pi_j^\beta R)=\ell(\Pi_jR_s)+e[\dot\ell(\Pi_jR)+\ell(\dot\Pi_jR)]$. By
\eqref{uc8:Ueq}, $\Pi_jR_s=(\lambda_j+\epsilon)\Pi_jR+\Pi_jH^\natural$. With
$\dot\Pi_j=S_j\dot{\mathcal L}\Pi_j+\Pi_j\dot{\mathcal L}S_j$,
$\ell(\dot\Pi_jR)=\psi_j(R)\ell(S_j\dot{\mathcal L}\phi_j)+c_j\psi_j(\dot{\mathcal L}S_jR)$, and
$\dot\ell(\Pi_jR)=\psi_j(R)\dot\ell(\phi_j)$; this is \eqref{uc8:aODE}. For the fast row,
$\mathfrak z_{\rm f}'=\psi_{\rm f}(R_s)+e\dot\psi_{\rm f}(R)$ and
$\dot\psi_{\rm f}=\psi_{\rm f}\dot{\mathcal L}S_{\rm f}-\gamma_{\rm f}\psi_{\rm f}$. In
$H^\natural$ the term $-e\sum\phi_{i'}\dot\psi_{i'}(R)$ is annihilated by $\psi_i$, and
$\psi_i(M_{i'})=\psi_i(Q\dot\phi_{i'})=\psi_i(\dot\phi_{i'})$. Finally
$P^+(W,k)=\sum_i\Psi_i(W,k)\Phi_i=\sum_i\psi_i(R)\Phi_i$ by \cref{fimiv7:coordinates}, and
the norms are \eqref{uc8:rj}, \eqref{uc8:pin2} and Lemma~\ref{uc8:fast}.
\end{proof}

\begin{lemma}[The connection coefficients]
\label{uc8:kappa}
Under {\rm(H1)--(H7)}, {\rm(Q)}: $|\varkappa_j|\le N(a)P$ for $j=1,2$.
\end{lemma}
\begin{proof}
From the definition $\ell U=I_\omega(U)/I_\omega(F_a)$ and the proof of
\cref{fimiv7:pinderivative},
\[
 |\dot\ell U|\le NP^{-1}\sup_{\rm pin}|U_v|\,(1+P^{-1}\sup_{\rm pin}|\dot F_{a,v}|).
\]
Together with \eqref{uc8:pin1} and {\rm(H7)} this gives $|\dot\ell\phi_j|\le NP|c_j|$. Next
$\dot{\mathcal L}\phi_j=\dot aD\phi_j+C_rh[\phi_j]+\dot\mu E_{11}\phi_j$, and by
Proposition~\ref{uc8:Sj}, $S_jg=S_j^{\mathcal A}g+\sum_{i'}\psi_{i'}(g)\phi_{i'}
[(\lambda_j-\lambda_{i'})^{-1}-(\lambda_j+a)^{-1}]$ with $i'$ central, where
$|\ell\phi_{i'}|\le N/P$. For $g=D\phi_j$: $|\ell S_j^{\mathcal A}g|\le NP^{-1}\|D\phi_j\|_{\mathcal G}
\le NP|c_j|$ by \eqref{uc8:pin3}, and the central terms are at most
$N\|D\phi_j\|_X/(Pa)\le N|c_j|$. For $g=C_rh[\phi_j]$:
$|\ell S_j^{\mathcal A}g|\le NP^{-1}\|h[\phi_j]\|_X\le N|c_j|$ by \eqref{uc8:Sjburn},
Lemma~\ref{uc8:hY} and $\|\phi_j\|_{Y_0}\le NP|c_j|$; the central terms use
$|\psi_{i'}(C_rh)|\le NP^{-1}\|h\|_X$ (\sref{directv4:cor:239}). The term with $\dot\mu$ is
smaller.
\end{proof}

The bound $N(a)P$ is crude but sufficient, because it enters multiplied by $e$ and
$eP\to0$.

\subsection{Forcing in the tube}
The tube quantities are those of \cref{fimiv7:tube}, with {\rm(T6)} at the restored scale:
\begin{equation}\label{uc8:tube}
\begin{aligned}
 &\text{(T1)--(T5) as in Part~\ref{evo:formulation}, and}\quad
 \text{(T3$^+$)}\ \ P^H\sup_{x\ge x(K_{\rm in})}(1+x)^{-J}\bigl(|W_u|+|R_u|\bigr)\le C_PP\Delta,\\
 &\text{(T6)}\ \ \|R\|_{X^2}\le X_*\mathcal S,\qquad\mathcal S=\Delta+P\Delta^2,\\
 &\text{(T7)}\ \ |q_s|\le\vartheta_sP\Delta,\qquad|q_{\rm amp}|\le\epsilon_{\rm amp}P\Delta,\\
 &\text{(T8)}\ \ |\mathfrak a_j|\le\varepsilon_j\Delta_\flat\ \ (j=1,2),\qquad
 |\mathfrak z_{\rm f}|\le\varepsilon_{\rm f}\Delta/P,\qquad
 \Delta_\flat:=\Delta P^{-\omega_0},\quad\omega_0:=\tfrac14(p-1),
\end{aligned}
\end{equation}
and $\mathfrak C$ denotes a fixed polynomial expression in the constants
$C_D,C_Z,C_P,C_G,K,K_1,X_*$ (with $Q_*:=\vartheta_s+\epsilon_{\rm amp}\le1$, so that {\rm(T5)}
is implied by {\rm(T7)}, and the constant $K_b=K+N(a)Q_*$ of \cref{fimiv7:phase}, which
bounds $|b|/\Delta$, is at most $K+N(a)$; $C_G$ is the constant of the gradient reserve {\rm(T9)},
\eqref{uc8:T9} below). The tail bound {\rm(T3$^+$)} is, like {\rm(T3)}, a regional output
(hot fuel comparison, \sref{rawprepv5:theorem}, \sref{filteredprepv6:pinnedtail}); it makes
$R$ an element of the prepared class. The factor $P^{-\omega_0}$ in the frame radii absorbs
the factor $\varpi_j=N_\sharp$ of Theorem~\ref{uc8:pinned}: for large $\beta$,
$N(a)\varpi_j\le P^{\omega_0}$. Under {\rm(T3)}, {\rm(T3$^+$)} and {\rm(T6)},
\begin{equation}\label{uc8:Rnorms}
 \|(1+x)R\|_{X^2}\le5X_*\mathcal S,\qquad
 \frac{\|R\|_{\mathcal G}}{\sqrt P}\le X_*\mathcal S+N(a)(C_P+K)\sqrt P\Delta
 \le N(a)\mathfrak C\,\mathcal S,
\end{equation}
because $\sup_{[0,3]}|R|\le16C_PP\Delta$, the part $x\ge3$ of the weighted norm is
bounded through the envelope {\rm(T3)} by $P^{-3}\Delta$, and $\sqrt P\Delta\le\mathcal S$
for large $\beta$ (as $\sqrt P\Delta\to\infty$ when $p<\frac32$).

\begin{proposition}[Forcing of the unstable coordinates]
\label{uc8:forcing}
Assume {\rm(H1)--(H3)} of Part~\ref{evo:formulation} (chart gauge, regional hypotheses, exact constraint) and
\eqref{uc8:tube}. Then
\begin{align*}
 |\mathfrak f_j|&\le\vartheta_{\rm u}\,\mathfrak C\,a\Delta_\flat,
 &\vartheta_{\rm u}&=N(a)\varpi_jP^{\omega_0}\Bigl[\Delta+\frac1{B\Delta}+\frac{(e+\mu)\sqrt P}{\Delta}
 +eP+\frac{e\mathcal S}{\Delta}+\epsilon\Bigr]\longrightarrow0,\\
 |\mathfrak f_{\rm f}|&\le\vartheta_{\rm f}\,\mathfrak C\,P\Delta,
 &\vartheta_{\rm f}&=N(a)\Bigl[\Delta+\frac1{B\Delta}+\frac{e+\mu}{\Delta}+e
 +\frac{e\mathcal S}{P\Delta}\Bigr]\longrightarrow0 .
\end{align*}
\end{proposition}
\begin{proof}
\emph{Frame coordinates.} $|c_j|\le2\|\Phi_j\|_{\mathcal Y}$, so each term of
$c_j\psi_j(\mathcal G_U)$ is bounded by the residue bounds \cref{fimiv7:frameres} and the
source classes of \cref{fimiv7:tab-sources}: $cDV$ is prepared with norm
$N\mathfrak C\Delta\cdot P\Delta$, cost $N\mathfrak C\Delta^2$; the nonlinear source
\cref{fimiv7:nonlinearsplit} costs $N(\Delta^2+B^{-1})+P^{-H'}$;
$e(F_0-\dot S)+\epsilon(0,y_h)$ is $P^{3/2}$-prepared, cost $N(e+\mu)\sqrt P$;
$-\mu E_{11}V$ costs $N\mu\sqrt P\Delta$; $be\dot F_a$ costs $NK_beP\Delta$;
$\mathcal I_{\rm cut}$ costs $P^{-H'}$. For $b(2h_s-\epsilon)F_a$: by
$(\lambda_j-2a)\psi_j(F_a)=2\mu\psi_j(F_0)$ and \eqref{uc8:rj},
$|c_1\psi_1(F_a)|\le N\varpi_1\mu\sqrt P$, while $c_2\psi_2(F_a)=\ell(\Pi_2F_a)=1+O(N\mu\sqrt P)$
by \cref{fimiv7:rho2}; with \cref{fimiv7:hsbound} this term is at most
$NK_b\Delta(C_Z\Delta+o(1)\mathfrak C\Delta+\epsilon)$. The term
$e\,q_{i'}c_j\psi_j(\dot\phi_{i'})$ is bounded through \sref{mixedsourcev4:Mprepared}
($M_{i'}/\sqrt P$ prepared with norm $N$) by $(N/P)\cdot eQ_*P\Delta\cdot\sqrt P=Ne\sqrt PQ_*\Delta$.
Finally $e|c_j\psi_j(\dot{\mathcal L}S_jR)|\le Ne\varpi_j\mathfrak C\mathcal S$ by
Proposition~\ref{uc8:E3frame} and \eqref{uc8:Rnorms}.

\emph{Fast coordinate.} $|\psi_{\rm f}(H^\natural)|\le C\|H^\natural\|_{X^2}$, and in $X^2$:
$\|cDV\|\le N\mathfrak C\Delta\cdot\sqrt P\Delta$;
$\|C_rh_\chi\|\le CP\cdot N(\Delta^2+B^{-1})$; $\|R_{\rm geo}-2\epsilon hJ_T\|\le N(e+\mu)P$;
$\|\mu E_{11}V\|\le N\mu P\Delta$; $\|be\dot F_a\|\le NK_beP\Delta$;
$\|b(2h_s-\epsilon)F_a\|\le NK_b\Delta(\mathfrak C\Delta+\epsilon)P$;
$\|e\sum\phi_{i'}\dot\psi_{i'}(R)\|\le NeX_*\mathcal S$ (\sref{centralgraphv4:rows},
\sref{weakgaugev4:bounds}); $\|e\sum q_{i'}M_{i'}\|\le NeQ_*P\Delta$. With
\eqref{uc8:E3fast} and \eqref{uc8:Rnorms}, $e|\psi_{\rm f}(\dot{\mathcal L}S_{\rm f}R)|\le NeX_*\mathcal S$.
Dividing by $P\Delta$ gives $\vartheta_{\rm f}$. Since
$\Delta=M_0(a)\beta^{1-p}$, $e\asymp a\beta^{-p}$ and $P\asymp a\beta$,
\[
 \frac{e\sqrt P}{\Delta}\asymp\frac{a^{3/2}}{M_0(a)}\beta^{-1/2},
 \qquad eP\asymp a^2\beta^{1-p},\qquad
 \frac{e\mathcal S}{\Delta}=e+eP\Delta .
\]
Also $(e+\mu)/\Delta\le Na/(M_0\beta)$ since $\mu/e\to0$.
Thus $\vartheta_{\rm f}\to0$. Since $p-1<1/2$, every term in the
bracket defining $\vartheta_{\rm u}$ is at most $N(a)\beta^{1-p}$.
Using $\varpi_jP^{\omega_0}\le P^{2\omega_0}=P^{(p-1)/2}$ for large
$\beta$ gives $\vartheta_{\rm u}\le N(a)\beta^{-(p-1)/2}\to0$.
\end{proof}

\begin{theorem}[The unstable coordinates are outgoing]
\label{uc8:outgoing}
Fix $\varepsilon_1,\varepsilon_2>0$ and the constants in $\mathfrak C$, and let
$\varepsilon_{\rm f}>0$ be a constant or the reciprocal of a polynomial in $a$.
There is $\beta_*$ such that on any chart interval with $\beta\ge\beta_*$ on which
{\rm(H1)--(H3)} of Part~\ref{evo:formulation} and \eqref{uc8:tube} hold:
\[
 |\mathfrak a_j(s)|=\varepsilon_j\Delta_{\flat,s}\ \Longrightarrow\
 \frac{d}{ds}\frac{\mathfrak a_j^2}{\Delta_\flat^2}\ge\lambda_j\frac{\mathfrak a_j^2}{\Delta_\flat^2}>0,
 \qquad
 |\mathfrak z_{\rm f}(s)|=\frac{\varepsilon_{\rm f}\Delta_s}{P_s}\ \Longrightarrow\
 \frac{d}{ds}\frac{P^2\mathfrak z_{\rm f}^2}{\Delta^2}\ge\lambda_{\rm f}\frac{P^2\mathfrak z_{\rm f}^2}{\Delta^2}>0 .
\]
\end{theorem}
\begin{proof}
$\Delta'/\Delta=e(1-p+\dot M_0/M_0)$ and $P'/P=e\dot P/P$ are $O(e)$, hence so is
$\Delta_\flat'/\Delta_\flat$. By \eqref{uc8:aODE},
Lemma~\ref{uc8:kappa} and Proposition~\ref{uc8:forcing}, at a boundary point
\[
 \frac{d}{ds}\log\frac{|\mathfrak a_j|}{\Delta_\flat}\ge\lambda_j-N(a)eP-\frac{\vartheta_{\rm u}\mathfrak Ca}{\varepsilon_j}
 \ge\frac{\lambda_j}2,
\]
since $\lambda_j\ge0.9a$, $eP\to0$ and $\vartheta_{\rm u}\to0$. Likewise, by
\eqref{uc8:zODE} and Lemma~\ref{uc8:fast},
$\frac{d}{ds}\log(P|\mathfrak z_{\rm f}|/\Delta)\ge\lambda_{\rm f}-N(a)e
-\vartheta_{\rm f}\mathfrak CP^2/\varepsilon_{\rm f}\ge\lambda_{\rm f}/2$, because
$\lambda_{\rm f}\ge\frac12\Omega_1P^2$ and $\vartheta_{\rm f}\mathfrak C/\varepsilon_{\rm f}\to0$:
$\vartheta_{\rm f}$ is at most a polynomial in $a$ times $\beta^{1-p}$, and
$\mathfrak C/\varepsilon_{\rm f}$ is a polynomial in $a$. In both displays the radius is
the one of the time considered; the derivative of $\varepsilon_{\rm f}(a(s))$ is not
part of the statement and is accounted for where the theorem is used
(Step~2 of the proof of \cref{rc9:main}).
\end{proof}

No frame transport, no normalization of the columns, and no terminal condition enters:
the three coordinates are pin values (or an $X$-pairing) of spectral components of the
actual field, their equations are exact, and the only analytic input beyond the source
table is the row-derivative estimate of Section~\ref{uc8:reduced}.

\section{The two central coefficients}
\label{uc8:central}

The coefficients $q_i=\psi_i(U)$, $i\in\{s,{\rm amp}\}$, enter the strip value of the raw
field through $V=W+\sum_iq_i\chi_i$ with $\|\chi_i\|_{Y_0}\le N(a)/P$
(\sref{centralpinv4:theorem}). We bound them by a small multiple of $P\Delta$
chosen before the regional constants (\cref{uc8:order}). The inequality
$\lambda_s<0$ and $|\lambda_s|\gg e$ give decay of the weak mode.
For the amplitude mode, the rate $\lambda_{\rm amp}+\epsilon\sim e$ exceeds
the growth rate $(2-p+o(1))e$ of $P\Delta$. This supplies the fourth shooting coordinate.

\subsection{Exact equations}
Use the following normalizations for the central columns: $\|\phi_s\|_{X^2}=1$
(\sref{weakgaugev4:theorem}), $\phi_{{\rm amp},u}(0)=1$ (\sref{ampadjv4:theorem}), rows by
$\psi_i(\phi_{i'})=\delta_{ii'}$; then $\|\psi_i\|_{(X^2)^*}+\|\phi_i\|_{X^2}\le N(a)$.

\begin{lemma}[Exact central equations]
\label{uc8:centralODE}
Along a classical solution of \eqref{uc8:Ueq},
\begin{equation}\label{uc8:qODE}
 q_i'=(\lambda_i+\epsilon)q_i+\mathfrak F_i,\qquad
 \mathfrak F_i=\psi_i(\mathcal G_U)+e\Bigl[\sum_{i'}q_{i'}\dot\psi_i(\phi_{i'})+\dot\psi_i(R)\Bigr],
\end{equation}
where $\dot\psi_i$ is the physical row derivative of \sref{centralgraphv4:rows}. Moreover
$\dot\psi_{\rm amp}(\phi_{\rm amp})=-\gamma_{\rm amp}$ with $|\gamma_{\rm amp}|\le N(a)\mu P$,
$|\dot\psi_{\rm amp}(\phi_s)|+|\dot\psi_s(\phi_s)|+|\dot\psi_s(\phi_{\rm amp})|\le N(a)$, and
$|\dot\psi_i(R)|\le N(a)\|R\|_{X^2}$.
\end{lemma}
\begin{proof}
$q_i'=\psi_i(U_s)+e\dot\psi_i(U)$, $\psi_i(\mathcal L_\beta U)=\lambda_iq_i$, and
$U=\sum q_{i'}\phi_{i'}+R$. By \sref{centralgraphv4:rows},
$\dot\psi_i=\psi_i\dot\Pi_i-\gamma_i\psi_i$, and $\Pi_i\dot\Pi_i\Pi_i=0$ gives
$\dot\psi_i(\phi_i)=-\gamma_i$. The bounds are $\|\dot\psi_{\rm amp}\|\le N$
(\sref{centralgraphv4:rows}), $\|\dot\psi_{s,\rm phys}\|\le N$ (\sref{weakgaugev4:bounds})
and the normalizations.
\end{proof}

\subsection{Pointwise structure of the weak row}
Write $\psi_s(Y)=\int_0^\infty(p_uy_u+p_vy_v)\,m\,dx$ and $\varsigma=-p_u+Lp_v$, as in
\sref{directv4:eq:Crstar}. We have
$\|\sqrt E\varsigma\|_X\le N(a)/P$ (\sref{directv4:cor:239}) and, for a general small row,
$\sup_{x\ge x_c}(1+x)^{-1}|p_v|\le N(a)\sqrt P$ (\sref{directv4:thm:B}(b)). For the weak row
the second bound improves, and the first becomes pointwise.

\begin{lemma}[The weak row]
\label{uc8:weakrow}
Assume {\rm(H1)--(H4)} with $K$ large. Then, with $x_c=x(-Z)$, $x_h=x(Z)$,
\begin{align}
 |p_v(x)|&\le N(a),\qquad |p_u(x)|\le N(a)\Bigl[\frac{m_\nu(x)}{m(x)}+\frac1{Pm(x)}\Bigr]
 &&(0\le x\le x_c),\label{uc8:wr-cold}\\
 |p_u|+|p_v|&\le N(a),\qquad|\varsigma|\le N(a)/P&&(|\eta|\le Z),\label{uc8:wr-strip}\\
 |p_v(x)|&\le N(a)(1+x),\qquad|p_u(x)|\le N(a)(1+x)^5&&(x\ge x_h).\label{uc8:wr-hot}
\end{align}
\end{lemma}
\begin{proof}
Put $\lambda=\lambda_s$; thus $-N/P\le\lambda<0$ and $\|\psi_s\|\le N$. The hypotheses of
\sref{directv4:thm:B} hold for the actual row (\sref{directv4:actual}); we use the
lemmas of its proof, with $S_v=\sup_{x\ge x_c}(1+x)^{-1}|p_v|$ and $M=K$.

\emph{Strip, burning combination.} By \sref{directv4:lem:strip} there is $\alpha$ with
$|\varsigma-L\alpha\vartheta'|\le N(1+\eta^2)r_*$ on $|\eta|\le Z$ and
$\sup(|\varsigma|+|\varsigma_\eta|)\le C|\alpha|+Nr_*$, where
$r_*=P^{-2}S_v+P^{-1}(|\lambda|\|\psi_s\|+|\alpha|)+P^{2-K}\|\psi_s\|+P^{-c_1K}|\alpha|$.
Since $\int_{|\eta|\le1}q(\vartheta')^2d\eta>0$ and
$\int E\varsigma^2m\,dx\ge\nu Pm(x_h)\int_{|\eta|\le1}q_\beta\varsigma^2d\eta$,
{\rm(H1)}, {\rm(H2)} and $\|\sqrt E\varsigma\|_X\le N/P$ give $|\alpha|\le N/P+Nr_*$. With
$S_v\le N\sqrt P$ this yields $r_*\le NP^{-3/2}$, $|\alpha|\le N/P$ and
$\sup_{|\eta|\le Z}(|\varsigma|+|\varsigma_\eta|)\le N/P$.

\emph{Cold side.} By the flux identity \sref{directv4:eq:F1},
$p_v=p_v(0)-|\lambda|\mathcal K_1p_v-g_v$ on $[0,x_c]$, where
$(\mathcal K_1\Phi)(x)=\int_0^xk_1(x,r)\Phi(r)dr$,
$k_1(x,r)=m(r)\int_r^xm(t)^{-1}dt\ge0$, and
$g_v=\mathcal K_1(Ef\varsigma)$. Since $k_1(x,r)\le m(r)x/m(x)$ and $Ef\le C_fP^{3-K}$
there, $|g_v|\le NP^{4-K}\|\psi_s\|$. The kernel is positive, so
$|p_v|\le(|p_v(0)|+\sup|g_v|)\Phi_+$ with $\Phi_+=1+|\lambda|\mathcal K_1\Phi_+$, i.e.
$\Phi_+={}_1F_1(b;\frac12;ax^2/2)$, $b=|\lambda|/(2a)$. The bound for ${}_1F_1$ in the proof
of \sref{directv4:lem:cold} gives $\Phi_+\le1+4b(e^{ax^2/2}-1)\le1+C|\lambda|/(am(x))\le N(a)$
on $[0,1]$, by {\rm(H1)}. On $[0,a^{-1/2}]$ the same bound gives
$|p_v-p_v(0)|\le\frac12|p_v(0)|+2\sup|g_v|$, so $\|\psi_s\|^2\ge\int_0^{a^{-1/2}}p_v^2m$ yields
$|p_v(0)|\le Ca^{1/4}\|\psi_s\|+NP^{4-K}\|\psi_s\|$. This is the first bound of
\eqref{uc8:wr-cold}. For the fuel density put $\Psi=(m/m_\nu)p_u$. The proof of
\sref{directv4:lem:cold} applies with $\lambda=\lambda_s$ since $|\lambda_s-\mu|\le a/2$ for large $\beta$. It gives
$|\Psi|\le(|\Psi(0)|+NP^{L+2-K}\|\psi_s\|)\,{}_1F_1(b_\nu;\frac12;aLx^2/2)$ with
$b_\nu=|\lambda-\mu|/(2a)$, hence $|\Psi|\le N(|\Psi(0)|+P^{-1})(1+(|\lambda|+\mu)/(am_\nu))$;
the centre value is bounded as before, $|\Psi(0)|\le Ca^{1/4}\|\psi_s\|+P^{-1}$, using
$\|\psi_s\|^2\ge\int_0^{a^{-1/2}}\Psi^2m_\nu^2m^{-1}dx$. Multiplying by $m_\nu/m$ and using
$|\lambda|+\mu\le N/P$ gives the second bound of \eqref{uc8:wr-cold}.

\emph{Strip, values.} By \sref{directv4:eq:psiv-strip},
$\sup_{|\eta|\le Z}|\partial_\eta p_v|\le N|\lambda|\|\psi_s\|+C\sup|\varsigma|+NP^{3-K}\|\psi_s\|
\le N/P$. With $|p_v(x_c)|\le N$ this gives $|p_v|\le N+2ZN/P\le N$ on the strip, and
$p_u=Lp_v-\varsigma$ gives \eqref{uc8:wr-strip}.

\emph{Hot side.} By \sref{directv4:lem:psiv-hot},
$|p_v'|\le3a^{-1}|\lambda|S_v+CP^{1-c_fK}(A_++S_v)$ on $[x_h,\infty)$, with
$A_+\le Nr_*$. Hence $|p_v(x)|\le|p_v(x_h)|+(x-x_h)[\frac14S_v+P^{-2}]$ for $x\ge x_h$, and
with the strip bound, $S_v\le N+\frac14S_v+P^{-2}$, i.e. $S_v\le N(a)$. Finally
\sref{directv4:eq:hot1} gives $|\varsigma|\le A_++K_h(1+x)^5$ with
$K_h\le Ca^2P^{-2}S_v+P^{-2}$, and $p_u=Lp_v-\varsigma$.
\end{proof}

\subsection{Profile facts and the gradient reserve}
We shall need the following profile bounds.
\begin{itemize}
\item[(H8)] \emph{Cold fuel cancellation.} With $U_0=Lf/\beta$, $0<U_0\le1$ on $[0,x_c]$ and
 $\sup_{[0,x_c]}m_\nu\{|f-\dot f|+|Df|+|D\dot f|\}\le N(a)\mu P$.
 On the whole half-line $U_0(x)\le C(1+x)^{1/4}$ by \sref{fuelcommonv4:globalenvelope}.
 The first two terms are \sref{coldgradv5:cancellation}. For the third,
 $f-\dot f=-(\beta/L)\dot U_0$, and the proof of \sref{coldgradv5:physical} represents
 $Z_0=\dot U_0$ as $Z_0=\mathcal VF$ with $\sup m_\nu|F|\le N\mu$ and
 $(\mathcal VF)'(x)=\nu^{-1}m_\nu(x)^{-1}\int_0^xm_\nu F$; hence
 $m_\nu|xZ_0'|\le N\mu$ and $m_\nu|D(f-\dot f)|\le N\mu P$.
\item[(H9)] \emph{Geometric column.} $|F_{a,v}|\le N(a)(1+x^2/m)$ on $[0,x_c]$ (reference flux,
 \sref{coldtrajv5:forcing}, preceding lines) and $|F_a(x)|\le N(a)P(1+x)$
 (\sref{filteredprepv6:Favalues}).
\end{itemize}

\begin{lemma}[Gaussian norm of the geometric column]
\label{uc8:Fanorm}
Under {\rm(H1)}, {\rm(H8)}, {\rm(H9)}: $\|F_a\|_{X^2}\le N(a)\sqrt P$.
\end{lemma}
\begin{proof}
On $[0,x_c]$, $|F_{a,u}|=|Df|\le N\mu P/m_\nu$ and
$\int_0^1(\mu P)^2m\,m_\nu^{-2}dx\le N\mu^2P^2/(am(1)^{2L-1})\le NP$ because
$\mu\le NP^{-L}$, $m(1)\ge(N_0P)^{-1}$; and
$\int_0^1(1+x^2/m)^2m\,dx\le2+2\int_0^1m^{-1}\le NP$. For $x\ge x_c$,
$\int_{x_c}^\infty P^2(1+x)^2m\,dx\le NP^2m(x_c)/a\le NP$.
\end{proof}

To estimate the central pairings with $cDV$, we use the following weighted
gradient bound on the cold interval as part of the tube.
\begin{equation}\label{uc8:T9}
 \text{(T9)}\qquad
 \begin{cases}
 |DV_u|\le C_G\,\mu P\Delta/m_\nu,\quad|DV_v|\le C_G\,\Delta(1+x^2/m)&(0\le x\le x_c),\\[2pt]
 |DV(x)|\le C_G\,P\Delta(1+x)^4&(x\ge x_c).
 \end{cases}
\end{equation}
Under the regional hypotheses the first line follows from
\sref{coldgradv5:physicalpoint}, the second is \sref{rawprepv5:ordinary},
\sref{rawprepv5:envelope}.

\begin{lemma}[Central pairings]
\label{uc8:pairings}
Assume {\rm(H1)--(H9)}. Let $Y$ be a $C^1$ field satisfying the three inequalities of
\eqref{uc8:T9} with $C_G\Delta$ replaced by a number $G$. Then
\begin{equation}\label{uc8:pairD}
 |\psi_s(DY)|\le N(a)G,\qquad|\psi_{\rm amp}(DY)|\le N(a)\mu PG .
\end{equation}
Moreover
\begin{equation}\label{uc8:pairprofile}
\begin{gathered}
 |\psi_{\rm amp}(F_0-\dot S)|+|\psi_{\rm amp}(\dot F_a)|+|\psi_{\rm amp}((0,y_h))|\le N(a)\mu P^2,\\
 |\psi_i(F_a)|\le N(a)\mu P,\qquad
 |\psi_s(C_rh)|\le\frac{N(a)}P\|h\|_X,\qquad|\psi_{\rm amp}(C_rh)|\le N(a)\mu\|h\|_X .
\end{gathered}
\end{equation}
\end{lemma}
\begin{proof}
\emph{Weak row.} By \eqref{uc8:wr-cold},
$\int_0^{x_c}|p_u||DY_u|m\le NG\mu P\int_0^{1}(1+(Pm_\nu)^{-1})dx\le NG(\mu P+\mu/(am_\nu(1)))
\le NG$, since $\mu\le NP^{-L}$ and $m_\nu(1)\ge(N_0P)^{-L}$; and
$\int_0^{x_c}|p_v||DY_v|m\le NG\int_0^1(m+x^2)\le NG$. For $x\ge x_c$,
\eqref{uc8:wr-strip}--\eqref{uc8:wr-hot} give
$\int_{x_c}^\infty|p||DY|m\le NGP\int_{x_c}^\infty(1+x)^9m\le NGPm(x_c)/a\le NG$.

\emph{Amplitude row.} Write $\psi_{\rm amp}=cH_0+J$ as in \sref{ampadjv4:decomposition},
with $H_0(Y)=\int U_0y_um_\nu\,dx$. For fixed $j\ge0$, $\kappa>0$,
\[
 \int_{x_c}^\infty(1+x)^j m(x)^\kappa\,dx
 \le C_{j,\kappa}m(x_c)^\kappa/a .
\]
Indeed $1/2\le x_c\le1$ and $x^2-x_c^2\ge2x_c(x-x_c)$. The scale estimates give
$m(x_c)\le N(a)/P$ and $m_\nu(x_c)\le N(a)\mu$. On the cold interval
$U_0|DY_u|m_\nu\le G\mu P$. On the exterior, (H8) and \eqref{uc8:T9} bound
the integral by $CGP\int_{x_c}^\infty(1+x)^{17/4}m_\nu\,dx\le N(a)G\mu P$.
Thus $|H_0(DY)|\le N(a)G\mu P$. For $J$: by \sref{ampadjv4:coldfuel},
$\int_0^{x_c}|J_u||DY_u|m\le N\mu\cdot G\mu P\int_0^1m_\nu^{-1}\le NG\mu P$; by
\sref{ampadjv4:coldtemp}, $\int_0^{x_c}|\psi_v||DY_v|m\le N\mu PG$; by
\sref{ampadjv4:hot}, $\int_{x_c}^\infty|J||DY|m\le N\mu P\cdot GP\,m(x_c)/a\le NG\mu P$.

\emph{Profile pairings.} For $V=F_0-\dot S$ or $V=\dot F_a=D\dot S$ the cold part
of $H_0(V)$ is at most $N\mu P$ by (H8). In both cases $\|V\|_{X^2}\le NP$
by \cref{fimiv7:P32} for the first field and by \sref{geomprepv4:stronger}
with $\dot F_a=DG-(\dot a/2a)DF_a$ for the second. Cauchy--Schwarz and
the exterior integral estimate give
\[
 \left|\int_{x_c}^\infty U_0V_u m_\nu\,dx\right|
 \le \|V\|_{X^2}
      \left(\int_{x_c}^\infty U_0^2m^{2L-1}\,dx\right)^{1/2}
 \le N P^{3/2-L}\le N\mu P^2 .
\]
The last inequality uses $\mu\ge P^{-L}/N$. Also $|J(V)|\le N\mu P^2$. The row $H_0$ has no
temperature component, so $|\psi_{\rm amp}((0,y_h))|=|J((0,y_h))|\le N\mu P\cdot NP$ by
\cref{fimiv7:P32}. From $(\mathcal L-2a)F_a=2\mu F_0$,
$(\lambda_i-2a)\psi_i(F_a)=2\mu\psi_i(F_0)$ and $|\psi_i(F_0)|\le NP$. The burning rows are
\sref{directv4:cor:239}.
\end{proof}

\subsection{Control of the weak coefficient}
\begin{proposition}[The weak mode]
\label{uc8:weak}
Assume {\rm(H1)--(H3)} of Part~\ref{evo:formulation} and the tube \eqref{uc8:tube}, \eqref{uc8:T9} on $[s_0,s_1]$.
There are a polynomial $N_s(a)$, not depending on $M_0$ or on any tube constant, and
$\vartheta_{\rm c}(\beta)\to0$ such that
\begin{equation}\label{uc8:Fs}
 |\mathfrak F_s|\le\Bigl[\frac{N_s(a)a^2}{M_0(a)}+\vartheta_{\rm c}\mathfrak C\Bigr]\Delta.
\end{equation}
Let $\vartheta_s=\vartheta_s(a)$ be the reciprocal of a polynomial with nonnegative
coefficients such that $8N_s(a)\le a^2M_0(a)\vartheta_s(a)$. Then, for $\beta_0$ large
(depending on $\vartheta_s$ and on $\mathfrak C$),
\[
 |q_s(s_0)|\le\tfrac34\vartheta_s(a(s_0))P_{s_0}\Delta_{s_0}
 \quad\Longrightarrow\quad
 |q_s(s)|\le\tfrac34\vartheta_s(a(s))P_s\Delta_s\quad\text{for all }s\in[s_0,s_1].
\]
\end{proposition}
\begin{proof}
We bound the terms of $\psi_s(\mathcal G_U)$ with Lemma~\ref{uc8:pairings}.
$|c\,\psi_s(DV)|\le N\mathfrak C\Delta\cdot NC_G\Delta$ by \cref{fimiv7:hsbound} and
\eqref{uc8:pairD}. By \cref{fimiv7:nonlinearsplit} and \cref{fimiv7:hnorm},
$|\psi_s(\mathcal N_V)|\le NP^{-1}(\Delta^2+B^{-1})+P^{-H'}$.
$|\psi_s(e(F_0-\dot S)+\epsilon(0,y_h))|\le N(e+\mu)P$, and
$eP\le N_s(a)a^2\beta^{1-p}=N_sa^2\Delta/M_0$ by \cref{fimiv7:speedbounds}, while
$\mu P/\Delta\to0$ because $p<L$. $\mu|\psi_s(E_{11}V)|\le N\mu P\Delta$
(\cref{fimiv7:rawX}). $|be\,\psi_s(\dot F_a)|\le NK_b\Delta eP$.
$|b(2h_s-\epsilon)\psi_s(F_a)|\le NK_b\mathfrak C\Delta^2\mu P$. $|\psi_s(\mathcal I_{\rm cut})|\le P^{-H'}$.
Finally, by Lemma~\ref{uc8:centralODE},
$e|\sum q_{i'}\dot\psi_s(\phi_{i'})+\dot\psi_s(R)|\le Ne(Q_*P\Delta+X_*\mathcal S)$, and
$eP\to0$. This is \eqref{uc8:Fs}, with
$\vartheta_{\rm c}=N[\Delta+\mu P/\Delta+eP+P^{-H'}/\Delta+1/(PB\Delta)]$.

Here $P=P_b=P_*(a)$. \Cref{coldv3:matching,matchv3:parameter-C1} give
$\Lambda_a=-1/2+1/(2a)+O(a^{-2})$ and
$\dot a=-1/\Lambda_a+O(aZ^7/P_b)=2+2/a+O(a^{-2})$.
The exact identity $P_*'/P_*=1/2+1/(2a)+P_*^{-1}$ in \sref{coldv3:matching}
therefore gives $\dot P/P=1+2/a+O(a^{-2})$. Writing $d_0=\deg M_0$
and using $M_0'(a)/M_0(a)=d_0/a+O(a^{-2})$, we obtain
\begin{equation*}
 \frac{(P\Delta)'}{P\Delta}
 =e\left(2-p+\frac{2+2d_0}{a}+O(a^{-2})\right).
\end{equation*}
Put $y=q_s/(P\Delta)$. By this identity,
\eqref{uc8:qODE} gives $y'=(\lambda_s+\epsilon-e(2-p+O(1/a)))y+\mathfrak F_s/(P\Delta)$. By
\sref{frozenallv4:five}, $\lambda_s\le-a^4/(2P)$ for large $\beta$, and
$\epsilon+3e\le a^4/(4P)$ because $eP\to0$, $\mu P\to0$. Hence
wherever $y\ne0$,
\[
 \frac{d}{ds}|y|\le-\frac{a^4}{4P}|y|+\frac{|\mathfrak F_s|}{P\Delta}.
\]
We compare $|y|$ with $r(s)=\frac34\vartheta_s(a(s))$.
By \sref{assemblev3:parameter-scalars}, $a'=\dot ae>0$ with $0<c\le\dot a\le C_0$. If
$\vartheta_s=1/N_\vartheta$ with a polynomial $N_\vartheta$ of degree $\kappa$ with nonnegative
coefficients, then $0\ge\partial_a\log\vartheta_s\ge-\kappa/a$, hence
$r'\ge-(C_0\kappa e/a)\,r$. At a point where $|y|=r$ we have $y\ne0$ and, by \eqref{uc8:Fs}
and $4N_s/(a^2M_0)\le\frac12\vartheta_s=\frac23r$,
\[
 \frac{d}{ds}|y|\le-\frac{a^4}{4P}\Bigl[r-\frac{4N_s}{a^2M_0}-\frac{4\vartheta_{\rm c}\mathfrak C}{a^4}\Bigr]
 \le-\frac{a^4}{4P}\Bigl[\frac r3-\frac{4\vartheta_{\rm c}\mathfrak C}{a^4}\Bigr]\le-\frac{a^4}{24P}\,r ,
\]
as soon as $24\vartheta_{\rm c}\mathfrak C\le a^4r$; this holds for large $\beta$, because
$\vartheta_{\rm c}$ is bounded by a polynomial in $a$ times a negative power of $\beta$
(recall $p<L$), while $\mathfrak C/r$ is a polynomial in $a$. Since $eP\to0$, also
$C_0\kappa e/a<a^4/(24P)$ for large $\beta$. Hence $(|y|-r)'<0$ at every point where
$|y|=r$, and the inequality $|y|\le r$, once true, cannot be lost.
\end{proof}

\subsection{The amplitude coefficient is outgoing}
\begin{proposition}[Amplitude coefficient]
\label{uc8:amp}
Assume {\rm(H1)--(H3)} of Part~\ref{evo:formulation} and the tube \eqref{uc8:tube}, \eqref{uc8:T9} on $[s_0,s_1]$.
There are a polynomial $N_{\rm a}(a)$, not depending on $M_0$ or on any tube constant, and
$\vartheta_{\rm a}(\beta)\to0$ such that
\begin{equation}\label{uc8:Famp}
 |\mathfrak F_{\rm amp}+e\gamma_{\rm amp}q_{\rm amp}|
 \le eP\Delta\bigl[N_{\rm a}(a)\vartheta_s+\vartheta_{\rm a}\mathfrak C\bigr].
\end{equation}
Consequently, if $N_{\rm a}(a)\vartheta_s\le\frac18(p-1)\epsilon_{\rm amp}$ and $\beta_0$ is
large, then
\[
 |q_{\rm amp}(s)|=\epsilon_{\rm amp}P_s\Delta_s\ \Longrightarrow\
 \frac{d}{ds}\frac{q_{\rm amp}^2}{P^2\Delta^2}\ge\frac{p-1}2\,e\,\frac{q_{\rm amp}^2}{P^2\Delta^2}>0 .
\]
\end{proposition}
\begin{proof}
By Lemma~\ref{uc8:centralODE} and {\rm(T6)}, {\rm(T7)},
$e|q_s\dot\psi_{\rm amp}(\phi_s)+\dot\psi_{\rm amp}(R)|\le Ne(\vartheta_sP\Delta+X_*\mathcal S)$,
and $\mathcal S/(P\Delta)=P^{-1}+\Delta\to0$. The terms of $\psi_{\rm amp}(\mathcal G_U)$ are
bounded by Lemma~\ref{uc8:pairings}:
$|c\,\psi_{\rm amp}(DV)|\le N\mathfrak C\Delta\cdot\mu PC_G\Delta$;
$|\psi_{\rm amp}(\mathcal N_V)|\le N\mu(\Delta^2+B^{-1})+P^{-H'}$;
$|\psi_{\rm amp}(e(F_0-\dot S)+\epsilon(0,y_h))|\le N(e+\mu)\mu P^2$;
$\mu|\psi_{\rm amp}(E_{11}V)|\le N\mu P\Delta$;
$|be\,\psi_{\rm amp}(\dot F_a)|\le NK_b\Delta e\mu P^2$;
$|b(2h_s-\epsilon)\psi_{\rm amp}(F_a)|\le NK_b\mathfrak C\Delta^2\mu P$;
$|\psi_{\rm amp}(\mathcal I_{\rm cut})|\le P^{-H'}$. Dividing by $eP\Delta$,
\[
 \vartheta_{\rm a}=N\Bigl[\frac{\mu\Delta}e+\frac{\mu(\Delta^2+B^{-1})}{eP\Delta}
 +\frac{\mu P}\Delta\Bigl(1+\frac\mu e\Bigr)+\frac\mu e+\mu P+\frac{P^{-H'}}{eP\Delta}
 +\frac1P+\Delta\Bigr],
\]
and every term tends to zero: $\mu/e\le N\beta^{p-L}$ and
$\mu P/\Delta\le N\beta^{p-L}$, with $p<L$. This is \eqref{uc8:Famp}.

Put $y=q_{\rm amp}/(P\Delta)$. Then
$y'=[\lambda_{\rm amp}+\epsilon-e\gamma_{\rm amp}-e(2-p+O(1/a))]y
+(\mathfrak F_{\rm amp}+e\gamma_{\rm amp}q_{\rm amp})/(P\Delta)$. The bracket equals
$e(p-1)+\lambda_{\rm amp}+A\mu-e\gamma_{\rm amp}-e\,O(1/a)$. Since
$|\lambda_{\rm amp}|\le N(a)\mu$ (\sref{frozenallv4:five}), $\mu/e\to0$ (because $p<L$) and
$|\gamma_{\rm amp}|\le N\mu P\to0$, the bracket is at least $\frac34(p-1)e$ for large $\beta$.
Indeed let $C_1$ be a constant with
$|(P\Delta)'/(P\Delta)-e(2-p)|\le C_1e/a$, by the radius derivative in
the proof of Proposition~\ref{uc8:weak}. Dropping
$A\mu\ge0$, the bracket is at least $\frac34(p-1)e$ as soon as
\[
 \frac{C_1}a\le\frac{p-1}{12},\qquad N(a)\,\frac\mu e\le\frac{p-1}{12},\qquad
 N(a)\,\mu P\le\frac{p-1}{12}.
\]
These three inequalities hold for large $\beta$ since $1<p<L$. At
$|y|=\epsilon_{\rm amp}$,
$yy'\ge\frac34(p-1)e\epsilon_{\rm amp}^2-\epsilon_{\rm amp}e[N_{\rm a}\vartheta_s+\vartheta_{\rm a}\mathfrak C]
\ge\frac12(p-1)e\epsilon_{\rm amp}^2$ once $\vartheta_{\rm a}\mathfrak C\le\frac18(p-1)\epsilon_{\rm amp}$.
\end{proof}

\begin{remark}[Order of the constants]
\label{uc8:order}
The orders and the cuts of Section~\ref{rc9:data}, among them the observation width of
the norm $Y_0$, are fixed beforehand: the polynomials below are bounds in norms that
depend on them. The constants are then chosen in this order. (i) $\epsilon_{\rm amp}$ and $\vartheta_s$ are
reciprocals of polynomials with nonnegative coefficients (functions of $a$, evaluated at
$a(s)$ along a trajectory, and therefore nonincreasing in $s$), fixed by the strip requirement
$N(a)(\vartheta_s+\epsilon_{\rm amp})\le\frac12$ (so that
$\|\sum q_i\chi_i\|_{Y_0}+\sum|c_i||q_i|\le\frac12\Delta$) and
by $N_{\rm a}\vartheta_s\le\frac18(p-1)\epsilon_{\rm amp}$. (ii) $M_0$ is a polynomial with
$8N_s(a)\le a^2M_0(a)\vartheta_s$. (iii) The regional constants $C_D,C_P,C_G$ and the
constants $X_*$, $\mathfrak C$ are then determined (Theorem~\ref{uc8:ambient}). (iv) $\beta_0$
is taken so large that every $\vartheta(\beta)\mathfrak C$ is below the required threshold.
The full choice of constants is given in Section~\ref{rc9:mainsec}.
\end{remark}

\section{Forward closure of the observed and ambient quantities}
\label{uc8:forward}

The representation \cref{fimiv7:VOC} is used forward only. At an output time $s$,
\begin{equation}\label{uc8:forwardrep}
 (\bar W,\bar k)(s)=P_s^+(\bar W,\bar k)(s)+e^{B_s(s-s_0)}P_s^-(\bar W,\bar k)(s_0)
 +\int_{s_0}^se^{B_s(s-t)}P_s^-\mathfrak F_s(t)\,dt ,
\end{equation}
which is the variation-of-constants formula for the stable part of the exact output-frozen
equation \cref{fimiv7:frozeneq}; $P_s^\pm$ are the spectral projections of $B_s$. The first
term is given by the three coordinates of Section~\ref{uc8:unstable} through
\eqref{uc8:Pplus}; the third is the causal half of the interior term of Part~\ref{evo:formulation}, to which the
source table applies row by row (Proposition~\ref{ct17:causal}); the second is the
initial layer, which needs a new argument.

\subsection{An exact identity for stable remainders}
\begin{lemma}[Resolvent form of the stable semigroup on a smooth vector]
\label{uc8:trick}
Let $r=(w,\kappa)\in D(B_s)$, $\rho=w+\kappa F_s$, and $\lambda_*>0$. Then for $t\ge0$
\begin{equation}\label{uc8:trickformula}
 e^{tB_s}P_s^-r=\int_0^\infty e^{-\lambda_*\sigma}\,e^{(t+\sigma)B_s}P_s^-
 \Bigl[\bigl((\lambda_*-\mathcal A_s)\rho,\,0\bigr)+\bigl(-F_sj,\,j\bigr)\Bigr]d\sigma,
 \qquad j=\lambda_*\kappa-P_s\ell_sw .
\end{equation}
If $r=\Phi^{(s_0)}_j$ is an unstable eigenvector of $B_{s_0}$ with eigenvalue
$\lambda_*=\lambda_j(s_0)$, then $(\lambda_*-B_s)r=-(B_s-B_{s_0})r$, i.e.
\begin{equation}\label{uc8:trickcolumn}
\begin{gathered}
 (\lambda_*-\mathcal A_s)\rho=-(\mathcal A_s-\mathcal A_{s_0})\phi_j^{(s_0)}
 -k_j^{(s_0)}(\mathcal A_s-\lambda_*)(F_s-F_{s_0}),\\
 j=-(P_s\ell_s-P_{s_0}\ell_{s_0})\bigl(\phi_j^{(s_0)}-k_j^{(s_0)}F_{s_0}\bigr).
\end{gathered}
\end{equation}
\end{lemma}
\begin{proof}
Write $B_s^-$ for the restriction to the stable range. Its spectrum lies in
$\operatorname{Re} z\le-a/32$. For every $\lambda_*>0$,
$(\lambda_*-B_s^-)^{-1}P_s^-=\int_0^\infty e^{-\lambda_*\sigma}e^{\sigma B_s}P_s^-d\sigma$
and $P_s^-r=(\lambda_*-B_s^-)^{-1}P_s^-(\lambda_*-B_s)r$.
These identities also apply when $\lambda_*$ is a positive eigenvalue of $B_s$.
From \cref{fimiv7:Bs},
$(\lambda_*-B_s)(w,\kappa)=(\lambda_*w-\mathcal A_s\rho+F_sP_s\ell_sw,\ \lambda_*\kappa-P_s\ell_sw)$,
and $\lambda_*w+F_sP_s\ell_sw=\lambda_*\rho-F_sj$. For the column,
$B_{s_0}r=\lambda_*r$; the field part of $(B_s-B_{s_0})(w,\kappa)$ is
$\mathcal A_s(w+\kappa F_s)-\mathcal A_{s_0}(w+\kappa F_{s_0})-F_sP_s\ell_sw+F_{s_0}P_{s_0}\ell_{s_0}w$,
where $w+\kappa F_{s_0}=\phi_j^{(s_0)}$ and $P_{s_0}\ell_{s_0}w=\lambda_*\kappa$; collecting
terms gives \eqref{uc8:trickcolumn}.
\end{proof}

The identity converts an initial datum into a source for the same frozen kernel, so that
the time-integrated bounds give
$\|e^{tB_s}P_s^-r\|\le\int_t^\infty\|\mathsf K_s(\tau)[\,\cdot\,]\|\,d\tau$. No pointwise-in-time
kernel bound near $t=0$ is needed. Lemma~\ref{fimiv7:initial} compares the initial and moving scales.

\subsection{The fast column}
\begin{lemma}[Crude structure of the fast eigenvector]
\label{uc8:fastcol}
Let $\phi_{\rm f}=(u,v)$, $\|\phi_{\rm f}\|_{X^2}=1$, and assume {\rm(H1)--(H4)} and the
qualitative bound {\rm(Q)} for $\phi_{\rm f}$. Then
\begin{equation}\label{uc8:fastcolbounds}
\begin{gathered}
 |\phi_{\rm f}(x)|\le N(a)P(1+x),\qquad\sup_{[0,3]}|\phi_{\rm f}'|\le N(a)P^2,\qquad
 |\phi_{\rm f}'(x)|\le N(a)P^3(1+x),\\
 |u(x)|+|u'(x)|\le P^{-H}(1+x)\quad(x\ge x(K_{\rm f})),
\end{gathered}
\end{equation}
for every fixed $H$ and a cut $K_{\rm f}=K_{\rm f}(H)$. Consequently
$\|D\phi_{\rm f}\|_{\mathcal G}\le N(a)P^2$, $\|\phi_{\rm f}\|_{Y_0}\le N(a)P$,
$|c_{\rm f}|\le N(a)$ and $|k_{\rm f}|\le N(a)/P$.
\end{lemma}
\begin{proof}
Let $\lambda=\lambda_{\rm f}\in[\frac12\Omega_1P^2,2\Omega_1P^2]$. By {\rm(H1)--(H4)},
$\sup E\le\nu P^2$ and $\sup Ef\le CP^2Z$.
\emph{Energy.} Multiplying the two equations \eqref{uc8:eig} by $um$, $vm$ and integrating,
$\nu\|u'\|_X^2\le\frac12(1-\nu)a\|u\|_X^2+\sup(Ef)\|u\|_X\|v\|_X$ and
$\|v'\|_X^2\le L\sup_x[E(x)(1+f(x))]\,\|\phi_{\rm f}\|^2$; hence $\|\phi_{\rm f}'\|_{X^2}\le NP$.
\emph{Values on $[0,x_h+a^{-1}]$.} There $m\ge(NP)^{-1}$, so the one-dimensional inequality
$\sup_I|y|^2\le2|I|^{-1}\int_Iy^2+2(\int_Iy^2)^{1/2}(\int_Iy'^2)^{1/2}$ gives
$\sup|\phi_{\rm f}|\le NP$.
\emph{Hot side.} For $x\ge x_h$, $Ef\le P^{-H-8}$ after enlarging $K$, and the equations are
$(\lambda-\mu+E-A_\nu)u=-Efv$, $(\lambda-LEf-A_1)v=LEu$ with zeroth-order coefficients at
least $\lambda/2$. In the proof of Lemma~\ref{uc8:hotmax} use
$\omega=1+x$. Since $-A_d\omega=ax\ge0$, the comparison with
$\lambda'=\lambda/2$ gives
$M_u\le|u(x_h)|+2\lambda^{-1}P^{-H-8}M_v$ and $M_v\le|v(x_h)|+CM_u$ for
$M_y=\sup_{x\ge x_h}(1+x)^{-1}|y|$; so $M_u+M_v\le NP$.
\emph{Derivatives.} On an interval of length $2/P$ about $x\le3$, the equations give
$|\phi_{\rm f}''|\le N(a|\phi_{\rm f}'|+P^2Z|\phi_{\rm f}|)$, and the interpolation inequality
$\sup|y'|\le2P\sup|y|+P^{-1}\sup|y''|$ yields $\sup_{[0,3]}|\phi_{\rm f}'|\le NP^2$. For
$x\ge1$ the flux form $(m_dy')'=m_d(\,\cdot\,)/d$, integrated from $x$ to infinity, gives the
global bound $NP^3(1+x)$.
\emph{Fuel tail.} Put $\kappa=c_2P$ with $\nu c_2^2\le\Omega_1/16$ and
$X_1=\Omega_1P/(16ac_2)$. On $[x_h,X_1]$ the functions $e^{-\kappa(x-x_h)}$ and
$(1+x)e^{-\kappa(X_1-x)}$ are supersolutions of $\lambda-\mu+E-A_\nu$ with margin
$\lambda/4$, so $|u|\le NP[e^{-\kappa(x-x_h)}+(1+x)e^{-\kappa(X_1-x)}]+P^{-H-4}(1+x)$ there;
taking two extra powers of suppression first, we obtain
$|u(X_1/2)|\le P^{-H-4}(1+X_1/2)$.
Lemma~\ref{uc8:hotmax} propagates the bound $P^{-H-4}(1+x)$ beyond $X_1/2$. Thus
$|u|\le P^{-H-2}(1+x)$ for $\eta\ge Z+(H+4)c_2^{-1}\log P$. For $u'$ in this region the
interpolation inequality does not suffice when $x$ is large (on an interval of length
$1/P$ the term $axu'/P$ is absorbed only for $x\le cP/a$). Instead, as in the proof of
Theorem~\ref{uc8:pinned}, $m_\nu u'\to0$ at infinity and
$\nu m_\nu u'(x)=-\int_x^\infty m_\nu[(\lambda-\mu+E)u+Efv]$; with $\lambda+E\le CP^2$,
$Ef|v|\le NP^{-H-7}(1+y)$ and $\int_x^\infty m_\nu(1+y)\,dy\le2m_\nu(x)(1+x)/(aLx)$ this
gives $|u'|\le P^{-H}(1+x)$ there. The consequences follow from the definitions of the
norms. For $\|D\phi_{\rm f}\|_{X^2}$ use the energy bound on $[0,1]$, the bound $NP^2$ for
$\phi_{\rm f}'$ on $[1,3]$ and the global bound beyond $3$:
$\int_0^1x^2|\phi_{\rm f}'|^2m\le\|\phi_{\rm f}'\|_{X^2}^2\le NP^2$,
$\int_1^3x^2|\phi_{\rm f}'|^2m\le NP^4m(1)\le NP^3$ and
$\int_3^\infty x^2|\phi_{\rm f}'|^2m\le NP^6\int_3^\infty x^2(1+x)^2m\le NP^6m(3)\le NP^{-3}$,
because $m(1)\le N/P$ by {\rm(H1)}. Finally
$|c_{\rm f}|=|\ell\phi_{\rm f}|\le CP^{-1}\sup_{\rm pin}|\phi_{\rm f}|\le N$,
$k_{\rm f}=Pc_{\rm f}/(\lambda_{\rm f}+P)$.
\end{proof}

\subsection{A fixed function seen from a nearby profile}
\label{ct17:transfersec}
In the initial layer, functions attached to one profile are measured in the norms of
another. Notation: for a profile $j$ of the reference family,
\[
 m_j=e^{-a_jx^2/2},\quad X_j=L^2(m_j\,dx),\quad \eta_j=c_0+P_j(x-1),\quad
 x_j(K)=1+\frac{K\log P_j-c_0}{P_j},\quad b_j=\log\beta_j ,
\]
$I_{K,j}=\{|\eta_j|\le K\log P_j\}$, and the prepared norm and the observation norm are
\begin{align*}
 \|g\|_{\mathcal G_j^{H,J,K}}&=\sqrt{P_j}\,\|g\|_{X_j^2}+\sup_{[0,3]}|g|
 +P_j^H\sup_{x\ge x_j(K)}(1+x)^{-J}|g_u(x)|,\\
 \|Y\|_{Y_{0,j}^K}&=\sup_{I_{K,j}}|Y|+a_j^{-1/4}\|\sqrt{E_j}\,Y_u\|_{X_j}.
\end{align*}
$C_jh=(-1,L)^{\mathsf T}\sqrt{E_j}\,h$ is the burning column. Two profiles are
\emph{nearby} if $|a_r-a_s|\le1$; then $\frac12\le P_r/P_s\le2$ for large profiles, by
$0\le\partial_a\log P_*\le\frac12+\frac1a$ and $P/P_*\to1$
(\sref{mixedreactv4:depthderivative}, \sref{assemblev3:scales}), and every profile
between them is nearby to both, because $\dot a>0$ (\sref{assemblev3:parameter-scalars}).

\begin{lemma}[Transfer of a fixed input]
\label{ct17:transfer}
Fix $H\ge6$, $J\ge3$, $K_{\rm in}>0$, $K>0$, $M,m\ge0$, and put
$K_{\rm out}=8(K_{\rm in}+|c_0|+1)$, $K'=4K+3|c_0|+1$. There are a constant $C_*$ and a
polynomial $N$, depending only on these numbers, such that for all sufficiently large
nearby profiles $r,s$ and all measurable functions on $[0,\infty)$ with the envelope
\begin{equation}\label{ct17:envelope}
 |G(x)|+|h(x)|+|Y(x)|\le A_0\,P_r^{M}(1+x)^m\qquad(x\ge0),
\end{equation}
the following estimates hold. For measurable inputs the prepared
norm here means the three-term expression above, with value $+\infty$
allowed. For continuous inputs in the completion it agrees with the
prepared space norm.
\begin{itemize}
\item[\rm(a)] \emph{Prepared class.}
 $\|G\|_{\mathcal G_s^{H,J,K_{\rm out}}}\le C_*\|G\|_{\mathcal G_r^{H,J,K_{\rm in}}}+N(a_s)A_0P_s^{-H}$,
 and for each fixed $q\ge0$,
 $\|(1+x)^qG\|_{X_s^2}\le C_{*,q}\|G\|_{X_r^2}+N_q(a_s)A_0P_s^{-H}$.
\item[\rm(b)] \emph{Burning class.} $C_rh=C_s\tilde h$ with $\tilde h=\sqrt{E_r/E_s}\,h$ and
 \[
 \|\tilde h\|_{X_s}\le e^{N(a_s)P_s|b_r-b_s|}\bigl[C_*\|h\|_{X_r}+N(a_s)A_0P_s^{-H}\bigr].
 \]
\item[\rm(c)] \emph{Observation.}
 $\|Y\|_{Y_{0,s}^{K}}\le e^{N(a_s)P_s|b_r-b_s|}\bigl[C_*\|Y\|_{Y_{0,r}^{K'}}+N(a_s)A_0P_s^{-H}\bigr]$.
\end{itemize}
No derivative of $G,h,Y$ and no embedding $X_r\hookrightarrow X_s$ is used.
\end{lemma}
\begin{proof}
Fix $R_0\ge3$ with $R_0^2\ge2(M+H+2)$.
\emph{Gaussian part.} On $[0,R_0]$, $m_s/m_r=e^{-(a_s-a_r)x^2/2}\le e^{R_0^2/2}$, so
$\|1_{[0,R_0]}(1+x)^qG\|_{X_s^2}\le(1+R_0)^qe^{R_0^2/4}\|G\|_{X_r^2}$. On $x\ge R_0$ the
envelope and $\int_{R_0}^\infty(1+x)^{2m+2q}e^{-a_sx^2/2}dx\le C_{m,q,R_0}a_s^{-1}e^{-a_sR_0^2/2}$
give $\|1_{x\ge R_0}(1+x)^qG\|_{X_s^2}\le CA_0P_r^Me^{-a_sR_0^2/4}$. Since
$P_s\le N(a_s)e^{a_s/2}$ (\sref{assemblev3:scales}), $e^{-a_sR_0^2/4}\le N(a_s)P_s^{-R_0^2/2}$,
and $P_r\le2P_s$; hence the tail is at most $N(a_s)A_0P_s^{-H-2}$. This proves the second
assertion of {\rm(a)}, and, after multiplication by $\sqrt{P_s}\le\sqrt2\sqrt{P_r}$, the
first term of the prepared norm.
\emph{Compact supremum.} It does not depend on the profile.
\emph{Fuel tail.} The inequality $x_s(K_{\rm out})\ge x_r(K_{\rm in})$ is, after
multiplication by $P_s$,
$K_{\rm out}\log P_s-c_0\ge(P_s/P_r)(K_{\rm in}\log P_r-c_0)$; its right side is at most
$2(2K_{\rm in}+|c_0|)\log P_s$ because $\log P_r\le2\log P_s$ and $\log P_s\ge1$, and its
left side is at least $(K_{\rm out}-|c_0|)\log P_s$. So the output hot half-line lies
inside the input one and
$P_s^H\sup_{x\ge x_s(K_{\rm out})}(1+x)^{-J}|G_u|\le2^HP_r^H\sup_{x\ge x_r(K_{\rm in})}(1+x)^{-J}|G_u|$.
This proves {\rm(a)}.

{\rm(b)} The identity is the definition of $C_j$. By
\sref{assemblev3:parameter-functions}, $|\dot w_b(x)|\le C(1+|\eta_b(x)|_-)\le C(1+|c_0|+P_b)$
for every $x\ge0$, since $\eta_b\ge c_0-P_b$. Integrating $\partial_b\log E_b=\dot w_b$ over
the parameter interval between $b_s$ and $b_r$, on which $P_b\le2P_s$, gives
$\sqrt{E_r/E_s}\le\exp\{CP_s|b_r-b_s|\}$ pointwise. The Gaussian part of the proof of
{\rm(a)}, applied to the scalar $h$, gives the bracket.

{\rm(c)} The affine relation $\eta_r=c_0+(P_r/P_s)(\eta_s-c_0)$ gives
$|\eta_r|\le2K\log P_s+3|c_0|\le K'\log P_r$ on $I_{K,s}$, i.e.\ $I_{K,s}\subset I_{K',r}$,
which bounds the strip supremum. For the weighted fuel term,
$\sqrt{E_s}\le e^{CP_s|b_r-b_s|}\sqrt{E_r}$ as in {\rm(b)}; on $[0,R_0]$ the weight ratio is
bounded as before, and on $x\ge R_0$ we use $\sqrt{E_r}\le CP_r/(1+x)$
(\sref{assemblev3:H3b}) and the envelope, which gives at most $N(a_s)A_0P_s^{M+1-R_0^2/2}$.
Finally $a_s^{-1/4}\le2a_r^{-1/4}$.
\end{proof}

Parts {\rm(a)}, {\rm(b)} are the two steps of the proof of \sref{trajsourcev6:theorem}
(``Gaussian transfer'' \sref{mixedsourcev4:gaussian}, ``ordered cuts''
\sref{mixedsourcev4:cuts}, and the factorization
$C_{r,t}h_t=C_{r,s}(\sqrt{E_t/E_s}h_t)$), stated for one function and with the dependence
on the envelope constant $A_0$ made explicit: $A_0$ enters only with the factor $P_s^{-H}$.

\subsection{The initial layer}
\begin{definition}[Negligible fields]
\label{uc8:negligible}
A $C^2$ field $\rho$ is \emph{negligible of order $H_0$ at $s_0$} if, for every later
profile $s$ of the chart and every $\lambda_*\in[a_s/2,3a_s]$, we have $\rho\in D(\mathcal A_s)$ and
$\|(\lambda_*-\mathcal A_s)\rho\|_{\mathcal G_s^{\rm out}}+P_s|\ell_s\rho|+\sqrt{P_s}\|\rho\|_{X_s^2}
\le P_{s_0}^{-H_0}(P_s/P_{s_0})^{H+4}$.
\end{definition}
The exponent $H+4$ accounts for the weight $P_s^H$ of the tail seminorm of
$\mathcal G_s$ at the later profile; since $\log(P_s/P_{s_0})\le N(a_0)e_0(s-s_0)$, the
factor $(P_s/P_{s_0})^{H+4}$ is absorbed by the exponential decay in
Lemma~\ref{uc8:initial}. The fields to which the definition is applied --- the cut-off
remainder of the four-parameter family and the base perturbation, which is supported on
the cutoff annulus --- are shown to be negligible in Part~\ref{evo:selection} (\cref{rc9:negl}).

\begin{lemma}[Initial layer]
\label{uc8:initial}
Assume {\rm(H1)} of Part~\ref{evo:formulation} and the chart speed \eqref{fimiv7:speedbounds}
on $[s_0,s_1]$, and assume
{\rm(H1)--(H9)}, {\rm(Q)}. Let $s\in[s_0,s_1]$, $t=s-s_0$, and write $P_0,e_0,a_0$ for the
values at $s_0$. There is $c>0$ such that:
\begin{align}
 \|e^{tB_s}P_s^-\Phi_j^{(s_0)}\|_{\mathcal Y_s}&\le N(a_0)\varpi_j\,e_0P_0\,|c_j^{(s_0)}|\,e^{-ca_0t},
 &\|[e^{tB_s}P_s^-\Phi_j^{(s_0)}]_W\|_{X_s^2}&\le N(a_0)\varpi_j\,e_0P_0^2\,|c_j^{(s_0)}|\,e^{-ca_0t},
 \label{uc8:initframe}\\
 \|e^{tB_s}P_s^-\Phi_{\rm f}^{(s_0)}\|_{\mathcal Y_s}&\le N(a_0)\,e_0P_0\,e^{-ca_0t},
 &\|[e^{tB_s}P_s^-\Phi_{\rm f}^{(s_0)}]_W\|_{X_s^2}&\le N(a_0)\,e_0P_0^2\,e^{-ca_0t},
 \label{uc8:initfast}
\end{align}
for $j\in\{1,2\}$, where $\Phi_j^{(s_0)}=(\phi_j-k_jF_a,k_j)$ at the profile $s_0$ in any
normalization, $c_j^{(s_0)}=\ell\phi_j$, and $\|\phi_{\rm f}\|_{X^2}=1$; $[\,\cdot\,]_W$ denotes
the field component;
\begin{equation}\label{uc8:initfilter}
\begin{aligned}
 \|e^{tB_s}P_s^-(-F_{s_0},1)\|_{\mathcal Y_s}&\le N(a_0)P_0\bigl[e^{-P_st}+e_0\,e^{-ca_0t}\bigr],\\
 \|[e^{tB_s}P_s^-(-F_{s_0},1)]_W\|_{X_s^2}&\le N(a_0)\sqrt{P_0}\bigl[e^{-P_st}+e_0P_0^{3/2}e^{-ca_0t}\bigr];
\end{aligned}
\end{equation}
and if $\rho$ is negligible of order $H_0$ at $s_0$, then
$\|e^{tB_s}P_s^-(\rho,0)\|_{\mathcal Y_s}+\|[\,\cdot\,]_W\|_{X_s^2}\le N(a_0)P_0^{-H_0}e^{-ca_0t}$.
\end{lemma}
\begin{proof}
\emph{The identity.} We use Lemma~\ref{uc8:trick} with $g=(\lambda_*-\mathcal A_s)\rho$. The
pair part of \eqref{uc8:trickformula} is explicit: $(-F_s,1)$ is the eigenvector of $B_s$
with eigenvalue $-P_s$, so the pair part equals
$j(\lambda_*+P_s)^{-1}e^{-P_st}(-F_s,1)$, of $\mathcal Y_s$ norm at most
$N|j|P_s(\lambda_*+P_s)^{-1}e^{-P_st}$ and field $X_s^2$ norm at most
$N|j|\sqrt{P_s}(\lambda_*+P_s)^{-1}e^{-P_st}$
($\|F_s\|_{Y_0}\le NP$, $\|F_s\|_{X^2}\le N\sqrt P$, Lemma~\ref{uc8:Fanorm}). Since
$e^{\tau B_s}P_s^-$ ($\tau>0$) is the causal part of the frozen kernel
(Lemma~\ref{fimiv7:identification}), the field part is at most
\begin{equation}\label{ct17:tail}
 \int_t^\infty\|\mathsf K_s(\tau)(g,0)\|\,d\tau
 \le e^{-3ca_st}\int_0^\infty e^{3ca_s\tau}\|\mathsf K_s(\tau)(g,0)\|\,d\tau ,
\end{equation}
where $c>0$ is fixed so small that the exponential moments of
\sref{filteredkernelv4:prepared-L1}, \sref{filteredkernelv4:burning-L1} and
\sref{ambientkernelv4:filtered} hold with the weight $e^{3ca_s\tau}$: the gains are $N/P$
(prepared) and $N$ (burning) into $\mathcal Y_s$, and $N$, $N$ into $X_s^2$ for the field
component. It remains to place $g$ in these classes at the output profile and to bound
$j$. Put $\delta=\log(\beta_s/\beta_{s_0})\le N(a_0)e_0t$.

\emph{Parameter differences.} For a fixed field $Y$,
\begin{equation}\label{ct17:Ldiff}
 (\mathcal L_s-\mathcal L_{s_0})Y=\int_{s_0}^s\bigl[\dot a_rDY+C_rh_r[Y]+\dot\mu_rE_{11}Y\bigr]\,d\log\beta_r,
 \qquad h_r[Y]=\frac{\dot E_rY_u+(E_rf_r)^{\boldsymbol\cdot}Y_v}{\sqrt{E_r}},
\end{equation}
with $0<\dot a\le C$ and $|\dot\mu|\le C\mu$ (\sref{assemblev3:parameter-scalars}). We also use
$\mathcal A=\mathcal L-(\mathcal L+a)\Pi$ and $\mathcal LF=2aF+2\mu F^0$.

\emph{Nearby parameters, $|a_s-a_0|\le1$: the inputs.} The functions that occur below, their
classes at their own profiles, and the sources of their norms are the following; $\phi^0$
denotes a frame column $\phi_j^{(s_0)}$ or the fast column $\phi_{\rm f}^{(s_0)}$.
For the two burning rows the bounds in the table allow an additional
factor $e^{N(a_s)P_s|b_r-b_{s_0}|}$ from transferring the observation to $r$.
\begin{center}\footnotesize\setlength{\tabcolsep}{4pt}
\begin{tabular}{@{}llll@{}}
\toprule
input & class (profile) & norm & source\\
\midrule
$D\phi^0$ & prepared ($s_0$) & $NP^2|c_j|$; fast: $NP^2$ & \eqref{uc8:pin3}, \eqref{uc8:hotsharp}; \eqref{uc8:fastcolbounds}\\
$E_{11}\phi^0$ & prepared ($s_0$) & $NP|c_j|$; fast: $NP$ & \eqref{uc8:pin3}; \eqref{uc8:fastcolbounds}\\
$h_r[\phi^0]$ & burning ($r$) & $NP|c_j|$; fast: $NP$ & Lemma~\ref{uc8:hY}, \eqref{uc8:pin1}, Lemma~\ref{ct17:transfer}(c)\\
$\dot F_r$, $DF_{s_0}$ & prepared ($r$, $s_0$) & $NP^2$ & \sref{geomprepv4:prepared}, \sref{mixedsourcev4:globalpoint}\\
$F_r$ & prepared ($r$) & $NP$ & Lemma~\ref{uc8:Fanorm}, \sref{filteredprepv6:Favalues}\\
$F^0_r$, $\dot F^0_r$, $E_{11}F_{s_0}$ & prepared ($r$, $s_0$) & $NP^{3/2}$ & \cref{fimiv7:P32}\\
$h_r[F_{s_0}]$ & burning ($r$) & $NP$ & Lemma~\ref{uc8:hY}, \sref{filteredprepv6:Favalues}\\
$(\lambda_i+a_s)\phi_i(s)$ & central impulse ($s$) & $Na$ & \sref{artificialv4:impulse}\\
\bottomrule
\end{tabular}
\end{center}
The first seven rows satisfy \eqref{ct17:envelope} with fixed $M,m$
and $A_0$ given by the upper bound in the table. For the eigenvectors use
\eqref{uc8:hotsharp}, \eqref{uc8:fastcolbounds} and the compact supremum
in the prepared norm. For the geometric columns use
\sref{mixedsourcev4:globalpoint}. The proof of Lemma~\ref{uc8:hY} gives
$|h_r[Y]|\le NP^2(1+x)(|Y_u|+|Y_v|)$, increasing the fixed envelope exponent by one. The bound of Lemma~\ref{uc8:hY} for
$\|h_r[Y]\|_{X_r}$ in terms of $\|Y\|_{Y_{0,r}}$ is applied to a function $Y$ attached to the
profile $s_0$. Lemma~\ref{ct17:transfer}(c) bounds this observation by
the one on a wider strip at $s_0$, up to the factor indicated before
the table and the error $NA_0P_s^{-H}$. The estimate
\eqref{uc8:pin1} holds on this wider strip as well.
Lemma~\ref{ct17:transfer}(a),(b) places every term in the classes of the output profile,
with the losses $C_*$, $e^{NP_s|b_r-b_s|}$ and an additive $NA_0P_s^{-H}$, which is absorbed
in the norm. Minkowski's inequality in $X_s^2$, and the trivial bounds for the two suprema
of the prepared norm, bound the parameter integrals by $\delta$ times the supremum of the
integrands; the integrands are continuous in $r$ at each $x$ and dominated by their
envelopes, hence strongly measurable in $X_s^2$. Since $\delta\le N(a_0)P_0^{-p}t$ and $p>1$,
the combined factor $e^{NP_s\delta}$ of the burning class is at most $e^{ca_st}$ for large profiles.
A central impulse $\theta(\lambda_i+a_s)\phi_i(s)$ is not treated as a prepared source: by
\sref{artificialv4:moment} its response has $\mathcal Y_s$ moment at most $N|\theta|a/P$, and
its field, which is $\theta(\lambda_i+a_s)[e^{-a_s\tau}\phi_i-k_\phi(\tau)F_s]$, has $X_s^2$
moment at most $N|\theta|$, both with the weight $e^{3ca_s\tau}$. The coefficients of the
central columns are
$\psi_{i,s}(\phi^0)$ and $\psi_{i,s}(F_s-F_{s_0})$. Since $\psi_{i,s_0}(\phi^0)=0$, integrate the full physical derivative
$\dot\psi_{i,r}(\phi^0)$ along $d\log\beta_r$. The physical row satisfies
$\|\dot\psi_{i,r}\|_{(X_r^2)^*}\le N(a_r)$ for
each of the two fixed normalizations by \sref{centralgraphv4:rows}
and \sref{weakgaugev4:bounds}, including differentiation of the Gaussian.
This gives
\begin{equation}\label{ct17:centralcoef}
 |\psi_{i,s}(\phi^0)|\le N\delta\sup_r\|\phi^0\|_{X_r^2},\qquad
 |\psi_{i,s}(F_s-F_{s_0})|\le N\delta\sup_r\|\dot F_r\|_{X_s^2}\le N\delta P,
\end{equation}
the norms of fixed functions in the space of another nearby profile being bounded by
Lemma~\ref{ct17:transfer}(a), second assertion.

\emph{(a) Frame columns.} Here $\rho=\phi_j^0+k_j^0(F_s-F_{s_0})$, where
$\phi_j^0=\phi_j^{(s_0)}$ is an eigenfunction of $\mathcal A_{s_0}$ with eigenvalue $\lambda_*$
and $\Pi_{s_0}\phi_j^0=0$. Therefore
\begin{align*}
 -g&=(\mathcal L_s-\mathcal L_{s_0})\phi_j^0-(\mathcal L_s+a_s)\Pi_s\phi_j^0
 +k_j^0\Bigl\{\bigl[2aF+2\mu F^0\bigr]_{s_0}^s-\lambda_*(F_s-F_{s_0})\\
 &\qquad-(\mathcal L_s-\mathcal L_{s_0})F_{s_0}-(\mathcal L_s+a_s)\Pi_s(F_s-F_{s_0})\Bigr\},
\end{align*}
where $|k_j^0|\le|c_j|$ and $|k_j^0\lambda_*|\le2.1a|c_j|$. By \eqref{ct17:Ldiff}, the table
and \eqref{uc8:pin2} ($\|\phi_j^0\|_{X^2}\le N\sqrt P|c_j|$),
\begin{equation}\label{ct17:gclasses}
\begin{gathered}
 g=G^{\rm prep}+C_sh^{\rm burn}+\sum_i\theta_i(\lambda_i+a_s)\phi_i(s),\\
 \|G^{\rm prep}\|_{\mathcal G_s}\le N\delta P^2|c_j|,\qquad
 \|h^{\rm burn}\|_{X_s}\le N\delta P|c_j|e^{ca_st},\qquad|\theta_i|\le N\delta P|c_j| .
\end{gathered}
\end{equation}
The pair coefficient is
$j=-(P_s\ell_s-P_{s_0}\ell_{s_0})W^0$, $W^0=\phi_j^0-k_j^0F_{s_0}=\chi_j+(\lambda_*k_j^0/P)F_{s_0}$,
so $|j|\le\delta\sup_r|(P\ell)^{\boldsymbol\cdot}_rW^0|\le N\delta P\sup_{|\eta|\le C}|W^0_v|
\le N\varpi_j\delta aP|c_j|$ by \cref{fimiv7:pindot} and \eqref{uc8:pin1}. Inserting
\eqref{ct17:gclasses} into \eqref{ct17:tail}, the $\mathcal Y_s$ quantity is at most
\[
 e^{-2ca_st}\bigl[(N/P)\,N\delta P^2|c_j|+N\cdot N\delta P|c_j|+N\delta a|c_j|\bigr]
 +N\varpi_j\delta aP|c_j|e^{-P_st},
\]
and the $X_s^2$ quantity at most
$N\delta P^2|c_j|e^{-2ca_st}+N\varpi_j\delta a\sqrt P|c_j|e^{-P_st}$. With $\delta\le Ne_0t$,
$te^{-2cat}\le e^{-cat}/(ca)$ and $tPe^{-Pt}\le e^{-Pt/2}$ this gives \eqref{uc8:initframe}.

\emph{(b) The filter vector.} $(-F_{s_0},1)=(-F_s,1)+(F_s-F_{s_0},0)$; the first is the
stable eigenvector of $B_s$ with eigenvalue $-P_s$, of $\mathcal Y_s$ norm $NP$ and field
$X$ norm $N\sqrt P$. The second is treated by \eqref{uc8:trickformula} with
$\lambda_*=a_s$, $\rho=F_s-F_{s_0}$: $g=(a_s-\mathcal A_s)(F_s-F_{s_0})$ is $-1$ times the
brace in the formula of {\rm(a)} with $\lambda_*=a_s$, hence of the form
\eqref{ct17:gclasses} with $(N\delta P^2,\,N\delta P e^{ca_st},\,N\delta P)$ in place of the three
bounds, and
$j=-P_s\ell_s(F_s-F_{s_0})=(P_s\ell_s-P_{s_0}\ell_{s_0})F_{s_0}+(P_{s_0}-P_s)$, so that
$|j|\le N\delta P^2$ by \cref{fimiv7:pindot} and $\sup_{\rm pin}|F_{s_0}|\le NP$. Consequently
The factor $e^{ca_st}$ in the burning term leaves $e^{-2ca_st}$
in \eqref{ct17:tail}.
\begin{equation}\label{ct17:rhoF}
\begin{aligned}
 \|e^{tB_s}P_s^-(F_s-F_{s_0},0)\|_{\mathcal Y_s}&\le N\delta Pe^{-2ca_st}+N\delta P^2e^{-P_st},\\
 \|[e^{tB_s}P_s^-(F_s-F_{s_0},0)]_W\|_{X_s^2}&\le N\delta P^2e^{-2ca_st}+N\delta P^{3/2}e^{-P_st},
\end{aligned}
\end{equation}
which with $\delta\le Ne_0t$ gives \eqref{uc8:initfilter}.

\emph{(c) The fast column.} For the fast column the formula of {\rm(a)} is not used: there
$|k^0\lambda_*|=\lambda_{\rm f}P|c_{\rm f}|/(\lambda_{\rm f}+P)$ is bounded only by $NP$, and
the term $k^0\lambda_*(F_s-F_{s_0})$ only by $N\delta P^3$ in the prepared norm, which is too
large by a factor $P/a$. Instead write $\phi=\phi_{\rm f}^{(s_0)}$, $k=k_{\rm f}^{(s_0)}=P_0\ell_0\phi/(\lambda_*+P_0)$,
$\lambda_*=\lambda_{\rm f}(s_0)\ge\frac12\Omega_1P_0^2$, and split
\[
 \Phi_{\rm f}^{(s_0)}=(\phi-kF_{s_0},k)=r_1+k\,r_2,\qquad r_1=(\phi-kF_s,k),\quad r_2=(F_s-F_{s_0},0).
\]
The vector $r_2$ is estimated by \eqref{ct17:rhoF}; since $|k|\le N/P$
(Lemma~\ref{uc8:fastcol}), $k\,r_2$ contributes at most
$N\delta(e^{-2cat}+Pe^{-Pt})$ to the $\mathcal Y_s$ norm and
$N\delta(Pe^{-2cat}+\sqrt Pe^{-Pt})$ to the $X_s^2$ norm of the field. For $r_1$ apply
Lemma~\ref{uc8:trick} with $\lambda_*=\lambda_{\rm f}(s_0)$: then $\rho=\phi$ exactly, and
\[
 (\lambda_*-\mathcal A_s)\phi=-(\mathcal A_s-\mathcal A_{s_0})\phi
 =-(\mathcal L_s-\mathcal L_{s_0})\phi+(\mathcal L_s+a_s)\Pi_s\phi ,
\]
in which no difference $F_s-F_{s_0}$ occurs. By \eqref{ct17:Ldiff}, the table,
\eqref{ct17:centralcoef} and $\|\phi\|_{X^2}=1$ this is of the form \eqref{ct17:gclasses}
with $(N\delta P^2,\,N\delta P e^{ca_st},\,N\delta)$ in place of the three bounds. Its contribution
is at most $e^{-2cat}[(N/P)N\delta P^2+N\cdot N\delta P+N\delta a/P]\le N\delta Pe^{-2cat}$
in $\mathcal Y_s$ and $N\delta P^2e^{-2cat}$ in $X_s^2$. The scalar of the pair part is
\[
 j_1=\lambda_*k-P_s\ell_s(\phi-kF_s)=(\lambda_*+P_s)k-P_s\ell_s\phi
 =\frac{\lambda_*(P_0\ell_0-P_s\ell_s)\phi+P_0P_s(\ell_0-\ell_s)\phi}{\lambda_*+P_0},
\]
so, by \cref{fimiv7:pindot}, $|P_s-P_0|\le N\delta P$ and $\sup_{\rm pin}|\phi|\le NP$,
$|j_1|\le\delta\,NP\cdot NP+(P^2/\lambda_*)\,\delta\,NP\le N\delta P^2$. The pair part
$j_1(\lambda_*+P_s)^{-1}e^{-P_st}(-F_s,1)$ has $\mathcal Y_s$ norm at most
$|j_1|\,NP\,\lambda_*^{-1}e^{-Pt}\le N\delta Pe^{-Pt}$ and field norm at most
$|j_1|\,N\sqrt P\,\lambda_*^{-1}e^{-Pt}\le N\delta\sqrt Pe^{-Pt}$. Adding the contributions of
$r_1$ and $k\,r_2$,
\[
 \|e^{tB_s}P_s^-\Phi_{\rm f}^{(s_0)}\|_{\mathcal Y_s}\le N\delta P\bigl(e^{-2ca_st}+e^{-P_st}\bigr),
 \qquad
 \|[e^{tB_s}P_s^-\Phi_{\rm f}^{(s_0)}]_W\|_{X_s^2}\le N\delta P^2e^{-2ca_st}+N\delta\sqrt Pe^{-P_st},
\]
and $\delta\le Ne_0t$ gives \eqref{uc8:initfast}.

\emph{(d) Negligible fields.} Let $\rho$ be negligible of order $H_0$ at $s_0$ and let $s$
be any later profile. Lemma~\ref{uc8:trick} with $r=(\rho,0)$, $\lambda_*=a_s$ gives a
prepared source $g=(a_s-\mathcal A_s)\rho$ and $j=-P_s\ell_s\rho$, both bounded by
$P_0^{-H_0}(P_s/P_0)^{H+4}$ by Definition~\ref{uc8:negligible}; hence the two norms are at
most $NP_0^{-H_0}(P_s/P_0)^{H+4}e^{-2ca_st}$, and $(P_s/P_0)^{H+4}\le e^{ca_0t}$ because
$\log(P_s/P_0)\le N(a_0)e_0t$.

\emph{(e) Separated parameters, $|a_s-a_0|>1$.} Then $t\ge P_0^{p}/N(a_0)$
(\sref{allpairv4:timegap}). The same identities are used, but the sources are measured
as ordinary sources. The initial-profile columns and their first two derivatives
are bounded by $N(a_0)A_0 P_0^{M}(1+x)^m$. In $\rho$ the terms involving $F_s$
and its derivatives have instead the corresponding bound with $N(a_s)P_s^{M}$.
Since $P_s\ge P_0$, a common bound for the fields $\rho$ of {\rm(a)--(c)} and
their first two derivatives is $N(a_s)A_0P_s^M(1+x)^m$. The coefficients of $\mathcal L_s$ are
bounded by $CP_s^2$ apart from the drift, and the central columns of the profile $s$ have
norm $N$; hence $\|g\|_{X_s^2}+|j|\le NA_0P_s^{M'}$ with a fixed $M'$, and $A_0=N|c_j|$ for
a frame column. The ordinary input has moment bounds $NP$ both into $\mathcal Y_s$
and into the filtered field in $X_s^2$ by \sref{ordinarykernelv4:theorem}
and the filtered-field estimate \eqref{ordinarykernelv4:fieldmoment}. The additional factor of $P_s$
in the latter bound is absorbed by time separation. By
\sref{allpairv4:absorption} the factor $e^{-2ca_st}$ absorbs these fixed powers and leaves
less than $A_0P_0^{-J'}e^{-ca_0t}$ for any fixed $J'$, which is smaller than the right-hand
sides of \eqref{uc8:initframe}--\eqref{uc8:initfilter} because $e_0\ge P_0^{-2}$. (Here no
class of the output profile is needed; in particular the burning density is not divided
by $\sqrt{E_s}$ on a strip that has moved.)
\end{proof}

\subsection{The causal restriction of the interior estimate}
Let $\mathsf K_s$ be the two-sided frozen kernel of \cref{fimiv7:kernel};
by \cref{fimiv7:identification}, $\mathsf K_s(\tau)=e^{\tau B_s}P_s^-$ for $\tau>0$ and
$\mathsf K_s(\tau)=-e^{\tau B_s}P_s^+$ for $\tau<0$.

For the derivative component at positive lag the output is the state observation
$(w,k)\mapsto P_s\ell_sw$. One applies this to all three terms of
\eqref{uc8:forwardrep}. If the stable and unstable time integrals are differentiated
separately, projecting a field impulse $(g,0)$ produces scalar endpoint terms
$\pi_k P_s^-(g,0)$ and $\pi_k P_s^+(g,0)$, where $\pi_k(w,k)=k$.
Their sum is $\pi_k(g,0)=0$. For an impulse with a scalar component their
sum retains that scalar exactly once, as in the pair term below.

\begin{proposition}[Row-by-row causal form of the source table]
\label{ct17:causal}
For every row of the source table \cref{fimiv7:tab-sources}, the bound stated there for
$\int\mathsf K_s(s-t)[\,\cdot\,]\,dt$ holds, with the same right-hand side, for the causal
integral $\int_{s_0}^se^{(s-t)B_s}P_s^-[\,\cdot\,]\,dt$. More precisely:
\begin{itemize}
\item[\rm(i)] Rows {\rm A1--A7, A9, B2, C1, C2, C4, C5}, and the difference part
 $\int\dot\phi_i\,d\log\beta$ of row {\rm B1}, are bounded in Part~\ref{evo:formulation} by
 $\int\|\mathsf K_s(s-t)\|_{\mathcal C\to\mathcal Y_s}\,\|{\rm input}_t\|_{\mathcal C}\,dt$
 for a source class $\mathcal C$ (prepared, burning, ordinary), using the operator-norm
 moments \sref{filteredkernelv4:theorem}, \sref{ambientkernelv4:theorem},
 \sref{artificialv4:fullkernel} through \sref{trajsourcev6:theorem},
 \sref{trajsourcev6:difference}. The integrand is nonnegative, so the integral over
 $\{t<s\}$ is not larger; \sref{trajsourcev6:theorem} states this explicitly.
\item[\rm(ii)] Row {\rm C3}, the current part $\phi_i(s)$ of row {\rm B1} (central
 impulses) and row {\rm D} (pair) have inputs in the stable spectral subspace of $B_s$:
 $(\phi_i(s),0)$ is a combination of the eigenvectors of $B_s$ with eigenvalues $-a_s$
 and $-P_s$, and $(-F_s,1)$ is the eigenvector with eigenvalue $-P_s$. Their two-sided
 kernels vanish for $\tau<0$ (\sref{artificialv4:impulse}, \sref{pairmeasurev4:kernel}),
 so the two forms coincide.
\item[\rm(iii)] Row {\rm A8}, $\gamma_tQ_tF_t$ with $|\gamma_t|\le\gamma_*$: for $\tau>0$,
 \begin{equation}\label{ct17:A8}
 e^{\tau B_s}P_s^-(Q_sF_s,0)=\frac{j_F}{2a_s+P_s}\,e^{-P_s\tau}(-F_s,1)
 -2\mu_s\int_0^\infty e^{-2a_s\sigma}e^{(\tau+\sigma)B_s}P_s^-(Q_sF^0_s,0)\,d\sigma,
 \end{equation}
 with $j_F=-P_s\ell_s(Q_sF_s)=-P_s(1-\sum_ic_id_i)$, $d_i=\psi_iF_s$,
 $|c_id_i|\le N(a)\mu$. Hence the causal integral of this row is at most
 $N\gamma_*$ in $\mathcal Y_s$ and $N\gamma_*(P^{-1/2}+\mu P^{3/2})$ in $X_s^2$, plus the
 cost $N\gamma_*(e_sP_s+\mu_s\sqrt{P_s})$ (respectively
 $N\gamma_*(e_sP_s^{3/2}+\mu_sP_s)$) of replacing $Q_tF_t$ by
 $Q_sF_s$ at nearby times as in \cref{fimiv7:Farow}. These are not larger than the entries of the table.
\end{itemize}
This is the form used in the interior part of the proof of Theorem~\ref{uc8:ambient}.
\end{proposition}
\begin{proof}
{\rm(i)} is a property of nonnegative integrals. {\rm(ii)}: $\mathcal A_s\phi_i=-a_s\phi_i$,
so the augmented flow of $(\phi_i,0)$ with filter rate $\varpi=P_s$ is
$U=\phi_ie^{-a\tau}$,
$k=\varpi c_i(e^{-a\tau}-e^{-\varpi\tau})/(\varpi-a)$,
$W=U-kF_s=\chi_ie^{-a\tau}+c_iF_s(\varpi e^{-\varpi\tau}-ae^{-a\tau})/(\varpi-a)$; we
re-derived these formulas of \sref{artificialv4:impulse} from $k'=\varpi(\ell U-k)$,
$k(0)=0$. The flow decays, so the vector is in the range of $P_s^-$; for the pair,
$B_s(-F_s,1)=-P_s(-F_s,1)$ was checked above.
{\rm(iii)} Apply \cref{uc8:trickformula} to $r=(Q_sF_s,0)$ with $\lambda_*=2a_s$:
$\rho=Q_sF_s$ and, since $Q_s$ commutes with $\mathcal L_s$ and annihilates the central
range, $\mathcal A_sQ_sF_s=Q_s\mathcal L_sF_s=2a_sQ_sF_s+2\mu_sQ_sF^0_s$, i.e.\
$(2a_s-\mathcal A_s)\rho=-2\mu_sQ_sF^0_s$; and $j=-P_s\ell_s(Q_sF_s)$ with
$\ell_sQ_sF_s=1-\sum_ic_id_i$. This is \eqref{ct17:A8}. By
\sref{filteredprepv6:rawreserve} (proof), $d_i=2\mu\psi_i(F^0)/(\lambda_i-2a)$ and
$|d_i|\le N\mu P$, and $|c_i|\le N/P$ (\sref{centralpinv4:theorem}), so $|j_F|\le2P_s$.
Integrating the first term of \eqref{ct17:A8} against $\gamma_t$ over $t<s$ gives at most
$\gamma_*\,(2P_s/(2a_s+P_s))\,P_s^{-1}\|(-F_s,1)\|$, and
$\|(-F_s,1)\|_{\mathcal Y_s}\le NP$, $\|F_s\|_{X_s^2}\le N\sqrt P$
(\sref{filteredprepv6:Favalues}, \cref{uc8:Fanorm}). The second term is the response to
the prepared source $2\mu_sQ_sF^0_s$, of norm $N\mu P^{3/2}$ (\cref{fimiv7:P32}; the
projection changes the norm by a polynomial factor), integrated against
$e^{-2a\sigma}d\sigma$; the prepared gains $N/P$ and $N$ give
$N\gamma_*\mu\sqrt P/a$ and $N\gamma_*\mu P^{3/2}/a$.
\end{proof}

\subsection{The forward theorem}
The initial augmented datum is assumed to be of the form
\begin{equation}\label{uc8:I0}
 \text{(I0)}\qquad
 (W,k)(s_0)=\sum_{j\in\{1,2,{\rm f}\}}\alpha_j\Phi_j^{(s_0)}+\kappa_0\,(-F_{s_0},1)+(\rho_0,0),
\end{equation}
with $\rho_0$ negligible of order $H_0\ge8$ at $s_0$, and
a fixed polynomial $N(a)$ in the initial estimate
$|\kappa_0|\le N(a)\bigl[aP^{-1}\sum_{j=1,2}|\alpha_jc_j|+|\alpha_{\rm f}|+P^{-H_0}\bigr]$. Section~\ref{uc8:selection}
exhibits such data. Then $\mathfrak a_j(s_0)=c_j\alpha_j+O(P^{-H_0})$ and
$\mathfrak z_{\rm f}(s_0)=\alpha_{\rm f}+O(P^{-H_0})$.

\begin{theorem}[Forward closure of {\rm(T2)}, {\rm(T4)}, {\rm(T6)}]
\label{uc8:ambient}
Assume {\rm(H1)--(H3)} of Part~\ref{evo:formulation}, the tube \eqref{uc8:tube}, \eqref{uc8:T9} on $[s_0,s_1]$,
the hypotheses of \cref{fimiv7:interior}, and {\rm(I0)}. Use fixed positive polynomial bounds
and reciprocal polynomial radii as in Section~\ref{rc9:mainsec}, allowing
constants. Fix the polynomial in {\rm(I0)} independently of the fast radius.
There are polynomials
$N_{\rm f}(a)$, $N_X(a)$, independent of all tube constants and of $M_0$, and
$\vartheta_{\rm o}(\beta)\to0$, such that for every $s\in[s_0,s_1]$
\begin{align}
 \|W(s)\|_{Y_0}+|k(s)|+|k'(s)|&\le\bigl[N_{\rm f}(a)\varepsilon_{\rm f}+\vartheta_{\rm o}\mathfrak C\bigr]\Delta_s,
 \label{uc8:closeY}\\
 \|W(s)\|_{X^2}+\|R(s)\|_{X^2}&\le\bigl[N_X(a)\mathfrak C_0+\vartheta_{\rm o}\mathfrak C\bigr]\mathcal S_s,
 \quad\mathfrak C_0:=1+(1+C_Z+K)(C_D+1)+K+K_1 .\label{uc8:closeX}
\end{align}
For the polynomial tube constants of the shooting argument there is also
a fixed $\eta>0$ and a polynomial $N_{\rm tube}(a)$, independent of the
time interval, such that
\begin{equation}\label{check:strictfield}
 \|W(s)\|_{X_s^2}+\|R(s)\|_{X_s^2}
 \le N_{\rm tube}(a_s)P_s^{-\eta}\mathcal S_s .
\end{equation}
In particular, with $C_Z=K=K_1=1$, $N_{\rm f}\varepsilon_{\rm f}\le\frac14$,
$X_*=2N_X\mathfrak C_0+1$ and $\beta_0$ large, {\rm(T2)}, {\rm(T4)}, {\rm(T6)} hold on
$[s_0,s_1]$ with their constants replaced by $\frac12C_Z$, $\frac12K$, $\frac12K_1$,
$\frac34X_*$.
\end{theorem}
\begin{proof}
Multiply \eqref{uc8:forwardrep} by $J(s)$.

\emph{Unstable part.} By \eqref{uc8:Pplus} and {\rm(T8)}, its $\mathcal Y$ norm is at most
$\sum_{j=1,2}N\varpi_ja\varepsilon_j\Delta_\flat+NP\varepsilon_{\rm f}\Delta/P
\le[o(1)+N\varepsilon_{\rm f}]\Delta$, since $N\varpi_jaP^{-\omega_0}\to0$. Its field
component has $X^2$ norm at most
$\sum_jN\sqrt P|\mathfrak a_j|+N|\mathfrak z_{\rm f}|\le N\sqrt P\Delta_\flat+N\Delta/P=o(\mathcal S)$,
using \eqref{uc8:pin2}, Lemma~\ref{uc8:Fanorm} and $|k_j|\le|c_j|$.

For the derivative component, $k'=J\bar k'+\epsilon k$. At the output time
the pair's atom contributes $J(s)E_{ss}=-\epsilon_s k(s)$ by
\cref{fimiv7:Ebound}, so this additional term cancels.

\emph{Interior part.} By Proposition~\ref{ct17:causal} the bounds of the source table hold
row by row for the causal integral, in which the kernel is $e^{B_s(s-t)}P_s^-$. Hence
the $\mathcal Y$ norm of the third term of \eqref{uc8:forwardrep} is at most
$\vartheta\mathfrak C\Delta$. For row A8 with input $(\theta QF_a,0)$, \eqref{ct17:A8}
gives the bounds $N\|\theta\|_\infty$ in $\mathcal Y$ and
$N\|\theta\|_\infty(P^{-1/2}+\mu P^{3/2})$ in $X^2$.
Here the supremum on the nearby interval is at most
$NK_b\Delta(N\mathfrak C\Delta+\epsilon)$, by the same scale comparison
as in Part~\ref{evo:formulation}. For nearby times the additional
costs per unit scalar amplitude are $N(eP+\mu\sqrt P)$ observed and
$N(eP^{3/2}+\mu P)$ in the filtered field by \cref{fimiv7:Farow}.
Here $\mu/e\to0$ and $e\sqrt P\to0$. Since $|\theta|\le N\mathfrak C\Delta^2$
for sufficiently large profiles, the latter cost is $o(1)\mathfrak C\mathcal S$. 
For the Gaussian field estimate let $\mathcal S=\Delta+P\Delta^2$ and
fix the polynomial radius and envelope functions. Below $\lesssim_{\rm pol}$ permits
a fixed polynomial in $a_s$ depending on these functions and the cuts.
For nearby profiles the transferred kernels have the same powers of $P_s$.
Indeed the raw prepared kernel has weighted moments $N_j/(a_s^j\sqrt{P_s})$
and the scalar filter has $N_j/(a_s^jP_s)$, including the central terms
of the artificial operator, by \sref{ambientkernelv4:rawprep} and
\sref{ambientkernelv4:k}. Since $W=R-kF_s$ and
$\|F_s\|_{X_s^2}\le N\sqrt{P_s}$ by \cref{uc8:Fanorm}, the filtered
field kernel also has moments $N_j/(a_s^j\sqrt{P_s})$ for every prepared
source. The causal restriction retains the bound on the integral of the
operator norm. A burning source has field gain $N_j/a_s^j$. These estimates
apply after the transfer of each actual input into the output profile, with
the projection correction for burning inputs treated as prepared in
Section~\ref{fimiv7:table}. The separated profiles cost an arbitrarily large
inverse power of $P_s$ by \sref{allpairv4:absorption}.

Write $P=P_s$ in the following comparisons. Up to polynomial factors
$\Delta\asymp_{\rm pol}P^{1-p}$, $e\asymp_{\rm pol}P^{-p}$,
$\mu\asymp_{\rm pol}P^{-L}$ and $\mathcal S\asymp P\Delta^2$.
The following bounds are for each causal field contribution divided by $\mathcal S$.
\[
\begin{array}{c|l}
\text{source rows}&\text{upper bound up to a polynomial in }a_s\\ \hline
 \mathrm{A1}& P^{-1/2}\\
 \mathrm{A2}&P^{-1}\\
 \mathrm{A3,A4,A6}& P^{p-2}\\
 \mathrm{A7,C2,C4,C5}&P^{-1/2}\\
 \mathrm{A8}&P^{-3/2}+(e+\mu)\sqrt P+\mu\\
 \mathrm{B1,B2,C3}& P^{-1/2}\\
 \mathrm{C1}&P^{-1}+\mu\\
 \mathrm{D}&P^{-1/2}\\
 \mathrm{A9}&P^{-H'}/\mathcal S
\end{array}
\]
For A1, $|c|\lesssim_{\rm pol}\Delta$ and $\|DV\|_{\mathcal G}\lesssim_{\rm pol}
P\Delta$. Its prepared gain therefore gives $\sqrt P\Delta^2$.
For A2, $B^{-1}=O(\Delta^2)$ since $p<2$. Rows A3, A4 and A6 cost
at most $(e+\mu)P$ after the prepared gain, as $\Delta=o(1)$.
Row A5 has zero bulk source. For A7, C2, C4 and C5 the quotient is bounded by
$e\sqrt P/\Delta$ up to polynomial factors, using the first moment for
C2 and C5. For A8 multiply the causal bound and its nearby transfer
bound above by $|b(2h_s-\epsilon)|\lesssim_{\rm pol}\Delta^2$.
For B1 and C3 the coarse estimate $\|R_t\|_{X_t^2}\lesssim_{\rm pol}P_t\Delta_t$
suffices. At intermediate profiles the Gaussian transfer of \cref{ct17:transfer}(a)
adds at most $N(a_s)P_s^{-H}P_s\Delta_s$ from the physical envelope.
The first moment in C3 absorbs its factor $a_s$.
Rows B1, B2 and C3 then cost at most $N(a_s)eP^{3/2}\Delta$,
even using the weaker gain $N$ for B2. For C1 use \sref{trajsourcev6:differenceX},
whose field cost is $N(a_s)\Delta(P^{1-p}+\mu P^{2-p})$.
For D, $W_{\rm pair}=-F_sk_{\rm pair}$ and the explicit filter in
\cref{fimiv7:pair} gives a field cost bounded by
$N P^{-1/2}(eP^{-1}C_Z+\epsilon K)\Delta$, since $\theta=0$.
The zeroth moment applies to $-\epsilon_t\bar k_t$. The pin difference
supplies one factor of $|s-t|$.

\emph{Initial part.}
Set $t=s-s_0$. Lemma~\ref{uc8:initial} and {\rm(I0)} imply that at the
initial scale the observed contributions divided by $\Delta_0$ are bounded
by polynomial multiples of
\[
 e_0P_0^{1-\omega_0},\quad e_0\varepsilon_{{\rm f},0},\quad
 (a_0P_0^{-\omega_0}+\varepsilon_{{\rm f},0})
       (e^{-P_st}+e_0e^{-ca_0t}),\quad P_0^{-H_0+1}/\Delta_0 .
\]
The first, second and last terms carry $e^{-ca_0t}$. The filter vector can
carry an additional $P_0$ on the negligible part of $\kappa_0$ in {\rm(I0)};
the displayed last bound includes that loss.
For the field, the frame and fast leakage have respective sizes
$N e_0P_0^2\Delta_{\flat,0}$ and $N e_0P_0\varepsilon_{{\rm f},0}\Delta_0$
before the exponential. Dividing by $\mathcal S_0$ gives
$\lesssim_{\rm pol} P_0^{-\omega_0}+P_0^{-1}$.
The coefficient of the filter vector is bounded by
$N[(a_0\Delta_{\flat,0}+\varepsilon_{{\rm f},0}\Delta_0)/P_0+P_0^{-H_0}]$.
Its transient field has size $N\sqrt{P_0}|\kappa_0|$, and its
remaining field has size $Ne_0P_0^2|\kappa_0|e^{-ca_0t}$.
These terms have the same or smaller normalized bounds, with
$H_0\ge8$ absorbing the negligible data.

The time comparisons used here can be made with a reserve of exponential
decay. Along the chart $e(r)\le C e_0$ for $r\ge s_0$ by
\eqref{fimiv7:speedbounds}, $a\asymp\log\beta$ and eventual decrease
of $(\log\beta)\beta^{-p}$. Also $\epsilon\le Ce$.
The logarithms of $P,\Delta,\mathcal S$ and of each polynomial radius
or reciprocal radius vary at rate at most $C_{\rm data}e$, using
\sref{assemblev3:parameter-scalars}. Increasing $\beta_0$ after the
polynomials are fixed makes $C_{\rm data}e_0$ smaller than any fixed
fraction of $ca_0$. Thus $J(s)\Delta_0/\Delta_s$ or
$J(s)\mathcal S_0/\mathcal S_s$, together with any fixed power of
$P_s/P_0$, is absorbed into the reserved decay. In particular the
fast transient satisfies
$J(s)e^{-P_st}\varepsilon_{{\rm f},0}\Delta_0\le
\varepsilon_{{\rm f},s}\Delta_s$ for all sufficiently large initial
profiles. For the shooting data the exact formula of
Section~\ref{uc8:selection} is
$\kappa_0=\sum_j\alpha_j(c_j-k_j)+\ell Q u_0$.
Here $c_j-k_j=c_j\lambda_j/(\lambda_j+P)$ and the residual is negligible.
Thus the polynomial multiplying the leading fast radius depends only
on the frozen columns and cuts. For general data satisfying {\rm(I0)}
it also depends on the fixed polynomial specified in {\rm(I0)}.
In either case it is determined before choosing $\varepsilon_{\rm f}$.

Finally $\|kF_s\|_{X_s^2}/\mathcal S_s
\lesssim_{\rm pol}(\sqrt{P_s}\Delta_s)^{-1}
\lesssim_{\rm pol}P_s^{p-3/2}$. Adding this, the interior bounds and
the two endpoint bounds proves \eqref{check:strictfield}, for example
with $\eta=\tfrac12\min(\omega_0,3/2-p,L-p)>0$.
In the observed norm every source ratio in Table~\ref{fimiv7:tab-sources}
has a strictly negative power after the fixed polynomial factors, except
for the fast contributions already bounded by $N_{\rm f}\varepsilon_{\rm f}$.
For each of the finitely many strictly decaying observed terms, write
its bound as $N_{\rm tube}(a)P^{-\xi}$, $\xi>0$. After increasing the
common threshold it is bounded by $P^{-\xi/2}$, since $a=O(\log P)$.
Taking the minimum of these finitely many positive exponents gives a
single $\vartheta_{\rm o}\to0$ in \eqref{uc8:closeY}. Equation~\eqref{check:strictfield}
implies \eqref{uc8:closeX} beyond the common threshold, with $N_X=1$
if desired. The threshold may depend on all previously fixed radii.
\end{proof}

\section{The four-parameter family of data}
\label{uc8:selection}

We define the four-parameter family of initial data and state the three
properties {\rm(R)}, {\rm(S)} and {\rm(I)} used in the proof of \cref{rc9:main}.
We prove these properties in Part~\ref{evo:selection}.

\subsection{Definition of the family}
Fix $K_0\in[K_-,K_+]$ and a large $\beta_0$; all profile objects below are those of the
parameter $\beta_0$, and $s_0=0$. Normalize the frame columns by $c_j=\ell\phi_j=1$
(possible by Theorem~\ref{uc8:pinned}), the fast column by $\|\phi_{\rm f}\|_{X^2}=1$, and the
amplitude column as in Section~\ref{uc8:central}. Let $\varkappa_1(x)$ be a smooth cutoff,
equal to $1$ for $x\le X_c$ and to $0$ for $x\ge X_c+1$, and $\varkappa_2(\eta)$ a smooth
cutoff, equal to $1$ for $\eta\le2Z_{\rm f}$ and to $0$ for $\eta\ge2Z_{\rm f}+1$, where
$Z_{\rm f}=K_{\rm f}\log P$, and $X_c$, $K_{\rm f}$ are fixed by the cuts {\rm(K1)}, {\rm(K2)}
of \cref{rc9:data} ($X_c^2\ge2H_0+2H+14$; $K_{\rm f}$ at least the cut of
Lemma~\ref{uc8:fastcol} and so large that the hot fuel bounds of the four columns hold with
the orders required there). Put
$\mathsf T(y_u,y_v)=(\varkappa_1\varkappa_2y_u,\varkappa_1y_v)$. For
$\alpha=(\alpha_1,\alpha_2,\alpha_{\rm f},\alpha_{\rm amp})$ in the box \eqref{rc9:ranges} with $1+2\sum_i\alpha_i c_i>0$ define
\begin{equation}\label{uc8:family}
\begin{gathered}
 b_0(\alpha)=\sum_{i}\alpha_ic_i,\qquad h_0(\alpha)=\tfrac12\log(1+2b_0(\alpha)),\qquad
 z(\alpha)=\mathsf T\sum_i\alpha_i\chi_i,\\
 Z_0(\alpha)=Z_{\rm base}+z(\alpha),\qquad i\in\{1,2,{\rm f},{\rm amp}\},\quad
 \chi_i=\phi_i-c_iF_a ,
\end{gathered}
\end{equation}
where $Z_{\rm base}$ is the raw field of the base datum \sref{hottempv5:basedata} (it vanishes
for $|X|\le R$). The physical datum $D(\alpha)$ is the even function whose raw field in the
chart at $(\beta_0,K_0,h_0(\alpha))$ is $Z_0(\alpha)$, cut off at $|X|\le2R$ exactly as the
base datum. It is smooth, bounded and compactly supported. The filter variable is
initialized by $k(s_0)=\ell R(s_0)$.

\begin{lemma}[The family in augmented coordinates]
\label{uc8:familylemma}
Assume the cuts {\rm(K1)--(K4)} and let $\alpha$ be in the range \cref{rc9:ranges}:
$|\alpha_j|\le2\Delta_\flat$ ($j=1,2$), $|\alpha_{\rm f}|\le2\varepsilon_{\rm f}\Delta/P$,
$|\alpha_{\rm amp}|\le2\epsilon_{\rm amp}P\Delta$. Then $|b_0(\alpha)|\le N(a)\Delta$, $\ell V_0=0$, so the gauge
{\rm(H3)} holds at $s_0$ with $b=b_0(\alpha)$;
\[
 U_0=\sum_i\alpha_i\phi_i+u_0,\qquad u_0=V_{\rm base}-(I-\mathsf T)\sum_i\alpha_i\chi_i,
\]
where $u_0$ and $Qu_0$ are negligible of order $H_0$ at $s_0$; the augmented datum has the
form {\rm(I0)} with $\rho_0=Qu_0$; and
\begin{equation}\label{uc8:initcoords}
 \mathfrak a_j(s_0)=\alpha_j+\varsigma_j,\quad
 \mathfrak z_{\rm f}(s_0)=\alpha_{\rm f}+\varsigma_{\rm f},\quad
 q_{\rm amp}(s_0)=\alpha_{\rm amp}+\varsigma_{\rm amp},\quad
 q_s(s_0)=\varsigma_s,
\end{equation}
where each $\varsigma$ is a smooth function of $\alpha$ with
$|\varsigma|+|\partial_\alpha\varsigma|\le P^{-H_0}$.
\end{lemma}
\begin{proof}
The pin is supported in $|\eta|\le1$, where $\mathsf T=I$ and $V_{\rm base}=0$; hence
$\ell V_0=\sum\alpha_i\ell\chi_i=0$. Then $U_0=V_0+b_0F_a
=V_{\rm base}+\sum\alpha_i(\mathsf T\chi_i+c_iF_a)$, which is the stated formula. The
negligibility of $u_0$ and of $Qu_0$, with the powers of $1+x$ and the orders of smallness
tracked, is \cref{rc9:negl} of Part~\ref{evo:selection} (the field $V_{\rm base}$ depends on $\alpha$
through the phase $h_0(\alpha)$, which is why the remainders $\varsigma$ are not exactly
affine); $Qu_0=u_0-\sum_{i'}\psi_{i'}(u_0)\phi_{i'}$ and
$|\psi_{i'}(u_0)|\le N\|u_0\|_{X^2}$. The form {\rm(I0)} is the computation
for $J=\{1,2,{\rm f}\}$,
\[
 (W,k)(s_0)-\sum_{j\in J}\alpha_j\Phi_j=\kappa_0(-F_a,1)+(Qu_0,0),\qquad
 \kappa_0=\sum_{j\in J}\alpha_j(c_j-k_j)+\ell Qu_0 ,
\]
where $c_j-k_j=c_j\lambda_j/(\lambda_j+P)$. Here $Q$ removes the amplitude column.
Finally $\psi_i(U_0)=\alpha_i+\psi_i(u_0)$ for each selected row, and
$\psi_s(U_0)=\psi_s(u_0)$. We verify the derivative estimate at the initial profile.
Differentiating the expression for $u_0$ gives
\[
 \partial_{\alpha_j}u_0
 =\frac{c_j}{1+2b_0}\,\partial_hV_{\rm base}-(I-\mathsf T)\chi_j .
\]
Here $\partial_h\lambda_0=\lambda_0$ and $\partial_h y_h=-2$ at fixed $x$.
Every term of $\partial_hV_{\rm base}$ is supported on
$R/\lambda_0\le x\le2R/\lambda_0$, where its Gaussian norm is smaller than
every fixed power of $P^{-1}$ by the annular estimate in Lemma~\ref{rc9:negl}.
For $(I-\mathsf T)\chi_j$ the fuel component is bounded by
$\theta_j P^{-H_0-H-12}(1+x)^3$ on its support by {\rm(K2)}.
The temperature component is supported on $x\ge X_c$ and there is bounded by
$\theta_j(1+x)^3$ after enlargement of the fixed polynomial.
Integrating the Gaussian tail gives a factor at most $N(a)P^{-X_c^2/2}$
in its $X$ norm. By {\rm(K1)}, $X_c^2/2\ge H_0+H+7$.
Together with $\theta_j\le N(a)P$, $|c_j|\le N(a)$ and the row norm bounds,
this proves the claimed estimate uniformly on \eqref{rc9:ranges}.
\end{proof}

At the initial profile let $D_r$ be the diagonal matrix of the four radii in
\eqref{uc8:theta}, and write $\alpha=D_rt$. Take $\varepsilon_1=\varepsilon_2=1$ as in
Section~\ref{rc9:mainsec}, so $|t|_\infty\le2$ gives \eqref{rc9:ranges}.
On this doubled cube the normalized
initial coordinates have the form $t+E(t)$, where
$E(t)=D_r^{-1}\varsigma(D_rt)$ uses the four selected errors.
Writing $r_{\min}$ and $r_{\max}$ for the extreme diagonal entries, the scales
$P\asymp a\beta$ and $\Delta=M_0(a)\beta^{1-p}$ give
$r_{\min}^{-1}\le N(a)P^p$ and $r_{\max}/r_{\min}\le N(a)P^2$.
Thus $\|E\|_\infty\le N(a)P^{p-H_0}$ and
$\|DE\|_{\infty\to\infty}\le4N(a)P^{2-H_0}$. For large $\beta_0$ both bounds
are less than $1/2$. For each $\theta\in\mathcal Q=[-1,1]^4$, the map
$t\mapsto\theta-E(t)$ carries the closed doubled cube into itself and has a
unique fixed point there. The fixed point is Lipschitz continuous in $\theta$
with constant at most $2$. This gives the required $\alpha(\theta)$ with
\begin{equation}\label{uc8:theta}
 \Bigl(\frac{\mathfrak a_1}{\varepsilon_1\Delta_\flat},\frac{\mathfrak a_2}{\varepsilon_2\Delta_\flat},
 \frac{P\mathfrak z_{\rm f}}{\varepsilon_{\rm f}\Delta},\frac{q_{\rm amp}}{\epsilon_{\rm amp}P\Delta}\Bigr)(s_0)=\theta .
\end{equation}
We write $Y(s)\in\mathbb R^4$ for the vector on the left of \eqref{uc8:theta} at time $s$.

To keep the solution in the tube for all $s\ge s_0$, we use three properties of the family of initial data.
The regional estimates close on the tube by \cref{rc9:tubeimplies,rc9:closure} {\rm(R)}.
Local existence, continuous dependence and continuation in the chart are proved in
\cref{rc9:chart,rc9:cont} {\rm(S)}. The data are nonnegative and satisfy the initial bounds
by \cref{rc9:admissible,rc9:initialstate} {\rm(I)}.
Together with the identity $Y(s_0)=\theta$, these properties allow us to choose $\theta$ by the first exit argument in the proof of \cref{rc9:main}.

\evolutiongroup{Selection of initial data and temperature asymptotics}\label{evo:selection}
\section{Admissibility and selection}
\label{rc9:scope}

The remaining steps are to verify the properties of the data in Section~\ref{uc8:selection}
and to select a trajectory. Proposition~\ref{rc9:Qfree} removes the growth
assumptions on the eigenvectors and the resolvent solutions in
Part~\ref{evo:bounds}. Lemma~\ref{rc9:reg} gives the differentiability of the unstable eigentriples.

We use the notation of Parts~\ref{evo:formulation} and~\ref{evo:bounds}. The analysis cut is
$Z=K\log P$ with $x_c=x(-Z)$ and $x_Z=x(Z)$. The large-$\beta$ threshold is chosen
after the polynomials and cuts. The normalized fuel is $U_0=Lf/\beta$ and the cold depth is
$d=w_f-w_0$. Since $1<p<L<3/2$, the exponent $\rho=p/(p-1)$ exceeds three.

\section{Two facts about the reference fuel}
\label{rc9:profile}

Both facts concern the reference profile only. Recall $U_0=Lf/\beta$,
$\nu f''-axf'+(\mu-E)f=0$, $f>0$, $U_0(0)=1$, $U_0'(0)=0$
(\sref{directv4:fuel-hypothesis}), $q_\beta=E/(\nu P^2)$, $\eta=c_0+P(x-1)$, and the
profile hypotheses {\rm(H1)--(H4)} of \cref{uc8:profile}.

\subsection{The logarithmic derivative on the hot side of the strip}
Put $g(\eta)=-\partial_\eta\log f_\beta(\eta)=-f'(x)/(Pf(x))$ and $b_0(\eta)=ax/(\nu P)\ge0$.

\begin{lemma}[Riccati bounds for the reference fuel]
\label{rc9:riccati}
$g$ solves
\begin{equation}\label{rc9:ricc}
 g_\eta=g^2+b_0g-q_\beta+\frac{\mu}{\nu P^2}.
\end{equation}
Moreover:
\begin{enumerate}
\item[(a)] $g\le\bar g:=(\sup_{x\ge0}q_\beta)^{1/2}$ on the whole half-line $x\ge0$, and
 $\bar g\le1/\sqrt2+N(a)/P$ (with $\bar g=1/\sqrt2$ if $P$ is the scale defined by the
 maximum of $E$).
\item[(b)] Put $g_*=\frac12\sqrt{c_h}$ and $\varrho=g_*/(4+4g_*)$. For large $\beta$,
 $g\ge g_*$ on $\eta_h\le\eta\le\varrho P$.
\item[(c)] Let $\eta_0\ge\eta_h$ be fixed with $q(\eta)\ge0.46$ for $\eta\ge\eta_0$. For every
 fixed $K_1$ and large $\beta$, $0.6\le g\le\bar g$ on $\eta_0\le\eta\le K_1\log P$, and
 $f_\beta(\eta_0)\ge\frac12\vartheta(\eta_0)>0$.
\end{enumerate}
\end{lemma}
\begin{proof}
In the variable $\eta$ the fuel equation is
$f_{\eta\eta}/f=b_0f_\eta/f+q_\beta-\mu/(\nu P^2)$, and $g_\eta=-f_{\eta\eta}/f+g^2$; this
is \eqref{rc9:ricc}.

(a) If $g(\eta_1)>\bar g$, then at every point where $g\ge g(\eta_1)$ we have
$g_\eta\ge g^2-\bar g^2>0$, because $b_0g\ge0$, $q_\beta\le\bar g^2$, $\mu\ge0$. Hence $g$ is
increasing for $\eta\ge\eta_1$ and $g_\eta\ge g^2-\bar g^2$ there; since
$\int^\infty dg/(g^2-\bar g^2)<\infty$, $g$ becomes infinite at a finite $\eta$, i.e. $f$
has a zero. This contradicts $f>0$. The bound for $\bar g$: $E\le\frac12\nu P_{\max}^2$ by
the definition of the maximum scale $P_{\max}$, and $|P_{\max}/P-1|\le N(a)/P$
(\sref{assemblev3:scales}). In particular $\bar g\le0.708$ for large $\beta$.

(b) On $\eta_h\le\eta\le\eta(2)=c_0+P$ we have $q_\beta\ge q_\beta(1-f_\beta)\ge c_h$ by
{\rm(H3)}, and $b_0+\mu/(\nu P^2)\le c_h/8$ for large $\beta$. Suppose
$g(\eta_*)<g_*$ with $\eta_h\le\eta_*\le\varrho P$. If $g(\eta_*)\le-g_*$,
put $\eta_{**}=\eta_*$. Otherwise, while $|g|\le g_*$ we have
$g_\eta\le g_*^2+\frac18c_h-c_h\le-\frac12c_h$, so $g$ reaches $-g_*$ at some
$\eta_{**}\le\eta_*+2/\sqrt{c_h}$. In either case it cannot return above $-g_*$, since at $g=-g_*$
$b_0g\le0$ and $g_\eta\le g_*^2-c_h+\frac18c_h<0$. Thus $\partial_\eta\log f\ge g_*$ on
$[\eta_{**},\eta(2)]$. By (a), $\partial_\eta\log f\ge-1$ everywhere, so
\[
 f(\eta(2))\ge f(\eta_h)\exp\{-(\eta_{**}-\eta_h)+g_*(\eta(2)-\eta_{**})\}
 \ge f(\eta_h)\exp\{g_*P-(1+g_*)(\varrho P+C)\}\ge f(\eta_h)e^{g_*P/2}.
\]
By {\rm(H2)}, $f(\eta_h)\ge\frac12\vartheta(\eta_h)>0$, whereas {\rm(H3)} gives
$f(\eta(2))\le C_fe^{-c_f(P+c_0-\eta_h)}$. This is a contradiction for large $\beta$.

(c) By {\rm(H2)}, $q_\beta\ge0.455$ on $[\eta_0,K_1\log P+40]$ for large $\beta$, and
$\sqrt{0.455}>0.674$. Suppose $g(\eta')<0.6$ for some $\eta'\in[\eta_0,K_1\log P]$. While
$g_*\le g\le0.6$ and $\eta\le K_1\log P+40$,
$g_\eta\le(g-0.674)(g+0.674)+b_0+\mu/(\nu P^2)\le-0.074\cdot0.674+0.01<-0.03$; so $g$ falls
below $g_*$ before $\eta'+20$ (it cannot return above $0.6$, since $g_\eta<0$ at
$g=0.6$), contradicting (b). The upper bound is (a), and the last statement is {\rm(H2)}.
\end{proof}

\subsection{The cold edge layer}
Let $x_c=x(-Z)$ be a cold cut, $Z=K\log P$ with $K$ large, so that $E\le\frac12\mu$ on
$[0,x_c]$ by {\rm(H4)}. Recall the cold depth $d(x)=w_f-w_0(x)$ and its model
$d_a(x)=\int_x^1V_a$, $V_a(t)=2a\int_0^te^{a(t^2-r^2)/2}dr$, with $|d-d_a|\le C$ on $[0,1]$
(\sref{coldtrajv5:depth}, proof; \sref{mixedreactv4:thermal}).

\begin{lemma}[Edge layer of the reference profile]
\label{rc9:layer}
There are polynomials $N_2(a),N_e(a)\ge2$ such that, with
$\ell_e=4(aL)^{-1}\log N_2(a)$ and $x_e=x_c-\ell_e$, for large $\beta$:
\begin{enumerate}
\item[(a)] $U_0$ is decreasing on $[0,x_c]$, $\frac12\le U_0\le1$ on $[0,x_e]$, and
 $m_\nu|U_0'|\le N(a)\mu$ on $[0,x_c]$;
\item[(b)] $|U_0'(x)|\ge1/N_e(a)$ on $[x_e,x_c]$, hence
 $f(x)\ge f(x_c)+(x_c-x)P/N(a)$ there; $f(x_c)\ge1$, and $f\ge P/N(a)$ on $[0,x_e]$;
\item[(c)] $d(x)\ge(x_c-x)P/N(a)-C$ on $[x_e,x_c]$, $d\ge P/N(a)$ on $[0,x_e]$, and
 $d\le N(a)P$ on $[0,x_c]$.
\end{enumerate}
\end{lemma}
\begin{proof}
(a), (b). Integrating the equation,
$\nu m_\nu U_0'(x)=-\int_0^x(\mu-E)m_\nu U_0\,dt$. Since $\mu-E\ge\frac12\mu>0$ and $U_0>0$,
$U_0'<0$, so $0<U_0\le1$ and
$m_\nu|U_0'|\le\nu^{-1}\mu\int_0^\infty m_\nu\le C\mu a^{-1/2}$. For $x\ge\frac12$,
$\int_0^xm_\nu^{-1}\le C/(am_\nu(x))$, hence $1-U_0(x)\le C\mu a^{-3/2}/m_\nu(x)$. By
{\rm(H1)}, $\mu/m_\nu(1)$ lies between $N^{-1}$ and $N$ for a polynomial $N$, and
$m_\nu(x_c)\le2m_\nu(1)$. Therefore $U_0\ge\frac12$ wherever
$m_\nu(x)\ge N_2m_\nu(x_c)$ with $N_2=4CN$, in particular for
$x\le x_e:=x_c-\ell_e$, $\ell_e=4\log N_2/(aL)$ (as
$m_\nu(x)/m_\nu(x_c)\ge e^{aL(x_c-x)x_c/2}$ and $x_c\ge\frac12$); this gives (a). On $[0,a^{-1/2}]$,
$U_0\ge\frac12$ and $m_\nu\ge e^{-L/2}$, so for $x\ge a^{-1/2}$,
$\nu m_\nu|U_0'|(x)\ge\frac12\mu\int_0^{a^{-1/2}}m_\nu U_0\ge c\mu a^{-1/2}$. On
$[x_e,x_c]$, $m_\nu(x)\le m_\nu(x_e)\le e^{aL\ell_e}m_\nu(x_c)\le2N_2^4m_\nu(1)$, hence
$|U_0'|\ge c\mu a^{-1/2}/(2\nu N_2^4m_\nu(1))\ge1/N_e$ for a polynomial $N_e$. Then
$f(x)-f(x_c)=(\beta/L)\int_x^{x_c}|U_0'|\ge(\beta/(LN_e))(x_c-x)$ and $\beta\ge P/N(a)$;
$f(x_c)=f_\beta(-Z)\ge\vartheta(-Z)-NP^{-1}Z^{k_2}\ge1$ by {\rm(H2)}; and $f\ge\beta/(2L)$
on $[0,x_e]$.

(c) For $t\ge2a^{-1/2}$, $V_a(t)\ge2ae^{at^2/2}\int_0^{2a^{-1/2}}e^{-ar^2/2}dr\ge\sqrt a\,e^{at^2/2}$,
and for $t\ge x_e$, $e^{at^2/2}\ge e^{a/2}e^{-a(1-x_e)}\ge P/N(a)$ by {\rm(H1)} and
$1-x_e\le\ell_e+CZ/P$. So $V_a\ge P/N$ on $[x_e,1]$, $d_a(x)\ge(x_c-x)P/N$ on
$[x_e,x_c]$, $d_a\ge\ell_eP/N$ on $[0,x_e]$, and $d\ge d_a-C$. The upper bound is in
the proof of \sref{coldtrajv5:depth}.
\end{proof}

\section{Pointwise bounds for the four pinned remainders}
\label{rc9:columns}

The data of Section~\ref{rc9:data} are built from the pinned remainders
$\chi_i=\phi_i-c_iF_a$, $c_i=\ell\phi_i$, of the four selected columns
$i\in\{1,2,{\rm f},{\rm amp}\}$ at the initial profile. The regional comparison theorems require pointwise (not Gaussian) initial bounds in each region. This section
supplies them. Each remainder solves
\begin{equation}\label{rc9:chieq}
 (\lambda_i-\mathcal L)\chi_i=c_i\Gamma_i,\qquad
 \Gamma_i=(2a-\lambda_i)F_a+2\mu F_0,
\end{equation}
because $\mathcal LF_a=2aF_a+2\mu F_0$; its components are
\begin{align}
 (\lambda_i-\mu+E-A_\nu)\chi_{i,u}&=-Ef\chi_{i,v}+c_i\bigl[(2a-\lambda_i)Df+2\mu f\bigr],
 \label{rc9:chiu}\\
 (\lambda_i-LEf-A_1)\chi_{i,v}&=LE\chi_{i,u}+c_i(2a-\lambda_i)F_{a,v}.\label{rc9:chiv}
\end{align}

\subsection{Qualitative bounds for the eigenvectors}
We now justify the comparisons and energy identities for the mode
coordinates without imposing the growth conditions {\rm(Q)} and {\rm(Q$'$)}.

\begin{lemma}[A priori growth]
\label{rc9:apriori}
If $y,y'\in L^2((0,\infty),m\,dx)$, then
$|y(x)|\le\sqrt2(\|y\|_X+\|y'\|_X)e^{a(x+1)^2/4}$ for $x\ge0$.
\end{lemma}
\begin{proof}
$|y(x)|\le\int_x^{x+1}(|y|+|y'|)\,dt\le(\int_x^{x+1}(|y|+|y'|)^2m)^{1/2}(\int_x^{x+1}m^{-1})^{1/2}$
and $\int_x^{x+1}m^{-1}\le e^{a(x+1)^2/2}$.
\end{proof}

\begin{lemma}[Maximum principle with an exponential tolerance]
\label{rc9:hotmaxeps}
Let $x_1\ge\frac12$, $d\in(0,1]$, $\lambda'\ge a/8$, $c_*\ge0$ continuous, $\gamma\in(\frac12,1)$,
$a\ge8/(1-\gamma)$, and for $\varepsilon\ge0$ put
$W_\varepsilon(x)=(1+x)+\varepsilon e^{\gamma ax^2/2}$. Let $y\in C^2[x_1,\infty)$ satisfy
$(\lambda'+c_*-A_d)y=g$ and $\sup_{x\ge x_1}|y|/W_1<\infty$. Then for every
$\varepsilon\in(0,1]$
\[
 \sup_{x\ge x_1}\frac{|y|}{W_\varepsilon}\le
 \max\Bigl(\frac{|y(x_1)|}{W_\varepsilon(x_1)},\ \frac2{\lambda'}\sup_{x\ge x_1}\frac{|g|}{W_\varepsilon}\Bigr).
\]
\end{lemma}
\begin{proof}
$(\lambda'-A_d)(1+x)=\lambda'(1+x)+ax$ and, for $\omega=e^{\gamma'ax^2/2}$ with any
$\gamma'\in[\gamma,1)$ satisfying $a\ge4/(1-\gamma')$,
$(\lambda'-A_d)\omega=[\lambda'-d\gamma'a+\gamma'(1-d\gamma')a^2x^2]\omega\ge\lambda'\omega$ for
$x\ge\frac12$, since $\gamma'(1-\gamma')a^2/4\ge\gamma'a$ when $a\ge4/(1-\gamma')$. Hence
$(\lambda'+c_*-A_d)W_\varepsilon\ge\lambda'W_\varepsilon$. Let $C_\varepsilon$ be the maximum
on the right, fix $\gamma'\in(\gamma,1)$ with $a\ge4/(1-\gamma')$, and let $\delta>0$. The
functions $C_\varepsilon W_\varepsilon+\delta e^{\gamma'ax^2/2}\mp y$ are supersolutions
(their image under $\lambda'+c_*-A_d$ is at least $\lambda'C_\varepsilon W_\varepsilon-|g|\ge0$),
are nonnegative at $x_1$, and are positive for large $x$ because $|y|\le CW_1$. The
minimum principle on $[x_1,x_n]$, $x_n\to\infty$, and then $\delta\to0$, give the claim.
\end{proof}

\begin{proposition}[Qualitative bounds for the eigenvectors]
\label{rc9:Qfree}
{\rm(i)} \cref{uc8:pinned} and \cref{uc8:fastcol} hold without the
assumption {\rm(Q)}. {\rm(ii)} The estimates \cref{uc8:en1}, \cref{uc8:en2} of
\cref{uc8:energy}, with the same restrictions on $\lambda$ and $M$, hold for every $Y\in D(\mathcal L)$ with $(1+x)g\in X^2$,
$g=(\lambda-\mathcal L)Y$; hence
\cref{uc8:E3frame} and \cref{uc8:fast} hold without {\rm(Q$'$)}.
\end{proposition}
\begin{proof}
$D(\mathcal L)=D(A_1)^2$, because the reaction matrix is a bounded multiplier and
$A_\nu-A_1$ is $A_1$-bounded with relative bound $1-\nu<1$ (proof of
\cref{uc8:laplace}); and $D(A_1)=\{y=\sum c_nh_n:\sum n^2|c_n|^2<\infty\}$ in the Hermite
basis of $L^2(m)$. For such $y$ the functions $y',y'',xy,xy',x^2y$ belong to $L^2(m)$,
with norms bounded by the graph norm.

(i) Only Step~2 of the proof of \cref{uc8:pinned} used {\rm(Q)}, to know that
$M_u=\sup_{x\ge x_Z}|u|/(1+x)$ and $M_D=\sup_{x\ge x_Z}|\tilde D|/(1+x)$ are finite. By
Lemma~\ref{rc9:apriori}, $u,u',\tilde D,\tilde D'$ are $O(e^{a(x+1)^2/4})$, so for
$\gamma=\frac34$ the quantities $M^\varepsilon_u=\sup|u|/W_\varepsilon$,
$M^\varepsilon_D=\sup|\tilde D|/W_\varepsilon$ are finite for every $\varepsilon>0$. Repeat
Step~2 with $W_\varepsilon$ in place of $1+x$ and Lemma~\ref{rc9:hotmaxeps} in place of
\cref{uc8:hotmax}: the fuel equation gives
$M_u^\varepsilon\le\max(|u(x_Z)|,P^{-H-3}(M_D^\varepsilon+M_u^\varepsilon))$; the flux
formula $\nu m_\nu u'(x)=-\int_x^\infty m_\nu[\cdots]$ holds because $(m_\nu u')'=\nu^{-1}m_\nu A_\nu u$
is integrable ($A_\nu u\in L^2(m)$ and $\int m_\nu^2/m<\infty$), so $m_\nu u'$ has a limit
at infinity, which must vanish since $u'\in L^2(m)$; and
$\int_x^\infty m_\nu W_\varepsilon\le Cm_\nu(x)W_\varepsilon(x)/(ax)$ because $\gamma<1<L$,
so $ax|u'|\le C[(\lambda_j+C_fP^2)M_u^\varepsilon+P^{-H-3}(M_D^\varepsilon+M_u^\varepsilon)]W_\varepsilon$;
and the $\tilde D$ equation gives
$M_D^\varepsilon\le\max(|\tilde D(x_Z)|,N(a)P^2M_u^\varepsilon+P^{-H}M_D^\varepsilon)$. These
are the inequalities of Step~2, with constants independent of $\varepsilon$; solving them
and letting $\varepsilon\to0$ gives the bounds of Step~2 for $M_u,M_D$. The last formula of
Step~2 uses $m\tilde D'\to0$: $m\tilde D'$ has a limit at infinity because
$(m\tilde D')'=mA_1\tilde D$ is integrable, and the limit is zero since
$\tilde D'\in L^2(m)$. The same replacement applies in the proof of \cref{uc8:fastcol}.

(ii) The proof of \cref{uc8:energy} multiplies $(\lambda-\mathcal L)Y=g$ by $wYm$,
$w\in\{1,x^2\}$, and integrates by parts. For finite Hermite sums all boundary terms
vanish, and both sides of each resulting integrated identity (before $g$ is estimated)
are continuous in the graph norm of $D(A_1)^2$. The differential terms pair two
of the functions listed above. In the $x^2$ identity the reaction terms pair
components of $xY$ against the bounded multipliers $E$ and $Ef$, and the forcing
term is $\langle g,x^2Y\rangle_{X^2}$. The identities therefore hold on $D(\mathcal L)$,
and the estimates follow as in that proof. In \cref{uc8:E3frame,uc8:fast}
this applies to $Y=Q_pS_jR$ and $Y=S_{\rm f}R$, since
$S_jR,S_{\rm f}R,F_a\in D(\mathcal L)$.
\end{proof}

The differentiability in $\beta$ of the frame and fast eigentriples, also assumed in
Part~\ref{evo:bounds}, is proved in Lemma~\ref{rc9:reg}(c) from the fixed-domain statement
\sref{ampparamv4:domain}; the identification of the eigenfunctions in neighbouring
Gaussian spaces uses the argument of part (i).

\subsection{Frame columns}
Let $j\in\{1,2\}$, $\phi_j=(u,v)$, and use the notation and the cuts of the proof of
\cref{uc8:pinned}: $x_c=x(-Z)$, $x_Z=x(Z)$, $\mathfrak A_0\le6P|c_j|$, $\varpi_j$.

\begin{proposition}[Frame remainders]
\label{rc9:frames}
Assume {\rm(H1)--(H9)} of Part~\ref{evo:bounds}. With $\theta_j:=N(a)\varpi_j|c_j|$ for a suitable polynomial:
\begin{enumerate}
\item[(a)] \emph{hot side:} $|\chi_{j,v}(x)|+|\chi_{j,v}'(x)|\le\theta_j(1+x)$ and
 $|\chi_{j,u}(x)|+|\chi_{j,u}'(x)|\le P^{-H}|c_j|(1+x)^3$ for $x\ge x_Z$ (for every fixed
 $H$, after enlarging $K$);
\item[(b)] \emph{strip:} $|\chi_j|+|\partial_\eta\chi_j|\le\theta_j$ for $|\eta|\le Z$;
\item[(c)] \emph{cold side:} on $[0,x_c]$,
 \[
  |\chi_{j,u}|\le\theta_jf,\qquad|\chi_{j,v}|\le\theta_j(1+d),\qquad
  m_\nu|\chi_{j,u}'|\le\theta_j\mu P,\qquad m|\chi_{j,v}'|\le\theta_j .
 \]
\end{enumerate}
\end{proposition}
\begin{proof}
(a) By Step~4$'$ of the proof of \cref{uc8:pinned}, $M_D\le N\varpi_j|c_j|$, and by its
Step~2, $|u|+|xu'|\le P^{-H}\mathfrak A_0(1+x)$. The flux formula
$m\tilde D'(x)=-\int_x^\infty m[\lambda_j\tilde D+(L-1)(\lambda_ju+ayu')-L\mu u]$ and
$\int_x^\infty m(1+y)\le2m(x)(1+x)/(ax)$ give
$|\tilde D'(x)|\le N(M_D+P^{-H}\mathfrak A_0)(1+x)$, hence
$|v|+|v'|\le N\varpi_j|c_j|(1+x)$. For $x\ge x_Z$, $|F_{a,v}|+|F_{a,v}'|\le C$
(\sref{hotfuelv5:derivatives}, with the hot cut inside $[1,x_Z]$), and
$|F_{a,u}|=|xf'|\le P^{-H-1}(1+x)$, $|F_{a,u}'|=|(DF_a)_u|/x\le P^{-H-1}(1+x)^3$
(\sref{geomprepv4:hotprofile}, \sref{geomprepv4:hotDFfuel}).

(b) The values are \cref{uc8:pin1}, applied with $K+1$ in place of $K$, so that they
hold on $|\eta|\le Z+\log P$. In inner variables \eqref{rc9:chieq} is the system
\cref{uc8:innersystem} with $z=\lambda_j$ and $g=c_j\Gamma_j$, and
$\sup_{[0,3]}|\Gamma_j|\le N(a)P$ by {\rm(H9)}; \cref{uc8:stripderivative} gives
$|\partial_\eta\chi_j|\le N\sup|\chi_j|+CP^{-2}|c_j|NP$.

(c) \emph{Crude bounds.} By Step~1 of the proof of \cref{uc8:pinned},
$|\phi_j|\le2\mathfrak A_0\le12P|c_j|$ on $[0,x_c]$; by {\rm(H8)}, {\rm(H9)} and
{\rm(H1)}, $|Df|\le N\mu P/m_\nu\le NP$ and $|F_{a,v}|\le N(1+x^2/m)\le NP$ there. Hence
$|\chi_j|\le NP|c_j|$ and $|\Gamma_j|\le N(a)P$ on $[0,x_c]$.

\emph{Derivatives on the edge layer.} Let $[x_e,x_c]$ be the layer of
Lemma~\ref{rc9:layer}. Integrating
$\nu(m_\nu\chi_{j,u}')'=m_\nu[(\lambda_j-\mu+E)\chi_{j,u}+Ef\chi_{j,v}-c_j\Gamma_{j,u}]$ from
$x$ to $x_c$ and using $m_\nu(t)\le m_\nu(x)$ for $t\ge x$,
\[
 |\chi_{j,u}'(x)|\le|\chi_{j,u}'(x_c)|+\nu^{-1}\ell_e\sup_{[x_e,x_c]}\bigl[2\lambda_j|\chi_j|+|c_j||\Gamma_j|\bigr]
 \le N(a)\varpi_jP|c_j|,
\]
where $|\chi_j'(x_c)|=P|\partial_\eta\chi_j(-Z)|\le N\varpi_jP|c_j|$ by (b). The same
computation with $m$ and \eqref{rc9:chiv} bounds
$\chi_{j,v}'$.

\emph{Values.} On the layer, $|\chi_j(x)|\le|\chi_j(x_c)|+(x_c-x)\sup|\chi_j'|
\le N\varpi_j|c_j|[1+P(x_c-x)]$, and by Lemma~\ref{rc9:layer},
$f(x)\ge1+(x_c-x)P/N$ and $1+d(x)\ge(1+(x_c-x)P)/N$. On $[0,x_e]$,
$|\chi_j|\le NP|c_j|$ while $f\ge P/N$ and $d\ge P/N$.

\emph{Weighted gradients.} $\nu m_\nu u'(x)=\int_0^xm_\nu[(\lambda_j-\mu+E)u+Efv]$, and by
Step~1 of the proof of \cref{uc8:pinned},
$\int_0^{x_c}m_\nu|u|\le m_\nu(x_c)^\theta|u(x_c)|+P^{-3}\mathfrak A_0\le N\varpi_j\mu P|c_j|$
(as $m_\nu(x_c)^{\theta-1}\le\varpi_j$, $m_\nu(x_c)\le N\mu$, $L\le3$). So
$m_\nu|u'|\le N(a)\varpi_j\mu P|c_j|$; likewise $m|v'|\le N(a)\varpi_j|c_j|$, using
$m(x_c)P\le N$. For the geometric part, $m_\nu|f'|\le N\mu P$ and, from the fuel
equation, $m_\nu|xf''|\le N(a)\mu P$; and $m|w_0'|+m|xw_0''|\le N(a)$ by the flux formula
$mw_0'(x)=\int_0^xm(2a-LEf)$ and $w_0''=axw_0'+2a-LEf$. Hence $m_\nu|(Df)'|\le N\mu P$ and
$m|F_{a,v}'|\le N$.
\end{proof}

\subsection{The fast column}
Normalize $\|\phi_{\rm f}\|_{X^2}=1$; then $|c_{\rm f}|\le N(a)$ (\cref{uc8:fastcol}).

\begin{lemma}[Localization of the fast eigenvector]
\label{rc9:fastloc}
There is $c_2>0$ such that, for every fixed $H$ and suitable cuts,
\begin{align*}
 |\phi_{\rm f}(x)|+P^{-1}|\phi_{\rm f}'(x)|&\le N(a)Pe^{-c_2P(x_c-x)}+P^{-H}&&(0\le x\le x_c),\\
 |\phi_{\rm f}(x)|+P^{-1}|\phi_{\rm f}'(x)|&\le N(a)Pe^{-c_2P(x-x_Z)}+P^{-H}(1+x)&&(x\ge x_Z).
\end{align*}
\end{lemma}
\begin{proof}
Let $\lambda=\lambda_{\rm f}\ge\frac12\Omega_1P^2$, $\kappa=c_2P$ with $c_2^2\le\Omega_1/16$; then
also the condition $\nu c_2^2\le\Omega_1/16$ of the proof of \cref{uc8:fastcol} holds.
\emph{Cold side.} On $[0,x_c]$, $E(1+f)\le P^{-H-4}$, and
$(\lambda-\mu+E-A_\nu)u=-Efv$, $(\lambda-LEf-A_1)v=LEu$. The even function
$\omega=\cosh(\kappa x)/\cosh(\kappa x_c)$ satisfies, for $d\in\{\nu,1\}$,
$(\lambda-2\mu-A_d)\omega=(\lambda-2\mu-d\kappa^2)\omega+a\kappa x\sinh(\kappa x)/\cosh(\kappa x_c)
\ge\frac12\lambda\omega$. With $\mathfrak M=\sup_{[0,x_c]}(|u|+|v|)\le NP$
\cref{uc8:fastcolbounds}, the functions $|y(x_c)|\omega+P^{-H-3}\mp y$, $y\in\{u,v\}$,
are supersolutions that are nonnegative at $x_c$ and even; the minimum principle on
$[0,x_c]$ gives $|y|\le NP\omega+P^{-H-3}$. \emph{Hot side.} The proof of
\cref{uc8:fastcol}, with the cut at $x_Z$ and two extra powers of suppression, gives
\[
 |u|\le NPe^{-\kappa(x-x_Z)}+P^{-H-4}(1+x)\qquad(x\ge x_Z).
\]
In particular $LE|u|$ is bounded by $CP^2$ times this right side.
Put $X_1=\Omega_1P/(16ac_2)$. On $[x_Z,X_1]$ use
\[
 W=N'(a)P\bigl[e^{-\kappa(x-x_Z)/2}+(1+x)e^{-\kappa(X_1-x)/2}\bigr]
        +P^{-H-1}(1+x).
\]
The operator $\lambda-LEf-A_1$ applied to each summand is at least
$\lambda/2$ times that summand, since $\kappa^2\le\Omega_1P^2/16$,
$a\kappa X_1=\Omega_1P^2/16$ and $LEf=o(1)$ there.
Increasing $N'$ gives $(\lambda-LEf-A_1)W\ge LE|u|$ and
$W\ge |v|$ at both endpoints by \eqref{uc8:fastcolbounds}.
Thus $|v|\le W$. On $[x_Z,X_1/2]$ the second exponential contributes
$O(e^{-cP^2/a})$. From $X_1/2$ onwards apply Lemma~\ref{rc9:hotmaxeps}
with $\lambda'=\lambda/2$, $c_*=\lambda/2-LEf\ge0$ and let
$\varepsilon\downarrow0$. The endpoint value and the bound for $LE|u|$
give $|v|\le 2P^{-H-1}(1+x)$ there.

On the cold side the derivatives follow from the interpolation inequality on
intervals of length $1/P$, as in the proof of \cref{uc8:fastcol}; there $x\le1$, so that
the term $ax\phi_{\rm f}'/P$ is absorbed. On the hot side the interpolation inequality
would not do for $x\ge cP/a$, and the derivatives follow from the flux formulas
$d\,m_dy'(x)=-\int_x^\infty m_d\,g_y$ for $y=u$ ($d=\nu$) and $y=v$ ($d=1$), where $g_y$ is
the right-hand side of the equation of $y$ and $|g_y|\le CP^2(|u|+|v|)$: insert the bounds
just proved and use
$\int_x^\infty m_de^{-\kappa'(y-x_Z)}dy\le m_d(x)e^{-\kappa'(x-x_Z)}/\kappa'$
($\kappa'=\kappa$ or $\kappa/2$) and $\int_x^\infty m_d(1+y)\,dy\le2m_d(x)(1+x)/(ax)$.
Rename $c_2/2$ as $c_2$ and $H-2$ as $H$.
\end{proof}

\begin{corollary}[Fast remainder]
\label{rc9:fast}
Choose $x_Z$ beyond the cut in Lemma~\ref{uc8:fastcol} for order $H+1$,
increasing the cut also for the corresponding fuel bound on $F_a$.
With $\theta_{\rm f}:=N(a)P$: on $[0,x_c]$,
$|\chi_{{\rm f},u}|\le\theta_{\rm f}\le\theta_{\rm f}f$, $|\chi_{{\rm f},v}|\le\theta_{\rm f}$,
$m_\nu|\chi_{{\rm f},u}'|\le\theta_{\rm f}\mu P$, $m|\chi_{{\rm f},v}'|\le\theta_{\rm f}$; on the strip
$|\eta|\le Z$, $|\chi_{\rm f}|+|\partial_\eta\chi_{\rm f}|\le\theta_{\rm f}$; and for $x\ge x_Z$,
$|\chi_{{\rm f},v}|\le\theta_{\rm f}(1+x)$,
$|\chi_{{\rm f},v}'(x)|\le\theta_{\rm f}Pe^{-c_2P(x-x_Z)}+N(a)(1+x)$,
$|\chi_{{\rm f},u}|+|\chi_{{\rm f},u}'|\le P^{-H}(1+x)^3$.
\end{corollary}
\begin{proof}
$\chi_{\rm f}=\phi_{\rm f}-c_{\rm f}F_a$ with $|c_{\rm f}|\le N$. Use
Lemma~\ref{rc9:fastloc}, \cref{uc8:fastcolbounds}, and the bounds for $F_a$ quoted in the
proof of Proposition~\ref{rc9:frames}: on the cold side
$m_\nu(x)e^{-c_2P(x_c-x)}\le m_\nu(x_c)\le N\mu$ (since $aL\le c_2P$), so
$m_\nu|\phi_{{\rm f},u}'|\le N\mu P^2$, and $m|\phi_{{\rm f},v}'|\le NP^2m(x_c)\le NP$; $f\ge1$ on
$[0,x_c]$. On the strip, $|\phi_{\rm f}|+|\partial_\eta\phi_{\rm f}|\le NP$ by
\cref{uc8:fastcolbounds}, and $|F_a|+|\partial_\eta F_a|\le NP$ by {\rm(H5)} and
\cref{uc8:stripderivative} applied to $(2a-\mathcal L)F_a=-2\mu F_0$.
\end{proof}

\subsection{The amplitude column}
The amplitude column is normalized by $\phi_{{\rm amp},u}(0)=1$; $|c_{\rm amp}|\le N(a)/P$.
We use the following estimates for the amplitude column.
\begin{itemize}
\item[(A1)] $\|\chi_{\rm amp}\|_{Y_0}\le N(a)/P$ (\sref{centralpinv4:bound});
 $\sup_{[0,3]}|D\chi_{\rm amp}|\le N(a)$ and $|\chi_{\rm amp}(x)|\le N(a)(1+x)^{1/2}$
 (\sref{filteredprepv6:pinnedenvelope}, \sref{filteredprepv6:chivalues});
\item[(A2)] on $[0,x_c]$: $|(D\chi_{\rm amp})_u|\le N(a)\mu/m_\nu$ and
 $|(D\chi_{\rm amp})_v|\le N(a)P^{-1}/m$ (\sref{filteredprepv6:coldpinned});
\item[(A3)] for $x\ge x_Z$: $|(D\chi_{\rm amp})_v|\le N(a)P^{-1}(1+x)^2$ and
 $|(D\chi_{\rm amp})_u|\le P^{-H}(1+x)^3$ (\sref{filteredprepv6:pinned}, proof, and
 \sref{filteredprepv6:pinnedtail}).
\end{itemize}

\begin{proposition}[Amplitude remainder]
\label{rc9:amp}
With $\theta_{\rm amp}:=N(a)/P$: on $[0,x_c]$,
\[
 |\chi_{{\rm amp},u}|\le\theta_{\rm amp}f,\qquad|\chi_{{\rm amp},v}|\le\theta_{\rm amp}(1+d),\qquad
 m_\nu|\chi_{{\rm amp},u}'|\le\theta_{\rm amp}\mu P,\qquad m|\chi_{{\rm amp},v}'|\le\theta_{\rm amp};
\]
on the strip $|\chi_{\rm amp}|+|\partial_\eta\chi_{\rm amp}|\le\theta_{\rm amp}$; and for
$x\ge x_Z$, $|\chi_{{\rm amp},v}|\le\theta_{\rm amp}(1+x)^3$,
$|\chi_{{\rm amp},v}'|\le\theta_{\rm amp}(1+x)^2$.
\end{proposition}
\begin{proof}
\emph{Strip and hot side.} The strip values are {\rm(A1)}; $\partial_\eta=P^{-1}\partial_x$
and {\rm(A1)} give $|\partial_\eta\chi_{\rm amp}|\le N/P$ on the strip. For $x\ge x_Z$,
integrate {\rm(A3)} from $x_Z$.

\emph{Cold gradients.} For $x\ge a^{-1/2}$ they are {\rm(A2)} divided by $x$. For
$x\le a^{-1/2}$ integrate \eqref{rc9:chiu}, \eqref{rc9:chiv} from $0$: there
$|\chi_{\rm amp}|\le N$, $\lambda_{\rm amp}\le N\mu$, $|c_{\rm amp}\Gamma_{{\rm amp},u}|\le NP^{-1}(a\beta\mu+\mu\beta)\le N\mu$
by Lemma~\ref{rc9:layer}(a), and $|c_{\rm amp}\Gamma_{{\rm amp},v}|\le N/P$, so
$m_\nu|\chi_{{\rm amp},u}'|\le N\mu$ and $m|\chi_{{\rm amp},v}'|\le N/P$.

\emph{Cold fuel.} By {\rm(A2)}, $|\chi_{{\rm amp},u}'|\le N\mu/(xm_\nu)\le N(a)$ on the edge layer
$[x_e,x_c]$, where $\mu/m_\nu\le N$; with $|\chi_{{\rm amp},u}(x_c)|\le N/P$,
\[
 |\chi_{{\rm amp},u}(x)|\le N/P+N(x_c-x)\le N(a)\,U_0(x)\qquad(x_e\le x\le x_c),
\]
because $U_0(x)\ge U_0(x_c)+(x_c-x)/N_e$ and $U_0(x_c)=Lf(x_c)/\beta\ge1/P$
(Lemma~\ref{rc9:layer}). On $[0,x_e]$, $|\chi_{{\rm amp},u}|\le N$ by {\rm(A1)} and
$U_0\ge\frac12$. Thus $|\chi_{{\rm amp},u}|\le NU_0=NLf/\beta\le N(a)f/P$ on $[0,x_c]$.

\emph{Cold temperature.} For $\frac12\le x\le x_c$, by {\rm(A2)},
$|\chi_{{\rm amp},v}(x)|\le N/P+NP^{-1}\int_x^{x_c}2m^{-1}$, and
$\int_x^{x_c}m^{-1}\le a^{-1/2}d_a(x)\le d(x)+C$ because
$V_a(t)\ge\sqrt a/m(t)$ for $t\ge\frac12$. For $x\le\frac12$,
$|\chi_{{\rm amp},v}|\le N\le NP^{-1}(1+d)$ by {\rm(A1)} and Lemma~\ref{rc9:layer}(c).
\end{proof}

\subsection{Summary}
For each $i\in\{1,2,{\rm f},{\rm amp}\}$ there is a scale
\begin{equation}\label{rc9:scales}
 \theta_1=N(a)\varpi_1|c_1|,\qquad\theta_2=N(a)|c_2|,\qquad\theta_{\rm f}=N(a)P,\qquad
 \theta_{\rm amp}=N(a)/P,
\end{equation}
such that the remainder $\chi_i$ satisfies: on the cold interval
$|\chi_{i,u}|\le\theta_if$, $|\chi_{i,v}|\le\theta_i(1+d)$,
$m_\nu|\chi_{i,u}'|\le\theta_i\mu P$, $m|\chi_{i,v}'|\le\theta_i$; on the strip $|\eta|\le Z$,
$|\chi_i|+|\partial_\eta\chi_i|\le\theta_i$; on the hot side $x\ge x_Z$,
$|\chi_{i,v}|\le\theta_i(1+x)^3$ and
$|\chi_{i,v}'|\le\theta_i[Pe^{-c_2P(x-x_Z)}+(1+x)^2]$, and the fuel component, its first
two derivatives and $(D\chi_i)_u$ are at most $\theta_iP^{-H}(1+x)^3$ (for every fixed $H$,
after enlarging the cuts: $|xu'|\le N(a)P^{-H}\mathfrak A_0(1+x)$ for the frame columns by
\cref{uc8:hotbounds}, $|u|+|u'|\le P^{-H}(1+x)$ for the fast column; for the amplitude
column, \sref{centralspacev4:hot} (the fuel component $u$ of $\phi_{\rm amp}$ satisfies
$|u|+|u'|\le N(a)P^{-H}(1+x)^{1/2}$ beyond a hot cut) and {\rm(A3)} for
$(D\chi_{\rm amp})_u$; \sref{geomprepv4:hotDFfuel} for $F_a$; the second derivative from
\eqref{rc9:chiu}, with $ax\chi_{i,u}'=-a(D\chi_i)_u$). Two
consequences in Gaussian norms, obtained by integrating these bounds with
$\int_0^{x_c}m\,m_\nu^{-2}\le N(a)P^{2L-1}$, $\int_0^{x_c}m^{-1}\le N(a)P$
(\sref{geomprepv4:coldDFnorm}, proof), $\int_{|\eta|\le Z}m\le N(a)P^{-2}$ and
$m(x_Z)\le N(a)/P$:
\begin{equation}\label{rc9:Dchi}
 \|(1+x)D\chi_i\|_{X^2}\le N(a)\theta_i\sqrt P,\qquad\sup_{[0,3]}|D\chi_i|\le N(a)\theta_iP .
\end{equation}

\section{The relative fuel bound on the hot part of the strip}
\label{rc9:relfuel}

On the hot part of the strip the reference fuel decays like $e^{-\eta/\sqrt2}$, and an
absolute bound for the fuel component of a remainder does not prevent the perturbed fuel
from becoming negative. What is needed is a bound \emph{relative} to $f$.

\begin{lemma}[Exact identity]
\label{rc9:fuelid}
For every $C^2$ function $w$ and every $\lambda$,
\begin{equation}\label{rc9:fuelidentity}
 (\lambda-\mu+E-A_\nu)(fw)=f\Bigl[\lambda w-\nu w''+\Bigl(ax-\frac{2\nu f'}f\Bigr)w'\Bigr].
\end{equation}
\end{lemma}
\begin{proof}
$A_\nu(fw)=wA_\nu f+f(\nu w''-axw')+2\nu f'w'$ and $A_\nu f=(E-\mu)f$.
\end{proof}

Thus, if $\chi$ satisfies the fuel equation \eqref{rc9:chiu} with constants
$(\lambda,c)$, then $w=\chi_u/f$ solves, in the variable $\eta$,
\begin{equation}\label{rc9:weq}
 -w_{\eta\eta}+(b_0+2g)w_\eta+\frac{\lambda}{\nu P^2}w=\varrho,\qquad
 \varrho=-q_\beta\chi_v+c\Bigl[\frac{(2a-\lambda)xg}{\nu P}+\frac{2\mu}{\nu P^2}\Bigr],
\end{equation}
with $g=-\partial_\eta\log f_\beta$ and $b_0=ax/(\nu P)$ as in Lemma~\ref{rc9:riccati}
(use $Df/f=xPg$). There is no large zeroth-order coefficient, and the first-order
coefficient $2g$ is positive and bounded below: the equation transports $w$ in the
direction of increasing $\eta$.

\begin{proposition}[Relative fuel bound]
\label{rc9:rel}
Let $\eta_0$ be as in Lemma~\ref{rc9:riccati}(c), $\eta_e\ge\eta_0+1$ with
$\eta_e\le K_1\log P$, and $\eta_1=\eta_0+4(\eta_e-\eta_0)$. Let $\lambda\ge0$ and let
$\chi$ satisfy \eqref{rc9:chiu} on $\eta_0\le\eta\le\eta_1$, with
$|\chi_u|\le M_u$ and $|\chi_v|\le M_v$ there. Then for large $\beta$
\[
 |\chi_u(\eta)|\le2\Lambda\,(1+\eta-\eta_0)\,f_\beta(\eta)\qquad(\eta_0\le\eta\le\eta_e),
\]
\[
 \Lambda=\max\Bigl\{\frac{M_u}{f_\beta(\eta_0)},\ M_v+\frac{2|c|\,|2a-\lambda|}{\nu P}
 +\frac{2|c|\mu}{\nu P^2}\Bigr\}.
\]
\end{proposition}
\begin{proof}
On $[\eta_0,\eta_1]$ we have $0.6\le g\le\bar g\le0.708$ (Lemma~\ref{rc9:riccati}(a),(c),
with $4K_1$ in place of $K_1$), $x\le2$, $q_\beta\le\bar g^2\le0.51$, hence
$|\varrho|\le0.51M_v+|c|[1.5|2a-\lambda|/(\nu P)+2\mu/(\nu P^2)]\le\Lambda$. Let
$\mathfrak M$ denote the operator on the left of \eqref{rc9:weq}; its zeroth-order
coefficient is nonnegative. Put $\omega_1=1+\eta-\eta_0$ and
$\omega_2=e^{1.1(\eta-\eta_1)}$. Then
$\mathfrak M\omega_1\ge b_0+2g\ge1.2$ and
$\mathfrak M\omega_2\ge1.1(2g-1.1)\omega_2\ge0.11\,\omega_2>0$. Since
$\partial_\eta\log f=-g\ge-0.71$,
$f(\eta_1)\ge f(\eta_0)e^{-0.71(\eta_1-\eta_0)}$; put
$\Lambda_2=(M_u/f(\eta_0))e^{0.71(\eta_1-\eta_0)}\ge|w(\eta_1)|$. If $\Lambda=0$, then $M_u=0$ and the result follows.
For $\Lambda>0$ the functions
$W_\pm=\Lambda\omega_1+\Lambda_2\omega_2\mp w$ satisfy
$\mathfrak MW_\pm\ge1.2\Lambda-|\varrho|+0.11\Lambda_2\omega_2>0$ and are nonnegative
at $\eta_0$ and at $\eta_1$. At a negative interior minimum of $W_\pm$ one would have
$\mathfrak MW_\pm\le0$; hence $W_\pm\ge0$ on $[\eta_0,\eta_1]$, i.e.
$|w|\le\Lambda\omega_1+\Lambda_2\omega_2$. For $\eta\le\eta_e$,
$\eta_1-\eta\ge\frac34(\eta_1-\eta_0)$ and
$\Lambda_2\omega_2\le(M_u/f(\eta_0))e^{(0.71-0.825)(\eta_1-\eta_0)}\le\Lambda$.
\end{proof}

\begin{corollary}[The four remainders]
\label{rc9:relfour}
Fix $\eta_0>0$ as in Lemma~\ref{rc9:riccati}(c). Let $\eta_0+1\le\eta_e\le K_e\log P$ with $K_e>0$ fixed, and let the analysis cut satisfy $Z\ge4\eta_e$.
For $i\in\{1,2,{\rm f},{\rm amp}\}$ and the scales \eqref{rc9:scales},
\begin{equation}\label{rc9:relbound}
 |\chi_{i,u}(\eta)|\le\theta_i\,(1+\eta)\,f_\beta(\eta)\qquad(\eta_0\le\eta\le\eta_e),
\end{equation}
and $|\chi_{i,u}|\le\theta_if$ on $[0,x(\eta_0)]$ (after enlarging the polynomials in
$\theta_i$).
\end{corollary}
\begin{proof}
The four eigenvalues used here are positive by \sref{frozenallv4:five}, including $\lambda_{\rm amp}=\nu^{-1}\mu(1+o(1))$. Hence each satisfies the sign hypothesis of Proposition~\ref{rc9:rel}. On $|\eta|\le Z$, $|\chi_i|\le\theta_i$ (Section~\ref{rc9:columns}), so $M_u,M_v\le\theta_i$.
The $c_i$-dependent part of the second term of $\Lambda$ is bounded by $N|c_j|a/P$ for the frame columns, $N|c_{\rm f}|P\le NP$
for the fast column ($|2a-\lambda_{\rm f}|\le CP^2$), and $Na/P^2$ for the amplitude
column; $f_\beta(\eta_0)\ge\frac12\vartheta(\eta_0)$. This gives \eqref{rc9:relbound}. On
$-Z\le\eta\le\eta_0$, $f_\beta\ge\vartheta(\eta)-NP^{-1}Z^{k_2}\ge\frac12\vartheta(\eta_0)$ by
{\rm(H2)}, since $\vartheta$ is decreasing; and on the cold interval the bound is that of
Section~\ref{rc9:columns}.
\end{proof}

\section{The four-parameter family is admissible}
\label{rc9:data}

\subsection{Order of the cuts and definition of the family}
$H\ge6$ and $J=J_{\rm sp}\ge4$ are the orders of the prepared norm.
Write $\mathcal G_j^{\rm in}=\mathcal G_j^{H,J,K_{\rm in}}$ for a source at its own
profile $j$, and $\mathcal G_s^{\rm out}=\mathcal G_s^{H,J,K_{\rm out}}$ for the
input to the kernel frozen at $s$. The fixed cuts are chosen in this order.
\begin{enumerate}
\item[(K1)] $H_0\ge8$ (order of negligibility) and $X_c$ with $X_c^2\ge2H_0+2H+14$; thus
 $X_c>5$.
\item[(K2)] $K_{\rm f}$ so large that, for the four columns, the fuel components of
 $\chi_i$, their first two derivatives and $(D\chi_i)_u$ are at most
 $\theta_iP^{-H_0-H-12}(1+x)^3$ for $\eta\ge Z_{\rm f}:=K_{\rm f}\log P$ (summary of
 Section~\ref{rc9:columns}, applied with analysis cut $K_{\rm f}$ and any one
 fixed observation width). These pointwise tails concern the same pinned
 columns for every later choice of observation width. Put
 $\eta_e=2Z_{\rm f}+1$.
\item[(K3)] Choose the fuel suppression order $J_f\ge H$ as in
 \sref{rawprepv5:theorem}. In \sref{hotstripv5:comparison} take $J=J_f+5$
 and $k_L>2K_{\rm f}+2$. Fix $k_1\le K_h\le k_2$ and then $k_R$ so that
 $\sigma\min\{k_1-k_L,k_R-k_2\}\ge J+2$, taking $K_h$ sufficiently large
 for the exterior comparisons. Choose $K_g>K_h$ as in
 \sref{hottempgradv5:theorem}. In \eqref{hotfuelgradv5:buffers} use
 $b_0=b_h$ and $b_1=b_g$. Fix $K_c$ to give the required cold suppression.
\item[(K4)] Take $K_{\rm in}$ beyond the hot-gradient cut in {\rm(K3)} and the
 own-profile suppression cuts for the columns in \sref{filteredprepv6:pinned},
 \sref{mixedsourcev4:theorem} (scale ratio $R=2$), \cref{fimiv7:P32} and {\rm(K2)}.
 For $\phi_i$ and $D\phi_i$ use $\phi_i=\chi_i+c_iF_a$ and take
 $K_{\rm in}$ also beyond the suppression cuts for $F_a$ and $DF_a$.
 These bounds at the input cut are independent of the larger analysis cut below.
 Indeed the hot-gradient part of the proof of \sref{rawprepv5:theorem} gives
 $|(DU^\chi)_u|/(P\Delta)\le N(a)\Delta P^{-J_f-2}(1+x)^{7/2}$ there, with
 $J_f\ge H$. Thus the tail in {\rm(T1)} and the tails in {\rm(T3$^+$)}
 of \cref{uc8:tube} hold at $K_{\rm in}$.
 Choose the observation width $M$ to contain the regional strips with the margins in
 \sref{coldgradv5:strip}, \sref{rawprepv5:theorem}, and the strip of \sref{reactbridgev5:near} used in row C1.
 Take $M>K_H+1$ for the width $K_H$ in that result. The possible displacement
 of the endpoints from using $P_b$ in place of the maximum-defined scale is
 $O(N(a)/P^2)$ by \sref{assemblev3:scales}, within the chosen margin. Set
 \[
 K_{\rm out}=8(K_{\rm in}+|c_0|+1),\qquad
 K\ge\max\{K_{\rm out}+2,\,4(M+1)+3|c_0|+1,\,8K_{\rm f}+8\}.
 \]
 The last $K$ is the analysis cut in $Z=K\log P$. The frozen estimates
 \sref{prelowv4:inputs}, \sref{filteredkernelv4:theorem} accept fixed
 source and observation widths. Their internal comparison strips can be
 enlarged after both widths have been chosen.
\end{enumerate}

For the estimates expressed with $P_m=(2\max E/\nu)^{1/2}$, write
$\eta_S=c_0+S(x-1)$, $I_w(S)=\{|\eta_S|\le w\log S\}$ and
$x_w(S)=1+(w\log S-c_0)/S$ for either scale $S$. At a single profile
$P_m/P_b=1+O(N(a)/P_b)$ by \sref{assemblev3:scales}. On any fixed
$I_w(P_b)$ the identity
$\eta_{P_m}-\eta_{P_b}=(P_m/P_b-1)(\eta_{P_b}-c_0)$ bounds this
difference by $O_w(N(a)\log P_b/P_b)=o(1)$. The same estimate holds
with the scales interchanged, and $\log P_m-\log P_b=o(1)$. Consequently,
for every fixed $w>0$ and all sufficiently large profiles,
\[
 I_w(P_b)\subset I_{w+1}(P_m),\qquad
 I_w(P_m)\subset I_{w+1}(P_b),\qquad
 x_w(P_b)<x_{w+1}(P_m),\qquad x_w(P_m)<x_{w+1}(P_b).
\]
For a kernel expressed using $P_m$, take its observation width to be
$M+1$ and its source cut to be $K_{\rm out}+1$. The output then controls
the required observation on $I_M(P_b)$, and the input tail starts
inside the region already controlled at $K_{\rm out}$ in the $P_b$
coordinate. The Gaussian and tail prefactors change by bounded
factors. Conversely, whenever a regional estimate requires observations
of the unknown field, choose $M$ with a unit of slack beyond its required
width in the $P_m$ coordinate. The pin and its physical derivative use
$P_b$ by \sref{pinparamv4:localrow}.

By {\rm(K4)} and \cref{ct17:transfer}(a),
$x_s(K_{\rm out})\ge x_r(K_{\rm in})$ for nearby profiles.
Thus the output tail lies in the input tail.

Use $z(\alpha), b_0(\alpha),h_0(\alpha)$ from \eqref{uc8:family}, with columns normalized at $\beta_0$ by $c_1=c_2=1$, $\|\phi_{\rm f}\|_{X^2}=1$ and $\phi_{{\rm amp},u}(0)=1$. The physical datum is
\begin{equation}\label{rc9:datum}
 F_0(X)=\frac L{q_0}\chi(X)\,[f+z_u(\alpha)]\bigl(|X|/\lambda_0\bigr),\qquad
 T_0(X)=\chi(X)\Bigl\{\Theta_0+\frac{[y_h+z_v(\alpha)](|X|/\lambda_0)}{q_0}\Bigr\},
\end{equation}
where $q_0=\beta_0/K_0$, $\Theta_0$, $y_h=w_0-\mathcal W-2h_0$ and
$\lambda_0^2=e^{\mathcal W-B+2h_0}$ are the chart quantities at $(\beta_0,K_0,h_0(\alpha))$,
and $\chi$ is the physical cutoff of \sref{hottempv5:basedata}. The raw field of
$D(\alpha)$ in this chart is $Z_0=z(\alpha)$ on $|X|\le R$ and coincides with that of the
datum \eqref{rc9:datum} with $z=0$ for $|X|\ge R$, because $z$ is supported in
$x\le X_c+1\ll R/\lambda_0$. We consider
\begin{equation}\label{rc9:ranges}
 |\alpha_1|,|\alpha_2|\le2\Delta_\flat,\qquad|\alpha_{\rm f}|\le2\varepsilon_{\rm f}\Delta/P,\qquad
 |\alpha_{\rm amp}|\le2\epsilon_{\rm amp}P\Delta,
\end{equation}
and put, with the scales \eqref{rc9:scales},
\[
 \epsilon_*:=\Delta^{-1}\sum_i|\alpha_i|\theta_i\le N(a)\bigl[\varpi_1P^{-\omega_0}+\varepsilon_{\rm f}+\epsilon_{\rm amp}\bigr]
 \le N_*(a),
\]
a fixed polynomial ($\varepsilon_{\rm f},\epsilon_{\rm amp}\le1$).

\begin{remark}[The base datum with a phase]
\label{rc9:phase}
For $z=0$, the datum in \eqref{rc9:datum} agrees with \sref{hottempv5:basedata} in the
chart with $h_0=h_0(\alpha)$, $|h_0|\le N(a)\Delta_0$.
The initial comparisons in \cref{hottempv5:initialdata,hottempgradv5:initialdata,hotstripv5:comparison,hotfuelv5:initial}
apply with this phase. Indeed \sref{coldtrajv5:scalarcut} holds in the range
\eqref{coldtrajv5:gauge}, and $|y_{h,0}|$ is bounded by $N(a)P$ in the cold region,
$N(a)$ on the strip and $CB_0$ in the annulus. Moreover $\lambda_0^2=e^{\mathcal W_{h,0}-B_0}$.
\end{remark}

\subsection{Negligible fields}
We verify Definition~\ref{uc8:negligible} at the output cut fixed in {\rm(K4)}.

\begin{lemma}[The cut-off remainder is negligible]
\label{rc9:negl}
Assume {\rm(K1)--(K4)} and \eqref{rc9:ranges}. Then
$u_0:=V_{\rm base}-(I-\mathsf T)\sum_i\alpha_i\chi_i$ and $Qu_0$ are negligible of order
$H_0$ at $s_0$.
\end{lemma}
\begin{proof}
Write $P_0=P_{s_0}$ and $\varrho=(I-\mathsf T)\sum_i\alpha_i\chi_i$. By Section~\ref{rc9:columns}
and the equations \eqref{rc9:chiu}, \eqref{rc9:chiv}: $\varrho_v=(1-\varkappa_1)\sum\alpha_i\chi_{i,v}$
vanishes for $x\le X_c$ and $|\varrho_v|+|\varrho_v'|+|\varrho_v''|\le N\epsilon_*\Delta P_0^2(1+x)^4$;
$\varrho_u=(1-\varkappa_1\varkappa_2)\sum\alpha_i\chi_{i,u}$ vanishes for $\eta_{s_0}\le2Z_{\rm f}$,
and by {\rm(K2)} $|\varrho_u|+|\varrho_u'|+|\varrho_u''|+|(D\varrho)_u|\le N\epsilon_*\Delta P_0^{-H_0-H-10}(1+x)^3$
(the derivatives of $\varkappa_2$ cost at most $P_0^2$). Let $s$ be a later profile;
$a_s\ge a_0$ because $\dot a>0$ (\sref{assemblev3:parameter-scalars}). The bounds on the first two derivatives and the vanishing near zero
give $\varrho\in D(\mathcal A_s)$ for each such $s$. We have
$(\lambda_*-\mathcal A_s)\varrho=(\lambda_*-\mathcal L_s)\varrho+(\mathcal L_s+a_s)\Pi_s\varrho$, and the
coefficients of $\mathcal L_s$ are bounded by $CP_s^2$, apart from the drift
$-a_sx\partial_x$.

\emph{Gaussian norm.} The part of $(\lambda_*-\mathcal L_s)\varrho$ coming from $\varrho_v$ is
supported in $x\ge X_c$ and bounded by $NP_s^2P_0^2(1+x)^5$, and
$m_s(X_c)\le m_{s_0}(X_c)=m_{s_0}(1)^{X_c^2}\le(N/P_0)^{2H_0+2H+14}$ by {\rm(H1)}, {\rm(K1)}; its
$X_s^2$ norm is at most $NP_s^2P_0^{-H_0-H-5}$. For the undifferentiated
temperature use $|\varrho_v|\le\epsilon_*\Delta(1+x)^3$ on $x\ge X_c$
from Section~\ref{rc9:columns}. The part coming from $\varrho_u$ is bounded
pointwise by $Na_sP_s^2P_0^{-H_0-H-10}(1+x)^4$. Hence
$\sqrt{P_s}\|(\lambda_*-\mathcal L_s)\varrho\|_{X_s^2}+\sqrt{P_s}\|\varrho\|_{X_s^2}\le NP_s^{5/2}P_0^{-H_0-H-5}$,
and $\|\varrho\|_{X_{s_0}^2}\le NP_0^{-H_0-H-7}$.

\emph{Compact supremum.} On $[0,3]$, $\varrho_v=0$ (as $X_c>3$) and the bound for
$\varrho_u$ gives $NP_s^2P_0^{-H_0-H-10}$; the term $LE_s\varrho_u$ in the temperature
component is of the same size.

\emph{Fuel tail.} The fuel component of $(\lambda_*-\mathcal L_s)\varrho$ is
$(\lambda_*-\mu_s+E_s)\varrho_u-\nu\varrho_u''-a_s(D\varrho)_u+E_sf_s\varrho_v$. On the support of
$\varrho_v$, $x\ge X_c>2$ and $E_sf_s\le e^{-c_fP_s}$ by {\rm(H3)}. Therefore
$P_s^H\sup_x(1+x)^{-J}|\cdot|\le Na_sP_s^{H+2}P_0^{-H_0-H-10}$, as $J\ge4$.

\emph{Finite-rank term and pin.} $|\psi_{i',s}(\varrho)|\le N\|\varrho\|_{X_s^2}\le NP_0^{-H_0-H-7}$
and the central columns satisfy $\|\phi_{i',s}\|_{\mathcal G_s^{\rm out}}
\le\|\phi_{i',s}\|_{\mathcal G_s^{\rm in}}\le N\sqrt{P_s}$ (pointwise
$|\phi_{i'}|\le N(1+x)$ by \sref{filteredprepv6:chivalues}, \sref{filteredprepv6:Favalues},
\sref{centralpinv4:bound}, and the fuel tail by \sref{centralspacev4:hot}), so
$\|(\mathcal L_s+a_s)\Pi_s\varrho\|_{\mathcal G_s^{\rm out}}\le Na_s\sqrt{P_s}P_0^{-H_0-H-7}$. The pin
$\ell_s$ is supported in $|\eta_s|\le1$, where $x\le X_c$. Since $P_s\ge P_0$,
$\eta_{s_0}=c_0+(P_0/P_s)(\eta_s-c_0)$ gives $|\eta_{s_0}|\le2|c_0|+1\le2Z_{\rm f}$.
There $\varrho=0$, so $\ell_s\varrho=0$.

Each of the four contributions is at most $\frac14P_0^{-H_0}(P_s/P_0)^{H+4}$ for large
$\beta_0$. The field $V_{\rm base}=\chi(\chi-1)(f_0,\rho B_0+y_{h,0})$, with
$\chi=\chi(\lambda_0 x)$, is supported on $\Xi_0\le x\le2\Xi_0$, where
$\Xi_0=R/\lambda_0$ and $\log\Xi_0=B_0/2+O(a_0)$. Here
$|y_{h,0}+2\log x|\le C$ and $(\mu_0/a_0)\log(2\Xi_0)=o(1)$, so
$|(V_{\rm base})_v|\le CB_0$ and $f_0\le Ce^{-cP_0}$
by the hot profile bounds and the proof of \sref{hottempv5:initialdata}.
The hot fuel slope gives $|xf_0'|\le CP_0f_0$, and its equation gives
$|f_0''|\le CP_0^2f_0$. Since $|x\partial_x\chi|+|x^2\partial_x^2\chi|\le C$,
the fuel component of $(\lambda_*-\mathcal L_s)V_{\rm base}$ is bounded by
\[
 N(a_s)P_s^2P_0^2e^{-cP_0}+CB_0e^{-c_fP_s}.
\]
The last term bounds $E_sf_s(V_{\rm base})_v$ by {\rm(H3)}. After multiplication
by $P_s^H$ this bound is $o(P_0^{-H_0}(P_s/P_0)^{H+4})$, uniformly for $P_s\ge P_0$.
The differential expression vanishes on $[0,3]$, and $\ell_sV_{\rm base}=0$.
For its Gaussian terms the field and its first two derivatives are bounded by
$e^{CB_0}$ on the annulus, while $m_s(\Xi_0)\le\exp(-a_0e^{cB_0})$.
This absorbs its length, the spatial drift factor and every fixed power of $P_0$.
The remaining factors $N(a_s)P_s^{5/2}$, including those of the finite-rank estimate
above, are absorbed by the later-profile allowance just as for $\varrho$. Finally
$Qu_0=u_0-\sum_{i'}\psi_{i'}(u_0)\phi_{i'}$ with
$|\psi_{i'}(u_0)|\le N\|u_0\|_{X_{s_0}^2}\le NP_0^{-H_0-H-7}$. For the fixed central columns
$\phi=\phi_{i'}^{(s_0)}$ only crude bounds are needed: $|\phi|\le N(1+x)$,
$|D\phi|\le NP_0(1+x)^3$ (\sref{filteredprepv6:pinnedenvelope} and
$|DF_a|\le NP_0^2(1+x)^3$, \sref{geomprepv4:prepared}, \sref{geomprepv4:hotDFtemperature},
\sref{geomprepv4:hotDFfuel}), and $|\phi''|\le NP_0^2(1+x)^3$ from the eigenvalue equation.
Hence $|(\lambda_*-\mathcal L_s)\phi|\le Na_sP_s^2P_0^2(1+x)^3$ pointwise, and, as $J\ge4$,
the left side of Definition~\ref{uc8:negligible} for $\phi$ is at most
$Na_sP_s^{H+2}P_0^2$ (no smallness of the tail is used). Multiplied by
$NP_0^{-H_0-H-7}$ this is below $\frac14P_0^{-H_0}(P_s/P_0)^{H+4}$.
\end{proof}

\subsection{Admissibility}
\begin{theorem}[Admissibility]
\label{rc9:admissible}
Assume {\rm(H1)--(H9)} and the cuts {\rm(K1)--(K4)}. For $\beta_0$ large and $\alpha$ in
the range \eqref{rc9:ranges}:
\begin{enumerate}
\item[(a)] \emph{Regularity and sign.} $D(\alpha)$ is smooth, even, compactly supported,
 $\|F_0\|_\infty\le C$, $\|T_0\|_\infty\le C\Theta_0$, and $F_0\ge0$, $T_0\ge0$. More
 precisely $\frac12f\le f+z_u\le2f$ for $\eta\le\eta_e$ and $z_u=0$ for $\eta\ge\eta_e$.
 The map $\alpha\mapsto D(\alpha)$ is continuous into $C^k_b(\mathbb R)^2$ for every $k$.
\item[(b)] \emph{Cold side} ($0\le x\le x_c$):
 $|z_v|\le\epsilon_*\Delta(1+d)$, $m_\nu|z_u'|\le\epsilon_*\mu P\Delta$,
 $m|z_v'|\le\epsilon_*\Delta$.
\item[(c)] \emph{Strip} ($|\eta|\le Z$): $|z|\le\epsilon_*\Delta$ and
 $|\partial_xz|\le N(a)\epsilon_*P\Delta$.
\item[(d)] \emph{Hot fuel.} On the domains of the absorbing-strip, exterior-fuel and
 hot-fuel-gradient theorems the initial scaled fuel equals $\chi(\lambda_0x)f(x)$.
\item[(e)] \emph{Hot temperature} ($x\ge x_Z$): $|z_v|\le N(a)\epsilon_*\Delta$,
 $|z_v'|\le N(a)\epsilon_*P\Delta$, and $|z_v'|\le N(a)\epsilon_*\Delta$ for
 $x\ge x_Z+1/(2a)$; $z_v=0$ for $x\ge X_c+1$.
\item[(f)] \emph{Augmented form.} $\ell V_0=0$, the gauge {\rm(H3)} holds at $s_0$ with
 $b=b_0(\alpha)$, $|b_0|\le[N(a)\epsilon_{\rm amp}+o(1)]\Delta$, and the conclusions of
 \cref{uc8:familylemma} hold: $U_0=\sum_i\alpha_i\phi_i+u_0$ with $u_0$, $Qu_0$
 negligible of order $H_0$, the form {\rm(I0)}, and \cref{uc8:initcoords}.
\item[(g)] \emph{Gaussian bounds.} $\|(1+x)Dz\|_{X^2}\le N(a)\epsilon_*\sqrt P\Delta$,
 $\sup_{[0,3]}|Dz|\le N(a)\epsilon_*P\Delta$, $\|z\|_{X^2}\le N(a)P\Delta$.
\end{enumerate}
Consequently every initial condition of the regional theorems listed in
Section~\ref{rc9:regional} holds for $D(\alpha)$, with initial polynomials
$N_{\rm in}=N(a)N_*(a)$, provided the barrier polynomial $M=N_\delta$ of
\sref{hottempv5:theorem} is chosen to dominate $N(a)N_*(a)$,
$N_{\rm bd}$ and the polynomial bound for $|c|/\Delta$.
The polynomial is fixed before increasing $\beta_0$.
\end{theorem}
\begin{proof}
(b), (c), (e) are Section~\ref{rc9:columns} multiplied by $|\alpha_i|$ and summed; the
cutoff $\varkappa_1$ acts only on $x\ge X_c$, where its derivative is bounded, and
$\varkappa_2$ acts only on the fuel component at $2Z_{\rm f}\le\eta\le2Z_{\rm f}+1$, inside
the strip and outside the cold and hot regions considered in (b), (e). In (e), for
$x\ge x_Z+1/(2a)$ the term $Pe^{-c_2P(x-x_Z)}$ of the summary of Section~\ref{rc9:columns}
is at most one, and the powers of $1+x\le2+X_c$ are absorbed in $N(a)$. In (c) the
derivative of $\varkappa_2$ in $x$ is of size $P$ and multiplies
$|\chi_{i,u}|\le C\theta_iP^{-H_0-H-12}$.

(d) By {\rm(K3)} the domains in question lie in $\eta\ge2Z_{\rm f}+2$, where $z_u=0$.

(a) Smoothness, evenness and compact support are clear ($z$ is even in $x$ because the
columns satisfy the Neumann condition and the equations are even); the continuity in
$\alpha$ holds because $z$ is linear in $\alpha$ and $h_0(\alpha)$ enters through the
smooth functions $\lambda_0$, $y_h$. By Corollary~\ref{rc9:relfour} with
$K_e=2K_{\rm f}+1$ (allowed by {\rm(K4)}),
$|z_u|\le\epsilon_*\Delta(1+\eta_e)f\le\frac12f$ for $\eta_0\le\eta\le\eta_e$, since
$\Delta\log P\to0$, and $|z_u|\le\epsilon_*\Delta f\le\frac12f$ for $\eta\le\eta_0$. Hence
$f+z_u\ge\frac12f>0$ where $z_u\ne0$, and $F_0\ge0$. For the temperature,
$y_h\ge-N(a)P$ on $x\le1$ and $y_h\ge-C-2\log(2+X_c)$ on $1\le x\le X_c+1$
(\sref{coldtrajv5:scalarcut}, proof), and $|z_v|\le N\epsilon_*\Delta P$ by (b), (c), (e)
and $d\le N(a)P$; so $\Theta_0+(y_h+z_v)/q_0\ge\Theta_0-N(a)P/q_0=\Theta_0-N(a)\ge\frac12\Theta_0$;
for $x\ge X_c+1$ the datum is that of Remark~\ref{rc9:phase}, which is nonnegative. The
bounds on the suprema follow in the same way from those of \sref{hottempv5:initialdata}.

(f) is \cref{uc8:familylemma}, with Lemma~\ref{rc9:negl} for the negligibility;
$|b_0|\le4\Delta_\flat+N|\alpha_{\rm f}|+NP^{-1}|\alpha_{\rm amp}|$ by $c_1=c_2=1$,
$|c_{\rm f}|\le N$, $|c_{\rm amp}|\le N/P$.

(g) Multiply \eqref{rc9:Dchi} by $|\alpha_i|$ and sum. The term with
$\varkappa_1'$ is supported on $[X_c,X_c+1]$, outside $[0,3]$, and its
weighted $X^2$ norm is at most $N(a)\epsilon_*\Delta P^{-X_c^2/2}$ by {\rm(K1)}.
The term with $\partial_x\varkappa_2$ is bounded by
$N(a)\epsilon_*\Delta P^{-H_0-H-11}$ on its fixed logarithmic strip by {\rm(K2)}.
These estimates give the first two bounds. For the third, $\|\chi_j\|_{X^2}\le N\sqrt P|c_j|$ by \cref{uc8:pin2} and
\cref{uc8:Fanorm}, $\|\chi_{\rm f}\|_{X^2}\le1+N\sqrt P$, and
$\|\chi_{\rm amp}\|_{X^2}\le N$ (\sref{filteredprepv6:chivalues}).

For the last assertion compare (a)--(e) with the list of Section~\ref{rc9:regional}: the
initial bounds required there are of the form (b), (c), (e) with a fixed polynomial in
place of $\epsilon_*$ or $N(a)\epsilon_*$ (on $[x_c,\zeta]$ and on $[b_h,x_Z]$, which lie
in the strip, (c) is used; there $m_\nu\le N\mu$, $m\le N/P$ and $d\ge0$), the initial
hot temperature inequalities require $|z_v|\le\delta_0=M\Delta_0$ on $b_h\le x\le X_c+1$,
and (d), with Remark~\ref{rc9:phase}, reduces the fuel conditions and everything beyond
$x=X_c+1$ to the comparison estimates for the base datum.
\end{proof}

\section{The regional theorems close on the tube}
\label{rc9:regional}

We establish property {\rm(R)} of Section~\ref{uc8:selection} by applying the regional comparison estimates successively on a chart interval. The table below records which bounds are required for each application.

Throughout, $(u,v)=Z$ is the raw field of the solution with datum $D(\alpha)$ in the
chart, $\mathcal F=f+u$, $\delta=M(a)\Delta$ with the barrier polynomial $M=N_\delta$, and
$[s_0,s_1]$ is a chart interval, $s_1\ge s_0$, on which the following \emph{tube inputs}
hold:
\begin{itemize}
\item[(TI1)] the chart gauge \sref{coldtrajv5:gauge}: $K\in[\frac12K_-,K_+]$,
 $0\le e\le N_g(a)\beta^{-p}$, $|b|+|h|+|c|\le N_g(a)\Delta$ (the compact interval for
 $K$ in the regional bounds is arbitrary; we use $[\frac12K_-,K_+]$, because $K$ decreases
 from $K_0\in[K_-,K_+]$ and stays above $\frac12K_0$);
\item[(TI2)] the strip bound $\sup_{I_M}|V|+a^{-1/4}\|\sqrt EV_u\|_X\le2\Delta$, where $I_M$
 is the observation strip of width $M$ from {\rm(K4)};
\item[(TI3)] the constraint $d=0$ and the modal budget $\sum_i|q_i|\le P\Delta$.
\end{itemize}
On $I_M$ the cutoff is one, so {\rm(TI2)} is a bound for the raw field $Z$ itself. Two facts
hold for every solution: $0\le\mathcal F\le C\beta$ (maximum principle for the physical
fuel, \sref{coldtrajv5:raw}) and $T\ge0$. The solution is classical, even, and bounded on
compact time intervals (Lemma~\ref{rc9:physical}).

\begin{center}\footnotesize
\renewcommand{\arraystretch}{1.25}\setlength{\tabcolsep}{4pt}
\begin{tabular}{@{}p{0.8cm}>{\raggedright\arraybackslash}p{4.25cm}>{\raggedright\arraybackslash}p{5.8cm}>{\raggedright\arraybackslash}p{4.7cm}@{}}
\hline
 & theorem & hypotheses and their source & conclusion used\\
\hline
(R1) & cold depth \sref{coldtrajv5:depth} & gauge: (TI1); $|v(s,\zeta)|\le N\Delta$: (TI2);
 $|v(s_0,x)|\le N\Delta_0(1+d)$: Thm.~\ref{rc9:admissible}(b),(c) & $|v|\le N\Delta(1+d)$,
 $|\mathfrak R|\le P^{-J}$ on $[0,\zeta]$\\
(R2) & strip gradient \sref{coldgradv5:strip} & $\sup_{I_{\rm out}}|(u,v)|\le N\Delta$: (TI2);
 $\sup_{I_{\rm out}}|\partial_x(u,v)(s_0)|\le NP_0\Delta_0$: Thm.~\ref{rc9:admissible}(c) &
 $\sup_{I_{\rm in}}|\partial_x(u,v)|\le NP\Delta$\\
(R3) & cold gradients \sref{coldgradv5:physical} & (R1); derivative trace at $\zeta$: (R2);
 $\sup m_\nu|u_x(s_0)|\le N\mu P\Delta$, $\sup m|v_x(s_0)|\le N\Delta$:
 Thm.~\ref{rc9:admissible}(b),(c) & \sref{coldgradv5:physicalpoint},
 \sref{coldgradv5:physicalmass}\\
(R4) & absorbing strip \sref{hotstripv5:comparison} & $v\ge-1$ on the hot strip by (TI2),
 $0\le\mathcal F(s_0)\le N_{\rm in}f$ there: Thm.~\ref{rc9:admissible}(d) &
 $\mathcal F\le\frac12P^{-J_f-5}$ on the interior strip chosen in (K3)\\
(R5) & exterior fuel \sref{hotfuelv5:theorem}, \sref{hotfuelv5:initial} & inner data
 $\mathcal F(s,b_h)\le\overline F(s,b_h)$: (R4) with $J=J_f+5$; initial
 $\mathcal F(s_0)\le N_{\rm in}f$: Thm.~\ref{rc9:admissible}(d) &
 $0\le\mathcal F\le\overline F$ on $[b_h,X_e]$\\
(R6) & hot temperature \sref{hotflatv5:comparison}, \sref{hottempv5:theorem},
 \sref{hottempv5:reserve} & fuel input: (R5); $|v(s,b_h)|\le N\Delta$: (TI2); initial
 $T\le\overline T$, $v\ge V_-$: Thm.~\ref{rc9:admissible}(c),(e) and
 \sref{hottempv5:initialdata}; far initial condition \sref{hotflatv5:initial}:
 \sref{hottempv5:initialdata}; the cap also uses (R1) & $-C\delta(x/b_h)^{1/2}\le v\le2\delta$
 on $[b_h,4\Xi]$; $T\le\overline T$; $0\le T\le C\Theta$ on $\mathbb R$\\
(R7) & hot temperature gradients \sref{hottempgradv5:theorem} & (R6); initial Lipschitz
 bounds \sref{hottempgradv5:initialnear}, \sref{hottempgradv5:initialfar}:
 Thm.~\ref{rc9:admissible}(c),(e) and \sref{hottempgradv5:initialdata} &
 \sref{hottempgradv5:near}, \sref{hottempgradv5:far}\\
(R8) & hot fuel gradients \sref{hotfuelgradv5:theorem}, \sref{hotfuelgradv5:prepared} &
 \sref{hotfuelgradv5:value}: (R5); \sref{hotfuelgradv5:potential}: (R6); initial gradient:
 Thm.~\ref{rc9:admissible}(d) and \sref{hotfuelgradv5:initial} &
 \sref{hotfuelgradv5:barriergradient}--\sref{hotfuelgradv5:compensated}, prepared fuel
 tail\\
(R9) & raw preparation \sref{rawprepv5:theorem} & (R1)--(R8); strip values: (TI2) &
 \sref{rawprepv5:prepared}--\sref{rawprepv5:envelope}\\
(R10) & transfer to the filtered field \sref{filteredprepv6:rawreserve},
 \sref{filteredprepv6:theorem}; cutoff residual \sref{cutresv6:small},
 \cref{fimiv7:cutprepared} & (R9); phase and defect budgets: (TI1), (TI3) & $V$, $W$, $DW$
 bounds; $\|\mathcal I_{\rm cut}\|_{\mathcal G}\le P^{-H'}$\\
\hline
\end{tabular}
\end{center}

\begin{theorem}[Regional closure]
\label{rc9:closure}
Let $D(\alpha)$ be a datum of the family \eqref{rc9:datum} with $\alpha$ in the range
\eqref{rc9:ranges}, the cuts being ordered as in {\rm(K1)--(K4)}. Then there are polynomials
$C_D,C_P,C_G$ (and the polynomials implicit in {\rm(H2)}, {\rm(N1)--(N5)} of Part~\ref{evo:formulation}),
depending only on $N_g$, on $N_*$ and on the fixed cuts, such that for $\beta_0$ large and
every chart interval $[s_0,s_1]$ on which {\rm(TI1)--(TI3)} hold, the conclusions
{\rm(R1)--(R10)} hold on $[s_0,s_1]$. In particular the regional hypotheses {\rm(H2)} and
the inputs {\rm(N1)--(N5)} of Part~\ref{evo:formulation} hold, the envelope condition of
\cref{fimiv7:cutprepared} holds, and so do the tube bounds {\rm(T1)}, {\rm(T3)},
{\rm(T3$^+$)}, {\rm(T9)} of Part~\ref{evo:bounds} with the constants $C_D,C_P,C_G$.
\end{theorem}
\begin{proof}
The table is read from top to bottom; each hypothesis of a theorem is either one of
{\rm(TI1)--(TI3)}, a universal fact, an initial condition supplied by
Theorem~\ref{rc9:admissible} and Remark~\ref{rc9:phase}, or the conclusion of an earlier
line. The constants of each theorem depend on those of its inputs, hence only on
$N_g$, on the initial polynomials $N_{\rm in}=N(a)N_*(a)$ and $M$, and on the cuts; none
depends on $s_1$, because each theorem asserts this. We give details of the bounds used below.

\emph{The order of the cuts.} By {\rm(K3)}, {\rm(K4)} the strips of (R2), (R4) and the
cuts $\zeta$, $b_h$, $b_g$ and the hot gradient cuts lie in $I_M$ with the logarithmic
margins required by \sref{coldgradv5:strip} and \sref{rawprepv5:theorem}; the proof of
\sref{rawprepv5:theorem} records that one common ordered choice exists and that the
cuts may be enlarged.

\emph{The link (R4)$\to$(R5).} Here the order of the barrier is the suppression order
$J_f$ of the hot fuel theorems (not the order $J=J_{\rm sp}$ of the prepared norm):
$\overline F(s,b_h)=C_*a\delta^2P^{-J_f}E_0(b_h)^{-1}$
(\sref{hotfuelv5:barrier}) and $E_0\le CP^2$ (\sref{hotfuelv5:Hrange}), so
$\overline F(s,b_h)\ge ca\beta^{2-2p}P^{-J_f-2}$, which exceeds $P^{-J_f-5}$ because $p<\frac52$ (and here $p<\frac32$);
\sref{hotstripv5:comparison} with $J=J_f+5$ gives $\mathcal F(s,b_h)\le\frac12P^{-J_f-5}$ for all
$s\ge s_0$, the cut $b_h$ lying between the interior cuts $x_{k_1}$, $x_{k_2}$.

\emph{The initial conditions of (R6), (R7).} $V_+(s_0,x)=\delta_0\{2-(b_h/x)^{1/2}\}\ge\delta_0$
and $V_-=-C_-\delta_0(x/b_h)^{1/2}\le-\delta_0$, so
$|z_v|\le N(a)\epsilon_*\Delta_0\le\delta_0$ on $b_h\le x\le X_c+1$ gives
$V_-\le v(s_0)\le V_+$ there, i.e. $T(\tau_0)\le\overline T$ on that region; beyond
$X_c+1$ the datum is that of Remark~\ref{rc9:phase}. The Lipschitz bounds are
$|z_v'|\le N\epsilon_*P\Delta$ on $[b_h,b_h+3/a]$ and $|z_v'|\le N\epsilon_*\Delta$ for
$x\ge b_h+1/a$, since $x_Z-b_h\le CZ/P<1/(2a)$.

\emph{Physical radii for (R8).} Apply (R5) through physical radius $8R$.
In \eqref{hotfuelgradv5:buffers} take $b_0=b_h$, $b_1=b_g$, $R_e=4R$ and $R_g=3R$.
On the input interval through $4R$, (R6) gives $v\le2\delta$, and hence
$\mathcal A=E_0G(v)\le C E_0\le CP^2$ as required by
\sref{hotfuelgradv5:potential}. The gradient output through $3R$ covers
the full support of the cutoff and of its derivative through $2R$.
The gap of $R$ between the input and output radii is fixed in physical space.

\emph{The tail bound {\rm(T3$^+$)}.} With $d=0$, $W=V-\sum_{i'}q_{i'}\chi_{i'}$ and
$R=W+kF_a$ (\sref{filteredprepv6:identity}). Let $x\ge x(K_{\rm in})$, where the hot cut of the
prepared norm is beyond $b_h$ (as in \sref{rawprepv5:theorem}).
On $x(K_{\rm in})\le x\le2R/\lambda$ we have
$|V_u|\le\chi_s(\mathcal F+f)\le2\overline F
\le N\delta^2P^{-J_f-2}(1+x)^{3/2}$ by (R5) and
\sref{hotfuelgradv5:referencesubtraction}, with $J_f\ge H$.
On $x>2R/\lambda$ the cutoff gives $V_u=0$. On the entire tail,
$|q_{i'}||\chi_{i',u}|\le P\Delta\cdot NP^{-H}(1+x)^{1/2}$ by {\rm(TI3)},
\sref{centralspacev4:hot} and the hot suppression of $F_{a,u}$. The constraint gives
$|k|\le |b|+\sum_{i'}|c_{i'}q_{i'}|\le N(a)\Delta$ by
{\rm(TI1)}, {\rm(TI3)} and $|c_{i'}|\le N(a)/P$. Hence
$|k||F_{a,u}|\le N\Delta P^{-H}(1+x)$. As $J\ge4$, this is {\rm(T3$^+$)}.

The remaining assertions: {\rm(H2)} of Part~\ref{evo:formulation} is the collection of the hypotheses of
\sref{rawprepv5:theorem} and the cap \sref{hottempv5:reserve}; {\rm(N1)} is (R1), (R3);
{\rm(N2)} is {\rm(TI2)}; {\rm(N3)} is (R5), (R6) and \sref{hotfuelgradv5:referencesubtraction};
{\rm(N4)}, {\rm(N5)} are profile facts together with (R1). The envelope condition of
\cref{fimiv7:cutprepared} is that the hot fuel gradient on the annulus is bounded by a
fixed power of $P$ times $(1+x)^{m_1}$ with $m_1<J+1$; the proof of
\sref{rawprepv5:theorem} gives $m_1=\frac52$. {\rm(T1)}, {\rm(T3)} are
\sref{filteredprepv6:transfer}, \sref{filteredprepv6:transferenvelope},
\sref{filteredprepv6:valueenvelope} with $\mathfrak B\le2$ by {\rm(TI3)} (for $R=W+kF_a$
use $|k||F_a|\le N\Delta P(1+x)$). {\rm(T9)}: on $[0,x_c]\subset[0,\zeta]$ the first line of
\cref{uc8:T9} is \sref{coldgradv5:physicalpoint}; on $[x_c,\zeta]$ the same bound gives
$|DV|\le NP\Delta$, because $\mu/m_\nu\le N$ and $1/m\le NP$ there; beyond $\zeta$ the
second line is \sref{rawprepv5:ordinary}, \sref{rawprepv5:envelope}.
\end{proof}

\section{Local theory in the chart}
\label{rc9:local}

Property {\rm(S)} of Section~\ref{uc8:selection} concerns the existence, uniqueness and
continuous dependence of the chart trajectory, and the continuity of the tube quantities.
We use the physical flow and the parameter dependence of the spectral
projections to solve the gauge constraint for $h$. The derivative
\eqref{rc9:dhG} includes the far cutoff term isolated in \eqref{rc9:phaseeq}.

\subsection{The physical flow}
\begin{lemma}[The physical solution and its dependence on the data]
\label{rc9:physical}
Let $\rho>3$ be real, $\nu>0$, and $(F_0,T_0)\in C_c^\infty(\mathbb R)^2$ be even
and nonnegative. Write $BUC^j$ for the space of functions with bounded uniformly
continuous derivatives through order $j$ on $\mathbb R$ and $BUC=BUC^0$.
There exist $\tau_{\max}\in(0,\infty]$ and a unique maximal classical solution
\[
 U=(F,T)\in C([0,\tau_{\max});(BUC^2)^2)
       \cap C^1([0,\tau_{\max});BUC\times BUC)
\]
of
\[
 F_\tau=\nu F_{XX}-Fe^{T^\rho},\qquad T_\tau=T_{XX}+Fe^{T^\rho},\qquad(F,T)(0)=(F_0,T_0).
\]
It is even and locally smooth for $\tau>0$. Moreover $0\le F\le\|F_0\|_\infty$, $T\ge0$,
and if $\tau_{\max}<\infty$ then
$\sup_{\tau<\tau_{\max}}\|T(\tau)\|_\infty=\infty$. If the data depend continuously, in
$C_b^4(\mathbb R)^2$, on a parameter $\theta$ in a metric space $\mathcal Q$, then
$\{(\tau,\theta):\tau<\tau_{\max}(\theta)\}$ is open in $[0,\infty)\times\mathcal Q$ (that is,
$\tau_{\max}$ is lower semicontinuous), and $(F,T)$, $\partial_X(F,T)$, $\partial_X^2(F,T)$,
$\partial_\tau(F,T)$ are continuous functions of $(\tau,X,\theta)$ on it, uniformly in
$X$.
\end{lemma}
\begin{proof}
Extend the rate to $\mathbb R$ by $G(v)=\exp((v_+)^\rho)$. Since $\rho>3$,
$\mathcal R(U)=(-FG(T),FG(T))$ is $C^3$ as a function of $(F,T)$.
The identities
\[
 \partial_X\mathcal R(U)=D\mathcal R(U)U_X,\qquad
 \partial_X^2\mathcal R(U)=D\mathcal R(U)U_{XX}+D^2\mathcal R(U)[U_X,U_X]
\]
give local Lipschitz continuity of the substitution map on $(BUC^2)^2$.
The heat semigroups of diffusivities $\nu$ and $1$ are strongly continuous
there and commute with spatial differentiation. The contraction argument for
the integral equation gives local existence, uniqueness and continuous
dependence in this space \cite[Ch.~6]{Pazy}, \cite[Ch.~3]{Henry}.
The equation gives the asserted time regularity, including the right derivative
at zero. Iterating the local argument along a compact time interval proves the
assertions on the domain of existence and dependence on $\theta$.

On any finite interval on which $U$ is bounded, the differentiated integral
equations and Gronwall's inequality bound $U_X$ first and then $U_{XX}$,
since the quadratic term in the second identity is now bounded.
Thus boundedness of $U$ suffices for continuation. Uniqueness gives evenness.
Comparison in the fuel equation gives $0\le F\le\|F_0\|_\infty$, and Duhamel's
formula gives $T\ge0$. For nonzero data the strict positivity of the heat kernel
gives $T(\tau,X)>0$ for $\tau>0$ even if $T_0$ vanishes identically, since then
$F_0$ is nonzero. Interior parabolic regularity now gives local smoothness.
The zero datum gives the zero solution.
\end{proof}

\subsection{Regularity of the profile objects in the parameter}
\begin{lemma}[$C^1$ dependence]
\label{rc9:reg}
Let $I$ be a compact interval of sufficiently large parameters.
\begin{enumerate}
\item[(a)] $a$, $\mu$, $P=P_b$ are $C^1$ on $I$, and $\dot a>0$.
\item[(b)] $(\beta,x)\mapsto(f,f',w_0,w_0')$ is continuous on $I\times[0,\infty)$ together
 with its derivative in $\beta$. There is $C_I$ with
 $|F_{a,\beta}(x)|+|\dot F_{a,\beta}(x)|\le C_I(1+x)^3$; hence $\beta\mapsto F_{a,\beta}$ is $C^1$
 into $L^2(e^{-a_*x^2/2}dx)^2$ for every $a_*>0$, and $\beta\mapsto E_\beta$ is $C^1$ into
 $L^\infty$.
\item[(c)] Let $\beta_0\in I$, and let $\mathcal H_0=L^2(e^{-a(\beta_0)x^2/2}dx)^2$,
 $\mathcal D_0$ be the fixed spaces of \sref{ampparamv4:domain}. For each
 $i\in\{s,{\rm amp},1,2,{\rm f}\}$ there are a neighbourhood $I_0$ of $\beta_0$ and a
 $C^1$ map $\beta\mapsto\Pi^0_{i,\beta}\in\mathcal B(\mathcal H_0,\mathcal D_0)$ such that, for
 $\beta\in I_0$ and $U\in\mathcal H_0\cap X_\beta^2$, $\Pi^0_{i,\beta}U=\Pi_{i,\beta}U$, the Riesz
 projection of $\mathcal L_\beta$ on $X_\beta^2$ for $\lambda_i(\beta)$. The eigenvalues
 $\lambda_i$ are $C^1$, and the eigenfunctions
 $\Pi^0_{i,\beta}\phi_{i,\beta_0}$ are bounded by $C(1+x)$, with their first derivatives,
 uniformly for $\beta\in I_0$.
\item[(d)] For $Y$ continuous on a neighborhood of the pin supports for $\beta\in I$, $\beta\mapsto\ell_\beta Y$ is $C^1$, and
 $(\beta,Y)\mapsto\ell_\beta Y$ is $C^1$ on $I\times C([\frac12,2])^2$.
\end{enumerate}
\end{lemma}
\begin{proof}
(a) is \sref{assemblev3:parameter-scalars} and the $C^1$ statement of
\sref{assemblev3:theorem}.

(b) The profile solves $\nu f''-axf'+(\mu-e^{w})f=0$, $w''-axw'+Le^wf-2a=0$ with
$f(0)=\beta\nu$, $f'(0)=w'(0)=0$, and it is $C^1$ in $\beta$ at every fixed $x$
(\sref{assemblev3:theorem}); in particular $w_0(0)$, like $a$ and $\mu$, is a $C^1$
function of $\beta$. The solution of this initial value problem is a smooth function of
$x$, of the coefficients $(a,\mu)$ and of the initial values on its domain of existence;
composition gives the first assertion. $|F_a|\le N(a)P(1+x)$ is {\rm(H9)}, and
$\dot F_a=DG-(\dot a/2a)DF_a$ with $\sup_{[0,3]}(|DG|+|DF_a|)\le N(a)P^2$
(\sref{geomprepv4:prepared}) and the hot envelopes \sref{geomprepv4:hotDG},
\sref{geomprepv4:hotDFfuel}, \sref{geomprepv4:hotDFtemperature}; $N(a)$ and $P$ are
bounded on $I$. With the pointwise continuity of $\dot F_{a,\beta}$ and dominated
convergence, $\beta\mapsto\dot F_{a,\beta}$ is continuous into the Gaussian space, and
$F_{a,\beta'}-F_{a,\beta}=\int_\beta^{\beta'}\dot F_{a,b}\,db/b$. The statement for $E$ is in
\sref{assemblev3:theorem}.

(c) For $i\in\{s,{\rm amp}\}$ the fixed-domain branches are identified
in \sref{ampparamv4:domain}. The argument on the intersection of
the two spaces below also applies to these branches. Let
$i\in\{1,2,{\rm f}\}$ and $\lambda^0=\lambda_i(\beta_0)$, an isolated algebraically simple
eigenvalue of $\mathcal L_{\beta_0}$ on $\mathcal H_0=X_{\beta_0}^2$ (\sref{frozenallv4:five}),
with domain $\mathcal D_0$ (\sref{ampparamv4:domain}). Let $\Gamma$ be a circle about
$\lambda^0$ of radius $r\le a(\beta_0)/10$ containing no other spectrum, and
$R_0(z)=(z-\mathcal L_{\beta_0})^{-1}\in\mathcal B(\mathcal H_0,\mathcal D_0)$, bounded on
$\Gamma$. By \sref{ampparamv4:domain}, $\beta\mapsto\mathcal L_\beta$ is $C^1$ into
$\mathcal B(\mathcal D_0,\mathcal H_0)$; so for $\beta$ near $\beta_0$ the operators
$I-(\mathcal L_\beta-\mathcal L_{\beta_0})R_0(z)$ are invertible on $\mathcal H_0$ uniformly on
$\Gamma$, $\Gamma$ lies in the resolvent set of the realization of $\mathcal L_\beta$ on
$\mathcal H_0$,
$R_\beta(z)=R_0(z)[I-(\mathcal L_\beta-\mathcal L_{\beta_0})R_0(z)]^{-1}$ is $C^1$ in $\beta$ with
values in $\mathcal B(\mathcal H_0,\mathcal D_0)$ uniformly on $\Gamma$, and
$\Pi^0_{i,\beta}:=(2\pi i)^{-1}\oint_\Gamma R_\beta(z)\,dz$ is a $C^1$ family of projections
of rank one. Then $\phi:=\Pi^0_{i,\beta}\phi_{i,\beta_0}\ne0$ is a real eigenfunction of the
realization on $\mathcal H_0$, with a real eigenvalue $\lambda(\beta)$ inside $\Gamma$, and
$\lambda(\beta)=\psi_{i,\beta_0}(\mathcal L_\beta\phi)/\psi_{i,\beta_0}(\phi)$ is $C^1$.

\emph{Identification.} Write $\mathcal D_\beta$ for the domain of $\mathcal L_\beta$ on
$X_\beta^2$; it is $\mathcal D_0$ with $a(\beta)$ in place of $a(\beta_0)$. Multiplication
by $e^{-cx^2}$, $c\ge0$, preserves $\{g\in H^2:x^2g\in L^2\}$ (there $xg'\in L^2$, by the
inequality in the proof of \sref{ampparamv4:domain}); hence
$\mathcal D_0\subset\mathcal D_\beta$ if $a(\beta)\ge a(\beta_0)$ and
$\mathcal D_\beta\subset\mathcal D_0$ otherwise. We claim $\phi\in\mathcal D_\beta$. If
$a(\beta)\ge a(\beta_0)$ this is the inclusion. If $a(\beta)<a(\beta_0)$, then by
Lemma~\ref{rc9:apriori} in $\mathcal H_0$, $\phi$ and $\phi'$ are
$O(e^{a(\beta_0)(x+1)^2/4})$, which is $O(e^{\frac38a(\beta)x^2})$ for $\beta$ near $\beta_0$;
the argument of Proposition~\ref{rc9:Qfree}(i) (which uses only that $\lambda(\beta)\ge
a/8$ is real, that $(\lambda(\beta)-\mathcal L_\beta)\phi=0$, and this growth bound; the
integrability and limit statements for the fluxes hold because $a(\beta_0)<2a(\beta)$)
gives $|\phi|+|\phi'|\le C(1+x)$ on the hot side, and then $\phi\in\mathcal D_\beta$ by the
equation. In both cases $\lambda(\beta)$ is an eigenvalue of $\mathcal L_\beta$ on
$X_\beta^2$ within $r$ of $\lambda_i(\beta_0)$; by \sref{frozenallv4:five} and the
separation of the five windows, it is $\lambda_i(\beta)$, which is therefore the only
point of the spectrum of $\mathcal L_\beta$ on $X_\beta^2$ inside or on $\Gamma$. Finally let
$U\in\mathcal H_0\cap X_\beta^2$ and $z\in\Gamma$. The two resolvent solutions
$Y_0\in\mathcal D_0$ and $Y_X\in\mathcal D_\beta$ of $(z-\mathcal L_\beta)Y=U$ coincide: one of
them lies in the smaller of the two domains, hence in the other, where the solution is
unique. Integration over $\Gamma$ gives $\Pi^0_{i,\beta}U=\Pi_{i,\beta}U$.
For each central branch, use the same argument on the individual
contour of \sref{ampparamv4:domain}, taken in the open half-plane
containing its base eigenvalue.

To transfer the pointwise bounds, write
$\Pi^0_{i,\beta}\phi_{i,\beta_0}=t_\beta\phi_{i,\beta}$
with the normalized column on the right. For a frame column,
$t_\beta=\ell_\beta\Pi^0_{i,\beta}\phi_{i,\beta_0}\to1$
by local $C^1$ convergence and the pin formula below.
For the fast column, \eqref{uc8:fastcolbounds} gives
$|\phi_{{\rm f},\beta}|+|\phi_{{\rm f},\beta}'|\le C_{I_0}(1+x)$
on a sufficiently small parameter interval. Consequently
\[
 \left|\|\phi_{{\rm f},\beta}\|_{\mathcal H_0}^2-1\right|
 \le C_{I_0}\int_0^\infty(1+x)^2
         |m_{\beta_0}(x)-m_\beta(x)|\,dx=o(1).
\]
Since the projected vector converges in $\mathcal H_0$ to the base unit
vector, $|t_\beta|\to1$. The bounds for the projected columns and their
first derivatives now follow from \cref{uc8:pinned,uc8:fastcol}
and local convergence in $C^1$. For the central columns use
\sref{ampparamv4:domain}, the normalization in \cref{weakgaugev4:theorem}
and the hot flux bounds in \cref{centralspacev4:hot}.

(d) $\ell_\beta Y=I_\omega(Y)/I_\omega(F_a)$ with
$I_\omega(Y)=\int\omega(c_0+P(x-1))Y_v\,dx$ (\sref{highv4:coefficients}); differentiate
under the integral and use (a), (b) and $|I_\omega(F_a)|\ge|d_0|/2$.
\end{proof}

This proves the differentiability of the frame and fast eigentriples used in Parts~\ref{evo:formulation} and~\ref{evo:bounds}. The normalizations are $C^1$ as well: $c_j=\ell\phi_j=1$ for the
frame columns, $\phi_{{\rm amp},u}(0)=1$ (\sref{ampparamv4:domain}), and
$\|\phi_{\rm f}\|_{X_\beta^2}=1$, where
$\beta\mapsto\|\Pi^0_{{\rm f},\beta}\phi_{{\rm f},\beta_0}\|_{X_\beta^2}^2$ is $C^1$ by the uniform
polynomial bounds, the $C^1$ dependence in $\mathcal D_0$, and dominated convergence
(for $a(\beta)<a(\beta_0)$ the pairing of a polynomially bounded function with an element
of $\mathcal H_0$ against $e^{-a(\beta)x^2/2}$ converges because $2a(\beta)>a(\beta_0)$).

\subsection{The gauge constraint and the chart trajectory}
Fix $\beta_0$ large, $K_0\in[K_-,K_+]$, and $\theta$ in the cube $\mathcal Q=[-1,1]^4$ of
\cref{uc8:theta}; let $(F,T)$ be the solution of Lemma~\ref{rc9:physical} with datum
$D(\alpha(\theta))$, and $\tau_{\max}=\tau_{\max}(\theta)$.
Choose $\beta_{\rm ch}$ above the threshold of the frozen theory so that, for all
$\beta\ge\beta_{\rm ch}$ and $K\in[K_-/4,2K_+]$, one has
\[
 pB\ge2\dot{\mathcal W},\qquad pB\mu\le a,\qquad B=(\beta/(\rho K))^p .
\]
Such a choice is uniform in this interval: $B\asymp\beta^p$,
$\dot{\mathcal W}=2+2/\log\beta$, and
$B\mu/a\le N(a)\beta^{p-L}\to0$ by \eqref{assemblev3:mu} and $p<L$.
Increase $\beta_{\rm ch}$ further so that the integral of the upper bound in
\eqref{fimiv7:Kbeta} over $[\beta_{\rm ch},\infty)$ against $d\log\beta$ is less than
$\log 2$, uniformly for $K\in[K_-/4,2K_+]$.
This is possible since $p<L$. Take $\beta_0>\beta_{\rm ch}$. For
\[
 y=(\beta,K,h,k,\tau)\in\mathcal U_\theta:=(\beta_{\rm ch},\infty)\times(\tfrac14K_0,2K_0)\times(-\tfrac14,\tfrac14)
 \times\mathbb R\times[0,\tau_{\max})
\]
put $q=\beta/K$,
$\Theta=(\beta/(\rho K))^{1/(\rho-1)}$, $B=\Theta^\rho$,
$\lambda=\exp\{\frac12(\mathcal W(\beta)-B)+h\}$, $A=e^{2h}$, $b=\frac12(A-1)$, and
\begin{gather*}
 Z_u(x)=\frac qLF(\tau,\lambda x)-f_\beta(x),\qquad
 Z_v(x)=q\,[T(\tau,\lambda x)-\Theta]-w_{0,\beta}(x)+\mathcal W(\beta)+2h,\\
 V=\chi(\lambda x)Z,\qquad U=V+bF_{a,\beta},\qquad R=U-\Pi_\beta U,\qquad W=R-kF_{a,\beta},
\end{gather*}
with $\Pi=\Pi_s+\Pi_{\rm amp}$. Since $\sum_ic_i\psi_i(U)=\ell(\Pi U)$, the defect of
\sref{filteredprepv6:compatibility} is
\begin{equation}\label{rc9:G}
 d=G(y):=b-k-\ell_\beta(\Pi_\beta U).
\end{equation}
The velocities of the chart are
\[
 \Phi_\beta=\beta e,\quad e=A\,\frac{2a-pB\mu}{pB-\dot{\mathcal W}},\qquad
 \Phi_K=-A\mu K,\qquad\Phi_k=P\,[\ell_\beta R-k],\qquad\Phi_\tau=\lambda^2 .
\]
A \emph{chart trajectory} on an interval $J\ni s_0$ is a $C^1$ curve $y:J\to\mathcal U_\theta$
with
\[
 (\beta,K,k,\tau)'=(\Phi_\beta,\Phi_K,\Phi_k,\Phi_\tau)(y),\qquad G(y)=0,\qquad
 \partial_hG(y)>0\quad\text{on }J,
\]
and $y(s_0)=y_0(\theta):=(\beta_0,K_0,h_0(\alpha),\ell R(s_0),0)$, $\alpha=\alpha(\theta)$. By
Theorem~\ref{rc9:admissible}(f), $G(y_0)=-\ell V_0=0$.

\begin{proposition}[The chart trajectory]
\label{rc9:chart}
\begin{enumerate}
\item[(a)] $G$ and $\Phi$ are $C^1$ on $\mathcal U_\theta$ (one-sided at $\tau=0$), and they
 and their first derivatives in $y$ are continuous in $(y,\theta)$. Moreover
 \begin{equation}\label{rc9:dhG}
  \partial_hG=A+\sigma(DV)-2b\,\sigma(F_a)-\sigma\bigl((1-\chi(\lambda\,\cdot))F_a\bigr),
  \qquad\sigma:=\ell\,\Pi=\sum_ic_i\psi_i .
 \end{equation}
\item[(b)] There is a unique maximal chart trajectory $y(\cdot;\theta)$, defined on
 $[s_0,s_{\max}(\theta))$.
\item[(c)] Along it, $c:=2ab-h'$ and the functions above satisfy the chart identities of
 \sref{coldtrajv5:raw}, $Z$ is the raw field, {\rm(H3)} of Part~\ref{evo:formulation} holds (constraint $d=0$,
 filter equation, matched initial value), and
 \begin{equation}\label{rc9:phaseeq}
  h'\,\partial_hG=\mathfrak h^0,
 \end{equation}
 where $\mathfrak h^0$ is the right side $\mathfrak h$ of \cref{fimiv7:hs} with
 $\mathcal I_{\rm cut}$ replaced by $\mathcal I^0_{\rm cut}:=\mathcal I_{\rm cut}+c\,(1-\chi_s)F_a$
 (which does not contain $c$) and $2ab\,\sigma(DV)$ replaced by
 $2ab\,[\sigma(DV)-\sigma((1-\chi_s)F_a)]$.
\item[(d)] If $s_1<\infty$ and, on $[s_0,s_1)\subset[s_0,s_{\max})$: $\beta\le\bar\beta$,
 $|h|\le\frac18$, $|k|\le1$, $\partial_hG\ge\frac14$ and
 $\sup_{s<s_1}\|T(\tau(s))\|_\infty<\infty$, then $s_{\max}(\theta)>s_1$.
\item[(e)] $\mathcal D:=\{(s,\theta):\theta\in\mathcal Q,\ s_0\le s<s_{\max}(\theta)\}$ is
 relatively open in $[s_0,\infty)\times\mathcal Q$, and $(s,\theta)\mapsto(y,y')(s;\theta)$ is
 continuous on $\mathcal D$.
\end{enumerate}
\end{proposition}
\begin{proof}
(a) The scalars $q,\Theta,B,\lambda,e$ are smooth functions of $(\beta,K,h)$ and of
$a,\mu,P$, hence $C^1$ by Lemma~\ref{rc9:reg}(a) ($pB\ne\dot{\mathcal W}$ for large
$\beta$). The field $V$ is supported in $x\le2R/\lambda$; by Lemma~\ref{rc9:physical}
and Lemma~\ref{rc9:reg}(b), $(y,\theta)\mapsto V$ is continuous into $C([0,x_*])^2$ for
any $x_*$ beyond the supports, and $C^1$ in $y$ with derivatives continuous in
$(y,\theta)$; the derivative in $h$ is computed from $\partial_h\lambda=\lambda$:
\[
 \partial_hZ=-DZ-F_a,\qquad\partial_h[\chi(\lambda x)]=-D[\chi(\lambda\,\cdot)],\qquad
 \partial_hV=-DV-\chi(\lambda\,\cdot)F_a .
\]
(For the fuel, $\partial_h[\frac qLF(\tau,\lambda x)]=x\partial_x(Z_u+f)$ and $Df=F_{a,u}$;
for the temperature, $\partial_h[qT(\tau,\lambda x)]+2=x\partial_x(Z_v+w_0)+2=-DZ_v-F_{a,v}$.)
Near a base point $\beta_0'$, $V$ and $F_a$ belong to $\mathcal H_0\cap X_\beta^2$, so
$\Pi_\beta U=\Pi^0_\beta V+b\,\Pi^0_\beta F_{a,\beta}$, and by Lemma~\ref{rc9:reg}(b)--(d) the maps
$(y,\theta)\mapsto\Pi_\beta U\in\mathcal D_0\subset C^1_{\rm loc}$, $\ell_\beta(\Pi_\beta U)$,
$\ell_\beta U$ have the stated regularity. Then
$\partial_hU=-DV+(1-\chi)F_a+2bF_a$ and
$\partial_hG=A-\sigma(\partial_hU)$ give \eqref{rc9:dhG}. At $\tau=0$ the functions are
extended to $\tau<0$ by $G(\cdot,\tau):=2G(\cdot,0)-G(\cdot,-\tau)$, and likewise
$\Phi$; the extension is $C^1$ and is irrelevant for trajectories because
$\Phi_\tau>0$.

(b) First apply \eqref{rc9:dhG} at the given datum.
By \cref{rc9:admissible}(f),(g), $b_0=o(1)$ and
$\|Dz\|_{X^2}\le N(a)\epsilon_*\sqrt P\Delta$.
We have $V_0=z+V_{\rm base}$. The latter summand is supported on
$[\Xi_0,2\Xi_0]$, where it and its first derivative are bounded by
$e^{CB_0}$ and $\log\Xi_0=B_0/2+O(a_0)$, as in the proof of
\cref{rc9:negl}. Thus $\|DV_{\rm base}\|_{X^2}\le P^{-H_0}$
by Gaussian integration. Since $\|\sigma\|\le N(a)/P$,
\[
 |\sigma(DV_0)|\le N(a)\bigl(\epsilon_*\Delta/\sqrt P+P^{-H_0-1}\bigr)=o(1).
\]
Also $|\sigma(F_a)|\le N(a)\mu$ by \cref{uc8:pairprofile}, and the Gaussian tail
of $(1-\chi(\lambda_0\,\cdot))F_a$ gives $|\sigma((1-\chi)F_a)|=o(1)$.
Hence $\partial_hG(y_0)=1+o(1)>1/2$ uniformly on the initial cube.
These estimates use only the prescribed datum.

Let $y_*$ be a point with $G(y_*)=0$, $\partial_hG(y_*)>0$. By the implicit function
theorem there are a neighbourhood $\mathcal V$ of $y_*$ and a $C^1$ function $H$ with
$\{G=0\}\cap\mathcal V=\{h=H(\beta,K,k,\tau)\}$. In $\mathcal V$ a curve is a chart
trajectory if and only if $(\beta,K,k,\tau)$ solves the differential equation with the
$C^1$ right side $\Phi(\beta,K,H,k,\tau)$ and $h=H$. Local existence and uniqueness
follow from the Picard--Lindel\"of theorem; two trajectories on a common interval
coincide, because the set where they agree is closed, contains $s_0$, and is open by
the local statement. The maximal trajectory is the union of all trajectories.

(c) $\tau'=\lambda^2$ and the formulas for $\beta'$, $K'$ give $q'/q=e+A\mu=\epsilon$,
$B'-\mathcal W'=2aA$ (the computation in the proof of \cref{fimiv7:chart}, read
backwards) and $-\lambda'/\lambda=aA-h'=a+c$; these are the chart identities, and
$Z$ is by definition the raw perturbation. $G=0$ is $d=0$, $\Phi_k$ is the filter
equation, and $k(s_0)=\ell R(s_0)$. Differentiating $G(y(s))=0$ gives
$h'\partial_hG=-(\partial_\beta G\,\Phi_\beta+\partial_KG\,\Phi_K+\partial_kG\,\Phi_k+\partial_\tau G\,\Phi_\tau)$,
whose right side contains neither $h'$ nor $c$. \cref{fimiv7:phase} computes the
same derivative in the form \cref{fimiv7:hs}; there $c$ occurs in
$c\,\sigma(DV)$, which was moved to the left, and in
$\sigma(\mathcal I_{\rm cut})=\sigma(\mathcal I^0_{\rm cut})-(2ab-h')\sigma((1-\chi_s)F_a)$
(\sref{cutresv6:residual}); moving the latter gives \eqref{rc9:phaseeq} with the bracket
\eqref{rc9:dhG}.

(d) On $[s_0,s_1)$, $\beta\in[\beta_0,\bar\beta]$, $A\in[\frac12,2]$, hence
$K\in(\frac12K_0,K_0]$ \cref{fimiv7:Kbeta}, and $\tau(s)$ increases to a limit
$\tau_1\le\tau_{\max}$. If $\tau_1=\tau_{\max}$ then $\tau_{\max}<\infty$ and $T$ would be
unbounded on $[0,\tau_1)$ by Lemma~\ref{rc9:physical}, contrary to the assumption; so
$\tau_1<\tau_{\max}$. Thus $y(s)$ stays in a compact subset of
$\{y\in\mathcal U_\theta:\partial_hG\ge\frac14\}$, on which $y'=(\Phi,\mathfrak h^0/\partial_hG)$
is bounded; $y(s)$ converges, as $s\uparrow s_1$, to a point $y_1$ of this set with
$G(y_1)=0$, and (b) at $y_1$ extends the trajectory beyond $s_1$.

(e) Let $(\bar s,\bar\theta)\in\mathcal D$. The compact curve $y([s_0,\bar s];\bar\theta)$ is
covered by finitely many neighbourhoods on which the implicit function theorem with
the parameter $\theta$ applies, by (a) and the lower semicontinuity of $\tau_{\max}$; on
each, the reduced right side is $C^1$ in the state and continuous in $\theta$ with its
derivative, so the solution depends continuously on its initial point and on $\theta$.
Chaining the pieces and using the continuity of $\theta\mapsto y_0(\theta)$
(Theorem~\ref{rc9:admissible}(a),(f)) gives the trajectory for $\theta$ near $\bar\theta$
on $[s_0,\bar s+\varepsilon]$ and the continuity of $y$; that of $y'$ follows from the
equations.
\end{proof}

\subsection{Continuity of the tube quantities}
\begin{proposition}
\label{rc9:cont}
On $\mathcal D$ the following are continuous functions of $(s,\theta)$:
$\beta,K,h,b,k,e$, $c=2ab-h'$, $k'$, $\partial_hG$, $\|W\|_{Y_0}$, $\|R\|_{X^2}$, $q_s$,
$q_{\rm amp}$, $\mathfrak a_1$, $\mathfrak a_2$, $\mathfrak z_{\rm f}$. The last five are $C^1$ in
$s$, and their derivatives are given by \cref{uc8:centralODE} and \cref{uc8:exactODE}.
\end{proposition}
\begin{proof}
The scalars are compositions of $(y,y')$ with continuous functions. For the rest, fix a
point of $\mathcal D$, let $\bar\beta$ be the value of $\beta$ there, and use
Lemma~\ref{rc9:reg}(c) at the base point $\bar\beta$. By the proof of
Proposition~\ref{rc9:chart}(a), $(y,\theta)\mapsto\Pi_{i,\beta}U\in\mathcal D_0$ is
continuous, and $C^1$ along trajectories, for each of the five projections. Hence
$q_{\rm amp}=(\Pi_{\rm amp}U)_u(0)$, $\mathfrak a_j=\ell(\Pi_jR)$ and, with the $C^1$
normalizations discussed after Lemma~\ref{rc9:reg}, $q_s$ and
$\mathfrak z_{\rm f}=\psi_{\rm f}(R)$ are continuous, and $C^1$ in $s$; the formulas of
\cref{uc8:centralODE}, \cref{uc8:exactODE} are obtained there by differentiating these
compositions along $U_s=(\mathcal L_\beta+\epsilon)U+\mathcal G_U$, which holds classically
by Proposition~\ref{rc9:chart}(c). The fields $R$ and $W$ are continuous in $(y,\theta)$
uniformly on compact sets of $x$, so $\sup_{I_M}|W|$ is continuous ($I_M$ has endpoints
continuous in $\beta$). Finally $R=V+bF_a-\sum_{i'}t_{i'}\phi_{i'}$, where $V$ has compact
support and is continuous in the supremum norm, the coefficients $t_{i'}$ are
continuous, and $F_{a,\beta}$ and the central eigenfunctions are continuous in
$(\beta,x)$ and bounded by $C(1+x)^3$ locally uniformly in $\beta$
(Lemma~\ref{rc9:reg}(b),(c)); by dominated convergence $\|R\|_{X_\beta^2}$ and
$\|\sqrt{E_\beta}W_u\|_{X_\beta}$ are continuous ($E_\beta$ is bounded and continuous in
$L^\infty$).
\end{proof}

\section{Construction of the solution with the prescribed profile}
\label{rc9:mainsec}

\subsection{Constants and the tube}
The constants are fixed in the following order, which extends \cref{uc8:order}. The
orders and the cuts come first, because the polynomials of {\rm(i)--(iii)} and {\rm(v)}
bound the observation and the prepared norms.
\begin{enumerate}
\item[(0)] The orders and the cuts of Section~\ref{rc9:data}. First the orders:
 $H\ge6$, $J_{\rm sp}\ge4$, $H_0\ge8$ and $X_c$ of {\rm(K1)}; the suppression order
 $J_f\ge H$ of the hot fuel theorems; the order $J_f+5$ of the fuel trace in the
 absorbing strip (Section~\ref{rc9:regional}, the link (R4)$\to$(R5); it exceeds
 $J_f+2p+1$, as required by the hot fuel estimate). Then the cuts
 {\rm(K2)--(K4)}, in this order: $K_{\rm f}$; the hot cuts, among them the buffers of
 the absorbing strip, whose widths are determined by the order of the trace; the cold
 cut; the source cut $K_{\rm in}$ at the source's own profile; the observation
 width $M$; the frozen input cut $K_{\rm out}=8(K_{\rm in}+|c_0|+1)$; finally the
 analysis cut $K$ of {\rm(K4)}. These numbers depend only on the orders, on $p$
 and on the profile constants. The tail bounds at $K_{\rm in}$ come from the
 regional and column estimates cited in {\rm(K4)}. The kernel uses $K_{\rm out}$
 after transfer, also for intermediate profiles between nearby endpoints.
 Any fixed polynomial factor in a trace comparison is absorbed at step {\rm(vi)}.
\item[(i)] $\epsilon_{\rm amp}$ and $\vartheta_s$, reciprocals of polynomials, with
 $N(a)(\vartheta_s+\epsilon_{\rm amp})\le\frac12$ (so that
 $\sum_{i'}|q_{i'}|\,\|\chi_{i'}\|_{Y_0}+\sum_{i'}|c_{i'}||q_{i'}|\le\frac12\Delta$ whenever
 $|q_s|\le\vartheta_sP\Delta$, $|q_{\rm amp}|\le\epsilon_{\rm amp}P\Delta$, and
 $|b_0(\alpha(\theta))|\le\frac34\Delta$ for $\theta\in\mathcal Q$, by
 Theorem~\ref{rc9:admissible}(f) and $|\alpha_{\rm amp}(\theta)|\le\epsilon_{\rm amp}P\Delta+P^{-H_0}$) and
 $N_{\rm a}\vartheta_s\le\frac18(p-1)\epsilon_{\rm amp}$ (\cref{uc8:amp}). Here $N(a)\ge1$ bounds
 $P(\|\chi_{i'}\|_{Y_0}+|c_{i'}|)$ for each central column and depends on $M$.
\item[(ii)] $M_0$, a polynomial with $8N_s(a)\le a^2M_0(a)\vartheta_s$ (\cref{uc8:weak}).
\item[(iii)] $\varepsilon_1=\varepsilon_2=1$ and $\varepsilon_{\rm f}$, a reciprocal polynomial
 with $N_{\rm f}\varepsilon_{\rm f}\le\frac14$, where $N_{\rm f}$ is the polynomial of
 \cref{uc8:ambient}, enlarged so that $8\|\chi_{\rm f}\|_{Y_0}\le N_{\rm f}P$.
\item[(iv)] The polynomials
 \[
  N_c:=4a+2N_h+4,\qquad N_g:=N_c+4+8a(\rho K_+)^p,
 \]
 where $N_h(a)$ is the coefficient of $C_Z\Delta$ in \cref{fimiv7:hsbound}; then the
 initial polynomials $N_{\rm in}$ and the barrier polynomial of
 Theorem~\ref{rc9:admissible}, which has to dominate $N(a)N_*(a)$, the polynomial
 $N_{\rm bd}$ of the hot temperature comparison and the bound $N_c$ for $|c|/\Delta$.
\item[(v)] The regional constants $C_D,C_P,C_G$ of Theorem~\ref{rc9:closure}; then
 $X_*=2N_X\mathfrak C_0+1$ and the polynomial expression $\mathfrak C$ of Part~\ref{evo:bounds}, with
 $C_Z=K=K_1=1$.
\item[(vi)] $\beta_0$, so large that every quantity $\vartheta(\beta)\mathfrak C$ or
 ``$o(1)$'' below is under its threshold.
\end{enumerate}
No constant depends on one chosen later. For {\rm(0)} this was said. The polynomials
$N(a)$ and $N_{\rm a}$ of {\rm(i)}, $N_s$ of {\rm(ii)}, $N_{\rm f}$ of {\rm(iii)} and
$N_X$ of {\rm(v)} depend on the cuts, but not on the radii, on $M_0$ or on a regional
constant (Proposition~\ref{uc8:weak}, Theorem~\ref{uc8:ambient}); $N_*$ is a fixed
polynomial because $\varepsilon_{\rm f},\epsilon_{\rm amp}\le1$; the regional constants
of {\rm(v)} depend on everything before them; and $\beta_0$ depends on all. The function $K(s)$ in the chart equations is distinguished from the fixed cut parameter
$K$ in $Z=K\log P$ and the bound $K$ in {\rm(T4)}. The observation width of $Y_0$
and the barrier polynomial in Theorem~\ref{rc9:admissible} are both denoted by $M$.

\emph{Dependence on the parameter.} The quantities $\epsilon_{\rm amp}$, $\vartheta_s$,
$\varepsilon_{\rm f}$, $M_0$, $N_c$, $N_g$, $C_D$, $C_P$, $C_G$, $X_*$ are evaluated
at $a(s)$ along the trajectory. By \sref{assemblev3:parameter-scalars}, $a'=\dot a e>0$.
For a polynomial $N$ with nonnegative coefficients the radius $1/N(a(s))$ decreases and
\[
 \left|\frac{d}{ds}\log\frac{1}{N(a(s))}\right|\le C(\deg N)e/a.
\]
Proposition~\ref{uc8:weak} accounts for the variation of the weak radius.
Step~2 of the proof of Theorem~\ref{rc9:main} treats the fast and amplitude radii.
At nearby times the radii are comparable. At separated times use
\sref{allpairv4:timegap,allpairv4:absorption}.

For $\theta\in\mathcal Q=[-1,1]^4$ let $\alpha(\theta)$ be defined by \cref{uc8:theta}, let
$y(\cdot;\theta)$ be the chart trajectory of Proposition~\ref{rc9:chart} for the datum
$D(\alpha(\theta))$, and
\[
 Y=\Bigl(\frac{\mathfrak a_1}{\Delta_\flat},\frac{\mathfrak a_2}{\Delta_\flat},
 \frac{P\mathfrak z_{\rm f}}{\varepsilon_{\rm f}\Delta},\frac{q_{\rm amp}}{\epsilon_{\rm amp}P\Delta}\Bigr),
 \qquad Y(s_0)=\theta .
\]
The \emph{tube conditions} on an interval are
\begin{itemize}
\item[(P1)] $|c|\le N_c\Delta$;
\item[(P2)] $\|W\|_{Y_0}\le\Delta$, $|k|\le\Delta$, $|k'|\le\Delta$;
\item[(P3)] $\|R\|_{X^2}\le X_*\mathcal S$, $\mathcal S=\Delta+P\Delta^2$;
\item[(P4)] $|q_s|\le\vartheta_sP\Delta$;
\item[(P5)] $|Y|_\infty\le1$.
\end{itemize}
These are {\rm(T2)}, {\rm(T4)}, {\rm(T6)}, {\rm(T7)}, {\rm(T8)} of Part~\ref{evo:bounds} and the part
of the gauge that is not automatic. All five are conditions on functions that are
continuous on $\mathcal D$ (Proposition~\ref{rc9:cont}).

\begin{lemma}[What the tube implies]
\label{rc9:tubeimplies}
Let {\rm(P1)--(P5)} hold on $[s_0,s_1]\subset[s_0,s_{\max}(\theta))$. Then on $[s_0,s_1]$:
\begin{enumerate}
\item[(a)] $|b|\le\frac32\Delta$, $|h|\le2\Delta$, $K\in(\frac12K_0,K_0]$,
 $0<e\le N(a)\beta^{-p}$; thus {\rm(TI1)} holds with $N_g$;
\item[(b)] $\sup_{I_M}|V|+a^{-1/4}\|\sqrt EV_u\|_X\le\frac32\Delta$ and
 $\sum_{i'}|q_{i'}|\le P\Delta$; thus {\rm(TI2)}, {\rm(TI3)} hold;
\item[(c)] the conclusions of Theorem~\ref{rc9:closure} hold; in particular the
 hypotheses {\rm(H1)--(H3)} of Part~\ref{evo:formulation}, the tube \cref{uc8:tube}, \cref{uc8:T9} of Part~\ref{evo:bounds} with the
 constants of {\rm(v)}, and the conditions of \cref{fimiv7:cutprepared};
\item[(d)] $\partial_hG\ge\frac12$ and $0\le T(\tau(s),X)\le C\Theta(s)$ for all $X$.
\end{enumerate}
\end{lemma}
\begin{proof}
(a) By the constraint $d=0$, $b=k+\sum_{i'}c_{i'}q_{i'}$, so $|b|\le\Delta+\frac12\Delta$ by
{\rm(i)}; $h=\frac12\log(1+2b)$; the bounds for $K$ and $e$ are \cref{fimiv7:Kbeta},
\cref{fimiv7:speedbounds}, valid because $A=1+2b\in[\frac12,2]$
($e\le4Aa/(pB)\le8a(\rho K_+)^p\beta^{-p}$). (b)
$V=W+\sum_{i'}q_{i'}\chi_{i'}$ by \sref{filteredprepv6:identity} with $d=0$, and {\rm(i)}.
(c) Theorem~\ref{rc9:closure}; {\rm(T5)} follows from {\rm(P4)}, {\rm(P5)} with
$Q_*=\vartheta_s+\epsilon_{\rm amp}\le1$. (d) In \eqref{rc9:dhG},
$|\sigma(DV)|\le NP^{-1}\|DV\|_{X^2}\le NP^{-1}(C_D+N)\sqrt P\Delta$ by {\rm(T1)},
{\rm(T5)}, \sref{filteredprepv6:pinnedgaussian}; $|\sigma(F_a)|\le N\mu$ by
\cref{uc8:pairprofile}; and $|\sigma((1-\chi_s)F_a)|\le P^{-H}$ because $(1-\chi_s)F_a$ is
supported in $x\ge\Xi$. The cap is \sref{hottempv5:physicalcap}.
\end{proof}

\subsection{The initial state}
\begin{proposition}[The tube at the initial time]
\label{rc9:initialstate}
For $\beta_0$ large and every $\theta\in\mathcal Q$, at $s=s_0$:
$\|W\|_{Y_0}\le\frac18\Delta$, $|k|\le\frac18\Delta$, $k'=0$, $\|R\|_{X^2}\le\frac12X_*\mathcal S$,
$|q_s|\le P^{-H_0}$, $Y=\theta$, $|b|\le\frac34\Delta$, $\partial_hG\ge\frac12$, and
$|c|\le\frac12N_c\Delta$. In particular {\rm(P1)--(P5)} hold at $s_0$.
\end{proposition}
\begin{proof}
By Theorem~\ref{rc9:admissible}(f), $U_0=\sum_i\alpha_i\phi_i+u_0$, hence
$R(s_0)=\sum_{j\in\{1,2,{\rm f}\}}\alpha_j\phi_j+Qu_0$, $k(s_0)=\ell R(s_0)=\sum_j\alpha_jc_j+\ell Qu_0$,
and
\[
 W(s_0)=\sum_{j\in\{1,2,{\rm f}\}}\alpha_j\chi_j+Qu_0-(\ell Qu_0)F_a .
\]
The frame terms contribute at most $2\Delta_\flat N\varpi_j=o(\Delta)$ to $\|W\|_{Y_0}$
\cref{uc8:pin1}, the fast term at most $2\varepsilon_{\rm f}\Delta P^{-1}\|\chi_{\rm f}\|_{Y_0}\le\frac1{16}\Delta$
by {\rm(iii)}, and the terms with $u_0$ are smaller than $P^{-H_0}$
(Lemma~\ref{rc9:negl}; on $I_M$ the field $u_0$ has no temperature component and a fuel
component of size $P^{-H_0-H-10}$). Also $|k(s_0)|\le4\Delta_\flat+N\varepsilon_{\rm f}\Delta/P+P^{-H_0}$,
$k'(s_0)=P(\ell R-k)(s_0)=0$, and
$\|R(s_0)\|_{X^2}\le4N\sqrt P\Delta_\flat+2\Delta/P+P^{-H_0}=o(\mathcal S)$ by \cref{uc8:pin2},
since $\sqrt P\Delta_\flat/(P\Delta^2)=P^{-\omega_0}/(\sqrt P\Delta)\to0$. The values of
$q_s$ and $Y$ are \cref{uc8:initcoords} and the definition of $\alpha(\theta)$; $b=b_0(\alpha)$.

\emph{The inputs {\rm(N1)--(N5)} of Part~\ref{evo:formulation} hold at $s_0$.} They are statements about the
datum: {\rm(N1)} is Theorem~\ref{rc9:admissible}(b),(c); {\rm(N2)} is (c); in {\rm(N3)},
$\mathcal F(s_0)=\chi f\le f\le\overline F$ on $b_h\le x\le2R/\lambda_0$ by (d) and
\sref{hotfuelgradv5:referencesubtraction}, $|v(s_0)|\le N\epsilon_*\Delta\le\delta$ on
$b_h\le x\le X_c+1$ by (c), (e), and beyond $X_c+1$ the bounds are those of
\sref{hottempv5:initialdata} (Remark~\ref{rc9:phase}); {\rm(N4)}, {\rm(N5)} are profile
facts and {\rm(N1)}.

\emph{The phase velocity.} By \eqref{rc9:dhG} and the estimate for
$\sigma(DV_0)$ in the proof of \cref{rc9:chart}(b), we have $\partial_hG(y_0)\ge\frac12$. We
bound the terms of $\mathfrak h^0$ in \eqref{rc9:phaseeq} at $s_0$; none contains $c$.
$k'=0$. $|\sum c_{i'}(\lambda_{i'}+\epsilon)q_{i'}|\le NP^{-1}(Na^4P^{-1}+\epsilon)P\Delta=o(\Delta)$.
The estimate in the proof of \cref{rc9:chart}(b), including the Gaussian tail, gives
\[
 2a|b|\,\bigl(|\sigma(DV_0)|+|\sigma((1-\chi_{s_0})F_a)|\bigr)=o(\Delta).
\]
Here $\|(1-\chi_{s_0})F_a\|_{X^2}\le P^{-H}$ by
\eqref{filteredprepv6:Favalues} and $\log\Xi_0=B_0/2+O(a_0)$. Also
$|\sigma(e(F_0-\dot S)+\epsilon(0,y_h))|\le N(e+\mu)=o(\Delta)$ and
$|be\,\sigma(\dot F_a)|+|b\epsilon\,\sigma(F_a)|\le N\Delta(e\sqrt P+\mu)$ (\cref{fimiv7:P32},
\sref{geomprepv4:prepared}). $\mu|\sigma(E_{11}V_0)|+e|\dot\sigma(U_0)|\le N(\mu+e)\Delta$ by
Theorem~\ref{rc9:admissible}(g), the annular estimate of Lemma~\ref{rc9:negl}
and \sref{pinmodesv4:sigma}.

For the two remaining terms we use the cancellation in
\eqref{fimiv7:nonlinearsplit}. At $s_0$, writing $\chi=\chi_{s_0}$, we have
\begin{align*}
 \mathcal N_{V_0}+\mathcal I^0_{\rm cut}
 &= C_r h_\chi-\mathsf d(\chi''Z+2\chi' Z_x)\\
 &\quad -(1-\chi)\{2\mu bF_0+R_{\rm geo}-2\epsilon hJ_T\}.
\end{align*}
The central burning rows and \cref{fimiv7:burningdensity} give
$|\sigma(C_r h_\chi)|\le NP^{-2}(\Delta^2+B^{-1})$.
The commutator is supported on $[\Xi_0,2\Xi_0]$, where
$|Z|+|Z_x|\le e^{CB_0}$ by \eqref{rc9:datum} and the profile estimates
used in Lemma~\ref{rc9:negl}. The reference terms in braces have only
polynomial growth in $P$ and $1+x$ by Lemma~\ref{fimiv7:P32} and its proof.
Their cutoff and the commutator have $X^2$ norm at most $P^{-H}$,
since the Gaussian tail contributes $e^{-a\Xi_0^2/8}$ even after
absorbing the polynomial factors. Thus
$|h'(s_0)|\le2|\mathfrak h^0|=o(\Delta)$ and
$|c(s_0)|\le2a|b_0|+o(\Delta)\le(2a+1)\Delta\le\frac12N_c\Delta$.
\end{proof}

\subsection{Selection of the initial data}
\begin{theorem}[Selection of the four initial parameters]
\label{rc9:main}
Let $\nu\in(\frac23,1)$ be such that $L=\nu^{-1}$ lies in the range $(1,1+\varepsilon_*)$
of \sref{frozenallv4:five}, and let $\rho>1$ be real with
$p=\rho/(\rho-1)<L$, equivalently $\rho>1/(1-\nu)$.
Then there is $\beta_*>\beta_{\rm ch}$ such that for every $\beta_0\ge\beta_*$ and $K_0\in[K_-,K_+]$ there
exists $\theta^*\in\mathcal Q$ for which the solution $(F,T)$ of
\eqref{ct17:system} with the smooth, even, nonnegative and compactly supported datum $D(\alpha(\theta^*))$
of \eqref{rc9:datum} satisfies $\|F_0\|_\infty\le C$ and $\|T_0\|_\infty\le C\Theta_0$.
Its chart trajectory satisfies {\rm(P1)--(P5)} for all $s\ge s_0$.
\end{theorem}
\begin{proof}
The profile bounds {\rm(H1)--(H9)} are established in
Sections~\ref{uc8:profile} and~\ref{uc8:central} using the profile and adjoint estimates.
Proposition~\ref{rc9:Qfree} removes the need for {\rm(Q)} and {\rm(Q$'$)} in these estimates,
and Lemma~\ref{rc9:reg} gives differentiability of the eigentriples. For $\theta\in\mathcal Q$ let $s_*(\theta)\in[s_0,\infty]$
be the supremum of the $s_1<s_{\max}(\theta)$ such that {\rm(P1)--(P5)} hold on
$[s_0,s_1]$; it is well defined by Proposition~\ref{rc9:initialstate}.

\emph{Step 1: margins.} Let {\rm(P1)--(P5)} hold on $[s_0,s_1]$. By
Lemma~\ref{rc9:tubeimplies} and Theorem~\ref{rc9:admissible}(f), all hypotheses of
\cref{uc8:ambient}, \cref{uc8:weak} and \cref{fimiv7:phase} hold on $[s_0,s_1]$. Hence
$\|W\|_{Y_0}+|k|+|k'|\le\frac12\Delta$ and $\|R\|_{X^2}\le\frac34X_*\mathcal S$
(\cref{uc8:ambient}); $|q_s|\le\frac34\vartheta_s(a(s))P_s\Delta_s$ for $s\in[s_0,s_1]$, by
Proposition~\ref{uc8:weak}, whose hypotheses are {\rm(ii)} and
$|q_s(s_0)|\le P^{-H_0}\le\frac34\vartheta_sP\Delta$ (Proposition~\ref{rc9:initialstate}); and then $|b|\le\Delta$ by {\rm(i)} and
$|c|\le2a|b|+|h'|\le(2a+N_h+1)\Delta\le\frac12N_c\Delta$ \cref{fimiv7:hsbound}. So
{\rm(P1)--(P4)} hold on $[s_0,s_1]$ with strict inequalities. Two consequences. First,
if $s_*(\theta)<\infty$ then $s_*(\theta)<s_{\max}(\theta)$: on $[s_0,s_*)$,
$\beta\le\beta_0+C(s_*-s_0)$ because $\beta'=\beta e\le N(a)\beta^{1-p}\le C$ for $p>1$, and
Lemma~\ref{rc9:tubeimplies}(a),(d) supplies the remaining hypotheses of
Proposition~\ref{rc9:chart}(d). Second, by the continuity of the functions in
{\rm(P1)--(P5)}, the conditions hold on $[s_0,s_*(\theta)]$, and
$|Y(s_*(\theta))|_\infty=1$; otherwise all five would persist beyond $s_*$.

\emph{Step 2: transversality.} If {\rm(P1)--(P5)} hold on $[s_0,s_1]$ and
$|Y_i(s_1)|=1$ for some $i$, then $\frac d{ds}Y_i^2(s_1)>0$: for $i=1,2,{\rm f}$ this is
\cref{uc8:outgoing}, for $i={\rm amp}$ it is \cref{uc8:amp}, whose condition is part of
{\rm(i)}; $Y$ is $C^1$ by Proposition~\ref{rc9:cont}. Here $Y_{\rm f}^2$ and $Y_{\rm amp}^2$ are
the squares differentiated in those two statements multiplied by
$\varepsilon_{\rm f}(a(s))^{-2}$ and $\epsilon_{\rm amp}(a(s))^{-2}$; these factors are
nondecreasing in $s$, being squares of polynomials with nonnegative coefficients
evaluated at the increasing function $a(s)$, so that differentiating them adds a
nonnegative term. Therefore $|Y(s)|_\infty<1$ for
$s_0<s<s_*(\theta)$, and for $s=s_0$ if $|\theta|_\infty<1$; $s_*(\theta)=s_0$ for
$\theta\in\partial\mathcal Q$; and if $s_*(\theta)<\infty$, then $|Y(s)|_\infty>1$ for
$s\in(s_*,s_*+\eta)$, some $\eta>0$.

\emph{Step 3: continuity of the exit.} Let $s_*(\theta_0)<\infty$ and $\eta'>0$ be small.
By Step~2 and Propositions~\ref{rc9:chart}(e), \ref{rc9:cont}, $|Y_\theta(s_*(\theta_0)+\eta')|_\infty>1$ for
$\theta$ near $\theta_0$, so $s_*(\theta)<s_*(\theta_0)+\eta'$. Conversely, let
$\theta_n\to\theta_0$ with $s_*(\theta_n)\le s_*(\theta_0)-\eta'$ and, along a subsequence,
$s_*(\theta_n)\to\bar s<s_{\max}(\theta_0)$. By Step~1, $|Y_{\theta_n}(s_*(\theta_n))|_\infty=1$,
so $|Y_{\theta_0}(\bar s)|_\infty=1$ with $\bar s<s_*(\theta_0)$, which contradicts Step~2
(if $\bar s=s_0$, then $\theta_0\in\partial\mathcal Q$ and $s_*(\theta_0)=s_0$). Thus
$\{s_*<\infty\}$ is open in $\mathcal Q$, and $s_*$ and
$\theta\mapsto Y_\theta(s_*(\theta))$ are continuous on it.

\emph{Step 4: selection.} If $s_*(\theta)<\infty$ for every $\theta\in\mathcal Q$, then
$\theta\mapsto Y_\theta(s_*(\theta))$ is a continuous map of the cube into its boundary
which is the identity on the boundary. Brouwer's theorem excludes such a retraction. Hence
$s_*(\theta^*)=\infty$ for some $\theta^*\in\mathcal Q$.
\end{proof}

\subsection{Temperature at the origin and terminal profile}
For scalar heat equations, the temporal and spatial scales of blowup have been studied for power and exponential sources \cite{HerreroVelazquez,SoupletExp}, for regularly varying sources \cite{ChabiSouplet}, and for a class including superexponential sources \cite{ChabiFast}. For cooperative systems, single-point blowup has been proved under radial monotonicity and further hypotheses for power nonlinearities \cite{SoupletSingle,MahmoudiSoupletTayachi} and for exponential nonlinearities with unequal diffusivities \cite{SoupletTayachi}.

\begin{proof}[Proof of Theorem~\ref{ct17:main}]
Take the initial data selected in \cref{rc9:main}. The bound on the
fuel follows from \cref{rc9:physical}. By Lemma~\ref{rc9:tubeimplies}(a),
$A=1+2b\in[1/2,2]$ and $K_0/2<K\le K_0$. Since $K'=-A\mu K$,
we have $K(s)\to K_\infty\in[K_0/2,K_0]$. By \eqref{fimiv7:speedbounds},
$(\beta^p)'=p\beta^p e\ge c>0$, so $\beta$ and
$B=(\beta/(\rho K))^p$ tend to infinity.

Write $w_f=\max w_0$ and $d=w_f-w_0$.
In the proof of \sref{coldtrajv5:depth}, $d(0)=d_a(0)+O(1)$ with
$d_a(0)=\int_0^1V_a(t)\,dt$, where
$V_a(t)=2ae^{at^2/2}\int_0^t e^{-ar^2/2}\,dr$ and $V_a(1)=P_b$.
Set $y=a(1-t)$. For each fixed $y\ge0$, $V_a(1-y/a)/P_b\to e^{-y}$,
and on $0\le y\le a$ the ratio is bounded by $e^{-y/2}$.
Thus $d_a(0)=(1+o(1))P_b/a=(1+o(1))\beta$ by \sref{assemblev3:scales}.
The cold depth bound \sref{coldtrajv5:depthbound} gives
$|v(s,0)|/q\le N(a)\Delta(1+d(0))/q=o(1)$.
Also $w_f-\mathcal W=O(1)$ since $\exp(w_f)\asymp P_b^2$ and $P_b\asymp\beta\log\beta$.
Hence $T(\tau(s),0)=\Theta+(w_f-\mathcal W-2h-d(0)+v(s,0))/q
=B^{1/\rho}-K_\infty+o(1)$.

To express this estimate in physical time, put
$\tau(s)=\int_{s_0}^s\lambda(\sigma)^2\,d\sigma$.
We have $B_s=2aA+\dot{\mathcal W}e>0$ and $\tau_s=Ae^{\mathcal W-B}$.
Since $\beta=\rho K B^{1/p}$, $K\to K_\infty$, $a\sim 2\log\beta$ and $e/A=O(a/B)$,
\[
 \frac{d\tau}{dB}=\frac{e^{\mathcal W-B}}{2a+\dot{\mathcal W}e/A}
 \sim \frac{(\rho K_\infty)^2}{4p}\, e^{-B}B^{2/p}\log B .
\]
The right side is integrable at infinity. Thus
$\tau_*=\lim_{s\to\infty}\tau(s)$ belongs to $(0,\infty)$, and
integration from $B$ to infinity gives
\[
 \tau_*-\tau\sim\frac{(\rho K_\infty)^2}{4p}\,e^{-B}B^{2/p}\log B .
\]
Indeed, the derivative of $-e^{-B}B^{2/p}\log B$ is asymptotic to
$e^{-B}B^{2/p}\log B$. Consequently
\[
 \left(\log\frac{1}{\tau_*-\tau}\right)^{1/\rho}
 = B^{1/\rho}+O(B^{1/\rho-1}\log B)=B^{1/\rho}+o(1),
\]
which proves the formula at the origin.

We next determine the terminal profile. Denote the source by
$S=F e^{T^\rho}$ and the heat kernel of diffusivity one on the line by $G_t$.
Nonnegativity, the fuel Duhamel formula and Tonelli's theorem give
$\int_0^{\tau_*}\!\int_{\mathbb R}S\,dX\,d\tau\le\|F_0\|_1$.
Indeed $F(\tau)$ lies between zero and the free heat evolution of $F_0$, and the integral of each fuel heat kernel is one.

Fix $r>0$. For $|Y|\ge r/2$ the flattened comparison of
\sref{hottempv5:theorem} gives
$T\le\Theta+(y_h(s,z)+2\delta)/q$ with $z=\ell(|Y|)/\lambda$.
Here the spatial flattening is the identity up to $4R$, increases to $6R$, and is constant beyond $8R$. Thus $0<c_r\le\ell(|Y|)\le6R$ and $z\ge b_h$ for all sufficiently late times. The hot shape $y_h(s,z)=-2\log z+O(1)$ and
$2\log\lambda=\mathcal W+2h-B$ give $y_h(s,z)=-B+O_r(\log B)$.
Since $q\Theta=\rho B$, for any fixed $(1-1/\rho)^\rho<\kappa<1$ we have
$S(\tau,Y)\le\|F_0\|_\infty e^{\kappa B}$ there at late times.
The estimate for $d\tau/dB$ above makes this bound integrable in physical time, since $\kappa<1$. Earlier compact time intervals have bounded source. For $|X|\ge r$ the part of the temperature Duhamel integral over $|Y|<r/2$ is bounded by $C\|F_0\|_1/r$, since $\sup_{t>0,\ |z|\ge r/2}G_t(z)\le C/r$. The rest is bounded by the time integral of the exterior supremum. This proves uniform boundedness away from zero.
To obtain the terminal limit, first pass to the limit in the heat convolution on time intervals ending strictly before $\tau_*$. On the remaining time interval the local part is bounded by the tail of the integrable exterior supremum and the remote part by $C/r$ times the tail of the source mass. Both tails vanish.

For the asymptotic fix a sufficiently large number $D>4$ and, for $r=|X|\downarrow0$, select $s_r$ by $r=D\lambda(s_r)$. Such an $s_r$ exists uniquely at late times because $-(\log\lambda)_s=a_{\rm eff}\asymp a>0$. Put $q_r=q(s_r)$, $a_r=a(s_r)$, $B_r=B(s_r)$, $\beta_r=\beta(s_r)$, $P_r=P_b(s_r)$, $\tau_r=\tau(s_r)$ and $h_r=\tau_*-\tau_r$. With $\mathcal W_h=\mathcal W+2h$ and $U=\log(1/r^2)$,
\[
 h_r\le C\lambda(s_r)^2/a_r,\qquad B_r=U+2\log D+\mathcal W_h(s_r).
\]
The time bound follows by integrating $\lambda^2$, since $a(s)\ge a_r$ for $s\ge s_r$. Its constant is independent of $D$.

At $s_r$, for $|Y-X|\le r/2$, the scaled position $x=|Y|/\lambda(s_r)$ lies between $D/2$ and $3D/2$. Here $|v|=o(1)$ by \sref{hottempv5:bounds}. At $b_h$ the logarithmic-strip comparison \sref{extcutv4:relative} and $P/P_b\to1$ in the notation of the profile construction give $e^{w_0(b_h)}/(\nu P_b^2)\to1/2$. Integrating the bound on $w_0'+2/x$ in \sref{hotfuelv5:derivatives} from $b_h\to1$ gives
\[
 w_0(x)=2\log P_r+\log(\nu/2)-2\log x+o(1)
\]
uniformly on this fixed $x$ interval. In the heat average at time lag $h_r$, replacing $\log x$ by $\log D$ costs $O(\sqrt{h_r}/r)=o(1)$ inside that interval, by the Lipschitz bound for $\log x$. The Gaussian mass beyond $|Y-X|=r/2$ is $O(\exp(-cD^2 a_r))$. Choose $D$ large enough that this exponential, even after reducing its fixed exponent by half, absorbs $q_r B_r^{1/\rho}=\rho B_r$; this is possible because $\log B_r=O(a_r)$. Lemma~\ref{rc9:tubeimplies}(d) gives $T(\tau_r,\cdot)\le CB_r^{1/\rho}$, which controls the remote part of the average. We obtain
\[
 (G_{h_r}*T(\tau_r))(X)=B_r^{1/\rho}
 +q_r^{-1}\bigl[2\log P_r+\log(\nu/2)-2\log D-\mathcal W_h(s_r)+o(1)\bigr].
\]

For the heat produced after $\tau_r$ on $|Y-X|\le r/2$, put $m_r(s)=r/\lambda(s)$. Then $x=|Y|/\lambda(s)\asymp m_r(s)\ge D$ and $|Y|<4R$. The fuel bound used in \sref{hottempv5:theorem} and the bound $G(v)=\exp(T^\rho-T_{\rm ref}^\rho)\le C$ in the hot part of the proof of \cref{fimiv7:burningdensity} yield
\[
 \lambda^2S=(L/q)E_0\mathcal F G(v)
 \le C (a\delta^2P^{-J}/q)\,m_r(s)^{-1/2}.
\]
Since $q\ge q_r$ for $s\ge s_r$, $m_r'=a_{\rm eff}m_r$, and the heat kernel has unit integral, this contribution times $q_r$ is at most
$C D^{-1/2}\sup_{s\ge s_r}\delta^2P^{-J}=o(1)$.

For the remaining source, test the fuel equation against a nonnegative cutoff equal to one on $|Y-X|\le d$, supported on $|Y-X|\le2d$ with $|\partial_Y^2\chi|\le C/d^2$. The cap $F\le F_*=\|F_0\|_\infty$ gives
\[
 \int_{\tau_r}^{\tau_*}\int_{|Y-X|\le d}S\,dY\,d\tau
 \le C F_*(d+\nu h_r/d).
\]
Apply this with $d=2^{j+1}r/2$, $j\ge0$. On the shell $d/2\le|Y-X|\le d$ and at any lag at most $h_r$, the heat kernel is at most
$C h_r^{-1/2}\exp(-c d^2/h_r)$, because $r^2/h_r\to\infty$. Summation gives a total remote contribution at most
$C F_*\exp(-c' r^2/h_r)$. By increasing the fixed $D$ if necessary, this is $o(1/q_r)$ as well.

The terminal Duhamel formula now gives $T_*(X)$ to error $o(1/q_r)$. The bracket in its heat-average formula is bounded because $2\log P_r-\mathcal W_h(s_r)=O(1)$. Raising to the power $\rho$ and using $q_r=\rho B_r^{1-1/\rho}$ gives
\[
 T_*(X)^\rho=U+2\log P_r+\log(\nu/2)+o(1).
\]
Finally $B_r/U\to1$, $\beta_r=\rho K(s_r) B_r^{1/p}$, $P_r=\beta_r a_r(1+o(1))$, and $a_r\sim (2/p)\log B_r$. It follows that
\[
 2\log P_r=\frac{2}{p}\log U+2\log\log U+
 2\log\!\left(\frac{2\rho K_\infty}{p}\right)+o(1).
\]
Adding $\log(\nu/2)$ gives the constant in Theorem~\ref{ct17:main}.
\end{proof}

\section*{Acknowledgment}
The author was partially supported by the Simons Foundation (grant no.~0007730) and by the AI for Science Award from Anthropic. The author used Claude (Anthropic) and Codex (OpenAI) to check and revise the proofs and to prepare the manuscript.

\end{document}